\documentclass[10pt,a4paper]{article}
\usepackage[T1,OT1]{fontenc}
\usepackage[utf8]{inputenc}
\usepackage[margin=23mm]{geometry}
\usepackage{amsmath,amssymb,amsfonts,amsthm,mathtools}
\usepackage{indentfirst,needspace,enumitem}
\usepackage{microtype}
\usepackage{cite,etoolbox}
\usepackage[colorlinks=true,linkcolor=blue,citecolor=blue,urlcolor=blue]{hyperref}
\apptocmd{\thebibliography}{\setlength{\itemsep}{2pt plus 1pt minus 1pt}\setlength{\parskip}{0pt}}{}{}
\allowdisplaybreaks[1]
\numberwithin{equation}{section}

\setlist[enumerate]{leftmargin=2.2em,itemsep=2pt,topsep=4pt}
\setlist[itemize]{leftmargin=2em,itemsep=2pt,topsep=4pt}
\newtheorem{theorem}{Theorem}[section]
\newtheorem{lemma}{Lemma}[section]
\newtheorem{proposition}{Proposition}[section]
\theoremstyle{definition}
\newtheorem{remark}{Remark}[section]

\providecommand{\bg}{{\bar b}} 
\providecommand{\amp}{{\|b-\bar b\|_{L^\infty}}} 
\providecommand{\chem}{{I}} 
\providecommand{\state}{{\mathcal Y}} 
\providecommand{\sizew}{{\delta}} 
\providecommand{\acurv}{{\alpha}} 
\providecommand{\gap}{{g}} 
\providecommand{\scaleg}{{G}} 
\providecommand{\entry}{{t_1}} 
\providecommand{\switch}{{T_1}} 
\providecommand{\cent}{{Q_c}} 
\providecommand{\splice}{(\underline v,\underline u,\underline\theta)} 
\providecommand{\RR}{{\mathbb R}} 
\providecommand{\HH}{{\mathcal H}} 
\providecommand{\JJ}{{\mathcal J}} 
\providecommand{\leftstate}{(v_-,u_-,\theta_-)}
\providecommand{\firstmiddle}{(v_*,u_*,\theta_*)}
\providecommand{\secondmiddle}{(v^*,u^*,\theta^*)}
\providecommand{\rightstate}{(v_+,u_+,\theta_+)}
\providecommand{\fan}{(v^r,u^r,\theta^r)}
\providecommand{\contact}{(v^C,u^C,\theta^C)}
\providecommand{\shock}{(v^S,u^S,\theta^S)}
\providecommand{\central}{\contact(0)}
\providecommand{\initialfluid}{(v_0,u_0,\theta_0)}
\providecommand{\statdiff}{{(1/\rho_s-v^C(0),0,0)}}

\title{Asymptotic stability of composite waves for the one-dimensional non-isentropic Navier--Stokes--Poisson system with large initial perturbations}
\DeclareRobustCommand{\correspondinginfo}{%
  \parbox[t]{\dimexpr\linewidth-2em\relax}{%
    \raggedright
    Corresponding author.\\[2pt]
    Email addresses:\quad
    guochenghao821@email.ncu.edu.cn (C. H. Guo),\quad
    songxin2357@email.ncu.edu.cn (X. Song),\\
    hyuwang\_a@163.com (H. Y. Wang).%
  }%
}
\author{
  Chenghao Guo$^{a}$,\quad
  Xin Song$^{a}$,\quad
  Hongyu Wang$^{a}$\thanks{\correspondinginfo}\\[2pt]
  \textsuperscript{a} School of Mathematics and Computer Science, Nanchang University,\\
  Nanchang 330031, P. R. China.
}
\date{}

\begin{document}
\maketitle

\begin{abstract}
	We prove that  composite waves associated with a $1$-rarefaction wave,
a contact discontinuity, and a $3$-shock for the one-dimensional non-isentropic
Navier--Stokes--Poisson system with Boltzmann electrons are asymptotically
stable under large initial perturbations.
While the stability of this three-wave pattern is known for small
perturbations, the large-perturbation problem, especially for constant
transport coefficients or nonconstant doping profiles, remains largely open.
In this paper, we allow arbitrarily large $H^1$ initial perturbations, a class of density- or temperature-dependent transport coefficients  
including  the constant  case,
and
nonnegative doping profiles sufficiently close to a constant in
$L^\infty(\mathbb R)$.
The key idea is to combine local spatial averaging and compactness arguments
for equal far-field states with regional energy estimates and a time-dependent
shock shift, which yields uniform upper and positive lower bounds on the
specific volume and temperature.
Moreover, counterexamples show that the $L^\infty$ smallness condition on the
doping profile cannot in general be dropped.
\end{abstract}

\noindent\textbf{Keywords:} Navier--Stokes--Poisson equations; composite waves; doping profile; stationary solutions; large initial perturbations; asymptotic stability.

\section{Introduction}\label{sec:intro}

We consider the one-dimensional non-isentropic compressible
Navier--Stokes--Poisson equations in Lagrangian coordinates
\begin{align}
 \left\{
 \begin{aligned}
 &v_t-u_x=0,\\
 &u_t+p_x=\left(\frac{\mu u_x}{v}\right)_x-q\frac{\phi_x}{v},\\
 &e_t+pu_x=\frac{\mu u_x^2}{v}
 +\left(\frac{\kappa\theta_x}{v}\right)_x,\\
 &-\varepsilon\left(\frac{\phi_x}{v}\right)_x
 =q\left[1-ve^{q\phi/\tau}-vb(x)\right],
 \end{aligned}
 \right.
 \label{eq:nsp}
\end{align}
for $t>0$ and $x\in\RR$, where $v>0$, $u$, $\theta>0$ and $\phi$
denote the specific volume, fluid velocity, absolute temperature and
electric potential, respectively.
In \eqref{eq:nsp}, $q$, $\tau$ and $\varepsilon$ are positive constants.
By the Boltzmann relation, the electron density normalized to one at
$\phi=0$ is $e^{q\phi/\tau}$.

For an ideal polytropic gas, the pressure $p$ and the specific internal
energy $e$ are given by
\begin{align*}
 p&=\frac{R\theta}{v},\qquad
 e=C_v\theta=\frac{R\theta}{\gamma-1},
\end{align*}
where $R>0$ is the gas constant, $C_v>0$ is the specific heat at constant
volume and $\gamma>1$ is the adiabatic exponent.
The specific entropy is $S=C_v\log\theta+R\log v$.

We state the coefficient assumptions using the scalar argument $r$.
The heat conductivity satisfies
\begin{align}
 \kappa\in C^1((0,\infty)),\qquad
 \kappa(r)>0\quad(r>0),\qquad
 \liminf_{r\to\infty}\kappa(r)>0.
 \label{eq:kappa-law}
\end{align}
\needspace{5\baselineskip}
For the viscosity, we choose one of the following two cases.
\begin{enumerate}[label=\arabic*),leftmargin=2.4em]
\item Density-dependent viscosity
\begin{align}
 \mu\in C^1((0,\infty)),\qquad
 \inf_{r>0}\mu(r)>0.
 \label{eq:mu-volume}
\end{align}
\item Temperature-dependent viscosity
\begin{align}
 \mu\in C^1((0,\infty)),\qquad
 \mu(r)>0\quad(r>0),\qquad
 \sup_{r>0}\left|\frac{r\mu'(r)}{\mu(r)}\right|\le\varepsilon_*.
 \label{eq:mu-temperature}
\end{align}
\end{enumerate}
In \eqref{eq:nsp}, we take $\kappa=\kappa(\theta)$ and $\mu=\mu(v)$ or
$\mu=\mu(\theta)$ according to \eqref{eq:mu-volume} or \eqref{eq:mu-temperature}.

For a given constant $\bg\ge0$, there exists a sufficiently small constant $\delta_*>0$ such that the doping profile $b=b(x)$ satisfies
\begin{align}
 &b(x)\ge0\quad(x\in\RR),\qquad b-\bg\in L^2(\RR),\qquad b_x\in L^1(\RR),\notag\\
 &b\in\mathrm{AC}_{\mathrm{loc}}(\RR),\qquad \|b-\bg\|_{L^\infty(\RR)}\le\delta_*.
 \label{eq:background}
\end{align}
We consider the Cauchy problem for \eqref{eq:nsp} with the initial data and far-field conditions
\begin{align}\label{eq:cauchy}
 \begin{aligned}
 &(v,u,\theta)(0,x)=(v_0,u_0,\theta_0)(x),\\
 &\lim_{x\to\pm\infty}(v,u,\theta,\phi,\phi_x/v)(t,x)
    =(v_\pm,u_\pm,\theta_\pm,\phi_\pm,0),\qquad t\ge0,
 \end{aligned}
\end{align}
where $(v_\pm,u_\pm,\theta_\pm)$ are constant states with $v_\pm>0$, $u_\pm\in\RR$ and $\theta_\pm>0$.
The end states determine $\phi_\pm$ through \eqref{eq:neutral-state} below.

We study the asymptotic stability of a composite wave consisting of
a $1$-rarefaction wave, a viscous contact wave and a viscous $3$-shock
under large initial perturbations. We consider the strict Lax branch
on which the specific volume increases across the shock from left to right.
When $b$ varies with $x$, the
stationary solution corresponding to $b$ also enters the asymptotic
profile.

For large initial perturbations, the first difficulty is to obtain uniform
upper and positive lower bounds on the specific volume and temperature. Even
for a gas with constant heat conductivity, the basic energy estimate controls
$\theta_x/\theta$ and gives little information on $\theta_x$ where $\theta$ is
large. Li--Liang~\cite{LiLiang2016} tested the momentum and temperature
equations on the region where the temperature exceeds a fixed level. This gave
a space-time bound on $\theta_x$ and a uniform upper bound on $\theta$. When
the viscosity depends on temperature, the estimate of $(\log v)_x$ also
involves $\theta_t v_x-\theta_x u_x$. For power-law transport coefficients,
Dong--Guo~\cite{DongGuo2025} used two representations of the specific volume
to bound it from above and below for a sufficiently small viscosity exponent.

In the Navier--Stokes--Poisson system, the electric force enters the
representation of the specific volume. For a class of variable transport
coefficients, Tan--Yang--Zhao--Zou~\cite{TanYangZhaoZou2013} obtained global
solutions for large data away from vacuum. Their large-time estimates required
$\gamma$ close to one. For Boltzmann electrons,
Zhang--Zhao--Zhao~\cite{ZhangZhaoZhao2022a} used Kanel's method to bound the
specific volume in terms of the maximum temperature. They then controlled the
maximum temperature by auxiliary energy estimates. This removed the
restriction on $\gamma$ but required a sufficiently large coefficient in the
heat conductivity.

These growth conditions exclude constant transport coefficients.
For constant coefficients, Zhang--Zhao~\cite{ZhangZhaoNSP2026} obtained
uniform bounds and convergence to equilibrium for large $H^1$ perturbations
when $b\equiv0$ and the end states coincide. Their proof combines a new
representation of the specific volume with an identity for the electric
field. For Boltzmann electrons, they expressed a difference of two weighted
integrals of the squared electric field as a nonnegative integral involving
its fourth power. This sign is crucial to the uniform bounds on the
specific volume.

When $b$ varies with $x$, a constant state can no longer satisfy the Poisson
equation. For the three-dimensional barotropic system,
Tan--Wang--Wang~\cite{TanWangWang2015} measured the perturbation relative to a
nonconstant steady state. The derivatives of the steady density need not be
small and enter the energy estimates through commutators. Tan--Wang--Wang
first estimated the undifferentiated equations, where these commutators are
absent, and then used the resulting velocity dissipation to control them at
higher orders. Their argument allows large variations in $b$ but requires
small initial perturbations. For heat-conducting flows,
Xu--Zhang--Zhong~\cite{XuZhangZhong2022} allowed large oscillations and vacuum
under a small initial energy condition. In the high-pressure regime,
Yu~\cite{Yu2025} used elliptic estimates for the velocity to recover
dissipation of the gradient of the density perturbation about the steady state.

In Remark~1.6, Zhang--Zhao~\cite{ZhangZhaoNSP2026} pointed out that
their electric field identity fails for nonconstant $b$. They left open
the problem of obtaining uniform bounds on the specific volume for large
initial perturbations in one space dimension, even when the end states
coincide. The distinction between the size of the perturbation and the
variation of the doping profile is important here. Even if $b$ stays
uniformly close to $\bg$, its total variation may be arbitrarily large.

For distinct end states, the spatial derivative of a viscous contact wave
decays only as $(1+t)^{-1/2}$ in the uniform norm. A direct time integration
therefore fails to control its interaction with the perturbation. For a
heat-conducting gas, Huang--Wang~\cite{HuangWang2016} used a heat kernel
estimate to treat a contact wave and two rarefaction waves of comparable
strengths under large perturbations. With temperature-dependent transport
coefficients, Dong--Guo~\cite{DongGuo2023} used the smallness of $\gamma-1$ to
close the energy estimates. For power laws, Wang--Zhang~\cite{WangZhang2026}
estimated $(\log v)_x$ and $\theta_x$ together and obtained stability for
large $H^1$ perturbations and a small viscosity exponent. For a single contact
wave, Li--Liu~\cite{LiLiu2026} controlled the primitives of large integrable
perturbations to obtain the optimal decay rate.

With Boltzmann electrons, distinct end volumes also give distinct end
potentials. Duan--Liu~\cite{DuanLiu2015} expanded the electron density about
the rarefaction wave potential to recover dissipation from the Poisson
equation. Zhang--Zhao--Zhao~\cite{ZhangZhaoZhao2022b} used the small wave
strength to control the interaction with a large initial perturbation. For the
full two-fluid system, Wu--Xu--Zhang~\cite{WuXuZhang2025} obtained stability
of a weak rarefaction wave for $\gamma$ close to one.

For a contact wave, the energy estimate loses the favorable sign supplied,
in the undoped case, by the positive velocity gradient inside a rarefaction fan.
For the free boundary
problem, Liu--Yin--Zhu~\cite{LiuYinZhu2016} used the expansion of the electron
density to estimate the electric force near a viscous contact wave.
Ruan--Yin--Zhu~\cite{RuanYinZhu2017} divided the spatial domain to control the
additional electric terms when a rarefaction wave of arbitrary strength was
present. For the Cauchy problem, Zhao--Zhao~\cite{ZhaoZhao2026} combined
spatial decomposition with the temperature estimates of
Zhang--Zhao--Zhao~\cite{ZhangZhaoZhao2022a}. They allowed any positive
coefficient of the temperature-dependent term in the heat conductivity and
treated large $H^3$ perturbations of a weak contact wave and a rarefaction
wave.

Adding a shock to this pair requires an estimate of its displacement. For a
weak ion-acoustic shock, Duan--Liu--Zhang~\cite{DuanLiuZhang2020} used
antiderivatives of the perturbation under a zero-mass condition.
Zhao~\cite{Zhao2023} used the small shock strength to control large density
oscillations. For small perturbations with periodic tails,
Li--Mei--Yuan~\cite{LiMeiYuan2025} constructed a quadratic approximation to
account for the interaction of the shock with the periodic oscillations. Under
a zero-mass type condition, both the localized perturbation and the periodic
tails contribute to the limiting shift.

For general $H^1$ perturbations, the total excess mass need not exist. One
therefore needs a way to locate the shock without first computing its final
displacement. Leger--Vasseur~\cite{LegerVasseur2011} used relative entropy to
establish stability up to a shift for extremal inviscid shocks. For barotropic
flow with pressure and viscosity proportional to the same power of the
density, Kang--Vasseur~\cite{KangVasseur2021} proved contraction of a weighted
relative entropy up to a shift for large perturbations of weak shocks.
For small $H^1$ perturbations of a weak viscous shock,
Han--Kang--Lee~\cite{HanKangLee2026} derived the estimates directly in
the specific volume and velocity. For a weak isentropic shock,
Zhang--Zhao~\cite{ZhangZhaoShock2026} combined the shift with separate estimates on the good and bad time sets to allow large \(H^1\) perturbations.

For a shock interacting with a rarefaction wave,
Kang--Vasseur--Wang~\cite{KangVasseurWang2023} used a time-dependent shift in
the weighted relative entropy estimate. They subsequently included a viscous
contact wave for a heat-conducting gas~\cite{KangVasseurWang2025}. For the
isothermal Navier--Stokes--Poisson system,
Kang--Kwon--Shim~\cite{KangKwonShim2025} coupled the shift estimate with
elliptic estimates for the potential to remove the zero-mass condition for a
single shock. Shim~\cite{Shim2026} extended this analysis to a shock and a
rarefaction wave. For the full system, Bian--Shi--Xie~\cite{BianShiXie2026}
used the mass and Poisson equations to control the electric force in the
three-wave estimate.

For the Cauchy problem, Zhao--Zhao~\cite{ZhaoZhao2026} allowed large
perturbations of a contact wave and a rarefaction wave, whereas the
three-wave result of Bian--Shi--Xie~\cite{BianShiXie2026} required small
perturbations. In Remark~1.7, Zhang--Zhao~\cite{ZhangZhaoNSP2026} also
identified the stability of composite waves under large perturbations
for constant transport coefficients as an open problem.

Motivated by the large-data estimates of Zhang--Zhao~\cite{ZhangZhaoNSP2026}
and the stability analysis of nonconstant steady states by
Tan--Wang--Wang~\cite{TanWangWang2015}, we study \eqref{eq:nsp} under
\eqref{eq:background} for large $H^1$ perturbations of a smooth connection
between the far-field fluid states.
For equal end states, we obtain uniform upper and positive lower bounds
on both the specific volume and the temperature. For a given bound on
$\|b-\bg\|_{L^2}$, the smallness threshold for $\|b-\bg\|_{L^\infty}$
is independent of $\|b_x\|_{L^1}$.

When the end states are connected by a rarefaction wave, a contact
discontinuity and a strict Lax $3$-shock with increasing specific volume,
we allow an arbitrary bound $M_0$ in \eqref{eq:data}
and prescribe positive lower bounds on $v_0$ and $\theta_0$. For each fixed $b$ and sufficiently small total wave
strength, we not only establish the existence of a unique global strong
solution but also prove its uniform convergence to the composite wave
with the stationary correction induced by $b$. The three wave strengths
need not be comparable, and the perturbation need not have zero mass
or belong to $L^1(\RR)$. Only the shock and its potential undergo a
time-dependent shift, and the derivative of the shift tends to zero.

By \eqref{eq:background}, $b(x)\to\bg$ as $x\to\pm\infty$ even for nonconstant $b$.
Thus $\eqref{eq:nsp}_4$, \eqref{eq:cauchy} and the Boltzmann relation give
\begin{align}\label{eq:neutral-state}
 \frac1{v_\pm}=\bg+e^{q\phi_\pm/\tau}>\bg .
\end{align}

We use $\bg$ for the Riemann problem and the viscous shock, and $b(x)$ for
the stationary problem \eqref{eq:steady-r}.
We write the pressure and specific internal energy in the quasineutral Euler system as $P(v,\theta)$
and $C_v\theta+G_{\bg}(v)$, where
\begin{align}\label{eq:neutral}
 \begin{aligned}
 p^\phi(v)&=\tau\big[1/v-\bg+\bg\log(1/v-\bg)\big],\\
 P(v,\theta)&=p(v,\theta)+p^\phi(v),\\
 G_{\bg}(v)&=\tau(1-\bg v)\big[\log(1/v-\bg)-1\big].
 \end{aligned}
\end{align}
The Riemann problem for the end states in \eqref{eq:cauchy} consists of the system
\begin{align}\label{eq:riemann}
 \left\{
 \begin{aligned}
  &v_t-u_x=0,\\
  &u_t+\partial_x P=0,\\
  &\left(C_v\theta+G_{\bg}(v)+\frac{u^2}{2}\right)_t+(uP)_x=0,
 \end{aligned}
 \right.
\end{align}
with the initial data
\begin{align}\label{eq:riemann-data}
 (v,u,\theta)(0,x)&=
 \begin{cases}
  \leftstate,&x<0,\\
  \rightstate,&x>0 .
 \end{cases}
\end{align}
For smooth solutions, $\eqref{eq:riemann}_3$ reduces to $S_t=0$.
The characteristic speeds of \eqref{eq:riemann} are
\begin{align*}
 \lambda_1=-c(v,S),\qquad \lambda_2=0,\qquad \lambda_3=c(v,S),
\end{align*}
where
\begin{align*}
 c(v,S)=\sqrt{-\left.\frac{\partial P}{\partial v}\right|_S}
 =\frac1v\left(\gamma R\theta+\frac{\tau}{1-\bg v}\right)^{1/2}.
\end{align*}

We consider solutions of \eqref{eq:riemann}--\eqref{eq:riemann-data} consisting of a
$1$-rarefaction wave $R_1$, a contact discontinuity $CD_2$ and a strict Lax
$3$-shock $S_3$. We take $S_3$ on the branch $v_+>v^*$.
We assume that two intermediate states $\firstmiddle$ and $\secondmiddle$ satisfy
\begin{equation}\label{eq:wave-pattern}
 \leftstate\in R_1\firstmiddle,\qquad
 \firstmiddle\in CD_2\secondmiddle,\qquad
 \secondmiddle\in S_3\rightstate .
\end{equation}
By \eqref{eq:neutral-state} and \eqref{eq:neutral}, we have $1/v-\bg=e^{q\phi/\tau}>0$
at all four states in \eqref{eq:wave-pattern}.
Along $R_1$,
\[
 S(v_*,\theta_*)=S(v_-,\theta_-),\qquad
 u_*=u_-+\int_{v_-}^{v_*}c(w,S(v_-,\theta_-))\,dw .
\]
The eigenvalue $\lambda_1$ increases strictly along $R_1$ from
$\leftstate$ to $\firstmiddle$. Across $CD_2$,
\[
 u_*=u^*,\qquad P(v_*,\theta_*)=P(v^*,\theta^*)=:p^m .
\]
For the normalized undoped case $\tau=1$, $\bg=0$, see
Bian--Shi--Xie~\cite{BianShiXie2026} for the jump relations.
For general $\tau$ and $\bg$, integration of each conservation law in
\eqref{eq:riemann} across $x=\sigma t$ equates the flux jump to $\sigma$
times the jump of the conserved quantity. On this branch the
Rankine--Hugoniot relations and the strict Lax inequalities
(see~\cite{KangVasseurWang2025}) read
\begin{align}\label{eq:rh}
 \begin{gathered}
 \sigma[v]=-[u],\qquad \sigma[u]=[P],\qquad
 \sigma\left[C_v\theta+G_{\bg}(v)+\frac{u^2}{2}\right]=[uP],\\
 \lambda_3(v_+,\theta_+)<\sigma<\lambda_3(v^*,\theta^*),
 \end{gathered}
\end{align}
where $[f]=f\rightstate-f\secondmiddle$.
We denote the strengths of the three waves and their sum by
\begin{equation}\label{eq:strengths}
 \delta_R=|v_*-v_-|,\quad \delta_C=|v^*-v_*|,\quad
 \delta_S=v_+-v^*,\qquad \delta=\delta_R+\delta_C+\delta_S .
\end{equation}

For $t>0$, the $1$-rarefaction wave $\fan$ connecting $\leftstate$
and $\firstmiddle$ is given by
\begin{equation}\label{eq:fan}
\begin{aligned}
 \lambda_1(v^r,\theta^r)&=
 \begin{cases}
 \lambda_1(v_-,\theta_-),&x/t\le\lambda_1(v_-,\theta_-),\\
 x/t,&\lambda_1(v_-,\theta_-)<x/t<\lambda_1(v_*,\theta_*),\\
 \lambda_1(v_*,\theta_*),&x/t\ge\lambda_1(v_*,\theta_*),
 \end{cases}\\
 S(v^r,\theta^r)&=S(v_-,\theta_-),\qquad
 u^r=u_-+\int_{v_-}^{v^r}c(w,S(v_-,\theta_-))\,dw .
\end{aligned}
\end{equation}
Inside the fan, wherever $P_{vv}\ne0$ at fixed entropy,
$\partial_v\lambda_1=P_{vv}/(2c)$ and \eqref{eq:fan} gives
$u_x^r=cv_x^r=2c^2/(tP_{vv})$. For $\bg=0$ this is positive by
\eqref{eq:selection-curvature}.
At $t=0$, we have
\begin{align*}
 \fan(0,x)&=
 \begin{cases}
  \leftstate,&x<0,\\
  \firstmiddle,&x\ge0 .
 \end{cases}
\end{align*}

The viscous contact wave $\contact(\xi)$, with $\xi=x/\sqrt{1+t}$, connects
$\firstmiddle$ to $\secondmiddle$. Given the temperature profile $\theta^C$
from Lemma~\ref{lem:fan-contact}\,\ref{lem:thermal-profile}, we determine $v^C$ and $u^C$ by
\begin{align}\label{eq:contact-intro}
 P(v^C(\xi),\theta^C(\xi))=p^m,\qquad u^C(\xi)=u_*=u^* .
\end{align}

Let $(v^S,u^S,\theta^S,\phi^S)(x-\sigma t)$ be the viscous $3$-shock
of \eqref{eq:nsp} with $b\equiv\bg$, normalized by
\begin{equation}\label{eq:shock-intro}
 \begin{aligned}
  &(v^S,u^S,\theta^S,\phi^S)(-\infty)
    =(v^*,u^*,\theta^*,\tfrac{\tau}{q}\log(1/v^*-\bg)),\\
  &(v^S,u^S,\theta^S,\phi^S)(+\infty)
    =(v_+,u_+,\theta_+,\phi_+),\qquad
    v^S(0)=\frac{v^*+v_+}{2}.
 \end{aligned}
\end{equation}
For sufficiently weak shocks, existence and uniqueness follow from
Lemma~\ref{thm:profile}\,\ref{itm:profile-unique}.

To account for $b(x)-\bg$, we use the stationary solution of
Lemma~\ref{thm:layer}\,\ref{itm:stationary} with common end state $\central$.
We denote its specific volume and potential by $V_s$ and $\phi_s$, respectively.

For $t\ge0$ and $s\in\RR$, we define the composite wave
$(\bar v,\bar u,\bar\theta,\bar\phi)(t,x;s)$ by
\begin{align}\label{eq:macro}
\begin{aligned}
 \bar v&=v^r+v^C+v^S-v_*-v^*+\big(V_s(x)-v^C(0)\big),\\
 \bar u&=u^r+u^C+u^S-u_*-u^*,\\
 \bar\theta&=\theta^r+\theta^C+\theta^S-\theta_*-\theta^*,\\
 \bar\phi&=\phi^r+\phi^C+\phi^S-\tfrac{\tau}{q}\log(1/v_*-\bg)
            -\tfrac{\tau}{q}\log(1/v^*-\bg)+\big(\phi_s(x)-\phi^C(0)\big),
\end{aligned}
\end{align}
where $\phi^r=\tfrac{\tau}{q}\log(1/v^r-\bg)$ and $\phi^C=\tfrac{\tau}{q}\log(1/v^C-\bg)$.
We evaluate the rarefaction wave, the contact wave and the shock at
$(t,x)$, $x/\sqrt{1+t}$ and $x-\sigma t-s$, respectively.

We set $q=\tau=\varepsilon=1$ but retain these symbols in the formulas.
Lemma~\ref{lem:macro-units} restores the general case.

We now state our main result.

\begin{theorem}\label{thm:main}
We fix $M_0,V_0>0$ and the state $\central$ at the center of the viscous contact wave.
For $b\equiv0$, we may fix $\leftstate$ instead.
We assume \eqref{eq:kappa-law} and either \eqref{eq:mu-volume} or \eqref{eq:mu-temperature}.
Under \eqref{eq:mu-temperature}, we fix $\mu(\theta_-)>0$.
We fix $\bg\ge0$ such that \eqref{eq:neutral} is defined at the prescribed state.
For any given positive upper bound on $\|b-\bg\|_{L^2}$, we can choose
$\delta_*>0$ in \eqref{eq:background} independently of $\|b_x\|_{L^1}$
and uniformly for all sufficiently small $\bg\ge0$.
For each fixed $b$ satisfying \eqref{eq:background} and the prescribed bound,
there exists $\delta_0>0$ such that the following holds.
Under \eqref{eq:mu-temperature}, we choose $\varepsilon_*>0$ before $\delta_0$,
both uniformly in $\mu$.
Suppose that the end states satisfy \eqref{eq:wave-pattern} with
\begin{align*}
 \delta_R,\delta_C,\delta_S>0,\qquad \delta_R+\delta_C+\delta_S\le\delta_0 ,
\end{align*}
and that the initial data $\initialfluid$ satisfy
\begin{align}\label{eq:data}
 \begin{aligned}
  &\inf_{x\in\RR}v_0(x)\ge V_0,\qquad \inf_{x\in\RR}\theta_0(x)\ge V_0,\\
  &\sum_{\pm}\|(v_0-v_\pm,u_0-u_\pm,\theta_0-\theta_\pm)\|_{L^2(\RR_\pm)}
   +\|(v_{0x},u_{0x},\theta_{0x})\|_{L^2(\RR)}\le M_0 ,
 \end{aligned}
\end{align}
where $\RR_\pm=\{x\in\RR:\pm x>0\}$.
Then the Cauchy problem \eqref{eq:nsp}, \eqref{eq:cauchy} admits a unique global
strong solution $(v,u,\theta,\phi)$. For every $T>0$, this solution satisfies
\begin{align}\label{eq:strong}
 \begin{aligned}
  &(v-v_\pm,u-u_\pm,\theta-\theta_\pm,\phi-\phi_\pm)
      \in C([0,T];L^2(\RR_\pm)),\\
  &(v_x,u_x,\theta_x)\in C([0,T];L^2(\RR)),\qquad
       \phi_x\in C([0,T];H^1(\RR)),\\
  &(u_x,\theta_x)\in L^2(0,T;H^1(\RR)),\qquad
       (u_t,\theta_t)\in L^2(0,T;L^2(\RR)),\\
  &v_t\in C([0,T];L^2(\RR))\cap L^2(0,T;H^1(\RR)).
 \end{aligned}
\end{align}
Moreover, there exists a constant $C>1$ independent of $t$ such that
\begin{align}\label{eq:positive-bounds}
 C^{-1}\le v(t,x),\,\theta(t,x)\le C,\qquad (t,x)\in[0,\infty)\times\RR .
\end{align}
The end states, $b$, the physical constants and the transport coefficients uniquely
determine the profiles in \eqref{eq:macro}. For each fixed wave pattern,
there exists a shift function $X\in C^1([0,\infty))$ with $X(0)=0$ such that
\begin{align}
 &\lim_{t\to\infty}\left\|(v,u,\theta,\phi)(t,\cdot)
 -(\bar v,\bar u,\bar\theta,\bar\phi)(t,\cdot;X(t))\right\|_{L^\infty(\RR)}
 =0,\label{eq:whole-line}\\
 &\lim_{t\to\infty}|\dot X(t)|=0.\label{eq:shift-speed}
\end{align}
\end{theorem}

\begin{remark}
For equal end states and $b$ satisfying \eqref{eq:background}, we obtain
uniform upper and positive lower bounds on the specific volume under
large $H^1$ perturbations. This resolves the problem raised by Zhang and
Zhao~\cite{ZhangZhaoNSP2026} in Remark~1.6 for this class of doping profiles.
Theorem~\ref{thm:main} also answers the question posed in Remark~1.7 of
the same paper for constant transport coefficients. We prove the asymptotic
stability of the composite wave \eqref{eq:macro} consisting of a
$1$-rarefaction wave, a viscous contact wave and a viscous $3$-shock.
By \eqref{eq:data} and \eqref{eq:step-control}, the initial fluid data
differ from the smooth connection $\splice$ of the far-field states
by an $H^1(\RR)$ function whose norm need not be small.
At $t=0$ the rarefaction wave has a jump in the specific volume.
The comparison with the shifted composite wave in \eqref{eq:whole-line}
is in $L^\infty(\RR)$ as $t\to\infty$.
\end{remark}

\begin{remark}
The smallness condition in \eqref{eq:background} is motivated
by the work of Tan, Wang and Wang~\cite{TanWangWang2015}.
To obtain decay rates toward nonconstant steady states in three dimensions,
they assumed in Theorem~1.3 that
$\|\nabla b\|_{H^k(\RR^3)}+\|b-\bg\|_{L^r(\RR^3)}$ is sufficiently small
for $k\ge4$ and $1<r<3/2$.
The one-dimensional analogue of this assumption implies the smallness of
$\|b-\bg\|_{L^\infty(\RR)}$ in \eqref{eq:background} by the
Gagliardo--Nirenberg inequality
\begin{align*}
 \|b-\bg\|_{L^\infty(\RR)}
 &\le C\|b-\bg\|_{L^r(\RR)}^{\frac{r}{r+2}}
       \|b_x\|_{L^2(\RR)}^{\frac{2}{r+2}} .
\end{align*}
That analogue also forces $\|b-\bg\|_{L^2}$ to be small, since
$\|b-\bg\|_{L^2}^2\le\|b-\bg\|_{L^\infty}^{2-r}\|b-\bg\|_{L^r}^r$.
Under \eqref{eq:background}, both $\|b-\bg\|_{L^2}$ and $\|b_x\|_{L^1}$
may be arbitrarily large. Indeed, take $0\le h\le1$ smooth with compact
support, equal to one on $[-1,1]$, and set
$b-\bg=\epsilon h(x/L)(1+\sin x)$. For $L\ge 2\pi$ the two norms are
comparable to $\epsilon\sqrt L$ and $\epsilon L$, respectively,
whereas $\|b-\bg\|_{L^\infty}\le2\epsilon$.
Given a large bound $B$, take $L=(B/(2\epsilon\|h\|_{L^2}))^2$.
Then $\|b-\bg\|_{L^2}\le B$ and is comparable to $B$, and we can make
$\epsilon$ as small as required for this $B$.
For a fixed positive upper bound on $\|b-\bg\|_{L^2}$, we can choose $\delta_*>0$
uniformly for all sufficiently small $\bg\ge0$.
For example, $b(x)=\bg\min\{1,(|x|-1)_+\}$ vanishes on $[-1,1]$ and satisfies
$\amp=\bg$ and $\|b-\bg\|_{L^2}\le2\bg$.
For $\bg=0$, \eqref{eq:background} includes $b\equiv0$ and nonnegative
$b\in C_c^\infty(\RR)$ of sufficiently small amplitude.
\end{remark}

\begin{remark}
The smallness of $\amp$ in \eqref{eq:background} cannot in general be dropped.
For every sufficiently large finite $\gamma$, we may take $\mu=\kappa=1$
on positive arguments and choose a nonconstant $b\ge1/8$ with
$b-1/2\in C_c^\infty(\RR)$. For this fixed $b$, there are initial data
satisfying \eqref{eq:data} with all three waves nonzero and arbitrarily weak
such that the unique global positive strong solution fails to satisfy
\eqref{eq:whole-line} even if we choose the shock shift independently at each time
(Proposition~\ref{prop:ap-positive}). Appendix~\ref{app:amplitude} also gives
counterexamples for two viscosity laws when $\bg=0$ and
$0\le b\in C_c^\infty(\RR)$ without the smallness assumption on $\|b\|_{L^\infty}$.
\end{remark}

\begin{remark}\label{rem:shift}
In \eqref{eq:macro}, $X(t)$ shifts only the viscous $3$-shock and its potential.
By \eqref{eq:shift-speed}, the shift function $X(t)$ grows at most
sublinearly as $t\to\infty$, i.e.,
\begin{align*}
 \lim_{t\to\infty}\frac{X(t)}{t}=0 .
\end{align*}
Thus the shifted shock has the same asymptotic speed $\sigma$.
\end{remark}

We now make some comments on the analysis of this paper. The main difficulty
is to obtain upper and positive lower bounds on the specific volume and the
absolute temperature uniformly in time. Even for arbitrarily weak waves,
the $H^1(\RR)$ norm of $\initialfluid-\splice$ need not be small.
For a nonconstant doping profile,
a constant state cannot satisfy the Poisson equation even when the far-field
states coincide. We therefore first estimate large perturbations of the
corresponding stationary solution.

For equal far-field states, the basic energy estimate contains the product of
$b_x$ and the perturbations of the electric potential and velocity
(see \eqref{eq:equal-balance}). This term has no definite sign. Although
$\amp$ is small, $\|b_x\|_{L^1}$ may be arbitrarily large. Even after
integration by parts, a direct estimate gives a bound proportional to $t\amp$
(see \eqref{eq:equal-work-rate}). Reducing the amplitude alone cannot remove
this growth.

To improve the energy estimate, we first need pointwise bounds on $v$ and
$\theta$. We temporarily assume a bound on the energy and the time integral
of the dissipation. This bounds $\theta$ from above and away from zero except
on a set of times of bounded measure (see \eqref{eq:good-times}). When $v$ is
small, the pressure $R\theta/v$ is large outside this set and prevents $v$
from approaching zero. To bound $v$ from above, we integrate the momentum
equation in time and compare the result at $x$ with its values at $x-h$ and
$x+h$. The Poisson equation bounds the contribution of the electric field
from above by a constant times $h^2$ per unit time
(see \eqref{eq:equal-flux-pair}). Averaging over small distances, we obtain a
negative term from the pressure at the neighboring points which dominates
this error (see \eqref{eq:equal-volume}). We then divide the time interval
into a bounded number of intervals with small total dissipation. On each such
interval the negative term offsets the growth of the pressure integral at $x$
when $v$ is large.

With these bounds on $v$, we estimate the temperature at any time by starting
at a preceding time when both bounds on the temperature hold. The time
elapsed is uniformly bounded. We thus obtain a positive lower bound for
$\theta$ by comparison (see \eqref{eq:temperature-comparison}). For the upper
bound, the difficulty lies in estimating the term $\mu u_x^2/v-pu_x$. On each
unit time interval, our estimates of $u_x$ bound the time integral of the
$L^\infty$ norm of this term by a constant times the maximum temperature
raised to the power $7/8$. We can therefore absorb this term
(see \eqref{eq:temp-uniform}).

For $\mu=\mu(v)$, the mass equation allows us to write $\mu u_x/v$ as the
time derivative of a function of $v$. For $\mu=\mu(\theta)$, differentiating
$\mu(\theta)\log v$ in time introduces an additional term involving
$\theta_t$. We use $\mu(\theta_-)\log v$ instead and first assume that
$(\mu(\theta)-\mu(\theta_-))u_x/v$ is small in $L^2$ in time with values in
$H^1(\RR)$ on intervals of length at most one
(see \eqref{eq:viscosity-trial}). The bounds on $v$ and $\theta$ and the
estimates of $v_x$, $\theta_x$, $u_x$ and $u_{xx}$ improve this bound for
sufficiently small $\varepsilon_*$, independently of the final time.

We now return to the term involving $b_x$. For nonconstant $b$, we use the
direct estimate only up to $t=\amp^{-1/2}$. Its contribution up to this time
tends to zero with $\amp$. For later times, we argue by contradiction. If the
solution fails to stay close to the stationary solution, we translate it in
space and time about points where the difference stays away from zero. We let
$\amp$ tend to zero and, for $\mu=\mu(\theta)$, also let $\varepsilon_*$ tend
to zero. Each limit solves the problem with constant doping for all negative
times. The energy and dissipation bounds force this limit to be the constant
state, a contradiction (see \eqref{eq:equal-global-small}). Near the
stationary solution, we obtain $L^2$ estimates in time for the velocity
difference and the variation in pressure, uniformly in $x$. We use these
estimates after integrating by parts to replace $b_x$ by $b-\bg$. The
resulting estimate is independent of the length of the interval
(see \eqref{eq:equal-work-bound}). We can thus improve the assumed energy
bound without imposing any smallness on $\|b_x\|_{L^1}$.

For distinct far-field states, the initial perturbation about either state
fails to belong to $L^2(\RR)$. We construct two auxiliary solutions with
equal far-field states by modifying the data far to the right in one case and
far to the left in the other (see \eqref{eq:entry-initial-pair}). We compare
them with the original solution on the left and right half-lines,
respectively. Changing the data at a distance proportional to $1/\delta$
increases the initial $L^2$ bound by at most $C\sqrt\delta$. At the same
time, we choose weights which decrease exponentially on the half-line where
we change the data. The resulting small initial errors offset the growth in
Gronwall's inequality up to $t=2/\delta$ (see \eqref{eq:entry-halves}). For
fixed $b$, we again translate the solutions and identify each limit with the
corresponding stationary solution. Thus the perturbation becomes uniformly
small on $[1/\delta,2/\delta]$ as $\delta\to0$ (see \eqref{eq:absolute}).

Two further difficulties arise in estimating the three waves. First, the
spatial derivative of the temperature in the viscous contact wave decays only
as $(1+t)^{-1/2}$. Even its square fails to be integrable in time if we first
take the supremum in space. In the region containing the contact wave, we
construct an approximate solution which satisfies the Poisson equation with
the given $b(x)$. We multiply the equation for the entropy by a function of
$x/\sqrt t$ and use the time derivative of this function to estimate the
perturbation where $|x|$ is of order $\sqrt t$. We then use the spatial
derivatives to extend the estimate to the whole region
(see \eqref{eq:joint-heat}). The term involving $b_x$ also occurs here. On
bounded intervals we show that, to leading order, the change in the electric
potential due to a change in pressure is proportional to the pressure
derivative of the stationary potential. The stationary equations then express
the spatial integral in the leading term as a difference of two boundary
values. Since these values have the same limit at both ends, this
contribution tends to zero as $\delta\to0$ for fixed $b$
(see \eqref{eq:joint-work-limit}).

Second, the initial perturbation need not belong to $L^1(\RR)$, so we cannot
prescribe the shock shift by integrating these data. Moreover, the shock may
be much weaker than the other two waves. We first solve a scalar equation on
each side of the contact wave. On the right, we choose the time at which we
introduce the viscous shock according to its strength and the difference
between the shock speed and the third eigenvalue at the left state of the
shock (see \eqref{eq:wave-times}). At that time we locate the shock so that
the $L^2$ error remains bounded independently of the estimates at later times
(see \eqref{eq:transfer-conclusion}). A weighted integral of the difference
in velocity then determines the correction to the shock speed
(see \eqref{eq:late-phase}).

When we add the three energy estimates, the boundary terms cancel up to small
errors. We can therefore bound the energy and the integral of the dissipation
independently of the final time (see \eqref{eq:regional-bound}). For fixed
$b$, we choose $\varepsilon_*$ first if $\mu=\mu(\theta)$. We fix the
energy bound up to the time when we introduce the shock and use the error
at that time to choose the bound for the second interval. We can then
take $\delta_0$ sufficiently small, independently of the ratios of the
wave strengths. A continuity argument on each interval improves the
assumed bounds (see \eqref{eq:continuation-energy}). The derivative estimates
and the positive lower bounds on $v$ and $\theta$ then allow us to extend the
local solution globally in time.

Finally, for each fixed wave pattern, the integral of the squared
perturbation over a unit time interval tends to zero in any fixed
neighborhood of the moving shock (see \eqref{eq:shock-average}). The bounds
on the space and time derivatives give uniform convergence in this
neighborhood and hence $\dot X(t)\to0$. On the whole line, we use the
dissipation on short time intervals and the Sobolev inequality to obtain
uniform convergence of the velocity and temperature to their respective
profiles (see \eqref{eq:limits-parabolic}).

The mass equation gives no direct dissipation for the specific volume.
Combining the mass and momentum equations, we use the term arising from the
pressure gradient to control $(\log v)_x$ and the electric field together. We
thus show that $(q\phi-R\theta\log v)_x$ approaches the corresponding
derivative of the shifted shock in $L^2(\RR)$ (see \eqref{eq:limit-I}). This
derivative vanishes for the stationary solution. The Sobolev inequality and
the Poisson equation then give the uniform convergence of $v$ and $\phi$
(see \eqref{eq:volume-potential}).

Throughout, $\|\cdot\|_{L^p}$ denotes the norm in $L^p(\RR)$
unless otherwise specified. We take vector norms componentwise.
We write $f\lesssim g$ if $f\le Cg$ for some constant $C>0$, and
$f\sim g$ if $f\lesssim g$ and $g\lesssim f$.

Section~\ref{sec:prelim} treats $\eqref{eq:nsp}_4$, local existence,
stationary solutions and the three waves.
In Section~\ref{sec:apriori} we derive lower-order estimates for equal
end states and for the three-wave pattern. In Section~\ref{sec:higher}
we combine these estimates with higher-order estimates to obtain
uniform \textit{a priori} bounds.
Section~\ref{sec:proof} completes the proof of Theorem~\ref{thm:main}
by establishing global existence and identifying the asymptotic
profiles of the fluid variables and the electrostatic potential.

\section{Preliminaries}\label{sec:prelim}

In this section, we first derive estimates for $\eqref{eq:nsp}_4$
and use them to establish local existence and a continuation criterion
for strong solutions. We then study stationary solutions and the three
waves in \eqref{eq:wave-pattern} and prove the uniqueness of the intermediate states.

We write $Z=(v,u,\theta)$ and $E=\phi_x/v$.
We use $[f]$ for the jump in \eqref{eq:rh}.

\begin{lemma}\phantomsection\label{thm:poisson}
\begin{enumerate}[label=\textup{(\roman*)},ref=(\roman*)]
\item\label{lem:layers-inverse} We assume that $d>0$, $j,k\in L^1+L^\infty$ and
$0<\eta\le l(x)\le\Lambda$, where $l$ is measurable. We define
\begin{align*}
 \mathcal G_s(x)=\frac{\exp(-\sqrt{s/d}\,|x|)}{2\sqrt{ds}},\qquad s>0.
\end{align*}
Then there exists a unique bounded distributional solution of
\begin{align}\label{eq:elliptic}
 -df''+lf=j-dk'.
\end{align}
Moreover, for some $C=C(d,\eta,\Lambda)>0$, we have
\begin{align*}
 |f|+|f'-k|\le C\mathcal G_\eta*(|j|+|k|).
\end{align*}
\item\label{itm:poisson-pair} We assume that $v$ is continuous and satisfies $v(\pm\infty)=v_\pm$,
$0<m\le v\le M$ and $1/v_\pm>\bg$. We also assume that $w\sim1$ satisfies
\begin{align*}
 w(\pm\infty)=1/v_\pm-\bg,\qquad
 \|w_x\|_{L^2}+\|v-(b+w)^{-1}\|_{L^2}<\infty .
\end{align*}
Then there exists a unique bounded pair $(\phi,E)$ satisfying
\begin{align}\label{eq:poisson-pair}
 \phi_x=vE,\qquad \frac{\varepsilon}{q}E_x=v(e^{q\phi/\tau}+b)-1,
 \qquad (\phi,E)(\pm\infty)=(\phi_\pm,0).
\end{align}
Moreover, we have
\begin{align*}
 \|\phi-\tfrac{\tau}{q}\log w\|_{H^1}+\|E\|_{H^1}\lesssim1 .
\end{align*}
\item\label{itm:poisson-inverse} We assume that $v$ satisfies the hypotheses of \textup{(ii)}, that $a\sim1$
and that $h_1,h_2\in L^1+L^\infty$. Then the system
\begin{align}\label{eq:poisson-response}
 f_x=vg+h_1,\qquad \frac{\varepsilon}{q}g_x=vaf+h_2
\end{align}
has a unique bounded solution satisfying
\begin{align*}
 |(f,g)|\lesssim e^{-c_0|\cdot|}*|(h_1,h_2)|
\end{align*}
for some $c_0>0$, with constants depending also on the bounds for $a$.
For two solutions in \textup{(ii)} with the same $b$ and common bounds, we have
\begin{align*}
 |(\phi_1-\phi_2,E_1-E_2)|&\lesssim e^{-c_0|\cdot|}*|v_1-v_2| .
\end{align*}
\item\label{itm:poisson-derivative} For fixed $b$, the derivative of
$(\phi,E)$ with respect to $v$ in the direction $d$ is given by
\eqref{eq:poisson-response} with
\begin{align*}
 a=\tfrac q\tau e^{q\phi/\tau},\qquad (h_1,h_2)=d(E,e^{q\phi/\tau}+b).
\end{align*}
Under the common bounds in \textup{(ii)} the remainder is
$O(\|d\|_{L^2}^2)$ in $H^1$. In particular, if
$v-v(0)\in C^1([0,T];L^2)$, then
$(\phi-\phi(0),E-E(0))\in C^1([0,T];H^1)$.
\item Under the assumptions of \textup{(ii)}, we fix $b$ and assume that
$\|(v_i)_x\|_{L^2}+\|b-\bg\|_{L^2}\le C$, $i=1,2$.
Then we have
\begin{align*}
 \|\phi_1-\phi_2\|_{H^2}&\lesssim\|v_1-v_2\|_{H^1},\\
 \|\phi_1-\phi_2\|_{L^\infty}+\|(\phi_1-\phi_2)_x\|_{H^1}
 +\|E_1-E_2\|_{H^1}&\lesssim\|v_1-v_2\|_{L^\infty}+\|(v_1-v_2)_x\|_{L^2}.
\end{align*}
The first inequality holds for $v_1-v_2\in H^1$.
\end{enumerate}
\end{lemma}

\begin{proof}
\textup{(i)} The kernel satisfies
\begin{align*}
\int_{\RR}\mathcal G_s\,dx&=1/s,\qquad
 |\mathcal G_s'|\le\sqrt{s/d}\,\mathcal G_s,\\
 \mathcal G_s'(0+)-\mathcal G_s'(0-)&=-1/d,\qquad
 d\mathcal G_s''(x)=s\mathcal G_s(x)\quad(x\ne0),
\end{align*}
and the homogeneous equation has only the trivial bounded solution, as the following calculation shows
\begin{align*}
-dh''+\Lambda h=0,\quad h=C_1e^{\sqrt{\Lambda/d}\,x}+C_2e^{-\sqrt{\Lambda/d}\,x}
 \in L^\infty\quad\Rightarrow\quad C_1=C_2=0,
\end{align*}
so we can rewrite \eqref{eq:elliptic} in the equivalent form
\begin{align}\label{eq:green-iteration}
f=\mathcal G_\Lambda*((\Lambda-l)f+j)-d\mathcal G_\Lambda'*k .
\end{align}
We define the fixed point map by $T f=\mathcal G_\Lambda*((\Lambda-l)f+j)-d\mathcal G_\Lambda'*k$.
The bounds on the kernel and the coefficient give
\begin{align*}
\|T(0)\|_{L^\infty}&<\infty,\qquad
 \|Tf-Tg\|_{L^\infty}\le(1-\eta/\Lambda)\|f-g\|_{L^\infty}.
\end{align*}
Thus $T$ has a unique fixed point $f\in L^\infty$. The kernels satisfy the identity
\begin{align*}
\mathcal G_\eta=\mathcal G_\Lambda+
    (\Lambda-\eta)\mathcal G_\Lambda*\mathcal G_\eta,
\end{align*}
which gives by induction, for $C\ge\max(1,\sqrt{d\Lambda})$ and $n\ge1$,
\begin{align*}
|T^n(0)|&\le C\mathcal G_\eta*(|j|+|k|),\qquad
 T^n(0)\to f\quad\text{in }L^\infty.
\end{align*}
Differentiating \eqref{eq:green-iteration}, we obtain
\begin{align*}
f'-k&=\mathcal G_\Lambda'*((\Lambda-l)f+j)-\Lambda\mathcal G_\Lambda*k,\\
 |f'-k|&\lesssim\mathcal G_\Lambda*(|j|+|k|+(\Lambda-\eta)|f|)
 \lesssim\mathcal G_\eta*(|j|+|k|).
\end{align*}

\textup{(ii)} We introduce the coordinate $y=\int_0^x v(s)\,ds$. In this coordinate, \eqref{eq:poisson-pair} gives
\begin{align}\label{eq:electric-y}
m\le y_x=v\le M,\qquad E=\phi_y,\qquad
 -\frac{\varepsilon}{q}\phi_{yy}+e^{q\phi/\tau}=\frac1v-b .
\end{align}
We choose bounds $0<w_0\le w\le w_1$ and set $\nu=w_0/4$ and $\omega=(\nu-1/v+b)_+$.
On the set where the positive part is nonzero, we have
\begin{align*}
v-\frac1{b+w}>\frac{w-\nu}{(b+\nu)(b+w)}\ge c_1>0
 \quad\text{on }\{\omega>0\},
\end{align*}
which yields
\begin{align*}
\|\omega\|_{L^1(dy)}=\int_{\RR}\omega\,dy
 =\int_{\RR}[(b+\nu)v-1]_+\,dx
 \lesssim\|v-(b+w)^{-1}\|_{L^2}^2 .
\end{align*}
We set $l_0=1+\|\omega\|_{L^1(dy)}/\nu$, $J(y)=(l_0-|y|)_+^2/(4l_0)$ and
\begin{align*}
\phi^+=\tfrac{\tau}{q}\log(1/m),\qquad
 \phi^-=\tfrac{\tau}{q}\log(\nu/2)-\frac{q}{\varepsilon}J*\omega .
\end{align*}
Differentiating the convolution and using these definitions, we obtain
\begin{align*}
(J*\omega)_{yy}&=\frac1{2l_0}\int_{y-l_0}^{y+l_0}\omega(s)\,ds-\omega(y),\\
 \tfrac{\tau}{q}\log(\nu/2)-\frac{q l_0\|\omega\|_{L^1(dy)}}{4\varepsilon}
 &\le\phi^-\le\tfrac{\tau}{q}\log(\nu/2)\le\phi^+,\\
 -\frac{\varepsilon}{q}\phi^-_{yy}+e^{q\phi^-/\tau}
 &\le\frac{\|\omega\|_{L^1(dy)}}{2l_0}-\omega+\nu/2\le\frac1v-b\le e^{q\phi^+/\tau}.
\end{align*}
We set $d=\varepsilon/q$ and choose bounds $0<\eta\le(q/\tau)e^{qz/\tau}\le\Lambda$ for $z\in[\inf\phi^-,\phi^+]$. We then define
\begin{align*}
T\psi=\mathcal G_\Lambda*(\Lambda\psi-e^{q\psi/\tau}+1/v-b).
\end{align*}
For $\phi^-\le\psi_1,\psi_2\le\phi^+$, these bounds imply
\begin{align*}
\phi^-&\le T\phi^-\le T\psi_i\le T\phi^+\le\phi^+\quad(i=1,2),\\
 \|T\psi_1-T\psi_2\|_{L^\infty}&\le(1-\eta/\Lambda)\|\psi_1-\psi_2\|_{L^\infty}.
\end{align*}
Thus $T$ has a unique fixed point $\phi$. For the iterates $\psi=T^n\phi^+$, $n\ge0$, we obtain
\begin{align*}
(T\psi)(\pm\infty)&=\psi(\pm\infty)+
 \frac{1/v_\pm-\bg-e^{q\psi(\pm\infty)/\tau}}{\Lambda},\\
 T^n\phi^+&\to\phi\quad\text{in }L^\infty,\qquad
 e^{q\phi(\pm\infty)/\tau}=1/v_\pm-\bg,\qquad E(\pm\infty)=0 .
\end{align*}
The identity $\int_{\RR}\mathcal G_\Lambda'=0$ gives the last equality.
If $\phi_1,\phi_2\in L^\infty$ both satisfy \eqref{eq:electric-y}, we subtract their equations to obtain
\begin{align*}
-\frac{\varepsilon}{q}(\phi_1-\phi_2)_{yy}
 +(\phi_1-\phi_2)\int_0^1\tfrac q\tau e^{q(\phi_2+t(\phi_1-\phi_2))/\tau}\,dt=0 .
\end{align*}
It follows from \textup{(i)} that $\phi_1=\phi_2$.

The assumptions on the data give
\begin{align*}
\|(\tfrac{\tau}{q}\log w)_y\|_{L^2(dy)}+\|w-1/v+b\|_{L^2(dy)}\lesssim1,
 \qquad
 w-1/v+b=\frac{b+w}{v}\big(v-(b+w)^{-1}\big).
\end{align*}
Multiplying \eqref{eq:electric-y} by $\phi-\tfrac{\tau}{q}\log w$ and integrating by parts, we obtain
\begin{align*}
&\frac{\varepsilon}{q}\int_{-j}^j E^2\,dy
 +\int_{-j}^j(\phi-\tfrac{\tau}{q}\log w)(e^{q\phi/\tau}-w)\,dy\\
 &\quad=\frac{\varepsilon}{q}\big[(\phi-\tfrac{\tau}{q}\log w)E\big]_{-j}^{j}
 +\int_{-j}^j\left(\frac{\varepsilon}{q}(\tfrac{\tau}{q}\log w)_y E+(1/v-b-w)(\phi-\tfrac{\tau}{q}\log w)\right)dy .
\end{align*}
Since $(\phi-\tfrac{\tau}{q}\log w)(e^{q\phi/\tau}-w)\gtrsim|\phi-\tfrac{\tau}{q}\log w|^2$,
we use Young's inequality and \eqref{eq:electric-y} to obtain, as $j\to\infty$,
\begin{align*}
\|E\|_{L^2}+\|\phi-\tfrac{\tau}{q}\log w\|_{L^2}
 &\lesssim\|(\tfrac{\tau}{q}\log w)_y\|_{L^2(dy)}+\|w-1/v+b\|_{L^2(dy)}\lesssim1,\\
 \|E_x\|_{L^2}+\|(\phi-\tfrac{\tau}{q}\log w)_x\|_{L^2}
 &\lesssim\|\phi-\tfrac{\tau}{q}\log w\|_{L^2}+\|w-1/v+b\|_{L^2}+\|E\|_{L^2}+\|w_x\|_{L^2}.
\end{align*}
The constant depends only on the bounds for $v,w$ and their reciprocals,
$\|w_x\|_{L^2}$, $\|v-(b+w)^{-1}\|_{L^2}$, $\|b\|_{L^\infty}$
and the physical parameters.

\textup{(iii)} In the same coordinate, we rewrite \eqref{eq:poisson-response} as
\begin{align*}
-\frac{\varepsilon}{q} f_{yy}+af
 =-\frac{h_2}{v}-\frac{\varepsilon}{q}\left(\frac{h_1}{v}\right)_y,
 \qquad g=f_y-\frac{h_1}{v} .
\end{align*}
Using \textup{(i)}, $dy=v\,dx$ and $|y(x)-y(s)|\ge m|x-s|$, we obtain
\begin{align*}
|(f,g)(x)|\lesssim\int_{\RR}e^{-c_0|x-s|}|(h_1,h_2)(s)|\,ds .
\end{align*}
Combining this estimate with \eqref{eq:poisson-response}, we obtain
\begin{align}\label{eq:layers-linear}
 \|(f,g)\|_{H^1}\lesssim\|(h_1,h_2)\|_{L^2} .
\end{align}
By \eqref{eq:poisson-pair}, $(\phi_1-\phi_2,E_1-E_2)$ satisfies
\eqref{eq:poisson-response} with
\begin{align}\label{eq:layers-secant}
 \begin{aligned}
 v&=v_1,\qquad a=\int_0^1\tfrac q\tau e^{q(\phi_2+t(\phi_1-\phi_2))/\tau}\,dt,\\
 (h_1,h_2)&=(v_1-v_2)(E_2,e^{q\phi_2/\tau}+b) .
 \end{aligned}
\end{align}
We use $a\sim1$ and the one-dimensional Sobolev inequality
\begin{align}\label{eq:layers-line}
 \|j\|_{L^\infty}^2\le 2\|j\|_{L^2}\|j_x\|_{L^2}\qquad(j\in H^1),
\end{align}
which together give $\|E_2\|_{L^\infty}\lesssim1$ and
$|(h_1,h_2)|\lesssim|v_1-v_2|$.

\textup{(iv)} The estimates \eqref{eq:layers-linear}--\eqref{eq:layers-line} imply
\begin{align*}
\|(\phi_1-\phi_2,E_1-E_2)\|_{H^1}\lesssim\|v_1-v_2\|_{L^2}.
\end{align*}
We denote by $(f_1,g_1)$ the solution of \eqref{eq:poisson-response} with
$v=v_2$, $a=\tfrac q\tau e^{q\phi_2/\tau}$ and $(h_1,h_2)=(v_1-v_2)(E_2,e^{q\phi_2/\tau}+b)$.
Taylor's formula and \eqref{eq:layers-linear} yield
\begin{align*}
&\|(\phi_1-\phi_2-f_1,E_1-E_2-g_1)\|_{H^1}\\
&\quad\lesssim\|(v_1-v_2)(E_1-E_2)\|_{L^2}
 +\|(v_1-v_2)(e^{q\phi_1/\tau}-e^{q\phi_2/\tau})\|_{L^2}\\
&\qquad+\|v_2(e^{q\phi_1/\tau}-e^{q\phi_2/\tau}-\tfrac q\tau e^{q\phi_2/\tau}(\phi_1-\phi_2))\|_{L^2}\\
&\quad\lesssim\|v_1-v_2\|_{L^2}\|(\phi_1-\phi_2,E_1-E_2)\|_{L^\infty}
 +\|\phi_1-\phi_2\|_{L^\infty}\|\phi_1-\phi_2\|_{L^2}
 \lesssim\|v_1-v_2\|_{L^2}^2 .
\end{align*}
Taking $v_1=v(t+h)$, $v_2=v(t)$ and letting $h\to0$, we obtain
\begin{align*}
(\phi_t,E_t)(t)&=\lim_{h\to0}(f_1,g_1)/h\quad\text{in }H^1,\\
 (\phi_t)_x&=v E_t+v_tE,\qquad
 \frac{\varepsilon}{q}(E_t)_x=\tfrac{qv}{\tau}e^{q\phi/\tau}\phi_t+v_t(e^{q\phi/\tau}+b).
\end{align*}
Similarly, \eqref{eq:layers-linear} and \eqref{eq:layers-line} give
\begin{align*}
&\|(\phi_t,E_t)(t)-(\phi_t,E_t)(s)\|_{H^1}\\
 &\quad\lesssim\|v_t(t)-v_t(s)\|_{L^2}
 +\sup_{0\le r\le T}\|v_t(r)\|_{L^2}\|v(t)-v(s)\|_{L^2}\to0\quad(s\to t).
\end{align*}

\textup{(v)} We set
\begin{align*}
f_0=-\frac{(v_1-v_2)(e^{q\phi_2/\tau}+\bg)}{v_1 a} .
\end{align*}
By \eqref{eq:layers-secant} and \textup{(iii)}, we obtain
\begin{align*}
\|(\phi_1-\phi_2,E_1-E_2)\|_{L^\infty}&\lesssim\|v_1-v_2\|_{L^\infty},\qquad
 |a_x|\lesssim|(\phi_1)_x|+|(\phi_2)_x|,\\
 \|(f_0)_x\|_{L^2}&\lesssim\|(v_1-v_2)_x\|_{L^2}+\|v_1-v_2\|_{L^\infty},\\
 (\phi_1-\phi_2-f_0)_x&=v_1(E_1-E_2)+(v_1-v_2)E_2-(f_0)_x,\\
 \frac{\varepsilon}{q}(E_1-E_2)_x&=v_1a(\phi_1-\phi_2-f_0)+(v_1-v_2)(b-\bg) .
\end{align*}
Applying \eqref{eq:layers-linear}, we obtain
\begin{align*}
&\|(\phi_1-\phi_2)_x\|_{L^2}+\|E_1-E_2\|_{H^1}\\
&\quad\lesssim\|(v_1-v_2)E_2\|_{L^2}+\|(f_0)_x\|_{L^2}+\|(v_1-v_2)(b-\bg)\|_{L^2}\\
&\quad\lesssim\|v_1-v_2\|_{L^\infty}+\|(v_1-v_2)_x\|_{L^2},\\
&\|(\phi_1-\phi_2)_{xx}\|_{L^2}\\
&\quad\le\|(v_1)_x(E_1-E_2)\|_{L^2}+\|v_1(E_1-E_2)_x\|_{L^2}
 +\|(v_1-v_2)_xE_2\|_{L^2}+\|(v_1-v_2)(E_2)_x\|_{L^2}\\
&\quad\lesssim\|v_1-v_2\|_{L^\infty}+\|(v_1-v_2)_x\|_{L^2}.
\end{align*}
For $v_1-v_2\in H^1$, \eqref{eq:layers-linear} and
\eqref{eq:layers-secant} give
$\|\phi_1-\phi_2\|_{L^2}\lesssim\|v_1-v_2\|_{L^2}$.
We combine this bound with \eqref{eq:layers-line} and the preceding estimates
to obtain the first inequality.
\end{proof}

On $[0,T]$, a strong solution satisfies \eqref{eq:cauchy} and \eqref{eq:strong}
and solves \eqref{eq:nsp} almost everywhere, with $v$ and $\theta$ bounded
above and away from zero.
To prove local existence, we fix a smooth nondecreasing function $\chi$
with $\chi(x)=0$ for $x\le0$ and $\chi(x)=1$ for $x\ge1$. We set
\begin{align*}
 \splice(x)=(1-\chi(x))\leftstate+\chi(x)\rightstate .
\end{align*}
Since $\chi'$ is supported in $[0,1]$, we have
\begin{align}\label{eq:step-control}
 \sum_\pm\|\splice-(v_\pm,u_\pm,\theta_\pm)\|_{L^2(\RR_\pm)}
 +\|\partial_x\splice\|_{H^1}
 \le C_\chi|\rightstate-\leftstate|.
\end{align}
We denote by $\underline\phi$ the solution of $\eqref{eq:nsp}_4$ with
$v=\underline v$ and limits $\phi_\pm$.

\begin{lemma}\label{thm:local}
We assume that the initial data satisfy \eqref{eq:data}. Then there exists
$T_0>0$ such that the Cauchy problem \eqref{eq:nsp}, \eqref{eq:cauchy}
admits a unique strong solution on $[0,T_0]$ satisfying \eqref{eq:strong}
and $(\phi-\underline\phi,E)\in C^1([0,T_0];H^1(\RR))$.
\end{lemma}

\begin{proof}
By \eqref{eq:data} and \eqref{eq:step-control},
\begin{align*}
 \|\initialfluid-\splice\|_{H^1}
 \le M_0+C_\chi|\rightstate-\leftstate|.
\end{align*}
For $w=1/\underline v-\bg$, \eqref{eq:neutral-state} and \eqref{eq:step-control} give
$w\sim1$, $w_x\in L^2$ and
$\underline v-(b+w)^{-1}=\underline v(b-\bg)/(b+w)\in L^2$.
Lemma~\ref{thm:poisson}\,\ref{itm:poisson-pair} gives $\underline\phi$
with $\underline\phi-\tfrac{\tau}{q}\log w\in H^1$ and $\underline\phi_x/\underline v\in H^1$.
Thus $\underline\phi-\phi_\pm\in L^2(\RR_\pm)$ and $\underline\phi_x\in H^1$.
Consequently, with the time derivative conditions unchanged, \eqref{eq:strong}
is equivalent to
\begin{align*}
 Z-\splice&\in C([0,T];H^1),\qquad \phi-\underline\phi\in C([0,T];H^2),\\
 (u-\underline u,\theta-\underline\theta)&\in L^2(0,T;H^2).
\end{align*}

We assume that $0<s\le1$, $0<l_0\le l(t,x)\le l_1$,
$\|l_x\|_{L^\infty(0,s;L^2)}\le D_0$, $f_0\in H^1$ and $j\in L^2(0,s;L^2)$.
We first study the linear parabolic problem
\begin{align}\label{eq:local-linear}
f_t=(lf_x)_x+j,\qquad f(0)=f_0 .
\end{align}
There exists a unique $f\in C([0,s];H^1)\cap L^2(0,s;H^2)$ satisfying
\eqref{eq:local-linear} with $f_t\in L^2(0,s;L^2)$ and
\begin{align}\label{eq:local-parabolic}
 \begin{aligned}
 &\|f\|_{C([0,s];H^1)}+\|f_{xx}\|_{L^2(0,s;L^2)}+\|f_t\|_{L^2(0,s;L^2)}\\
 &\qquad\le C(1+D_0s^{1/4})e^{C(1+D_0^4)s}
       (\|f_0\|_{H^1}+\|j\|_{L^2(0,s;L^2)}),
 \end{aligned}
\end{align}
where $C=C(l_0,l_1)$.
For $\nu>0$, we define the Fourier projection and the associated operators by
\begin{align*}
\widehat{\mathcal P_\nu f}(\xi)&=
 \begin{cases}\widehat f(\xi),&|\xi|\le\nu,\\0,&|\xi|>\nu,\end{cases}\qquad
 A_\nu f=\mathcal P_\nu\partial_x(l\partial_x\mathcal P_\nu f),\qquad
 B_\nu f(t)=\int_0^t A_\nu f(r)\,dr.
\end{align*}
Since $\|A_\nu f\|_{L^2}\le l_1\nu^2\|f\|_{L^2}$, we have
\begin{align*}
\|B_\nu^i f\|_{C([0,s];L^2)}
 &\le\frac{(sl_1\nu^2)^i}{i!}\|f\|_{C([0,s];L^2)},\\
 f_\nu&=\sum_{i=0}^\infty B_\nu^i\mathcal P_\nu
 \left(f_0+\int_0^t j(r)\,dr\right)\in C([0,s];L^2).
\end{align*}
The sum of this series satisfies
\begin{align}\label{eq:local-approx}
\partial_t f_\nu=A_\nu f_\nu+\mathcal P_\nu j,\qquad
 f_\nu(0)=\mathcal P_\nu f_0,\qquad \mathcal P_\nu f_\nu=f_\nu.
\end{align}
Multiplying \eqref{eq:local-approx} by $f_\nu-\partial_x^2 f_\nu$ and integrating by parts,
we obtain
\begin{align*}
&\frac12\frac{d}{dt}\|f_\nu\|_{H^1}^2+
 \int_\RR l(|\partial_x f_\nu|^2+|\partial_x^2 f_\nu|^2)\,dx\\
 &\qquad=\int_\RR (j(f_\nu-\partial_x^2 f_\nu)
 -l_x\partial_x f_\nu\partial_x^2 f_\nu)\,dx .
\end{align*}
By \eqref{eq:layers-line} and Young's inequality, we obtain
\begin{align*}
\left|\int l_x \partial_x f_\nu \partial_x^2 f_\nu\,dx\right|
 \le \sqrt{2}D_0\|\partial_x f_\nu\|_{L^2}^{1/2}\|\partial_x^2 f_\nu\|_{L^2}^{3/2}
 \le \tfrac{l_0}4\|\partial_x^2 f_\nu\|_{L^2}^2+C D_0^4\|\partial_x f_\nu\|_{L^2}^2.
\end{align*}
Combining these estimates, we obtain
\begin{align*}
 \frac{d}{dt}\|f_\nu\|_{H^1}^2+c_2\|(\partial_x f_\nu,\partial_x^2 f_\nu)\|_{L^2}^2
 \le C(1+D_0^4)\|f_\nu\|_{H^1}^2+C\|j\|_{L^2}^2 .
\end{align*}
For the term involving the derivative of the coefficient, we also have
\begin{align*}
 \|l_x \partial_x f_\nu\|_{L^2(0,s;L^2)}^2
 \le 2D_0^2\sqrt s\,\|\partial_x f_\nu\|_{C([0,s];L^2)}\|\partial_x^2 f_\nu\|_{L^2(0,s;L^2)}.
\end{align*}
\eqref{eq:local-approx} yields
\begin{align*}
\|\partial_t f_\nu\|_{L^2(0,s;L^2)}
 &\le l_1\|\partial_x^2 f_\nu\|_{L^2(0,s;L^2)}
 +\|l_x\partial_x f_\nu\|_{L^2(0,s;L^2)}+\|j\|_{L^2(0,s;L^2)} .
\end{align*}
Gronwall's inequality gives \eqref{eq:local-parabolic} for $f_\nu$. By weak compactness, we can choose a subsequence $\nu=\nu_j\to\infty$ and a limit
$f\in L^2(0,s;H^2)\cap H^1(0,s;L^2)$ such that, for every $g\in L^2(0,s;L^2)$,
\begin{align*}
 &\int_0^s\!\!\int_\RR g(f_\nu-f,\partial_x(f_\nu-f),\partial_x^2(f_\nu-f),
 \partial_t(f_\nu-f))\,dx\,dt\to0,\\
 &\int_\RR h(f_\nu-f)(t)\,dx
 =\frac1s\int_0^s\!\!\int_\RR h(f_\nu-f)(r)\,dx\,dr
 +\frac1s\int_0^s\!\!\int_r^t\!\!\int_\RR h\partial_\tau(f_\nu-f)\,dx\,d\tau\,dr
 \to0\quad(h\in L^2).
\end{align*}
Since $\mathcal P_\nu g\to g$ in $H^1$ for $g\in H^1$, we can pass to the limit as $\nu\to\infty$
in \eqref{eq:local-approx} and obtain \eqref{eq:local-linear} and \eqref{eq:local-parabolic}.
To prove continuity in time, we compare the projections for $\nu>m>0$.
Integration by parts gives
\begin{align}\label{eq:local-trace}
\begin{aligned}
 &\sup_{0\le t\le s}\|(\mathcal P_\nu-\mathcal P_m) f_x(t)\|_{L^2}^2\\
 &\quad\le\|(\mathcal P_\nu-\mathcal P_m)(f_0)_x\|_{L^2}^2
 +2\|(\mathcal P_\nu-\mathcal P_m)f_t\|_{L^2(0,s;L^2)}
 \|(\mathcal P_\nu-\mathcal P_m)f_{xx}\|_{L^2(0,s;L^2)}\\
 &\quad\to0\quad(m\to\infty).
\end{aligned}
\end{align}
This proves that $f\in C([0,s];H^1)$.
To prove uniqueness, we consider $k\in L^2(0,s;L^2)$, $j_1\in L^1(0,s;L^2)$ and
$\zeta\in C([0,s];H^1)\cap L^2(0,s;H^2)$ with $\zeta_t\in L^2(0,s;L^2)$.
We assume that
\begin{align}\label{eq:local-difference}
\zeta_t=(l\zeta_x+k)_x+j_1,\qquad \zeta(0)=0 .
\end{align}
Multiplying \eqref{eq:local-difference} by $\zeta$ and integrating over $[0,t]\times\RR$,
we have
\begin{align*}
 \tfrac12\|\zeta(t)\|_{L^2}^2+l_0\int_0^t\|\zeta_x\|_{L^2}^2\,dr
 \le \|k\|_{L^2(0,s;L^2)}\|\zeta_x\|_{L^2(0,s;L^2)}
       +\|j_1\|_{L^1(0,s;L^2)}\|\zeta\|_{C([0,s];L^2)}.
\end{align*}
Young's inequality therefore gives
\begin{align}\label{eq:layers-weak}
 \|\zeta\|_{C([0,s];L^2)}+\|\zeta_x\|_{L^2(0,s;L^2)}
 \le C(\|k\|_{L^2(0,s;L^2)}+\|j_1\|_{L^1(0,s;L^2)}).
\end{align}
When $k=j_1=0$, this estimate implies $\zeta=0$.

We now return to \eqref{eq:nsp}. Since $v_i-(b+w)^{-1}=
v_i-\underline v+\underline v(b-\bg)/(b+w)$, we apply Lemma~\ref{thm:poisson}
to pairs satisfying $v_i\ge V_0/2$ and $\|v_i-\underline v\|_{H^1}\le L_1$ to obtain
\begin{align}\label{eq:local-electric}
\begin{aligned}
\|E_i\|_{H^1}&\le C_{L_1},\qquad
 \|(\phi_1-\phi_2,E_1-E_2)\|_{H^1}\le C_{L_1}\|v_1-v_2\|_{L^2},\\
 \|\phi_1-\phi_2\|_{H^2}&\le C_{L_1}\|v_1-v_2\|_{H^1}.
\end{aligned}
\end{align}
By \eqref{eq:data}, \eqref{eq:step-control} and \eqref{eq:layers-line}, we have
$V_0\le v_0,\theta_0\le M_2$ for some $M_2>0$.
For each $Z$ satisfying $Z(0)=\initialfluid$ and
\begin{align}\label{eq:local-ball}
\begin{aligned}
V_0/2&\le v,\theta\le2M_2,\\
 \|Z-\splice\|_{C([0,s];H^1)}
 &+\|(u_{xx},\theta_{xx},u_t,\theta_t)\|_{L^2(0,s;L^2)}\le L_1,
\end{aligned}
\end{align}
we define $Z^+=(v^+,u^+,\theta^+)$ by imposing $Z^+(0)=\initialfluid$ and solving
\begin{align}\label{eq:layers-map}
 \begin{aligned}
 v^+(t)&=v_0+\int_0^t u_x(r)\,dr,\\
  u^+_t&=\left(\frac{\mu u^+_x}{v}\right)_x-p_x-qE,\\
  C_v\theta^+_t&=\left(\frac{\kappa\theta^+_x}{v}\right)_x+\frac{\mu u_x^2}{v}-pu_x .
 \end{aligned}
\end{align}
\eqref{eq:local-ball} and \eqref{eq:layers-line} yield
\begin{align*}
0<l_0\le\frac{\mu}{v},\frac{\kappa}{C_vv}\le l_1,\qquad
 \left\|\left(\left(\frac{\mu}{v}\right)_x,\left(\frac{\kappa}{C_vv}\right)_x,p_x\right)\right\|_{L^\infty(0,s;L^2)}\le C_{L_1},\\
 \|u_x\|_{L^2(0,s;L^\infty)}^2
 \le2\sqrt s\sup_t\|u_x\|_{L^2}\|u_{xx}\|_{L^2(0,s;L^2)} .
\end{align*}
These bounds imply
\begin{align}\label{eq:local-gradient}
\|(u_x,\theta_x)\|_{L^2(0,s;L^\infty)}+\left\|\frac{\mu u_x^2}{v}\right\|_{L^2(0,s;L^2)}
 \le C_{L_1}s^{1/4}.
\end{align}
\eqref{eq:local-electric} and \eqref{eq:layers-map} yield
\begin{align*}
\|\left(\frac{\mu\underline u_x}{v}\right)_x\|_{L^2(0,s;L^2)}
 &\le\sqrt s\big(l_1\|\underline u_{xx}\|_{L^2}+C_{L_1}\|\underline u_x\|_{L^\infty}\big),\\
 \|(\left(\frac{\kappa\underline\theta_x}{C_vv}\right)_x,p_x,E,pu_x)\|_{L^2(0,s;L^2)}
 &+\|v^+-v_0\|_{C([0,s];H^1)}\le C_{L_1}\sqrt s .
\end{align*}
Applying \eqref{eq:local-parabolic} to $u^+-\underline u$ and $\theta^+-\underline\theta$
with $D_0=C_{L_1}$, we obtain
\begin{align*}
&\|Z^+-\splice\|_{C([0,s];H^1)}
 +\|(u^+_{xx},\theta^+_{xx},u_t^+,\theta_t^+)\|_{L^2(0,s;L^2)}\\
 &\qquad\le C_0(1+M_0)+C_{L_1}s^{1/4},\\
 &\|\theta^+-\theta_0\|_{C([0,s];L^2)}\le C_{L_1}\sqrt s,\qquad
 \|(v^+-v_0,\theta^+-\theta_0)\|_{L^\infty}\le C_{L_1}s^{1/4}.
\end{align*}
The same computations apply to $Z^0$ with $Z^0(0)=\initialfluid$,
$v^0=v_0$, $u_t^0=u_{xx}^0$, $\theta_t^0=\theta_{xx}^0$.
Taking $L_1=2C_0(1+M_0)$ and $s$ sufficiently small, we obtain
\eqref{eq:local-ball} for $Z^0$ and $Z^+$.

To compare $Z$ and $\widehat Z=(\widehat v,\widehat u,\widehat\theta)$ satisfying \eqref{eq:local-ball} with $Z(0)=\widehat Z(0)=\initialfluid$, we set
\begin{align*}
 \widehat p=\frac{R\widehat\theta}{\widehat v},\quad
 \widehat\kappa=\kappa(\widehat\theta),\quad
 \widehat\mu=\begin{cases}
 \mu(\widehat v),&\mu=\mu(v),\\
 \mu(\widehat\theta),&\mu=\mu(\theta),
 \end{cases}
\end{align*}
\begin{align*}
\mathcal D(Z,\widehat Z)=\|Z-\widehat Z\|_{C([0,s];L^2)}+
 \|(u_x-\widehat u_x,\theta_x-\widehat\theta_x)\|_{L^2(0,s;L^2)}.
\end{align*}
\eqref{eq:layers-map}, \eqref{eq:local-electric} and \eqref{eq:local-gradient} yield
\begin{align*}
 &\|v^+-\widehat v^+\|_{C([0,s];L^2)}\le\sqrt s\,\mathcal D(Z,\widehat Z),\qquad
 \|E-\widehat E\|_{L^1(0,s;L^2)}\le C_{L_1}s\mathcal D(Z,\widehat Z),\\
 &\left\|\left(\frac{\mu}{v}-\frac{\widehat\mu}{\widehat v},
 \frac{\kappa}{C_vv}-\frac{\widehat\kappa}{C_v\widehat v},p-\widehat p\right)\right\|_{C([0,s];L^2)}
 \le C\mathcal D(Z,\widehat Z),\\
 &\left\|\left(\frac{\mu}{v}-\frac{\widehat\mu}{\widehat v}\right)\widehat u^+_x-(p-\widehat p)\right\|_{L^2(0,s;L^2)}
 +\left\|\left(\frac{\kappa}{C_vv}-\frac{\widehat\kappa}{C_v\widehat v}\right)\widehat\theta^+_x\right\|_{L^2(0,s;L^2)}\\
 &\qquad\le C_{L_1}s^{1/4}\mathcal D(Z,\widehat Z) .
\end{align*}
We use the decompositions
\begin{align*}
 \begin{aligned}
 \frac{\mu u_x^2}{v}-\frac{\widehat\mu\,\widehat u_x^2}{\widehat v}
 &=\frac{\mu}{v}(u_x+\widehat u_x)(u_x-\widehat u_x)
 +\left(\frac{\mu}{v}-\frac{\widehat\mu}{\widehat v}\right)\widehat u_x^2,\\
 p u_x-\widehat p\,\widehat u_x&=p(u_x-\widehat u_x)+(p-\widehat p)\widehat u_x ,
 \end{aligned}
\end{align*}
which yield
\begin{align*}
\left\|\frac{\mu u_x^2}{v}-\frac{\widehat\mu\,\widehat u_x^2}{\widehat v}\right\|_{L^1(0,s;L^2)}
 &\le C_{L_1}(s^{1/4}+s^{1/2})\mathcal D(Z,\widehat Z),\\
 \|p u_x-\widehat p\,\widehat u_x\|_{L^1(0,s;L^2)}
 &\le C_{L_1}(\sqrt s+s^{3/4})\mathcal D(Z,\widehat Z).
\end{align*}
Applying \eqref{eq:layers-weak} to $u^+-\widehat u^+$ and $\theta^+-\widehat\theta^+$,
we find that, for sufficiently small $s$,
\begin{align}\label{eq:local-contract}
\mathcal D(Z^+,\widehat Z^+)\le C_{L_1}s^{1/4}\mathcal D(Z,\widehat Z)
 \le\tfrac12\mathcal D(Z,\widehat Z).
\end{align}
We define the iterates by $Z^{n+1}=(Z^n)^+$ for $n\ge0$. Combining \eqref{eq:local-contract} and \eqref{eq:layers-line}, we obtain
\begin{align*}
\mathcal D(Z^{n+1},Z^n)&\le2^{-n}\mathcal D(Z^1,Z^0),\qquad
 \|Z^{n+1}-Z^n\|_{L^\infty}^2\le C_{L_1}2^{-n}\mathcal D(Z^1,Z^0).
\end{align*}
Hence, there exists $Z$ such that, for any $g\in L^2(0,s;L^2)$,
\begin{align*}
\mathcal D(Z^n,Z)+\|Z^n-Z\|_{L^\infty}
 &+\|(\phi^n-\phi,E^n-E)\|_{C([0,s];H^1)}\to0,\\
 \|(u_x^n)^2-u_x^2\|_{L^1(0,s;L^1)}
 &\le\|u_x^n+u_x\|_{L^2(0,s;L^2)}\|u_x^n-u_x\|_{L^2(0,s;L^2)}\to0,\\
 \int_0^s\!\!\int_\RR g(u_{xx}^n-u_{xx},\theta_{xx}^n-\theta_{xx},
 u_t^n-u_t,\theta_t^n-\theta_t)\,dx\,dt&\to0.
\end{align*}
Passing to the limit as $n\to\infty$ in \eqref{eq:layers-map}, we recover \eqref{eq:nsp} and \eqref{eq:cauchy}.
By \eqref{eq:local-trace} and Lemma~\ref{thm:poisson}, we obtain
\begin{align*}
(u-\underline u,\theta-\underline\theta)&\in C([0,s];H^1),\qquad
 v-v_0=\int_0^t u_x(r)\,dr\in C([0,s];H^1),\\
 v_t=u_x&\in C([0,s];L^2)\cap L^2(0,s;H^1),\\
 \phi-\underline\phi&\in C([0,s];H^2),\qquad
 (\phi-\underline\phi,E)\in C^1([0,s];H^1).
\end{align*}
This proves \eqref{eq:local-ball} and \eqref{eq:strong} with $T_0=s$. If $Z,\widehat Z$ satisfy
\eqref{eq:nsp} and \eqref{eq:strong} with $Z(t_0)=\widehat Z(t_0)$,
then \eqref{eq:local-contract} implies that, for sufficiently small $s>0$,
\begin{align*}
 \mathcal D(Z(t_0+\cdot),\widehat Z(t_0+\cdot))
 \le\tfrac12\mathcal D(Z(t_0+\cdot),\widehat Z(t_0+\cdot)).
\end{align*}
This implies that $Z=\widehat Z$ on $[t_0,t_0+s]$.

We fix $\chi$ and the physical parameters and assume that, for some $C>1$,
\begin{align*}
 &M_0+V_0^{-1}+\|b-\bar b\|_{L^2}+\|b-\bar b\|_{L^\infty}\le C,\\
 &C^{-1}\le v_\pm,\,\theta_\pm,\,1/v_\pm-\bar b\le C,\qquad |u_\pm|\le C,
\end{align*}
and that, for each $M>1$,
\begin{align*}
 \sup_{1/M\le y\le M}
 \left(\mu(y)+\frac{1}{\mu(y)}+|\mu'(y)|
 +\kappa(y)+\frac{1}{\kappa(y)}+|\kappa'(y)|\right)\le C_M .
\end{align*}
By \eqref{eq:local-parabolic}, \eqref{eq:local-electric},
\eqref{eq:local-ball} and \eqref{eq:local-contract}, $T_0>0$ and the bounds
in \eqref{eq:strong} can be chosen uniformly, independently of $\|b_x\|_{L^1}$.

We denote the maximal existence time by $T$. If $T<\infty$, then we claim that
\begin{align}\label{eq:local-continuation}
 \sup_{0\le t<T}\left(
 \|(v-\underline v,u-\underline u,\theta-\underline\theta)(t)\|_{H^1}
 +\left\|\frac{1}{v(t,\cdot)}\right\|_{L^\infty}
 +\left\|\frac{1}{\theta(t,\cdot)}\right\|_{L^\infty}
 \right)=\infty .
\end{align}
If this claim were false, there would exist some $M>1$ such that, for all $0\le t_0<T$,
\begin{align*}
 \|(v-\underline v,u-\underline u,\theta-\underline\theta)(t_0)\|_{H^1}
 \le M,\qquad v(t_0,x),\,\theta(t_0,x)\ge M^{-1}.
\end{align*}
By \eqref{eq:step-control} and the triangle inequality, \eqref{eq:data} holds at $t_0$
with $V_0=M^{-1}$ and $M_0=3M+C_\chi|\rightstate-\leftstate|$, independently of $t_0$.
The above argument gives a strong solution on $[t_0,t_0+s]$ with $s>0$
independent of $t_0$. We choose the initial time so that $T-t_0<s$. Uniqueness then gives the contradiction
\begin{align*}
 T\ge t_0+s>T .
\end{align*}
Hence \eqref{eq:local-continuation} holds.
\end{proof}

We next consider stationary solutions of \eqref{eq:nsp}.
Using $\eqref{eq:nsp}_4$,
we rewrite $\eqref{eq:nsp}_2$ as
\begin{align}\label{eq:momentum-stress}
 u_t+\left(p+\tau e^{q\phi/\tau}+qb\phi-\frac{\varepsilon}{2}E^2
           -\frac{\mu u_x}{v}\right)_x=qb_x\phi .
\end{align}
We set $\chem=q\phi-R\theta\log v$ and
\begin{align*}
 \Pi=p+\tau e^{q\phi/\tau}+qb\phi-\varepsilon E^2/2,\qquad
 \Pi_c=p+\tau e^{q\phi/\tau}+q\bg\phi-\varepsilon E^2/2 .
\end{align*}
We denote stationary quantities and their end values by subscripts
$s$ and $e$, respectively. A prime denotes differentiation in $x$
with the end state fixed.

\begin{lemma}\phantomsection\label{thm:layer}
\begin{enumerate}[label=\textup{(\roman*)},ref=(\roman*)]
\item\label{itm:stationary} We assume that $\leftstate=\rightstate=(1/r_e,U,T)$ is
a neutral state with pressure $P$ and set $\phi_e=\tfrac{\tau}{q}\log(r_e-\bg)$.
Then there exists a unique positive $C^2$ solution of
\begin{align}\label{eq:steady-r}
 -\frac{\varepsilon RT}{q^2}\rho_s''+1-
 \frac{r_e-\bg}{\rho_s}\left(\frac{r_e}{\rho_s}\right)^{RT/\tau}
 -\frac{b}{\rho_s}=0,\qquad \rho_s(\pm\infty)=r_e.
\end{align}
Moreover, we have
\begin{align*}
 V_s=1/\rho_s,\quad u_s=U,\quad\theta_s=T,\quad
 \phi_s=\phi_e+\frac{RT}{q}\log\frac{r_e}{\rho_s},\quad
 F_s=-\frac{RT}{q}\rho_s' .
\end{align*}
\item On compact subsets of the neutral states, $\rho_s\sim1$ and the
family depends smoothly on $(P,T)$. For some $c_0>0$, we set
\begin{align*}
 \HH=e^{-c_0|\cdot|}*|b-\bg|,\qquad \JJ=e^{-c_0|\cdot|}*|b_x|.
\end{align*}
Each of the functions $f=\rho_s,V_s,\phi_s,S_s$ satisfies
\begin{align*}
 |f-f_e|+|f'|+|F_s|\lesssim\HH,\quad
 |f''|+|F_s'|\lesssim\HH+|b-\bg|,\quad
 |f'|+|f''|+|F_s|+|F_s'|\lesssim\JJ .
\end{align*}
On the intervals $I_i=[i,i+1]$ with integer $i$, we have
\begin{align*}
 \left(\sum_{i=-\infty}^{\infty}\sup_{x\in I_i}\HH(x)^2\right)^{1/2}
 \lesssim\|b-\bg\|_{L^2},\qquad
 \sum_{i=-\infty}^{\infty}\sup_{x\in I_i}\JJ(x)\lesssim\|b_x\|_{L^1}.
\end{align*}
\item\label{itm:layer-pressure} For the stationary solution, we set $A_s=\Pi-P-q(b-\bg)\phi_e$. Then we have
\begin{align*}
 \begin{aligned}
  &|\Pi_c-P|\lesssim\HH^2,\qquad &&\Pi_c'=-q(b-\bg)\phi_s',\\
  &|A_s|\lesssim\HH^2+|b-\bg|\HH,\qquad &&A_s'=qb_x(\phi_s-\phi_e).
 \end{aligned}
\end{align*}
The bounds in \textup{(ii)} and \textup{(iii)} for $f-f_e$, $f'$, $f''$,
$F_s$, $F_s'$, $\Pi_c-P$, $\Pi_c'$, $A_s$ and $A_s'$ hold also
after applying $\partial_z^\nu$, $z=(P,T)$, to these quantities.
For the density itself we have $\|\partial_z^\nu\rho_s\|_{C^2}\le C_\nu$.
\end{enumerate}
\end{lemma}

\begin{proof}
\textup{(i)} For a stationary solution, it follows from
\eqref{eq:nsp} and \eqref{eq:cauchy} that
\begin{align*}
 u_x&=0,\qquad
 \left(\frac{\kappa(\theta)\theta_x}{v}\right)_x=0,\qquad
 (v,u,\theta)(\pm\infty)=(1/r_e,U,T).
\end{align*}
These identities imply that $u=U$, $\theta=T$ and
\begin{align*}
 \chem_x&=q\phi_x-RTv_x/v=0,\qquad
 q(\phi-\phi_e)=RT\log(r_e v).
\end{align*}
We write $z=(P,T)$ and $d=d(z)=\varepsilon RT/q^2$. Equations \eqref{eq:neutral} and \eqref{eq:nsp} give
\begin{align*}
P&=RT r_e+\tau(r_e-\bg)+\tau\bg\log(r_e-\bg),\\
 \frac{\partial P}{\partial r_e}&=RT+\tau+\frac{\tau\bg}{r_e-\bg}>0,\qquad
 e^{q\phi_s/\tau}=(r_e-\bg)\left(\frac{r_e}{\rho_s}\right)^{RT/\tau},\qquad \rho_s=1/V_s .
\end{align*}
These identities yield \eqref{eq:steady-r}. To construct a solution, we set
\begin{align*}
\mathcal B(z,s,l)&=1-\frac{r_e-\bg}{s}\left(\frac{r_e}{s}\right)^{RT/\tau}-\frac{l}{s},\\
 \mathcal B_s(z,s,l)&=\left(1+\frac{RT}{\tau}\right)\frac{r_e-\bg}{s^2}
 \left(\frac{r_e}{s}\right)^{RT/\tau}+\frac{l}{s^2}>0\quad(s>0,\ l\ge0),\\
 \mathcal B(z,r_1,\inf b)&=\mathcal B(z,r_e,\bg)=\mathcal B(z,r_2,\sup b)=0 .
\end{align*}
Since $\mathcal B(z,0+,l)=-\infty$ and $\mathcal B(z,+\infty,l)=1$,
the roots $r_1,r_2$ are unique. By $\inf b\ge0$, we obtain
\begin{align*}
 0<r_e\left(1-\frac{\bg}{r_e}\right)^{\tau/(\tau+RT)}
  &\le r_1\le r_e\le r_2\le r_e+\amp,\\
 0<\eta&\le\mathcal B_s(z,s,b)\le\Lambda\qquad(r_1\le s\le r_2).
\end{align*}
Indeed, $r_2=(r_e-\bg)(r_e/r_2)^{RT/\tau}+\sup b$.
For $0\le\bg\le r_e/2$ and $\amp\le1$, we have $r_1\ge r_e/2$ and $r_2\le r_e+1$.
The first term in $\mathcal B_s$ then gives a uniform positive lower bound.
Thus we can choose $\eta,\Lambda$ independently of $\bg$ on compact ranges of $r_e,T>0$.
As in Lemma~\ref{thm:poisson}\,\ref{lem:layers-inverse}, we define the map
\begin{align*}
 T_1 f=\mathcal G_\Lambda*(\Lambda f-\mathcal B(z,f,b)).
\end{align*}
For $r_1\le f,g\le r_2$, we have
\begin{align*}
r_1&\le T_1 r_1\le T_1 f\le T_1r_2\le r_2,\\
 \|T_1 f-T_1 g\|_{L^\infty}&\le(1-\eta/\Lambda)\|f-g\|_{L^\infty},\qquad
 (T_1^n r_e)(\pm\infty)=r_e.
\end{align*}
Thus $T_1$ has a unique fixed point $\rho_s\in C^2$ with $\rho_s(\pm\infty)=r_e$.
Every solution $\rho_s>0$ of \eqref{eq:steady-r} satisfies
$\rho_s''>0$ wherever $\rho_s>r_2$ and $\rho_s''<0$ wherever $\rho_s<r_1$. These signs force $r_1\le \rho_s\le r_2$.
The stationary variables then satisfy
\begin{align*}
q\phi_s'=-RT \rho_s'/\rho_s,\qquad \phi_s'=V_s F_s,\qquad
 \varepsilon F_s'=q[V_s(e^{q\phi_s/\tau}+b)-1],\qquad (RT \rho_s)'=-qF_s .
\end{align*}

\textup{(ii)} We write the linearized operator as $L=L(z)=-d\partial_x^2+\mathcal B_s(z,\rho_s,b)$ and use the norm
$\|f\|_{C^j}=\sum_{i=0}^j\|\partial_x^i f\|_{L^\infty}$.
By Lemma~\ref{thm:poisson}\,\ref{lem:layers-inverse}, we obtain
\begin{align*}
\|L^{-1}f\|_{C^2}\lesssim\|f\|_{C^0},\qquad
 d(L^{-1}f)''=\mathcal B_s L^{-1}f-f .
\end{align*}
\eqref{eq:steady-r} yields
\begin{align*}
&-d(\rho_s(z+h)-\rho_s)''+(\rho_s(z+h)-\rho_s)\int_0^1\mathcal B_s(z,\rho_s+t(\rho_s(z+h)-\rho_s),b)\,dt\\
 &\quad=(d(z+h)-d(z))\rho_s(z+h)''+\mathcal B(z,\rho_s(z+h),b)-\mathcal B(z+h,\rho_s(z+h),b).
\end{align*}
This gives $\|\rho_s(z+h)-\rho_s\|_{C^2}\lesssim|h|$. Taylor's formula then yields
\begin{align*}
\|\rho_s(z+h)-\rho_s-L^{-1}((d(z+h)-d(z))\rho_s''-h\cdot\partial_z\mathcal B(z,\rho_s,b))\|_{C^2}
 &\lesssim |h|^2,\\
 \partial_z \rho_s&=L^{-1}(\rho_s''\partial_z d-\partial_z\mathcal B(z,\rho_s,b)).
\end{align*}
Using the identity $L(z+h)^{-1}-L(z)^{-1}=L(z+h)^{-1}(L(z)-L(z+h))L(z)^{-1}$,
we repeat the argument to obtain $\|\partial_z^\nu \rho_s\|_{C^2}\le C_\nu$ for every $\nu$.

Since $\partial P/\partial r_e=RT+\tau r_e/(r_e-\bg)$, the parameter bounds
are uniform for $0\le\bg\le r_e/2$ and $\amp\le1$.
We choose $0<c_0<\inf\sqrt{\eta/d}$. The deviation from the end state satisfies
\begin{align}\label{eq:layer-offset}
-d\rho_s''+
 \left(\int_0^1 \mathcal B_s(z,r_e+t(\rho_s-r_e),b)\,dt\right)(\rho_s-r_e)=(b-\bg)/r_e,
\end{align}
and the kernel satisfies
\begin{align*}
\mathcal G_\eta*e^{-c_0|\cdot|}(x)
 \le e^{-c_0|x|}\int_{\RR}\mathcal G_\eta(y)e^{c_0|y|}\,dy,
\end{align*}
so Lemma~\ref{thm:poisson}\,\ref{lem:layers-inverse} gives
\begin{align*}
|\rho_s-r_e|+|\rho_s'|\lesssim\HH,\qquad |\rho_s''|\lesssim\HH+|b-\bg|.
\end{align*}
Differentiating \eqref{eq:layer-offset} with respect to $z$ and using
$\mathcal B(z,r_e,\bg)=0$, we have, for $|\nu|\ge1$,
\begin{align*}
|L\partial_z^\nu(\rho_s-r_e)|
 &\lesssim|b-\bg|+|\rho_s-r_e|
 +\sum_{|j|<|\nu|}\big(|\partial_z^j(\rho_s-r_e)|+|\partial_z^j\rho_s''|\big).
\end{align*}
For $|\nu|=1,2,\cdots$, we thus obtain
\begin{align*}
|\partial_z^\nu(\rho_s-r_e,\rho_s')|&\lesssim\HH,\qquad
 |\partial_z^\nu\rho_s''|\lesssim\HH+|b-\bg|.
\end{align*}
Similarly, the differentiated equation gives
\begin{align*}
L \rho_s'&=b_x/\rho_s,\qquad d \rho_s'''=\mathcal B_s \rho_s'-b_x/\rho_s,\\
 |L\partial_z^\nu \rho_s'|&\lesssim |b_x|+
 \sum_{|j|<|\nu|}(|\partial_z^j \rho_s'|+|\partial_z^j \rho_s'''|),
\end{align*}
from which we obtain $|\partial_z^\nu(\rho_s',\rho_s'')|\lesssim\JJ$. For $f=f(z,r)$, we have
\begin{align*}
f(z,\rho_s)-f(z,r_e)&=(\rho_s-r_e)\int_0^1\partial_r f(z,r_e+t(\rho_s-r_e))\,dt,\qquad
 F_s=-RT \rho_s'/q,
\end{align*}
which gives the pointwise bounds in \textup{(ii)}. For the bounds on unit intervals, we use the following estimates for $j=b-\bg,b_x$.
\begin{align*}
\sup_{x\in I_i}(e^{-c_0|\cdot|}*|j|)(x)
 &\le e^{c_0}\sum_{k=-\infty}^{\infty}e^{-c_0|i-k|}\int_{I_k}|j|,\\
 \sum_k\left(\int_{I_k}|b-\bg|\right)^2&\le\|b-\bg\|_{L^2}^2,\qquad
 \sum_k\int_{I_k}|b_x|=\|b_x\|_{L^1}.
\end{align*}

\textup{(iii)} By \eqref{eq:steady-r}, we have
\begin{align*}
\Pi'-qb_x\phi_s&=-qF_s+q(e^{q\phi_s/\tau}+b)V_sF_s-\varepsilon F_sF_s'=0,\\
 \Pi_c'&=-q(b-\bg)\phi_s',\qquad A_s'=qb_x(\phi_s-\phi_e).
\end{align*}
Direct differentiation gives
\begin{align*}
\frac{d}{ds}\left(RTs+\tau(r_e-\bg)\left(\frac{r_e}{s}\right)^{RT/\tau}
 +q\bg\left(\phi_e+\frac{RT}{q}\log\frac{r_e}{s}\right)\right)
 =RT\mathcal B(z,s,\bg),
\end{align*}
which we integrate to obtain
\begin{align*}
\frac{\Pi_c-P}{RT}
 &=\int_{r_e}^{\rho_s} \mathcal B(z,s,\bg)\,ds-\frac d2(\rho_s')^2\\
 &=(\rho_s-r_e)^2\int_0^1(1-t)\mathcal B_s(z,r_e+t(\rho_s-r_e),\bg)\,dt-\frac d2(\rho_s')^2 .
\end{align*}
Combining these identities with \textup{(ii)}, we obtain
\begin{align*}
|\partial_z^\nu(\Pi_c-P)|&\lesssim\HH^2,\qquad
 |\partial_z^\nu A_s|\le|\partial_z^\nu(\Pi_c-P)|
 +q|b-\bg||\partial_z^\nu(\phi_s-\phi_e)|
 \lesssim\HH^2+|b-\bg|\HH.
\end{align*}
The constants depend only on the compact set, the order of
differentiation, the physical parameters and an upper bound on $b$.
\end{proof}

We now turn to the $1$-rarefaction wave and the viscous contact wave
in \eqref{eq:wave-pattern}. We write $p^*=p(v^*,\theta^*)$, $p_+=p(v_+,\theta_+)$
and likewise for the other functions of the state. In particular,
we have $\mu^*=\mu(v^*)$ if $\mu=\mu(v)$ and $\mu^*=\mu(\theta^*)$ if $\mu=\mu(\theta)$.
We write $P_v,P_{vv},P_{vvv}$ for the first three derivatives with
respect to $v$ at fixed entropy, evaluated at the indicated state.
In particular, we have $P_v=-c^2$.

To construct the temperature profile in \eqref{eq:contact-intro}, we write
$v=V(p^m,y)$ for the specific volume at pressure $p^m$ and temperature $y>0$.
Thus $P(V(p^m,y),y)=p^m$. We define
\begin{align*}
 k(y)=\frac{\kappa(y)}{V(p^m,y)},\qquad
 H'(y)=C_v+\frac{Ry}{V(p^m,y)}\frac{\partial V}{\partial y}(p^m,y).
\end{align*}
For $y(t,x)=\theta^C(\xi)$ with $\xi=x/\sqrt{1+t}$, the diffusion equation
$\partial_t H(y)=\partial_x(k(y)\partial_x y)$ reduces to
\begin{align}\label{eq:thermal}
 \big(k(\theta^C)(\theta^C)'\big)'
 +\frac{\xi}{2}H'(\theta^C)(\theta^C)'=0,\qquad
 \theta^C(-\infty)=\theta_*,\quad \theta^C(+\infty)=\theta^* .
\end{align}
We require continuity of $\theta^C$ and $k(\theta^C)(\theta^C)'$ at $\xi=0$.

\begin{lemma}\phantomsection\label{lem:fan-contact}
\begin{enumerate}[label=\textup{(\roman*)},ref=(\roman*)]
\item\label{lem:rarefaction-curve} For each pressure $P$ in the range
of the isentrope $S=S(v_-,\theta_-)$, there is a unique volume
$v_*(P)$ on this isentrope. The corresponding velocity is strictly
decreasing in $P$ and satisfies
\begin{align}\label{eq:selection-fan}
 u_*(P)=u_-+\int_{v_-}^{v_*(P)} c(v,S(v_-,\theta_-))\,dv,\qquad
u_*'(P)=-1/c(v_*(P),S(v_-,\theta_-)).
\end{align}
For $v_*\ne v_-$, the corresponding states are connected by a
$1$-rarefaction wave if and only if
$(v_*-v_-)P_{vv}(v_*,\theta_*)\ge0$.
\item\label{lem:thermal-profile} We assume that $\theta_*,\theta^*>0$ and $\theta_*\ne\theta^*$.
Along the isobar $P(v,y)=p^m$, the function $v=V(p^m,y)$ satisfies
\begin{align}\label{eq:selection-isobar}
 Rv\,\frac{dy}{dv}=Ry+\frac{\tau}{1-\bg v}>0 .
\end{align}
There exists a unique positive solution $\theta^C$ of \eqref{eq:thermal}.
It is strictly monotone and satisfies, for some $C,c_0>0$,
\begin{align}\label{eq:contact-gaussian}
 |(\theta^C)'|+|(\theta^C)''|+
 \begin{cases}
 |\theta^C-\theta_*|,&\xi\le0,\\
 |\theta^C-\theta^*|,&\xi>0
 \end{cases}
 \le C e^{-c_0\xi^2}.
\end{align}
For end temperatures in a compact positive interval and
$p^m$ in a compact subset of the admissible pressures, we have
\begin{align*}
 |\theta_*-\theta^C(0)|\sim|\theta^*-\theta^C(0)|
 \sim|\theta^*-\theta_*|.
\end{align*}
\end{enumerate}
\end{lemma}

\begin{proof}
\textup{(i)} We use $(p^\phi)'(v)=-\tau/(v^2(1-\bg v))$,
\eqref{eq:neutral} and $p=R e^{S/C_v}v^{-\gamma}$ to obtain
\begin{align}\label{eq:selection-curvature}
\begin{aligned}
 c^2&=\gamma p/v-(p^\phi)'(v),\\
 v^3P_{vv}&=\gamma(\gamma+1) pv+v^3(p^\phi)''(v)
       =\gamma(\gamma+1) R\theta+\tau\frac{2-3\bg v}{(1-\bg v)^2},\\
 P_{vvv}&=-(\gamma+2)\gamma(\gamma+1) p/v^3+(p^\phi)'''(v)<0 .
\end{aligned}
\end{align}
In fact, we have
\begin{align}\label{eq:shocks-third}
 v^4P_{vvv}=-\gamma(\gamma+1)(\gamma+2)R\theta
          +\tau\,\frac{-6+16\bg v-12\bg^2v^2}{(1-\bg v)^3}<0,
\end{align}
since $6-16\bg v+12\bg^2v^2=12(\bg v-2/3)^2+2/3$ and $\bg v<1$.
\eqref{eq:neutral} yields
\begin{align*}
P_v&=-c^2<0,\qquad \left.\partial_vP\right|_\theta=-p/v+(p^\phi)'(v)<0,\\
 \lim_{v\to0}P(v,S)&=\lim_{v\to0}P(v,\theta)=+\infty,\\
 \lim_{v\to 1/\bg}P(v,S)&=\lim_{v\to 1/\bg}P(v,\theta)=-\infty\quad(\bg>0),\\
 \lim_{v\to\infty}P(v,S)&=\lim_{v\to\infty}P(v,\theta)=0\quad(\bg=0).
\end{align*}
Hence, for $S=S(v_-,\theta_-)$, there exists a unique $v_*(P)$
such that $P(v_*(P),S)=P$.
Since $dv_*/dP=-1/c^2$, \eqref{eq:selection-fan} follows from \eqref{eq:fan}.
Moreover, for $v=v_-+t(v_*-v_-)$ and $0<t<1$, we have
\begin{align*}
\frac{d\lambda_1}{dt}=\frac{(v_*-v_-)P_{vv}}{2c},\qquad
 \frac{d}{dt}\big((v_*-v_-)P_{vv}\big)=(v_*-v_-)^2P_{vvv}<0
 \quad(v_*\ne v_-).
\end{align*}
This proves \textup{(i)}.

\textup{(ii)} Differentiating $P(v,y)=p^m$, we obtain \eqref{eq:selection-isobar}.
We write $T_1=\min(\theta_*,\theta^*)<T_2=\max(\theta_*,\theta^*)$ and define the truncated coefficients by
\begin{align*}
f(y)&=\min(T_2,\max(T_1,y)),\quad k_1(y)=k(f(y)),\quad
 H_1'(y)=H'(f(y)),\qquad 0<d_1\le H_1'/k_1\le d_2 .
\end{align*}
For $T_1\le T\le T_2$ and $r=|\xi|$, we consider the initial value problem
\begin{align}\label{eq:thermal-ivp}
Y_r=W/k_1(Y),\qquad W_r=-r H_1'(Y) W/(2k_1(Y)),\qquad (Y,W)(0)=(T,w).
\end{align}
It follows from \eqref{eq:thermal-ivp} that
\begin{align}\label{eq:selection-flux}
W(r)=w\exp\left(-\int_0^r\frac{sH_1'(Y(s))}{2k_1(Y(s))}\,ds\right).
\end{align}
Thus we obtain
\begin{align*}
|w|e^{-d_2r^2/4}&\le|W(r)|\le|w|e^{-d_1r^2/4},\\
 Y_\infty(T,w)&=T+\int_0^\infty\frac{W}{k_1(Y)}\,dr,\qquad
 |Y_\infty-Y(r)|\lesssim |w| e^{-d_1r^2/8}.
\end{align*}
For $0\le r\le L$ and $|w_i|\le L$, Gronwall's inequality gives
\begin{align*}
|Y_1(r)-Y_2(r)|+|W_1(r)-W_2(r)|
 \le C_L(|Y_1(0)-Y_2(0)|+|w_1-w_2|).
\end{align*}
It follows that $Y_\infty\in C([T_1,T_2]\times\RR)$ and
\begin{align}\label{eq:selection-size}
(Y_\infty-T)w\ge0,\qquad |Y_\infty-T|\sim|w|.
\end{align}
With $\nu=w/|w|$ for $w\ne0$, we introduce the variables $\zeta=\nu(Y-T)$ and $J=|W|$.
In these variables, the system takes the form
\begin{align*}
\frac{dr}{d\zeta}=\frac{k_1(T+\nu\zeta)}{J},\qquad
 \frac{dJ}{d\zeta}=-\tfrac12 r H_1'(T+\nu\zeta).
\end{align*}
For fixed $(T,\nu)$, we compare two solutions with $J_2(0)>J_1(0)>0$. For $0<\zeta<\min_i|Y_{\infty,i}-T|$, we obtain
\begin{align*}
r_1-r_2&=\int_0^\zeta k_1(T+\nu s)\frac{J_2-J_1}{J_1J_2}\,ds>0,\\
 J_2-J_1&=J_2(0)-J_1(0)+\frac12\int_0^\zeta(r_1-r_2)H_1'(T+\nu s)\,ds
 \ge J_2(0)-J_1(0)>0.
\end{align*}
Since $J_i\to0$ as $\zeta\to|Y_{\infty,i}-T|$,
we conclude that $|Y_{\infty,2}-T|>|Y_{\infty,1}-T|$. This strict inequality and \eqref{eq:selection-size}
imply that there exists a unique $(w_-,w_+)\in C([T_1,T_2])^2$ such that
\begin{align*}
Y_\infty(T,w_-(T))&=\theta_*,\quad Y_\infty(T,w_+(T))=\theta^*,\\
 w_-(T_1)+w_+(T_1)&>0,\qquad w_-(T_2)+w_+(T_2)<0.
\end{align*}
By continuity, we have $w_-(T)+w_+(T)=0$ for some $T_1<T<T_2$.
Taking $w=w_\pm(T)$ for $\pm\xi\ge0$ in \eqref{eq:thermal-ivp}, we have
\begin{align*}
\theta^C(\xi)&=Y(|\xi|)\in[T_1,T_2],\qquad
 k(T)(\theta^C)'(0+) = w_+(T)=-w_-(T)=k(T)(\theta^C)'(0-).
\end{align*}
Therefore $\theta^C$ satisfies \eqref{eq:thermal}. We combine \eqref{eq:selection-flux} and
\eqref{eq:selection-size} with the identity
\begin{align*}
k(\theta^C)(\theta^C)''=-k'(\theta^C)((\theta^C)')^2-\xi H'(\theta^C)(\theta^C)'/2,
\end{align*}
which gives \eqref{eq:contact-gaussian} and
$|\theta_*-T|\sim|w_-(T)|=|w_+(T)|\sim|\theta^*-T|$.

To prove uniqueness, we consider two solutions $Y_1,Y_2>0$ of \eqref{eq:thermal}.
Since $0<\inf Y_i\le\sup Y_i<\infty$, the preceding argument
gives \eqref{eq:contact-gaussian} for each $Y_i$. We define
\begin{align*}
m=H(Y_1)-H(Y_2),\qquad l=\int_{Y_2}^{Y_1} k(y)\,dy .
\end{align*}
The profile equation and the positivity of the coefficients give $l''=-\xi m'/2$, $lm\ge0$ and $|l|\sim |m|$.
For $h>0$, integration by parts yields
\begin{align*}
\int_{\RR}\frac{l\,l''}{\sqrt{l^2+h^2}}\,d\xi
 =-\int_{\RR}\frac{h^2(l')^2}{(l^2+h^2)^{3/2}}\,d\xi\le0 .
\end{align*}
Passing to the limit as $h\to0$ and using \eqref{eq:contact-gaussian}, we obtain
\begin{align*}
0\ge-\tfrac12\int_{\RR}\xi(|m|)'\,d\xi
 =\tfrac12\int_{\RR}|m|\,d\xi .
\end{align*}
This proves that $Y_1=Y_2$.
\end{proof}

We next estimate the difference between the shock speed and the sound speed.

\begin{lemma}\label{lem:selection-gaps}
We assume that $\secondmiddle,\rightstate$ are neutral states satisfying the three equalities in
\eqref{eq:rh} with ${\delta_S}=v_+-v^*>0$ and $\sigma\ge c(v_+,\theta_+)$. We set
\begin{align*}
\begin{aligned}
 f(t)&=P_{vv}(v^*+\delta_S t,S(v^*,\theta^*)),\\
 m_3&=\min_{0\le t\le1}(-P_{vvv}(v^*+\delta_S t,S(v^*,\theta^*))).
\end{aligned}
\end{align*}
Then we have $c(v^*,\theta^*)>\sigma$ and $\int_0^1 t(1-t)f(t)\,dt>0$.
More precisely, we have
\begin{align*}
 \frac{c^2(v^*,\theta^*)-\sigma^2}{{\delta_S}}
 &=\int_0^1(1-t)\left(1-\frac{(\gamma-1)\delta_S t}{2v_++(\gamma-1)\delta_S}\right)f(t)\,dt\\
 &\ge \left(3-\frac{(\gamma-1)\delta_S}{2v_++(\gamma-1)\delta_S}\right)\int_0^1 t(1-t)f(t)\,dt+\frac{m_3{\delta_S}}{12}.
\end{align*}
\end{lemma}

\begin{proof}
By \eqref{eq:rh}, we have
\begin{align}\label{eq:selection-jumps}
\begin{aligned}
P(v^*,\theta^*)&=P(v_+,\theta_+)+\delta_S\sigma^2,\qquad
 u^*=u_++\delta_S\sigma,\\
 C_v(\theta^*-\theta_+)+G_{\bg}(v^*)-G_{\bg}(v_+)
 &=\tfrac{\delta_S}2(P(v^*,\theta^*)+P(v_+,\theta_+)).
\end{aligned}
\end{align}
We write $S^*=S(v^*,\theta^*)$.
Differentiating \eqref{eq:neutral} and using $S=C_v\log\theta+R\log v$, we obtain
\begin{align}\label{eq:neutral-thermodynamics}
 G_{\bg}'(v)=-p^\phi(v),\qquad
 d(C_v\theta+G_{\bg}(v))=\theta\,dS-P\,dv .
\end{align}
Using \eqref{eq:selection-jumps} and \eqref{eq:neutral-thermodynamics},
we integrate by parts to obtain
\begin{align}\label{eq:mean-pressure}
\begin{aligned}
\left(\frac{v_+}{\gamma-1}+\frac{\delta_S}{2}\right)
 (P(v_+,S^*)-P(v_+,\theta_+))
 &=\frac{\delta_S}{2}(P(v_+,S^*)+P(v^*,\theta^*))
 -\int_{v^*}^{v_+}P(v,S^*)\,dv\\
 &=\frac{\delta_S^3}{2}\int_0^1 t(1-t)f(t)\,dt .
\end{aligned}
\end{align}
It follows from \eqref{eq:mean-pressure} that
\begin{align*}
P(v_+,S^*)-P(v_+,\theta_+)&=\frac{(\gamma-1)\delta_S^3}{2v_++(\gamma-1)\delta_S} \int_0^1 t(1-t)f(t)\,dt,\\
 \sigma^2&=\int_0^1 c^2(v^*+\delta_S t,S^*)\,dt+\frac{(\gamma-1)\delta_S^2}{2v_++(\gamma-1)\delta_S} \int_0^1 t(1-t)f(t)\,dt .
\end{align*}
We use the identities
\begin{align*}
\frac{d}{dt}c^2(v^*+\delta_S t,S^*)&=-\delta_S f(t),\\
 c^2(v_+,S^*)-c^2(v_+,\theta_+)&=\gamma(P(v_+,S^*)-P(v_+,\theta_+))/v_+,
\end{align*}
which yield
\begin{align*}
 \frac{\sigma^2-c^2(v_+,\theta_+)}{{\delta_S}}
 &=\int_0^1 t f(t)\,dt+\frac{(\gamma-1)\delta_S}{2v_++(\gamma-1)\delta_S}\left(1+\frac{\gamma\delta_S}{v_+}\right)\int_0^1 t(1-t)f(t)\,dt,\\
 \frac{c^2(v^*,\theta^*)-\sigma^2}{{\delta_S}}
 &=\int_0^1(1-t) f(t)\,dt-\frac{(\gamma-1)\delta_S}{2v_++(\gamma-1)\delta_S}\int_0^1 t(1-t)f(t)\,dt .
\end{align*}
Equation \eqref{eq:shocks-third} gives $-f'\ge m_3\delta_S>0$. Integration by parts yields
\begin{align*}
 3\int_0^1 t(1-t)f(t)\,dt-\int_0^1 t f(t)\,dt
 &=-\int_0^1 t^2(1-t)f'(t)\,dt\ge m_3{\delta_S}/12,\\
 \int_0^1(1-t)f(t)\,dt-3\int_0^1 t(1-t)f(t)\,dt
 &=-\int_0^1 t(1-t)^2f'(t)\,dt\ge m_3{\delta_S}/12.
\end{align*}
Combining these estimates, we find that
\begin{align*}
0\le\frac{\sigma^2-c^2(v_+,\theta_+)}{\delta_S}
 \le\left(3+\frac{(\gamma-1)\delta_S}{2v_++(\gamma-1)\delta_S}\left(1+\frac{\gamma\delta_S}{v_+}\right)\right)\int_0^1 t(1-t)f(t)\,dt-\frac{m_3\delta_S}{12}.
\end{align*}
It follows that $\int_0^1 t(1-t)f(t)\,dt>0$. We substitute the lower bound for
$\int_0^1(1-t)f(t)\,dt$ into the expression for
$(c^2(v^*,\theta^*)-\sigma^2)/\delta_S$ to complete the proof.
\end{proof}

We now show that the end states uniquely determine the intermediate states.

\begin{lemma}\label{thm:selection}
We assume that the end states in \eqref{eq:cauchy} are connected
as in \eqref{eq:wave-pattern} with
$0<\delta_S<2v_+/(\gamma+1)$.
Then the intermediate states $\firstmiddle$ and $\secondmiddle$ in
\eqref{eq:wave-pattern} are uniquely determined by the end states.
\end{lemma}

\begin{proof}
\eqref{eq:selection-fan} and \eqref{eq:selection-jumps} yield
\begin{align*}
p^m>P(v_+,\theta_+),\qquad u_*(P(v_+,\theta_+))>u_*(p^m)=u^*>u_+ .
\end{align*}
For $s=\sigma^2>c^2(v_+,\theta_+)$ and $0\le\delta_S<v_+$, we define
\begin{align*}
 p_R(\delta_S,s)=P(v_+,\theta_+)+\delta_S s-p^\phi(v_+-\delta_S).
\end{align*}
In view of \eqref{eq:selection-jumps}, we consider
\begin{align}\label{eq:shock-root}
\begin{aligned}
\mathcal R(\delta_S,s)
 &=\frac{(v_+-\delta_S)p_R}{\gamma-1}+G_{\bg}(v_+-\delta_S)-C_v\theta_+-G_{\bg}(v_+)\\
 &\quad-\delta_S P(v_+,\theta_+)-\tfrac12\delta_S^2 s=0,\\
 u_*(P(v_+,\theta_+)+\delta_S s)&=u_++\delta_S\sqrt{s},\qquad \delta_S>0,\qquad p_R>0.
\end{aligned}
\end{align}
\eqref{eq:selection-curvature} and \eqref{eq:shocks-third} yield
\begin{align*}
\partial_{\delta_S}p_R&=s+(p^\phi)'(v_+-\delta_S),\qquad
 \partial_{\delta_S}p_R(0,s)>0,\\
 \partial_{\delta_S}^3p_R&=(p^\phi)'''(v_+-\delta_S)<0,\qquad
 \lim_{\delta_S\to v_+}p_R=-\infty .
\end{align*}
It follows that $\{0\le\delta_S<v_+:p_R>0\}=[0,d)$ for some $0<d<v_+$.
\eqref{eq:neutral} yields
\begin{align}\label{eq:selection-residual}
 \begin{aligned}
 \mathcal R_{\delta_S}&=\frac{v_+-\delta_S}{\gamma-1}
 \left(s-\frac{\gamma p_R}{v_+-\delta_S}+(p^\phi)'(v_+-\delta_S)\right),\\
 \mathcal R_s&=\frac{\delta_S(2v_+-(\gamma+1)\delta_S)}{2(\gamma-1)}.
 \end{aligned}
\end{align}
The two pressures satisfy
\begin{align*}
  P(v_+,\theta_+)&=P(v_+,S(v_+,\theta_+)),\\
 \left.\frac{d}{dt}\big(P(v_+,\theta_+)+ts-P(v_+-t,S(v_+,\theta_+))\big)\right|_{t=0}
 &=s-c^2(v_+,\theta_+)>0,\\
 P(v_+,\theta_+)+ds&<P(v_+-d,S(v_+,\theta_+)),
\end{align*}
which imply that there exists $\delta_{S,1}\in(0,d)$ such that
\begin{align*}
 P(v_+,\theta_+)+\delta_{S,1}s&=P(v_+-\delta_{S,1},S(v_+,\theta_+)),\\
 P(v_+,\theta_+)+ts&>P(v_+-t,S(v_+,\theta_+))\quad(0<t<\delta_{S,1}).
\end{align*}
\eqref{eq:neutral} and \eqref{eq:selection-residual} yield
\begin{align*}
\mathcal R(0,s)&=0,\qquad \mathcal R_{\delta_S}(0,s)>0,
 \\ \mathcal R(\delta_{S,1},s)&=-\int_0^{\delta_{S,1}}\big(P(v_+,\theta_+)+ts-P(v_+-t,S(v_+,\theta_+))\big)\,dt<0 .
\end{align*}
For any $\delta_S\in(0,d)$ such that $\mathcal R(\delta_S,s)=0$,
we apply Lemma~\ref{lem:selection-gaps} with
$(v^*,u^*,\theta^*)=(v_+-\delta_S,u_++\delta_S\sqrt{s},(v_+-\delta_S)p_R/R)$ to obtain
\begin{align*}
\mathcal R_{\delta_S}=\frac{v^*}{\gamma-1}(s-c^2(v^*,\theta^*))<0 .
\end{align*}
Thus there exists a unique $\delta_S(s)\in(0,d)$ such that
$\mathcal R(\delta_S(s),s)=0$. Since $\mathcal R_{\delta_S}<0$ at $\delta_S(s)$,
we have $\delta_S\in C^1$. Differentiating with respect to $s$,
we obtain
\begin{align*}
\frac{d\delta_S}{ds}
 =-\frac{\mathcal R_s}{\mathcal R_{\delta_S}}
 =-\frac{\delta_S(2v_+-(\gamma+1)\delta_S)}{2(\gamma-1)\mathcal R_{\delta_S}} .
\end{align*}
For $s_0$ such that $0<\delta_S(s_0)<2v_+/(\gamma+1)$, we have
\begin{align*}
&2v_+-(\gamma+1)\delta_S(s)\\
&\quad=(2v_+-(\gamma+1)\delta_S(s_0))
 \exp\left(\int_{s_0}^s\frac{(\gamma+1)\delta_S(t)}
 {2(\gamma-1)\mathcal R_{\delta_S}(\delta_S(t),t)}\,dt\right)>0 .
\end{align*}
It follows that $\delta_S'(s)>0$. Using \eqref{eq:selection-fan}, we obtain
\begin{align*}
\frac{d}{ds}u_*(P(v_+,\theta_+)+s\delta_S)
 &=u_*'(P(v_+,\theta_+)+s\delta_S)(\delta_S+s\delta_S')<0,\\
 \frac{d}{ds}(u_++\delta_S\sqrt{s})&=\delta_S'\sqrt{s}+\frac{\delta_S}{2\sqrt{s}}>0 .
\end{align*}
The assumed wave pattern gives existence, and the two sides vary in opposite directions. Thus exactly one pair $(\delta_S,s)$ satisfies \eqref{eq:shock-root}.
Lemma~\ref{lem:fan-contact} and \eqref{eq:selection-jumps} therefore
determine a unique pair $(\firstmiddle,\secondmiddle)$ satisfying \eqref{eq:wave-pattern}.
\end{proof}

For the $3$-shock in \eqref{eq:wave-pattern}, we set
\begin{align}\label{eq:scales}
\begin{aligned}
 &\gap=c(v^*,\theta^*)-\sigma,\quad
 \scaleg=c^2(v^*,\theta^*)-\sigma^2,\quad
 \acurv=\frac{\scaleg}{\delta_S},\quad
 \lambda=\frac{\sigma^2-c^2(v_+,\theta_+)}{\scaleg}.
\end{aligned}
\end{align}
When differentiating along the shock curve, we keep $\rightstate$ fixed
and take $\delta_S$ as the independent variable. In particular, we
write $P^*=P(v^*,\theta^*)$ and $S^*=S(v^*,\theta^*)$.

\begin{lemma}\label{lem:geometry}
We assume that the states lie in a fixed compact subset of the domain of
\eqref{eq:neutral}. For sufficiently weak strict $3$-shocks,
the quantity $\acurv$ defined in \eqref{eq:scales} satisfies
\begin{align*}
 \acurv\sim P_{vv}(v^*,\theta^*)\gtrsim\delta_S .
\end{align*}
Moreover, for fixed $\rightstate$, we have
\begin{align*}
 \begin{aligned}
  \frac{d P^*}{d\delta_S}+c(v^*,\theta^*)\frac{d u^*}{d\delta_S}&\gtrsim1,\\
  |\frac{d P^*}{d\delta_S}-c(v^*,\theta^*)\frac{d u^*}{d\delta_S}|
     +|\frac{d S^*}{d\delta_S}|&\lesssim\delta_S\gap .
 \end{aligned}
\end{align*}
We also consider the wave pattern \eqref{eq:wave-pattern} for sufficiently small $\sizew$.
With the reference state fixed as in Theorem~\ref{thm:main}, we have
$|\theta^*-\theta_*|\lesssim\acurv$.
\end{lemma}

\begin{proof}
By \eqref{eq:shocks-third}
and Lemma~\ref{lem:selection-gaps}, we have $m_3\gtrsim1$ and
\begin{align*}
0\le f(0)-f(t)&=-\int_0^t f'(s)\,ds\lesssim \delta_S t,\\
 0\le f(0)-6\int_0^1 t(1-t)f(t)\,dt&\lesssim\delta_S,\\
 2\int_0^1 t(1-t)f(t)\,dt+\frac{m_3\delta_S}{12}&\le\acurv\\
 & \le f(0)\int_0^1(1-t)\left(1-\frac{(\gamma-1)\delta_S t}{2v_++(\gamma-1)\delta_S}\right)\,dt\le f(0)/2.
\end{align*}
Hence we have
\begin{align*}
 \delta_S\lesssim\acurv\lesssim P_{vv}(v^*,\theta^*)=f(0)
 \lesssim\int_0^1t(1-t)f(t)\,dt+\delta_S\lesssim\acurv.
\end{align*}

Since $2v^*-(\gamma-1)\delta_S>0$,
we have $\mathcal R_s(\delta_S,\sigma^2)>0$ by \eqref{eq:selection-residual}. Differentiating \eqref{eq:selection-jumps}
with respect to $\delta_S$, we obtain
\begin{align*}
P^*+\theta^*\frac{d S^*}{d\delta_S}
 &=P(v_+,\theta_+)+\delta_S\sigma^2+\sigma\delta_S^2\frac{d\sigma}{d\delta_S}
 =P^*+\sigma\delta_S^2\frac{d\sigma}{d\delta_S},\\
 \sigma^2+2\sigma\delta_S\frac{d\sigma}{d\delta_S}
 &=\frac{dP^*}{d\delta_S}
 =c^2(v^*,\theta^*)+\frac{(\gamma-1)\theta^*}{v^*}\frac{dS^*}{d\delta_S}.
\end{align*}
Thus, by \eqref{eq:scales} and $\gap=O(\delta_S)$, we deduce that
\begin{align*}
\delta_S\frac{d\sigma}{d\delta_S}
 &=\frac{v^*\scaleg}{\sigma(2v^*-(\gamma-1)\delta_S)}
 =\gap+O(\delta_S\gap),\qquad
 \left|\frac{dS^*}{d\delta_S}\right|\lesssim\delta_S\gap .
\end{align*}
Since $du^*/d\delta_S=\sigma+\delta_S\,d\sigma/d\delta_S$, we have
\begin{align*}
\frac{dP^*}{d\delta_S}+c(v^*,\theta^*)\frac{du^*}{d\delta_S}
 &\ge\sigma^2+c(v^*,\theta^*)\sigma\gtrsim1,\\
 \frac{dP^*}{d\delta_S}-c(v^*,\theta^*)\frac{du^*}{d\delta_S}
 &=-\sigma\gap+(2\sigma-c(v^*,\theta^*))\delta_S\frac{d\sigma}{d\delta_S}\\
 &=-\gap^2+O(\delta_S\gap)=O(\delta_S\gap).
\end{align*}

By \eqref{eq:selection-isobar}, we obtain $|\theta^*-\theta_*|\lesssim\delta_C\le\sizew$.
If $\bg=0$, then \eqref{eq:selection-curvature} gives
\begin{align*}
 (v^*)^3P_{vv}(v^*,\theta^*)=\gamma(\gamma+1)R\theta^*+2\tau,\qquad \acurv\sim P_{vv}(v^*,\theta^*)\gtrsim1 .
\end{align*}
For $\bg>0$, we define $F(v)=v^3P_{vv}(v,\theta)$
along the isobar $P(v,\theta)=p^m$. Combining \eqref{eq:strengths} with Lemma~\ref{lem:fan-contact}, we obtain
\begin{align*}
|v^*-v^C(0)|+|v_*-v^C(0)|\le\delta_C,\qquad F(v^*)=(v^*)^3P_{vv}(v^*,\theta^*)>0 .
\end{align*}
If $F(v^C(0))<0$, continuity contradicts $F(v^*)>0$ for sufficiently
small $\sizew$. If $F(v^C(0))>0$, then $\acurv\gtrsim1$.
If $F(v^C(0))=0$, then $\bg v^C(0)>2/3$ by \eqref{eq:selection-curvature}.
Using \eqref{eq:selection-isobar} in the region $\bg v>2/3$, we obtain
\begin{align*}
 vF'(v)-F(v)&=\frac{\tau}{(1-\bg v)^3}
 \big(\gamma(\gamma+1)(1-\bg v)^2-6\bg^2v^2+6\bg v-2\big),\\
 \frac{d}{dv}\left(\frac{(1-\bg v)^3}{\tau}(vF'(v)-F(v))\right)
 &=\bg\big(-2\gamma(\gamma+1)(1-\bg v)-12\bg v+6\big)<0.
\end{align*}
If $F'(v^C(0))=0$, then $v^C(0)F''(v^C(0))<0$, so $F$ has a strict
local maximum of zero at $v^C(0)$, contrary to $F(v^*)>0$.
We conclude that $F'(v^C(0))\ne0$.
Lemma~\ref{lem:fan-contact} and \eqref{eq:selection-isobar} give
\begin{align*}
(v_*-v^C(0))(v^*-v^C(0))&<0,\\
 |\theta^*-\theta_*|&=|\theta_*-\theta^C(0)|+|\theta^*-\theta^C(0)|\\
 &\sim|\theta^*-\theta^C(0)|\sim |v^*-v^C(0)|\sim P_{vv}(v^*,\theta^*)\sim\acurv.
\end{align*}
\end{proof}

We next construct the viscous $3$-shock for $b=\bg$.

\begin{lemma}\label{thm:profile}
We assume that $b=\bg$ and that the end states lie in a fixed compact subset of
the domain of \eqref{eq:neutral}. We further assume that the three equalities in \eqref{eq:rh} hold with $c(v_+,\theta_+)\le\sigma<c(v^*,\theta^*)$
and $\delta_S>0$ sufficiently small. Then the following assertions hold.
\begin{enumerate}[label=\textup{(\roman*)},ref=(\roman*)]
\item\label{itm:profile-unique} There exists a small $C^2$ traveling wave
$Q=(V,U,\Theta,\Phi,E)$ of \eqref{eq:nsp} with the given
neutral limits and zero end fields. It is unique up to translation
among all $C^2$ traveling waves with these limits and $V,\Theta>0$.
We take $(V,U,\Theta,\Phi)=(v^S,u^S,\theta^S,\phi^S)$ with the
normalization \eqref{eq:shock-intro}.
\item We introduce the traveling coordinate $\xi=x-\sigma t$ and the normalized variable $r=(V-v^*)/\delta_S$, so that
$r(0)=1/2$. We set
\begin{align*}
 y=\scaleg\xi,\quad a=(1-\lambda)_+,\quad B_a(r)=r(1-r)(1-ar),\qquad
 D_v=\frac{\mu^*}{v^*}+\frac{\kappa^*}{v^*\theta^*}\left(\frac{p^*}{c(v^*,\theta^*)C_v}\right)^2 .
\end{align*}
Then we have $(\lambda-1)_+\lesssim\delta_S$, and $\scaleg\sim\delta_S^2$
if $\lambda\le1/3$. Moreover, we have
\begin{align*}
 K=V'=\big((c(v^*,\theta^*)D_v)^{-1}+O({\delta_S})\big){\delta_S}\scaleg B_a(r)>0,\qquad
 K'/K=\scaleg B_a'(r)/(c(v^*,\theta^*)D_v)+O({\delta_S}\scaleg).
\end{align*}
\item The profile satisfies
\begin{align*}
|(V'',U'',\Theta'',\Phi'')|+|E'|+|\Phi-\tfrac{\tau}{q}\log(1/V-\bg)|\lesssim\scaleg(\lambda+1-r)K,\qquad
 |\Phi'''|+|E''|+|E'''|\lesssim {\delta_S}\scaleg K .
\end{align*}
\item For some $c_0>0$, we have
\begin{align*}
 r\lesssim e^{c_0 y}\quad(y\le0),\qquad
 1-r\lesssim\frac{e^{-c_0\lambda y}}{1+y}\quad(y\ge0).
\end{align*}
On each half-line the $H^1$ norm of the difference between $Q$
and its end state is bounded by $C\delta_S/\sqrt{\scaleg}$.
\end{enumerate}
\end{lemma}

\begin{proof}
We collect the shock parameters in the vector $\eta=(\secondmiddle,\delta_S)$.
When $\mu=\mu(\theta)$ and $\varepsilon_*\le1$, the bounds in \eqref{eq:mu-temperature} give
\begin{align*}
\left|\log\frac{\mu(\theta)}{\mu(\theta_-)}\right|
 \le\left|\int_{\theta_-}^{\theta}\frac{ds}{s}\right|,\qquad
 |\mu'(\theta)|\le\mu(\theta)/\theta .
\end{align*}
\eqref{eq:selection-jumps} yields
\begin{align*}
u_+&=u^*-\sigma\delta_S,\qquad \sigma^2=-[P]/\delta_S,\\
 (C_v+\delta_S R/(2v_+))\theta_+
 &=C_v\theta^*-[G_{\bg}]-\tfrac{\delta_S}{2}(P^*+p^\phi(v_+)).
\end{align*}
Combining Taylor's formula with \eqref{eq:mean-pressure}, we obtain
\begin{align*}
P(v_+,S^*)-P(v_+,\theta_+)&=O(\delta_S^3(|P_{vv}(v^*,\theta^*)|+\delta_S)),\\
 f(t)&=P_{vv}(v^*,\theta^*)+\delta_S tP_{vvv}(v^*,\theta^*)+O(\delta_S^2).
\end{align*}
We now use \eqref{eq:scales} and Lemma~\ref{lem:selection-gaps} to deduce that
\begin{align}\label{eq:shocks-gaps}
\begin{aligned}
 \acurv&=\tfrac12 P_{vv}(v^*,\theta^*)+\tfrac16\delta_S P_{vvv}(v^*,\theta^*)
 +O(\delta_S(|P_{vv}(v^*,\theta^*)|+\delta_S)),\\
 \lambda\acurv&=\tfrac12 P_{vv}(v^*,\theta^*)+\tfrac13\delta_S P_{vvv}(v^*,\theta^*)
 +O(\delta_S(|P_{vv}(v^*,\theta^*)|+\delta_S)).
\end{aligned}
\end{align}
Equations \eqref{eq:shocks-third} and \eqref{eq:shocks-gaps} imply that, for $\lambda=0$,
\begin{align*}
|P_{vv}(v^*,\theta^*)|&\lesssim\delta_S,\\
 P_{vv}(v^*,\theta^*)&=-2\delta_S P_{vvv}(v^*,\theta^*)/3+O(\delta_S^2),\\
 \acurv&=-\delta_S P_{vvv}(v^*,\theta^*)/6+O(\delta_S^2).
\end{align*}
Combining this estimate with Lemma~\ref{lem:geometry}, we conclude that, for $\lambda\ge0$,
\begin{align*}
\acurv&\sim P_{vv}(v^*,\theta^*)\gtrsim\delta_S,\\
 (1-\lambda)\acurv&=-\delta_S P_{vvv}(v^*,\theta^*)/6+O(\delta_S\acurv),\\
 (\lambda-1)_+&\lesssim\delta_S,\qquad
 \scaleg\sim\delta_S^2\quad(0\le\lambda\le1/3).
\end{align*}
With $l=V-v^*$, we define the temperature and the residual along the shock curve by
\begin{align}\label{eq:shocks-curve}
\begin{aligned}
 C_v(\theta_e(V)-\theta^*)
   &=-P(v^*,\theta^*)l+\sigma^2l^2/2-G_{\bg}(V)+G_{\bg}(v^*),\\
 J(l)&=P(V,\theta_e(V))-P(v^*,\theta^*)+\sigma^2l .
\end{aligned}
\end{align}
For $S_e=S(V,\theta_e(V))$, equations \eqref{eq:neutral} and \eqref{eq:shocks-curve} give
\begin{align*}
\theta_e\partial_l S_e&=C_v\partial_V\theta_e+p(V,\theta_e)=J,\qquad
 J_l=P_v+\sigma^2+P_S J/\theta_e,\\
 J(0)&=J(\delta_S)=0,\quad J_l(0)=-\scaleg,\quad J_l(\delta_S)=\lambda\scaleg,\\
 J_{ll}&=P_{vv}(V,\theta_e)+O(|J|+|J_l|),\qquad
 |J_{ll}(0)|\lesssim\acurv,\quad |J_{lll}|+|J_{llll}|\lesssim1 .
\end{align*}
Since $[P]/\delta_S=\int_0^1\partial_{\delta_S}[P](t\delta_S)\,dt$,
for fixed $r\in[0,1]$, we have
\begin{align*}
|\partial_\eta\partial_r^2 J(\delta_S r,\eta)|
 &\lesssim\delta_S(\acurv+\delta_S)+\delta_S^2\lesssim\scaleg,\\
 \partial_\eta J(0,\eta)&=\partial_\eta[J(\delta_S,\eta)]=0,\qquad
 |J_l(l)-J_l(\delta_S)|\lesssim\acurv\delta_S(1-r) .
\end{align*}
These estimates imply
\begin{align}\label{eq:shocks-curve-bounds}
 |J_{ll}|\lesssim\acurv,\qquad
 |J_l|\lesssim\scaleg(\lambda+1-r),\qquad
 |J|\lesssim {\delta_S}\scaleg,\qquad
 |\partial_\eta J(\delta_S r,\eta)|\lesssim\scaleg r(1-r) .
\end{align}
To estimate the error in the cubic approximation, we set $f_1(r)=-J(\delta_S r)/(\delta_S\scaleg)-B_{1-\lambda}(r)$.
Since $f_1(0)=f_1'(0)=f_1(1)=f_1'(1)=0$, Taylor's formula gives
\begin{align*}
\|f_1^{(4)}\|_{L^\infty(0,1)}&\lesssim\delta_S^3/\scaleg\lesssim\delta_S,\\
 \tfrac12 f_1''(0)+\tfrac16 f_1'''(0)&=O(\delta_S),\qquad
 f_1''(0)+\tfrac12 f_1'''(0)=O(\delta_S),\\
 \sum_{j=0}^3\|\partial_r^j f_1\|_{L^\infty(0,1)}&\lesssim\delta_S,\qquad
 |f_1(r)|\lesssim\delta_S r^2(1-r)^2 .
\end{align*}
Using $B_{1-\lambda}-B_a=(\lambda-1)_+r^2(1-r)$,
$B_a\sim r(1-r)(\lambda+1-r)$ and \eqref{eq:shocks-curve-bounds}, we obtain
\begin{align}\label{eq:shocks-cubic}
\begin{aligned}
 -J({\delta_S}r)&={\delta_S}\scaleg B_a(r)(1+O({\delta_S})),&
 -J_l({\delta_S}r)&=\scaleg(B_a'(r)+O({\delta_S})),\\
 P_{vv}(V,\theta_e)&=2\acurv(1+a-3ar)+O(\scaleg).
\end{aligned}
\end{align}

We write $\Pi_e=\Pi-p$ and $\mathcal G=q\Phi-V\Pi_e$.
\eqref{eq:nsp} yields
\begin{align}\label{eq:shock-field}
U=u^*-\sigma l,\qquad \Phi'=VE,\qquad
 \varepsilon E'=q[V(e^{q\Phi/\tau}+\bg)-1].
\end{align}
It follows from \eqref{eq:shock-field} that
\begin{align*}
\Pi_e'&=q(e^{q\Phi/\tau}+\bg)\Phi'-\varepsilon EE'=qE,\qquad
 \mathcal G'=-\Pi_e V',\\
 \mathcal G(V,\tfrac{\tau}{q}\log(1/V-\bg),0)&=G_{\bg}(V),\qquad
 (\partial_\Phi\mathcal G,\partial_E\mathcal G)(V,\tfrac{\tau}{q}\log(1/V-\bg),0)=(0,0).
\end{align*}
Integrating \eqref{eq:nsp} and using \eqref{eq:shocks-curve}, we obtain
\begin{align}\label{eq:shocks-integrals}
\begin{aligned}
 \sigma\frac{\mu}{V}l'&=-(p+\Pi_e-P(v^*,\theta^*)+\sigma^2l),\\
 \frac{\kappa}{V}\Theta'&=-\sigma\big[C_v(\Theta-\theta_e(V))+\mathcal G-G_{\bg}(V)\big].
\end{aligned}
\end{align}
Indeed, we have
\begin{align*}
(\frac{\mu}{V}U'+\sigma U-\Pi)'&=0,\qquad
 \lim_{\xi\to-\infty}U'=\lim_{\xi\to-\infty}(U(\xi+1)-U(\xi))=0,\\
 [C_v(\Theta-\theta_e)+\mathcal G-G_{\bg}]'
 &=C_v\Theta'+(P^*-\sigma^2l-\Pi_e)l'
 =C_v\Theta'+(p+\sigma\frac{\mu}{V}l')l',\\
 (\frac{\kappa}{V}\Theta')'&=-\sigma[C_v\Theta'+(p+\sigma\frac{\mu}{V}l')l'],\qquad
 \lim_{\xi\to-\infty}\Theta'=0 .
\end{align*}
To express the profile equations as a first-order system, we introduce
\begin{align*}
W=(\Theta-\theta_e(V),\Phi-\tfrac{\tau}{q}\log(1/V-\bg),E)^t,\qquad
 \mathcal L(V,W_2)=\frac{q^2(1-\bg V)}{\varepsilon\tau}\int_0^1 e^{qsW_2/\tau}\,ds .
\end{align*}
Equations \eqref{eq:shock-field} and \eqref{eq:shocks-integrals} then give
\begin{align*}
\sigma\frac{\mu}{V}l'&=-J-\tfrac RV W_1-(\Pi_e-p^\phi(V)),\\
 W_1'&=-\frac{\sigma V}{\kappa}(C_vW_1+\mathcal G-G_{\bg}(V))-\theta_e'(V)l',\\
 W_2'&=VE+\frac{\tau l'}{qV(1-\bg V)},\qquad W_3'=\mathcal L(V,W_2)W_2 .
\end{align*}
Using $h(l,W)-h(l,0)=\int_0^1\partial_W h(l,tW)\,dt\, W$
for $h=\Pi_e,\mathcal G$, we obtain
\begin{align}\label{eq:shocks-system}
 l'=\mathcal A_1 W+\mathcal A_2 J,\qquad
 W'=M W+\mathcal M_1 J,
\end{align}
where $\mathcal A_1,\mathcal A_2,M,\mathcal M_1$ are $C^1$ in $(l,W,\eta)$.

We denote the coefficients at the reference state by $(\mathcal A_1^*,\mathcal A_2^*,M^*,\mathcal M_1^*)=
(\mathcal A_1,\mathcal A_2,M,\mathcal M_1)|_{l=W=\delta_S=0}$.
At $(v,\theta)=(v^*,\theta^*)$, we substitute the mode $e^{w\xi}(\widetilde l,\widetilde\Theta,\widetilde\Phi,\widetilde E)$
into the linearization of \eqref{eq:shock-field} and \eqref{eq:shocks-integrals} to obtain
\begin{align*}
(cC_v+\kappa w/v)\widetilde\Theta&=-cp\,\widetilde l,\quad
 (w^2-\omega_f^2)\widetilde\Phi=q\,\widetilde l/\varepsilon,\quad
 v\widetilde E=w\widetilde\Phi,\quad
 \omega_f^2=\frac{q^2v^2(1/v-\bg)}{\varepsilon\tau},\\
 0&=(\frac{c\mu w}{v}+c^2-p/v)\widetilde l+R\widetilde\Theta/v+q\widetilde\Phi/v .
\end{align*}
We define the scalar function
\begin{align*}
L(w)&=\frac{c\mu w}{v}+c^2-p/v-\frac{Rcp}{v(cC_v+\kappa w/v)}
                  +\frac{q^2}{\varepsilon v(w^2-\omega_f^2)} .
\end{align*}
For $w=i\beta_1$, $\beta_1\in\RR$, we have $L(w)\widetilde l=0$, $L(0)=0$, $L'(0)=cD_v>0$ and
\begin{align*}
\frac{L(i\beta_1)-L(-i\beta_1)}{2i}
 =\beta_1\left(\frac{c\mu}{v}+\frac{Rcp\kappa}{v^2|cC_v+i\beta_1\kappa/v|^2}\right).
\end{align*}
At $l=W=\delta_S=0$, we have $J_l(0)=0$. It follows from \eqref{eq:shocks-system} that
\begin{align*}
 M^*h=0\quad&\Rightarrow\quad h_2=0,\quad h_3=-\frac{\tau\mathcal A_1^*h}{qv^2(1-\bg v)},\quad
 h_1=\frac{\kappa p\mathcal A_1^*h}{vcC_v^2},\\
 \frac{c\mu}{v}\mathcal A_1^*h&=-Rh_1/v,\qquad cD_v\mathcal A_1^*h=0,\qquad h=0.
\end{align*}
We conclude that, for some $\nu>0$,
\begin{align*}
\left.\partial_{(l,W)}(l',W')\right|_{l=W=\delta_S=0}
 =\begin{pmatrix}0&\mathcal A_1^*\\0&M^*\end{pmatrix},\qquad
 M^*h=wh,\quad h\ne0\quad\Rightarrow\quad |w+\bar w|\ge8\nu .
\end{align*}
For $W'=0$ and $(\mathcal A_1,\mathcal A_2,M,\mathcal M_1)=
(\mathcal A_1^*,\mathcal A_2^*,M^*,\mathcal M_1^*)$, we have
\begin{align*}
W_2=0,\qquad E=-\frac{\tau l'}{qv^2(1-\bg v)},\qquad W_1=\frac{\kappa p l'}{vcC_v^2},\qquad
 \frac{c\mu}{v} l'=-J-RW_1/v .
\end{align*}
Eliminating the auxiliary variables, we obtain
\begin{align}\label{eq:shocks-coefficient}
 \mathcal A_2^*-\mathcal A_1^*(M^*)^{-1}\mathcal M_1^*
   =-1/(c(v^*,\theta^*)D_v).
\end{align}

We fix a reference parameter $\widehat\eta=(\widehat v^*,\widehat u^*,\widehat\theta^*,\widehat\delta_S)$ with
$0<\widehat\delta_S\ll\varrho\ll1$. We restrict the parameters to $|\eta-\widehat\eta|<\widehat\delta_S/2$
and introduce the scaled variables $(r,w_1)=(l,W)/\delta_S$. We now write $(\mathcal A_1^*,M^*)=
(\mathcal A_1,M)|_{l=W=0,\,\eta=(\widehat v^*,\widehat u^*,\widehat\theta^*,0)}$. For $Y_0=(r,w_1)$, we define
\begin{align*}
h&=1-\chi(\widehat\delta_S |Y_0|/\varrho-1),\\
 F_1&=h\big((\mathcal A_1-\mathcal A_1^*)w_1+\mathcal A_2J/\delta_S\big),\qquad
 F_2=h\big((M-M^*)w_1+\mathcal M_1J/\delta_S\big).
\end{align*}
For $\widehat\delta_S |Y_0|\le2\varrho$, we have
\begin{align*}
|l|+|W|+|\mathcal A_1-\mathcal A_1^*|+|M-M^*|+|J_l|&\lesssim\varrho,\qquad
 |J|\lesssim \varrho |l|,\\
 |\partial_{Y_0} h|&\lesssim\widehat\delta_S/\varrho,\qquad
 |\partial_{Y_0}(\mathcal A_1,\mathcal A_2,M,\mathcal M_1)|\lesssim\delta_S .
\end{align*}
These bounds give $|\partial_{Y_0} F_i|\lesssim\varrho$ and $|\partial_\eta F_i|\le C_{\widehat\delta_S}$
for $i=1,2$. We consider the modified system
\begin{align}\label{eq:shock-cut}
r'=\mathcal A_1^* w_1+F_1,\qquad w_1'=M^*w_1+F_2,\qquad r(0)=r_0.
\end{align}
We choose $L>2\|M^*\|+8\nu+1$, define the contours
$\Gamma_\pm=\partial\{w:3\nu<\pm(w+\bar w)/2<L,\ |w-\bar w|<2L\}$ and set
\begin{align*}
G_1(\xi)&=\frac{\pm1}{2\pi i}\int_{\Gamma_\mp}e^{w\xi}(wI_3-M^*)^{-1}\,dw
 \quad(\pm\xi>0),\qquad \mathcal U f=G_1*f .
\end{align*}
The kernel and the associated convolution operator satisfy
\begin{align*}
|G_1(\xi)|&\lesssim e^{-3\nu|\xi|},\qquad
 G_1'=M^*G_1\quad(\xi\ne0),\qquad G_1(0+)-G_1(0-)=I_3,\\
 (\mathcal U f)'&=M^*\mathcal U f+f,\qquad
 \mathcal U(f'-M^*f)=f
\end{align*}
for $f\in C^1$ with $e^{-2\nu|\xi|}(|f|+|f'|)$ bounded.
For $j=1,2$, we define the weighted norm and the corresponding space by
\begin{align*}
\|f\|_{\mathcal B_j}=\sup_{\xi\in\RR}e^{-j\nu|\xi|}|f(\xi)|,\qquad
 \mathcal B_j=\{Y_0\in C(\RR):\|Y_0\|_{\mathcal B_j}<\infty\}.
\end{align*}
The two integral operators satisfy
\begin{align*}
\|\mathcal U f\|_{\mathcal B_j}&\le C\|f\|_{\mathcal B_j}\int_\RR e^{-(3-j)\nu|s|}\,ds,\qquad
 \left\|\int_0^\xi f(s)\,ds\right\|_{\mathcal B_j}\le\frac1{j\nu}\|f\|_{\mathcal B_j},
\end{align*}
so \eqref{eq:shock-cut} is equivalent to
\begin{align}\label{eq:shock-fp}
Y_0=T(Y_0,r_0,\eta)=
 \left(r_0+\int_0^\xi(\mathcal A_1^*\mathcal U F_2+F_1)(s)\,ds,\ \mathcal U F_2\right).
\end{align}
We write $F_i(s)=F_i(Y_0(s),\eta)$ in this equation. The bounds on the derivatives give
\begin{align*}
\|T(Y_0,r_0,\eta)-T(\widetilde Y_0,r_0,\eta)\|_{\mathcal B_j}
 \le C\varrho\|Y_0-\widetilde Y_0\|_{\mathcal B_j}\le\tfrac12\|Y_0-\widetilde Y_0\|_{\mathcal B_j},
\end{align*}
so $T$ is a contraction on $\mathcal B_j$. Consequently, $T$ has a unique fixed point
$Y_0\in \mathcal B_1\subset \mathcal B_2$.

We write $z=(r_0,\eta)$ and consider the linear equation $Y=T_{Y_0}Y+T_z$,
where
\begin{align*}
 T_{Y_0}Y+T_z&=\left(\partial_zr_0+
 \int_0^\xi(\mathcal A_1^*\mathcal U f_2+f_1)(s)\,ds,\ \mathcal U f_2\right),\\
 f_i&=\partial_{Y_0}F_i(Y_0,\eta)Y+\partial_\eta F_i(Y_0,\eta)\partial_z\eta,\qquad i=1,2.
\end{align*}
\eqref{eq:shock-fp} yields
\begin{align*}
\|Y_0(z+h)-Y_0\|_{\mathcal B_1}&\le C_{\widehat\delta_S}|h|,\qquad
 \|Y\|_{\mathcal B_1}\le C_{\widehat\delta_S},\qquad \|T_{Y_0}Y\|_{\mathcal B_j}\le\tfrac12\|Y\|_{\mathcal B_j} .
\end{align*}
We define the Taylor remainders by
\begin{align*}
 R_i&=F_i(Y_0(z+h),\eta(z+h))-F_i(Y_0,\eta)\\ &\quad-\partial_{Y_0}F_i(Y_0,\eta)(Y_0(z+h)-Y_0)
 -\partial_\eta F_i(Y_0,\eta)(\eta(z+h)-\eta).
\end{align*}
For any $A>0$, Taylor's formula and the preceding bounds give
\begin{align*}
\sup_{|\xi|\le A}|R_i|/|h|&\to0\quad(h\to0),\qquad
 \sup_{|\xi|>A}e^{-2\nu|\xi|}|R_i|/|h|\le C_{\widehat\delta_S}e^{-\nu A}.
\end{align*}
We therefore obtain
\begin{align*}
\frac{\|Y_0(z+h)-Y_0-Yh\|_{\mathcal B_2}}{|h|}
 &\le C\sum_{i=1}^2\frac{\|R_i\|_{\mathcal B_2}}{|h|}\to0\quad(h\to0),\\
 \|Y(z+h)-Y(z)\|_{\mathcal B_2}
 &\le 2\|(T_{Y_0}(Y_0(z+h),z+h)-T_{Y_0}(Y_0,z))Y\|_{\mathcal B_2}\\
 &\quad+2\|T_z(Y_0(z+h),z+h)-T_z(Y_0,z)\|_{\mathcal B_2}\to0 .
\end{align*}
Thus $Y_0(\xi,z),Y_0'(\xi,z)$ are $C^1$ in $z$ for each fixed $\xi$.
Since $Y_0(\cdot+\xi,z)\in \mathcal B_1$, uniqueness in \eqref{eq:shock-fp} implies
\begin{align}\label{eq:shock-invariance}
W_g(r_0,\eta)=\delta_S w_1(0,z),\qquad
 W_g(r(\xi,z),\eta)=\delta_S w_1(\xi,z),\qquad W_g(0,\eta)=W_g(1,\eta)=0 .
\end{align}
The derivative obtained in $\mathcal B_2$ is the solution of the linear
equation above in $\mathcal B_1$, by uniqueness in $\mathcal B_2$.
For the $r_0$ derivative the inhomogeneous term is $(1,0)$.
Using the contraction bound in $\mathcal B_1$ and then the second
component of \eqref{eq:shock-fp}, we obtain
\begin{align*}
\|\partial_{r_0}Y_0\|_{\mathcal B_1}&\lesssim1,\qquad
 \|\partial_{r_0}w_1\|_{\mathcal B_1}\lesssim\varrho,\qquad
 |H_g|=|\delta_S^{-1}\partial_r W_g|\lesssim\varrho .
\end{align*}
For $0\le r\le1$, we have $\widehat\delta_S|(r,W_g/\delta_S)|<\varrho$.
By \eqref{eq:shocks-system} and \eqref{eq:shock-invariance}, we have $W'=H_g l'$ and
\begin{align}\label{eq:shock-reduction}
W_g=(H_g\mathcal A_1-M)^{-1}(\mathcal M_1-H_g\mathcal A_2)J,\qquad
 |W_g|\lesssim |J| .
\end{align}
Combining \eqref{eq:shocks-coefficient} and \eqref{eq:shocks-cubic} at $\eta=\widehat\eta$,
we find that $l'=-((c(v^*,\theta^*)D_v)^{-1}+O(\varrho))J$. This yields
\begin{align}\label{eq:shocks-flow}
 r'=F(r,\eta)\sim\scaleg r(1-r)(\lambda+1-r).
\end{align}
Separating variables, we obtain
\begin{align}\label{eq:shock-time}
\xi=\int_{1/2}^r\frac{ds}{F(s,\eta)},\qquad
 \int_0^{1/2}\frac{ds}{F(s,\eta)}=\int_{1/2}^1\frac{ds}{F(s,\eta)}=+\infty .
\end{align}
It follows from \eqref{eq:shocks-system} that $Q\in C^2$.
If $Q$ satisfies \eqref{eq:shock-field} and \eqref{eq:shocks-integrals} with $|l|+|W|\le\varrho/2$ and $r(\xi_0)=1/2$,
then the translate $Y_0(\cdot+\xi_0)\in \mathcal B_1$ satisfies \eqref{eq:shock-fp} with $r_0=1/2$.
Uniqueness of the fixed point gives $Y_0(\cdot+\xi_0)=Y_0(\cdot,1/2,\eta)$.

We next prove the derivative estimates
\begin{align}\label{eq:shocks-graph}
\begin{aligned}
 |\partial_r W_g|+{\delta_S}|F_r|&\lesssim {\delta_S}\scaleg(\lambda+1-r),\\
 |\partial_\eta W_g(r,\eta)|+{\delta_S}|\partial_\eta F(r,\eta)|
    &\lesssim\scaleg r(1-r) .
\end{aligned}
\end{align}
For $r(0)=r_0\in(0,1)$, we combine \eqref{eq:shocks-flow} and \eqref{eq:shocks-curve-bounds} to obtain
\begin{align*}
|(\log r)'|+|(\log(1-r))'|+|(\log(\lambda+1-r))'|&\lesssim\scaleg,\\
 |\partial_r F_2|&\lesssim\delta_S |w_1|+|J|+|J_l|
 \lesssim\scaleg(\lambda+1-r),\qquad |\partial_{w_1} F_2|\lesssim\delta_S .
\end{align*}
Since $\lambda+1-r(\xi)\le(\lambda+1-r_0)e^{C\scaleg|\xi|}$,
differentiating \eqref{eq:shock-fp} gives
\begin{align*}
 \|e^{-2\nu|\xi|}\partial_{r_0}w_1\|_{L^\infty}
 &\lesssim \scaleg(\lambda+1-r_0)
 \|e^{-\nu|\xi|}\partial_{r_0}r\|_{L^\infty}\\
 &\quad+\delta_S\|e^{-2\nu|\xi|}\partial_{r_0}w_1\|_{L^\infty}.
\end{align*}
This gives $|\partial_r W_g|\lesssim\delta_S\scaleg(\lambda+1-r)$.
Similarly, for $i=1,2$, we have
\begin{align*}
|\partial_\eta F_i|&\lesssim |w_1|+
 \frac{|\partial_\eta J(\delta_S r,\eta)|}{\delta_S}
 +\frac{|J|}{\delta_S^2}\lesssim\frac{\scaleg}{\delta_S}r(1-r),\\
 \|\partial_\eta Y_0\|_{\mathcal B_1}&\lesssim\sum_{i=1}^2\|\partial_\eta F_i\|_{\mathcal B_1}
 \lesssim\frac{\scaleg}{\delta_S}r_0(1-r_0),\\
 |\partial_\eta W_g(r_0,\eta)|&\le |w_1(0)|+\delta_S|\partial_\eta w_1(0)|
 \lesssim\scaleg r_0(1-r_0).
\end{align*}
Differentiating $\delta_S F=\mathcal A_1W_g+\mathcal A_2J$,
we obtain \eqref{eq:shocks-graph}.

Since $H_g=O(\scaleg)=O(\delta_S)$, we combine \eqref{eq:shock-reduction},
\eqref{eq:shocks-coefficient} and \eqref{eq:shocks-cubic} to obtain
\begin{align*}
K&=-\big((c(v^*,\theta^*)D_v)^{-1}+O(\delta_S)\big)J
 =\big((c(v^*,\theta^*)D_v)^{-1}+O(\delta_S)\big)\delta_S\scaleg B_a(r)>0,\\
 |W'|+|K'|&\lesssim\scaleg(\lambda+1-r)K,\qquad
 |W_2|\lesssim |E'|\lesssim\scaleg(\lambda+1-r)K .
\end{align*}
By \eqref{eq:shocks-system}, we have $|M'|+|\mathcal M_1'|+|\mathcal A_1'|+|\mathcal A_2'|\lesssim K$ and
\begin{align*}
|W''|&\lesssim |W'|+|J_l|K+K(|W|+|J|)\lesssim\scaleg(\lambda+1-r)K,\\
 |(V'',U'',\Theta'',\Phi'')|&\lesssim |W''|+K^2+|K'|\lesssim\scaleg(\lambda+1-r)K .
\end{align*}
To isolate the leading term in the derivative, we set
\begin{align*}
H_f=-(M^*)^{-1}\mathcal M_1^* J_l K,\qquad Z_f=W'-H_f .
\end{align*}
Differentiating \eqref{eq:shocks-system}, we obtain
\begin{align*}
|H_f'|&\lesssim\acurv K^2+\scaleg^2 K\lesssim\delta_S\scaleg K,\\
 Z_f'-M^*Z_f&=(M-M^*)W'+(\mathcal M_1-\mathcal M_1^*)J_l K
 +M'W+\mathcal M_1' J-H_f'=O(\delta_S\scaleg K).
\end{align*}
Since $K(s)\le K(\xi)e^{C\scaleg|s-\xi|}$, we obtain
\begin{align*}
|Z_f(\xi)|&=|\mathcal U(Z_f'-M^*Z_f)(\xi)|
 \lesssim\delta_S\scaleg K(\xi)\int_\RR e^{-(3\nu-C\scaleg)|\xi-s|}\,ds
 \lesssim\delta_S\scaleg K(\xi),\\
 |W''|&\le |Z_f'|+|H_f'|\lesssim\delta_S\scaleg K.
\end{align*}
Combining this estimate with \eqref{eq:shocks-coefficient} and \eqref{eq:shocks-cubic}, we obtain
\begin{align*}
K'&=\mathcal A_1^*H_f+\mathcal A_2^*J_l K+O(\delta_S\scaleg K)
 =\frac{\scaleg B_a'(r)K}{c(v^*,\theta^*)D_v}+O(\delta_S\scaleg K),\\
 |E'''|&=|\mathcal L W_2''+2\mathcal L' W_2'+\mathcal L'' W_2|
 \lesssim|W''|+K(|W_2'|+|W_2|)\lesssim\delta_S\scaleg K,\\
 |\Phi'''|&=|K'E+2KE'+VE''|\lesssim\delta_S\scaleg K .
\end{align*}
This proves \textup{(ii)} and \textup{(iii)}.

To prove \textup{(iv)}, we use \eqref{eq:shocks-flow} to obtain
\begin{align*}
r'/r&\ge c_0\scaleg\quad(\xi\le0),\qquad
 r'\ge c_0\scaleg(1-r)(\lambda+1-r)\quad(\xi\ge0),\\
 r(\xi)&\le\tfrac12e^{c_0y}\quad(y\le0),\qquad
 1-r(\xi)\le (1-r(\xi/2))e^{-c_0\lambda y/2}
 \le\frac{e^{-c_0\lambda y/2}}{2+c_0 y/2}\quad(y\ge0).
\end{align*}
We conclude that, for some $c_0>0$,
\begin{align}\label{eq:shocks-tails}
 K\lesssim {\delta_S}\scaleg
 \begin{cases}
 e^{-c_0|y|},& y\le0,\\
 (1+y)^{-2}e^{-c_0\lambda y},&y\ge0 .
 \end{cases}
\end{align}
Since $|W|\lesssim K$, the estimates in \eqref{eq:shocks-tails} give
\begin{align*}
&\int_{-\infty}^0 |Q-Q(-\infty)|^2\,d\xi+
 \int_0^\infty |Q-Q(+\infty)|^2\,d\xi\\
 &\qquad\lesssim\delta_S^2\left(\int_{-\infty}^0r^2\,d\xi+\int_0^\infty (1-r)^2\,d\xi\right)
 \lesssim\delta_S^2/\scaleg,\qquad
 \int_\RR |Q'|^2\,d\xi\lesssim\delta_S\sup K .
\end{align*}

Finally, we prove \textup{(i)}. For any $Q$ as in \textup{(i)},
we use \eqref{eq:nsp} and \eqref{eq:shock-field} to obtain
\begin{align*}
-\sigma S'&=\frac{1}{\Theta}\left(\frac{\kappa\Theta'}{V}\right)'
 +\frac{\mu(U')^2}{V\Theta},\qquad
 \mathcal A=\sigma S+\frac{\kappa\Theta'}{V\Theta},\\
 \mathcal A'&=-\frac{\kappa(\Theta')^2}{V\Theta^2}-\frac{\mu(U')^2}{V\Theta}\le0 .
\end{align*}
Since $\Theta(\xi+1)-\Theta(\xi)\to0$ as $\xi\to\pm\infty$,
there exists $\xi_j^\pm\in[\pm j,\pm j+1]$ such that $\Theta'(\xi_j^\pm)\to0$.
It follows that $\mathcal A(\pm\infty)=\sigma S(\pm\infty)$.
Equation \eqref{eq:selection-jumps} gives $|[P]|+|[\theta]|+|[S]|\lesssim\delta_S$. We thus obtain
\begin{align}\label{eq:shocks-dissipation}
\begin{aligned}
 &\sigma S(v_+,\theta_+)\le\mathcal A(\xi)\le\sigma S(v^*,\theta^*),\\
 &\int_{\RR}\left(\frac{\kappa(\Theta')^2}{V\Theta^2}
                +\frac{\mu(U')^2}{V\Theta}\right)\,d\xi
       =\sigma(S(v^*,\theta^*)-S(v_+,\theta_+))\to0\qquad({\delta_S}\to0).
\end{aligned}
\end{align}
Moreover, by \eqref{eq:shocks-integrals}, we have
\begin{align}\label{eq:shocks-momentum}
 U-u^*=-\sigma(V-v^*),\qquad
 \frac{\mu U'}{V}=\sigma^2(V-v^*)+\Pi-P(v^*,\theta^*) .
\end{align}

We argue by contradiction. We assume that $\delta_{S,j}\to0$ and that the corresponding profiles $Q_j=(V_j,U_j,\Theta_j,\Phi_j,E_j)$ satisfy
$\sup_\xi|Q_j(\xi)-Q_j(-\infty)|\ge\varrho_1>0$.
Since $c(v_{+,j},\theta_{+,j})\le\sigma_j<c(v_j^*,\theta_j^*)$,
there exists $j_k\to\infty$ such that
\begin{align*}
(v_{j_k}^*,u_{j_k}^*,\theta_{j_k}^*),\ (v_{+,j_k},u_{+,j_k},\theta_{+,j_k})\to (v_m,u_m,\theta_m),
 \qquad \sigma_{j_k}\to c_m=c(v_m,\theta_m)
\end{align*}
as $k\to\infty$. We write $j=j_k$, set $S_m=S(v_m,\theta_m)$ and define
\begin{align*}
J_m(v)=P(v,S_m)-P(v_m,\theta_m)
                    +c_m^2(v-v_m).
\end{align*}
\eqref{eq:shocks-third} yields
\begin{align*}
J_m(v_m)=J_m'(v_m)=0,\qquad J_m'''(v_m)=P_{vvv}(v_m,\theta_m)<0.
\end{align*}
Taylor's formula then gives $J_m(v)\ne0$ for $0<|v-v_m|\le2\varrho$
with $0<\varrho<\varrho_1$ sufficiently small. We choose $\xi_j$ such that
\begin{align*}
|Q_j(\xi_j)-Q_j(-\infty)|=\varrho,\qquad
 |Q_j(\xi)-Q_j(-\infty)|<\varrho\quad(\xi<\xi_j).
\end{align*}
We replace $Q_j(\xi)$ by $Q_j(\xi+\xi_j)$. Equations \eqref{eq:shocks-dissipation}
and \eqref{eq:shocks-momentum} then imply that, for $-1\le \xi\le0$,
\begin{align*}
|(V_j,U_j,\Theta_j)(\xi)-(V_j,U_j,\Theta_j)(0)|
 &\lesssim\|(U_j',\Theta_j')\|_{L^2(-1,0)}\to0,\\
 |\mathcal A_j-c_m S_m|&\to0,\qquad
 |\Phi_j'|+|E_j'|\lesssim1 .
\end{align*}
Passing to a further subsequence $j=j_k\to\infty$, we obtain
\begin{align*}
Q_j&\to(V_\infty,U_\infty,\Theta_\infty,\Phi_\infty,E_\infty)
 \quad\text{in } C([-1,0]),\qquad
 (V_\infty,U_\infty,\Theta_\infty)'=0,\\
 \frac{\kappa(\Theta_j)\Theta_j'}{V_j\Theta_j}&\to0,\qquad
 \frac{\mu_j U_j'}{V_j}\to0\quad\text{in }L^2(-1,0),\\ &
 \mu_j=\begin{cases}
 \mu(V_j),&\mu=\mu(v),\\
 \mu(\Theta_j),&\mu=\mu(\theta).
 \end{cases}
\end{align*}
Passing to the limit as $j\to\infty$ in \eqref{eq:shock-field} and \eqref{eq:shocks-momentum}, we obtain
\begin{align*}
S(V_\infty,\Theta_\infty)&=S_m,\qquad U_\infty-u_m=-c_m(V_\infty-v_m),\\
 \Phi_\infty'&=V_\infty E_\infty,\qquad
 \varepsilon E_\infty'=q[V_\infty(e^{q\Phi_\infty/\tau}+\bg)-1],\\
 \Pi_\infty&=P(v_m,\theta_m)-c_m^2(V_\infty-v_m),\qquad
 qE_\infty=(\Pi_\infty-p_\infty)'=0 .
\end{align*}
These identities imply that $\Phi_\infty=\tfrac{\tau}{q}\log(1/V_\infty-\bg)$, $J_m(V_\infty)=0$ and
$|V_\infty-v_m|\le\varrho$. We conclude that $V_\infty=v_m$, $\Theta_\infty=\theta_m$ and
$U_\infty=u_m$. This gives the contradiction
\begin{align*}
0<\varrho=|Q_j(0)-Q_j(-\infty)|\to0 .
\end{align*}
Thus, for sufficiently small $\delta_S$, every such profile satisfies $|l|+|W|\le\varrho/2$.
The uniqueness of the fixed point in \eqref{eq:shock-fp} and the inequality $V'>0$ now prove \textup{(i)}.
\end{proof}

Finally, we estimate the derivatives of the viscous shock profile
with respect to $\eta=(\secondmiddle,\delta_S)$.

\begin{lemma}\label{lem:profile-parameters}
Under the assumptions of Lemma~\ref{thm:profile}, we keep the transport
coefficients fixed. For each fixed $\xi$, the profile normalized by
\eqref{eq:shock-intro} is locally $C^1$ in $\eta$, with a $C^1$ extension
at $\lambda=0$. Moreover, we have
\begin{align*}
 |\partial_\eta(V,U,\Theta,\Phi)|\lesssim1,\qquad |\partial_\eta(V',U',\Theta',\Phi',E)|\lesssim\scaleg/(1+|y|).
\end{align*}
The derivatives of the differences from the corresponding end states
decay exponentially in $|y|$ for $y\le0$, and also for $y\ge0$ if
$\lambda\ge1/4$.
\end{lemma}

\begin{proof}
By \eqref{eq:shock-fp} and \eqref{eq:shock-invariance}, $W_g(r,\eta)$ and $F(r,\eta)$
are $C^1$ in $(r,\eta)$. Differentiating \eqref{eq:shock-time} with respect
to $\eta$ at fixed $\xi$, we obtain
\begin{align*}
\partial_\eta r(\xi,\eta)=F(r,\eta)\int_{1/2}^r
 \frac{\partial_\eta F(s,\eta)}{F(s,\eta)^2}\,ds .
\end{align*}
Combining \eqref{eq:shocks-flow} and \eqref{eq:shocks-graph}, we obtain
\begin{align*}
 {\delta_S}|\partial_\eta r(\xi,\eta)|\lesssim
 \begin{cases}
 r|\log(2r)|,& y\le0,\\[2pt]
 \displaystyle (1-r)(\lambda+1-r)\int_{1-r}^{1/2}
       \frac{ds}{s(\lambda+s)^2},&y\ge0 .
 \end{cases}
\end{align*}
For $y\ge0$, we have
\begin{align*}
(1-r)(\lambda+1-r)\int_{1-r}^{1/2}\frac{ds}{s(\lambda+s)^2}
 &\le\begin{cases}
 2(1-r)^2\int_{1-r}^\infty s^{-3}\,ds,&1-r\ge\lambda,\\
 2(1-r)\lambda\left(\lambda^{-2}\int_{1-r}^\lambda s^{-1}\,ds+
 \int_\lambda^\infty s^{-3}\,ds\right),&1-r<\lambda .
 \end{cases}
\end{align*}
These estimates imply $\delta_S|\partial_\eta r|\lesssim1$.
When $1-r<\lambda$, Lemma~\ref{thm:profile} gives
\begin{align*}
\delta_S|\partial_\eta r|&\lesssim \frac{1-r}{\lambda}(1+|\log \frac{1-r}{\lambda}|)\lesssim\sqrt{\frac{1-r}{\lambda}},\\
 \frac{1-r}{\lambda}&\lesssim\frac{e^{-c_0\lambda y}}{\lambda(1+y)},\\
 \delta_S(\lambda+1-r)|\partial_\eta r|&\lesssim\lambda\sqrt{\frac{1-r}{\lambda}}
 \lesssim(1+y)^{-1}.
\end{align*}
Since $1-r\lesssim(1+y)^{-1}$ for $y\ge0$ and $r|\log(2r)|\lesssim\sqrt r$
for $y\le0$, we obtain
\begin{align*}
\delta_S(\lambda+1-r)|\partial_\eta r|+r(1-r)&\lesssim(1+|y|)^{-1},\\
 \delta_S|\partial_\eta r|+r(1-r)&\lesssim e^{-c_0|y|/2}
 \quad(y\le0),\\
 \delta_S|\partial_\eta r|+r(1-r)&\lesssim e^{-c_0 y/2}\quad(y\ge0,\ \lambda\ge1/4)
\end{align*}
for some $c_0>0$. We apply \eqref{eq:shocks-curve-bounds} and \eqref{eq:shocks-graph} to each of the functions
$f=J(\delta_S r,\eta),W_g(r,\eta),\delta_S F(r,\eta)$ to obtain
\begin{align*}
|\partial_\eta[f(r(\xi,\eta),\eta)]|
 &\le|\partial_\eta f|+|\partial_r f||\partial_\eta r|
 \lesssim\scaleg\big(r(1-r)+\delta_S(\lambda+1-r)|\partial_\eta r|\big).
\end{align*}
Using \eqref{eq:shocks-system} and \eqref{eq:shock-field} together with the identities $\Theta=\theta_e(V)+W_1$ and
$\Phi=\tfrac{\tau}{q}\log(1/V-\bg)+W_2$, we obtain
\begin{align*}
|\partial_\eta V|&\le 2+\delta_S|\partial_\eta r|,\qquad
 |\partial_\eta(V,U,\Theta,\Phi)|\lesssim 1+|\partial_\eta V|,\\
 |\partial_\eta(V',U',\Theta',\Phi',E)|&\lesssim K+|\partial_\eta(K,W,J,W')|
 \lesssim\scaleg\big(r(1-r)+\delta_S(\lambda+1-r)|\partial_\eta r|\big).
\end{align*}
Similarly, since $V-v^*=\delta_S r$ and $V-v_+=-\delta_S(1-r)$, we have
\begin{align*}
|\partial_\eta(Q-Q(\pm\infty))|
 \lesssim r(1-r)+\delta_S|\partial_\eta r|\qquad(\pm y\ge0).
\end{align*}
This completes the proof.
\end{proof}

\section{Lower-order estimates}\label{sec:apriori}

We first estimate the energy and the term involving $b_x$ for equal end states.
For the three waves, we assume bounds on the derivatives and energy
estimates in the two exterior regions. We then derive an $L^2$ estimate
for the perturbation on the whole line.

In Sections~\ref{sec:apriori}--\ref{sec:proof}, $\epsilon_1$ tends to zero in the
given limit and norm. It may vary from line to line, with $\epsilon_1\ge0$
in upper bounds for absolute errors.
In iterated integrals, $\ell$ measures time from the left endpoint of the interval.
On $[t_b,n]$ we evaluate the integrand at $t=t_b+\ell$ and take $T=n-t_b$
unless $T$ denotes a temperature or a fixed time. In that case we write the duration explicitly.

We write $\state=(v,u,\theta,\phi,E)$. When $\leftstate=\rightstate=Z_e=(v_e,U,T)$,
we have $\splice=Z_e$. With $(V_s,\phi_s,F_s)$ as in Lemma~\ref{thm:layer}, we set
\begin{align*}
 r_e&=1/v_e,\quad \phi_e=\tfrac{\tau}{q}\log(r_e-\bg),\quad w=u-U,\\
 Z_s&=(V_s,U,T),\quad \state_e=(Z_e,\phi_e,0),\quad \state_s=(Z_s,\phi_s,F_s).
\end{align*}
\begin{align*}
 m&=\mu/v,\qquad J=\frac{\kappa\theta_x}{v\theta},
 \qquad D=\frac{mu_x^2}{\theta}+\frac{\kappa\theta_x^2}{v\theta^2}.
\end{align*}
For $z>0$ we use $\Phi(z)=z-1-\ln z$. We define
\begin{align*}
 \mathcal A&=\int\Big[w^2+\Phi(v/V_s)+\Phi(\theta/T)+vE^2\\
 &\hspace{10mm}+v\big[\tfrac{q}{\tau}(\phi-\phi_s)e^{q\phi/\tau}-e^{q\phi/\tau}+e^{q\phi_s/\tau}\big]\Big]\,dx,\\
 \mathcal E&=\int\Big[\tfrac12 w^2+RT \Phi(v/V_s)+C_vT \Phi(\theta/T)\\
 &\hspace{10mm}+\tau v\big[\tfrac{q}{\tau}(\phi-\phi_s)e^{q\phi/\tau}-e^{q\phi/\tau}+e^{q\phi_s/\tau}\big]\\
 &\hspace{10mm}+\tfrac{\varepsilon}{2}v(E-F_s)^2+
        \varepsilon(v-V_s)(E-F_s)F_s\Big]\,dx,\\
 J_b(a,t)&=\int_0^{t-a}\!\int_\RR qb_x(\phi(a+\ell,x)-\phi_s(x))w(a+\ell,x)\,dx\,d\ell .
\end{align*}

\begin{lemma}\label{lem:equal-continuation}
We consider a strong solution $\state$ of \eqref{eq:nsp} on $[a,t]$ with equal end states. This solution satisfies
\begin{align}\label{eq:equal-balance}
 \mathcal E(t)+T\int_0^{t-a}\!\int_\RR D(a+\ell,x)\,dx\,d\ell&=\mathcal E(a)+J_b(a,t).
\end{align}
Identity \eqref{eq:equal-balance} holds also for positive locally Lipschitz
$m=\mu/v$ and $\kappa=\kappa(\theta)$.
We now assume \eqref{eq:data}, $\amp\le1$ and the transport laws of Section~\ref{sec:intro}.
We fix an upper bound for $\|b-\bg\|_{L^2}$ and allow $Z_e$ to vary in a
compact subset of the neutral states in \eqref{eq:neutral}.
For $0\le\bg\le r_e/2$, we take the same compact set of fluid states for all $\bg$.
When $\mu=\mu(\theta)$, we also allow the temperature used for normalization to
vary in a compact interval in $(0,\infty)$. We assume that on $[0,t_f]$, for some $M\ge1$,
\begin{align*}
 \mathcal B(t_f)&\le M^2,\qquad
 \mathcal B(t)=\sup_{0\le s\le t}\mathcal A(s)+\int_0^t\!\!\int_\RR D(s,x)\,dx\,ds .
\end{align*}
We take $\amp$ sufficiently small depending on $M$, and then
$\varepsilon_*$ sufficiently small if $\mu=\mu(\theta)$. Then we have
\begin{align}\label{eq:equal-stop}
 \mathcal B(t)&\le C\big(1+\sup_{0\le s\le t}|J_b(0,s)|\big),\qquad 0\le t\le t_f .
\end{align}
The constant $C$ is independent of $M$. Both $C$ and the smallness conditions
are independent of $t_f$ and $\|b_x\|_{L^1}$.
\end{lemma}

\begin{proof}
For arbitrary end states, we divide $\eqref{eq:nsp}_3$ by $\theta$
and use $e=C_v\theta$ and $\eqref{eq:nsp}_1$ to obtain
\begin{align}\label{eq:transfer-entropy}
 S_t=C_v\theta_t/\theta+Ru_x/v=J_x+D
 =\left(\frac{\kappa\theta_x}{v\theta}\right)_x
 +\frac{\kappa\theta_x^2}{v\theta^2}+\frac{\mu u_x^2}{v\theta}.
\end{align}
For equal end states, the Boltzmann relation and \eqref{eq:nsp} give
\begin{align*}
 \varepsilon E_{xt}&=q[(e^{q\phi/\tau}+b)u_x+\tfrac{qv}{\tau}e^{q\phi/\tau}\phi_t],\\
 \varepsilon\int(\phi-\phi_s)_xE_t\,dx
 &=-q\int(\phi-\phi_s)[(e^{q\phi/\tau}+b)u_x+\tfrac{qv}{\tau}e^{q\phi/\tau}\phi_t]\,dx .
\end{align*}
Since $v_t=u_x$ and $\phi_x=vE$, we have
\begin{align*}
 &\partial_t\left[\tfrac{\varepsilon}{2}v(E-F_s)^2+
     \varepsilon(v-V_s)(E-F_s)F_s\right]\\
 &\qquad=\tfrac{\varepsilon}{2}u_x(E^2-F_s^2)+\varepsilon(\phi-\phi_s)_xE_t .
\end{align*}
Thus integration by parts yields
\begin{align}\label{eq:equal-electronic}
\begin{aligned}
 &\frac{d}{dt}\int\Big[\tau v\big[\tfrac{q}{\tau}(\phi-\phi_s)e^{q\phi/\tau}-e^{q\phi/\tau}+e^{q\phi_s/\tau}\big]\\
 &\qquad +\frac{\varepsilon}{2}v(E-F_s)^2+\varepsilon(v-V_s)(E-F_s)F_s\Big]dx\\
 &=-\int u_x\left[\tau(e^{q\phi/\tau}-e^{q\phi_s/\tau})+qb(\phi-\phi_s)
                     -\frac{\varepsilon}{2}(E^2-F_s^2)\right]dx\\
 &=q\int w(E-F_s)\,dx+q\int b_x(\phi-\phi_s)w\,dx .
\end{aligned}
\end{align}
Multiplying the mass, momentum and temperature equations by
$RT(1/V_s-1/v)$, $w$ and $1-T/\theta$, respectively, and using
$(RT/V_s)'=-qF_s$, we obtain
\begin{align}\label{eq:gas-balance}
\begin{aligned}
 &\frac{d}{dt}\int\left[\frac{w^2}{2}+RT\Phi(v/V_s)+C_vT\Phi(\theta/T)\right]dx\\
 &\qquad=-T\int D\,dx-q\int w(E-F_s)\,dx .
\end{aligned}
\end{align}
We add \eqref{eq:equal-electronic} and \eqref{eq:gas-balance} and integrate
over $[a,t]$ to obtain \eqref{eq:equal-balance}.
Lemma~\ref{thm:poisson} and $v_t=u_x$ give $(\phi_t,E_t)\in L^2_tH^1$.
The boundary terms vanish by approximation since $b_x\in L^1$ and
$(\phi-\phi_s)w\in L^\infty$. The quadratic bounds on a compact set
give continuity of $\mathcal A,\mathcal E$.

By Lemma~\ref{thm:layer}, we have $V_s,e^{q\phi_s/\tau}\sim1$ and
\begin{align*}
 \|(V_s-v_e,\phi_s-\phi_e,F_s)\|_{L^2}&\le C,\qquad
 \|(V_s-v_e,\phi_s-\phi_e,F_s)\|_{L^\infty}\le C\amp .
\end{align*}
Since $b+r_e-\bg\ge r_e-\bg$, for $v\sim1$ we apply
Lemma~\ref{thm:poisson} with constant electron density $r_e-\bg$ to obtain
\begin{align}\label{eq:fixed-field}
 \|(\phi-\phi_e,E)\|_{H^1}
 &\le C\|v-(b+r_e-\bg)^{-1}\|_{L^2}
 \le C\big(\|v-v_e\|_{L^2}+\|b-\bg\|_{L^2}\big).
\end{align}
The constant $C$ also depends on an upper bound for $\|v-v_e\|_{L^2}$.
For $0\le\bg\le r_e/2$, the comparison density is at least $r_e/2$,
so the bounds are uniform in $\bg$.
For equal end states, \eqref{eq:data} gives $\|\initialfluid-Z_e\|_{H^1}\le M_0$.
Combining this bound and \eqref{eq:fixed-field} with Taylor's formula, we obtain
\begin{align}\label{eq:initial-equal-energy}
 \mathcal A(0)+|\mathcal E(0)|&\le C .
\end{align}
Since $E_x\ge-q/\varepsilon$ by \eqref{eq:nsp}, for $E(x_0)\ne0$ we have
\begin{align*}
 I&=\begin{cases}
 [x_0,x_0+\varepsilon E(x_0)/(2q)],&E(x_0)>0,\\
 [x_0+\varepsilon E(x_0)/(2q),x_0],&E(x_0)<0,
 \end{cases}\\
 |E(x)|&\ge |E(x_0)|/2\quad(x\in I),\\
 \mathcal A&\ge\int_I\big[\Phi(v/V_s)+vE^2\big]\,dx
 \ge |I|\min\left\{\Phi(1/2),\tfrac18(\inf V_s)|E(x_0)|^2\right\}.
\end{align*}
Hence, since $v\le C(1+\Phi(v/V_s))$, we deduce that
\begin{align}\label{eq:equal-field-bound}
 \|E\|_{L^\infty}&\le C(1+\mathcal A),&
 \int vF_s^2\,dx&\le C(1+\amp^2\mathcal A).
\end{align}
By Young's inequality, we obtain
\begin{align*}
 &\frac{\varepsilon}2 v(E-F_s)^2+\varepsilon(v-V_s)(E-F_s)F_s\\
 &\qquad=\frac{\varepsilon}2 vE^2-\varepsilon V_s EF_s
                 +\varepsilon(V_s-v/2)F_s^2,\\
 \varepsilon\int_{v\ge(\inf V_s)/2} V_s|EF_s|\,dx
 &\le\frac{\varepsilon}4\int vE^2\,dx+C\int F_s^2\,dx,\\
 \varepsilon\int_{v<(\inf V_s)/2} V_s|EF_s|\,dx
 &\le C\amp\|E\|_{L^\infty}\int\Phi(v/V_s)\,dx
 \le C\amp(1+\mathcal A)\mathcal A .
\end{align*}
By \eqref{eq:equal-field-bound} and $\mathcal A\le M^2$, we take
$C(1+M^2)\amp$ sufficiently small and obtain
\begin{align*}
 \mathcal E&\ge c_1\mathcal A-C,\qquad c_1>0
\end{align*}
with $c_1,C$ independent of $M$. Hence \eqref{eq:equal-balance} and
\eqref{eq:initial-equal-energy} yield
\begin{align*}
 c_1\mathcal A(s)+T\int_0^s\!\!\int_\RR D(t,x)\,dx\,dt
 &\le C+|J_b(0,s)|,\qquad 0\le s\le t\le t_f .
\end{align*}
Taking $\sup_{0\le s\le t}$ for the first term and $s=t$ for the second gives \eqref{eq:equal-stop}.
\end{proof}

To estimate $J_b(a,d)$, we consider a strong solution $\state$ of
\eqref{eq:nsp} on $[a,d]$ with equal neutral end states. We allow
\begin{align*}
 b(\cdot+x_0)\quad(x_0\in\RR)\quad\text{or}\quad b=\bg,\qquad
 \mu/v=m(v,\theta),\quad \kappa=\kappa(\theta).
\end{align*}
We assume $m,\kappa$ are positive and locally Lipschitz.
The constants depend only on the physical parameters, the compact set of end states,
an upper bound for $\|b-\bg\|_{L^2}$ and uniform upper, positive lower and
Lipschitz bounds for $m,\kappa$ near the end states.
For $0\le\bg\le r_e/2$, we use the same bounds for all $\bg$.
We write $\|\cdot\|=\|\cdot\|_{L^2([a,d]\times\RR)}$ and set
\begin{align}\label{eq:equal-interval}
 \begin{aligned}
 \eta&=\amp+\sup_{[a,d]\times\RR}|\state-\state_s|,\qquad
 b_0=\|Z(a)-Z_s\|_{L^2} ,\\
 \mathcal N&=\sup_{a\le t\le d}\|Z-Z_s\|_{L^2}+\|(u_x,\theta_x)\| .
 \end{aligned}
\end{align}
For sufficiently small $\eta$, we choose a mollifier and define the operators as follows.
\begin{align*}
 &\varrho\in C^\infty_c(\RR),\quad \varrho(x)=0\quad(|x|>1),\quad\varrho(x)=\varrho(-x)\ge0,\quad\int\varrho\,dx=1,\\
 &A_L f=L^{-1}\varrho(\cdot/L)*f,\qquad \mathcal R=(1-\partial_{xx})^{-1}.
\end{align*}
In the following estimates we write $\bar f=A_1f$ for the functions to be
averaged, with the exception of $b$. We reserve $\bg$ for the constant in
\eqref{eq:background} and write $A_1b$ for the average of $b$.
We set
\begin{align*}
 y&=A_1\theta+\frac{\overline{w^2}-\bar w^2}{2C_v},\qquad
 \widetilde h=(Ry/v)_x+qE,\qquad
 \widehat r=1/v+\frac{\partial_x\mathcal R\widetilde h}{Ry},
 \qquad k_0=q\phi/\tau+(Ry/\tau)\log\widehat r .
\end{align*}
We choose $r_\infty>\bg$ to satisfy
$\log(r_\infty-\bg)+(Ry/\tau)\log r_\infty=k_0$.
We write $P_0=P(v_e,T)$, $\pi=P(1/r_\infty,y)-P_0$,
$z=(\pi,y)$ and $z_0=(0,T)$.
We denote by $(V^s,\Phi^s,F^s)(x,z)$ the stationary solution at $(P_0+\pi,y)$
with neutral limit $(V_\infty,\Phi_\infty,0)$. The symbol $'$ denotes $\partial_x$ at fixed $z$. We set
\begin{align}\label{eq:equal-norms}
 \mathcal N_1&=\mathcal N+\sup_x\|w(\cdot,x)\|_{L^2(a,d)}+\sup_x\|\pi(\cdot,x)\|_{L^2(a,d)},
 \qquad \mathcal D=(\mathcal N\mathcal N_1)^{1/2}.
\end{align}
We write $S_\infty=C_v\log y+R\log V_\infty$, $S_0=S_\infty(z_0)$ and
$D_s=R\log(V^s/V_\infty)$.

\begin{lemma}\label{lem:equal-traces}
With the notation of \eqref{eq:equal-interval} and \eqref{eq:equal-norms},
there exists $\eta_0>0$ independent of $M\ge1$ such that
$\eta\le\eta_0$ and $\mathcal N\le M$ imply
\begin{align}\label{eq:trace-common}
 \sup_x\|(w,\pi)(\cdot,x)\|_{L^2([a,d])}
 \le C_M\mathcal N,\qquad \mathcal N_1\le C_M\mathcal N .
\end{align}
On $(-\infty,0]$, suppose that for some fixed $M\ge1$ we have
$\eta\le\eta_0$ and $\mathcal N\le M$ on every $[a,0]$ with $a<0$.
Suppose also that $Z-Z_s$ is uniformly continuous in $t$ with values in $L^2$.
If $\|\state(t)-\state_s\|_{L^\infty}\to0$ as $t\to-\infty$, then
$\|Z(t)-Z_s\|_{L^2}\to0$ as $t\to-\infty$.
\end{lemma}

\begin{proof}
For small $\eta$ we first show that $z$ is well defined and
$\|z-z_0\|_{L^2}\le C\|Z-Z_s\|_{L^2}$ at each time. We also prove
\begin{align}
 \|(y_x,y_t,\theta-y,z_t)\|&\le C\mathcal N,\nonumber\\
 \|w_t\|_{L^2_tH^{-1}}+\|(z_x,v-V^s,\phi-\Phi^s,E-F^s)\|
 &\le C\mathcal D .\label{eq:equal-reconstruction}
\end{align}
With $B_e=q(1/(RT)+(1-\bg v_e)/\tau)$ and
$\mathcal R_e=B_ev_e(-\tfrac{\varepsilon}{q}\partial_{xx}+B_ev_e)^{-1}$,
we have
\begin{align}\label{eq:equal-field}
 \left\|\phi_x-(\Phi^s)'-\frac{v_e}{RT B_e}\mathcal R_e
       \big[(mu_x)_x-w_t-Rr_e\theta_x\big]\right\|\le C\eta\mathcal D .
\end{align}

Since $\mathcal R(1-\partial_{xx})=1$, we have
\begin{align}\label{eq:density-average}
 Ry\widehat r
 &=Ry/v+\partial_{xx}\mathcal R(Ry/v)+q\partial_x\mathcal R E
 =\mathcal R(Ry/v)+q\partial_x\mathcal R E .
\end{align}
Both kernels belong to $L^1$. Lemma~\ref{thm:layer} implies that
$\widetilde h=0$, $\widehat r=1/V_s$ and $k_0$ is constant at $\state_s$.
For $r>\bg$, $r>0$, \eqref{eq:neutral} gives
\begin{align*}
 \frac{d}{dr}\left(\log(r-\bg)+\frac{Ry}{\tau}\log r\right)
 &=\frac1{r-\bg}+\frac{Ry}{\tau r}>0,\\
 \frac{d}{dr}P(1/r,y)&=Ry+\frac{\tau r}{r-\bg}>0 .
\end{align*}
Since $r_e-\bg\ge r_e/2$ for $0\le\bg\le r_e/2$, both derivatives
have uniform positive lower and upper bounds near $(r_e,T)$ in this case.
Thus, for $\eta$ sufficiently small, the parameters range over a compact
set, $\sup|z-z_0|\le C\sup|\state-\state_s|$ and $\mathcal N_1<\infty$
on any finite interval.
With $\Pi_c^s$ evaluated on this family,
Lemma~\ref{thm:layer}\,\textup{(ii)}--\ref{itm:layer-pressure} gives
\begin{align*}
 V^s-V_\infty,D_s&=O(\HH),\qquad \Pi_c^s-P_0-\pi=O(\HH^2)
\end{align*}
also under parameter differentiation, and
$(\Pi_c^s)'=-q(b-\bg)(\Phi^s)'$, $\|\HH\|_{L^2}\le C$ and $\|\HH\|_{L^\infty}\le C\eta$.

Lemma~\ref{thm:poisson} gives
\begin{align*}
 \|(\phi-\phi_s,E-F_s)\|_{H^1}&\le C\|v-V_s\|_{L^2},&
 \|(\phi_t,E_t)\|_{L^2_tH^1}&\le C\mathcal N .
\end{align*}
We subtract the stationary identity from \eqref{eq:density-average}
and use the bound on $w$ to estimate $z-z_0$.
Spatial translations satisfy
\begin{align*}
 \|(\theta,w)(t,x+l)-(\theta,w)(t,x)\|
 \le |l|\|(\theta_x,u_x)\|\le |l|\mathcal N,
\end{align*}
which gives the bounds for $\theta-y$ and $y_x$. Equation \eqref{eq:nsp} then yields
\begin{align*}
 C_v y_t(x)={}&\partial_x\overline{\kappa\theta_x/v}(x)
 +\int\varrho'(x-s)(w(s)-\bar w(x))(mu_x-p)(s)\,ds\\
 &-q\int\varrho(x-s)(w(s)-\bar w(x))E(s)\,ds .
\end{align*}
By spatial differences and \eqref{eq:nsp}, we obtain
\begin{align*}
 \|y_t\|&\le C\|(\theta_x,u_x)\|+C\int_{-1}^1\|w(t,x+l)-w(t,x)\|\,dl\le C\mathcal N,\\
 \|z_t\|&\le C(\|y_t\|+\|\phi_t\|+\|v_t\|+\|E_t\|)\le C\mathcal N .
\end{align*}
Multiplying $w_t=\partial_x(mu_x+Ry/v-p)-\widetilde h$ by $\mathcal R w_t$ and integrating by parts gives
\begin{align*}
 \|w_t\|_{L^2_tH^{-1}}^2
 &\le C\mathcal N\|w_t\|_{L^2_tH^{-1}}-\left[\int\widetilde h\,\mathcal R w\,dx\right]_a^d
\\
 &\quad-\int_0^{d-a}\!\int_\RR (Ry/v)_t(\mathcal Rw)_x\,dx\,d\ell+q\int_0^{d-a}\!\int_\RR E_t\mathcal Rw\,dx\,d\ell,\\
 \left|\int\widetilde h\,\mathcal Rw\,dx\right|
 &\le C\|(Ry/v-RT/V_s,E-F_s)\|_{L^2}\|w\|_{L^2}\le C\mathcal N^2,\\
 \|(Ry/v)_t\|\|(\mathcal Rw)_x\|&\le C(\|y_t\|+\|u_x\|)\|u_x\|\le C\mathcal N^2 .
\end{align*}
\eqref{eq:nsp} yields
\begin{align*}
 qE_t&=\partial_x\big[q(e^{q\phi/\tau}+\bg)\phi_t-\varepsilon E E_t\big]
              +q(b-\bg)\phi_{xt}.
\end{align*}
The kernel of $\mathcal R$ is $e^{-|x|}/2$. Its explicit form gives
\begin{align*}
 \|(b-\bg)\mathcal Rw\|&\le\|b-\bg\|_{L^2}\sup_x\|w(\cdot,x)\|_{L^2(a,d)},\\
 \left|q\int_0^{d-a}\!\int_\RR E_t\mathcal Rw\,dx\,d\ell\right|
 &\le C\mathcal N\|(\mathcal Rw)_x\|
    +q\|\phi_{xt}\|\|(b-\bg)\mathcal Rw\|
 \le C(\mathcal N^2+\mathcal N\mathcal N_1).
\end{align*}
By the definition of the $H^{-1}$ norm and Young's inequality, we obtain
\begin{align*}
 \|(w_t,\widetilde h)\|_{L^2_tH^{-1}}&\le C\mathcal D .
\end{align*}

We set $g_1=\partial_x\mathcal R\widetilde h$.
Taking the Fourier transform, we obtain $\|(g_1,\mathcal R\widetilde h)\|\le C\mathcal D$.
Since $(Ry\widehat r)_x=\mathcal R\widetilde h-qE$, we have
\begin{align*}
 (k_0)_x&=\frac{\mathcal R\widetilde h}{\tau\widehat r}
 +\frac q\tau(v-1/\widehat r)E+
 \frac R\tau(\log\widehat r-1)y_x .
\end{align*}
This bounds $z_x$. For $\psi=\phi-\Phi^s$ and $f=E-F^s$ the
stationary formula for $k_0$ yields
\begin{align*}
 v&=\big[(V^s)^{-1}e^{-q\psi/(Ry)}-g_1/(Ry)\big]^{-1},
 \qquad v-V^s=a_3\psi+a_4g_1 ,
\end{align*}
where integration along the segment from $(0,0)$ to $(\psi,g_1)$ gives
$a_3=qv_e/(RT)+O(\eta)$ and $a_4=v_e^2/(RT)+O(\eta)$.
We have $g_1=Ry(\widehat r-1/v)=O(\eta)$ pointwise. By \eqref{eq:poisson-pair}, we obtain
\begin{align}\label{eq:field-deviation}
\begin{aligned}
 \psi_x&=v f+F^s(v-V^s)-\Phi^s_z z_x,\\
 \tfrac{\varepsilon}{q} f_x&=(e^{q\phi/\tau}+b)(v-V^s)+V^s(e^{q\phi/\tau}-e^{q\Phi^s/\tau})-\tfrac{\varepsilon}{q} F^s_z z_x .
\end{aligned}
\end{align}
The layer bounds give $(\psi,f)\in H^1$ at each time.
Integrating $(\psi f)_x$ in \eqref{eq:field-deviation} and using $v-V^s=a_3\psi+a_4g_1$, we obtain
\begin{align*}
 c\|(\psi,f)\|^2
 &\le C\eta\|\psi\|\|f\|+C\|(g_1,z_x)\|\|(\psi,f)\|.
\end{align*}
This proves \eqref{eq:equal-reconstruction} for small $\eta$.

Up to errors bounded by $C\eta\mathcal D$ in norm, \eqref{eq:field-deviation} reduces to
\begin{align}\label{eq:field-linear}
 \psi_x&=v_e f-\frac{\Phi_{\infty,k_0}}{\tau r_e}
             (\mathcal R\widetilde h-Rr_e y_x),\qquad
 \tfrac{\varepsilon}{q} f_x=B_e\psi+\tfrac{v_e}{RT} g_1 .
\end{align}
Indeed, in the $(k_0,y)$ coordinates at the end state, we have
\begin{align*}
 \Phi_{\infty,k_0}&=\frac{\tau r_e}{q(r_e+(RT/\tau)(r_e-\bg))},\qquad
 \Phi_{\infty,y}=-(R/\tau)\log r_e\,\Phi_{\infty,k_0}.
\end{align*}
We substitute $(k_0)_x$ above and use $F_z^s=O(\eta)$.
Differentiating the second relation in \eqref{eq:field-linear} and using the first, we get
\begin{align*}
 (-\tfrac{\varepsilon}{q}\partial_{xx}+B_ev_e)f&=\tfrac{v_e}{RT}(\widetilde h-Rr_e y_x)
\end{align*}
up to an $L^2_tH^{-1}$ error of size $C\eta\mathcal D$, since
$B_e\Phi_{\infty,k_0}/(\tau r_e)=\tfrac{v_e}{RT}$ and
\begin{align*}
 (1-\partial_{xx})\mathcal R=1.
\end{align*}
Moreover, we have
\begin{align*}
 \widetilde h-Rr_e y_x-(p_x+qE-Rr_e\theta_x)
 &=\partial_x[R(y-\theta)(1/v-r_e)],\\
 \|R(y-\theta)(1/v-r_e)\|&\le C\eta\mathcal D,\\
 \phi_x-(\Phi^s)'&=vf+F^s(v-V^s).
\end{align*}
The inverse is bounded from $H^{-1}$ to $H^1$. Hence $\eqref{eq:nsp}_2$ gives \eqref{eq:equal-field}.

We now prove \eqref{eq:trace-common}.

We write $P^n(v,S)=P(v,\exp((S-R\log v)/C_v))$ and define
$(v^n,\theta^n)=(v^n(l,s),\theta^n(l,s))$ by
\begin{align*}
 P(v^n,\theta^n)=P_0+l,\qquad S(v^n,\theta^n)=S_0+s .
\end{align*}
By \eqref{eq:neutral}, we have
\begin{align*}
 \left.\frac{\partial P}{\partial v}\right|_\theta
 =&\;-\frac{1}{v^2}\left(R\theta+\frac{\tau}{1-\bg v}\right),\qquad
 \left.\frac{\partial P}{\partial\theta}\right|_v=\frac{R}{v},\\
 \det\frac{\partial(P,S)}{\partial(v,\theta)}
 =&\;-\frac{C_v}{v^2\theta}\left(\gamma R\theta+\frac{\tau}{1-\bg v}\right)<0 .
\end{align*}
The inverse function theorem gives smooth functions $v^n,\theta^n$ with
\begin{align*}
 v^n_l=&\;-\frac{(v^n)^2}{\gamma R\theta^n+\tau/(1-\bg v^n)}<0,\qquad
 \theta^n_s=\frac{\theta^n}{C_v}
 \frac{R\theta^n+\tau/(1-\bg v^n)}{\gamma R\theta^n+\tau/(1-\bg v^n)}>0 .
\end{align*}
We set
\begin{align*}
 f_0(l)&=v_e-v^n(l,0),\qquad g_0(s)=v^n(0,s)-v_e,\qquad
 h_0(y)=S_\infty(0,y)-S_0 .
\end{align*}
Then we have $f_0'>0$. For $P=P_0,P_0+\pi$, we set
\begin{align*}
 d_0&=v-v_e-(V^s-V_\infty)(x,0,y),& h_1&=S-S_0-D_s(x,0,y),\\
 d_z&=v-v_e-(V^s-V_\infty)(x,z),& h_z&=S-S_0-D_s(x,z),\\
 d_2&=\overline{d_0}-g_0(\overline{h_1}).
\end{align*}
Lemma~\ref{thm:layer}, \eqref{eq:equal-norms} and \eqref{eq:equal-reconstruction} give
\begin{align*}
 \|(d_z,h_z)-(V_\infty(z)-v_e,S_\infty(z)-S_0)\|&\le C\mathcal D,\\
 \|(d_z,h_z)(t,x+l)-(d_z,h_z)(t,x)\|&\le C(1+|l|)\mathcal D,\\
 |(d_0,h_1)-(d_z,h_z)|&\le C\HH|\pi|,\qquad \|\HH\pi\|\le C\mathcal N_1 .
\end{align*}
For $f=d_z,h_z,d_0,h_1$, we have
\begin{align*}
 \|f(t)\|_{L^2}\le C\|Z-Z_s\|_{L^2},\qquad \|f\|_{L^\infty}\le C\sup|\state-\state_s| .
\end{align*}
Since $\int\varrho'=0$, we obtain
\begin{align}
 &\|(d_0-\overline{d_0},h_1-\overline{h_1},(\overline{d_0})_x,(\overline{h_1})_x)\|
 +\|\bar\pi-P^n(v_e+\overline{d_0},S_0+\overline{h_1})+P_0\|\le C\mathcal N_1 ,
 \label{eq:equal-smoothed}\\
 &\sup_x\|d_2(\cdot,x)\|_{L^2(a,d)}+
 \sup_{|l|\le1}\sup_x\|\overline{h_1}(\cdot,x)-h_0(y(\cdot,x+l))\|_{L^2(a,d)}
 \le C\mathcal N_1 .\label{eq:equal-shift}
\end{align}
Indeed, by $\|\pi_x\|\le C\mathcal D$ and the Cauchy--Schwarz inequality, we have
\begin{align*}
 \|\bar\pi-\pi\|&\le C\|\pi_x\|,\qquad
 \sup_x\|\bar f(\cdot,x)\|_{L^2(a,d)}\le \|\varrho\|_{L^2}\|f\|,\\
 \sup_x\left\|\int_{x-1}^{x+1}|y_x(\cdot,r)|\,dr\right\|_{L^2(a,d)}
 &\le\sqrt2\|y_x\|\le C\mathcal N .
\end{align*}
Replacing $\pi$ by zero in the neutral functions gives an error at most
$C\sup_x\|\pi(\cdot,x)\|_{L^2(a,d)}$ after integration against the kernel. We now use $V_\infty(0,y)-v_e=g_0(h_0(y))$. We set
\begin{align*}
 G_1&=mu_x-(\Pi_c-\Pi_c^s),\qquad
 L_1=-q(b-\bg) (\phi_x-(\Phi^s)')-\partial_z(\Pi_c^s-P_0-\pi) z_x .
\end{align*}
Since $(\Pi_c)_x=p_x+qE-q(b-\bg)\phi_x$ and $(\Pi_c^s)'=-q(b-\bg)(\Phi^s)'$,
we have $w_t=(G_1-\pi)_x+L_1$. We now set
$B_v=\partial_y(V^s-V_\infty)(x,0,y)y_t$ and $B_s=D_{s,y}(x,0,y)y_t$. These identities yield
\begin{align}\label{eq:equal-filter}
 \begin{aligned}
 \bar w_t&=-\bar\pi_x+\partial_x\overline{G_1}+\overline{L_1},\\
 (\overline{d_0})_t&=\bar w_x-\overline{B_v},\qquad
 (\overline{h_1})_t=\partial_x\bar J+\bar D-\overline{B_s}.
 \end{aligned}
\end{align}
The terms in this identity satisfy $\|(G_1,\bar w_t,\bar\pi_x)\|\le C\mathcal D$, $\|J\|\le C\mathcal N$
and $\int_0^{d-a}\!\int_\RR D\,dx\,d\ell\le C\mathcal N^2$. We also have
\begin{align}\label{eq:equal-localized}
 |(L_1,B_v,B_s)|&\le C(|b-\bg|+\HH)R_1,\qquad \|R_1\|\le C\mathcal D
\end{align}
where $R_1=|\phi_x-(\Phi^s)'|+|z_x|+|y_t|$. By the Cauchy--Schwarz inequality in $t$ and $x$,
for $h=L_1,B_v,B_s$ and every shift $l$, we obtain
\begin{align*}
 \int_0^{d-a}\!\int_\RR |h(t,x)a_0(t,x+l)|\,dx\,d\ell
 &\le C\mathcal D\sup_x\|a_0(\cdot,x)\|_{L^2(a,d)} .
\end{align*}
The same estimate holds for $\bar h$.

We set $c_e=c(v_e,T)$ and introduce the speeds $\lambda_1=-c_e$, $\lambda_2=c_e$,
$\lambda_3=0$. We define $Y_i=\bar w-\lambda_i d_2$ for $i=1,2$ and $Y_3=\overline{h_1}$.
We also introduce
\begin{align*}
 B_2&=\sum_{i<k}|Y_iY_k|,\qquad
 \mathcal I=\sum_{i<k}\int_0^{d-a}\!\int_\RR Y_i^2Y_k^2\,dx\,d\ell .
\end{align*}
We have
\begin{align*}
 \|((Y_1)_x,(Y_2)_x,(Y_3)_x)\|
 +\sup_x\|(Y_1,Y_2)(\cdot,x)\|_{L^2(a,d)}&\le C\mathcal N_1 .
\end{align*}
We write
\begin{align*}
 P^n(v_e+g_0(\overline{h_1})+d_2,S_0+\overline{h_1})-P_0+c_e^2d_2
    &=f_1(Y_1)+f_2(Y_2)+\mathcal M .
\end{align*}
The left side vanishes at $d_2=0$ and has zero differential at
the origin. Taking the restrictions to the coordinate lines as $f_i$ gives
$|f_i'(s)|\le C|s|$, $|\mathcal M|\le C B_2$ by integration of derivatives in both variables. For the acoustic components $i,k$ with $i\ne k$,
\eqref{eq:equal-filter} gives
\begin{align}
 (Y_i)_t+\partial_x(\lambda_iY_i+f_i(Y_i))
 &=\partial_x(G_i^a-\mathcal M)+R_i^a+L_i^a-f_k'(Y_k)(Y_k)_x ,
 \label{eq:equal-modes}\\
 G_i^a&=\overline{G_1}+P^n(v_e+\overline{d_0},S_0+\overline{h_1})-P_0-\bar\pi
                    +\lambda_i g_0'(\overline{h_1})\bar J,\nonumber\\
 R_i^a&=\lambda_i(g_0'(\overline{h_1})\bar D-g_0''(\overline{h_1})(\overline{h_1})_x\bar J),\nonumber\\
 L_i^a&=\overline{L_1}+\lambda_i(\overline{B_v}-g_0'(\overline{h_1})\overline{B_s}).
 \nonumber
\end{align}
Thus we obtain $\|G_i^a\|\le C\mathcal N_1$ and
$\int_0^{d-a}\!\int_\RR (|R_i^a|+|Y_i L_i^a|)\,dx\,d\ell\le C(\mathcal N_1\mathcal N+\mathcal N_1\mathcal D)$
by \eqref{eq:equal-smoothed} and \eqref{eq:equal-localized}.

For $i=1,2$, we multiply \eqref{eq:equal-modes} by $Y_i$. Then we have
\begin{align}\label{eq:mode-balance}
 e_i=Y_i^2/2,\qquad \partial_t e_i+\partial_x(\lambda_i e_i+l_i)&=s_i ,
\end{align}
where
\begin{align*}
 |l_i|&\le C\big(|Y_i|^3+|Y_i|(|G_i^a|+B_2)\big),\qquad
 \int_0^{d-a}\!\int_\RR |s_i|\,dx\,d\ell\le C(\mathcal N_1^2+\mathcal N_1\sqrt{\mathcal I}) .
\end{align*}
Indeed, we have
\begin{align*}
 Y_i\partial_x f_i(Y_i)&=\partial_x\int_0^{Y_i}s f_i'(s)\,ds,\\
 \int_0^{d-a}\!\int_\RR |Y_i f_k'(Y_k)(Y_k)_x|\,dx\,d\ell&\le C\|Y_iY_k\|\|(Y_k)_x\|,\\
 Y_i\partial_x(G_i^a-\mathcal M)
 &=\partial_x[Y_i(G_i^a-\mathcal M)]-(Y_i)_x(G_i^a-\mathcal M).
\end{align*}
For $i=3$, we set
\begin{align*}
 C_h(x,y)&=\int_T^y h_0(l)D_{s,y}(x,0,l)\,dl,\qquad
 e_3=\overline{h_1}^2/2+\overline{C_h(\cdot,y)},\qquad l_3=-\overline{h_1}\bar J .
\end{align*}
Then the balance in \eqref{eq:mode-balance} holds with
\begin{align*}
 \int_0^{d-a}\!\int_\RR |s_3|\,dx\,d\ell\le C\mathcal N_1\mathcal N.
\end{align*}
In addition to $-(\overline{h_1})_x\bar J+\overline{h_1}\bar D$, the source contains the average in $s$
at $x$ of
$(h_0(y(t,s))-\overline{h_1}(t,x))B_s(t,s)$. We bound this average using
\eqref{eq:equal-shift} and $\|\HH\|_{L^2}$. All density functions have spatial
$L^1$ norm at most $C\mathcal N^2$ since $|C_h|\le C\HH|y-T|^2$.

We differentiate $\int_\RR e_i(x)\int_{-\infty}^x e_k(s)\,ds\,dx$ for
$i<k$. The flux contribution is
\begin{align*}
 \int\big[(\lambda_i-\lambda_k)e_i e_k+l_i e_k-e_i l_k\big]\,dx .
\end{align*}
The identity follows by a spatial cut-off and the integral bounds on each finite interval. The time boundary and source terms are bounded by
\begin{align*}
 C\sup_t\sum_j\|e_j(t)\|_{L^1}
 \sum_j\left(\sup_t\|e_j(t)\|_{L^1}+\int_0^{d-a}\!\int_\RR |s_j|\,dx\,d\ell\right)
 \le C_M(\mathcal N_1^2+\mathcal N_1\sqrt{\mathcal I}) .
\end{align*}
The cubic and $B_2$ terms contribute at most $C\eta\mathcal I$, while the remaining flux terms
contribute at most $C\eta\mathcal N_1\sqrt{\mathcal I}$. For each acoustic component $i$, Hölder's inequality gives
\begin{align*}
 \int_0^{d-a}\!\int_\RR |\overline{C_h}|Y_i^2\,dx\,d\ell
 &\le C\|\HH Y_i\|\|Y_i\|_{L^6_{t,x}}\|y-T\|_{L^6_{t,x}}^2
 \le C_M\mathcal N_1^2 .
\end{align*}
In this estimate, we used $\HH(x+l)\le C\HH(x)$ for $|l|\le1$ and
\begin{align*}
 \int_0^{d-a}\!\int_\RR |a_0|^6\,dx\,d\ell&\le\sup_t\|a_0\|_{L^2}^2\int_a^d\|a_0\|_{L^\infty}^4\,dt
 \le4\sup_t\|a_0\|_{L^2}^4\|(a_0)_x\|^2 .
\end{align*}
This also bounds the cubic term. For the remaining terms, we use
$\|\overline{C_h}Y_i\|\le C\|\HH Y_i\|$. We divide by the speed differences and sum to obtain
\begin{align*}
 \mathcal I\le{}& C_M(\mathcal N_1^2+\mathcal N_1\sqrt{\mathcal I})
                       +C\eta\mathcal I .
\end{align*}
The last constant is independent of $M$. Taking $C\eta\le1/2$ and using
Young's inequality on the mixed term, we obtain
\begin{align}\label{eq:equal-interaction-bound}
 \sqrt{\mathcal I}\le{}& C_M\mathcal N_1 .
\end{align}

By the smooth inverse function in \eqref{eq:equal-smoothed} and the second difference of $v^n$, we obtain
\begin{align}\label{eq:equal-mixed}
 |f_0(\bar\pi)+d_2|&\le |R_2|+C|\bar\pi \overline{h_1}|,\qquad \|R_2\|\le C\mathcal N_1 .
\end{align}
The neutral pressure difference vanishes at $d_2=0$, so
$\|\bar\pi \overline{h_1}\|\le C\eta\mathcal N_1+C\|d_2\overline{h_1}\|\le C_M\mathcal N_1$.
We define
\begin{align*}
 \mathcal G&=\bar w^2/2+\int_0^{\bar\pi} f_0(l)\,dl,\qquad
 \mathcal K_1=f_0(\bar\pi)\overline{G_1}+\bar w g_0'(\overline{h_1})\bar J .
\end{align*}
Differentiation by \eqref{eq:equal-filter} yields
\begin{align}\label{eq:equal-virial}
 \begin{aligned}
 \mathcal G_x-(d_2\bar w)_t={}&(\mathcal K_1)_x-(f_0(\bar\pi)+d_2)\bar w_t
       -f_0'(\bar\pi)\bar\pi_x\overline{G_1}-(\bar w g_0'(\overline{h_1}))_x\bar J\\
 &+f_0(\bar\pi)\overline{L_1}+\bar w\overline{B_v}
               +\bar w g_0'(\overline{h_1})(\bar D-\overline{B_s}).
 \end{aligned}
\end{align}
We integrate over $[a,d]\times[x_0,\infty)$. The flux at infinity vanishes by the integral bounds.
By \eqref{eq:equal-mixed}, \eqref{eq:equal-localized}, $\|(\overline{h_1})_x\|\le C\mathcal N_1$ and the bound on $\bar\pi \overline{h_1}$, we obtain
\begin{align*}
 \sup_t\|d_2\bar w\|_{L^1}&\le C\mathcal N^2,\qquad
 \int_a^d|\mathcal K_1(t,x_0)|\,dt\le C\mathcal N_1\mathcal D,\\
 \int_a^d\mathcal G(t,x_0)\,dt&\le C\mathcal N^2+C_M\mathcal N_1\mathcal D .
\end{align*}
By $\mathcal G\sim\bar w^2+\bar\pi^2$ and \eqref{eq:equal-norms}, we obtain
\begin{align}\label{eq:trace-average}
\begin{aligned}
 \sup_x\|(w-\bar w,\pi-\bar\pi)(\cdot,x)\|_{L^2(a,d)}
 &\le C\|(u_x,\pi_x)\|\le C\mathcal D,\\
 \mathcal N_1^2&\le C_M\mathcal N_1\mathcal D
 =C_M\mathcal N^{1/2}\mathcal N_1^{3/2}.
\end{aligned}
\end{align}
This proves \eqref{eq:trace-common}.
To prove the last assertion, take $d=0$. By \eqref{eq:equal-interaction-bound}
and \eqref{eq:trace-common}, on every $[a,0]$ we have
\begin{align*}
 \mathcal N_1+\sqrt{\mathcal I}\le{}& C_M\mathcal N_1
 \le C_M\mathcal N\le C_M M .
\end{align*}
Thus the bounds are uniform as $a\to-\infty$. For $\alpha_0>0$, we set
\begin{align*}
 \Psi(s)&=\tfrac12(|s|-\alpha_0)_+^2 .
\end{align*}
We multiply \eqref{eq:equal-modes} by $\Psi'(Y_i)$ for $i=1,2$ and integrate over $\RR$. Since $\Psi'$ is $1$-Lipschitz and
$|\Psi'(s)|\le|s|$, the absolute difference of $\int\Psi(Y_i)$
is bounded by the integral between the two times of
\begin{align*}
 |(Y_i)_x|(|G_i^a|+C B_2)+|Y_i|(|R_i^a|+|L_i^a|)
               +C|Y_iY_k||(Y_k)_x| .
\end{align*}
For $\Psi(\overline{h_1})$, we add the mean correction obtained by replacing
$h_0(l)$ by $\Psi'(h_0(l))$ in $C_h$. The upper bound is the sum of $|(\overline{h_1})_x\bar J|+|\overline{h_1}\bar D|$ and the mean of
$|h_0(y(t,s))-\overline{h_1}(t,x)||B_s(t,s)|$ as above. These calculations follow
from the Lipschitz chain rule. The upper bounds are integrable
independently of $\alpha_0$. The integral of the correction is bounded by
\begin{align*}
 C\|\HH\|_{L^2}\|y-T\|_{L^2}\|y-T\|_{L^\infty}\to0
 \qquad(t\to-\infty).
\end{align*}
For fixed $\alpha_0>0$, $\Psi(Y_i)$, $i=1,2,3$, and the correction
vanish for all sufficiently large $-t$. Integrating from $a$ to $t$,
letting $a\to-\infty$ and then $\alpha_0\to0$, we obtain
\begin{align*}
 \lim_{t\to-\infty}\sum_{i=1}^3\|Y_i(t)\|_{L^2}^2&=0 .
\end{align*}
Since $2\bar w=Y_1+Y_2$, $2c_e d_2=Y_1-Y_2$ and $\overline{d_0}=d_2+g_0(\overline{h_1})$,
$\|(\bar w,\overline{h_1},\overline{d_0})\|_{L^2}\to0$ as $t\to-\infty$.

Finally, $w-\bar w,d_0-\overline{d_0},h_1-\overline{h_1},\theta-y\in L^2_{t,x}$.
In $h_1$, we substitute $v=v_e+d_0+(V^s-V_\infty)(x,0,y)$ and $\theta=y+(\theta-y)$. At
$d_0=\theta-y=0$ this expression vanishes at $y=T$ and has
derivative with respect to $y$ equal to $C_v/y+O(\HH)$, bounded below. Hence we have
\begin{align*}
 |y-T|+|v-V_s|&\le C(|h_1|+|d_0|+|\theta-y|).
\end{align*}
These estimates imply
\begin{align*}
 \int_t^{t+1}\|Z-Z_s\|_{L^2}^2\,ds\to0\qquad (t\to-\infty).
\end{align*}
The conclusion follows from uniform continuity.
\end{proof}

With the notation of Lemma~\ref{lem:equal-traces} and its proof,
we next estimate $J_b(a,d)$ in \eqref{eq:equal-balance}.

\begin{lemma}\label{lem:equal-work}
For the strong solution on $[a,d]$ in Lemma~\ref{lem:equal-traces},
we assume that $b_0\le A_0$ and $\mathcal N\le M$ for some $A_0,M\ge1$.
For any $\zeta>0$ and sufficiently small $\eta$ depending on $A_0,M,\zeta$, we have
\begin{align}
 \mathcal N_1&\le C_{A_0}\mathcal N,\label{eq:equal-work-trace}\\
 |J_b(a,d)|&\le C_{A_0}b_0\mathcal N+\zeta\mathcal N^2 .\label{eq:equal-work-bound}
\end{align}
The constant $C_{A_0}$ is independent of $M$, $\zeta$ and $d-a$.
\end{lemma}

\begin{proof}
For $\eta\le\eta_0$, \eqref{eq:trace-common} gives $\mathcal N_1\le C_M\mathcal N$.
For $L\ge1$, we define
\begin{align}
 D_*(x,s)&=D_s(x,0,\theta^n(0,s)),\nonumber\\
 \widehat H_L&=A_L\big(S-S_0-D_*(\cdot,\widehat H_L)\big).
 \label{eq:equal-work-average}
\end{align}
Since $|D_{*,s}|\le C\mathcal H\le C\eta$ by Lemma~\ref{thm:layer} and
$S(V_s,T)=S_0+D_*(x,0)$, the contraction mapping theorem on $\{f\in L^2\cap L^\infty:\|f\|_{L^\infty}\le C\eta\}$ gives
\begin{align*}
 \|\widehat H_L(t)\|_{L^p}&\le C\|Z(t)-Z_s\|_{L^p},\qquad p=2,\infty .
\end{align*}
By \eqref{eq:strong}, the same estimate for time differences gives
$(\widehat H_L)_t\in L^2_{t,x}$. Differentiating \eqref{eq:equal-work-average}
and using \eqref{eq:transfer-entropy}, we obtain
\begin{align}
 (\widehat H_L)_t+A_L\big(D_{*,s}(\cdot,\widehat H_L)(\widehat H_L)_t\big)
 &=\partial_x A_L J+A_L D .\label{eq:equal-work-time}
\end{align}
The inverse of the operator on the left of \eqref{eq:equal-work-time}
has norm at most $(1-C\eta)^{-1}\le2$ on $L^2$ and $L^1$.
Applying it to the two terms separately, we obtain
\begin{align}
 (\widehat H_L)_t&=T_2^L+T_1^L,\nonumber\\
 \|T_2^L\|&\le 2\|\partial_x A_L J\|\le C L^{-1}\mathcal N,\nonumber\\
 \int_0^{d-a}\!\int_\RR |T_1^L|\,dx\,d\ell&\le 2\int_0^{d-a}\!\int_\RR D\,dx\,d\ell\le C\mathcal N^2 .\label{eq:equal-split}
\end{align}

We set $C_D=D_s(x,z)-D_*(x,\widehat H_L)$. By \eqref{eq:equal-reconstruction}, we have
\begin{align*}
 \|h_z-S_\infty(z)+S_0\|&\le C\|(v-V^s,\theta-y)\|\le C\mathcal D,\\
 \|h_z(t,x+l)-h_z(t,x)\|&\le C\mathcal D+C|l|\|z_x\|.
\end{align*}
Using $y=\theta^n(\pi,S_\infty(z)-S_0)$ and $\widehat H_L=A_L(h_z+C_D)$, we obtain
\begin{align*}
 \|C_D\|&\le C\|\mathcal H\pi\|+C\eta(\mathcal D+\|\widehat H_L-h_z\|),\\
 \|\widehat H_L-h_z\|+L\|(\widehat H_L)_x\|
 &\le C L\mathcal D+C\|C_D\|.
\end{align*}
Since $|h_z-h_1|\le C\mathcal H|\pi|$ and $\|\mathcal H\pi\|\le C\mathcal N_1$,
\eqref{eq:trace-common} yields
\begin{align}
 \|C_D\|&\le C_M(1+\eta L)\mathcal N,\nonumber\\
 \|\widehat H_L-h_z\|+\|\widehat H_L-\overline{h_1}\|+
 L\|(\widehat H_L)_x\|&\le C_M L\mathcal N .\label{eq:equal-work-difference}
\end{align}

We set
\begin{align*}
 (c_6,c_7)&=\frac{\kappa(T)}{v_e T}(\theta^n_s,\theta^n_l)(0,0),\qquad c_6>0,\\
 \xi_L&=\widehat H_L+c_7\partial_x A_L w,\\
 J_L&=A_L J+c_7 A_L w_t .
\end{align*}
By \eqref{eq:equal-reconstruction}, Taylor's formula and $\int\varrho'=0$, we have
\begin{align*}
 \left\|J-\frac{\kappa(T)}{v_eT}\theta_x\right\|&\le C\eta\mathcal N,\\
 \|\partial_x A_L(\theta-\theta^n(\pi,h_z))\|&\le C L^{-1}\mathcal D,\\
 \left\|\partial_x A_L\left(\frac{\kappa(T)}{v_eT}\theta^n(\pi,h_z)-c_6h_z-c_7\pi\right)\right\|
 &\le C\eta\mathcal D .
\end{align*}
Since $w_t=(G_1-\pi)_x+L_1$, \eqref{eq:equal-localized} gives
\begin{align*}
 \|\partial_x A_L\pi+A_Lw_t\|&\le C L^{-1}\|G_1\|+\|L_1\|\le C(L^{-1}+\eta)\mathcal D .
\end{align*}
Combining these estimates with \eqref{eq:equal-work-difference}, we obtain
\begin{align}
 \|J_L-c_6\partial_x\xi_L\|
 &\le C(L^{-1}+\eta)\mathcal D+C L^{-1}(\|C_D\|+\|u_x\|)\nonumber\\
 &\le C_M(L^{-1}+\eta)\mathcal N .\label{eq:equal-heat}
\end{align}

We set
\begin{align*}
 C_L^h&=2A_L\left(\int_0^{\widehat H_L}sD_{*,s}(\cdot,s)\,ds\right),
 \qquad |C_L^h|\le C\eta A_L(\widehat H_L^2).
\end{align*}
Multiplying \eqref{eq:equal-work-time} by $2\xi_L$ and using the definition of $J_L$, we obtain
\begin{align}
 \partial_t(\xi_L^2+C_L^h)
 &=\partial_x(2\xi_LJ_L)-2c_6|\partial_x\xi_L|^2+\mathcal R_L,
 \label{eq:equal-weight}
\end{align}
where
\begin{align*}
 \mathcal R_L(t,x)
 &=-2\partial_x\xi_L(J_L-c_6\partial_x\xi_L)+2\xi_L A_LD\\
 &\quad+2\int\varrho(r)\big(\widehat H_L(t,x-Lr)-\xi_L(t,x)\big)
 \big[D_{*,s}(\cdot,\widehat H_L)(\widehat H_L)_t\big](t,x-Lr)\,dr .
\end{align*}
For $|r|\le1$, \eqref{eq:equal-work-difference} gives
\begin{align*}
 \|\widehat H_L(t,x-Lr)-\xi_L(t,x)\|
 &\le L\|(\widehat H_L)_x\|+C\|u_x\|\le C_M L\mathcal N .
\end{align*}
Since $\|(\widehat H_L,\xi_L)\|_{L^\infty}\le C\eta$, \eqref{eq:equal-split}
and \eqref{eq:equal-heat} yield
\begin{align}
 \int_0^{d-a}\!\int_\RR |\mathcal R_L|\,dx\,d\ell
 &\le 2\|\partial_x\xi_L\|\|J_L-c_6\partial_x\xi_L\|+C\eta\int_0^{d-a}\!\int_\RR D\,dx\,d\ell
 \nonumber\\
 &\quad+C_M\eta L\mathcal N\|T_2^L\|+C\eta^2\int_0^{d-a}\!\int_\RR |T_1^L|\,dx\,d\ell
 \nonumber\\
 &\le C_M(L^{-1}+\eta)\mathcal N^2 .\label{eq:equal-work-error}
\end{align}
Integrating \eqref{eq:equal-weight} over $[a,t]\times\RR$ and using \eqref{eq:equal-work-error}, we have
\begin{align*}
 \|\xi_L(t)\|_{L^2}^2+2c_6\int_a^t\|\partial_x\xi_L\|_{L^2}^2\,ds
 &\le \|\xi_L(a)\|_{L^2}^2+2\sup_s\|C_L^h(s)\|_{L^1}+\int_0^{d-a}\!\int_\RR |\mathcal R_L|\,dx\,d\ell\\
 &\le C b_0^2+C_M(L^{-1}+\eta)\mathcal N^2 .
\end{align*}
Together with \eqref{eq:equal-heat}, this gives
\begin{align}\label{eq:equal-coarse}
 \sup_{a\le t\le d}\|\xi_L(t)\|_{L^2}+\|\partial_x\xi_L\|+\|J_L\|
 &\le C b_0+C_M(L^{-1/2}+\sqrt\eta)\mathcal N .
\end{align}

For fixed $M$, we choose $L$ large and then $\eta$ small so that
the error terms in \eqref{eq:equal-work-error} and \eqref{eq:equal-coarse}
are at most one for $\mathcal N\le M$.
We set
\begin{align*}
 \log\omega(t,x)&=\int_{-\infty}^x(\xi_L^2+C_L^h)(t,s)\,ds,\\
 \mathcal U&=\int_0^{d-a}\!\int_\RR \xi_L^2(\bar w^2+\bar\pi^2)\,dx\,d\ell.
\end{align*}
By $b_0\le A_0$, \eqref{eq:equal-weight} and \eqref{eq:equal-coarse}, we obtain
\begin{align}
 \omega_x&=\omega(\xi_L^2+C_L^h),\qquad
 \omega_t=\omega(2\xi_LJ_L+R_3),\nonumber\\
 R_3(t,x)&=\int_{-\infty}^x(\mathcal R_L-2c_6|\partial_x\xi_L|^2)(t,s)\,ds,\nonumber\\
 \|\log\omega\|_{L^\infty}+\int_a^d\|R_3(t)\|_{L^\infty}\,dt
 &\le C_{A_0} .\label{eq:equal-work-omega}
\end{align}

By \eqref{eq:equal-mixed} and \eqref{eq:equal-work-difference}, we have
\begin{align*}
 \|f_0(\bar\pi)+d_2\|
 &\le C\mathcal N_1+C\|\bar\pi\xi_L\|
       +C\|\bar\pi\|_{L^\infty}\|\overline{h_1}-\xi_L\|\\
 &\le C\mathcal N_1+C\sqrt{\mathcal U}+C_{M,L}\eta\mathcal N .
\end{align*}
Multiplying \eqref{eq:equal-virial} by $\omega$ and integrating by parts,
we deduce from \eqref{eq:equal-filter}, \eqref{eq:equal-localized} and
\eqref{eq:equal-smoothed} that
\begin{align}
 &\int_a^d(\omega\mathcal G)(t,x_0)\,dt
   +\int_0^{d-a}\!\int_{x_0}^\infty\omega\xi_L^2\mathcal G\,dx\,d\ell
 \nonumber\\
 &\quad\le\int_a^d(\omega\mathcal K_1)(t,x_0)\,dt
   -\left[\int_{x_0}^\infty\omega d_2\bar w\,dx\right]_a^d
 \nonumber\\
 &\qquad+\int_0^{d-a}\!\int_{x_0}^\infty
 \big(\omega_t d_2\bar w+\omega_x\mathcal K_1-\omega C_L^h\mathcal G\big)\,dx\,d\ell
 \nonumber\\
 &\qquad+C_{A_0}\mathcal D(\mathcal N_1+\sqrt{\mathcal U}+C_{M,L}\eta\mathcal N).
 \label{eq:weighted-trace}
\end{align}
As in the proof of \eqref{eq:trace-average}, the boundary terms on the right are bounded by
$C_{A_0}(\mathcal N_1\mathcal D+\mathcal N^2)$.
Using \eqref{eq:equal-work-omega}, $\|J_L\|\le C\mathcal N$ and
$\|\mathcal K_1\|\le C\mathcal D$, we obtain
\begin{align*}
 \int_0^{d-a}\!\int_\RR |\omega_t d_2\bar w|\,dx\,d\ell
 &\le C_{A_0}(\mathcal N^2+\mathcal N\sqrt{\mathcal U}),\\
 \int_0^{d-a}\!\int_\RR \xi_L^2|\mathcal K_1|\,dx\,d\ell
 &\le C\sqrt{\mathcal U}\|(\overline{G_1},\bar J)\|\le C\mathcal D\sqrt{\mathcal U},\\
 \int_0^{d-a}\!\int_\RR |C_L^h|(\mathcal G+|\mathcal K_1|)\,dx\,d\ell
 &\le C\eta\big(\mathcal U+\mathcal D\sqrt{\mathcal U}\big)+C_{M,L}\eta\mathcal N^2 .
\end{align*}
In the last estimate, we used the bound for $\widehat H_L(t,x-Lr)-\xi_L(t,x)$.
In \eqref{eq:weighted-trace}, we take $x_0\to-\infty$ in the integral
and $\sup_{x_0}$ for the boundary term.
Since $\mathcal G\sim\bar w^2+\bar\pi^2$, the first estimate in \eqref{eq:trace-average}
gives, for sufficiently small $\eta$,
\begin{align*}
 \mathcal N_1^2+\mathcal U
 &\le C_{A_0}\big(\mathcal N^2+\mathcal N_1\mathcal D+\mathcal D\sqrt{\mathcal U}\big)\\
 &\le C_{A_0}\big(\mathcal N^2+\mathcal N^{1/2}\mathcal N_1^{3/2}\big)
        +\tfrac12\mathcal U .
\end{align*}
Using Young's inequality, we obtain \eqref{eq:equal-work-trace}.

We next prove \eqref{eq:equal-work-bound}. We set
\begin{align*}
 P_b&=\Pi_c^s(x,z)-\Pi_c^s(x,z_0)-\pi
       +q(b-\bar b)(\Phi^s(x,z)-\phi_s).
\end{align*}
Since $(\Pi_c^s)'=-q(b-\bar b)(\Phi^s)'$ by Lemma~\ref{thm:layer}\,\ref{itm:layer-pressure},
integration by parts gives
\begin{align}
 J_b(a,d)
 &=-q\int_0^{d-a}\!\int_\RR (b-\bar b)\big[(\phi-\phi_s)u_x+w(\phi_x-\phi_s')\big]\,dx\,d\ell
 \nonumber\\
 &=-\int_0^{d-a}\!\int_\RR P_bu_x\,dx\,d\ell-q\int_0^{d-a}\!\int_\RR (b-\bar b)w(\phi_x-(\Phi^s)')\,dx\,d\ell
 \nonumber\\
 &\quad-q\int_0^{d-a}\!\int_\RR (b-\bar b)(\phi-\Phi^s)u_x\,dx\,d\ell
      -\int_0^{d-a}\!\int_\RR w\partial_z(\Pi_c^s-P_0-\pi)z_x\,dx\,d\ell.\label{eq:equal-parts}
\end{align}
By $|\partial_z(\Pi_c^s-P_0-\pi)|\le C\mathcal H^2$, \eqref{eq:equal-reconstruction}
and \eqref{eq:equal-work-trace}, the last two terms are bounded by
\begin{align*}
 C\eta\big(\|\phi-\Phi^s\|\|u_x\|+\|\mathcal H w\|\|z_x\|\big)
 &\le C_{A_0}\eta\mathcal N^2 .
\end{align*}

We set
\begin{align*}
 (\widetilde P,\widetilde V)(l,s)&=(P_b,V^s)(x,l,\theta^n(l,s)),\\
 (\widetilde P,\widetilde V)&=(\widetilde P,\widetilde V)(\pi,\widehat H_L).
\end{align*}
By Lemma~\ref{thm:layer}, $\widetilde P(0,0)=0$ and
$|(\widetilde P_l,\widetilde P_s)|\le C(\mathcal H^2+|b-\bar b|)\le C\eta$.
Hence \eqref{eq:equal-reconstruction} and \eqref{eq:equal-work-difference} imply
\begin{align}
 \|P_b-\widetilde P\|&\le C\eta\|y-\theta^n(\pi,\widehat H_L)\|\le C_M\eta L\mathcal N,\nonumber\\
 \|v-\widetilde V\|&\le C_M L\mathcal N,\qquad
 \|v-\widetilde V\|_{L^\infty}\le C\eta .\label{eq:equal-work-pressure}
\end{align}
Using $v_t=u_x$ in \eqref{eq:nsp} and integrating by parts in $l$, we obtain
\begin{align}
 \widetilde P u_x
 &=\partial_t\bigg[\widetilde P(v-\widetilde V)
    +\int_0^{\widehat H_L}(\widetilde P\widetilde V_s)(0,s)\,ds
    +\int_0^\pi(\widetilde P\widetilde V_l)(l,\widehat H_L)\,dl\bigg]
 \nonumber\\
 &\quad-(v-\widetilde V)\big(\widetilde P_l\pi_t+\widetilde P_s(\widehat H_L)_t\big)
 \nonumber\\
 &\quad-(\widehat H_L)_t\int_0^\pi
 (\widetilde P_s\widetilde V_l-\widetilde P_l\widetilde V_s)(l,\widehat H_L)\,dl .
 \label{eq:equal-work-primitive}
\end{align}
The time boundary terms are bounded by $C\eta\mathcal N^2$ since $\widetilde P(0,0)=0$.
By \eqref{eq:equal-split}, \eqref{eq:equal-work-trace} and \eqref{eq:equal-work-pressure}, we have
\begin{align*}
 \int_0^{d-a}\!\int_\RR |(v-\widetilde V)\partial_t\widetilde P|\,dx\,d\ell
 &\le C\eta\|v-\widetilde V\|(\|\pi_t\|+\|T_2^L\|)
       +C\eta^2\int_0^{d-a}\!\int_\RR |T_1^L|\,dx\,d\ell
 \le C_{M,L}\eta\mathcal N^2,\\
 \int_0^{d-a}\!\int_\RR |(\widehat H_L)_t|(\mathcal H^2+|b-\bar b|)|\pi|\,dx\,d\ell
 &\le \|T_2^L\|\|(\mathcal H^2+|b-\bar b|)\pi\|
       +C\eta^2\int_0^{d-a}\!\int_\RR |T_1^L|\,dx\,d\ell\\
 &\le C_{A_0}(L^{-1}+\eta^2)\mathcal N^2 .
\end{align*}
Combining \eqref{eq:equal-work-pressure} and \eqref{eq:equal-work-primitive}, we obtain
\begin{align}
 \left|\int_0^{d-a}\!\int_\RR P_bu_x\,dx\,d\ell\right|
 &\le (C_{A_0}L^{-1}+C_{M,L}\eta)\mathcal N^2 .\label{eq:equal-work-first}
\end{align}

For the second term in \eqref{eq:equal-parts}, \eqref{eq:equal-field} gives
\begin{align}
 &\left\|\phi_x-(\Phi^s)'-\frac{v_e}{RT B_e}\mathcal R_e
 \left[m(v_e,T)u_{xx}-w_t-\frac{RT}{\kappa(T)}J\right]\right\|
 \nonumber\\
 &\quad\le C\eta\mathcal D+C\|(m-m(v_e,T))u_x\|
       +C\left\|\theta_x-\frac{v_eT}{\kappa(T)}J\right\|
 \le C_{A_0}\eta\mathcal N .\label{eq:equal-work-electric}
\end{align}
By \eqref{eq:equal-reconstruction}, \eqref{eq:equal-work-trace} and the exponential
decay of the kernel of $\mathcal R_e$, we have
\begin{align*}
 \|w-\bar w\|+\|w-\mathcal R_e w\|&\le C\|u_x\|,\\
 \|\bar w_t\|+\|\mathcal R_e w_t\|&\le C\|w_t\|_{L^2_tH^{-1}}\le C\mathcal D,\\
 \|(b-\bar b)\bar w\|+\|(b-\bar b)w\|&\le C\|b-\bar b\|_{L^2}\mathcal N_1\le C_{A_0}\mathcal N .
\end{align*}
For $(f,g)=(w,\mathcal R_e w)$ or $(\bar w,\mathcal R_e A_L w)$,
we use $\|f-g\|\le CL\mathcal N$ to obtain
\begin{align}
 \int_0^{d-a}\!\int_\RR (b-\bar b)f g_t\,dx\,d\ell
 &=\tfrac12\left[\int(b-\bar b)g^2\,dx\right]_a^d+\int_0^{d-a}\!\int_\RR (b-\bar b)(f-g)g_t\,dx\,d\ell
 \nonumber\\
 &=O_{M,L}(\eta\mathcal N^2).\label{eq:equal-work-square}
\end{align}
For $u_{xx}$ and $J$ in \eqref{eq:equal-work-electric}, we replace $w$ by $\bar w$ in \eqref{eq:equal-parts}
with an error at most $C\eta\|w-\bar w\|(\|u_x\|+\|J\|)$.
Since $A_LJ=J_L-c_7 A_Lw_t$, \eqref{eq:equal-coarse} gives
\begin{align}
 \left|\int_0^{d-a}\!\int_\RR (b-\bar b)\bar w\,\mathcal R_e\partial_x A_L u_x\,dx\,d\ell\right|
 &\le C_{A_0}L^{-1}\mathcal N^2,\nonumber\\
 \left|\int_0^{d-a}\!\int_\RR (b-\bar b)\bar w\,\mathcal R_e J_L\,dx\,d\ell\right|
 &\le C_{A_0}b_0\mathcal N+C_{A_0,M}(L^{-1/2}+\sqrt\eta)\mathcal N^2 .
 \label{eq:equal-work-J}
\end{align}

We define $\mathcal L_L f=(\chi_{\{x>0\}}-A_L\chi_{\{x>0\}})*f$.
Since $\varrho$ is even, the kernel has integral zero and support in $[-L,L]$.
By \eqref{eq:nsp} and \eqref{eq:transfer-entropy}, we have
\begin{align}
 (1-A_L)u_x&=\partial_t(1-A_L)d_z+(1-A_L)\big(\partial_z(V^s-V_\infty)z_t\big),\nonumber\\
 (1-A_L)J&=\mathcal L_LJ_x=\partial_t\mathcal L_L h_z+\mathcal L_L(D_{s,z}z_t-D).
 \label{eq:equal-work-J-rest}
\end{align}
As in \eqref{eq:equal-work-difference}, the differences of $d_z,h_z$ give
\begin{align*}
 \|((1-A_L)d_z,\mathcal L_L h_z)\|&\le C_L\mathcal D,\\
 \sup_t\|((1-A_L)d_z,\mathcal L_L h_z)(t)\|_{L^2}&\le C_L\mathcal N .
\end{align*}
Applying $\partial_x\mathcal R_e$ and $\mathcal R_e$, respectively, to
\eqref{eq:equal-work-J-rest} and integrating by parts in time, we obtain
\begin{align}
 &\left|\int_0^{d-a}\!\int_\RR (b-\bar b)\bar w\,\partial_x\mathcal R_e(1-A_L)u_x\,dx\,d\ell\right|
 +\left|\int_0^{d-a}\!\int_\RR (b-\bar b)\bar w\,\mathcal R_e(1-A_L)J\,dx\,d\ell\right|
 \nonumber\\
 &\quad\le C_L\eta\big(\mathcal N^2+\|\bar w_t\|\mathcal D+
       \|(b-\bar b)\bar w\|\|z_t\|\big)
       +C_L\|(b-\bar b)\bar w\|_{L^\infty}\int_0^{d-a}\!\int_\RR D\,dx\,d\ell
 \nonumber\\
 &\quad\le C_{M,L}\eta\mathcal N^2 .\label{eq:equal-work-J-end}
\end{align}
Combining \eqref{eq:equal-parts}, \eqref{eq:equal-work-first}, \eqref{eq:equal-work-electric},
\eqref{eq:equal-work-square}, \eqref{eq:equal-work-J} and \eqref{eq:equal-work-J-end}, we obtain
\begin{align*}
 |J_b(a,d)|&\le C_{A_0}b_0\mathcal N+
 \big[C_{A_0,M}(L^{-1/2}+\sqrt\eta)+C_{M,L}\eta\big]\mathcal N^2 .
\end{align*}
For fixed $A_0,M,\zeta$, we first choose $L$ sufficiently large and then
$\eta$ sufficiently small to obtain \eqref{eq:equal-work-bound}.
\end{proof}

We next construct the density and the electric field for the contact wave.
For the three waves in \eqref{eq:wave-pattern} with positive strengths,
we use $\scaleg$ in \eqref{eq:scales} and set, for $d_*>0$ to be chosen later,
\begin{align}\label{eq:wave-times}
 \entry&=\delta^{-1},\qquad \switch=\frac{d_*}{\scaleg\delta_S^4}.
\end{align}
For $i=\pm1$, we choose $a_i>0$ small with $\sigma-2a_+\ge c_0>0$ and set
\begin{align}\label{eq:sectors}
 y_i&=ix-a_it,\qquad \Omega_i(t)=\{x\in\RR:y_i\ge0\},\qquad
 \Omega_0(t)=[-a_-t,a_+t].
\end{align}
In space-time integrals we use the spatial domain at time $t$.

We take $Z_m=(v_m,U,T)=\central$.
For $b\equiv0$, we may instead take $Z_m=\leftstate$.
We denote the stationary solutions of Lemma~\ref{thm:layer} at $Z_m$ and $\central$
by $\state_\infty=(V_\infty,U,T,\Phi_\infty,F_\infty)$ and $\state_s$,
and their fluid components by $Z_\infty$ and $Z_s$, respectively.
For a time interval $\mathcal I$, we write
$\omega_{\mathcal I}=\sup_{t\in\mathcal I}\|\state(t)-\state_\infty\|_{L^\infty}$.

On $P=p^m$, we take $K'=k$ and write
\begin{align*}
 a(K(y))&=\frac{k(y)}{H'(y)},\qquad
 z_*=K(\theta^C(0)),\qquad Z^K=K\circ\theta^C .
\end{align*}
For $i=-1,1$, $\theta_i$ denotes $\theta_*,\theta^*$, respectively.
For $t\ge4$, we set $d=\sqrt t$ and $\Lambda=t^{3/8}$.
For $s=x$ or the spatial variable of the contact profile, we define
\begin{align*}
 m(s)&=\min(1,|s|/d), & \Gamma(s)&=e^{-\alpha_0|s|/d},\\
 \omega(s)&=(1+|s|/d)^{-9/8}, & \omega_1(s)&=(1+|s|/d)^{-5/8}.
\end{align*}
We take $\alpha_0>0$ and the decay rate in $\HH$ of Lemma~\ref{thm:layer} sufficiently small.
For $0\le L_d\lesssim|\theta^*-\theta_*| d^{-1/4}$, we set
\begin{align*}
 a_d&=\frac{1+\int_\RR\sqrt\Gamma\HH\,dx}{\sqrt d},\\
 \mathcal A_0&=\frac{|\theta^*-\theta_*| a_d+(1+\|b-\bg\|_{L^2})L_d}{\sqrt d}.
\end{align*}

We write $[h]_0=h(0+)-h(0-)$ and define
\begin{align*}
 \varrho(P,T)&=1/V(P,T),\qquad \Phi^e(P,T)=\tfrac{\tau}{q}\log(\varrho(P,T)-\bg),\\
 \chem^e(P,T)&=q\Phi^e(P,T)+RT\log\varrho(P,T).
\end{align*}
Given $\pi,\Theta,g_1$ and the traces $\pi(0\pm)$, we consider the system on $ix>0$
\begin{align}\label{eq:contact-inverse}
 \begin{aligned}
 q\Phi+R\Theta\log\rho&=\chem^e(\pi,\Theta)+\widehat h,
 & \widehat h(x)&=\int_{i\infty}^x\widehat j(s)\,ds,\\
 \widehat j&=R\log\frac{\rho}{\varrho(\pi,\Theta)}\,g_1,
 & \Phi_x&=F_1/\rho,\\
 \frac{\varepsilon}{q}F_{1,x}&=\frac{e^{q\Phi/\tau}+b}{\rho}-1,
 & [\Phi]_0&=[F_1]_0=0 .
 \end{aligned}
\end{align}

\begin{lemma}\label{lem:contact-inverse}
For sufficiently small $\sizew$, the end states satisfy
\begin{align}\label{eq:entry-ends}
 \max_{Z_e\in\{\leftstate,\firstmiddle,\central,\secondmiddle,\rightstate\}}
 |Z_e-Z_m|&\le C\sizew .
\end{align}
We further assume that $\amp$ is sufficiently small and
$\mathcal A_0\le\mathcal A\lesssim|\theta^*-\theta_*|/\sqrt d$.
The continuous temperature $y$ satisfies
\begin{align}
 |y-\theta^C(0)|&\lesssim|\theta^*-\theta_*|,\nonumber\\
 |t\partial_t y|&\lesssim|\theta^*-\theta_*| m\Gamma+|\theta^*-\theta_*|^{2/3}L_d^{1/3},\nonumber\\
 |y_x|+|t\partial_t y_x|&\lesssim(|\theta^*-\theta_*|\Gamma+L_d\omega)/d .
 \label{eq:ci-temperature}
\end{align}
We require $\Theta(0\pm)=y(t,0)$ and $(\pi,\Theta)=(p^m,y)$ for $|x|>K_1t$
with fixed $K_1>0$. For $j=0,1$ and $(\Lambda_0,\Lambda_1)=(t,\Lambda)$,
the data on each half-line satisfy
\begin{align}
 |(t\partial_t)^j(\pi-p^m,\Theta-y)|&\lesssim\mathcal A,\nonumber\\
 |(t\partial_t)^j(g_1-y_x)|&\lesssim\mathcal A\Gamma/d,\nonumber\\
 |\partial_x(t\partial_t)^j(\pi-p^m,\Theta-y)|
 &\lesssim\mathcal A(\Gamma/d+1/\Lambda_j).\label{eq:ci-data}
\end{align}
We take derivatives in the weak sense. The data are locally Lipschitz in $t$ for a.e. $x$,
and $y,\pi,\Theta$ are locally absolutely continuous in $x$ up to $0$ on each side.

We set
\begin{align*}
 T_d&=\mathcal A\sqrt\Gamma+L_d\omega_1/\sqrt d,\\
 Q_d&=|\theta^*-\theta_*| m\sqrt\Gamma+|\theta^*-\theta_*|^{2/3}L_d^{1/3}+\mathcal A,\\
 C_d&=\mathcal A\left(\frac{a_d+L_d}{\sqrt d}+\mathcal A+\frac1\Lambda\right),\\
 \mathcal E&=(\Phi-\Phi^e(\pi,\Theta),F_1,\rho-\varrho(\pi,\Theta)).
\end{align*}
Then \eqref{eq:contact-inverse} has a unique solution with
$(\widehat h,\mathcal E)$ small in $L^\infty$.
Moreover, $(\widehat h,\mathcal E)\to0$ as $x\to\pm\infty$ and
\begin{align}
 |\widehat h|+|t\partial_t\widehat h|&\lesssim T_d,\nonumber\\
 |\mathcal E|&\lesssim\HH+T_d+\mathcal A/t,\nonumber\\
 |t\partial_t\mathcal E|&\lesssim T_d+Q_d\HH+\mathcal A/\Lambda .
 \label{eq:contact-offsets}
\end{align}
We use the superscript $0$ for $(\pi,\Theta,g_1)=(p^m,y,y_x)$.
For $\mathcal I=\int_\RR\widehat j^0\,dx$, we have
\begin{align}
 |\mathcal I|+|t\partial_t\mathcal I|&\lesssim\mathcal A_0,\nonumber\\
 \sum_{j=0}^1\int_\RR|(t\partial_t)^j(\widehat j-\widehat j^0)|\,dx
 &\lesssim C_d .\label{eq:contact-integral}
\end{align}
If $[\pi]_0=\mathcal I/V(p^m,y(t,0))$ and
$\zeta\in C_c^\infty([0,\infty))$ with $\zeta(0)=1$, there exists a unique small
$u_b(t)$ such that replacing $\pi$ by $\pi-u_b(t)\zeta(x/t)$ on $x>0$
gives $[\rho]_0=0$. The estimates \eqref{eq:contact-offsets} and
\eqref{eq:contact-integral} still hold, and $|u_b|+|t\partial_t u_b|\lesssim C_d$.
\end{lemma}

\begin{proof}
By \eqref{eq:selection-isobar} and Lemma~\ref{lem:fan-contact}\,\ref{lem:thermal-profile},
$v^C(0)$ lies between $v_*$ and $v^*$. Thus \eqref{eq:strengths} gives
\begin{align*}
 |v_*-v^C(0)|+|v^*-v^C(0)|&=\delta_C,\qquad
 \max_{v\in\{v_-,v_*,v^*,v_+,v^C(0)\}}|v-v_m|\le\delta .
\end{align*}
For small $\delta$, these volumes lie in a fixed compact subinterval of
$\{v>0:1/v>\bg\}$. By \eqref{eq:fan} and \eqref{eq:contact-intro}, we have
\begin{align*}
 \theta_*&=\theta_-(v_-/v_*)^{\gamma-1},\qquad
 u_*-u_-=\int_{v_-}^{v_*}c(v,S(v_-,\theta_-))\,dv,\\
 \theta&=\frac{v}{R}\big(p^m-p^\phi(v)\big)
 \qquad\text{for }v=v_*,\,v^C(0),\,v^*\text{ on }CD_2 .
\end{align*}
With $Z_m$ fixed, these relations bound $\theta_-,\theta_*,\theta^C(0)$ and $\theta^*$
above and away from zero for small $\delta$. Since $u^*=u_*=u^C(0)$, the mean value theorem gives
\begin{align*}
 |\firstmiddle-\leftstate|&\lesssim\delta_R,\\
 |\firstmiddle-\central|+|\secondmiddle-\central|&\lesssim\delta_C .
\end{align*}
Since $0<\sigma<c(v^*,\theta^*)$, \eqref{eq:rh} and \eqref{eq:neutral} give
\begin{align*}
 |u_+-u^*|&=\sigma\delta_S,\qquad |P(v_+,\theta_+)-p^m|=\sigma^2\delta_S,\\
 |\theta_+-\theta^*|&\lesssim |v_+-v^*|+|P(v_+,\theta_+)-p^m|\lesssim\delta_S .
\end{align*}
This proves \eqref{eq:entry-ends}. For $b\equiv0$, Lemma~\ref{thm:layer} also gives
$\state_\infty=(Z_m,\tfrac{\tau}{q}\log(1/v_m-\bg),0)$.

Differentiating \eqref{eq:neutral} with respect to $\varrho$ and $T$, we obtain
\begin{align}
 \varrho_P&=\left(RT+\frac{\tau\varrho}{\varrho-\bg}\right)^{-1},
 \qquad \varrho_T=-R\varrho\varrho_P,\nonumber\\
 \chem^e_P&=\left(\frac{\tau}{\varrho-\bg}+\frac{RT}{\varrho}\right)\varrho_P=V,\nonumber\\
 \chem^e_T&=R\log\varrho+\frac{\varrho_T}{\varrho_P}\chem^e_P
 =R(\log\varrho-1).\label{eq:isobar-inverse}
\end{align}
We write $\widetilde z=(\Phi-\Phi^e(\pi,\Theta),F_1)$.
By \eqref{eq:contact-inverse}, we have
\begin{align}\label{eq:contact-density-log}
 \rho&=\varrho(\pi,\Theta)\exp\left(\frac{\widehat h-q\widetilde z_1}{R\Theta}\right).
\end{align}
At $(\pi,\Theta)=(p^m,\theta^C(0))$, $\widetilde z=0$, $\widehat h=0$ and $b=\bg$,
the Jacobian in $\widetilde z$ is
\begin{align*}
 J_*&=\begin{pmatrix}
 0&v^C(0)\\
 \dfrac q\varepsilon\left(v^C(0)\tfrac q\tau e^{q\phi^C(0)/\tau}+\dfrac q{R\theta^C(0)}\right)&0
 \end{pmatrix}.
\end{align*}
Taking $\partial_x\Phi^e(\pi,\Theta)$ separately on each half-line, we rewrite
\eqref{eq:contact-inverse} in the sense of distributions as
\begin{align}
 (\partial_x-J_*)\widetilde z
 &=-\big(\partial_x\Phi^e(\pi,\Theta),0\big)-\big([\Phi^e(\pi,\Theta)]_0,0\big)\delta_{\{0\}}+\mathcal R_1,
 \label{eq:contact-linearized}\\
 \mathcal R_1&=\left(\frac{\widetilde z_2}{\rho},
 \frac q\varepsilon\left(\frac{e^{q(\Phi^e(\pi,\Theta)+\widetilde z_1)/\tau}+b}{\rho}-1\right)\right)
 -J_*\widetilde z,\nonumber
\end{align}
where $\delta_{\{0\}}$ is the Dirac mass at zero.
The eigenvalues of $J_*$ are $\pm\lambda_1$, where $\lambda_1>0$ satisfies
\begin{align*}
 \lambda_1^2&=\frac{qv^C(0)}{\varepsilon}
  \left(v^C(0)\tfrac q\tau e^{q\phi^C(0)/\tau}+\frac q{R\theta^C(0)}\right)
  \ge\frac{q^2v^C(0)}{\varepsilon R\theta^C(0)}\ge c_7^2>0 .
\end{align*}
Integrating \eqref{eq:contact-linearized} from $-\infty$ for $-\lambda_1$
and from $+\infty$ for $\lambda_1$ gives a kernel bounded by $k_0(x)=Ce^{-c_7|x|}$.
By \eqref{eq:contact-density-log}, on a sufficiently small ball we have
\begin{align}
 |\partial_{\widetilde z}\mathcal R_1|&\le\epsilon,\qquad
 |\partial_{\widehat h}\mathcal R_1|\lesssim1,\nonumber\\
 |\mathcal R_1|+|\partial_{(\pi,\Theta)}\mathcal R_1|
 &\lesssim|\widetilde z|+|\widehat h|+|b-\bg| .\label{eq:ci-remainder}
\end{align}
Indeed, $\mathcal R_1=0$ for every $(\pi,\Theta)$ at $(\widetilde z,\widehat h,b-\bg)=0$,
and $\partial_{\widetilde z}\mathcal R_1=0$ there at $(p^m,\theta^C(0))$.
For $\bg v^C(0)\le1/2$, \eqref{eq:neutral} and \eqref{eq:contact-density-log}
give uniform bounds on the second derivatives of $\mathcal R_1$ in a fixed neighborhood.
We take $\epsilon>0$ so small that
\begin{align*}
 \sum_{n\ge0}\epsilon^n k_0^{*(n+1)}(x)
 &\le Ce^{-c_7|x|/2}\sum_{n\ge0}
 \big(\epsilon\|e^{c_7|\cdot|/2}k_0\|_{L^1}\big)^n
 \lesssim e^{-c_7|x|/2}.
\end{align*}
Thus for fixed small $\widehat h$, \eqref{eq:contact-linearized} defines a contraction
in $L^\infty$. The point mass gives $[\widetilde z]_0=-([\Phi^e(\pi,\Theta)]_0,0)$.
With $k_1(x)=Ce^{-c_7|x|/4}$, \eqref{eq:contact-density-log} and \eqref{eq:ci-remainder} give
\begin{align*}
 |\rho_1-\rho_2|&\lesssim|\widehat h_1-\widehat h_2|+k_1*|\widehat h_1-\widehat h_2|,\\
 \left|\int_{i\infty}^x R\log(\rho_1/\rho_2)g_1\,ds\right|
 &\lesssim\|g_1\|_{L^1}\|\widehat h_1-\widehat h_2\|_{L^\infty}.
\end{align*}
Since \eqref{eq:ci-temperature} and \eqref{eq:ci-data} imply
$\|g_1\|_{L^1}+\|t\partial_t g_1\|_{L^1}\lesssim|\theta^*-\theta_*|$,
\eqref{eq:contact-inverse} has a unique small fixed point.
The iteration from zero preserves the limits at infinity by \eqref{eq:background}
and \eqref{eq:ci-temperature}--\eqref{eq:ci-data}.

Time differences in both contractions give local Lipschitz continuity in $t$ with values in $L^\infty$. By \eqref{eq:ci-data} and dominated convergence,
$t\partial_t$ commutes with the traces of $\pi,\Theta,\widehat h$.
We set $\chi_1=e^{-c_8(|x|-K_1t)_+}$ with $0<c_8<c_7/4$.
For $j=0,1$, \eqref{eq:ci-temperature} and \eqref{eq:ci-data} give
\begin{align*}
 |\partial_x(t\partial_t)^j\Phi^e(\pi,\Theta)|
 &\lesssim\frac{|\theta^*-\theta_*|\Gamma+L_d\omega}{d}
     +\frac{\mathcal A}{\Lambda_j}\chi_{\{|x|\le K_1t\}},\\
 |[(t\partial_t)^j\Phi^e(\pi,\Theta)]_0|&\lesssim\mathcal A .
\end{align*}
Since $|\theta^*-\theta_*|/d\le\mathcal A$ and $|m(x+s)-m(x)|\le|s|/d$, we have
\begin{align*}
 k_1*T_d&\lesssim T_d,\qquad k_1*\chi_{\{|x|\le K_1t\}}\lesssim\chi_1,\\
 k_1*\big(Q_d(|b-\bg|+\HH)\big)&\lesssim Q_d\HH .
\end{align*}
Applying \eqref{eq:ci-remainder} to \eqref{eq:contact-linearized} and its time derivative,
we obtain
\begin{align}
 |\mathcal E|&\lesssim|\widehat h|+k_1*|\widehat h|+\HH+T_d
 +(\mathcal A/t)\chi_1,\nonumber\\
 |t\partial_t\mathcal E|&\lesssim |t\partial_t\widehat h|+k_1*|t\partial_t\widehat h|
 +|\widehat h|+k_1*|\widehat h|
 +T_d+Q_d\HH+(\mathcal A/\Lambda)\chi_1 .
 \label{eq:ci-convolution}
\end{align}

To estimate $\widehat h$, we use \eqref{eq:contact-inverse} and
\eqref{eq:contact-density-log}. For $ix>0$, we have
\begin{align}
 |\widehat h(x)|&\lesssim\int_{|s|\ge|x|}|\mathcal E(s)|\,|g_1(s)|\,ds,\nonumber\\
 |t\partial_t\widehat h(x)|&\lesssim\int_{|s|\ge|x|}
 \big(|t\partial_t\mathcal E|\,|g_1|+|\mathcal E|(|g_1|+|t\partial_t g_1|)\big)\,ds .
 \label{eq:ci-halves}
\end{align}
By the definition of $a_d$ and the Cauchy--Schwarz inequality, we obtain
\begin{align}
 \int_{|s|\ge|x|}\Gamma\HH\,\frac{ds}{d}
 &\le\frac{\sqrt{\Gamma(x)}}{d}\int_\RR\sqrt\Gamma\HH\,ds
 \le\frac{a_d}{\sqrt d}\sqrt{\Gamma(x)},\nonumber\\
 \int_{|s|\ge|x|}\omega\HH\,\frac{ds}{d}
 &\le\frac{\|\HH\|_{L^2}}{d}
 \left(2\int_{|x|}^\infty(1+s/d)^{-9/4}\,ds\right)^{1/2}
 \lesssim\frac{\|b-\bg\|_{L^2}}{\sqrt d}\omega_1(x).
 \label{eq:ci-tail}
\end{align}
Since $(1+|x|/d)^{1/2}\chi_1(x)\lesssim\sqrt d$ and
$d\mathcal A/\Lambda\lesssim|\theta^*-\theta_*|$, we also have
\begin{align*}
 \frac{\mathcal A L_d}{\Lambda}\int_{|s|\ge|x|}\chi_1\omega\,\frac{ds}{d}
 &\lesssim\frac{\mathcal A L_d}{\Lambda}\chi_1(x)(1+|x|/d)^{-1/8}
 \lesssim\frac{|\theta^*-\theta_*|L_d}{\sqrt d}\omega_1(x).
\end{align*}
Thus \eqref{eq:ci-temperature}, \eqref{eq:ci-data} and \eqref{eq:ci-tail} imply
\begin{align*}
 \int_{|s|\ge|x|}(\HH+T_d+(\mathcal A/\Lambda)\chi_1)(|g_1|+|t\partial_t g_1|)\,ds
 &\lesssim T_d(x),\\
 \int_{|s|\ge|x|}(T_d+k_1*T_d)|g_1|\,ds
 &\lesssim|\theta^*-\theta_*|T_d(x).
\end{align*}
The iteration in \eqref{eq:ci-convolution}--\eqref{eq:ci-halves} therefore
converges in the norm $\|\cdot/T_d\|_{L^\infty}$, first for $\widehat h$
and then for $t\partial_t\widehat h$. This proves \eqref{eq:contact-offsets}.
For the reference data, $\mathcal A=\mathcal A_0$ and $\mathcal I=-[\widehat h^0]_0$,
which give the first estimate in \eqref{eq:contact-integral}.

We denote the difference from the reference solution by $\Delta$ and set
$J_j=\int_\RR|(t\partial_t)^j\Delta\widehat j|\,dx$ for $j=0,1$.
By \eqref{eq:contact-inverse}, $|(t\partial_t)^j\Delta\widehat h|\le J_j$.
By \eqref{eq:ci-temperature} and \eqref{eq:ci-data}, we have
\begin{align*}
 |\partial_x(t\partial_t)^j\Delta\Phi^e(\pi,\Theta)|&\lesssim\mathcal A/\Lambda,
 \qquad |[(t\partial_t)^j\Delta\Phi^e(\pi,\Theta)]_0|\lesssim\mathcal A .
\end{align*}
Since $T_d\lesssim\mathcal A$, \eqref{eq:contact-offsets}, \eqref{eq:ci-remainder}
and the bounded second derivatives of $\mathcal R_1$ give
\begin{align*}
 |\Delta\mathcal R_1|
 &\le\epsilon|\Delta\widetilde z|+C J_0
 +C\mathcal A(\HH+|b-\bg|+\mathcal A),\\
 |t\partial_t\Delta\mathcal R_1|
 &\le\epsilon|t\partial_t\Delta\widetilde z|+C(|\Delta\widetilde z|+J_0+J_1)
 +C\mathcal A(\HH+|b-\bg|+\mathcal A).
\end{align*}
Applying \eqref{eq:contact-linearized} first to $\Delta\widetilde z$ and then
to $t\partial_t\Delta\widetilde z$, we deduce from \eqref{eq:contact-density-log} that
\begin{align}\label{eq:contact-log}
 \sum_{j=0}^1\left|(t\partial_t)^j\Delta\log\frac{\rho}{\varrho(\pi,\Theta)}\right|
 &\lesssim J_0+J_1+\mathcal A\big(e^{-c_8|x|}+\HH+1/\Lambda+\mathcal A\big).
\end{align}
Combining \eqref{eq:contact-log} with \eqref{eq:ci-data} and \eqref{eq:ci-tail}, we obtain
\begin{align*}
 J_0+J_1
 &\le C|\theta^*-\theta_*|(J_0+J_1)
  +C\mathcal A\int_\RR\big(e^{-c_8|x|}+\HH+1/\Lambda+\mathcal A\big)
  (|g_1|+|t\partial_t g_1|)\,dx\\
 &\quad+C\mathcal A\int_\RR\Gamma(\HH+\mathcal A)\,\frac{dx}{d}\\
 &\le C|\theta^*-\theta_*|(J_0+J_1)+C C_d .
\end{align*}
This proves \eqref{eq:contact-integral} for sufficiently small $|\theta^*-\theta_*|$.

Finally, we set
\begin{align*}
 \pi_{\xi_b}&=\pi-\chi_{\{x>0\}}\xi_b\zeta(x/t),\\
 \widetilde F(t,\xi_b)&=[\chem^e(\pi_{\xi_b},\Theta)]_0-\int_\RR\widehat j_{\xi_b}\,dx ,
\end{align*}
where $\widehat j_{\xi_b}$ corresponds to $\pi_{\xi_b}$.
By \eqref{eq:contact-inverse}, $\widetilde F(t,\xi_b)=R y(t,0)[\log\rho]_0$
for the corresponding density. By the jump condition on $\pi$ and \eqref{eq:isobar-inverse}, we have
\begin{align*}
 [\chem^e(\pi,\Theta)]_0-\mathcal I
 &=\int_{\pi(0-)}^{\pi(0+)}\big(V(P,y(t,0))-V(p^m,y(t,0))\big)\,dP,\\
 \partial_{\xi_b}[\chem^e(\pi_{\xi_b},\Theta)]_0
 &=-V(\pi(0+)-\xi_b,y(t,0))\le-c_0<0 .
\end{align*}
The first integral and its $t\partial_t$ derivative are $O(\mathcal A^2)$ by
\eqref{eq:ci-data}. Hence \eqref{eq:contact-integral} yields
\begin{align}
 |\widetilde F(t,0)|+|t\partial_t\widetilde F(t,0)|&\lesssim C_d .
 \label{eq:ci-jump}
\end{align}
For small $\xi_b$, the contraction estimates for \eqref{eq:contact-linearized}
and \eqref{eq:contact-inverse} give
\begin{align*}
 \sum_{j=0}^1\int_\RR|(t\partial_t)^j(\widehat j_{\xi_b}-\widehat j)|\,dx
 &\lesssim(\|g_1\|_{L^1}+\|t\partial_t g_1\|_{L^1})|\xi_b|
 \lesssim|\theta^*-\theta_*||\xi_b| .
\end{align*}
The same estimate holds for any two small parameters. Hence
$\partial_{\xi_b}\widetilde F\le-c_0/2$ a.e., and the unique small zero $u_b$
satisfies $|u_b|\lesssim C_d$ by \eqref{eq:ci-jump}.
By \eqref{eq:isobar-inverse}, we also have
\begin{align*}
 |t\partial_t(\widetilde F(t,\xi_b)-\widetilde F(t,0))|&\lesssim|\xi_b|.
\end{align*}
The integrated bound holds for all small $\xi_b$ by continuity.
Taking differences in $\log t$ at fixed $\xi_b=u_b(t)$, we obtain
\begin{align*}
 |t\partial_t u_b|&\lesssim |t\partial_t\widetilde F(t,0)|+|u_b|\lesssim C_d .
\end{align*}
Since $a_d\lesssim1+\|b-\bg\|_{L^2}$ and $C_d\lesssim\mathcal A$,
$\pi_{u_b}$ satisfies \eqref{eq:ci-data}, with $K_1$ enlarged if necessary.
\end{proof}

We now construct the contact wave in $\Omega_0$. For $i=\pm1$, we use the sound speeds
$c_-=c(v_*,\theta_*)$, $c_+=c(v^*,\theta^*)$ and the entropies
$S_-=S(v_*,\theta_*)$, $S_+=S(v^*,\theta^*)$.
With $\rightstate$ fixed, we set
\begin{align*}
 A_0&=\frac12\left(\frac{dP^*}{d\delta_S}+c_+\frac{du^*}{d\delta_S}\right),
 & b_r&=\frac1{2A_0}\left(\frac{dP^*}{d\delta_S}-c_+\frac{du^*}{d\delta_S}\right),\\
 b_s&=\frac1{A_0}\frac{dS^*}{d\delta_S}, & \sigma_0&=\frac{\gap}{c_+}.
\end{align*}
For given $f_\pm$ and $ix\ge0$, we define
\begin{align}\label{eq:signals}
 \begin{aligned}
 y_i^a&=f_i(t-|x|/c_i),& p_i^a&=y_i^a+r_i,& u_i^a&=i(y_i^a-r_i)/c_i,\\
 r_-&=s_-=0,& r_+&=b_r f_+\left(\frac{\sigma_0(t+x/c_+)}{1+\sigma/c_+}\right),&
 s_+&=b_s f_+(\sigma_0 x/\sigma).
\end{aligned}
\end{align}
We use \eqref{eq:signals} for nonnegative arguments of $f_\pm$.
The state $Q_i^a=(Z,\tfrac{\tau}{q}\log(1/v-\bg),0)$ is determined by
$(P,u,S)=(p^m+p_i^a,u_*+u_i^a,S_i+s_i)$.

\begin{lemma}\label{thm:contact}
We fix $\max_i a_i<\nu<\min\{c_-,\sigma\}$ with both gaps bounded below by a positive constant.
We assume that $\amp$ is sufficiently small independently of the total variation of $b$,
and that the wave strengths in \eqref{eq:strengths} are sufficiently small.
Then there exist $f_\pm\in C^2$ vanishing for $t\le1$ and, for large $t$,
a continuous profile $\cent=(V_c,U_c,\Theta_c,\Phi_c,F_c)$ with heat flux $H_c$
and an extension satisfying $\eqref{eq:nsp}_4$ on $\RR$ for $b$.
We write $Z_c=(V_c,U_c,\Theta_c)$. For $r=2^j$, $j\ge0$, we have
\begin{align}\label{eq:contact-history}
 \left(\sum_r r^{1/2}\left[\sup_{r\le t\le 2r}(|f_i|+t|f_i'|+t^{11/8}|f_i''|)\right]^2\right)^{1/2}\lesssim |\theta^*-\theta_*|
\end{align}
and the same norm restricted to $r\ge c_0\delta_S^{-4}$ is
$\epsilon_1|\theta^*-\theta_*|$ as $\sizew\to0$ for each fixed $c_0>0$.
On $|x|\le\nu t$, we set $W=t^{-1/2}(1+|x|/\sqrt t)^{-9/8}$
and define $P_c$ by $\chem^e(P_c,\Theta_c)=\chem(\cent)$.
The profile satisfies
\begin{align}\label{eq:contact-residuals}
\begin{aligned}
 &\big\|(V_{c,t}-U_{c,x},\Theta_c S(\cent)_t-H_{c,x})\big\|_{(L_t^1L_x^2\cap L^2_{t,x})+W L^2_{t,x}}\\
 &\quad+\big\|(U_{c,t}+p(\cent)_x+q F_c,U_{c,x}^2)\big\|_{L_t^1L_x^2\cap L^2_{t,x}}\\
 &\quad+\big\|(U_{c,x},\kappa(\Theta_c)\Theta_{c,x}/V_c-H_c,H_c^2,H_{c,x},H_{c,t},(\cent,P_c)_t)\big\|_{L^2_{t,x}}
 \lesssim |\theta^*-\theta_*|.
\end{aligned}
\end{align}
With $(V_s,\phi_s,F_s)$ evaluated at $(P_c,\Theta_c)$, there exists $l(t)\ge0$ such that
\begin{align}\label{eq:contact-pointwise}
\begin{aligned}
 |(V_c-V_s,\Phi_c-\phi_s,F_c-F_s)|+|(P_c,\Theta_c)_x|
 &\le C|\theta^*-\theta_*|W+l(t),\\
 |(\cent,P_c)_t|&\le C|\theta^*-\theta_*|W^2+l(t),\\
 \|l\|_{L^1}+\sup_t t|l(t)|&\lesssim|\theta^*-\theta_*|.
\end{aligned}
\end{align}
For fixed $b$, uniformly for small waves, we have
\begin{align*}
 \|\cent-\state_s\|_{L^\infty}&\lesssim|\theta^*-\theta_*|,\qquad
 \|(\cent-\state_s)_x\|_{L^2}\to0\quad(t\to\infty).
\end{align*}
For each fixed wave, $\cent\to\state_s$ locally uniformly. On $|x|\le\nu t$, we have uniformly
\begin{align*}
 Z_c-(V(p^m,\theta^C(x/\sqrt t)),u_*,\theta^C(x/\sqrt t))-Z_s(x)+\central&\to0 .
\end{align*}
For $0<a'<a''<\nu$, $M>0$ and any monotone, locally absolutely continuous curve
with $a'\le ix(t)/t\le a''$ and $|x'(t)|\ge a_3>0$, we have
\begin{align}\label{eq:contact-ray}
\begin{aligned}
 \int_T^\infty\left(|(\cent-Q_i^a)(t,x(t))|^2+
 \int_{|x-x(t)|\le M}|\cent-Q_i^a|^2\,dx\right)dt&\to0,\\
 \int_T^\infty\sup_{a'\le ix/t\le a''}
 |(\Theta_{c,x},U_{c,x},P_{c,x},H_c,(\cent,P_c)_t)|\,dt&\to0
\end{aligned}
\end{align}
as $T\to\infty$, also if $\sizew\to0$ simultaneously.
\end{lemma}

\begin{proof}
We fix $\nu<\nu'<\nu_1<\nu_3<\min\{c_-,\sigma\}$ with fixed gaps and $0<\eta<1/16$.
For $r\ge1$, we set $L(r)=r^{-1/4}b_0(r)$, where $b_0\ge0$ is smooth and satisfies
\begin{align}\label{eq:contact-envelope}
 |rb_0'|&\le\eta b_0,\qquad |r^2b_0''|\lesssim b_0,\qquad
 \sum_{j=0}^\infty\sup_{2^j\le r\le2^{j+1}} b_0(r)^2\lesssim |\theta^*-\theta_*|^2 .
\end{align}
For a locally Lipschitz function $f$, we assume
\begin{align*}
 |f(s)|+(1+|s|)|f'(s)|&\le L(1+|s|),\qquad L_d=L(d).
\end{align*}
We first construct $z(t,s)$ for $t\ge4$ with continuous $z_t,z_s,z_{ss}$.
At time $t$, $z$ depends only on $f|_{[-\nu_3t,\nu_3t]}$ and is independent of $L$.
We claim that
\begin{align}\label{eq:contact-scalar}
\begin{aligned}
 |z-Z^K(s/d)|&\lesssim L(d+|s|),\\
 d|z_s|+d^2|z_{ss}|+d|t\partial_t z_s|&\lesssim |\theta^*-\theta_*|\Gamma+L_d\omega,\\
 |t\partial_t z|&\lesssim |\theta^*-\theta_*| m\Gamma+|\theta^*-\theta_*|^{2/3}L_d^{1/3}.
\end{aligned}
\end{align}
where $\partial_t z_s$ is a weak derivative. For $|s|\le\nu_1t$ and some $c_2>0$, we have
\begin{align}\label{eq:contact-scalar-inner}
 |t\partial_t z|&\lesssim |\theta^*-\theta_*|\Gamma+L_d\omega,\qquad
 |z_t-a(z)z_{ss}|\lesssim |\theta^*-\theta_*|\exp(-c_2t).
\end{align}
For each $0<\nu_2<\nu_1$, we also have, on $\nu_2t\le is\le\nu_1t$ and for some $c_3>0$,
\begin{align}\label{eq:contact-outer}
 |z-K(\theta_i)-f(s)|\lesssim L(t)/d+|\theta^*-\theta_*|\exp(-c_3t).
\end{align}

By \eqref{eq:kappa-law}, \eqref{eq:neutral} and \eqref{eq:selection-isobar},
$K'=k$, $H'$ and $a$ are uniformly positive and bounded near the profile,
and $a$ has bounded $C^1$ norm. From \eqref{eq:thermal} we obtain
\begin{align*}
 a(Z^K)(Z^K)''&=-\frac{\xi}{2}(Z^K)',\\
 (Z^K)'(\xi)&=(Z^K)'(0)\exp\left(-\int_0^\xi\frac{u}{2a(Z^K(u))}\,du\right),\\
 \int_\RR |(Z^K)'|\,d\xi&=|K(\theta^*)-K(\theta_*)|\sim|\theta^*-\theta_*|.
\end{align*}
For $i\xi\ge0$, we thus obtain
\begin{align}\label{eq:contact-K-decay}
 |Z^K-K(\theta_i)|+|(Z^K)'|+|(Z^K)''|
 &\lesssim |\theta^*-\theta_*|\exp(-c_1\xi^2).
\end{align}

We extend $a$ by a smooth cut-off near $z_*$ so that $a\sim1$, $a'$ is bounded
and $\|a-a_*\|_{L^\infty}$ is small, where $a_*=a(z_*)$.
We first solve
\begin{align}\label{eq:contact-diffusion}
 z_t&=a(z)z_{ss},\qquad z(1,s)=Z^K(s)+f(s).
\end{align}
For $z_t-a_*z_{ss}=J$ on $[u,v]$, we take $T=v-u$ and $t=u+\ell$.
Integration by parts gives
\begin{align}\label{eq:contact-parabolic}
 \int_0^T\!\int_\RR (z_t^2+a_*^2 z_{ss}^2)\,ds\,d\ell+a_*\|z_s(v)\|_{L^2}^2
 &=\int_0^T\!\int_\RR J^2\,ds\,d\ell+a_*\|z_s(u)\|_{L^2}^2 .
\end{align}
For zero initial data, the heat kernel $G_r(s)=(4\pi r)^{-1/2}e^{-s^2/(4r)}$ gives
\begin{align}\label{eq:contact-kernel}
 \|z\|_{L^\infty}&\le\left(\int_u^v\|G_{a_*(v-t)}\|_{L^2}^2\,dt\right)^{1/2}
 \|J\|_{L^2_{t,s}}\le C(v-u)^{1/4}\|J\|_{L^2_{t,s}} .
\end{align}
For bounded uniformly continuous data with derivative in $L^2$, we first cut off
on $N_1\le|s|\le2N_1$ and then smooth the data. The term containing the derivative of the cut-off
is $O(N_1^{-1/2})$ in $L^2$. Thus \eqref{eq:contact-parabolic} passes to the limit in
$C_tL_s^2$ for $z_s$, and the solutions converge locally uniformly.
For solutions $z_1,z_2$ with common initial data and sources $J_1,J_2$
in the ball $\|J\|_{L^2_{t,s}}\le1+\|z_s(u)\|_{L^2}$, \eqref{eq:contact-parabolic}
and \eqref{eq:contact-kernel} give
\begin{align*}
 \|(a(z)-a_*)z_{ss}\|_{L^2_{t,s}}
 &\le C\|a-a_*\|_{L^\infty}(1+\|z_s(u)\|_{L^2}),\\
 \|(a(z_1)-a_*)z_{1,ss}-(a(z_2)-a_*)z_{2,ss}\|_{L^2_{t,s}}
 &\le C\|a-a_*\|_{L^\infty}\|J_1-J_2\|_{L^2_{t,s}}\\
 &\quad+C(v-u)^{1/4}(1+\|z_s(u)\|_{L^2})\|J_1-J_2\|_{L^2_{t,s}} .
\end{align*}
Hence $J\mapsto(a(z)-a_*)z_{ss}$ is a contraction for small $v-u$.
At the fixed point, \eqref{eq:contact-diffusion} gives
\begin{align*}
 \frac{d}{dt}\|z_s\|_{L^2}^2&=-2\int a(z)z_{ss}^2\,ds,\qquad
 \|z_s(1)\|_{L^2}\lesssim|\theta^*-\theta_*|.
\end{align*}
If $z(1,s)\le k_0$, we multiply \eqref{eq:contact-diffusion} by $(z-k_0)_+/a(z)$ to obtain
\begin{align*}
 \frac{d}{dt}\int_{\RR}\int_{k_0}^{z(t,s)}
       \frac{(r-k_0)_+}{a(r)}\,dr\,ds
 &=-\int_{\{z>k_0\}} z_s^2\,ds,\\
 0\le\int_{k_0}^{z(t,s)}\frac{(r-k_0)_+}{a(r)}\,dr
 &\le C|z(t,s)-z(1,s)|^2 .
\end{align*}
Since $z_t\in L^2_{t,s}$, Taylor's formula justifies the chain rule.
The lower bound follows similarly. Thus the solution stays in the original range
and extends globally with a uniform time step.

For $b_1>0$, we set $w_b=(z(t+b_1)-z(t))/b_1$ and
$a_1=\int_0^1 a'(z(t)+l b_1w_b)\,dl$. By \eqref{eq:contact-diffusion}, we have
\begin{align}\label{eq:contact-time-increment}
 (w_b)_t&=a(z(t+b_1))(w_b)_{ss}+a_1 w_b z_{ss}(t),\qquad |a_1|\le\|a'\|_{L^\infty} .
\end{align}
Multiplying \eqref{eq:contact-time-increment} by $w_b$ and integrating
by parts, we obtain
\begin{align*}
 &\frac12\frac{d}{dt}\|w_b\|_{L^2}^2+\int a(z(t+b_1))|(w_b)_s|^2\,ds\\
 &\quad=-\int a'(z(t+b_1))z_s(t+b_1)w_b(w_b)_s\,ds
            +\int a_1 w_b^2z_{ss}(t)\,ds .
\end{align*}
Since $\|w_b\|_{L^\infty}^2\le2\|w_b\|_{L^2}\|(w_b)_s\|_{L^2}$,
Young's inequality gives
\begin{align*}
 (\|w_b\|_{L^2}^2)' + (\inf a)\|(w_b)_s\|_{L^2}^2
 &\lesssim (\|z_s(t+b_1)\|_{L^2}^4+\|z_{ss}(t)\|_{L^2}^{4/3})\|w_b\|_{L^2}^2 .
\end{align*}
On every finite interval away from $t=1$, the coefficient is integrable uniformly in $b_1$.
Averaging the initial time over an earlier interval and using
$\|w_b\|_{L^2_{t,s}}\le\|z_t\|_{L^2_{t,s}}$ on the enlarged interval,
we deduce from Gronwall's inequality that
\begin{align*}
 w=z_t&\in L^\infty_tL^2_s\cap L^2_tH^1_s,\qquad z_s\in L^\infty_t H^1_s .
\end{align*}
Passing to the limit in \eqref{eq:contact-time-increment} gives
\begin{align}\label{eq:contact-w-eq}
 w_t&=(a w_s)_s-a'z_s w_s+a'w^2/a .
\end{align}
Indeed, $w_b\to w$ strongly in $L^2$ and $(w_b)_s\rightharpoonup w_s$ in $L^2$.
For $D_jw=(w(t,s+j)-w(t,s))/j$, $j\ne0$, we test \eqref{eq:contact-w-eq}
against $-D_{-j}D_jw$. Since $\|D_{-j}D_jw\|_{L^2}\le\|\partial_sD_jw\|_{L^2}$, we obtain
\begin{align*}
 \frac{d}{dt}\|D_jw\|_{L^2}^2+(\inf a)\|\partial_sD_jw\|_{L^2}^2
 &\lesssim \|z_s\|_{L^\infty}^2\|w_s\|_{L^2}^2+\|w\|_{L^\infty}^2\|w\|_{L^2}^2 .
\end{align*}
Averaging again and letting $j\to0$, we obtain $w_{ss},w_t\in L^2_{t,s}$ locally in time.
After a time cut-off, continuity of heat kernel translations in $L^2_{t,s}$
gives continuity of $w$, and hence of $z_{ss}=w/a$ and $z_s$.
We denote the oscillation of $z$ on $|s-s_0|\le r$, $t_0-r^2\le t\le t_0$
by $\omega_0$, where $t_0-r^2>1$. On the cylinder of radius $r/2$, we claim that
\begin{align}\label{eq:contact-interior}
 r|z_s|+r^2|w|+r^3|w_s|&\lesssim \omega_0 .
\end{align}
By scaling we take $r=1$. With nested cut-offs $\psi$ vanishing on the parabolic boundary,
we test \eqref{eq:contact-diffusion} by $\psi^2(z-k_1)/a(z)$ for $k_1$ in the range of $z$,
and $(z_s)_t=(a z_{ss})_s$ by $\psi^2z_s$. On successively smaller cylinders
of radius $1/2<r<1$, we take $t=t_0-r^2+\ell$ and obtain
\begin{align*}
 \int_0^{r^2}\!\int_{s_0-r}^{s_0+r} z_s^2\,ds\,d\ell\lesssim \omega_0^2,\qquad \int_0^{r^2}\!\int_{s_0-r}^{s_0+r} (z_{ss}^2+w^2)\,ds\,d\ell\lesssim \omega_0^2 .
\end{align*}
If $|w|\le B_1$, then $|z_{ss}|\lesssim B_1$ and spatial differences give
$|z_s|\lesssim 1+B_1$. Testing \eqref{eq:contact-w-eq} against $\psi^2w$
and applying Young's inequality, we obtain $\int_0^{r^2}\!\int_{s_0-r}^{s_0+r} w_s^2\,ds\,d\ell\le C_{B_1}\omega_0^2$
on a smaller cylinder. For a further cut-off, we have
\begin{align*}
 (\partial_t-a_*\partial_{ss})(\psi w)
 &=(a-a_*)(\psi w)_{ss}+\psi a'w^2/a+\psi_t w\\
 &\quad -a(2\psi_s w_s+\psi_{ss}w).
\end{align*}
By \eqref{eq:contact-parabolic} and \eqref{eq:contact-kernel}, we absorb the first term to obtain
\begin{align}\label{eq:contact-local-w}
 \|(\psi w)_{ss}\|_{L^2_{t,s}}+\|\psi w\|_{L^\infty}\le C_{B_1}\omega_0 .
\end{align}
We set $D_1=\min\{1-|s-s_0|,\sqrt{t-t_0+1}\}$.
If $\max D_1^2|w|>16$, we rescale at a maximum point by $|w|^{-1/2}<D_1/4$.
Since $D_1$ stays above half its value there, \eqref{eq:contact-local-w}
in the rescaled variables gives
\begin{align*}
 \sup|w|\le4,\qquad 1=|w(0,0)|\le C_4\omega_0<1
\end{align*}
for small $|\theta^*-\theta_*|$. Thus \eqref{eq:contact-local-w} and spatial differences
give $|w|+|z_s|\lesssim\omega_0$ in the interior.
To estimate $w_s$ at $s_0$, we freeze $a$ at $a(z(t,s_0))$ and use
$G_r$ with $r=\int_u^t a(z(l,s_0))\,dl$. We have
\begin{align*}
 \|G_r'\|_{L^1}\lesssim r^{-1/2},\quad \|sG_r'\|_{L^2}\lesssim r^{-1/4},\quad |a(z(t,s))-a(z(t,s_0))|\le C|s-s_0| .
\end{align*}
Since $\psi_s$ vanishes near $s_0$, its contribution is $O(\omega_0)$.
For the term containing $(\psi w)_{ss}$, the Cauchy--Schwarz inequality gives
\begin{align*}
 C\|(\psi w)_{ss}\|_{L^2_{t,s}}\left(\int_0^1r^{-1/2}\,dr\right)^{1/2}\le C\omega_0 .
\end{align*}
The $L^1$ bound on $G_r'$ controls the remaining terms.
Truncating the time integral at $t-\epsilon$ gives the same bound for the heat
average of $(\psi w)_s$. The kernels are bounded by $CG_{C\epsilon}$, so these
averages converge locally in $L^2$ by translation continuity.
Restoring the scale proves \eqref{eq:contact-interior}. Since $z_{ss}=w/a(z)$,
we also obtain
\begin{align*}
 |z_{ss}(t,s)-z_{ss}(t,s')|\le C\omega_0/r^3\,|s-s'| .
\end{align*}
For $z_0=Z^K(s/d)$, \eqref{eq:contact-diffusion} and \eqref{eq:contact-K-decay} give
\begin{align}\label{eq:contact-comparison}
\begin{aligned}
 (\partial_t-a(z)\partial_{ss})(z-z_0)&=B_2(z-z_0),\qquad
 B_2=z_{0,ss}\int_0^1 a'(z_0+l(z-z_0))\,dl,\\
 |B_2|&\le C|\theta^*-\theta_*|\exp(-c_1s^2/t)/t .
\end{aligned}
\end{align}
For $0<\beta<1$, we set $p_\beta=G_{a_*}*|\cdot|^{-\beta}$. By scaling, we obtain
\begin{align*}
 a_*p_\beta''+\xi p_\beta'/2&=-\beta p_\beta/2,\qquad
 p_\beta\sim(1+|\xi|)^{-\beta},\qquad |p_\beta''|\lesssim p_\beta .
\end{align*}
For $|\xi|\ge2$, the part with kernel argument of absolute value at most $|\xi|/2$ gives the algebraic
bound. The remainder decays exponentially, also after two kernel derivatives.
On compact intervals $p_\beta$ is positive.
By \eqref{eq:contact-envelope} and \eqref{eq:contact-comparison}, we have
\begin{align*}
 (\partial_t-a(z)\partial_{ss}-B_2)(L_d p_{1/2}(s/d))
 &\ge\left(\frac14-\frac18-\frac\eta2-C|\theta^*-\theta_*|\right)\frac{L_d p_{1/2}}t,\\
 |(\partial_t-a(z)\partial_{ss}-B_2) L(\sqrt{t+s^2})|&\le CL(\sqrt{t+s^2})/(t+s^2)+C|B_2|L(\sqrt{t+s^2})\\
 &\le CL_d p_{1/2}/t .
\end{align*}
We choose $C_1$ to dominate the initial data and then $C_2$ sufficiently large.
Applying the maximum principle to both signs in \eqref{eq:contact-comparison}
with the additional barrier $\epsilon e^{C_3t}(1+s^2)$ and letting $\epsilon\downarrow0$, we obtain
\begin{align*}
 |z-z_0|&\le C_1 L(\sqrt{t+s^2})+C_2 L_d p_{1/2}(s/d)
 \lesssim L(d+|s|).
\end{align*}
If $b_0$ vanishes anywhere, \eqref{eq:contact-envelope} gives $b_0\equiv0$ and $z=z_0$.
For $|s|\le8d$, we apply \eqref{eq:contact-interior} with $r=d/2$.
For $R_0=|s|>8d$, we compare both signs of $z(u,s')-z(1,s)$ on
$|s'-s|\le R_0/2$, $1\le u\le t$, with the following supersolution, where $a^*=\sup a$.
\begin{align*}
 &C\frac{L(R_0)}{R_0}\sqrt{(s'-s)^2+2a^*(u-1)}+C|\theta^*-\theta_*|\exp(-c_4R_0^2)\\
 &\qquad +C|\theta^*-\theta_*|\sum_{\pm}\exp\big(\pm k_2(s'-s)-k_2R_0/2+a^* k_2^2(u-1)\big).
\end{align*}
The square root has second spatial derivative at most its reciprocal.
The first line controls the initial variation by \eqref{eq:contact-K-decay}
and the bound on $f'$, and the exponentials control the lateral boundary.
Taking $k_2$ a small multiple of $R_0/t$, we bound the difference on the cylinder
of radius $d/2$ by
\begin{align*}
 C L(R_0)d/R_0+C|\theta^*-\theta_*|\exp(-c_5 R_0^2/t).
\end{align*}
Since $L(R_0)d/R_0\lesssim L_d\omega$, \eqref{eq:contact-interior}
gives the derivative bounds in \eqref{eq:contact-scalar} and the comparison gives \eqref{eq:contact-outer} for the untruncated data.
For $0<L_d\le|\theta^*-\theta_*|$, second differences and the Lipschitz estimate give
\begin{align*}
 |(z-z_0)_{ss}|&\le C\left(\frac{L_d}{h^2}+\frac{|\theta^*-\theta_*|h}{d^3}\right)
 \le C\frac{|\theta^*-\theta_*|^{2/3}L_d^{1/3}}{d^2},
 \qquad h=d\left(\frac{L_d}{|\theta^*-\theta_*|}\right)^{1/3}.
\end{align*}
Combining this with \eqref{eq:contact-comparison} and
$|t\partial_t z_0|\lesssim|\theta^*-\theta_*|m\Gamma$ gives the last bound in
\eqref{eq:contact-scalar}. For $L_d>|\theta^*-\theta_*|$, we use $z_t=a(z)z_{ss}$ directly.
To restrict the dependence on $f$, we choose $1<\rho_1<2$ and $\rho_1\nu_1<w_1<w_2<\nu_3$.
For $t_j=\rho_1^{j/2}$, $j\ge1$, and a smooth $\psi$ positive on $(1,\rho_1)$
and zero elsewhere, we solve \eqref{eq:contact-diffusion} with $f_j$ in place of $f$
and denote the solution by $z_j$. We set
\begin{align*}
 f_j(s)=\left(1-\chi\left(\frac{|s|/t_j-w_1}{w_2-w_1}\right)\right)f(s),\qquad
 \psi_j(t)=\frac{\psi(t/t_j)}{\sum_k\psi(t/t_k)},\qquad
 z(t,s)=\sum_j\psi_j(t)z_j(t,s).
\end{align*}
For $\psi_j(t)\ne0$, $f_j=f$ on $|s|\le w_1t/\rho_1$ and $f_j=0$ for $|s|\ge\nu_3t$.
For two active indices, the coefficient in the analogue of \eqref{eq:contact-comparison} satisfies
\begin{align*}
 |B_2(u)|\le\begin{cases}C|\theta^*-\theta_*|/\sqrt{u-1},&1<u\le2,\\C|\theta^*-\theta_*|/u,&u>2.\end{cases}
\end{align*}
Indeed, the preceding square-root barrier and the Lipschitz bound on $Z^K+f_j$
give oscillation $O(|\theta^*-\theta_*|\sqrt{u-1})$ at radius $\sqrt{u-1}/2$
for $1<u\le2$. We then apply \eqref{eq:contact-interior}.
Multiplying the exponential barriers by $\exp(\int_1^t\|B_2(u)\|_{L^\infty}\,du)\le Ct^C$
and taking $k_2>0$ small, we obtain
\begin{align*}
 \sup_{|s|\le\nu_1t}|z_j-z_k|=O(|\theta^*-\theta_*|\exp(-c_6t)),\qquad \nu_1<w_1/\rho_1 .
\end{align*}
Since $\nu_1<w_1/\rho_1$, the same estimate holds on a slightly larger interval.
Differences of step $e^{-c_6t/4}$ and the Lipschitz bound on $z_{ss}$
give exponential decay for the first two spatial derivatives.
Using $\sum_j\psi_j'=0$, we obtain
\begin{align*}
 z_t-a(z)z_{ss}
 =\sum_j\psi_j'(z_j-z_k)+\sum_j\psi_j(a(z_j)-a(z))z_{j,ss} .
\end{align*}
Only a bounded number of cut-offs overlap, and $t|\psi_j'|\le C$.
On $\RR$, we replace $z_k$ in the first sum by $Z^K(s/d)$.
Thus \eqref{eq:contact-scalar} holds globally, while \eqref{eq:contact-scalar-inner}
and \eqref{eq:contact-outer} follow on their respective regions.

We set
\begin{align}\label{eq:layer-map}
 \ell(0)&=0,\qquad \ell'(x)=V_s(x;p^m,\theta^C(0))/v^C(0) .
\end{align}
Lemma~\ref{thm:layer} and \eqref{eq:layer-map} give
\begin{align*}
 |\ell'-1|&\lesssim\HH\lesssim\amp,\qquad
 |\ell(x)-x|\le |x|^{1/2}\|\ell'-1\|_{L^2}\lesssim\|b-\bg\|_{L^2}\sqrt{|x|}.
\end{align*}
We take $C\amp\le\min\{1/2,\nu_1/\nu'-1\}$.
Then $\ell'\sim1$ and $|\ell(x)|\le\nu_1t$ on $|x|\le\nu't$.
Thus we may take $s=\ell(x)$ in \eqref{eq:contact-scalar}--\eqref{eq:contact-outer}
with smaller exponential rates.
In sums over $d=2^j$, $j\ge0$, we take suprema on $d\le\sqrt t\le2d$
and a fixed number of adjacent intervals. Otherwise $d=\sqrt t$. We claim that
\begin{align}\label{eq:contact-background}
 \sum_d a_d^2\lesssim1+\|b-\bg\|_{L^2}^2 .
\end{align}
The part $|x|\le1$ contributes $O((1+\|b-\bg\|_{L^2})/\sqrt d)$ to $a_d$.
For $k=j-\log_2d$, the Cauchy--Schwarz inequality gives
\begin{align*}
 \frac1{\sqrt d}\int_{2^j\le |x|\le2^{j+1}}\sqrt\Gamma\HH\,dx
 &\lesssim 2^{k/2}\exp(-c_9 2^k)\|\HH\|_{L^2(2^j\le |x|\le2^{j+1})}.
\end{align*}
Since $(2^{k/2}e^{-c_9 2^k})_{k\in\mathbb Z}\in\ell^1$,
Young's inequality yields \eqref{eq:contact-background}, with vanishing tails for fixed $b$.

Since $\partial_T S(V(P,T),T)>0$, we may write the neutral temperature as
$\vartheta(P,S)$. With $s_i$ from \eqref{eq:signals}, we set
\begin{align}\label{eq:contact-input}
 f(s)&=\partial_S(K\circ\vartheta)(p^m,S_i)s_i(s)\quad(is>0),\qquad f(0)=0 .
\end{align}
We take $\widehat B_j$ to be the supremum of
$r^{1/4}(|f|+r|f'|)$ on $2^j\le r=1+|s|\le2^{j+1}$. When
$\big(\sum_{j\ge0}\widehat B_j^2\big)^{1/2}\le |\theta^*-\theta_*|$, we choose
\begin{align*}
 b_0(r)&=C\sum_{j\ge0}\widehat B_j\exp\big(-\eta\sqrt{1+(\log r-j\log2)^2}\big).
\end{align*}
For large fixed $C$, $b_0\ge\widehat B_j$ on $[2^j,2^{j+1}]$.
Differentiation and Young's inequality give \eqref{eq:contact-envelope} and
\begin{align*}
 \sum_d\sup_{d\le r\le2d} b_0(r)^2\lesssim\sum_{j\ge0}\widehat B_j^2 .
\end{align*}
Combining this with \eqref{eq:contact-background}, we obtain
\begin{align}\label{eq:contact-scales}
 \sum_d d\big(\mathcal A_0^2+L(d^2)^2\big)&\lesssim |\theta^*-\theta_*|^2,
 \qquad L_d\lesssim |\theta^*-\theta_*|d^{-1/4}.
\end{align}
For $f$ in \eqref{eq:contact-input}, we set $\widehat y=K^{-1}(z)$ and $y(t,x)=\widehat y(t,\ell(x))$.
By \eqref{eq:contact-scalar} and \eqref{eq:layer-map}, $y$ satisfies \eqref{eq:ci-temperature}.
For the reference data $(p^m,y,y_x)$, \eqref{eq:contact-integral} gives
$|\mathcal I|+|t\partial_t\mathcal I|\lesssim\mathcal A_0$.
Moreover, $|y-\theta^C(0)|\lesssim|\theta^*-\theta_*|m+L_d$.
Since $H'(y)y_t=z_t/a(z)$, \eqref{eq:contact-scalar-inner} yields, on $|x|\le\nu't$,
\begin{align}\label{eq:contact-heat}
 |t\partial_t y|&\lesssim |\theta^*-\theta_*|\Gamma+L_d\omega,\qquad
 H'(y)y_t=z_{ss}(t,\ell(x))+O(|\theta^*-\theta_*|\exp(-c_{10}t)).
\end{align}

We define $M(H(y))=V(p^m,y)$ and set
\begin{align*}
 D_H(t,s)&=M''(H(\widehat y))z_s^2/a(z),&
 d_i(t)&=-\int_0^{i\infty}D_H(t,s)\,ds,\\
 u_H(t,s)&=M'(H(\widehat y))z_s-\int_0^s D_H(t,s')\,ds',&
 H_c(t,x)&=z_s(t,\ell(x)).
\end{align*}
In the $x$ coordinate we evaluate $u_H$ at $s=\ell(x)$.
Since $\partial_s H(\widehat y)=z_s/a(z)$, we have
\begin{align*}
 \partial_s u_H&=M'(H(\widehat y))z_{ss}+M''(H(\widehat y))z_s^2/a(z)-D_H
 =M'(H(\widehat y))z_{ss},\\
 u_H-d_i&=M'(H(\widehat y))z_s+\int_s^{i\infty}D_H(t,s')\,ds'.
\end{align*}
Using \eqref{eq:contact-scalar}, $\int_{|s'|\ge |s|}\omega(s')^2\,ds'\lesssim d\omega(s)$
and \eqref{eq:contact-heat}, we obtain
\begin{align}
 |d_i|+|t\partial_t d_i|&\lesssim|\theta^*-\theta_*|^2/d,\nonumber\\
 |u_H-d_i|+|t\partial_t(u_H-d_i)|&\lesssim(|\theta^*-\theta_*|\Gamma+L_d\omega)/d,\label{eq:contact-velocity-error}\\
 \partial_x(u_H(t,\ell(x)))&=\ell'\partial_t V(p^m,y)+O(|\theta^*-\theta_*|e^{-c_{10}t})
 \quad(|x|\le\nu't).\label{eq:contact-velocity}
\end{align}

For $\psi_1\in C_c^\infty(0,1)$ with $\psi_1\ge0$ and $\int_0^1\psi_1\,ds=1$,
we set $\langle J\rangle=\int_0^1\psi_1(s)J(t-\Lambda s)\,ds$.
If $|J|+|t\partial_t J|\le M_2$ on $[t-\Lambda,t]$, then we have
\begin{align}\label{eq:contact-mean}
\begin{aligned}
 |\langle J\rangle-J|&\lesssim M_2\Lambda/t,\qquad
 |\langle J\rangle|+t|\langle J\rangle'|+t\Lambda|\langle J\rangle''|\lesssim M_2 .
\end{aligned}
\end{align}
Indeed, integration by parts in $s$ gives, with $J'$ evaluated at $t-\Lambda s$,
\begin{align*}
 \langle J\rangle'&=\int_0^1\psi_1(s)(1-\Lambda's)J'\,ds,\\
 \langle J\rangle''&=\int_0^1\left\{\frac1\Lambda\partial_s
 [\psi_1(s)(1-\Lambda's)^2]-\Lambda''s\psi_1(s)\right\}J'\,ds .
\end{align*}
Since $|\Lambda'|+t|\Lambda''|\lesssim\Lambda/t$, this proves \eqref{eq:contact-mean}.
For large $t$, we impose
\begin{align}\label{eq:contact-rows}
 [p_i^a]_0=\left\langle\frac{\mathcal I}{V(p^m,y(\cdot,0))}\right\rangle,
 \qquad [u_i^a]_0=\langle d_+-d_-\rangle .
\end{align}
Substituting \eqref{eq:signals} into \eqref{eq:contact-rows}, we obtain
\begin{align}\label{eq:contact-system}
 \begin{pmatrix}1&-1\\1/c_+&1/c_-\end{pmatrix}
 \binom{f_+(t)}{f_-(t)}
 &=\binom{\left\langle\mathcal I/V(p^m,y(\cdot,0))\right\rangle-r_+(t,0)}
 {\langle d_+-d_-\rangle+r_+(t,0)/c_+}.
\end{align}
The determinant $1/c_-+1/c_+$ is bounded away from zero.
By \eqref{eq:rh}, \eqref{eq:scales} and Lemma~\ref{lem:geometry},
we have $\sigma\gtrsim1$, $A_0\gtrsim1$ and
\begin{align}\label{eq:contact-reflection}
 \gap&=\frac{\acurv\delta_S}{c_++\sigma}\lesssim\delta_S,\qquad
 |b_r|+|b_s|\lesssim\delta_S\gap .
\end{align}
By \eqref{eq:contact-input}, the temperature and $\mathcal I$ use $f_+$ only up to
$\sigma_0\nu_3t/\sigma$, while $r_+(t,0)$ uses $\sigma_0t/(1+\sigma/c_+)$.
Both times are at most $t/4$ for small $\delta_S$. We choose a large power of two
$t_0$ with $t-\Lambda\ge t/2\ge4$ for $t\ge t_0$. We set $f_\pm=0$
up to $t_0$ and multiply the right sides of \eqref{eq:contact-rows}
by $\chi(t/t_0-1)$. On $[T,2T]$, $T=2^j\ge t_0$, the right-hand side
of \eqref{eq:contact-system} therefore uses only times up to $T/2$.
The system determines $f_\pm\in C^2$ by induction.

For the estimates we extend the known data by a smooth cut-off in $t/T$,
equal to one up to $1/2$ and zero from $3/4$.
We denote by $N_T$ the sum over both signs of the norms in \eqref{eq:contact-history}
restricted to $2r\le T$. On each time interval we take $\widehat A$
to be the supremum over $0\le ix\le\nu't$ and both signs of
\begin{align*}
 |r_i|+t(|\partial_x r_i|+|\partial_t r_i|)+t\Lambda(|\partial_{xx}r_i|+|\partial_{tt}r_i|).
\end{align*}
From \eqref{eq:contact-reflection} and \eqref{eq:signals} we deduce
\begin{align}\label{eq:contact-rescaling}
 \left(\sum_d d \widehat A^2\right)^{1/2}+\big(\sum_{j\ge0}\widehat B_j^2\big)^{1/2}
 \lesssim {\delta_S}\gap\sigma_0^{-1/4} N_T .
\end{align}
Indeed, the nonzero arguments are comparable to $\sigma_0t$ or $\sigma_0(1+|s|)$.
The rescaled intervals have bounded overlap, and for $r=\sigma_0t$ we have
\begin{align*}
 t\sigma_0|f_i'(r)|&=r|f_i'(r)|,\qquad
 t^{11/8}\sigma_0^2|f_i''(r)|=\sigma_0^{5/8}r^{11/8}|f_i''(r)|,\qquad
 t^{1/4}=\sigma_0^{-1/4}r^{1/4}.
\end{align*}
If $N_T\le C_4|\theta^*-\theta_*|$, then \eqref{eq:contact-rescaling}
gives $\sum_j\widehat B_j^2\le|\theta^*-\theta_*|^2$ for small $\delta_S$.
By \eqref{eq:contact-integral}, \eqref{eq:contact-velocity-error} and
\eqref{eq:contact-mean}, the contribution of the averages in \eqref{eq:contact-system}
on each interval is bounded by
\begin{align*}
 C\sqrt d\left(\mathcal A_0+\frac{|\theta^*-\theta_*|^2}{d}\right)
 &=C\left(|\theta^*-\theta_*|a_d+(1+\|b-\bg\|_{L^2})L_d+\frac{|\theta^*-\theta_*|^2}{\sqrt d}\right).
\end{align*}
Since $\sum_d L_d^2\lesssim\sum_j\widehat B_j^2$ and $\sigma_0\sim\gap$,
\eqref{eq:contact-background} and \eqref{eq:contact-rescaling} yield
\begin{align}\label{eq:contact-induction}
 N_{2T}&\le C_5|\theta^*-\theta_*|+C_6\delta_S\gap^{3/4}N_T .
\end{align}
Thus $C_5,C_6$ are independent of $C_4$. Taking $C_4>2C_5$ and
$C_6\delta_S\gap^{3/4}<1/2$, we obtain $N_{2T}\le C_4|\theta^*-\theta_*|$
by induction in \eqref{eq:contact-induction}.
After division by $|\theta^*-\theta_*|$, the terms involving $L_d$ and $\widehat A$
contribute $O(\delta_S^2\gap^{3/2})$ to the squared norm by \eqref{eq:contact-rescaling}.
The remaining tail is bounded by $C\sum_{2d\ge\sqrt{c_0}\delta_S^{-2}}(a_d^2+d^{-1})$,
which tends to zero by \eqref{eq:contact-background}. This proves \eqref{eq:contact-history}
and its tail estimate.
We multiply $p_i^a,u_i^a$ by a smooth cut-off in $|x|/t$, equal to one up to $\nu$
and zero from $\nu'$, and denote the extensions by $\widetilde p_i,\widetilde u_i$.
We define $\mathcal A$ by adding to $\mathcal A_0$ the supremum of
\begin{align*}
 &|(\widetilde p_i,\widetilde u_i)|+t\big(|\partial_x(\widetilde p_i,\widetilde u_i)|+|\partial_t(\widetilde p_i,\widetilde u_i)|\big)\\
 &\quad+t\Lambda\big(|\partial_{xx}(\widetilde p_i,\widetilde u_i)|+|\partial_{tt}(\widetilde p_i,\widetilde u_i)|\big)
\end{align*}
on the current interval and its two neighbors. By \eqref{eq:contact-history}
and \eqref{eq:contact-rescaling}, we obtain
\begin{align}\label{eq:contact-size}
 \frac{|\theta^*-\theta_*|}{d}&\le\mathcal A\lesssim\frac{|\theta^*-\theta_*|}{\sqrt d},\qquad
 \sum_d d\mathcal A^2\lesssim |\theta^*-\theta_*|^2,\nonumber\\
 \sum_d d C_d&\le\left(\sum_d d\mathcal A^2\right)^{1/2}
 \left(\sum_d(a_d+L_d+\sqrt d\mathcal A+\sqrt d/\Lambda)^2\right)^{1/2}
 \lesssim|\theta^*-\theta_*| .
\end{align}
For $t\ge2t_0$, we set
\begin{align*}
 w_0&=\widetilde u_i(t,0)-\langle d_i\rangle,\qquad
 R_0=[\widetilde p_i]_0-\mathcal I/V(p^m,y(t,0)).
\end{align*}
By \eqref{eq:contact-rows}, $w_0$ is independent of $i$.
From \eqref{eq:contact-mean} we obtain
\begin{align}\label{eq:contact-match}
 |R_0|&\lesssim\mathcal A\Lambda/t,\qquad
 |t\partial_t R_0|+|w_0|+|t\partial_t w_0|\lesssim\mathcal A .
\end{align}
We choose $\zeta$ as in Lemma~\ref{lem:contact-inverse}, equal to one on $[0,\nu/8]$
and zero on $[\nu/4,\infty)$. We set
\begin{align}\label{eq:contact-join}
 \begin{aligned}
 \Theta_c&=y+\partial_P\vartheta(p^m,S_i)\chi(|x|/d-1)\widetilde p_i, \\
 g_1&=y_x+\partial_P\vartheta(p^m,S_i)(\chi(|x|/d-1))_x\widetilde p_i(t,0), \\
 U_c&=u_*+u_H+w_0+\chi(|x|/\Lambda-1)(\widetilde u_i-w_0-d_i),\\
 \pi&=p^m+\widetilde p_i-\chi_{\{x>0\}}(R_0\zeta(x/\Lambda)+u_b\zeta(x/t)).
\end{aligned}
\end{align}
For $u_b=0$, \eqref{eq:contact-match} gives
\begin{align*}
 [\pi]_0&=[\widetilde p_i]_0-R_0=\frac{\mathcal I}{V(p^m,y(t,0))},\\
 |\pi_x|&\lesssim\mathcal A/t,\qquad |t\partial_t\pi_x|\lesssim\mathcal A/\Lambda .
\end{align*}
On $d\le|x|\le2d$, $|\widetilde p_i(t,x)-\widetilde p_i(t,0)|\lesssim d\mathcal A/t$.
Hence \eqref{eq:contact-join} gives on each half-line
\begin{align}\label{eq:contact-g}
 |g_1-y_x|+|t\partial_t(g_1-y_x)|&\lesssim\mathcal A\Gamma/d,\qquad
 |\Theta_{c,x}-g_1|\lesssim\mathcal A/t .
\end{align}
Thus \eqref{eq:ci-data} holds. Lemma~\ref{lem:contact-inverse} determines $u_b$
and gives a continuous solution $(V_c,\Phi_c,F_c)=(1/\rho,\Phi,F_1)$ on $\RR$.
By \eqref{eq:contact-join}, $[\Theta_c]_0=[U_c]_0=0$ and
$|t\partial_t(\pi,\Theta_c)|\lesssim Q_d$.

We now prove \eqref{eq:contact-residuals}. For $b_d(x)$ on each interval $d\le\sqrt t<2d$, we have
\begin{align*}
 \|b_d/t\|_{L_t^1L_x^2\cap L^2_{t,x}}\le C\sum_d\|b_d\|_{L^2},\qquad
 \|(b_d/t)/W\|_{L^2_{t,x}}\le C(\sum_d\int\omega^{-2} b_d^2\,dx)^{1/2} .
\end{align*}
After division by $t$, the following terms have norm $O(|\theta^*-\theta_*|)$ in the indicated spaces.
\begin{align}\label{eq:contact-tests}
 \begin{aligned}
 W L^2_{t,x}:&\quad \mathcal A\sqrt\Gamma,\quad |\theta^*-\theta_*| m\sqrt\Gamma\HH;\\
 L_t^1L_x^2\cap L^2_{t,x}:\ &\quad C_d+\mathcal A^2,\quad \mathcal A/\Lambda,\quad
 \mathcal A\chi_{\{|x|\le C\Lambda\}},\quad L_d\omega_1/\sqrt d,\\
 &\quad (|\theta^*-\theta_*|^{2/3}L_d^{1/3}+\mathcal A)\HH,\quad (|\theta^*-\theta_*|\Gamma+L_d\omega)/d .
\end{aligned}
\end{align}
For the first line, we use $\omega^{-2}\Gamma\lesssim\sqrt\Gamma$ and
$\sum_d m^2\sqrt\Gamma\lesssim1$, splitting at $d=|x|$. The other bounds follow from
\eqref{eq:contact-size}, $\|\omega_1\|_{L^2}\lesssim\sqrt d$ and
\begin{align*}
 \sum_d(d^{1/4}+d^{3/8})\mathcal A
 &\lesssim\left(\sum_d d\mathcal A^2\right)^{1/2}
 \left(\sum_d d^{-1/4}\right)^{1/2}\lesssim|\theta^*-\theta_*| .
\end{align*}

For $J(P,T)=V(P,T)$ or $S(V(P,T),T)$, \eqref{eq:contact-offsets} bounds
$t\partial_t(V_c-V(\pi,\Theta_c))$ and the corresponding entropy difference by
$C(T_d+Q_d\HH+\mathcal A/\Lambda)$.
Up to the errors in \eqref{eq:contact-tests} divided by $t$, Taylor's formula reduces
$\partial_t J(\pi,\Theta_c)$ on $|x|\le\nu t$ to
\begin{align*}
 \partial_t J(p^m,y)+(J_P+\partial_P\vartheta(p^m,S_i)J_T)(p^m,\theta_i)\partial_t p_i^a .
\end{align*}
Indeed, $t\partial_t$ applied to the pressure corrections and the temperature cut-off
gives errors bounded by $C(C_d+\mathcal A\chi_{\{|x|\le C\Lambda\}}+\mathcal A\sqrt\Gamma)$.
By \eqref{eq:contact-heat} and \eqref{eq:contact-scalar}, the remaining Taylor error
before division by $t$ is at most
\begin{align*}
 C\mathcal A\big(\mathcal A+|\theta^*-\theta_*|\Gamma+L_d\omega+L(d+|x|)\big).
\end{align*}
Since $2(1/4+\eta)<1$, \eqref{eq:contact-envelope}, \eqref{eq:contact-scales}
and \eqref{eq:contact-size} yield
\begin{align*}
 \|L(d+|x|)\|_{L^2(|x|\le\nu t)}&\lesssim dL(d^2),\\
 \sum_d\big(d\mathcal A L(d^2)+\sqrt d\mathcal A L_d\big)
 &\lesssim\left(\sum_d d\mathcal A^2\right)^{1/2}
 \left(\sum_d(dL(d^2)^2+L_d^2)\right)^{1/2}\lesssim|\theta^*-\theta_*|^2.
\end{align*}
At fixed entropy, \eqref{eq:neutral} and the definition of $c_i$ give
\begin{align}\label{eq:contact-direction}
 (J_P+\partial_P\vartheta(p^m,S_i)J_T)(p^m,\theta_i)
 &=\begin{cases}
 -1/c_i^2,&J=V,\\
 0,&J(P,T)=S(V(P,T),T).
 \end{cases}
\end{align}

On $|x|\le2\Lambda$, \eqref{eq:contact-mean} gives
$|u_i^a-w_0-d_i|\lesssim\mathcal A\Lambda/t$ and
$|t\partial_t(u_i^a-w_0-d_i)|\lesssim\mathcal A$.
Differentiating \eqref{eq:contact-join} and using \eqref{eq:contact-velocity}, we obtain
\begin{align}\label{eq:contact-u-derivatives}
\begin{aligned}
 U_{c,x}&=\ell'\partial_t V(p^m,y)+u_{i,x}^a
 +O(\mathcal A\chi_{\{|x|\le2\Lambda\}}/t+|\theta^*-\theta_*|\exp(-c_{10}t)),\\
 |U_{c,t}-u_{i,t}^a|&\lesssim
 \big(\mathcal A\chi_{\{|x|\le2\Lambda\}}+(|\theta^*-\theta_*|\Gamma+L_d\omega)/d\big)/t .
\end{aligned}
\end{align}
By \eqref{eq:signals}, $p_{i,t}^a+c_i^2u_{i,x}^a=u_{i,t}^a+p_{i,x}^a=0$.
Thus \eqref{eq:contact-direction} cancels the acoustic terms in the volume equation.
Since $y\partial_y S(V(p^m,y),y)=H'(y)$ and $H_{c,x}=\ell'z_{ss}$,
\eqref{eq:contact-heat} leaves in the two equations only errors bounded by
\begin{align*}
 C\big((\HH+\mathcal A)|y_t|+|\theta^*-\theta_*|e^{-c_{10}t}\big)
\end{align*}
in addition to those in \eqref{eq:contact-tests}.

Differentiating \eqref{eq:contact-inverse} on each half-line and using
\eqref{eq:isobar-inverse}, we obtain
\begin{align}\label{eq:contact-momentum}
\begin{aligned}
 q F_c+R\Theta_c\rho_x
 &=\rho V(\pi,\Theta_c)\pi_x+R\rho(\log\varrho-1-\log\rho)\Theta_{c,x}
   +R\rho\log(\rho/\varrho)g_1,\\
 p(\cent)_x+qF_c&=\pi_x+(\rho V(\pi,\Theta_c)-1)\pi_x
 +R\rho\log(\rho/\varrho)(g_1-\Theta_{c,x}).
\end{aligned}
\end{align}
where $\varrho$ is evaluated at $(\pi,\Theta_c)$. Continuity of $p(\cent)$ excludes a point mass.
By \eqref{eq:contact-g} and \eqref{eq:contact-offsets}, we have
\begin{align*}
 |\pi_x|+|g_1-\Theta_{c,x}|&\lesssim\mathcal A/t,\\
 \|\rho V(\pi,\Theta_c)-1\|_{L^2}+\|\log(\rho/\varrho)\|_{L^2}
 &\lesssim\|\HH\|_{L^2}+\sqrt d\mathcal A+L_d+\mathcal A/d\lesssim1 ,
\end{align*}
Since $\sum_d\mathcal A\lesssim|\theta^*-\theta_*|$, the last two terms in \eqref{eq:contact-momentum} have norm $O(|\theta^*-\theta_*|)$ in $L_t^1L_x^2\cap L^2_{t,x}$.
Moreover, \eqref{eq:contact-match} and \eqref{eq:contact-join} give
\begin{align*}
 |\pi_x-p_{i,x}^a|&\lesssim(C_d+\mathcal A\chi_{\{|x|\le C\Lambda\}})/t .
\end{align*}
Together with \eqref{eq:signals}, \eqref{eq:contact-u-derivatives} and \eqref{eq:contact-tests},
this proves the momentum estimate. We also have
\begin{align*}
 |U_{c,x}|&\lesssim(|\theta^*-\theta_*|\Gamma+L_d\omega+\mathcal A)/t,\qquad
 |H_c^2|+|H_{c,x}|+d|H_{c,t}|\lesssim |\theta^*-\theta_*|(\Gamma+\omega)/d^2 .
\end{align*}
On $d\le\sqrt t\le2d$, the squared $L^2_{t,x}$ norms of $U_{c,x},H_c^2,H_{c,x},H_{c,t}$
are $O(|\theta^*-\theta_*|^2/d+\mathcal A^2)$. Integrating $|U_{c,x}|^4$ in space gives
\begin{align*}
 \|U_{c,x}^2\|_{L_t^1L_x^2\cap L^2_{t,x}}
 &\lesssim d^{-2}\big(|\theta^*-\theta_*|^2\sqrt d+\mathcal A^2d\big).
\end{align*}
Both bounds are summable by \eqref{eq:contact-size}.

Since $\chem^e_P=V>0$ by \eqref{eq:isobar-inverse}, the identity
$\chem^e(P_c,\Theta_c)=\chem^e(\pi,\Theta_c)+\widehat h=\chem(\cent)$
defines a continuous $P_c$ with $|P_c-p^m|\lesssim\mathcal A$ by \eqref{eq:contact-offsets}.
On each half-line we have
\begin{align}\label{eq:contact-P}
\begin{aligned}
 V(P_c,\Theta_c)P_{c,x}&=V(\pi,\Theta_c)\pi_x+\widehat j\\
 &\quad +R\log\big(\varrho(\pi,\Theta_c)/\varrho(P_c,\Theta_c)\big)\Theta_{c,x} .
\end{aligned}
\end{align}
Thus \eqref{eq:contact-g} and \eqref{eq:contact-P} give on $\RR$
\begin{align*}
 |(P_c,\Theta_c)_x|&\lesssim(|\theta^*-\theta_*|\Gamma+L_d\omega)/d+\mathcal A/t
 \lesssim|\theta^*-\theta_*|W+\mathcal A/t .
\end{align*}
We compare the Poisson equations at $x_0$ with the stationary solution for
$(P_c,\Theta_c)(t,x_0)$. Substituting
$\rho=\exp((\chem^e(P_c,\Theta_c)-q\Phi_c)/(R\Theta_c))$
gives the matrix $J_*$ in \eqref{eq:contact-linearized} up to a small perturbation.
The exponential kernel estimate in Lemma~\ref{lem:contact-inverse} gives
\begin{align*}
 &|(V_c,\Phi_c,F_c)-(V_s,\phi_s,F_s)(\cdot;P_c,\Theta_c)|(t,x_0)\\
 &\quad\lesssim\int_\RR k_1(x-x_0)|(P_c,\Theta_c)(t,x)-(P_c,\Theta_c)(t,x_0)|\,dx .
\end{align*}
Since $W(x)/W(x_0)\le(1+|x-x_0|/d)^{9/8}$, we obtain
\begin{align}\label{eq:contact-freeze}
 |(V_c,\Phi_c,F_c)-(V_s,\phi_s,F_s)(x;P_c,\Theta_c)|
 &\lesssim |\theta^*-\theta_*| W+\mathcal A/t .
\end{align}
By \eqref{eq:layer-map}, $V_s(x;P,T)-\ell' V(P,T)$ vanishes at $(p^m,\theta^C(0))$.
Its parameter derivatives are $O(\HH)$ by Lemma~\ref{thm:layer}.
Hence \eqref{eq:contact-freeze} yields
\begin{align}\label{eq:contact-volume}
 |V_c-\ell' V(p^m,y)|&\lesssim(|\theta^*-\theta_*| m+L_d)\HH+\mathcal A+|\theta^*-\theta_*|/d .
\end{align}
Since $H_c=\kappa(\widehat y)\widehat y_s/V(p^m,\widehat y)$ and $y_x=\ell'\widehat y_s$
at $s=\ell(x)$, \eqref{eq:contact-volume} gives
\begin{align*}
 \left|\frac{\kappa(\Theta_c)\Theta_{c,x}}{V_c}-H_c\right|
 &\lesssim\mathcal A(\Gamma/d+1/t)\\
 &\quad+|\widehat y_s|\big((|\theta^*-\theta_*|m+L_d)\HH+\mathcal A+|\theta^*-\theta_*|/d\big).
\end{align*}
Using \eqref{eq:contact-scalar} and summing the squared $L^2_{t,x}$ norms, we obtain
\begin{align*}
 \left\|\frac{\kappa(\Theta_c)\Theta_{c,x}}{V_c}-H_c\right\|_{L^2_{t,x}}^2
 &\lesssim\sum_d\left(d\mathcal A^2+\frac{|\theta^*-\theta_*|^2}d+L_d^2\|\HH\|_{L^2}^2\right)\\
 &\quad+|\theta^*-\theta_*|^2\int\HH^2\sum_d m^2\Gamma\,dx
 \lesssim|\theta^*-\theta_*|^2 .
\end{align*}

In \eqref{eq:contact-P}, replacing $\partial_x$ by $\partial_t$ changes $\widehat j$
to $\widehat h_t$. By \eqref{eq:contact-offsets}, \eqref{eq:contact-heat},
\eqref{eq:contact-u-derivatives} and $m\sqrt\Gamma\lesssim\omega^2$, we obtain
\begin{align*}
 |(\cent,P_c)_t|&\lesssim |\theta^*-\theta_*|W^2+l(t),\qquad
 l(t)=C(\mathcal A+L_d+|\theta^*-\theta_*|^{2/3}L_d^{1/3})/t .
\end{align*}
Since $L_d\lesssim|\theta^*-\theta_*|d^{-1/4}$, \eqref{eq:contact-size} gives
\begin{align*}
 \|l\|_{L^1}+\sup_t t l(t)&\lesssim|\theta^*-\theta_*|,\\
 \|(\cent,P_c)_t\|_{L^2_{t,x}}^2
 &\lesssim\sum_d\left(\frac{|\theta^*-\theta_*|^2}{d}
  +\sup_{d\le\sqrt t\le2d}(t l(t))^2\right)\lesssim|\theta^*-\theta_*|^2 .
\end{align*}
This proves \eqref{eq:contact-residuals} and \eqref{eq:contact-pointwise}.

By \eqref{eq:contact-velocity-error}, \eqref{eq:contact-join} and \eqref{eq:contact-freeze},
we have
\begin{align*}
 |U_c-u_*|&\lesssim\mathcal A+|\theta^*-\theta_*|/d,\qquad
 \|\cent-\state_s\|_{L^\infty}\lesssim|\theta^*-\theta_*|.
\end{align*}
On compact intervals, $|y-\theta^C(0)|\lesssim|\theta^*-\theta_*|m+L_d$
gives $(P_c,\Theta_c)\to(p^m,\theta^C(0))$ uniformly for small waves.
Since $\|W\|_{L^2}\lesssim d^{-1/2}$ and $dl(t)\to0$, the errors in
\eqref{eq:contact-freeze} and $\|(P_c,\Theta_c,U_c)_x\|_{L^2}$ tend to zero.
By \eqref{eq:contact-inverse} and Lemma~\ref{thm:layer}, the fixed $L^2$ tails
of $\HH+|b-\bg|$ then give $\|F_c-F_s\|_{H^1}\to0$.
The identities
\begin{align*}
 \Phi_{c,x}&=V_c F_c,\\
 V_{c,x}&=\frac{q V_c^2 F_c}{R\Theta_c}
 -\frac{V_c}{R\Theta_c}\big(\partial_x\chem^e(P_c,\Theta_c)+R\log V_c\,\Theta_{c,x}\big)
\end{align*}
give $\|(\cent-\state_s)_x\|_{L^2}\to0$ by the same argument.

By \eqref{eq:contact-scalar} and \eqref{eq:contact-join},
$\Theta_c-\theta^C(\ell(x)/d)=O(\mathcal A+L_d)$.
Since $\ell(0)=0$ and $\ell'\sim1$, \eqref{eq:layer-map} and \eqref{eq:contact-K-decay} yield
\begin{align*}
 |\theta^C(\ell(x)/d)-\theta^C(x/d)|&\lesssim |\theta^*-\theta_*|\|b-\bg\|_{L^2}\sqrt{|x|}\exp(-c_{11}x^2/d^2)/d
 \lesssim |\theta^*-\theta_*|\|b-\bg\|_{L^2}/\sqrt d .
\end{align*}
By Lemma~\ref{thm:layer},
$(V_s,\phi_s)(x;P,T)-(V,\Phi^e)(P,T)=O(\HH(x))$ uniformly in the parameters.
Since $\HH(x)\to0$ at both ends, local convergence of $(P_c,\Theta_c)$
and smooth parameter dependence give uniform convergence of these differences
to their values at $(p^m,\theta^C(0))$. Together with $|P_c-p^m|\lesssim\mathcal A$
and \eqref{eq:contact-freeze}, this gives, uniformly on $|x|\le\nu t$,
\begin{align*}
 Z_c&=(V(p^m,\theta^C(x/d)),u_*,\theta^C(x/d))+Z_s(x)-\central+\epsilon_1,\\
 \Phi_c&=\phi^C(x/d)+\phi_s(x)-\phi^C(0)+\epsilon_1.
\end{align*}
For $a'\le ix/t\le a''$, $|\ell(x)|\sim t$ and $|\ell(x)-x|\lesssim\sqrt t$.
By \eqref{eq:contact-outer} and the bound on $f'$, we have
\begin{align}\label{eq:contact-band}
 |z(t,\ell(x))-K(\theta_i)-f(x)|&\lesssim L(d^2)/d+|\theta^*-\theta_*|\exp(-c_{12}t).
\end{align}
In this region both $\chi$ factors in \eqref{eq:contact-join} equal one.
By \eqref{eq:contact-input}, \eqref{eq:contact-band} and Taylor's formula, we obtain
\begin{align*}
 |\Theta_c-\vartheta(p^m+p_i^a,S_i+s_i)|
 &\lesssim L(d^2)/d+|\theta^*-\theta_*|e^{-c_{12}t}+\mathcal A^2+L(d^2)^2 .
\end{align*}
Since $|\partial_S(K\circ\vartheta)|$ is bounded below, $|s_i|\lesssim L(d^2)$.
The velocity error is $u_H-d_i$, and the pressure correction is $O(C_d)$.
Using \eqref{eq:contact-offsets}, \eqref{eq:contact-velocity-error} and
$\omega_1/\sqrt d\lesssim d^{-9/8}$, we obtain
\begin{align*}
 |\cent-Q_i^a|&\lesssim\HH(x)+E_d,\\
 E_d&=L(d^2)/d+|\theta^*-\theta_*|\exp(-c_{13}d)+\mathcal A^2+L(d^2)^2
 +C_d+L_d d^{-9/8}+\mathcal A/d^2 .
\end{align*}
By \eqref{eq:contact-scales}, \eqref{eq:contact-size} and a change of variables, we obtain
\begin{align*}
 \sum_d d E_d&\lesssim|\theta^*-\theta_*|,\qquad
 \int_T^\infty\HH(x(t))^2\,dt\le\frac1{a_3}\int_{|x|\ge a'T}\HH(x)^2\,dx,\\
 \int_T^\infty|(\cent-Q_i^a)(t,x(t))|^2\,dt
 &\lesssim\frac1{a_3}\int_{|x|\ge a'T}\HH(x)^2\,dx+
 \sum_{2d\ge\sqrt T}d^2E_d^2 .
\end{align*}
Applying the same estimate to $x(t)+y$ in a slightly larger region and
integrating over $|y|\le M$ proves the first limit in \eqref{eq:contact-ray}.
Moreover, we have
\begin{align*}
 |(\Theta_{c,x},U_{c,x},P_{c,x},H_c)|&\lesssim
 \frac{|\theta^*-\theta_*|\exp(-c_{13}d)+L_d d^{-9/8}}{d}+\frac{\mathcal A}{d^2}.
\end{align*}
\eqref{eq:contact-size} yields
\begin{align*}
 \sum_d\left(d|\theta^*-\theta_*|\exp(-c_{13}d)+d^{-1/8}L_d+\mathcal A\right)\lesssim|\theta^*-\theta_*|.
\end{align*}
For the time derivatives, \eqref{eq:contact-pointwise} gives the same conclusion
since $d^2W^2\lesssim d^{-9/4}$. The $\HH^2$ tail vanishes for fixed $b$,
and the sums tend to zero also when $\sizew\to0$. This proves \eqref{eq:contact-ray}.
\end{proof}

For fixed $b$, we consider a strong solution on $\mathcal I\subset[\entry,\infty)$.
With $t\in\mathcal I$ and $J\subset\mathcal I$, we use the following bounds as $\sizew\to0$.
\begin{align}\label{eq:absolute}
 \begin{aligned}
 &\sup_t\big(\|\state-\state_\infty\|_{L^\infty}+\|(Z-Z_\infty)_x\|_{L^2}
 +\|(E-F_\infty,(\phi-\Phi_\infty)_x)\|_{H^1}\big)\\
 &\qquad+\sup_{|J|\le1}\|(u_{xx},\theta_{xx},u_t,\theta_t)\|_{L^2(J\times\RR)}\to0.
\end{aligned}
\end{align}
At each $t$, a uniformly bounded number of intervals $I_j(t)$ cover $\RR$.
We take $Z_j=(V_j,U_j,\Theta_j)$ locally absolutely continuous on $I_j(t)$ up to each finite endpoint.
With spatial norms on $I_j(t)$, we require
\begin{align}\label{eq:persistence}
 \begin{aligned}
 &\sup_t\sum_j\|Z-Z_j\|_{L^2}^2+\int\sum_j\|(u-U_j,\theta-\Theta_j)_x\|_{L^2}^2\,dt\le M,\\
 &\sup_{|J|\le1}\int_J\sum_j\big(\|Z_j-Z_\infty\|_{L^\infty}^2+\|(Z_j-Z_\infty)_x\|_{L^2}^2\big)\,dt\to0.
\end{aligned}
\end{align}
Section~\ref{sec:higher} establishes \eqref{eq:absolute} and \eqref{eq:persistence}.

For $Q=(V,U,\Theta,\Phi,F_Q)$, we write $(d,w,j,\psi,f)=\state-Q$.
With $H_Q=H_c$ for $Q=\cent$ and $H_Q=0$ for $Q=Q_\pm$, we define
\begin{align}\label{eq:regional-energy}
 \begin{aligned}
 \mathcal E_Q={}&w^2/2+C_vj+p(Q)d-\Theta(S-S(Q))+\varepsilon vf^2/2+\varepsilon d F_Q f\\
 &+\tau v[\tfrac{q}{\tau}(\phi-\Phi)e^{q\phi/\tau}-e^{q\phi/\tau}+e^{q\Phi/\tau}],\\
 \mathcal G_Q={}&w(\Pi-\Pi(Q)-\mu u_x/v)-\varepsilon\psi f_t-j(\tfrac{\kappa(\theta)\theta_x}{v\theta}-H_Q/\Theta).
\end{aligned}
\end{align}
We choose smooth nondecreasing $\chi_i$ equal to zero for $y_i\le8$ and to one for $y_i\ge12$.
For $i=\pm$, we write $\zeta=1-\sum_i\chi_i$, $\Omega_{i,1}=\{0\le y_i\le13\}$ and
\begin{align*}
 Q_0&=\cent,\qquad &Q_i&=(V_i,U_i,\Theta_i,\Phi_i,F_{Q_i})\quad\text{on }\Omega_i,\\
 D_0&=u_x^2+|(\theta-\Theta_c)_x|^2, & D_i&=|(u-U_i,\theta-\Theta_i)_x|^2 .
\end{align*}
For $R_i\ge0$, we set
\begin{align}\label{eq:regional-total}
 L&=\sum_{j=0,\pm}\int_{\Omega_j}|\state-Q_j|^2,\quad
 \mathcal D_0=\sum_{j=0,\pm}\int_{\Omega_j} D_j+\sum_{i=\pm} R_i .
\end{align}
We consider $[s,n]\subset[\entry,\switch]$ with $s=\entry$, or $[\switch,n]$ with $s=\switch$.
In the following integrals $T=n-s$ and $t=s+\ell$.
For fixed $M>0$ and small $\eta>0$, we assume
\begin{align}\label{eq:regional-assumption}
 \sup_{s\le t\le n}L(t)+\int_s^n\mathcal D_0\,dt&\le M,\qquad
 \sup_{s\le t\le n}\|\state-\state_\infty\|_{L^\infty}\le\eta .
\end{align}
On the second interval we retain the bounds on the first.
We take $Q_0,Q_\pm$ in a fixed compact set with $V,\Theta>0$ and locally absolutely
continuous fluid components in $x$. For $i=\pm$, we require $F_{Q_i}=0$ on $\Omega_{i,1}$,
the second line of \eqref{eq:persistence} on $\Omega_i$ and, for fixed small $\xi>0$,
\begin{align}\label{eq:regional-slope}
 \int_0^T\!\int_{\Omega_i(t)} e^{-\xi y_i}|(U_i,\Theta_i)_x|^2\,dx\,d\ell&=O_M(1).
\end{align}
Under \eqref{eq:absolute}, we also require
\begin{align}\label{eq:strip}
 \begin{aligned}
 \|\state-Q_i\|_{L^2(\Omega_{i,1})}&=O_M(1),\\
 \|Q_i-\cent\|_{L^2(\Omega_{i,1})}+
 \sup_{t\in[s,n]}\|Q_i-\cent\|_{L^2(\Omega_{i,1}(t))}
 +\|(U_i,\Theta_i)_x\|_{L^2(\Omega_{i,1})}&\to0
\end{aligned}
\end{align}
and, for $c_0,C_0>0$ independent of $M,n-s$ and the wave strengths,
\begin{align}\label{eq:side}
 \begin{aligned}
 &c_0\left(\int_{\Omega_i(n)}\chi_i|\state-Q_i|^2+
 \int_s^n\left(\int_{\Omega_i(t)}\chi_iD_i\,dx+R_i\right)dt\right)\\
 &\qquad \le C_0(1+L(s))+\epsilon_1+\int_0^T\!\int_{\Omega_i(t)} \chi_i'(i\mathcal G_{Q_i}-a_i\mathcal E_{Q_i})\,dx\,d\ell.
\end{aligned}
\end{align}

We now construct $Q_\pm$ up to $\switch$ and continue $Q_-$ beyond $\switch$.
In the coordinates $r=ix$, $y=r-a_it$, the velocity and electric field are $iu$ and $iE$.
We parametrize the neutral isentropes by $V_U=-1/c$. The orientation $s$ and velocity $U$ are
\begin{align*}
 (s,U)&=
 \begin{cases}
 ((v_*-v_-)/\delta_R,-u_*+(v_*-v_-)W/\delta_R),&i=-,\\
 (1,u_++W),&i=+,
 \end{cases}
\end{align*}
where at $W=0$ we take $(V,\Theta)=(v_*,\theta_*)$ on the left and $(v_+,\theta_+)$ on the right.
In the original coordinates, we set
\begin{align*}
 Q_i&=(V,iU,\Theta,\tfrac{\tau}{q}\log(1/V-\bg),0).
\end{align*}
For fixed $k_0>0$ and sufficiently small $\kappa_0>0$, we take
\begin{align*}
 K&=|W_y|,\qquad
 \nu_w=\frac{1}{2V}\left(\mu(Q_i)+\frac{\kappa(\Theta)\Theta_U^2}{\Theta}\right),\\
 (\omega,m_i)&=\begin{cases}
 (\min(1,\acurv),\chi_{\{W_y<0\}}),&i=+,\quad\delta_S/\acurv<\kappa_0,\\
 (1,1),&\text{otherwise}.
 \end{cases}
\end{align*}
We choose a smooth $\beta$ with $\beta(z)=z$ near zero, $|\beta(z)|\le |z|$
and $\|\beta\|_{L^\infty}$ sufficiently small compared with $c_i-a_i$.
At fixed $y>0$, we consider
\begin{align}\label{eq:scalar}
 W_t+(c(W)-a_i)W_y&=(\nu_w W_y)_y+f_W K,\qquad f_W=m_i\,\beta(k_0\omega s(iu-U)).
\end{align}
The boundary values $W(t,0)=g_i(t)$ are given by
\begin{align}\label{eq:scalar-boundary}
 \begin{aligned}
 g_-&=s f_-((1-a_-/c_-)t)/c_-,\\
 g_+&=\sigma\delta_S+\chi(t/\entry-2)f_+((1-a_+/c_+)t)/c_+ .
 \end{aligned}
\end{align}
We take the initial data
\begin{align}\label{eq:scalar-initial}
 W(\entry,y)&=W_\infty+(g_i(\entry)-W_\infty)(1-\chi(y)),\qquad
 W_\infty=\begin{cases}s(u_*-u_-),&i=-,\\0,&i=+.\end{cases}
\end{align}
For \eqref{eq:regional-total} and the slope estimates, we set
\begin{align*}
 R_i&=\int_{\Omega_i}\omega K|\state-Q_i|^2,\qquad
 b_0=|\theta^*-\theta_*|\entry^{-1/4}+
 \begin{cases}|W_\infty|,&i=-,\\ \delta_S,&i=+.\end{cases}
\end{align*}

\begin{lemma}\label{lem:scalar-slope}
On each finite interval $I=[\entry,n]$ of strong existence, the problem
\eqref{eq:scalar} with data \eqref{eq:scalar-boundary} and \eqref{eq:scalar-initial} has a unique solution satisfying
\begin{align*}
 W-W_\infty&\in C(I;H^1)\cap L^2(I;H^2),\qquad W_t\in L^2(I\times(0,\infty)).
\end{align*}
The solution satisfies
\begin{align*}
 \min\{W_\infty,\inf_I g_i\}&\le W\le\max\{W_\infty,\sup_I g_i\},
\end{align*}
and its slope obeys the uniform bound
\begin{align}\label{eq:scalar-slope-bound}
 \|K\|_{L^\infty}+\sup_{t\in I}\int_0^\infty K\,dy+\sup_{y\ge0}\int_I K\,dt+
 \sup_r\int_{t\in I,\,a_it\le r}K(t,r-a_it)\,dt&\lesssim b_0 .
\end{align}
In moving coordinates, $\state-Q_i$ belongs to $C(I;L^2)$.
At $t=\entry$, the $L^2$ distance from $Q_i$ to the corresponding far-field state is $O(b_0)$.
The profiles satisfy \eqref{eq:regional-slope} and the second line of \eqref{eq:persistence}.
The second line of \eqref{eq:strip} holds on the left and, for $n\le\switch$, on the right.
\end{lemma}

\begin{proof}
We write $a=a_i$. The change $(x,u,E)\mapsto(ix,iu,iE)$ preserves \eqref{eq:nsp}
with $b(ir)$ in place of $b(x)$. We take time derivatives at fixed $r$ unless
otherwise indicated, so $\partial_t|_y=\partial_t|_r+a\partial_r$.
Along the isentrope we write $P_a=P(V,S(Q_i))$ and use
\begin{align*}
 M_v&=\mu/v,\qquad k_v=\kappa(\theta)/v,\qquad
 M_a=\mu(Q_i)/V,\quad k_a=\kappa(\Theta)/V.
\end{align*}
By \eqref{eq:entry-ends} and either \eqref{eq:mu-volume} or \eqref{eq:mu-temperature}, the transport coefficients
have uniform positive lower bounds and uniform $C^1$ bounds near the end states.
Indeed, for $\mu=\mu(\theta)$, we have
\begin{align*}
 \left|\log\frac{\mu(\theta)}{\mu(\theta_-)}\right|
 &\le\varepsilon_*\left|\log\frac{\theta}{\theta_-}\right|,\qquad
 |\mu'(\theta)|\le\varepsilon_*\mu(\theta)/\theta .
\end{align*}
By \eqref{eq:neutral-thermodynamics} and $V_U=-1/c$, we obtain
\begin{align*}
 \Theta_V&=-P_S,\qquad \Theta_U=P_S/c,\qquad
 (P_a)_W=sc,\qquad c_W=sP_{vv}/(2c^2).
\end{align*}
On the left, \eqref{eq:fan} gives $\delta_l=W_\infty>0$ and $c_W(0)\ge0$.
At a zero of $P_{vv}$, \eqref{eq:shocks-third} yields $c_{WW}=-P_{vvv}/(2c^3)>0$.
Thus either $c_W$ or $c_{WW}$ has a uniform positive lower bound on $[0,\delta_l]$
for small waves. Integration gives
\begin{align*}
 c(z_2)-c(z_1)&\gtrsim (z_2-z_1)^2,\qquad 0\le z_1\le z_2\le\delta_l .
\end{align*}

We set $J_0=\sigma\delta_S$ and $g_b=g_i-\chi_{\{i=+\}}J_0$.
Since $t\partial_t\chi(t/\entry-2)$ is bounded, \eqref{eq:scalar-boundary}
and \eqref{eq:contact-history} yield
\begin{align}\label{eq:scalars-inlet}
 \begin{aligned}
 |g_b|+t|g_b'|&\lesssim |\theta^*-\theta_*|t^{-1/4},\\
 \|g_b'\|_{L^1_t}&\lesssim |\theta^*-\theta_*|\entry^{-1/4},\\
 \|(g_b,tg_b')\|_{L^4_t}+\|\sqrt t\,g_b'\|_{L^2_t}&\lesssim |\theta^*-\theta_*| .
\end{aligned}
\end{align}
For the $L^4$ bound we sum over dyadic intervals and use $\ell^2\subset\ell^4$.
By \eqref{eq:entry-ends}, \eqref{eq:scales} and Lemma~\ref{lem:geometry}, we have
\begin{align*}
 |\theta^*-\theta_*|&\lesssim\min\{\sizew,\acurv\},\qquad
 \delta_S\lesssim\acurv\sim P_{vv}(v^*,\theta^*),\qquad \gap\sim\acurv\delta_S .
\end{align*}
On the right, \eqref{eq:scalars-inlet} and smoothness give the bound
\begin{align*}
 |P_{vv}-P_{vv}(v^*,\theta^*)|&\lesssim\delta_S+|\theta^*-\theta_*|\entry^{-1/4}
\end{align*}
throughout the range of the data. Thus $c_W\sim\acurv$ if $\delta_S/\acurv<\kappa_0$ on the right,
and $|c_W|\lesssim\omega$ on both sides.

With $L_w=\nu_w W_y$, $d_a=c-a$ and $Z_w=\int_{W_\infty}^W\nu_w(z)\,dz$,
we write $F_w=\beta(k_0\omega s(iu-U))$.
We take $H_w(z)=(-z)_+$ if $m_i=\chi_{\{W_y<0\}}$ and $H_w(z)=|z|$ otherwise.
Then \eqref{eq:scalar} becomes
\begin{align}\label{eq:scalar-transformed}
 \partial_t|_y Z_w&=\nu_w\partial_{yy}Z_w-d_a\partial_y Z_w+F_w H_w(\partial_y Z_w).
\end{align}
We extend the inverse $Z_w\mapsto W$ by constants beyond a fixed neighborhood
of the data on which $\nu_w,d_a-\|\beta\|_{L^\infty}\ge\rho_0>0$.
By \eqref{eq:strong}, the coefficients are continuous and uniformly Lipschitz in $Z_w$ on $I$.

For $0<\epsilon\le1$, we discretize \eqref{eq:scalar-transformed} at $y=k\epsilon$
with the transformed data \eqref{eq:scalar-boundary} and \eqref{eq:scalar-initial}.
For $k\ge1$ the approximations $Z_k$ satisfy
\begin{align}\label{eq:scalar-grid}
 \dot Z_k&=\nu_w D_+D_-Z_k-d_aD_-Z_k+F_w H_w(D_-Z_k),
\end{align}
where $D_\pm Z_k=(Z_{k\pm1}-Z_k)/(\pm\epsilon)$.
For fixed $\epsilon$, local Lipschitz continuity in $\ell^\infty$ gives a unique local solution.
The backward difference has transport speed
\begin{align*}
 \rho_0&\le d_a-F_w\frac{H_w(D_-Z_k)}{D_-Z_k}
 \le D_*=\sup d_a+\sup|\beta|,
\end{align*}
where the quotient vanishes at zero. With the coefficients fixed along the solution,
\eqref{eq:scalar-grid} has nonnegative off-diagonal entries.
Comparison with constants gives the stated range and continuation on $I$.
The barriers $\pm C b_0\exp(C(t-\entry)-k\epsilon)$ give uniform decay as $k\epsilon\to\infty$.

For $z\ge0$, we take $m_0(z)=C_m b_0(1-e^{-\lambda_m z})$ with $2\rho_0\lambda_m>D_*$.
By \eqref{eq:scalar-initial} and \eqref{eq:scalars-inlet}, the initial Lipschitz constant,
the oscillation and $|\dot Z_0|$ are $O(b_0)$.
We choose $C_m$ so that $m_0$ strictly dominates all initial differences at positive separation
and the full oscillation for $z\ge1$. For $0<k\epsilon<1$, we have
\begin{align*}
 D_+D_-m_0(k\epsilon)&\le-C_m b_0\lambda_m^2 e^{-\lambda_m k\epsilon},\\
 \rho_0(-D_+D_-m_0)(k\epsilon)&>|\dot Z_0|
\end{align*}
after increasing $C_m$. Since $D_-m_0>0$, comparison gives $|Z_k-Z_0|<m_0(k\epsilon)$.
Uniform decay rules out first contact at infinity.
At a first interior contact $Z_{k_1}-Z_{k_2}=m_0(z)$, $z=(k_1-k_2)\epsilon$, $k_1>k_2\ge1$,
the neighboring differences satisfy
\begin{align*}
 D_+D_-Z_{k_1},\ -D_+D_-Z_{k_2}&\le D_+D_-m_0(z),\\
 D_-Z_{k_1}&\ge D_-m_0(z)>0,\qquad D_-Z_{k_2}\le D_+m_0(z).
\end{align*}
Substitution into \eqref{eq:scalar-grid} gives the contradiction
\begin{align*}
 0&\le\dot Z_{k_1}-\dot Z_{k_2}
 \le C_m b_0 e^{-\lambda_m z}(-2\rho_0\lambda_m^2+D_*\lambda_m)<0 .
\end{align*}
The same comparison for $-Z_k$ yields $|D_-Z_k|\le C_m b_0\lambda_m$.

Multiplying \eqref{eq:scalar-grid} by $-\epsilon D_+D_-Z_k$ and summing by parts, we obtain
\begin{align*}
 -\epsilon\sum_{k\ge1}\dot Z_kD_+D_-Z_k
 &=\frac\epsilon2\frac d{dt}\sum_{k\ge1}|D_-Z_k|^2+\dot Z_0D_-Z_1,\\
 \frac\epsilon2\frac d{dt}\sum_{k\ge1}|D_-Z_k|^2
 +\frac{\epsilon\rho_0}2\sum_{k\ge1}|D_+D_-Z_k|^2
 &\le C\epsilon\sum_{k\ge1}|D_-Z_k|^2+Cb_0|g_i'| .
\end{align*}
Gronwall's inequality and \eqref{eq:scalar-grid} yield
\begin{align*}
 \sup_I\epsilon\sum_{k\ge1}|D_-Z_k|^2+
 \epsilon\int_I\sum_{k\ge1}(|D_+D_-Z_k|^2+|\dot Z_k|^2)\,dt\le C_I .
\end{align*}
The continuous piecewise linear interpolants $Z^\epsilon,P^\epsilon$ of $Z_k,D_+Z_k$, respectively, satisfy
\begin{align*}
 \|Z^\epsilon(t)-Z^\epsilon(t')\|_{L^2}&\le C_I|t-t'|^{1/2},\\
 \|P^\epsilon\|_{L^2(I;H^1)}+\epsilon^{-1}
 \|P^\epsilon-Z_y^\epsilon\|_{L^2(I\times(0,\infty))}&\le C_I .
\end{align*}
For $T=n-\entry$ we use $t=\entry+\ell$ in the integrals below.
These bounds and uniform decay give a subsequence of $Z^\epsilon$ converging
in $C(I;L^2)$ and, by the spatial Lipschitz bound, uniformly. Since the boundary traces agree, integration by parts gives
\begin{align*}
 \int_0^T\!\int_0^\infty |Z_y^\epsilon-Z_y^{\epsilon'}|^2\,dy\,d\ell
 &=-\int_0^T\!\int_0^\infty (Z^\epsilon-Z^{\epsilon'})(P^\epsilon-P^{\epsilon'})_y\,dy\,d\ell
 +O_I(\epsilon+\epsilon')\to0 .
\end{align*}
On $((k-1)\epsilon,k\epsilon)$, $Z_y^\epsilon=D_-Z_k$ and $P_y^\epsilon=D_+D_-Z_k$.
Thus the gradients converge strongly in $L^2$, while the second differences and time
derivatives converge weakly in $L^2$. Passing to the limit in \eqref{eq:scalar-grid}
gives \eqref{eq:scalar-transformed}. Since $\partial_y Z_w$ is bounded, inversion gives
$\partial_t|_y W,W_{yy}\in L^2$ and $\|K\|_{L^\infty}\lesssim b_0$.

For $B=W$ or $Z_w$, differentiation after spatial integration by parts yields
\begin{align}\label{eq:scalars-dual}
 \langle\partial_t|_y \partial_y B,\eta_*\rangle
 &=-\int(\partial_t|_y B)\partial_y\eta_*\,dy
 -\tfrac{d}{dt}B(t,0)\eta_*(0),\qquad \eta_*\in H^1 .
\end{align}
Since $B_y\in L^2(I;H^1)$ and \eqref{eq:scalars-dual} gives
$\partial_t|_y B_y\in L^2(I;(H^1)^*)$, we have $B_y\in C(I;L^2)$.
Indeed, after even reflection at the endpoints and time mollification, differences $D_2$
of the mollifications satisfy
\begin{align*}
 \sup_I\|D_2\|_{L^2}^2&\le |I|^{-1}\|D_2\|_{L^2(I;L^2)}^2+
 2\|D_2\|_{L^2(I;H^1)}\|\partial_t D_2\|_{L^2(I;(H^1)^*)}.
\end{align*}
For two solutions $W_1,W_2$, testing the difference of \eqref{eq:scalar} by $W_1-W_2$ yields
\begin{align*}
 \frac d{dt}\|W_1-W_2\|_{L^2}^2+\rho_0\|W_{1,y}-W_{2,y}\|_{L^2}^2
 &\le C(1+\|(W_{1,y},W_{2,y})\|_{L^\infty}^2)\|W_1-W_2\|_{L^2}^2 .
\end{align*}
Gronwall's inequality gives uniqueness since $W_{j,y}\in L^2(I;L^\infty)$.

We test \eqref{eq:scalars-dual} for $B=W$ with $W_y/(\epsilon^2+W_y^2)^{1/2}$
times a smooth nonnegative test function. Since \eqref{eq:scalar} gives
$\partial_t|_y W=\nu_w W_{yy}+O(K)$, we have
\begin{align*}
 -\epsilon^2(\epsilon^2+ W_y^2)^{-3/2} W_{yy}(\partial_t|_y W)\le\frac{C\epsilon^2 W_y^2}{(\epsilon^2+W_y^2)^{3/2}}\le C\epsilon .
\end{align*}
The boundary term is bounded above by $|g_i'|$ times the boundary trace of the test function.
As $\epsilon\to0$, we obtain, after extending $K$ and the flux by zero to $y<0$,
\begin{align}\label{eq:slope-measure}
 \partial_t|_y K+\partial_y(d_aK-f_W W_y-\partial_y|L_w|)
 &=|g_i'|\delta_{y=0}-\mu_0,
\end{align}
where $\mu_0$ is a nonnegative measure and we differentiate $|L_w|$ before extension.
We test \eqref{eq:slope-measure} with a cut-off equal to one on $[0,R_0]$
whose derivative has $L^2$ norm $O(R_0^{-1/2})$. As $R_0\to\infty$,
\eqref{eq:scalar-initial} and \eqref{eq:scalars-inlet} give
\begin{align*}
 \sup_{t\in I}\int_0^\infty K\,dy+\int d\mu_0
 &\lesssim\int_0^\infty K(\entry,y)\,dy+\int_I |g_i'|\,dt\lesssim b_0 .
\end{align*}

For a line $Y_0$ with $Y_0'=0$ or $-a$, we test \eqref{eq:slope-measure} with
$\int_{y-Y_0(t)-z}^\infty\psi_0(\xi)\,d\xi$, where $\psi_0$ is a smooth compactly supported
probability density. Since $(d_a-Y_0')K-f_W W_y\ge\rho_0 K$, integration by parts gives
\begin{align*}
 \rho_0\int_0^T\!\int_0^\infty K\psi_0(y-Y_0(t)-z)\,dy\,d\ell
 &\le Cb_0-\int_I |L_w(t,0)|\psi_0(-Y_0(t)-z)\,dt+U_0'(z),\\
 U_0(z)&=\int_0^T\!\int_0^\infty |L_w|\psi_0(y-Y_0(t)-z)\,dy\,d\ell .
\end{align*}
Thus $U_0'-(\rho_0/\sup\nu_w)U_0\ge-Cb_0$.
Since $U_0\in L^1(\RR)$, integration toward $+\infty$ gives $U_0\lesssim b_0$.
For $Y_0(t)=y$ or $r-at$, we take $z=0$ and concentrate $\psi_0$ at zero from the right.
Spatial continuity of $K$ for almost every $t$ and Fatou's lemma yield \eqref{eq:scalar-slope-bound}.

In physical coordinates, integration of \eqref{eq:slope-measure} from $-\infty$ to $y$
gives, for $\mathcal A=\int_0^y K(t,z)\,dz$ and $r>at$,
\begin{align}\label{eq:scalars-primitive}
 \begin{aligned}
 0&\le\mathcal A\lesssim b_0,\qquad \mathcal A_r=K,\\
 \mathcal A_t&=-cK+f_W W_y+\partial_r|L_w|+\mu_1,\qquad
 |\mu_1|\le dr\,d\mu_2(t),
 \end{aligned}
\end{align}
where $\mu_1$ is the spatial primitive of the source and $\mu_2$ is the time marginal
of $|g_i'|\,dt\,\delta_{y=0}+\mu_0$. In particular, $\int d\mu_2\lesssim b_0$.

From \eqref{eq:scalar-slope-bound} we obtain
\begin{align*}
 \sup_{t\in I}\int_0^\infty K^2\,dy&\lesssim b_0^2,\\
 \int_0^T\!\int_0^\infty e^{-\xi y}K^2\,dy\,d\ell&\lesssim b_0^2/\xi .
\end{align*}
Since $|(V_i,U_i,\Theta_i)_x|\lesssim K$, the second bound gives \eqref{eq:regional-slope}.
For $Z_i=(V_i,U_i,\Theta_i)$, the first bound and the range of $W$, together with
\eqref{eq:entry-ends} and Lemma~\ref{thm:layer}, yield
\begin{align*}
 \sup_{t\in I}\left(\|Q_i-\state_\infty\|_{L^\infty(\Omega_i(t))}
 +\|(Z_i-Z_\infty)_x\|_{L^2(\Omega_i(t))}\right)
 &\lesssim \sizew+b_0+\|\HH\|_{(L^\infty\cap L^2)(|x|\ge a\entry)}\to0 .
\end{align*}
This proves the second line of \eqref{eq:persistence}.
At $t=\entry$, \eqref{eq:scalar-initial} gives an $O(b_0)$ deviation from the far field
supported on $0\le y\le1$. With $w=1/\underline v-\bg$, we have
$|\underline v-(b+w)^{-1}|\lesssim|b-\bg|$. Lemma~\ref{thm:poisson} gives
\begin{align*}
 \|\underline\phi-\tfrac{\tau}{q}\log w\|_{H^1}
 +\|\underline\phi_x/\underline v\|_{H^1}&\lesssim1 .
\end{align*}
Thus \eqref{eq:strong}, continuity of translations in $L^2$ and
$W-W_\infty\in C(I;H^1)$ give $\state-Q_i\in C(I;L^2)$.

We extend $W$ by $g_i(t)$ to $y<0$ and take $n\le\switch$ on the right.
By \eqref{eq:scalar-slope-bound} and \eqref{eq:contact-ray} along $ix=at$, we have
\begin{align*}
 \int_0^T\!\int_{-1}^{16}|W-g_i|^2\,dy\,d\ell
 &\lesssim\int_0^T\!\int_0^{16}K^2\,dy\,d\ell\lesssim b_0^2,\\
 \int_0^T\!\int_{-1}^{16}|\cent-Q_i^a|^2\,dy\,d\ell&\to0 .
\end{align*}
For $-1\le y\le16$, \eqref{eq:signals} and \eqref{eq:contact-history} give
\begin{align*}
 |y_i^a-f_i((1-a/c_i)t)|&\lesssim|\theta^*-\theta_*|t^{-5/4},\\
 \|(1-\chi(t/\entry-2))y_+^a\|_{L^2(I)}
 &\lesssim|\theta^*-\theta_*|\entry^{1/4}\to0 .
\end{align*}
By Lemma~\ref{lem:geometry}, $|b_r|+|b_s|\lesssim\delta_S\gap$.
At fixed $y$, both arguments of $f_+$ in $r_+,s_+$ have derivatives comparable
to $\gap$ and are at most $C\gap\switch$.
Changing variables in \eqref{eq:signals} and using \eqref{eq:contact-history},
\eqref{eq:scales} and \eqref{eq:wave-times}, we obtain
\begin{align*}
 \int_I(|r_+|^2+|s_+|^2)\,dt
 &\lesssim \delta_S^2\gap\int_0^{C\gap\switch}|f_+(t)|^2\,dt\\
 &\lesssim\delta_S^2\gap|\theta^*-\theta_*|^2\sqrt{\gap\switch}
 \lesssim\sqrt{d_*}\gap|\theta^*-\theta_*|^2 .
\end{align*}

On the right we compare the two isentropes at equal velocity.
Since $P_S$ is bounded below by a positive constant,
\eqref{eq:mean-pressure} and Lemma~\ref{lem:geometry} give
\begin{align*}
 |[S]|&\lesssim|P(v_+,S^*)-P(v_+,\theta_+)|
 \lesssim\delta_S^3\sup_{v^*\le v\le v_+}|P_{vv}(v,S^*)|
 \lesssim\acurv\delta_S^3 .
\end{align*}
For $S=S(v_+,\theta_+)$, \eqref{eq:rh} and $2c\partial_v c=-P_{vv}$ yield
\begin{align}\label{eq:arc-averages}
\begin{aligned}
 \frac1{\delta_S}\int_{v^*}^{v_+}c^2(v,S)\,dv
 &=\frac{P(v^*,S)-P(v_+,S)}{\delta_S}
 =\sigma^2+O(\acurv\delta_S^2),\\
 \frac1{\delta_S}\int_{v^*}^{v_+}c(v,S)\,dv
 &=\sigma+O(\acurv\delta_S^2).
\end{aligned}
\end{align}
For the second estimate, we use $|P_{vv}(v,S)|\lesssim\acurv$ on $[v^*,v_+]$ to obtain
\begin{align*}
 &\frac1{\delta_S}\int_{v^*}^{v_+}c^2(v,S)\,dv
 -\left(\frac1{\delta_S}\int_{v^*}^{v_+}c(v,S)\,dv\right)^2\\
 &\qquad=\frac1{2\delta_S^2}\int_{v^*}^{v_+}\int_{v^*}^{v_+}
       |c(v,S)-c(r,S)|^2\,dr\,dv
 \lesssim\acurv^2\delta_S^2 .
\end{align*}
Combining \eqref{eq:selection-jumps} with \eqref{eq:arc-averages}, we obtain
\begin{align*}
 \left|u_++\int_{v^*}^{v_+}c(v,S)\,dv-u^*\right|&\lesssim\acurv\delta_S^3 .
\end{align*}
The entropy bound and smooth dependence in $V_U=-1/c$ therefore give an
$O(\acurv\delta_S^3)$ difference at equal velocity.

At $U=iu_*+y_i^a/c_i$ on the isentrope through the corresponding middle state,
Taylor's formula and $P_U=c$ give $P(V,S_i)=p^m+y_i^a+O(|y_i^a|^2)$.
Combining this expansion with \eqref{eq:scalar-boundary}
and \eqref{eq:signals}, we obtain
\begin{align*}
 |Q_i-Q_i^a|&\lesssim |W-g_i|+|f_i((1-a/c_i)t)-y_i^a|+|y_i^a|^2+|r_i|+|s_i|\\
 &\quad+\chi_{\{i=+\}}\left((1-\chi(t/\entry-2))|y_i^a|+\acurv\delta_S^3\right).
\end{align*}
By \eqref{eq:contact-history}, $\|y_i^a\|_{L^4(I)}\lesssim|\theta^*-\theta_*|$ uniformly in $y$.
Since \eqref{eq:wave-times} gives $\acurv\delta_S^3\sqrt{\switch}=\sqrt{d_*\acurv\delta_S}$,
we conclude that
\begin{align*}
 \int_0^T\!\int_{-1}^{16}|Q_i-\cent|^2\,dy\,d\ell
 +\int_0^T\!\int_0^{16}|(U_i,\Theta_i)_x|^2\,dy\,d\ell&\to0 .
\end{align*}
The range of $W$ and Lemmas~\ref{thm:layer} and~\ref{thm:contact} give uniform
convergence on $\Omega_{i,1}$. This proves the second line of \eqref{eq:strip}.
\end{proof}

We truncate the centered shock profile $Q=(V,U,\Theta,\Phi,E)$ of Lemma~\ref{thm:profile}.
On $\pm\xi\ge0$, we take $(v_e,u_e)=(V,U)(\pm\infty)$ and
$\psi(\xi)=\zeta(\Omega|\xi|/L_\pm)$, where $L_\pm\ge1$, $\Omega\sim\scaleg$
and $\zeta$ is smooth and nonincreasing, with $\zeta=1$ on $[0,1]$ and $\zeta=0$ on $[2,\infty)$.
With $\theta_e$ and $J$ from \eqref{eq:shocks-curve}, we define the truncated profile
$\widetilde Q=(\widetilde V,\widetilde U,\widetilde\Theta,\widetilde\Phi,\widetilde E)$ by
\begin{align}\label{eq:truncated-profile}
\begin{aligned}
 \widetilde V&=v_e+\psi(V-v_e),\\
 \widetilde U&=u_e-\sigma(\widetilde V-v_e),\\
 \widetilde\Theta&=\theta_e(\widetilde V)+\psi(\Theta-\theta_e(V)),\\
 \widetilde\Phi&=\tfrac{\tau}{q}\log(1/\widetilde V-\bg)
       +\psi\big(\Phi-\tfrac{\tau}{q}\log(1/V-\bg)\big),\\
 \widetilde E&=\widetilde\Phi'/\widetilde V .
\end{aligned}
\end{align}
For either profile we use $l=V-v^*$, $K=V'$, $r=l/\delta_S$, $y=\scaleg\xi$
and $a=(1-\lambda)_+$, with $r(0)=1/2$.

\begin{lemma}\label{lem:taper}
Under the hypotheses of Lemma~\ref{thm:profile}, both profiles satisfy, for some uniform $c_1>0$,
\begin{align*}
 0\le K&\lesssim\delta_S\scaleg(1+|y|)^{-2},\\
 K&\gtrsim\delta_S\scaleg\qquad (|y|\le c_1),\\
 |\Theta-\theta_e(V)|+|\Phi-\tfrac{\tau}{q}\log(1/V-\bg)|+|E|&\lesssim K,\\
 |\Theta'+pK/C_v|+|S'|&\lesssim\scaleg K,\\
 \left|\Phi'+\frac{\tau K}{qV(1-\bg V)}\right|+
 \left|(e^{q\Phi/\tau})'+\frac K{V^2}\right|&\lesssim\scaleg K,\\
 |c-\sigma|&\lesssim\scaleg,\\
 P_{vv}&=2\acurv(1+a-3ar)+O(\scaleg).
\end{align*}
For fixed transport laws, $L_\pm$ and $\Omega$, the parameter estimates of
Lemma~\ref{lem:profile-parameters} hold for \eqref{eq:truncated-profile}.
At fixed parameters the truncated profile solves the traveling wave equations
of \eqref{eq:nsp} with $b=\bg$ outside $L_\pm\le\Omega|\xi|\le2L_\pm$.
On each transition interval the residuals are $O(B_0)$ and
\begin{align}\label{eq:taper-error}
 \begin{aligned}
 |(\widetilde V,\widetilde U,\widetilde\Theta,\widetilde\Phi)''|
 +|\widetilde E'|+|\widetilde\Phi-\tfrac{\tau}{q}\log(1/\widetilde V-\bg)|&\lesssim B_0,\\
 B_0&=\delta_S\scaleg^2
 \begin{cases}
 e^{-c_0L_-},&\xi<0,\\
 L_+^{-3}e^{-c_0\lambda L_+},&\xi>0 .
 \end{cases}
 \end{aligned}
\end{align}

We now fix the transport laws and evaluate $\Omega=\scaleg$, $\acurv$ and $\lambda$
at $(\secondmiddle,\delta_S)$. For $t\ge\switch$ with $\switch$ from \eqref{eq:wave-times},
we assume that the vector $\eta(t)$ of the left shock state and volume jump is locally Lipschitz,
satisfies the hypotheses of Lemma~\ref{thm:profile} and obeys
\begin{align}\label{eq:taper-parameters}
 |\eta(t)-(\secondmiddle,\delta_S)|+t|\eta'(t)|
 &\le N_0(\Omega t)^{-1/4},\qquad N_0=O(\acurv),\quad N_0\to0 .
\end{align}
For sufficiently large $L_0$ and $2/5<p_0<1/2$, we take
\begin{align}\label{eq:taper-lengths}
 L_-&=L_0\log(2+\Omega^2t),\qquad
 L_+=\begin{cases}
 L_-,&\lambda>1/3,\\
 L_0(1+\Omega^2t)^{p_0},&\lambda\le1/3.
 \end{cases}
\end{align}
On $t\ge\switch$, $-2L_-/\Omega\le\xi\le2L_+/\Omega$, the traveling wave residuals
with parameters frozen at time $t$ tend to zero in $L^1_tL^2_\xi\cap L^2_{t,\xi}$
as $\sizew\to0$. With time derivatives taken at fixed $\xi$, we have
\begin{align}\label{eq:taper-time}
 \|\partial_t(\widetilde Q,\widetilde V',\widetilde U',\widetilde\Theta',
 \widetilde\Phi',\chem(\widetilde Q)')\|_{L^1_tL^2_\xi\cap L^2_{t,\xi}}
 +\|\partial_t\widetilde Q\|_{L^1_tL^\infty_\xi}&\to0 .
\end{align}
For each fixed wave, $\widetilde Q$ converges in $C^1_{\mathrm{loc}}$ to the centered
profile at $(\secondmiddle,\delta_S)$ as $t\to\infty$.
\end{lemma}

\begin{proof}
We write $L=L_\pm$ on $\pm\xi\ge0$ and use
$W_1=\Theta-\theta_e(V)$ and $W_2=\Phi-\tfrac{\tau}{q}\log(1/V-\bg)$
from the proof of Lemma~\ref{thm:profile}. By \eqref{eq:truncated-profile}, we have
\begin{align}\label{eq:cut-derivative}
 \widetilde K&=\psi K+\psi'(V-v_{e}),\qquad
 \widetilde W_i=\psi W_i\quad(i=1,2).
\end{align}
Both terms in $\widetilde K$ are nonnegative. On the transition intervals,
$|y|\sim L$ and $|\psi^{(j)}|\lesssim(\scaleg/L)^j$ for $j=1,2$.
The end state estimates of Lemma~\ref{thm:profile} thus extend
\eqref{eq:shocks-tails} to $\widetilde K$.
For $|y|\le c_1$ with $c_1$ small, $\psi=1$ and \eqref{eq:shocks-flow}
with $r(0)=1/2$ gives $1/4\le r\le3/4$, hence the lower bound.

For $i=1,2$, the estimates in the proof of Lemma~\ref{thm:profile} give
\begin{align*}
 |W_i|&\lesssim K\lesssim\scaleg|V-v_e|,\\
 |W_i'|+|W_i''|+|K'|+|W_2|&\lesssim\scaleg(\lambda+1-r)K .
\end{align*}
Consequently, \eqref{eq:cut-derivative} yields
\begin{align*}
 |\widetilde W_i|&\lesssim\psi K\le\widetilde K,\\
 |\widetilde W_i'|&\lesssim\scaleg\big(\psi K+|\psi'||V-v_e|\big)=\scaleg\widetilde K .
\end{align*}
For either profile, \eqref{eq:shocks-curve} gives
\begin{align*}
 \Theta S'=C_v\Theta'+pK&=C_v W_1'+(J(l)+RW_1/V)K,\\
 \Phi'+\frac{\tau K}{qV(1-\bg V)}&=W_2' .
\end{align*}
Since $e^{q\Phi/\tau}=(1/V-\bg)\exp(qW_2/\tau)$, we have
\begin{align*}
 (e^{q\Phi/\tau})'+K/V^2
 &=\frac{K}{V^2}(1-e^{qW_2/\tau})+\frac q\tau e^{q\Phi/\tau}W_2'
 =O(\scaleg K).
\end{align*}
Together with \eqref{eq:shocks-curve-bounds} and $E=\Phi'/V$, these identities
give the bounds on $\Theta',S',\Phi'$ and $E$.
Since $|W_1|\lesssim\delta_S\scaleg$, \eqref{eq:shocks-cubic} gives the expansion
of $P_{vv}$ at $\Theta$. By \eqref{eq:scales} and $\int_\RR K\,d\xi=\delta_S$, we obtain
\begin{align*}
 |c^2-\sigma^2|&\le\scaleg+
 \int_\RR\big|-P_{vv}K+(\partial_S c^2)_V S'\big|\,d\xi
 \lesssim\scaleg+(\acurv+\scaleg)\delta_S\lesssim\scaleg .
\end{align*}

At fixed $\Omega,L_\pm$ and transport laws, differentiation of \eqref{eq:cut-derivative} gives
\begin{align*}
 \partial_\eta\widetilde K&=\psi\partial_\eta K+\psi'\partial_\eta(V-v_e),\\
 \partial_\eta\widetilde W_i'&=\psi\partial_\eta W_i'+\psi'\partial_\eta W_i .
\end{align*}
Since $|\psi'|\lesssim\scaleg/(1+|y|)$, substitution into \eqref{eq:truncated-profile}
preserves the bounds of Lemma~\ref{lem:profile-parameters}, including exponential decay
on the indicated half-lines and the $C^1$ extension at $\lambda=0$.

On each transition interval, Lemma~\ref{thm:profile} and \eqref{eq:shocks-tails} give
\begin{align}\label{eq:shocks-band}
 \frac{\scaleg^2}{L^2}|V-v_e|+\frac{\scaleg}{L}K
 +\scaleg(\lambda+1-r)K&\lesssim B_0 .
\end{align}
Indeed, on the right $1-r\lesssim L^{-1}e^{-c_0\lambda L}$, and decreasing $c_0$
absorbs $1+\lambda L$. On the left $r\lesssim e^{-c_0L}$.
Differentiating \eqref{eq:cut-derivative} and using \eqref{eq:shocks-band}, we obtain
\begin{align*}
 |\widetilde V''|&=|\psi V''+2\psi'K+\psi''(V-v_e)|\lesssim B_0,\\
 |\widetilde W_i''|&=|\psi W_i''+2\psi'W_i'+\psi''W_i|\lesssim B_0,\\
 |\widetilde W_i'|+|\widetilde W_2|+\widetilde K^2&\lesssim B_0 .
\end{align*}
By \eqref{eq:truncated-profile}, these bounds control the second derivatives of the
first four components and $|\widetilde E'|$. The viscous and heat flux derivatives,
viscous dissipation and Poisson residual are therefore $O(B_0)$.

We omit tildes on the truncated profile. Since $U'=-\sigma K$ and
$(p^\phi)'(V)=-\tau/(V^2(1-\bg V))$, \eqref{eq:shocks-curve} yields
\begin{align*}
 -\sigma U'+p'+qE
    &=J_l K+(RW_1/V)'+qW_2'/V,\\
 -\sigma C_v\Theta'+pU'
    &=-\sigma\big(J K+C_v W_1'+RW_1K/V\big).
\end{align*}
By \eqref{eq:shocks-curve-bounds}, $|J_l|+|J|\lesssim\scaleg$ on the left.
On the right $1-r\lesssim L^{-1}$ and $J(\delta_S)=0$ give
$|J_l|+|J|\lesssim\scaleg(\lambda+L^{-1})$.
Combining these bounds with \eqref{eq:cut-derivative} and \eqref{eq:shocks-band},
we obtain $O(B_0)$ for both residuals after decreasing $c_0$ on the right. The mass equation holds identically.
For $\psi=1$ we recover the exact profile, while for $\psi=0$,
\eqref{eq:selection-jumps} and \eqref{eq:shocks-curve} give the corresponding neutral end state.

For the varying parameters, \eqref{eq:wave-times} and \eqref{eq:taper-parameters} give
$|\eta(t)-(\secondmiddle,\delta_S)|\lesssim N_0\delta_S$.
By \eqref{eq:selection-jumps}, $\theta_+$ is smooth and $\sigma^2=-[P]/\delta_S$
extends smoothly to zero jump. The numerators of $\acurv$ and $\lambda\acurv$
in \eqref{eq:scales} vanish there, so both quotients extend smoothly.
Their variations are $O(N_0\delta_S)=O(\acurv\delta_S)$. Consequently, we have
\begin{align*}
 \frac{\delta_S(\eta(t))}{\delta_S}&=1+O(N_0),\\
 \frac{\acurv(\eta(t))}{\acurv}&=1+O(\delta_S),\\
 \lambda(\eta(t))&=\lambda+O(\delta_S).
\end{align*}
Hence $\scaleg(\eta(t))\sim\Omega$, and $\lambda(\eta(t))\ge1/4$ if $\lambda>1/3$.
For $\lambda\le1/3$, Lemma~\ref{thm:profile} gives $\Omega\sim\delta_S^2$.

By \eqref{eq:wave-times}, $\Omega^2\switch=d_*\Omega\delta_S^{-4}\gtrsim\delta_S^{-2}$.
Each transition interval has length $L/\Omega$. Taking $L_0$ large in
\eqref{eq:taper-lengths} and setting $u=\Omega^2t$, we deduce from \eqref{eq:taper-error} that
\begin{align*}
 \int_\switch^\infty B_0\sqrt{L/\Omega}\,dt
 &\lesssim\frac{\delta_S}{\sqrt\Omega}
 \int_{\Omega^2\switch}^\infty
 \left((2+u)^{-3}+(1+u)^{-5p_0/2}\right)\,du\to0 .
\end{align*}
Indeed, $\delta_S/\sqrt\Omega\lesssim1$ and $5p_0/2>1$.
Since $B_0\sqrt{L/\Omega}\lesssim\delta_S\Omega^{3/2}$, the residuals also vanish in $L^2_{t,\xi}$.

We differentiate at fixed $\xi$ before restricting to $0\le\pm\xi\le2L/\Omega$.
At fixed $L$, Lemma~\ref{lem:profile-parameters} bounds the terms in \eqref{eq:taper-time} by $C|\eta'|$.
Since $L(t)\lesssim L(\switch)(t/\switch)^{p_0}$ and $p_0<1/2$,
\eqref{eq:taper-parameters} yields
\begin{align*}
 \int_\switch^\infty|\eta'(t)|\sqrt{L(t)/\Omega}\,dt
 &\lesssim N_0\delta_S\sqrt{\frac{L(\switch)}\Omega}
 \int_1^\infty u^{-5/4+p_0/2}\,du\\
 &\lesssim\sqrt{\Omega L(\switch)}\to0 .
\end{align*}
In fact, \eqref{eq:taper-lengths} gives $\Omega L(\switch)\lesssim
\Omega(1+|\log\delta_S|)$ for the logarithmic lengths and
$\Omega L_+(\switch)\lesssim\delta_S^{2-2p_0}$ for the power law.

At fixed $\eta$, only the transition intervals contribute.
By \eqref{eq:taper-lengths} and \eqref{eq:cut-derivative}, we have
\begin{align*}
 |\partial_t\psi|+\frac L\Omega|\partial_t\psi'|&\lesssim |L'|/L\lesssim t^{-1},\\
 \partial_t\widetilde K&=(\partial_t\psi)K+(\partial_t\psi')(V-v_e).
\end{align*}
Using \eqref{eq:truncated-profile}, \eqref{eq:cut-derivative} and \eqref{eq:shocks-band},
we bound the contribution of $L$ in \eqref{eq:taper-time} pointwise by
\begin{align*}
 \frac{C\delta_S}{t}
 \begin{cases}
 e^{-c_0L},&L=L_-,\\
 L^{-1},&L=L_+,\quad\lambda\le1/3 .
 \end{cases}
\end{align*}
Multiplication by $\sqrt{L/\Omega}$ and integration with $u=\Omega^2t$ give the bound
\begin{align*}
 \frac{C\delta_S}{\sqrt\Omega}
 \int_{\Omega^2\switch}^\infty\left((2+u)^{-2}+(1+u)^{-p_0/2}\right)\frac{du}{u}\to0 .
\end{align*}
The same estimates apply to $\partial_t\chem'$ by the chain rule for $\chem=q\Phi-R\Theta\log V$.
Multiplying the pointwise bounds by $\sqrt{L/\Omega}\ge1$ gives majorants
bounded in $L^\infty_t$ and vanishing in $L^1_t$, hence also in $L^2_t$.
This proves \eqref{eq:taper-time}.
For each fixed wave, $L_\pm\to\infty$ and $\eta(t)\to(\secondmiddle,\delta_S)$.
Lemma~\ref{lem:profile-parameters} and \eqref{eq:shock-field} give the local $C^1$ convergence.
\end{proof}

For $t\ge T=\switch$, we construct $Q_+$ by joining two neutral profiles to
the truncated shock of Lemma~\ref{lem:taper}. We use $f_+$ from Lemma~\ref{thm:contact}
and $c_+=c(v^*,\theta^*)$ as in \eqref{eq:signals}.
We denote the exact profile at $(\secondmiddle,\delta_S)$ by $Q_{\delta_S}$
and the differential of $(P,u,S)\mapsto(Z,\tfrac{\tau}{q}\log(1/v-\bg),0)$
at $\secondmiddle$ by $\mathcal B$.

\begin{lemma}\label{thm:return}
We fix $0<a_0<a_+$ and a sufficiently small $\eta_0>0$.
For every $z_T$ with $|z_T-\sigma T|\le\eta_0\gap T$, there exist a curve
$z_0\in C^1([T,\infty))$ and locally Lipschitz shock states
$Z_L=(v_L,u_L,\theta_L)$, $Z_R=(v_R,u_R,\theta_R)$ and speed $s$ satisfying
the equalities in \eqref{eq:rh} and
\begin{align*}
 z_0(T)&=z_T,\qquad z_0'=s,\qquad c(Z_R)\le s<c(Z_L),\qquad j=v_R-v_L>0 .
\end{align*}
For $m_*(t)=N_0(\gap t)^{-1/4}$ with $N_0/\acurv\to0$ as $\sizew\to0$, we have
\begin{align*}
 |Z_L-\secondmiddle|+|Z_R-\rightstate|+t|(Z_L,Z_R)'|+(|s-\sigma|+t|s'|)/\acurv&\lesssim m_* .
\end{align*}
The shock parameters in \eqref{eq:scales} satisfy
\begin{align*}
 \frac{c(Z_L)^2-s^2}{j}&=\acurv(1+\epsilon_1\delta_S),\\
 \frac{s^2-c(Z_R)^2}{c(Z_L)^2-s^2}&=\lambda+\epsilon_1\delta_S .
\end{align*}

There exist neutral profiles on either side of $z_0$ with the following properties
after translation by $z-z_0$, where $z$ is locally absolutely continuous and satisfies
\begin{align}\label{eq:return-path}
 z(T)&=z_T,\qquad z'=s+f\sim1,\qquad \delta_S\int_T^\infty f^2\,dt\le M .
\end{align}
On $x\ge a_0t$, the translated fluid states $Z=(V,U,\Theta)$ are locally Lipschitz
on each side of $z$ and differ from $\secondmiddle$ and $\rightstate$, respectively,
by $O(m_*)$. With $L_\pm$ from \eqref{eq:taper-lengths}, they satisfy
\begin{align*}
 Z(t,x)&=\begin{cases}
 Z_L(t),&0<z-x\le4L_-/\scaleg,\\
 Z_R(t),&0<x-z\le4L_+/\scaleg .
 \end{cases}
\end{align*}
On compact time intervals $Z=\rightstate$ for all sufficiently large $x$.
On each side of $z$, we have, as $\sizew\to0$,
\begin{align*}
 \|(V_t-U_x,U_t+P_x,S_t)\|_{L^1_t L^2_x\cap L^2_{t,x}}+\|Z_{xx}\|_{L^2_{t,x}}\to0.
\end{align*}
On $a_0t\le x<z$, we have
\begin{align*}
 \|Z_x\|_{L^2_{t,x}\cap L^1_tL^\infty_x}&\to0,\\
 \sup_t\|Z_x\|_{L^2}&\lesssim N_0\delta_S^3 .
\end{align*}
On $x>z$, the profile satisfies $S=S(v_+,\theta_+)$, $U_x=-cJ$ and $J=V_x\ge0$.
We have $P_{vv}\le-c_0\delta_S$ wherever $J>0$, and $J\equiv0$ if $\lambda>1/3$.
For the right profile we take $t=T+\tau'$ in the iterated integral and obtain
\begin{align*}
 \int_T^\infty\|V_t+cJ\|_{L^\infty}\,dt+\int_0^\infty\!\int_{z(t)}^\infty J^2\,dx\,d\tau'&=\epsilon_1\delta_S,\\
 \int_T^\infty\|J\|_{L^\infty}^2\,dt&=O(\delta_S^4),\\
 \sup_x\int_{z(t)<x}J\,dt&=O(\delta_S),\\
 \sup_t\|J\|_{L^1}&=\epsilon_1\delta_S^2,\\
 \int_T^\infty\|J\|_{L^1}^4\,dt&=O(\delta_S^4/\gap).
\end{align*}
On $a_0\le x/t\le a'<\sigma$ with $\sigma-a'$ bounded away from zero,
$(Z,\tfrac{\tau}{q}\log(1/V-\bg),0)-Q_+^a$ tends to zero in $L^2_tL^\infty_x\cap L^\infty_tL^2_x$.
At $t=T$, $Z$ differs in $L^2_x$ by $o(1)$ from $\rightstate$ on the right
and, on the left, from the state on the isentrope $S=S_+=S(v^*,\theta^*)$
determined near $\secondmiddle$ by
\begin{align*}
 u(r)=u^*+\frac{f_+(r)}{c_+},\qquad
 \int_{v(r)}^{v^*}c(\xi,S_+)\,d\xi=\frac{f_+(r)}{c_+}.
\end{align*}
With $c(r)=c(v(r),S_+)$, $r$ is the unique root of
\begin{align}\label{eq:return-initial}
 x&=c(r)(T-r),\qquad
 \frac{T-x/c_+}{2}\le r\le\min\{T,2(T-x/c_+)\}.
\end{align}

We define $Q_+$ by replacing the neutral profiles on
$-2L_-/\scaleg\le x-z\le2L_+/\scaleg$ with \eqref{eq:truncated-profile}
at $(Z_L,j)$ and $\xi=x-z$. We take $\Omega=\scaleg$ and $\zeta$ strictly decreasing on $(1,2)$.
For each fixed wave and each path satisfying \eqref{eq:return-path} on $[T,\infty)$,
we have, as $t\to\infty$,
\begin{align}\label{eq:asymright}
 \|Q_+-Q_{\delta_S}(\cdot-z)-\chi(z-x)\mathcal R\|_{H^1(\Omega_+)}&\to0,
\end{align}
where $\mathcal R=\mathcal B(p_+^a,u_+^a,s_+)$ for $x<z$ and $\mathcal R=0$ for $x\ge z$.
\end{lemma}

\begin{proof}
Lemmas~\ref{lem:geometry} and~\ref{thm:profile} give
\begin{align}\label{eq:return-scales}
 {\delta_S}&\lesssim\acurv\sim P_{vv}(v^*,\theta^*)\lesssim1,\quad
 \gap\sim\scaleg=\acurv {\delta_S},\quad
 |b_r|+|b_s|\lesssim {\delta_S}\gap,\quad \lambda\lesssim1 .
\end{align}
On the left we use the coordinates
\begin{align}\label{eq:left-coordinates}
 \begin{aligned}
 \mathcal I(P,S)&=\int_{p^m}^P\frac{d\pi}{c(\pi,S)},\\
 y&=\tfrac{c_+}{2}(\mathcal I+u-u^*),\\
 \widehat H&=\big(\tfrac{c_+}{2}(\mathcal I-u+u^*),S-S_+\big).
 \end{aligned}
\end{align}
Since $\partial_v\mathcal I|_S=-c$, this change of variables is locally invertible.
At $S=S_+$, the pressure $p^m$ corresponds to $v^*$, so
$\mathcal I=\int_v^{v^*}c(\xi,S_+)\,d\xi$. Thus the state in
\eqref{eq:return-initial} is the unique nearby state with
$(y,\widehat H)=(f_+(r),0)$, and its speed is the one used in \eqref{eq:return-root}.
On the right, a superscript $0$ denotes restriction to $S_R=S(v_+,\theta_+)$.
We set
\begin{align*}
 v_R&=v_+-\beta,\qquad u_R=u_++\int_{v_R}^{v_+}c^0(v)\,dv,\qquad
 \widehat b(\beta)=c^0(v_R),\\
 v_L&=v_+-k,\qquad j=k-\beta .
\end{align*}
We denote averages over $[v_L,v_R]$ by a bar and set
$E_d=C_v(\theta_L-\theta^0(v_L))$.
Eliminating the velocities from \eqref{eq:rh} gives
\begin{align*}
 C_v(\theta_R-\theta_L)+G_{\bg}(v_R)-G_{\bg}(v_L)
 &=-\tfrac j2(P_L+P_R).
\end{align*}
Since $(C_v\theta^0+G_{\bg})'=-P^0$, two integrations by parts as in
\eqref{eq:mean-pressure} yield
\begin{align}\label{eq:return-jump}
 \begin{aligned}
 \left(1-\frac{(\gamma-1)j}{2v_L}\right)E_d
 &=\frac{j^3}{2}\int_0^1 a(1-a)(P^0)''(v_L+aj)\,da,\\
 s^2&=\overline{(c^0)^2}+\frac{(\gamma-1)E_d}{v_L j},\\
 u_L&=u_++\int_{v_L}^{v_+}c^0(v)\,dv+j(s-\overline{c^0}).
 \end{aligned}
\end{align}
We take $s>0$. For $|k-\delta_S|+|\beta|\le\delta_S/3$,
\eqref{eq:return-scales} and \eqref{eq:selection-jumps} give
$|(P^0)''|+|(c^0)'|\lesssim\acurv$ for $|v-v_+|\le2\delta_S$.
Differentiating \eqref{eq:return-jump} with $v=v_L+aj$ gives
\begin{align*}
 |\partial_{k,\beta}^{n_1} E_d|&\lesssim\delta_S^{3-n_1}\acurv,\qquad n_1=0,1,2,\\
 |\partial_{k,\beta}s|&\lesssim\acurv,\qquad |\partial_{k,\beta}^2s|\lesssim1 .
\end{align*}
The bound for $E_d$ also holds for $P_L-P^0(v_L)$ and $S_L-S_R$.
For the velocity correction we use
\begin{align*}
 (s+\overline{c^0})(s-\overline{c^0})
 &=\frac{(\gamma-1)E_d}{v_L j}
 +\frac12\int_0^1\!\int_0^1|c^0(v_L+aj)-c^0(v_L+a'j)|^2\,da\,da'.
\end{align*}
The speed difference in the integrand and its first two derivatives are
$O(\delta_S\acurv)$, $O(\acurv)$ and $O(1)$, respectively. We conclude that
\begin{align*}
 |\partial_{k,\beta}^{n_1}[j(s-\overline{c^0})]|&\lesssim\delta_S^{3-n_1}\acurv,\qquad n_1=0,1,2 .
\end{align*}
Along the isentropic curve through $\rightstate$, $d\mathcal I=du=-c^0\,dv$, so $\widehat H$ is constant.
The preceding bounds and \eqref{eq:left-coordinates} give
\begin{align*}
 y_k&=c_+c^0(v_L)+O(\delta_S^2\acurv)\gtrsim1,\qquad y(\delta_S,0)=0,\\
 |y_\beta|+|\nabla_{k,\beta}\widehat H|&\lesssim\delta_S^2\acurv,\qquad
 |\nabla_{k,\beta}^2\widehat H|\lesssim\delta_S\acurv .
\end{align*}
The implicit function theorem gives $k=k(y,\beta)$ with bounded first and second
derivatives for $|y|+|\beta|\le a_*\delta_S$ and small $a_*>0$.
In these variables the speed $\widehat s$ and $\widehat H$ satisfy
$\widehat s(0,0)=\sigma$, $\widehat H(0,0)=0$ and
\begin{align}\label{eq:return-response}
 \begin{aligned}
 |\nabla\widehat s|&\lesssim\acurv,&
 |\nabla^2\widehat s|&\lesssim1,\\
 |\nabla\widehat H|&\lesssim {\delta_S}\gap,&
 |\nabla^2\widehat H|&\lesssim\gap,&
 \widehat H_y(0,0)&=(b_r,b_s).
 \end{aligned}
\end{align}
Indeed, at $(k,\beta)=(\delta_S,0)$, $\mathcal I_S=0$ and
\eqref{eq:left-coordinates} gives $y_k=A_0$ and $\widehat H_k=A_0(b_r,b_s)$.

By \eqref{eq:return-jump}, $|\widehat b^2-s^2|\lesssim\gap$.
Differentiating \eqref{eq:rh} at fixed $k$ and using \eqref{eq:neutral-thermodynamics}, we obtain
\begin{align*}
 \partial_\beta P_L&=\widehat b^2-s^2+2sj\partial_\beta s,\\
 2s\partial_\beta u_L&=\partial_\beta P_L-(\widehat b-s)^2,\\
 \theta_L\partial_\beta S_L&=\tfrac j2(\partial_\beta P_L+\widehat b^2-s^2).
\end{align*}
Since $\partial_\beta P_L=P_S(Z_L)\partial_\beta S_L$ and $j\sim\delta_S$,
these identities imply
\begin{align*}
 |\partial_\beta P_L|+|\partial_\beta S_L|+|\partial_\beta u_L|
 &\lesssim\delta_S|\widehat b^2-s^2|.
\end{align*}
At fixed $y$, the additional term $k_\beta=-y_\beta/y_k$ has the same bound.
By the chain rule and \eqref{eq:return-response}, we obtain
\begin{align}\label{eq:return-sonic}
 |\widehat s_\beta|&\lesssim |\widehat b^2-s^2|/{\delta_S},\qquad
 |\widehat H_\beta|\lesssim {\delta_S}|\widehat b^2-s^2| .
\end{align}

We take $\beta=0$ if $\sigma-c(v_+,\theta_+)\ge\epsilon_0\gap$.
Otherwise, for small $\epsilon_0>0$, \eqref{eq:scales} and Lemma~\ref{thm:profile}
give $\lambda\le1/3$ and $\gap\sim\delta_S^2$.
Lemma~\ref{lem:taper} and continuity for $|\beta|\le a_*\delta_S$ give
\begin{align*}
 P_{vv}(v_+,\theta_+)&=2\acurv(2\lambda-1)+O(\scaleg)\le-c_1\delta_S,\\
 -\widehat b'(\beta)&=-P_{vv}(v_R,S_R)/(2\widehat b)\sim\delta_S .
\end{align*}
For small $a_*$, \eqref{eq:return-response} gives
$|\widehat b^2-s^2|\lesssim(\epsilon_0+a_*)\delta_S^2$.
Thus \eqref{eq:return-sonic} gives $|\widehat s_\beta|\le\epsilon_3\delta_S$
for any fixed $\epsilon_3>0$ if $\epsilon_0,a_*$ are sufficiently small.

We fix $\delta_3>0$ with $8\delta_3(1+\sup c)<a_0/4$ and set $R_t=\sigma_0t$.
For $w=2^j\ge\delta_3R_T/64$, we define
\begin{align*}
 d_w&=w^{1/4}\sup_{w\le t\le2w}
 (|f_+(t)|+t|f_+'(t)|+t^{11/8}|f_+''(t)|),\qquad
 N_0=\left(\sum_w d_w^2\right)^{1/2} .
\end{align*}
By \eqref{eq:wave-times}, $R_T\sim\delta_S^{-4}$.
Thus \eqref{eq:contact-history} and Lemma~\ref{lem:geometry} give
$N_0=\epsilon_1|\theta^*-\theta_*|=\epsilon_1\acurv$.
We set
\begin{align*}
 \widehat d(t)&=\sum_w d_w 2^{-|\log_2(w/t)|/8},\qquad
 m(t)=t^{-1/4}\widehat d(t),\qquad m_b(t)=m(R_t).
\end{align*}
Discrete convolution with the summable kernel gives, for $s>0$ and $t\ge w>0$,
\begin{align}\label{eq:return-history}
 \begin{aligned}
 \sum_{j\in\mathbb Z}\widehat d(2^js)^2&\lesssim N_0^2,\\
 (t/w)^{-3/8}m(w)&\le m(t)\le(t/w)^{-1/8}m(w).
 \end{aligned}
\end{align}
In particular, $m_b(t)\lesssim m_*(t)\lesssim N_0\delta_S$ for $t\ge\delta_3 T$.
On every interval $[w,t]$ with $0\le w<t$, the mean of $m_b$ is at most $8m_b(t)/5$.

We denote the speed at $(y,0)$ by $\widehat c(y)$. By \eqref{eq:return-scales},
$|\widehat c'|\lesssim\acurv$ for $|y|\lesssim\delta_S$.
For $t\ge\delta_3T$ and $a_0t/4\le x\le(\sigma+\gap/4)t$,
we set $\omega=t-x/c_+\ge3R_t/4$ and solve
\begin{align}\label{eq:return-root}
 x&=\widehat c(f_+(r))(t-r),\qquad \omega/2\le r\le\min(t,2\omega).
\end{align}
On this interval, \eqref{eq:return-history} gives
\begin{align*}
 t|\widehat c'(f_+(r))f_+'(r)|+\frac t\omega|\widehat c(f_+(r))-c_+|
 &\lesssim\frac{t\acurv m(\omega)}{\omega}\lesssim N_0 .
\end{align*}
Hence $\widehat c(f_+(r))(t-r)-x$ changes sign from positive to negative
and has derivative $-L$, where $L=\widehat c-(t-r)\widehat c'f_+'\sim1$.
The unique root satisfies
\begin{align*}
 |r-\omega|&\lesssim\acurv t m(\omega),\qquad
 (r_x,r_t)=(-1,\widehat c)/L .
\end{align*}
Hence $y(t,x)=f_+(r)$ solves $y_t+\widehat c(y)y_x=0$ and
\begin{align}\label{eq:return-incident}
 |y|+\omega|\nabla_{t,x}y|&\lesssim m(\omega),\qquad
 |y_{xx}|\lesssim m(\omega)\omega^{-11/8} .
\end{align}
Indeed, differentiating $y_x=-f_+'(r)/L$ gives
\begin{align*}
 |y_{xx}|&\lesssim(1+t\acurv|f_+'|)|f_+''|
       +(\acurv+t|f_+'|)|f_+'|^2
 \lesssim m(\omega)\omega^{-11/8},
\end{align*}
since $t|f_+'|^2\lesssim m(\omega)^2/(\gap\omega)\lesssim1/\omega$.

For continuous $s$ on $[0,\infty)$ with $\|s-\sigma\|_{L^\infty}\le\epsilon_2\gap$,
we define
\begin{align}\label{eq:return-means}
 \begin{aligned}
 z_0(t)&=z_T+\int_T^t s(w)\,dw,\\
 C_b(t)&=\min\left(c(v_+,\theta_+),\min_{0\le l\le1}\int_0^1 s(t(1-la))\,da\right).
 \end{aligned}
\end{align}
We take $y_b=0$ for $t\le\delta_3T$ and
$y_b=\chi(t/(\delta_3T)-1)y(t,z_0(t))$ thereafter.
For $t\ge\delta_3T$ and sufficiently small $\eta_0,\epsilon_2$, we have
\begin{align*}
 |z_0(t)-\sigma t|&\le[\eta_0/\delta_3+\epsilon_2(1+1/\delta_3)]\gap t
 \le\gap t/8
\end{align*}
Along $z_0$, \eqref{eq:return-root} gives $r\sim R_t$ and
$dr/dt=(\widehat c-s)/L\sim\gap$. Thus $|y_b|+t|y_b'|\lesssim m_b(t)$.

For $\sigma-c(v_+,\theta_+)\ge\epsilon_0\gap$ we take $\epsilon_2<\epsilon_0$,
so $C_b=c(v_+,\theta_+)$ and $\beta=0$. Otherwise, we set
$\beta=\widehat b^{-1}(C_b)$. Since the minimum in \eqref{eq:return-means}
is $1$-Lipschitz in the uniform norm, $0\le\beta\lesssim\epsilon_2\delta_S$
and the Lipschitz constant of $s\mapsto\beta$ is at most $C/\delta_S$.
We take $\epsilon_2$ small enough that $|y_b|+\beta\le a_*\delta_S$ for small waves.
We choose $\epsilon_3$ with $8C\epsilon_3/5<1/4$ before fixing
$\epsilon_0,a_*,\epsilon_2$.

For two trial speeds $s_1,s_2$, subscripts $1,2$ denote the corresponding data.
For $t\ge\delta_3T$, \eqref{eq:return-incident} and \eqref{eq:return-response} yield
\begin{align*}
 &|\widehat s(y_{b,1},\beta_1)-\widehat s(y_{b,2},\beta_2)|\\
 &\qquad\le \left(C\acurv\frac{|t-T|m_b(t)}{\gap t}+C\epsilon_3\right)
 \|s_1-s_2\|_{L^\infty}
 \le\tfrac12\|s_1-s_2\|_{L^\infty}.
\end{align*}
For earlier times only the $\beta$ term remains.
At the constant trial speed $\sigma$, $\beta=0$ and
$|\widehat s(y_b,0)-\sigma|\lesssim\acurv N_0\delta_S$.
Thus $s\mapsto\widehat s(y_b,\beta)$ maps the ball into itself and is a contraction.
Iteration from $\sigma$ preserves $s=\sigma$ up to $\delta_3T$.
At the fixed point, $s\ge C_b=c(Z_R)$ by \eqref{eq:return-means} with $l=0$.

Suppose the $n$th iterate is locally Lipschitz and satisfies
$|s-\sigma|+t|s'|\le C_n\acurv m_b(t)$ almost everywhere.
For $0\le l\le1$ set $A_l(t)=\int_0^1s(t(1-la))\,da$.
Since $s=\sigma$ near zero, integration in time and Fubini's theorem give,
for each $l$ and almost every $t>0$,
\begin{align*}
 t A_l'(t)&=\int_0^1 w s'(w)\,da,\qquad w=t(1-la).
\end{align*}
By \eqref{eq:return-history}, $|A_l-\sigma|+t|A_l'|\le
8C_n\acurv m_b(t)/5$. In particular, for $0<t_1<t_2$,
\begin{align*}
 |C_b(t_2)-C_b(t_1)|
 &\le\sup_{0\le l\le1}|A_l(t_2)-A_l(t_1)|
 \le\frac{8}{5} C_n\acurv\int_{t_1}^{t_2}m_b(t)\,\frac{dt}{t}.
\end{align*}
Here we used \eqref{eq:return-means}, including the constant upper bound.
Thus $C_b$ is locally Lipschitz with the asserted derivative bound almost everywhere.
Since $|\widehat s_\beta|\le\epsilon_3\delta_S$ whenever $\beta$ varies,
we may take $C_{n+1}=C+(8/5)C\epsilon_3C_n$.
Passing to the limit in the integrated bounds gives local Lipschitz continuity.
With $\widehat H_b=\widehat H(y_b,\beta)$, we obtain for almost every $t>0$
\begin{align}\label{eq:return-traces}
 \begin{aligned}
 |s-\sigma|+t|s'|+c(v_+,\theta_+)-C_b+t|C_b'|&\lesssim\acurv m_b(t),\\
 |\beta|+t|\beta'|&\lesssim m_b(t),\\
 |\widehat H_b|+t|\widehat H_b'|&\lesssim {\delta_S}\gap m_b(t),\\
 |\widehat H_b-(b_r,b_s)y_b|&\lesssim\gap m_b(t)^2,
 \end{aligned}
\end{align}
where the bound for $\beta$ uses $\acurv\sim\delta_S$ when $\beta>0$.
Omitting the derivatives, we obtain the first three bounds in
\eqref{eq:return-traces} for every $t>0$ by continuity.
When $\beta(t)>0$, the strict decrease of $\widehat b$ gives
$C_b(t)=\widehat b(\beta(t))<\widehat b(0)=c(v_+,\theta_+)$.
Hence the minimum in \eqref{eq:return-means} is attained by a speed
average, and the estimate for $A_l$ gives
\begin{align*}
 0<\sigma-c(v_+,\theta_+)\le{}&\sigma-C_b(t)\lesssim\acurv m_b(t).
\end{align*}
By \eqref{eq:return-sonic} and \eqref{eq:return-scales},
\begin{align*}
 |\widehat H_\beta(0,0)\beta|\lesssim{}&
 \delta_S(\sigma-c(v_+,\theta_+))\beta
 \lesssim\delta_S\acurv m_b(t)^2\lesssim\gap m_b(t)^2 .
\end{align*}
When $\beta(t)=0$, this term vanishes. Thus Taylor's formula and
\eqref{eq:return-response} give, for every $t>0$,
\begin{align*}
 |\widehat H_b-(b_r,b_s)y_b|\le{}&
 |\widehat H_\beta(0,0)\beta|+C\gap(|y_b|+\beta)^2
 \lesssim\gap m_b(t)^2 .
\end{align*}

Smooth dependence on $(y_b,\beta)$ gives the state estimates and
$|j-\delta_S|+t|j'|\lesssim m_b(t)$.
As in Lemma~\ref{lem:taper}, the two quotients
$(c^2(Z_L)-s^2)/j$ and $(s^2-c^2(Z_R))/j$ extend smoothly to $j=0$.
Their variations are $O(N_0\delta_S)=\epsilon_1\acurv\delta_S$,
which gives $s<c(Z_L)$ and the two estimates for the shock parameters.

For $t\ge T$ and $a_0t/2\le x\le z_0(t)$, we define $u_s,u_r$ by
\begin{align*}
 z_0(u_s)&=x,\qquad u_r+z_0(u_r)/c_+=t+x/c_+ .
\end{align*}
Both left sides increase strictly. The choice of $\delta_3$ places the roots
in $[4\delta_3t,t]$ even for $x$ replaced by $x-a$, $0\le a\le1$.
For a nonnegative $\varrho_0\in C_c^\infty(0,1)$ of integral one, we set
\begin{align*}
 H(t,x)&=(\widehat H_{b,1}(u_r),\widehat H_{b,2}(u_s)),\\
 \widehat H_a(t,x)&=\int_0^1\varrho_0(a)H(t,x-a)\,da .
\end{align*}
The equations $(\partial_t-c_+\partial_x)H_1=\partial_t H_2=0$ also hold for $\widehat H_a$.
By \eqref{eq:return-traces} and integration by parts, we have
\begin{align*}
 |H|+t(|H_t|+|H_x|)&\le C{\delta_S}\gap m_b(t),\\
 |\widehat H_a-H|+|\partial_{xx}\widehat H_a|
 &\le (1+\|\varrho_0'\|_{L^1})\sup_{0<a<1}|H_x(t,x-a)|\le C{\delta_S}\gap m_b(t)/t .
\end{align*}
We set $W=4L_-/\scaleg$. By \eqref{eq:taper-lengths} and
$\gap^2T\gtrsim\delta_S^{-2}$, $W/R_t\to0$ uniformly and $|W'|\lesssim W/t$.
We define the left neutral profile by its coordinates
\begin{align}\label{eq:return-left}
 (\widetilde y,\widetilde{\widehat H})=(y_b,\widehat H_b)
 +\chi\left(\frac{z_0-x}{W}-1\right)
 \big((y,\widehat H_a)-(y_b,\widehat H_b)\big).
\end{align}
The profile equals $Z_L$ for $0\le z_0-x\le W$.
Since $y=y_b$ and $H=\widehat H_b$ at $z_0$, \eqref{eq:return-incident} gives,
for $0\le z_0-x\le2W$,
\begin{align*}
 |y-y_b|&\lesssim m_b(t)W/R_t,\\
 |\widehat H_a-\widehat H_b|&\lesssim\delta_S\gap m_b(t)W/t .
\end{align*}
The entire left profile is within $O(m_b(t))$ of $\secondmiddle$.
Differentiating \eqref{eq:return-left} and integrating $m(\omega)/\omega$
over $\omega\ge3R_t/4$, we obtain
\begin{align}\label{eq:return-left-gradient}
 \|Z_x\|_{L^1}&\lesssim m_b(t),\quad
 \|Z_x\|_{L^\infty}\lesssim m_b(t)/R_t,\quad
 \|Z_x\|_{L^2}\lesssim m_b(t)/\sqrt{R_t} .
\end{align}
Using \eqref{eq:return-history} and $R_T\sim\delta_S^{-4}$, we deduce that
\begin{align*}
 \int_T^\infty\|Z_x\|_{L^\infty}\,dt&\lesssim N_0\delta_S/\gap\to0,\\
 \int_0^\infty\!\int_{a_0t/2}^{z_0(t)} |Z_x|^2\,dx\,d\tau'&\lesssim N_0^2\delta_S^2/\gap\to0,\qquad
 \sup_t\|Z_x\|_{L^2}\lesssim N_0\delta_S^3 .
\end{align*}
The cut-off contributes $O(m_b(t)/(R_t W))$ to $\widetilde y_{xx}$ on a strip
of width $W$. Integrating \eqref{eq:return-incident} in $\omega$ and using
$|\partial_{xx}\widetilde{\widehat H}|\lesssim\delta_S\gap m_b(t)/t$, we find
\begin{align*}
 \int_t^{2t}\|\partial_{xx}(\widetilde y,\widetilde{\widehat H})(w,\cdot)\|_{L^2}^2\,dw
 &\lesssim m_b(t)^2\left(\frac{R_t^{-3/4}}{\gap}
 +\frac{1}{\gap R_t W}+\delta_S^2\gap^2\right).
\end{align*}
Summation over $t=2^nT$, $n\ge0$, gives $o(1)$ since $\gap\gtrsim\delta_S^2$.
The quadratic terms in $Z_{xx}$ are bounded by $C\|Z_x\|_{L^\infty}|Z_x|$.

The transport errors in \eqref{eq:return-left} vanish for $z_0-x\ge2W$.
On the remaining strip, $|s-\widehat c(\widetilde y)|\lesssim\gap$ gives
\begin{align*}
 |(\partial_t+\widehat c(\widetilde y)\partial_x)\widetilde y|
 &\lesssim \frac{m_b(t)}t+\left(\frac{\gap}W+\frac1t\right)\frac{m_b(t)W}{R_t}
 +\frac{\acurv m_b(t)^2 W}{R_t^2}\lesssim\frac{m_b(t)}t,\\
 |(\partial_t-c_+\partial_x)\widetilde{\widehat H}_1|
 +|\partial_t\widetilde{\widehat H}_2|
 &\lesssim\delta_S\gap m_b(t)/t .
\end{align*}
By \eqref{eq:taper-lengths}, their $L^1_tL^2_x$ norm is bounded by
\begin{align*}
 C\sum_{n\ge0}m_b(2^nT)\sqrt{W(2^nT)}
 &\lesssim\frac{N_0\delta_S}{\sqrt\gap}\sqrt{\log(2+\gap^2T)}\to0 .
\end{align*}
Since $P_t=-c^2V_t+P_S S_t$, it suffices to estimate
$P_t+c^2U_x$, $U_t+P_x$ and $S_t$.
The cancellations follow from the identities in \eqref{eq:left-coordinates}, which give
\begin{align*}
 (P_y,U_y)(y,0)&=(\widehat c(y)/c_+,1/c_+),\\
 (P_{\widehat H_1},U_{\widehat H_1})(0,0)&=(1,-1/c_+),\\
 (P_{\widehat H_2},U_{\widehat H_2})(0,0)&=(0,0).
\end{align*}
The remaining terms are bounded by
\begin{align*}
 C|\widetilde{\widehat H}|\,|Z_x|+C m_b(t)|\partial_x\widetilde{\widehat H}|
 &\lesssim\delta_S\gap m_b(t)|Z_x|+\delta_S\gap m_b(t)^2/t .
\end{align*}
By \eqref{eq:return-left-gradient}, their $L^1_tL^2_x$ norm on $[t,2t]$ is
$O(\delta_S(1+\sqrt\gap)\widehat d(R_t)^2)$.
Summing by \eqref{eq:return-history} gives $O(\delta_S N_0^2)$.
The uniform spatial $L^2$ bounds also give convergence in $L^2_{t,x}$.

For paths on a finite interval starting at $T$, we extend $f$ by zero thereafter.
For $X=z-z_0$, \eqref{eq:return-path} and the Cauchy--Schwarz inequality give
\begin{align}\label{eq:return-shift}
 |X(t)|&\le\sqrt{Mt/{\delta_S}},\qquad
 |X(t)|/(\gap t)\lesssim_M {\delta_S}^{3/2}/\sqrt\gap\to0.
\end{align}
Thus $x-X\ge a_0t/2$ for $x\ge a_0t$.
Translation adds $-fZ_x$ to the time derivative.
By \eqref{eq:return-path} and \eqref{eq:return-left-gradient}, we have
\begin{align*}
 \|f Z_x\|_{L^1_t L^2_x}&\lesssim_M N_0\sqrt{\delta_S/\gap}\to0,\\
 \|f Z_x\|_{L^2_{t,x}}&\lesssim_M N_0\delta_S^{5/2}\to0 .
\end{align*}
At $T$, $X=0$. Replacing $(\widetilde y,\widetilde{\widehat H})$ by $(y,0)$ changes the profile by at most
\begin{align*}
 C m_b(T)\sqrt{W(T)}+C\delta_S\gap m_b(T)\sqrt T
 &\lesssim m_b(T)\sqrt{W(T)}+\sqrt\gap N_0\to0
\end{align*}
in $L^2_x$. By \eqref{eq:left-coordinates} and \eqref{eq:return-root},
the resulting state has velocity $u^*+f_+(r)/c_+$ with $r$ given by \eqref{eq:return-initial}.

On $a_0\le x/t\le a'<\sigma$, the cut-off in \eqref{eq:return-left} equals one
and $\omega\sim t$. Thus \eqref{eq:return-root} and \eqref{eq:signals} give
\begin{align}\label{eq:return-band-in}
 |y(t,x-X)-y_+^a|&\lesssim\acurv m(t)^2+m(t)|X|/t .
\end{align}
For $4\delta_3t\le w\le t$, integration of \eqref{eq:return-traces} from $T$ gives
\begin{align*}
 |z_0(w)-\sigma w|&\lesssim\eta_0\gap T+\acurv N_0\sigma_0^{-1/4}t^{3/4}.
\end{align*}
At $w=u_s,u_r$ evaluated at $x-X$, \eqref{eq:return-root} gives
\begin{align*}
 |r(w,z_0(w))-\sigma_0w|
 &\lesssim\acurv t m_b(t)+|z_0(w)-\sigma w| .
\end{align*}
Replacing $z_0(w)$ by $\sigma w$ and $x-X$ by $x$ gives the two arguments
in \eqref{eq:signals} after multiplication by $\sigma_0$.
All these arguments are comparable to $R_t$. The mean value theorem,
the smoothing estimate and \eqref{eq:return-traces} yield
\begin{align}\label{eq:return-band-out}
 \begin{aligned}
 |\widehat H_a(t,x-X)-(r_+,s_+)|
 &\lesssim \gap m_b(t)^2+{\delta_S}\gap m_b(t)/t\\
 &\quad+\frac{{\delta_S}\gap m_b(t)}{R_t}
 (\eta_0\gap T+\acurv N_0\sigma_0^{-1/4}t^{3/4}+\sigma_0|X|).
 \end{aligned}
\end{align}
Taylor's formula in \eqref{eq:left-coordinates} adds
$O(m(t)^2+\delta_S^2\gap^2m_b(t)^2)$ to the pressure error.
On each $[t,2t]$ with $t=2^jT$, \eqref{eq:return-shift} bounds $\sqrt t$ times
the supremum of the errors in \eqref{eq:return-band-in} and \eqref{eq:return-band-out},
including this remainder, by a constant times
\begin{align*}
 &\widehat d(t)^2+\frac{m(t)}{\sqrt{\delta_S}}+
 \sqrt\gap\big(\widehat d(R_t)^2+N_0\widehat d(R_t)+\eta_0N_0(T/t)^{3/4}\big)\\
 &\qquad+\sqrt{\delta_S}\gap m_b(t)+\delta_S\gap m_b(t)/\sqrt t .
\end{align*}
By \eqref{eq:return-history} and $T^{-1/4}/\sqrt{\delta_S}\lesssim
\gap^{1/4}\sqrt{\delta_S}$, the sum of the squares over $j\ge0$ tends to zero.
This proves both norm estimates relative to $Q_+^a$.

On the right we take the constant state $\rightstate$ if
$\sigma-c(v_+,\theta_+)\ge\epsilon_0\gap$.
Otherwise $\lambda\le1/3$, $\gap\sim\delta_S^2$ and $\acurv\sim\delta_S$.
We set
\begin{align*}
 \varrho&=\gap t,\qquad \varrho_T=\gap T,
 \qquad \epsilon_{\delta_S}=C N_0/{\delta_S}\to0.
\end{align*}
For sufficiently large $C$, \eqref{eq:return-traces} gives, for almost every $t>0$,
\begin{align}\label{eq:return-speed}
 |s-\sigma|+t|s'|+c(v_+,\theta_+)-C_b+t|C_b'|
 &\le\epsilon_{\delta_S}\gap\varrho^{-1/4} .
\end{align}
Again the bound for $|s-\sigma|+c(v_+,\theta_+)-C_b$ holds at every positive time.
For $C_b(t)\le b_1\le c(v_+,\theta_+)$, we denote the right state at
$\beta=\widehat b^{-1}(b_1)$ by $\widehat Z(b_1)$.
Since $-\widehat b'\sim\delta_S$ and $\widehat b''=O(1)$, the inverse function theorem gives
\begin{align*}
 |\widehat Z'|&\lesssim\delta_S^{-1},\qquad
 |\widehat Z''|\lesssim\delta_S^{-3},\qquad P_{vv}\le-c_0\delta_S .
\end{align*}

With $\xi=x-z_0(t)$, we define
\begin{align}\label{eq:return-envelope}
 \bar c(t,x)&=\begin{cases}
 \displaystyle\min\left(c(v_+,\theta_+),\inf_{0\le w<t}
 \frac{x-z_0(w)}{t-w}\right),&\xi>0,\\
 C_b(t),&\xi\le0 .
 \end{cases}
\end{align}
Each quotient equals $\xi/(t-w)$ plus the mean of $s$ over $[w,t]$.
Thus $\bar c$ is nondecreasing in $x$ with right trace $C_b$ by \eqref{eq:return-means}.
For $\xi>0$, minimizing times stay locally away from $t$, so $\bar c$ is locally Lipschitz.
Where $\bar c<c(v_+,\theta_+)$ and $\bar c$ is differentiable, any minimizer $w$ gives
\begin{align*}
 \bar c_x&=(t-w)^{-1},\qquad \bar c_t=-\bar c/(t-w),\\
 \xi&\le\int_w^t(c(v_+,\theta_+)-s(\tau_1))\,d\tau_1
 \lesssim\epsilon_{\delta_S}\varrho^{3/4}
\end{align*}
by \eqref{eq:return-speed}. For $w\le t/2$, $\bar c_x\le2/t$.
For $w>t/2$, since $z_0'=s$ is continuous, stationarity in $w$ gives
$\bar c=s(w)$. By absolute continuity of $s$ and \eqref{eq:return-speed},
\begin{align*}
 \xi&=\int_w^t(s(w)-s(\tau_1))\,d\tau_1
 \le\int_w^t(t-\tau_1)|s'(\tau_1)|\,d\tau_1\\
 &\lesssim\epsilon_{\delta_S}\gap\varrho^{-1/4}(t-w)^2/t .
\end{align*}
Combining the two cases, we obtain almost everywhere
\begin{align}\label{eq:return-slope}
 0&\le\bar c_x\lesssim 1/t+\gap\sqrt{\epsilon_{\delta_S}\varrho^{-5/4}/\xi}
 \qquad(\xi>0).
\end{align}
At the upper bound both derivatives vanish almost everywhere.
The singularity in \eqref{eq:return-slope} is integrable.
Since the traces agree at $\xi=0$, integration by parts gives on $\RR$
\begin{align}\label{eq:return-burgers}
 \bar c_t+(\bar c^2/2)_x&=C_b'\chi_{\{\xi<0\}} .
\end{align}

We take $\ell=\varrho_T^{3/4}(t/T)^{p_0}$ and a nonnegative
$\psi_1\in C_c^\infty(1,2)$ of integral one.
For $\xi\ge0$ we define
\begin{align*}
 \widetilde c(t,x)&=\int\psi_1(a)\bar c(t,x-\ell a)\,da,\qquad
 Z(t,x)=\widehat Z(\widetilde c(t,x)).
\end{align*}
By \eqref{eq:return-burgers}, $Z$ is locally Lipschitz.
It equals $Z_R$ for $0\le\xi\le\ell$ and $\rightstate$ for
$\xi>C\varrho^{3/4}$ since $\ell\le\varrho^{3/4}$.
By \eqref{eq:taper-lengths} and $\varrho_T\sim\delta_S^{-4}$, we have
\begin{align*}
 \ell\scaleg/L_+&\gtrsim\delta_S^{-1+2p_0}\to\infty .
\end{align*}
The state stays within $O(\beta)$ of $\rightstate$.
Since $\partial_v c|_{S_R}\sim\delta_S$, monotonicity gives $J=V_x\ge0$.
The isentrope gives $S=S_R$ and $U_x=-cJ$.
Using \eqref{eq:return-traces} and \eqref{eq:return-speed}, we obtain
\begin{align*}
 \|J\|_{L^1}&=\beta\lesssim m_b(t)\lesssim\epsilon_{\delta_S}\delta_S\varrho^{-1/4},\\
 \|J\|_{L^\infty}&\lesssim\epsilon_{\delta_S}\delta_S\varrho^{-1/4}/\ell .
\end{align*}
In particular, $\sup_t\|J\|_{L^1}=\epsilon_1\delta_S^2$.
By \eqref{eq:return-history} and $1/2+2p_0>1$, we have
\begin{align*}
 \int_T^\infty\|J\|_{L^1}^4\,dt
 &\lesssim\gap^{-1}\sum_{n\ge0}\widehat d(2^nR_T)^4
 \lesssim N_0^4/\gap=O(\delta_S^4/\gap),\\
 \int_T^\infty\|J\|_{L^\infty}^2\,dt
 &\lesssim\epsilon_{\delta_S}^2\delta_S^2/(\gap\varrho_T)=O(\delta_S^4).
\end{align*}
At $T$, the support bound gives
$\|Z-\rightstate\|_{L^2(x>z_T)}\lesssim\epsilon_{\delta_S}\delta_S\varrho_T^{1/8}\to0$.

To estimate the space-time integral of $J^2$, we set
\begin{align*}
 B_R&=\frac{\bar c(t,x)-\bar c(t,x-2\ell)}{\ell} .
\end{align*}
Monotonicity and differentiation of the kernel give
\begin{align*}
 0\le\widetilde c_x&\lesssim B_R,\qquad |\widetilde c_{xx}|\lesssim B_R/\ell,\\
 \int B_R\,dx&\le2(c(v_+,\theta_+)-C_b).
\end{align*}
Integrating \eqref{eq:return-slope} over $[x-2\ell,x]$, we obtain
\begin{align}\label{eq:return-oscillation}
 \begin{aligned}
 B_R&\lesssim\gap\left(\varrho^{-1}+
 \sqrt{\frac{\epsilon_{\delta_S}\varrho^{-5/4}}{\ell+\xi}}\right),\\
 \|B_R\|_{L^\infty}&\lesssim\gap\varrho^{-5/8}/\sqrt\ell .
 \end{aligned}
\end{align}
Indeed, the integral of $\xi^{-1/2}$ is $O(\sqrt\ell)$ for $\xi\le4\ell$,
and $\xi-2\ell\ge\xi/2$ otherwise.
Multiplying \eqref{eq:return-oscillation} by $B_R$ and using its mass and support, we have
\begin{align*}
 \|B_R\|_{L^2}^2&\lesssim\epsilon_{\delta_S}\gap^2\varrho^{-5/4}
 +\gap\sqrt{\epsilon_{\delta_S}\varrho^{-5/4}\log(1+C\varrho^{3/4}/\ell)}\,\|B_R\|_{L^2}.
\end{align*}
Young's inequality yields
\begin{align}\label{eq:return-square}
 \|B_R\|_{L^2}^2&\lesssim\epsilon_{\delta_S}\gap^2\varrho^{-5/4}(1+\log(t/T)).
\end{align}
Since $B_R\lesssim\delta_S^2$, the chain rule gives
$J+|Z_{xx}|\lesssim B_R/\delta_S+B_R^2/\delta_S^3\lesssim B_R/\delta_S$.
Integrating \eqref{eq:return-square}, we obtain
\begin{align*}
 \int_0^\infty\!\int_{z_0(t)}^\infty (J^2+|Z_{xx}|^2)\,dx\,d\tau'&\lesssim
 \epsilon_{\delta_S}\gap\varrho_T^{-1/4}/{\delta_S}^2=\epsilon_1\,{\delta_S}.
\end{align*}
Translation preserves these spatial bounds with $\xi=x-z(t)$.
For fixed $x$, all times with $J\ne0$ are comparable since $z\sim t$ and
$0\le x-z\lesssim\varrho^{3/4}=\epsilon_1 t$.
Taking $\varrho$ at any such time, we change variables from $t$ to $x-z(t)$.
By \eqref{eq:return-path} and \eqref{eq:return-oscillation}, we have
\begin{align*}
 \int_{z(t)<x}J\,dt
 &\lesssim\frac{\gap}{\delta_S}\int_0^{C\varrho^{3/4}}
 \left(\varrho^{-1}+\varrho^{-5/8}\xi^{-1/2}\right)d\xi
 \lesssim\frac{\gap}{\delta_S}\varrho^{-1/4}\lesssim\delta_S .
\end{align*}

Before translation, differentiation under the integral and \eqref{eq:return-burgers} give
\begin{align*}
 (\partial_t+\widetilde c\partial_x)\widetilde c
 &=C_b'\int_{\ell a>\xi}\psi_1(a)\,da\\
 &\quad+\int\psi_1(a)\big(\widetilde c(t,x)-\bar c(t,x-\ell a)-a\ell'\big)
 \bar c_x(t,x-\ell a)\,da .
\end{align*}
Since $|\widetilde c(t,x)-\bar c(t,x-\ell a)|\le\ell B_R$ on the support of $\psi_1$,
\eqref{eq:return-speed} and $\ell'=p_0\ell/t$ yield
\begin{align}\label{eq:return-transport}
 |(\partial_t+\widetilde c\partial_x)\widehat Z(\widetilde c)|
 &\lesssim \frac{{\delta_S}\varrho^{-1/4}}{t}\chi_{\{\xi\le2\ell\}}
 +\frac{\ell B_R}{{\delta_S}t}+\frac{\ell B_R^2}{{\delta_S}} .
\end{align}
As $dU/dV=-c$, $dP/dV=-c^2$ and $S=S_R$, this bounds all three Euler residuals.
By $B_R\le(c(v_+,\theta_+)-C_b)/\ell$ and the mass bound,
the first two terms in \eqref{eq:return-transport} have combined $L^2_x$ norm
$O(\delta_S\sqrt\ell\,\varrho^{-1/4}/t)$.
For the last term, \eqref{eq:return-oscillation} and \eqref{eq:return-square} give
\begin{align*}
 \frac{\ell}{\delta_S}\|B_R^2\|_{L^2}
 &\lesssim\frac{\gap^2}{\delta_S}\sqrt\ell\,\varrho^{-5/4}\sqrt{1+\log(t/T)} .
\end{align*}
The time integral of these bounds is at most
\begin{align*}
 C({\delta_S}+\gap/{\delta_S})\varrho_T^{1/8}
 \int_1^\infty y^{p_0/2-5/4}(1+\log y)\,d y\to0
\end{align*}
since $p_0<1/2$. Uniform spatial $L^2$ bounds give convergence in $L^2_{t,x}$.
For the $L^1_tL^\infty_x$ norm, \eqref{eq:return-transport} gives the bound
\begin{align*}
 \int_T^\infty\left(\frac{\delta_S\varrho^{-1/4}}t+
 \frac{\gap^2\varrho^{-5/4}}{\delta_S}\right)dt
 &\le C(\delta_S+\gap/\delta_S)\varrho_T^{-1/4}=\epsilon_1\,\delta_S .
\end{align*}
For the translation terms, \eqref{eq:return-path} and $f\in L^\infty$ yield
\begin{align*}
 \||f|J\|_{L^1_tL^2_x}
 &\le (M/\delta_S)^{1/2}\|J\|_{L^2_{t,x}}\to0,\\
 \||f|J\|_{L^2_{t,x}}&\le \|f\|_{L^\infty}\|J\|_{L^2_{t,x}}\to0,\\
 \||f|J\|_{L^1_tL^\infty_x}&\le (M/\delta_S)^{1/2}
 \|J\|_{L^2_tL^\infty_x}=O_M({\delta_S}^{3/2}) .
\end{align*}

By \eqref{eq:return-traces}, $(Z_L,j)$ satisfies \eqref{eq:taper-parameters}
since $\gap\sim\scaleg$ and $N_0/\acurv\to0$.
The two profiles are constant up to distances $4L_\pm/\scaleg$ from $z$.
Thus \eqref{eq:truncated-profile} joins them continuously at $x-z=\pm2L_\pm/\scaleg$.

We now fix the wave and take $t\to\infty$. By \eqref{eq:return-history},
\eqref{eq:return-traces} and the strict inequality in \eqref{eq:rh}, we have
\begin{align*}
 \inf_{0\le w<t}\frac1{t-w}\int_w^t s(l)\,dl
 &\ge\sigma-C\acurv m_b(t)>c(v_+,\theta_+)
\end{align*}
for large $t$. Hence \eqref{eq:return-means} and \eqref{eq:return-envelope}
give the constant right state $\rightstate$.

On $a_+t\le x<z$, all arguments in \eqref{eq:signals} are comparable to $t$,
since $z_0=\sigma t+O(t^{3/4})$, $X=O(\sqrt t)$ and $c_+>\sigma$.
By \eqref{eq:contact-history}, uniformly for $w\sim t$, we have
\begin{align*}
 |f_+(w)|+t|f_+'(w)|&=o(t^{-1/4}).
\end{align*}
The changes of argument in \eqref{eq:return-band-in} and \eqref{eq:return-band-out}
are $O(t^{3/4})$, so the resulting errors are $o(t^{-1/2})$.
Taylor's formula for the neutral state at $\secondmiddle$ gives the same remainder
after subtracting $\mathcal R$. On $0<z-x<2W$ the constant extension contributes
$O(m_b(t)\sqrt{W(t)})=o(1)$ in $L^2_x$ since $W(t)=O(\log t)$.
Thus the left neutral profile minus its limiting state and $\chi(z-x)\mathcal R$
tends to zero in $L^2_x$. By \eqref{eq:return-left-gradient} and \eqref{eq:contact-history},
its derivative also tends to zero in $L^2_x$, including the term supported on $0<z-x<1$.

On each half-line in $\xi=x-z$, we subtract the corresponding end state from the
truncated profile. Lemma~\ref{lem:taper} gives local $C^1$ convergence of these
differences to those of $Q_{\delta_S}$. For either profile $Q$, Lemma~\ref{thm:profile}
and \eqref{eq:taper-error} give
\begin{align*}
 |(V,U,\Theta,\Phi)'|+|E|+|E'|&\lesssim (1+|\xi|)^{-2},\\
 |Q-Q(\pm\infty)|&\lesssim(1+|\xi|)^{-1}\qquad(\pm\xi\ge0).
\end{align*}
Dominated convergence gives $H^1$ convergence on each half-line.
Adding back the neutral profiles cancels the jumps at $z$ and proves \eqref{eq:asymright}.
\end{proof}

We set $T=\switch$, choose $z_T$ as in Lemma~\ref{thm:return} and fix $k_p>0$.
For $Q_+=(V,U,\Theta,\Phi,F_Q)$, we set $K=V_x$ on $-2L_-/\scaleg\le x-z\le2L_+/\scaleg$
and $J=V_x$ on $x-z>2L_+/\scaleg$, extending each by zero.
With $(d,w,l,\psi,r)=\state-Q_+$ and $c=c(Q_+)$, we set
\begin{align*}
 \mathbf{X}&=(d+w/c,-V^2(e^{q\phi/\tau}-e^{q\Phi/\tau})+w/c,l-p(Q_+)w/(C_v c),r).
\end{align*}
With the initial condition $z(T)=z_T$, we use the evolution law
\begin{align}\label{eq:phase-rule}
 z'=s+f,\qquad
 f=\max\left\{-\tfrac{\sigma}{2},\min\left\{\tfrac{\sigma}{2},\frac{k_p}{j}\int K w\,dx\right\}\right\}.
\end{align}
The right contribution to \eqref{eq:regional-total} is
\begin{align}\label{eq:phase-rate}
 R_+&={\delta_S}f^2+\int K(\acurv|\state-Q_+|^2+|\mathbf{X}|^2)+\int J({\delta_S}w^2+|\mathbf{X}|^2/{\delta_S}).
\end{align}

We next study the scalar equation on the time scale $\delta_S^{-4}$.
For $d,\lambda_0$ in a fixed compact subinterval of $(0,\infty)$ and $0\le a\le1$,
we use $B_a(r)=r(1-r)(1-ar)$ from Lemma~\ref{thm:profile}
and denote by $R_c$ the increasing solution of
\begin{align}\label{eq:cubic-profile}
 dR_c'&=\lambda_0 B_a(R_c),\qquad R_c(0)=1/2 .
\end{align}

\begin{lemma}\label{thm:cubic}
We consider a weak solution $r$ of
\begin{align}\label{eq:scalar-limit}
 r_s&=(d r_y-\lambda_0 B_a(r))_y,\qquad y\in\RR ,
\end{align}
with time traces tested against $C_c^\infty(\RR)$.
On every compact time interval in its domain, we assume
\begin{align*}
 r-\chi_{\{y>0\}}&\in L^\infty_sL^2_y,\qquad r_y\in L^2_{s,y}.
\end{align*}
If $\|r(0)-\chi_{\{y>0\}}\|_{L^2}^2\le M$, then for every $s>0$ in its interval of existence we have
\begin{align}\label{eq:projection-range}
 -\epsilon_s&\le r(s)\le1+\epsilon_s,\qquad
 \epsilon_s=C\sqrt M\,s^{-1/4},
\end{align}
where $C$ is uniform in $d,\lambda_0,a$. For $s\ge2$, the same initial bound implies
\begin{align}\label{eq:cubic-distance}
 \inf_{z\in\RR}\|r(s)-R_c(\cdot-z)\|_{L^\infty}&\lesssim_M[\log(2+s)]^{-1/4}.
\end{align}
If $r$ is defined for all $s\le0$ and
\begin{align*}
 \sup_{s\le0}\inf_{z\in\RR}\|r(s)-\chi_{\{y>z\}}\|_{L^2}&<\infty ,
\end{align*}
then $r(s,y)=R_c(y-z)$ for a single $z\in\RR$.
\end{lemma}

\begin{proof}
Separating variables in \eqref{eq:cubic-profile}, we obtain
\begin{align*}
 y&=\frac d{\lambda_0}\int_{1/2}^{R_c(y)}\frac{dr}{B_a(r)} .
\end{align*}
The integral diverges at both endpoints. Since $B_a(r)\ge r(1-r)^2$ on $[0,1]$,
the unique profile satisfies
\begin{align*}
 R_c(y)&\lesssim e^{c_1y}\quad(y\le0),\\
 1-R_c(y)&\lesssim(1+y)^{-1}\quad(y\ge0),\\
 \|R_c-\chi_{\{y>0\}}\|_{L^2}&\lesssim1,\qquad
 \|R_c'\|_{L^2}^2=\frac{\lambda_0}{d}\int_0^1 B_a(r)\,dr\lesssim1 .
\end{align*}

For $w\in H^1(\RR)$, integration of $(w^2)_y$ gives
\begin{align}\label{eq:projection-interpolation}
 \|w\|_{L^\infty}^2&\le2\|w\|_{L^2}\|w_y\|_{L^2},\qquad
 \|w\|_{L^6}^6\le4\|w\|_{L^2}^4\|w_y\|_{L^2}^2 .
\end{align}
Fixing $s>0$, we apply \eqref{eq:projection-interpolation} to $r-\chi$
on $[0,s]$, where $\chi$ is the smooth step in Section~\ref{sec:prelim}.
Using the compact support of $B_a(\chi)$ and \eqref{eq:scalar-limit}, we obtain
\begin{align*}
 \int_0^s\|r-\chi\|_{L^6}^6\,dt
 &\le4\|r-\chi\|_{L^\infty_t L^2_y}^4\int_0^s\|(r-\chi)_y\|_{L^2}^2\,dt,\\
 |B_a(r)-B_a(\chi)|&\lesssim |r-\chi|+|r-\chi|^3,\\
 B_a(r)&\in L^2_{t,y},\qquad r_t\in L^2_t H^{-1}_y .
\end{align*}
Thus $r-\chi\in C([0,s];L^2)$ with the given traces.
Indeed, after even reflection at the endpoints and mollification in time,
differences $\mathcal D$ of the mollifications satisfy
\begin{align*}
 \sup_{[0,s]}\|\mathcal D\|_{L^2}^2
 &\le s^{-1}\|\mathcal D\|_{L^2_{t,y}}^2+
 2\|\mathcal D\|_{L^2_t H^1_y}\|\partial_t\mathcal D\|_{L^2_t H^{-1}_y}.
\end{align*}

We take $g_\ell(z)=(z-\ell)_+$ for $\ell\ge1$ and
$g_\ell(z)=\min\{z-\ell,0\}$ for $\ell\le0$.
After adding back $\chi$ and applying $g_\ell$, we obtain convergence in $L^2_tH^1_y$.
Indeed, the level indicators converge almost everywhere along a subsequence off
$\{r=\ell\}$, and $r_y=0$ almost everywhere on this level set.
As $(g_\ell^2/2)'=g_\ell$, testing \eqref{eq:scalar-limit} gives
\begin{align*}
 \frac12\frac d{dt}\|g_\ell(r)\|_{L^2}^2+d\|\partial_y g_\ell(r)\|_{L^2}^2
 &=\lambda_0\int_\RR\partial_y\left(\int_\ell^r B_a(z)g_\ell'(z)\,dz\right)dy=0 .
\end{align*}
The primitive vanishes on $[0,1]$ and $r-\chi\in H^1(\RR)$ for almost every $t$.
Thus for $0\le s_1<s_2\le s$ we obtain
\begin{align}\label{eq:production-truncation}
 \|g_\ell(r(s_2))\|_{L^2}^2+
 2d\int_{s_1}^{s_2}\|\partial_y g_\ell(r)\|_{L^2}^2\,dt
 &=\|g_\ell(r(s_1))\|_{L^2}^2 .
\end{align}
Applying \eqref{eq:production-truncation} at levels $0$ and $1$, we find
$s_1\in(0,s)$ such that
\begin{align*}
 \sum_{\ell=0}^1\|g_\ell(r(s_1))\|_{L^2}^2&\le M,\qquad
 \sum_{\ell=0}^1\|\partial_y g_\ell(r(s_1))\|_{L^2}^2\le M/(ds).
\end{align*}
By \eqref{eq:projection-interpolation}, $\|g_\ell(r(s_1))\|_{L^\infty}
\le C\sqrt M\,s^{-1/4}$ for $\ell=0,1$.
Applying \eqref{eq:production-truncation} at levels $-\epsilon_s$ and
$1+\epsilon_s$ on $[s_1,s]$ proves \eqref{eq:projection-range}.

For $\nu>0$, we set $G_\nu(y)=(4\pi d\nu)^{-1/2}e^{-y^2/(4d\nu)}$.
On any interval $[s_1,s_2]$ where $r$ is bounded, testing \eqref{eq:scalar-limit}
against the backward heat flow of compactly supported smooth data gives
\begin{align}\label{eq:projection-heat}
 r(s_2)&=G_{s_2-s_1}*r(s_1)
 -\lambda_0\int_{s_1}^{s_2}(G_{s_2-t})_y*B_a(r(t))\,dt .
\end{align}
Gaussian decay justifies removal of the spatial cut-off.
For $|b_1|\le1$, the kernel satisfies
\begin{align*}
 \int_0^1\|(G_\nu)_y(\cdot+b_1)-(G_\nu)_y\|_{L^1}\,d\nu
 &\lesssim\int_0^1\min\{\nu^{-1/2},|b_1|/\nu\}\,d\nu\lesssim |b_1|^{1/2},\\
 \int_\RR |y|^{1/2}|(G_\nu)_{yy}|\,dy&\lesssim\nu^{-3/4}.
\end{align*}
The first bound gives spatial $C^{1/2}$ regularity of $r$ and $B_a(r)$ away from
the initial time. Since $\int_\RR(G_\nu)_{yy}\,dy=0$, the second bound gives
$\|(G_\nu)_{yy}*B_a(r)\|_{L^\infty}\lesssim\nu^{-3/4}$ on interior time intervals.
This justifies differentiation in \eqref{eq:projection-heat}.
Repeating these estimates for spatial derivatives and using \eqref{eq:scalar-limit}
gives smoothness for positive times. For $s\ge2$ the bounds are uniform in terms of $M$
by \eqref{eq:projection-range} on $[s-1,s]$.
Uniform continuity in $y$ and $r-\chi\in L^2$ give the limits $0$ and $1$ at
$-\infty$ and $+\infty$, respectively.

The flux $W=d r_y-\lambda_0 B_a(r)$ satisfies $r_s=W_y$ and
\begin{align}\label{eq:cubic-w}
W_s&=dW_{yy}-\lambda_0 B_a'(r)W_y .
\end{align}
We set $m(s)=\|W(s)\|_{L^\infty}$.
On $0<s_1\le s\le s_2$, the function $m(s_1)+\eta e^{Cs}(1+y^2)$
is a supersolution for $\pm W$ if $\eta>0$ and $C$ is large, since
\begin{align*}
 C(1+y^2)-2d+2\lambda_0 yB_a'(r)&>0 .
\end{align*}
The maximum principle for \eqref{eq:cubic-w} and the limit $\eta\to0^+$
give $m(s_2)\le m(s_1)$.

For $0<\omega\le1$, we construct a solution $r_\omega$ of \eqref{eq:scalar-limit} with
\begin{align*}
 r_\omega(0)&=R_c+\max\{-\omega,\min\{\omega,r(0)-R_c\}\}.
\end{align*}
We first extend the flux $\lambda_0 B_a$ smoothly from $[-1,2]$ with bounded derivative.
Subtracting the formula for $R_c$ in \eqref{eq:projection-heat} gives a contraction for
$r_\omega-R_c$ in $L^\infty_t(L^2\cap L^\infty)$ on short intervals,
since $\int_0^\ell\|(G_\nu)_y\|_{L^1}\,d\nu\lesssim\sqrt\ell$.
Iteration gives the initial trace in $L^2$ relative to $R_c$ and
$\sup_{0\le t\le1}\|r_\omega(t)-R_c\|_{L^\infty}\lesssim\omega$.
Testing the spatially mollified difference equation by the mollified difference gives
\begin{align*}
 &\|(r_\omega-R_c)(s)\|_{L^2}^2+d\int_0^s\|(r_\omega-R_c)_y\|_{L^2}^2\,dt\\
 &\qquad\le\|(r_\omega-R_c)(0)\|_{L^2}^2
 +C\int_0^s\|r_\omega-R_c\|_{L^2}^2\,dt
\end{align*}
by weak lower semicontinuity.
Thus \eqref{eq:production-truncation} applies to the extended flux at
$-\omega$ and $1+\omega$, giving $-\omega\le r_\omega\le1+\omega$.
In particular, $r_\omega$ solves the original equation.

The kernel estimates following \eqref{eq:projection-heat} give
$\|r_\omega-R_c\|_{C^{1/2}}\lesssim\omega$ in space for $1/2\le s\le1$.
The same bound holds for the flux difference since
\begin{align*}
 B_a(r_\omega)-B_a(R_c)&=(r_\omega-R_c)
 \int_0^1 B_a'(R_c+\alpha(r_\omega-R_c))\,d\alpha .
\end{align*}
Differentiation in \eqref{eq:projection-heat} from time $1/2$ gives
$\|(r_\omega-R_c)_y(1)\|_{L^\infty}\lesssim\omega$.
By \eqref{eq:cubic-profile} and the maximum principle for \eqref{eq:cubic-w}, we have
\begin{align}\label{eq:cubic-aux-flux}
 \|d(r_\omega)_y-\lambda_0 B_a(r_\omega)\|_{L^\infty}&\lesssim\omega,\qquad s\ge1 .
\end{align}

For $\eta_\nu(z)=\sqrt{z^2+\nu^2}-\nu$, $\nu>0$, we test the difference equation
with $\eta_\nu'(r-r_\omega)$ times a smooth cut-off equal to one on $[-J,J]$,
supported in $[-2J,2J]$ and with derivative bounded by $C/J$.
Time mollification justifies this test as in \eqref{eq:production-truncation}.
After absorbing half the diffusion term, we bound the interior error by
\begin{align*}
 C\eta_\nu''(r-r_\omega)|B_a(r)-B_a(r_\omega)|^2
 &\lesssim |r-r_\omega|(1+|r|^4+|r_\omega|^4).
\end{align*}
The left side tends to zero pointwise, and the right side is locally integrable
up to time zero by \eqref{eq:projection-interpolation}.
The cut-off error is at most
\begin{align*}
 CJ^{-1/2}\int_0^s\big(\|(r-r_\omega)_y\|_{L^2}
 +\|B_a(r)-B_a(r_\omega)\|_{L^2}\big)\,dt .
\end{align*}
Passing first to $\nu\to0^+$ and then to $J\to\infty$, we obtain
\begin{align}\label{eq:cubic-contraction}
 \|r(s)-r_\omega(s)\|_{L^1}
 &\le\|r(0)-r_\omega(0)\|_{L^1}
 \le\omega^{-1}\|r(0)-R_c\|_{L^2}^2\lesssim(1+M)/\omega .
\end{align}

On any interval $I_0$ of length $L\ge1$, \eqref{eq:cubic-aux-flux} and
$B_a(r_\omega)\ge-C\omega$ give, for $s\ge1$,
\begin{align*}
 \int_{I_0}|\lambda_0 B_a(r_\omega)|\,dy
 &\le d\int_{I_0}(r_\omega)_y\,dy+C\omega L\lesssim1+\omega L .
\end{align*}
For $s\ge2$, combining \eqref{eq:projection-range} and \eqref{eq:cubic-contraction}
with $\omega=L^{-1/2}$ yields
\begin{align}\label{eq:projection-mean}
 \left|\int_{I_0}W\,dy\right|
 &\le2d\|r\|_{L^\infty}+\int_{I_0}|\lambda_0 B_a(r)|\,dy
 \lesssim_M 1+\omega L+\omega^{-1}\lesssim_M\sqrt L .
\end{align}

For $s\ge2$ and $0<\nu\le1$, we set $j(\nu)=\|W_y(s+\nu)\|_{L^\infty}$
whenever $s+\nu$ lies in the interval of existence.
The heat kernel representation of \eqref{eq:cubic-w} gives
\begin{align*}
 j(\nu)&\le C\nu^{-1/2}m(s)+C\int_0^\nu(\nu-\xi)^{-1/2}j(\xi)\,d\xi .
\end{align*}
Multiplying by $\sqrt\nu$ and using $\int_0^\nu(\xi(\nu-\xi))^{-1/2}\,d\xi=\pi$, we obtain
\begin{align*}
 (1-C\pi\sqrt\ell)\sup_{0<\nu\le\ell}\sqrt\nu\,j(\nu)&\le Cm(s).
\end{align*}
We fix $0<\ell\le1$ with $C\pi\sqrt\ell\le1/2$.
Applying this estimate on $[s+1-\ell,s+1]$ and using monotonicity, we deduce that
\begin{align}\label{eq:cubic-gradient}
 \|W_y(s+1)\|_{L^\infty}&\le C_1 m(s).
\end{align}
For $0<\zeta\le1$, we choose $L=K_1/\zeta^2$ with $K_1$ large enough
that \eqref{eq:projection-mean} gives $L^{-1}|\int_{I_0}W\,dy|\le\zeta/4$.
We assume that $m(s)\ge\zeta$ and that the solution exists through $s+1+L$.
Monotonicity keeps $m(s)\pm W$ nonnegative for both signs.
For each sign and each $y_0$, the mean bound at time $s+1$ gives a point
$y_1\in[y_0,y_0+L]$ where $m(s)\pm W(s+1,y_1)\ge3m(s)/4$.
By \eqref{eq:cubic-gradient}, this difference is at least $m(s)/2$
for $|y-y_1|\le b_0=(4+4C_1)^{-1}$.

We take $\psi(y)=\exp(1-(1-y^2/b_0^2)^{-1})$ for $|y|<b_0$ and zero elsewhere.
At time $s+1+\nu$, $0\le\nu\le L$, we compare $m(s)\pm W$ with
\begin{align*}
 \tfrac12 m(s)e^{-C_2\nu}\psi\big(y-y_1-(y_0-y_1)\nu/L\big).
\end{align*}
This is a subsolution of \eqref{eq:cubic-w} for large $C_2$, since
\begin{align*}
 -C_2\psi-d\psi''+\big(\lambda_0 B_a'(r)-(y_0-y_1)/L\big)\psi'&\le0 .
\end{align*}
Indeed, the drift is bounded and near either endpoint
$\psi''/\psi\sim(b_0-|y|)^{-4}$ dominates $|\psi'|/\psi\lesssim(b_0-|y|)^{-2}$.
Comparison at $y_0$ for both signs gives
\begin{align}\label{eq:cubic-step}
m(s+1+L)&\le m(s)(1-\tfrac12 e^{-C_2L}).
\end{align}
Once $m$ falls below $\zeta$, it remains below $\zeta$.
Thus iteration of \eqref{eq:cubic-step} gives, for integers $n\ge0$,
\begin{align*}
 m(2+n(1+L))&\le\max\{\zeta,m(2)\exp(-ne^{-C_2L}/2)\}
\end{align*}
whenever the indicated time lies in the interval of existence.
Since $m(2)\lesssim_M1$ and $L=K_1/\zeta^2$, at most
$1+2e^{C_2L}\log((1+m(2))/\zeta)$ steps suffice to reach $m\le\zeta$.
Hence for some $C_3$ depending only on $M$ and the parameter bounds, we have
\begin{align}\label{eq:cubic-decay}
 m(s)&\le\zeta\qquad\text{for }s\ge\exp(C_3/\zeta^2).
\end{align}

Taking $\zeta=\sqrt{C_3/\log s}$ in \eqref{eq:cubic-decay} for large $s$, we obtain $d r_y=\lambda_0 B_a(r)+W>0$
wherever $1/8\le r\le7/8$.
The end limits therefore give a unique crossing of $1/2$, which we translate to $y=0$.
We fix $J$ so large that $R_c(-J)<1/16$ and $R_c(J)>15/16$ uniformly in the parameters.
\eqref{eq:cubic-profile} and Gronwall's inequality yield
\begin{align*}
 \sup_{|y|\le J}|r(s,y)-R_c(y)|&\le C_Jm(s).
\end{align*}
Thus $r<1/8$ for $y<-J$ and $r>7/8$ for $y>J$.
On the left, $\lambda_0 B_a'\ge c_1>0$ on $[-\epsilon_s,1/8]$.
Integrating the resulting differential inequality backward from $-J$ gives
\begin{align*}
 d\partial_y|r-R_c|&\ge c_1|r-R_c|-m(s),\\
 \sup_{y\le-J}|r-R_c|&\le C_Jm(s)+m(s)/c_1 .
\end{align*}
On $[7/8,1]$ we have
\begin{align*}
 -\lambda_0 B_a'(r)&=\lambda_0\big[(2r-1)(1-ar)+ar(1-r)\big]\gtrsim1-r .
\end{align*}
For $y>J$ and $r\le1$, integration between $r$ and $R_c$ gives
$d\partial_y|r-R_c|\le m(s)-c_1|r-R_c|^2$ almost everywhere.
For $r>1$, \eqref{eq:projection-range} gives $B_a(r)\le C\epsilon_s^2$ and
\begin{align*}
 B_a(R_c)&\gtrsim(1-R_c)^2
 \ge\tfrac12|r-R_c|^2-\epsilon_s^2 .
\end{align*}
In both cases, after decreasing $c_1$ if necessary, we obtain
\begin{align*}
 d\partial_y|r-R_c|&\le m(s)+C\epsilon_s^2-c_1|r-R_c|^2\qquad(y>J).
\end{align*}
Comparison with the nonnegative equilibrium and the estimate at $J$ give
\begin{align*}
 \|r(s)-R_c\|_{L^\infty}
 &\lesssim_J m(s)+\sqrt{m(s)}+\epsilon_s\lesssim_M(\log s)^{-1/4}.
\end{align*}
This proves \eqref{eq:cubic-distance} for large $s$.
On the remaining bounded interval we use \eqref{eq:projection-range}.

For an ancient solution, we fix $s\le0$ and take $s_1<s$.
After a spatial translation at time $s_1$, the initial squared distance from the step
is bounded independently of $s_1$.
Since spatial translation preserves $m$, \eqref{eq:cubic-decay} gives
$m(s)\lesssim[\log(s-s_1)]^{-1/2}$ for large $s-s_1$.
Sending $s_1\to-\infty$ gives $W(s)=0$.
Thus $r_s=W_y=0$ and $d r_y=\lambda_0 B_a(r)$.
The end limits, uniqueness in \eqref{eq:cubic-profile} and trace continuity
give a single translate of $R_c$ on $s\le0$.
\end{proof}

We next identify the limit of the acoustic component. We use the notation
\begin{align*}
 c=c(v^*,\theta^*),\qquad B=p^*/C_v,\qquad
 \phi^*=\tfrac{\tau}{q}\log(1/v^*-\bg),\qquad T_e=\tau(1+\bg e^{-q\phi^*/\tau}) .
\end{align*}

\begin{lemma}\label{thm:projection}
As $\delta_S\to0^+$, we assume that $\secondmiddle$ converges in a compact subset
of the domain of \eqref{eq:neutral} and that, for some $\Lambda>0$ and $0\le a\le1$,
\begin{align*}
 \frac{\scaleg}{\delta_S^2}\to\Lambda,\qquad
 \frac{P_{vv}(v^*,S^*)}{2\delta_S}\to\Lambda(1+a),\qquad
 \frac{P_{vvv}(v^*,S^*)}{6}\to-\Lambda a .
\end{align*}
We consider strong solutions of \eqref{eq:nsp} for fixed $b$ with $Z$ in a fixed
compact subset of $\{v,\theta>0\}$. We assume uniform local bounds on the
transport coefficients and convergence of their values at $\secondmiddle$.

We assume that $\delta_S^4(t_f-t_i)\to A\in(0,\infty]$.
For $A<\infty$ we take $[t_i,t_f]$ and set $L=A+1$.
For $A=\infty$ we take $[t_f-L\delta_S^{-4},t_f]$ for each fixed $L>0$.
On each such interval and for each fixed $K>0$, we assume that a continuous
function $z$ satisfies $z(t_f)=z_f$, $\delta_S^2\inf_t z(t)\to\infty$ and
\begin{align}\label{eq:windows}
 \begin{aligned}
  \sup_t\int|Z-\secondmiddle-\delta_S(1,-c,-B)\chi_{\{x>z(t)\}}|^2\,dx&\le M+\epsilon_1,\\
  \int_0^T\!\int_{|x-z(t)|\le K\delta_S^{-2}} (u_x^2+\theta_x^2+\chem_x^2)\,dx\,d\ell&\le C_L+\epsilon_1,\\
  \delta_S^2\int_0^T\!\int_{|x-z(t)|\le K\delta_S^{-2}} |S-S^*|^2\,dx\,d\ell&\le C_{L,K},
 \end{aligned}
\end{align}
where the first integral is over $|x-z(t)|\le K\delta_S^{-2}$.
The constants $M$ and $C_L$ are independent of $K$, and $M$ is independent of $L$.
For $A<\infty$, we also assume that, for each fixed $K>0$,
\begin{align*}
 \limsup_{\delta_S\to0^+}\int_{|x-z(t_i)|\le K\delta_S^{-2}}
 |Z(t_i,x)-\secondmiddle-\delta_S(1,-c,-B)\chi_{\{x>z(t_i)\}}|^2\,dx&\le M_i ,
\end{align*}
where $M_i$ is independent of $K$. The errors may depend on $L$ and $K$.

At $t=t_f$ we use $y=\delta_S^2(x-z_f)$. Then, along a subsequence, we have
\begin{align*}
 \frac{u-u^*-c(v-v^*)+(B/c)(S-S^*)-(T_e/c)(b-\bg)}{\delta_S}
 &\rightharpoonup -2c_\infty r_*(y-\xi_*)
\end{align*}
in $L^2$ on every bounded interval, where $c_\infty=\lim c$ and $\xi_*\in\RR$.
In Lemma~\ref{thm:cubic} we take $d=(\lim D_v)/2$ and $\lambda_0=\Lambda/(2c_\infty)$,
with $D_v$ as in Lemma~\ref{thm:profile}.
If $A=\infty$, then $r_*=R_c$. If $A<\infty$, then $r_*=r(A)$ for a solution
of \eqref{eq:scalar-limit} satisfying
\begin{align*}
 \|r(0)-\chi_{\{y>0\}}\|_{L^2}^2&\le CM_i,\qquad
 \|r(A)\|_{L^\infty}\le1+C\sqrt{M_i}A^{-1/4}.
\end{align*}
\end{lemma}

\begin{proof}
We set $s=\delta_S^4(t-t_f)$, $A_{\delta_S}=\delta_S^4(t_f-t_i)$ and fix $W_0>4(M+1)$.
Two centers $z_1,z_2$ in \eqref{eq:windows} with scaled radii greater than $2W_0$
satisfy $\delta_S^2|z_1-z_2|<W_0$ on their common time interval.
Indeed, at the first equality backward from $t_f$, both windows contain
the interval between the centers. The volume bounds would give
\begin{align*}
 W_0&=\delta_S^2\int_\RR|\chi_{\{x>z_1\}}-\chi_{\{x>z_2\}}|^2\,dx
 \le4M+\epsilon_1 .
\end{align*}
For each integer $j>2W_0$, we take $K=j$ and, if $A=\infty$, $L=j$.
We choose a subsequence so that at step $j$ the errors are at most $1/j$
and $\delta_S^2\inf_t z(t)\ge j$. For $A<\infty$, we also bound the integral
at $t_i$ by $M_i+1/j$ on this window.
For fixed $L,K$, the center estimate gives inclusion of the window of scaled
radius $K$ about the selected center in the window of scaled radius $K+3W_0$
in \eqref{eq:windows}. Thus the last two bounds hold with $C_L+\epsilon_1$
and $C_{L,K+3W_0}$, respectively.

For a fixed $t_0$ we set
\begin{align*}
 X(t)&=z(t_0)+\sigma(t-t_0),\qquad y={\delta_S}^2(x-X(t)),\qquad
 \delta_3(t)={\delta_S}^2(z(t)-X(t)).
\end{align*}
We first work on intervals containing $t_0$ with $|\delta_3|\le W_1$ for fixed $W_1$.
All local estimates hold on each bounded $y$-interval, uniformly in $t_0$.
We take $|y|\le K$ for arbitrary fixed $K>0$ and use the length $T$ of the interval under consideration.
For $D_b=|b-\bg|+\HH$ with $\HH$ from Lemma~\ref{thm:layer}, we have
\begin{align}\label{eq:projection-tail}
 \sup D_b\to0,\qquad \delta_S^2\int_0^T\!\int_{|y|\le K} D_b^2\,dx\,d\ell\to0 .
\end{align}
Indeed, the left endpoint tends uniformly to $+\infty$, where $D_b\in L^2$
tends to zero by \eqref{eq:background} and Lemma~\ref{thm:layer}.
Since $\sigma\to c_\infty>0$ by \eqref{eq:scales}, each $x$ lies in the moving
interval for at most $C\delta_S^{-2}$ units of time.

On a larger interval we set $\lambda_e=(\chem,\theta)$,
$j(t)=\|(\lambda_e)_x(t)\|_{L^2_x}$ and $\mathcal I=\{t:j(t)\le\delta_S^{-1}\}$.
Then \eqref{eq:windows} gives $|\mathcal I^c|\le\delta_S^2(C_L+\epsilon_1)$.
On the interior interval we claim that
\begin{align}\label{eq:projection-fields}
 \begin{aligned}
  \int E^2\,dx&\lesssim1+j^2 &&\text{for all }t,\\
  \int\big((\phi-\phi^*)^2+E^2\big)\,dx+\|\phi\|_{L^\infty}+\|E\|_{L^\infty}
  &\lesssim1 &&\text{for }t\in\mathcal I .
 \end{aligned}
\end{align}
In the coordinate $d\xi=v\,dx$ centered at any interior point,
we choose $C$ sufficiently large that
\begin{align*}
 h(\xi)&=C-(2\tau/q)\log(1-\xi^2),\qquad |\xi|<1,\\
 h''(\xi)&=\frac{4\tau(1+\xi^2)}{q(1-\xi^2)^2}
 \le\frac q\varepsilon(e^{qh/\tau}+b-1/v),\qquad h(\pm1)=+\infty .
\end{align*}
The maximum principle for $\phi_{\xi\xi}=(q/\varepsilon)(e^{q\phi/\tau}+b-1/v)$
gives $\phi(0)\le C$, whence $|E_x|\lesssim1$.
For a smooth nondecreasing $T_0$ equal to the identity near zero and
constant on each component of $\RR\setminus[-1,1]$, we have
\begin{align*}
 |T_0(\phi-\phi^*)|\sim|e^{q\phi/\tau}-e^{q\phi^*/\tau}|,\qquad
 T_0(\phi-\phi^*)(e^{q\phi/\tau}-e^{q\phi^*/\tau})\ge0 .
\end{align*}
Using $\phi_x=vE$ and \eqref{eq:nsp}, we obtain
\begin{align*}
 E_x&=(q/\varepsilon)\big[v(e^{q\phi/\tau}-e^{q\phi^*/\tau})+(v-v^*)/v^*+v(b-\bg)\big],\\
 (E T_0(\phi-\phi^*))_x
 &\ge c_1|e^{q\phi/\tau}-e^{q\phi^*/\tau}|^2-C(|v-v^*|^2+(b-\bg)^2),\\
 (\theta\log(v/v^*))_x&=(qvE-\chem_x)/R-\theta_x\log v^* .
\end{align*}
Young's inequality therefore gives, for sufficiently small $c_2>0$,
\begin{align*}
 \big[E\big(T_0(\phi-\phi^*)+c_2\theta\log(v/v^*)\big)\big]_x
 &\ge c_3\big(|e^{q\phi/\tau}-e^{q\phi^*/\tau}|^2+E^2\big)\\
 &\quad-C\big(|v-v^*|^2+(b-\bg)^2+|(\lambda_e)_x|^2\big).
\end{align*}
We integrate against the square of a cut-off equal to one on the smaller
interval with derivative of $L^2_x$ norm $O(\delta_S)$.
The bounded factor multiplying $E$ allows us to absorb the boundary term
at a cost of $O(\delta_S^2)$. Since \eqref{eq:windows} bounds
$\int|v-v^*|^2\,dx$, this proves the first bound in \eqref{eq:projection-fields}.
Applying the cut-off argument to $E T_0(\phi-\phi^*)$ alone on a smaller interval gives
\begin{align*}
 \int|e^{q\phi/\tau}-e^{q\phi^*/\tau}|^2\,dx&\lesssim1+\delta_S(1+j).
\end{align*}

For $t\in\mathcal I$, each interior point has a point on each side at a distance
between $1$ and a fixed constant where
$|e^{q\phi/\tau}-e^{q\phi^*/\tau}|\le e^{q\phi^*/\tau}/2$.
Otherwise the integral would exceed its bound.
Between these points, $|E_x|\lesssim1$ controls the oscillation of $E$,
and $\phi_x=vE$ bounds its $v$-weighted mean. Hence $E$ and $\phi$ are
bounded and $e^{q\phi/\tau}$ has a positive lower bound. The same cut-off argument applied to
\begin{align*}
 (E(\phi-\phi^*))_x&\ge c_3(E^2+|\phi-\phi^*|^2)-C(|v-v^*|^2+(b-\bg)^2)
\end{align*}
proves the second bound in \eqref{eq:projection-fields}.

For $t\in\mathcal I$ we define the neutral state at fixed $\lambda_e$ by
\begin{align*}
 \mathcal V_e(\lambda_e,\varphi)&=\exp((q\varphi-\chem)/(R\theta)),\\
 v^0&=\mathcal V_e(\lambda_e,\phi^0),\qquad v^0(e^{q\phi^0/\tau}+\bg)=1 .
\end{align*}
The product $\mathcal V_e(\lambda_e,\varphi)(e^{q\varphi/\tau}+\bg)$ increases
from zero to infinity with positive derivative. Thus \eqref{eq:projection-fields}
keeps $(v^0,\theta)$ in a compact subset of the domain of \eqref{eq:neutral}.
For the stationary solution of Lemma~\ref{thm:layer} with this end state,
we write $\partial_x^0$ for differentiation at fixed $\lambda_e$ and set
\begin{align*}
 \Gamma(x,\lambda_e)&=\Pi_c(V_s,\theta,\phi_s,F_s)-P(v^0,\theta).
\end{align*}
Lemma~\ref{thm:layer} gives $V_s=\mathcal V_e(\lambda_e,\phi_s)$ and
\begin{align*}
 |V_s-v^0|+|\phi_s-\phi^0|+|F_s|&\lesssim D_b,\\
 |\Gamma|+|\Gamma_{\lambda_e}|&\lesssim D_b^2,\qquad
 \partial_x^0\Gamma=-q(b-\bg)\partial_x^0\phi_s .
\end{align*}

At $\lambda_e=\lambda_e(t,x)$ we set $f=\phi-\phi_s$ and $w=E-F_s$.
Subtracting the stationary equations from \eqref{eq:nsp}, we obtain
\begin{align*}
 f_x&=v w+(v-V_s)F_s-(\phi_s)_{\lambda_e}(\lambda_e)_x,\\
 (\varepsilon/q)w_x&=a_1 f-(\varepsilon/q)(F_s)_{\lambda_e}(\lambda_e)_x .
\end{align*}
We use $a_1$ for the divided difference of
$\mathcal V_e(\lambda_e,\varphi)(e^{q\varphi/\tau}+b)$ between $\phi_s$ and $\phi$.
For $\varphi$ between $\phi_s$ and $\phi$, we use $b\ge0$ to obtain
\begin{align*}
 \partial_\varphi\big[\mathcal V_e(\lambda_e,\varphi)(e^{q\varphi/\tau}+b)\big]
 &=q\mathcal V_e(\lambda_e,\varphi)
 \left(\frac{e^{q\varphi/\tau}+b}{R\theta}+\frac{e^{q\varphi/\tau}}{\tau}\right)
 \gtrsim 1 .
\end{align*}
Using $a_1\gtrsim1$, $|v-V_s|\lesssim|f|$ and \eqref{eq:projection-tail}, we obtain
\begin{align*}
 (fw)_x&\ge c_4(f^2+w^2)-C|(\lambda_e)_x|^2 .
\end{align*}
We integrate with weight one on the interval and $e^{-c_5|x-x_0|}$
beyond each endpoint $x_0$, where $0<c_5<c_4$.
After integration by parts, we absorb the weight derivative using $2|fw|\le f^2+w^2$.
Cutting off over the last unit of length at distance $\delta_S^{-2}$
costs $O(e^{-c_5/\delta_S^2})$ per unit time. Since $\phi_x-\partial_x^0\phi_s=vw+(v-V_s)F_s$,
\eqref{eq:windows} and \eqref{eq:projection-fields} give
\begin{align}\label{eq:projection-layer}
 \int_0^T\!\int_{|y|\le K} \chi_{\mathcal I}(t)\big(f^2+w^2+|\phi_x-\partial_x^0\phi_s|^2\big)\,dx\,d\ell&\lesssim1 .
\end{align}
On $\mathcal I$, \eqref{eq:nsp} gives $|E_x|\lesssim |f|+D_b$.
Combining \eqref{eq:projection-tail} and \eqref{eq:projection-layer} with
$dy\,ds=\delta_S^6\,dx\,dt$, we obtain
\begin{align}\label{eq:projection-small}
 \|(v-v^0,E,E_x,D_b)\|_{L^2_{s,y}(t\in\mathcal I)}&=o(\delta_S^2).
\end{align}

We introduce the scaled variables
\begin{align*}
 (r_{\delta_S},U_{\delta_S},J_{\delta_S})&=(Z-\secondmiddle)/\delta_S,\qquad
 e_{\delta_S}=(S-S^*)/\delta_S^2,\\
 L_{\delta_S}&=U_{\delta_S}-c r_{\delta_S}+(B/c)\delta_S e_{\delta_S}
 -T_e(b-\bg)/(c\delta_S).
\end{align*}
We put $r_{\delta_S}^0=(v^0-v^*)/\delta_S$ on $\mathcal I$ and zero elsewhere.
By \eqref{eq:windows}, \eqref{eq:projection-fields} and the smooth dependence
of $v^0$ on $\lambda_e$, we have locally
\begin{align*}
 \|(r_{\delta_S},U_{\delta_S},J_{\delta_S},L_{\delta_S},r_{\delta_S}^0)\|_{L^\infty_sL^2_y}
 &\lesssim1,\\
 \|e_{\delta_S}\|_{L^2_{s,y}}+
 \|\partial_y(r_{\delta_S}^0,U_{\delta_S},J_{\delta_S})\|_{L^2_{s,y}}&\lesssim1 ,
\end{align*}
where $|\partial_y r_{\delta_S}^0|\lesssim\delta_S^{-3}|(\lambda_e)_x|$ on $\mathcal I$.
Applying \eqref{eq:projection-interpolation} with a spatial cut-off gives local
$L^6_{s,y}$ bounds for $r_{\delta_S}^0,U_{\delta_S},J_{\delta_S}$.
Since $\mathcal I^c$ has length $O(\delta_S^6)$ in $s$, \eqref{eq:projection-small} yields
\begin{align*}
 \|r_{\delta_S}-r_{\delta_S}^0\|_{L^2_{s,y}}&=o(\delta_S),\\
 \|r_{\delta_S}-r_{\delta_S}^0\|_{L^4_{s,y}}^2
 &\lesssim\delta_S^{-1}\|r_{\delta_S}-r_{\delta_S}^0\|_{L^2_{s,y}}=o(1).
\end{align*}

On $\mathcal I$, the identity $(\Pi_c)_x=p_x+qE-q(b-\bg)\phi_x$
and the formula for $\partial_x^0\Gamma$ give
\begin{align*}
 u_t+\mathcal P_x&=(\mu u_x/v)_x+\mathcal R,\qquad \mathcal P=\Pi_c-\Gamma,\\
 \mathcal R&=-q(b-\bg)(\phi_x-\partial_x^0\phi_s)-\Gamma_{\lambda_e}(\lambda_e)_x .
\end{align*}
On $\mathcal I^c$ we take $\mathcal P=p$ and $\mathcal R=-qE$.
By \eqref{eq:windows}, \eqref{eq:projection-tail} and \eqref{eq:projection-layer},
\begin{align*}
 \delta_S\int_0^T\!\int_{|y|\le K} \chi_{\mathcal I}(t)|\mathcal R|\,dx\,d\ell
 &\lesssim\delta_S\left(\int_0^T\!\int_{|y|\le K} D_b^2\,dx\,d\ell\right)^{1/2}\to0 .
\end{align*}
On $\mathcal I^c$, both the space-time measure in $(t,x)$ and the integral of
$E^2$ are bounded by the estimate for $|\mathcal I^c|$ and \eqref{eq:projection-fields}.
Thus $\delta_S\int_0^T\!\int_{|y|\le K} |\mathcal R|\,dx\,d\ell\to0$. We set
\begin{align*}
 \mathcal M_{\delta_S}&=\mathcal P-P^*+c^2(v-v^*)-B(S-S^*)+T_e(b-\bg).
\end{align*}
We combine $\eqref{eq:nsp}_2$, $\eqref{eq:nsp}_1$ and
\eqref{eq:transfer-entropy} with weights $1,-c,B/c$, respectively.
Since $b_t=0$ and $c\delta_S L_{\delta_S}+\mathcal M_{\delta_S}
=c(u-u^*)+\mathcal P-P^*$, the resulting equation in $(s,y)$ reads
\begin{align}\label{eq:projection-balance}
 \begin{aligned}
  \partial_s L_{\delta_S}&=\partial_y\left[\frac{\sigma-c}{\delta_S^2}L_{\delta_S}-
  \frac{\mathcal M_{\delta_S}}{\delta_S^3}+\frac{\mu}{v}\partial_y U_{\delta_S}+
  \frac{B\kappa}{cv\theta}\partial_y J_{\delta_S}\right]+\mathcal E_{\delta_S},\\
  \mathcal E_{\delta_S}&=\delta_S^{-5}\big(\mathcal R+(B/c)D\big),\qquad
  \|\mathcal E_{\delta_S}\|_{L^1_{s,y}}\to0 ,
 \end{aligned}
\end{align}
where \eqref{eq:windows} gives $\int_0^T\!\int_{|y|\le K} D\,dx\,d\ell\lesssim1$.

The nonlinear flux has the local expansion
\begin{align}\label{eq:projection-expansion}
 \frac{\mathcal M_{\delta_S}}{\delta_S^3}&=\frac{P_{vv}(v^*,S^*)}{2\delta_S}r_{\delta_S}^2+
 \frac{P_{vvv}(v^*,S^*)}6 r_{\delta_S}^3+P_{vS}(v^*,S^*)r_{\delta_S} e_{\delta_S}+
 R_1+\partial_y R_2,
\end{align}
where $\|R_1\|_{L^1_{s,y}}+\|R_2\|_{L^2_{s,y}}\to0$ locally.
On $\mathcal I$, \eqref{eq:projection-fields} bounds $e^{q\phi/\tau}$ away from zero.
We smoothly extend $w_0\mapsto\tau w_0+\tau\bg\log(w_0)$ below a positive
lower bound for $e^{q\phi/\tau}$ and $e^{q\phi^*/\tau}$, also in \eqref{eq:neutral}.
Its derivative at $e^{q\phi^*/\tau}$ is $T_e$. Substituting
$e^{q\phi/\tau}=1/v-b+\varepsilon E_x/(qv)$ from \eqref{eq:nsp}, we obtain
\begin{align*}
 \left|\mathcal P-P(v,S)+T_e(b-\bg)-\frac{\varepsilon T_e}{qv^*}E_x\right|
 &\lesssim (D_b+|E_x|)|v-v^*|+D_b^2+E_x^2+E^2 .
\end{align*}
By \eqref{eq:projection-small}, the right side is $o(\delta_S^3)$ in $L^1_{s,y}$.
The term in $E_x$ gives $\partial_y R_2$ after division by $\delta_S^3$, where
\begin{align*}
 R_2&=\frac{\varepsilon T_e}{qv^*\delta_S}\chi_{\{t\in\mathcal I\}}E\to0
 \quad\text{in }L^2_{s,y}.
\end{align*}
Since $P_v(v^*,S^*)=-c^2$ and $P_S(v^*,S^*)=B$, Taylor's formula for $P(v,S)$
gives a further error bounded after scaling by
\begin{align*}
 C\delta_S\big(|r_{\delta_S}|^4+|r_{\delta_S}|^2|e_{\delta_S}|+e_{\delta_S}^2\big)
 &\to0\quad\text{in }L^1_{s,y}
\end{align*}
by the local $L^4_{s,y}$ and $L^2_{s,y}$ bounds for $r_{\delta_S}$ and $e_{\delta_S}$. On $\mathcal I^c$ the bound $|R_1|\lesssim\delta_S^{-3}$
suffices since the scaled time length is $O(\delta_S^6)$.

By \eqref{eq:scales}, $(\sigma-c)/\delta_S^2\to-\Lambda/(2c_\infty)$.
Apart from the remainders in \eqref{eq:projection-expansion}, the flux in
\eqref{eq:projection-balance} is locally bounded in $L^{4/3}_{s,y}$.
Testing against $\psi\in C_c^\infty(\RR)$ and pairing $R_2$ with $\psi''$ gives
\begin{align}\label{eq:projection-modulus}
 |\langle L_{\delta_S}(s_2)-L_{\delta_S}(s_1),\psi\rangle|
 &\le C_\psi |s_2-s_1|^{1/4}+\epsilon_1,
\end{align}
including the time traces. On each compact interval $J_0$, \eqref{eq:windows} gives
\begin{align}\label{eq:projection-fit}
 \|L_{\delta_S}+2c\chi_{\{y>\delta_3(t)\}}\|_{L^2(J_0)}&\le C\sqrt M+\epsilon_1 ,
\end{align}
where $C$ is independent of $J_0,L,W_1,M$ and we may replace $M$ by $M_i$ at $t_i$
if $A<\infty$. Indeed, $S$ is Lipschitz on the compact range,
$S_v-BS_\theta=0$ at $\secondmiddle$, and
\begin{align*}
 |S(v^*+\delta_S,\theta^*-B\delta_S)-S^*|&\lesssim\delta_S^2,\\
 \|(b-\bg)/\delta_S\|_{L^2(J_0)}^2&=\int_{X(t)+\delta_S^{-2}J_0}|b-\bg|^2\,dx\to0 .
\end{align*}

We choose a nonnegative $\psi\in C_c^\infty(0,W_1)$ of integral one
with $\|\psi\|_{L^2}\lesssim W_1^{-1/2}$.
At the first time backward from $t_0$ with $\delta_3=W_1$, the two steps in
\eqref{eq:projection-fit} differ by $2c$ when tested against $\psi$.
For $\delta_3=-W_1$ we use $\psi(-y)$. In either case, for sufficiently large
fixed $W_1$, \eqref{eq:projection-modulus} gives
\begin{align*}
 c&\le 2c-2(C\sqrt M+\epsilon_1)\|\psi\|_{L^2}
 \le C_\psi|s-\delta_S^4(t_0-t_f)|^{1/4}+\epsilon_1 .
\end{align*}
Each such displacement takes a fixed positive amount of scaled time.
Starting at $t_f$ and recentering after each displacement, we obtain
\begin{align}\label{eq:projection-shift-bound}
 |{\delta_S}^2(z(t)-z_f-\sigma(t-t_f))|&\le C_L' .
\end{align}
We now take $X(t)=z_f+\sigma(t-t_f)$. By \eqref{eq:projection-shift-bound},
all local estimates hold on each bounded time interval.
A diagonal argument using \eqref{eq:projection-modulus} and density gives
a subsequence and a weakly continuous $r$ such that
\begin{align}\label{eq:projection-trace}
 \langle L_{\delta_S}(s),\psi\rangle&\to-2c_\infty\langle r(s),\psi\rangle
\end{align}
uniformly on compact time intervals for every compactly supported $\psi\in L^2$.
For $A<\infty$, we extend $L_{\delta_S}$ by its initial value when $A_{\delta_S}<A$.
When $A_{\delta_S}>A$, we apply \eqref{eq:projection-modulus} between $-A_{\delta_S}$ and $-A$.
In both cases we obtain
\begin{align*}
 \langle L_{\delta_S}(-A_{\delta_S}),\psi\rangle&\to-2c_\infty\langle r(-A),\psi\rangle .
\end{align*}

A superscript $\rho_0$ denotes spatial mollification at scale $0<\rho_0<1$.
For fixed $\rho_0$ the translates of the kernel over compact intervals form
a compact set in $L^2$. Hence \eqref{eq:projection-trace} gives
$L_{\delta_S}^{\rho_0}\to-2c_\infty r^{\rho_0}$ locally uniformly. By \eqref{eq:projection-tail} and the scaled bounds,
\begin{align*}
 \|L_{\delta_S}-(U_{\delta_S}-c r_{\delta_S}^0)\|_{L^2_{s,y}}&\to0,\\
 \|L_{\delta_S}^{\rho_0}-L_{\delta_S}\|_{L^2_{s,y}}
 &\le C\rho_0\|\partial_y(U_{\delta_S}-c r_{\delta_S}^0)\|_{L^2_{s,y}}+\epsilon_1
 \le C\rho_0+\epsilon_1 ,
\end{align*}
where the derivative norm is taken on a larger interval.
Hence $U_{\delta_S}-c r_{\delta_S}\to-2c_\infty r$ strongly in local $L^2_{s,y}$.
Mass conservation gives
\begin{align}\label{eq:scaled-mass-limit}
{\delta_S}^2\partial_s r_{\delta_S}-(\sigma+c)\partial_y r_{\delta_S}&=\partial_y(U_{\delta_S}-c r_{\delta_S}).
\end{align}
Since $\sigma\to c_\infty$, \eqref{eq:scaled-mass-limit} implies that every
weak limit of $U_{\delta_S}+c r_{\delta_S}$ is independent of $y$.
The steps cancel in this sum, so \eqref{eq:windows} bounds the limit in
$L^2(I\times\RR)$ for every bounded time interval $I$. The limit is therefore zero,
and $r_{\delta_S}\rightharpoonup r$ in local $L^2_{s,y}$.

Mollifying \eqref{eq:scaled-mass-limit} in $y$ and multiplying by $r_{\delta_S}^{\rho_0}$,
we obtain
\begin{align*}
 \frac{{\delta_S}^2}{2}\partial_s(r_{\delta_S}^{\rho_0})^2-
 \frac{\sigma+c}{2}\partial_y(r_{\delta_S}^{\rho_0})^2
 &=r_{\delta_S}^{\rho_0}\partial_y(U_{\delta_S}-c r_{\delta_S})^{\rho_0} .
\end{align*}
For fixed $\rho_0$ the differentiated factor on the right converges strongly
in local $L^2_{s,y}$ to $-2c_\infty\partial_y r^{\rho_0}$.
Every weak local $L^2$ limit $g$ of $(r_{\delta_S}^{\rho_0})^2$ thus satisfies
\begin{align*}
 \partial_y\big(g-(r^{\rho_0})^2\big)&=0 .
\end{align*}
Subtracting the step before squaring leaves $g-(r^{\rho_0})^2$ unchanged.
Weak lower semicontinuity, \eqref{eq:windows} and \eqref{eq:projection-shift-bound}
give, for every $J>0$ and $s=\inf I+\ell$,
\begin{align*}
 0\le\int_0^{|I|}\!\int_{-J}^J\big(g-(r^{\rho_0})^2\big)\,dy\,d\ell
 &\le\lim\int_0^{|I|}\!\int_{-J}^J|r_{\delta_S}^{\rho_0}-\chi_{\{y>0\}}|^2\,dy\,d\ell\le C_I .
\end{align*}
Since $C_I$ is independent of $J$, we have $g=(r^{\rho_0})^2$.
Thus $r_{\delta_S}^{\rho_0}\to r^{\rho_0}$ strongly in local $L^2_{s,y}$.
The estimate
\begin{align*}
 \|r_{\delta_S}^{\rho_0}-r_{\delta_S}\|_{L^2_{s,y}}
 &\le C\rho_0\|\partial_y r_{\delta_S}^0\|_{L^2_{s,y}}+\epsilon_1
\end{align*}
gives the same convergence for $r_{\delta_S}$ as $\rho_0\to0$.
The local $L^\infty_sL^2_y$ bounds control the moving endpoints.
Taylor's formula for $S$ yields
\begin{align*}
 |J_{\delta_S}+B r_{\delta_S}|&\le C{\delta_S}(|e_{\delta_S}|+r_{\delta_S}^2+J_{\delta_S}^2).
\end{align*}
Interpolation now gives $(r_{\delta_S},U_{\delta_S},J_{\delta_S})\to(1,-c_\infty,-\lim B)r$
strongly in local $L^p_{s,y}$ for $1\le p<4$.

In the moving coordinates we use $T$ for the length of each bounded interval
in $s$ and measure $\ell$ from its left endpoint. Then \eqref{eq:transfer-entropy} reads
\begin{align}\label{eq:scaled-entropy-limit}
{\delta_S}^2\partial_s e_{\delta_S}-\sigma\partial_y e_{\delta_S}
 &=\partial_y({\delta_S} \kappa\partial_y J_{\delta_S}/(v\theta))+D/{\delta_S}^4 .
\end{align}
Since $\delta_S^{-4}\int_0^T\!\int_{-K}^K D\,dy\,d\ell=O(\delta_S^2)$ and $\partial_y J_{\delta_S}$
is locally bounded in $L^2_{s,y}$, \eqref{eq:scaled-entropy-limit} gives
$\partial_y e=0$ for every weak local $L^2$ limit $e$ of $e_{\delta_S}$.
Writing $e=e_0(s)$ with $e_0\in L^2(I)$, we obtain along a subsequence
\begin{align*}
 r_{\delta_S}e_{\delta_S}&\rightharpoonup r e_0
 \quad\text{in distributions},\qquad
 r_{\delta_S}^3\to r^3\quad\text{in local }L^1_{s,y}.
\end{align*}
Since $Z-\secondmiddle\to0$ locally in measure, the local $C^1$ bounds
for the laws \eqref{eq:kappa-law}--\eqref{eq:mu-temperature} give
$\mu-\mu^*,\kappa-\kappa^*\to0$ locally in measure.
The weak local $L^2$ convergence of the derivatives gives
\begin{align*}
 \frac{\mu}{v}\partial_y U_{\delta_S}+\frac{B\kappa}{cv\theta}\partial_y J_{\delta_S}
 &\rightharpoonup
 -c_\infty\lim\left(\frac{\mu^*}{v^*}+\frac{B^2\kappa^*}{c^2v^*\theta^*}\right)r_y
 =-2c_\infty d r_y .
\end{align*}
By \eqref{eq:projection-expansion}, the first two terms of the flux in
\eqref{eq:projection-balance} converge in distributions to
\begin{align*}
 \Lambda\big[r-(1+a)r^2+ar^3\big]-\big(\lim P_{vS}(v^*,S^*)\big)r e_0 .
\end{align*}
Dividing the limiting equation by $-2c_\infty$, we obtain
\begin{align*}
 r_s&=\partial_y\big[d r_y-\lambda_0 B_a(r)+b_1(s)r\big],\qquad
 b_1(s)=\frac{\lim P_{vS}(v^*,S^*)}{2c_\infty}e_0(s).
\end{align*}
The bound for $\partial_y U_{\delta_S}$ in \eqref{eq:windows} gives
$r_y\in L^2(I\times\RR)$ since $C_L$ is independent of $K$.
For each $s$ we take a convergent subsequence of shifts in \eqref{eq:projection-shift-bound}.
Passing to the limit in \eqref{eq:projection-fit} by \eqref{eq:projection-trace}
and then exhausting $\RR$, we obtain
\begin{align*}
 \inf_{\xi\in\RR}\|r(s)-\chi_{\{y>\xi\}}\|_{L^2}&\le C\sqrt M,\qquad
 r-\chi_{\{y>0\}}\in L^\infty(I;L^2(\RR)).
\end{align*}
For $A<\infty$, we take a subsequence with $\delta_3(t_i)\to\xi_0$.
By \eqref{eq:projection-fit} at $t_i$ and weak lower semicontinuity on each
fixed $J_0$, we obtain, as $J_0$ increases to $\RR$,
\begin{align*}
 \|r(-A)-\chi_{\{y>\xi_0\}}\|_{L^2}^2\le&\;CM_i .
\end{align*}
Changing variables in the weak formulation, we obtain
\begin{align}\label{eq:projection-translation}
 \widetilde r(s,y)&=r\left(s,y-\int_0^s b_1(\nu)\,d\nu\right),\qquad
 \widetilde r_s=\partial_y[d\widetilde r_y-\lambda_0 B_a(\widetilde r)] .
\end{align}
On each compact time interval $I$, we approximate the shift in $H^1(I)$ by
smooth shifts. Uniform convergence preserves the weak traces, and the
derivatives converge to $b_1$ in $L^2(I)$.

For $A=\infty$, translations preserve the infimum over all shifted steps.
Hence Lemma~\ref{thm:cubic} gives $\widetilde r(s,y)=R_c(y-\xi_*)$.
For $A<\infty$, we choose
\begin{align*}
 \xi_*=&\;\xi_0+\int_0^{-A}b_1(\nu)\,d\nu .
\end{align*}
Using \eqref{eq:projection-translation}, we obtain
\begin{align*}
 \|\widetilde r(-A,\cdot+\xi_*)-\chi_{\{y>0\}}\|_{L^2}^2
 =&\;\|r(-A)-\chi_{\{y>\xi_0\}}\|_{L^2}^2\le CM_i .
\end{align*}
For $-A\le s\le0$, the triangle inequality gives
\begin{align*}
 \|\widetilde r(s,\cdot+\xi_*)-\chi_{\{y>0\}}\|_{L^2}
 \le&\;\|r(s)-\chi_{\{y>0\}}\|_{L^2}
 +\left|\xi_*-\int_0^s b_1(\nu)\,d\nu\right|^{1/2}.
\end{align*}
The right-hand side is bounded on $[-A,0]$, and translations preserve
the $L^2$ norm of $r_y$.
Applying \eqref{eq:projection-range} to $\widetilde r(s-A,y+\xi_*)$ on $[0,A]$, we get
\begin{align*}
 r_*(y)=\widetilde r(0,y+\xi_*),\qquad
 \|r_*\|_{L^\infty}\le 1+C\sqrt{M_i}A^{-1/4},
\end{align*}
where $C$ is independent of $M$, $A$ and $\xi_*$ for $d,\lambda_0$ in a fixed
compact subinterval of $(0,\infty)$. In both cases, $r(0,y)=r_*(y-\xi_*)$.
Thus \eqref{eq:projection-trace} gives the conclusion.
\end{proof}

We next estimate the contribution of the shock to the energy inequality.
We use $B_a(\omega)=\omega(1-\omega)(1-a\omega)$ from Lemma~\ref{thm:profile}
and the profile $R_c$ in \eqref{eq:cubic-profile}.

\begin{lemma}\label{lem:production}
On a time interval starting at $t_0$, we assume that
$j\sim\delta_S$, $\delta_S\lesssim A\lesssim1$, $b_s^0\sim1$ and $0\le a\le1$
as $\delta_S\to0^+$. The interval $\mathcal I\subset(0,1)$ has length
$1-\epsilon_1$, and $\mathcal I^c$ denotes its complement in $(0,1)$.
The measurable map $x_{\delta_S}$ takes $(0,1)$ into a spatial interval
on which $w$ is continuous and locally in $H^1$.

For fixed $M>0$, we assume that the nonnegative measurable functions
$E_0,T_0,D_0,D_w$ satisfy
\begin{align}\label{eq:production-energy}
 \begin{aligned}
  \int_0^1 w(x_{\delta_S}(\omega))^2\,d\omega
  &\lesssim E_0\lesssim\int_0^1 w(x_{\delta_S}(\omega))^2\,d\omega+T_0,\\
  E_0&\le M\delta_S A,\\
  \int |w_x|^2\,dx&\le D_w,\\
  \|w\|_{L^\infty}&\le M D_w^{1/4}.
 \end{aligned}
\end{align}
For $c_0,\delta_2>0$, $k,K\ge1$ and $L=L(\delta_2,k,K)$, the real-valued
functions $\mathcal P,f$ satisfy
\begin{align}\label{eq:production-input}
 \begin{aligned}
 \mathcal P&\le\frac{jA}{b_s^0}\left[\int_{\mathcal I}(1+a-3a\omega)w(x_{\delta_S}(\omega))^2\,d\omega
 -c_0\int_{\mathcal I^c}w(x_{\delta_S}(\omega))^2\,d\omega\right]\\
 &\quad+j\left[\delta_2 AE_0+L\int_0^1|w(x_{\delta_S}(\omega))|^3\,d\omega
 -c_0(KT_0+f^2/k)\right].
 \end{aligned}
\end{align}
We consider sequences of times satisfying
\begin{align}\label{eq:production-small}
 D_0+D_w+j(T_0+f^2)&=O(\delta_S^2 A^2).
\end{align}
Along each such sequence we assume that some $Y\in L^2(0,1)$, locally absolutely continuous on
$\mathcal I$, satisfies
\begin{align}\label{eq:production-phase}
 \begin{aligned}
 D_0&\ge(1-\epsilon_1)\frac{jA}{b_s^0}\int_{\mathcal I}B_a|Y'|^2\,d\omega,\\
 \int_0^1|Y-w(x_{\delta_S}(\omega))|^2\,d\omega&\lesssim T_0+\delta_S^2 E_0,\\
 \left|\int_0^1 Y\,d\omega\right|^2&\lesssim T_0+\delta_S^2 E_0+f^2/k^2 .
 \end{aligned}
\end{align}
All implicit comparison constants are independent of $M$.

For sequences satisfying \eqref{eq:production-small} with $A=O(\delta_S)$,
we assume either \textup{(i)} or \textup{(ii)} below.
Both conditions concern the limits
\begin{align}\label{eq:production-limit}
 \begin{aligned}
 \delta_S^2(x_{\delta_S}(\omega)-z_{\delta_S})&\to R_c^{-1}(\omega)
 &&\text{for a.e. }\omega\in(0,1),\\
 \frac{w(z_{\delta_S}+\delta_S^{-2}y)}{\delta_S}
 &\to-b_*[u(y)-R_c(y)] &&\text{in distributions},
 \end{aligned}
\end{align}
where $b_*\sim1$ and the centers $z_{\delta_S}$ are such that the domain in
$y=\delta_S^2(x-z_{\delta_S})$ eventually contains every compact interval.

\noindent\textup{(i)} Every such sequence has a subsequence satisfying
\eqref{eq:production-limit} with $u=R_c(\cdot-z)$ for some $z\in\RR$.

\noindent\textup{(ii)} We require subsequential convergence in \eqref{eq:production-limit}
only when $\delta_S^4(t-t_0)\to s\in(0,\infty]$.
For $s=\infty$ we assume $u=R_c(\cdot-z)$. For finite $s$ we also allow $u=r(s,\cdot-z)$, where $r$ satisfies the
hypotheses of Lemma~\ref{thm:cubic} with
$\|r(0)-\chi_{\{y>0\}}\|_{L^2}^2\le M_i$ independently of $M$.

We choose $\delta_2$ small, then $k$ and $K$ large in that order, and finally
$\epsilon_0>0$ small, depending only on the structural constants.
For each fixed $\xi>0$ and all sufficiently small $\delta_S$, the estimate
\begin{align}\label{eq:production-bound}
 \mathcal P&\le(1-\epsilon_0)D_0-\epsilon_0 j(AE_0+T_0+f^2)+\xi D_w
\end{align}
holds almost everywhere on the whole interval in \textup{(i)} and on
$\{\delta_S^4(t-t_0)\ge S_0\}$ in \textup{(ii)}.
In \textup{(ii)} we also have
\begin{align*}
 \limsup_{\delta_S\to0}\int
 \big[\mathcal P-(1-\epsilon_0)D_0+\epsilon_0 j(AE_0+T_0+f^2)-\xi D_w\big]_+\,dt
 &\le C_0 ,
\end{align*}
where $S_0,C_0$ depend only on the structural constants, $M_i$ and the compact
bounds on $d,\lambda_0$ in Lemma~\ref{thm:cubic}. They are independent of $M,\xi$
and the translations in \eqref{eq:production-limit}. We use the upper integral if necessary.
\end{lemma}

\begin{proof}
We first prove that, for $|\mathcal I|$ sufficiently close to one,
\begin{align}\label{eq:weighted-gap}
 \begin{aligned}
 &\int_{\mathcal I}(1+a-3a\omega)Y^2\,d\omega-c_0\int_{\mathcal I^c}Y^2\,d\omega\\
 &\qquad\le(1-\eta)\int_{\mathcal I}B_a|Y'|^2\,d\omega
 -\eta\int_0^1Y^2\,d\omega+C\left(\int_0^1Y\,d\omega\right)^2 ,
 \end{aligned}
\end{align}
where $\eta>0$ and $C$ depend only on $c_0$.
Both sides are affine in $a$, so it suffices to consider $a=0,1$.
For $i=0,1$ we claim that
\begin{align}\label{eq:production-variance}
 \min_{m\in\RR}\int_{\mathcal I}(1-\omega)^i(Y-m)^2\,d\omega
 &\le\frac1{2+i}\int_{\mathcal I}B_i|Y'|^2\,d\omega .
\end{align}
On a closed interval $J=[l_1,l_2]$ in the interior of $\mathcal I$, we take
$m_J$ to be the mean of $Y$ with weight $(1-\omega)^i$ and set
\begin{align*}
 \mathcal G(\omega)&=\int_{l_1}^{\omega}(1-r)^i(Y(r)-m_J)\,dr .
\end{align*}
Since $\mathcal G$ vanishes at both endpoints and
$B_i'/(1-\omega)^i=1-(2+i)\omega$, integration by parts gives
\begin{align*}
 0&\le\int_J\frac{1}{(1-\omega)^i}
 \left(\mathcal G'-\frac{B_i'}{B_i}\mathcal G\right)^2\,d\omega\\
 &=\int_J(1-\omega)^i(Y-m_J)^2\,d\omega-(2+i)\int_J\frac{\mathcal G^2}{B_i}\,d\omega .
\end{align*}
The Cauchy--Schwarz inequality yields
\begin{align*}
 \left(\int_J(1-\omega)^i(Y-m_J)^2\,d\omega\right)^2
 &=\left(\int_J\mathcal G Y'\,d\omega\right)^2\\
 &\le\int_J\frac{\mathcal G^2}{B_i}\,d\omega\int_J B_i|Y'|^2\,d\omega .
\end{align*}
Combining these estimates and exhausting $\mathcal I$ by $J$, we obtain
\eqref{eq:production-variance} since $Y\in L^2(0,1)$.
For $a=0$, we multiply \eqref{eq:production-variance} with $i=0$ by $5/4$ to obtain
\begin{align*}
 \int_{\mathcal I}Y^2\,d\omega
 &\le\frac58\int_{\mathcal I}B_0|Y'|^2\,d\omega-\frac14\int_{\mathcal I}Y^2\,d\omega
 +\frac5{4|\mathcal I|}\left(\int_{\mathcal I}Y\,d\omega\right)^2 .
\end{align*}
For $a=1$, the identity $2-3\omega=3(1-\omega)-1$ and \eqref{eq:production-variance} with $i=1$ yield
\begin{align*}
 \int_{\mathcal I}(2-3\omega)Y^2\,d\omega
 &\le\int_{\mathcal I}B_1|Y'|^2\,d\omega-\int_{\mathcal I}Y^2\,d\omega
 +\frac{3\left(\int_{\mathcal I}(1-\omega)Y\,d\omega\right)^2}
 {\int_{\mathcal I}(1-\omega)\,d\omega}.
\end{align*}
Splitting $1-\omega=(1/2-\omega)+1/2$ and using
$\int_0^1(1/2-\omega)^2\,d\omega=1/12$, we find
\begin{align*}
 \left(\int_{\mathcal I}(1-\omega)Y\,d\omega\right)^2
 &\le\frac5{48}\int_{\mathcal I}Y^2\,d\omega
 +\frac54\left(\int_{\mathcal I}Y\,d\omega\right)^2 .
\end{align*}
Since $\int_{\mathcal I}(1-\omega)\,d\omega\ge5/12$ for small $|\mathcal I^c|$,
the coefficient of $\int_{\mathcal I}Y^2\,d\omega$ is at most $-1+3/4=-1/4$.
Combining this estimate and $2-3\omega\le2$ with weights $15/16$ and $1/16$, we obtain
\begin{align*}
 \int_{\mathcal I}(2-3\omega)Y^2\,d\omega
 &\le\frac{15}{16}\int_{\mathcal I}B_1|Y'|^2\,d\omega
 -\frac7{64}\int_{\mathcal I}Y^2\,d\omega+C\left(\int_{\mathcal I}Y\,d\omega\right)^2 .
\end{align*}
For both endpoints we use
\begin{align*}
 \left(\int_{\mathcal I}Y\,d\omega\right)^2
 &\le2\left(\int_0^1Y\,d\omega\right)^2+2|\mathcal I^c|\int_{\mathcal I^c}Y^2\,d\omega .
\end{align*}
For small $|\mathcal I^c|$, the term $-c_0\int_{\mathcal I^c}Y^2\,d\omega$
absorbs the last error, which proves \eqref{eq:weighted-gap}.

Along a sequence satisfying \eqref{eq:production-small}, we apply \eqref{eq:weighted-gap}
to $Y$ in \eqref{eq:production-phase}. Young's inequality gives
\begin{align*}
 \int_0^1|w(x_{\delta_S}(\omega))^2-Y^2|\,d\omega
 &\le\frac{\eta}{2(2+c_0)}\int_0^1Y^2\,d\omega+C(T_0+\delta_S^2E_0).
\end{align*}
Since \eqref{eq:production-energy} and \eqref{eq:production-phase} imply
$E_0\lesssim\int_0^1Y^2\,d\omega+T_0$ for small $\delta_S$, substitution in
\eqref{eq:production-input} yields, for some $\eta_1>0$,
\begin{align*}
 \mathcal P&\le(1-\eta/2)D_0
 -j\big[(\eta_1-\delta_2-C\delta_S^2)AE_0+c_0(KT_0+f^2/k)\big]\\
 &\quad+CjA(T_0+f^2/k^2)+Lj\int_0^1|w(x_{\delta_S}(\omega))|^3\,d\omega .
\end{align*}
We take $\delta_2<\eta_1/4$. Since $A\lesssim1$, we can choose $k$ and then
$K$ large enough to absorb $CA(T_0+f^2/k^2)$ into $c_0(KT_0+f^2/k)/2$.
Thus for some $\eta_2>0$ independent of $M$,
\begin{align}\label{eq:production-absorb}
 \mathcal P&\le(1-\eta/2)D_0-\eta_2 j(AE_0+KT_0+f^2/k)
 +Lj\int_0^1|w(x_{\delta_S}(\omega))|^3\,d\omega .
\end{align}
We may take $L\ge1$. We fix $\epsilon_0<\min\{1/2,\eta/4,\eta_2/(2k),c_0/(2k)\}$.

We now consider any sequence of times at which \eqref{eq:production-bound} fails.
Using \eqref{eq:production-input} and \eqref{eq:production-energy} directly, we obtain
\begin{align}\label{eq:production-direct}
 D_0+\xi D_w+j(KT_0+f^2/k)&\lesssim\delta_S(A+\|w\|_{L^\infty})E_0 .
\end{align}
In particular $E_0>0$. By \eqref{eq:production-energy} and \eqref{eq:production-direct},
\begin{align}\label{eq:production-scale}
 \frac{\|w\|_{L^\infty}^4}{A^4}
 &\le\frac{M^4D_w}{A^4}
 \le C_{M,\xi}\left(\frac{\delta_S}{A}\right)^2
 \left(1+\frac{\|w\|_{L^\infty}}{A}\right).
\end{align}
Since $\delta_S\lesssim A$, the ratio $\|w\|_{L^\infty}/A$ is bounded for fixed
$M,\xi$. Hence \eqref{eq:production-direct} implies \eqref{eq:production-small}.
Subtracting the right side of \eqref{eq:production-bound} from
\eqref{eq:production-absorb}, we deduce that
\begin{align}\label{eq:production-cubic}
 \begin{aligned}
 &\mathcal P-(1-\epsilon_0)D_0+\epsilon_0 j(AE_0+T_0+f^2)-\xi D_w
 +\tfrac12\eta_2 jAE_0\\
 &\qquad\le Lj\int_0^1|w(x_{\delta_S}(\omega))|^3\,d\omega
 \lesssim j\|w\|_{L^\infty}E_0 .
 \end{aligned}
\end{align}
It follows that $\|w\|_{L^\infty}\gtrsim A$. Returning to \eqref{eq:production-scale},
we obtain $A\le C_{M,\xi}\delta_S$. Consequently,
\eqref{eq:production-energy} and \eqref{eq:production-direct} give
\begin{align}\label{eq:production-critical}
 \begin{aligned}
 D_0+D_w&\le C_{M,\xi}\delta_S^4,\qquad T_0+f^2\le C_{M,\xi}\delta_S^3,\\
 E_0&\le C_{M,\xi}\delta_S^2,\qquad \|w\|_{L^\infty}\le C_{M,\xi}\delta_S .
 \end{aligned}
\end{align}
These estimates hold uniformly wherever \eqref{eq:production-bound} fails,
since otherwise a sequence violating them would contradict the preceding argument.

Whenever \eqref{eq:production-limit} applies, \eqref{eq:production-critical}
gives a uniform bound for $w(z_{\delta_S}+\delta_S^{-2}y)/\delta_S$ and
\begin{align*}
 \int\left|\partial_y\frac{w(z_{\delta_S}+\delta_S^{-2}y)}{\delta_S}\right|^2\,dy
 &\le\delta_S^{-4}D_w\le C_{M,\xi}.
\end{align*}
The Cauchy--Schwarz inequality gives uniform $1/2$-H\"older continuity.
Thus a subsequence converges locally uniformly to the continuous representative
of $-b_*(u-R_c)$ in \eqref{eq:production-limit}.
Evaluating at $y=\delta_S^2(x_{\delta_S}(\omega)-z_{\delta_S})$ and using
dominated convergence with $\omega=R_c(y)$, we obtain
\begin{align}\label{eq:production-moments}
 \begin{aligned}
 \int_0^1\frac{w(x_{\delta_S}(\omega))}{\delta_S}\,d\omega
 &\to-b_*\int_{\RR}(u-R_c)R_c'\,dy,\\
 \int_0^1\left|\frac{w(x_{\delta_S}(\omega))}{\delta_S}\right|^p\,d\omega
 &\to b_*^p\int_{\RR}|u-R_c|^pR_c'\,dy,\qquad p=2,3 .
 \end{aligned}
\end{align}
By \eqref{eq:production-phase} and \eqref{eq:production-critical},
\begin{align*}
 \left|\int_0^1w(x_{\delta_S}(\omega))\,d\omega\right|^2
 &\lesssim T_0+\delta_S^2 E_0+f^2/k^2=O(\delta_S^3).
\end{align*}
Hence \eqref{eq:production-moments} yields
\begin{align}\label{eq:production-mean}
 \int_{\RR}(u-R_c)R_c'\,dy&=0 .
\end{align}
If $u=R_c$, then \eqref{eq:production-moments}, \eqref{eq:production-energy}
and \eqref{eq:production-direct} give $E_0=o(\delta_S^2)$ and $D_w=o(\delta_S^4)$.
Then $\|w\|_{L^\infty}\le M D_w^{1/4}=o(\delta_S)$ contradicts
$\|w\|_{L^\infty}\gtrsim A\gtrsim\delta_S$.
Since $R_c'>0$, the second moment is positive.
Dividing \eqref{eq:production-cubic} by $j\delta_S^3$ and using
\eqref{eq:production-energy} and \eqref{eq:production-moments}, we obtain
\begin{align*}
 0<\int_{\RR}|u-R_c|^2 R_c'\,dy
 &\lesssim\int_{\RR}|u-R_c|^3 R_c'\,dy
 \le\|u-R_c\|_{L^\infty}\int_{\RR}|u-R_c|^2R_c'\,dy .
\end{align*}
Cancelling the second moment gives, independently of $M,\xi$,
\begin{align}\label{eq:production-separation}
 \|u-R_c\|_{L^\infty}&\gtrsim1 .
\end{align}
If $u=R_c(\cdot-z)$, strict monotonicity and \eqref{eq:production-mean}
force $z=0$, a contradiction. This proves \eqref{eq:production-bound} in
\textup{(i)} and rules out a violating sequence with $\delta_S^4(t-t_0)\to\infty$
in \textup{(ii)}.

For $2\le s=\lim\delta_S^4(t-t_0)<\infty$, \eqref{eq:cubic-distance}
gives a shift $z\in\RR$ such that
\begin{align*}
 \|u-R_c(\cdot-z)\|_{L^\infty}&\le C_{M_i}[\log(2+s)]^{-1/4}.
\end{align*}
The profile satisfies
\begin{align}\label{eq:production-shift}
 \left|\int_{\RR}[R_c(y-z)-R_c(y)]R_c'(y)\,dy\right|
 &\gtrsim\min\{|z|,1\}.
\end{align}
Indeed, \eqref{eq:cubic-profile} gives
\begin{align*}
 R_c(1-R_c)^2&\lesssim R_c'\lesssim\min\{R_c,1-R_c\}.
\end{align*}
Integrating the bounds for the logarithmic derivatives of $R_c$ and $1-R_c$
from $0$ gives $R_c'\gtrsim1$ on $[-2,2]$.
For $|z|\le1$ the integrand has a fixed sign and its absolute value is
bounded below by a constant times $|z|$ on $[-1,1]$.
Monotonicity gives \eqref{eq:production-shift} for $|z|\ge1$.

By \eqref{eq:production-mean} and $\int_{\RR}R_c'\,dy=1$, the left side of
\eqref{eq:production-shift} is at most $\|u-R_c(\cdot-z)\|_{L^\infty}$.
For large $s$ this gives $|z|\le C_{M_i}[\log(2+s)]^{-1/4}$, whence
\begin{align*}
 \|u-R_c\|_{L^\infty}
 &\le\|u-R_c(\cdot-z)\|_{L^\infty}+|z|\|R_c'\|_{L^\infty}
 \le C_{M_i}[\log(2+s)]^{-1/4}.
\end{align*}
We choose $S_0\ge2$ independently of $M,\xi$ so that this contradicts
\eqref{eq:production-separation} for $s\ge S_0$. Every sequence with
$\delta_S^4(t-t_0)\ge S_0$ has a subsequence with limit in $[S_0,\infty]$.
This proves \eqref{eq:production-bound} on the stated time interval.

We now integrate the positive part in \textup{(ii)}.
At times when \eqref{eq:production-bound} fails, \eqref{eq:production-cubic}
and \eqref{eq:production-critical} bound it by $C_{M,\xi}\delta_S^4$.
Along any such sequence with $\delta_S^4(t-t_0)\to s\in(0,S_0]$,
we take a subsequence realizing
the upper limit and apply \eqref{eq:production-moments} and \eqref{eq:projection-range} to obtain
\begin{align*}
 \limsup_{\delta_S\to0}\frac{Lj}{\delta_S^4}
 \int_0^1|w(x_{\delta_S}(\omega))|^3\,d\omega
 &\le C\int_{\RR}|u-R_c|^3 R_c'\,dy
 \le C_{M_i}(1+s^{-3/4}).
\end{align*}
For fixed $0<\nu<S_0$, the resulting bound with twice the constant holds
uniformly for $\nu\le\delta_S^4(t-t_0)\le S_0$ at these times.
Otherwise a convergent subsequence of scaled times would contradict the upper limit.
Changing variables to $s=\delta_S^4(t-t_0)$, we deduce from \eqref{eq:production-cubic} that
\begin{align*}
 &\limsup_{\delta_S\to0}\int
 \big[\mathcal P-(1-\epsilon_0)D_0+\epsilon_0 j(AE_0+T_0+f^2)-\xi D_w\big]_+\,dt\\
 &\qquad\le C_{M,\xi}\nu+C_{M_i}\int_\nu^{S_0}(1+s^{-3/4})\,ds .
\end{align*}
For fixed $M,\xi$, we let $\nu\to0^+$ and obtain the bound
$C_{M_i}(S_0+4S_0^{1/4})$.
\end{proof}

We next estimate the perturbation of $\cent$ in the contact region and
the velocity and pressure differences at fixed $x$.
On $[s,n]$ in \eqref{eq:regional-assumption}, we take $T=n-s$, $t=s+\ell$ and set
\begin{align*}
 \Omega(t)&=[-a_-t-13,a_+t+13],\qquad
 \Omega=\{(t,x):s\le t\le n,\ x\in\Omega(t)\}.
\end{align*}
We take $\|\cdot\|$ in $L^2(\Omega)$ and, at fixed $x$, the time norm over
$\{t\in[s,n]:x\in\Omega(t)\}$. We use \eqref{eq:regional-energy} with
$Q=\cent=(V,U,\Theta,\Phi,F_c)$ and $W,P_c$ from Lemma~\ref{thm:contact}.

The superscripts $s,e$ denote the stationary solution of Lemma~\ref{thm:layer}
and its neutral limit at pressure $P$ and temperature $y$, respectively.
We define $\pi$ and $(z_1,z_2,z_3)$ by
\begin{align}
 \chem^e(P_c+\pi,\theta)&=\chem,\label{eq:joint-pressure}\\
 (z_1,z_2,z_3)&=(d,\psi,f)-(V^s,\Phi^s,F^s)(x,P_c+\pi,\theta)\nonumber\\
 &\quad+(V^s,\Phi^s,F^s)(x,P_c,\Theta).\label{eq:joint-difference}
\end{align}

\begin{lemma}\label{lem:joint-columns}
We assume \eqref{eq:regional-assumption}, \eqref{eq:absolute} and the preliminary
exterior hypotheses, including \eqref{eq:regional-slope} and \eqref{eq:strip}
on both sides. For $\amp$ sufficiently small depending on the physical data
and the compact set, we have
\begin{align*}
 &\|W(d,j,\psi,f)\|+\sup_x\|(w,\pi)(\cdot,x)\|_{L^2_t}
 +\|(z_1,z_2,z_3)\|+\|\partial_x(z_1,z_2,z_3)\|\\
 &\qquad+\|\nabla_{t,x}(\pi,j)\|+\|(u_t,\theta_t,\phi_t,E_t)\|\le C_M ,
\end{align*}
where $C_M$ is independent of $n-s$ for fixed $b$.
\end{lemma}

\begin{proof}
We allow $C$ to depend on $M,b$. As $\sizew\to0$, we have $s\to\infty$ and
$\Omega\subset\{|x|\le\nu t\}$ with $\nu$ as in Lemma~\ref{thm:contact}.
By \eqref{eq:entry-ends}, \eqref{eq:absolute} and Lemmas~\ref{thm:layer}
and~\ref{thm:contact}, we have
\begin{align}
 \|\state-\state_\infty\|_{L^\infty(\Omega)}
 +\|\cent-\state_\infty\|_{L^\infty(\Omega)}&\to0,\nonumber\\
 \sup_t\|(\state_x,E)\|_{L^2(\RR)}+\sup_t\|\cent_x\|_{L^2(\Omega(t))}&\le C .
 \label{eq:joint-uniform}
\end{align}
This also covers fixed $\leftstate$ when $b\equiv0$, since
$|\central-\leftstate|\lesssim\sizew$.
The local bounds in \eqref{eq:kappa-law}--\eqref{eq:mu-temperature} are uniform.
Since $\chem_P^e=V^e>0$ by \eqref{eq:isobar-inverse},
\eqref{eq:joint-pressure} determines $\pi$ near zero. Thus \eqref{eq:joint-difference} gives
\begin{align*}
 |\pi|+|(z_1,z_2,z_3)|&\lesssim |(d,j,\psi,f)|.
\end{align*}
Combining \eqref{eq:regional-assumption}, \eqref{eq:strip} and
\eqref{eq:contact-residuals}, we obtain
\begin{align}
 \sup_t\|\state-\cent\|_{L^2(\Omega(t))}
 +\sum_{i=\pm}\|\state-\cent\|_{L^2(\Omega_{i,1})}
 +\|(u_x,j_x,w_x)\|&\le C .\label{eq:joint-input}
\end{align}
We choose a smooth cut-off $0\le\rho_0\le1$ with bounded first derivatives,
zero within distance one of either endpoint of $\Omega(t)$ and one at
distance at least two from both.

We first assume $\|W(d,j,\psi,f)\|\le K_*$ for fixed $K_*\ge1$.
The constants below are independent of $K_*$ for sufficiently small waves
depending on $K_*$. With $J$ as in \eqref{eq:transfer-entropy}, we expand
$\theta_x=j_x+\Theta_x$ and apply \eqref{eq:joint-input},
\eqref{eq:contact-pointwise} and \eqref{eq:contact-residuals} to obtain
\begin{align}
 \begin{aligned}
 \|(|\theta^*-\theta_*|W+l(t))(d,j,\psi,f)\|
 &\le|\theta^*-\theta_*| K_*+C\|l\|_{L^2}\to0,\\
 \int_0^T\!\int_{\Omega(t)} (|\theta^*-\theta_*|W^2+l(t))|(d,j,\psi,f)|^2\,dx\,d\ell
 &\le |\theta^*-\theta_*|K_*^2+C\|l\|_{L^1}\to0,\\
 \left\|\frac{\kappa(\theta)}v\theta_x-H_c\right\|+\|J-H_c/\Theta\|&\le C .
 \end{aligned}\label{eq:joint-small}
\end{align}
On $\Omega_{i,1}$, $W\lesssim t^{-17/16}$, so
\eqref{eq:contact-residuals} and \eqref{eq:contact-pointwise} give
$\|(\Theta_x,H_c)\|_{L^2(\Omega_{i,1})}\to0$.

For small fixed $\xi>0$ in \eqref{eq:regional-slope}, we use the weight
\begin{align*}
 \varrho_\Omega(t,x)&=\exp\big(-\xi\inf_{y\in\Omega(t)}|x-y|\big),\qquad
 |g|_{\varrho_\Omega}^2=\int_0^T\!\int_\RR\varrho_\Omega |g|^2\,dx\,d\ell .
\end{align*}
\eqref{eq:regional-assumption} and \eqref{eq:regional-slope} yield
\begin{align*}
 |u_x|_{\varrho_\Omega}+|\chi_{\Omega^c}\theta_x|_{\varrho_\Omega}&\le C .
\end{align*}
Lemma~\ref{thm:poisson}\,\ref{itm:poisson-derivative} and \eqref{eq:nsp} give
\begin{align*}
 \phi_{tx}&=vE_t+Eu_x,\\
 (\varepsilon/q)E_{tx}&=\tfrac{qv}{\tau}e^{q\phi/\tau}\phi_t+(e^{q\phi/\tau}+b)u_x .
\end{align*}
Integrating $\varrho_\Omega(\phi_t E_t)_x$ and using
$|\partial_x\varrho_\Omega|\le\xi\varrho_\Omega$, we obtain for small $\xi$
\begin{align}
 |(\phi_t,E_t)|_{\varrho_\Omega}^2
 &\le C |u_x|_{\varrho_\Omega}^2\le C .\label{eq:joint-electric-time}
\end{align}

For $n-s\ge1$ we extend $H_*=\rho_0\max\{-1,\min\{1,H_c\}\}$ by zero
outside $\Omega$. For $n-s<1$ we take $H_*=0$.
On each unit interval $I\subset[s,n]$, we set $t=\inf I+\ell$.
Then \eqref{eq:contact-residuals}
and \eqref{eq:contact-pointwise} yield
\begin{align*}
 \sup_{t\in I}\|\rho_0 H_c(t)\|_{L^2(\RR)}^2
 &\le C\int_0^1\!\int_{\Omega(t)}\big(H_c^2+H_{c,t}^2\big)\,dx\,d\ell\le C .
\end{align*}
Since $|H_c-H_*|\le H_c^2+(1-\rho_0)|H_c|$ for $n-s\ge1$,
\eqref{eq:contact-residuals} gives
\begin{align}
 \|H_c-H_*\|+\|\nabla_{t,x}H_*\|+\sup_t\|H_*(t)\|_{L^2(\RR)}&\le C .
 \label{eq:joint-truncated}
\end{align}
For $n-s<1$ we use only the integral of $H_c^2$.
We define the two fluxes and the corrected volume derivative by
\begin{align*}
 D_u&=m u_x,\qquad D_h=\frac{\kappa(\theta)}v\theta_x-H_*,\\
 N_v&=v_x-\frac{v^2}{R\theta}\left(qE+\frac{R H_*}{\kappa(\theta)}\right).
\end{align*}
Then \eqref{eq:joint-uniform}, \eqref{eq:joint-small} and \eqref{eq:joint-truncated} imply
\begin{align*}
 \sup_t\|(D_u,D_h,N_v)(t)\|_{L^2(\RR)}+|(D_u,D_h)|_{\varrho_\Omega}&\le C .
\end{align*}
For every $\epsilon>0$ we claim that
\begin{align}
 \begin{aligned}
 |D_{u,x}|_{\varrho_\Omega}+|u_t|_{\varrho_\Omega}&\le C(1+|N_v|_{\varrho_\Omega}),\\
 |D_{h,x}|_{\varrho_\Omega}+|\theta_t|_{\varrho_\Omega}+|mN_{v,t}-D_{u,x}|_{\varrho_\Omega}
 &\le\epsilon |N_v|_{\varrho_\Omega}+C_\epsilon .
 \end{aligned}\label{eq:joint-flux}
\end{align}
For $\ell=u,h$, integration of $(\varrho_\Omega D_\ell^2)_x$ gives
\begin{align}
 \|\sqrt{\varrho_\Omega}D_\ell\|_{L^2_tL^\infty_x}^2
 &\le \xi |D_\ell|_{\varrho_\Omega}^2+2|D_\ell|_{\varrho_\Omega}|D_{\ell,x}|_{\varrho_\Omega}
 \le C(1+|D_{\ell,x}|_{\varrho_\Omega}).\label{eq:joint-product}
\end{align}
In terms of $D_u,D_h,N_v$, \eqref{eq:nsp} reads
\begin{align*}
 u_t&=D_{u,x}+\frac{R\theta}{v^2}N_v-\frac R{\kappa(\theta)}D_h,\\
 C_v\theta_t&=D_{h,x}+H_{*,x}+m u_x^2-pu_x .
\end{align*}
We multiply $D_{u,t}$ and $D_{h,t}$ by $\varrho_\Omega D_u/m$ and
$\varrho_\Omega vD_h/\kappa(\theta)$, respectively. Integration by parts gives
\begin{align*}
 -\int_0^T\!\int_\RR \varrho_\Omega D_{u,x}u_t\,dx\,d\ell
 &=\left[\int_\RR\frac{\varrho_\Omega D_u^2}{2m}\,dx\right]_s^n
 +\int_0^T\!\int_\RR \left(\varrho_{\Omega,x}D_u u_t-\frac{\varrho_{\Omega,t}D_u^2}{2m}
 -\frac{\varrho_\Omega m_tD_u^2}{2m^2}\right)\,dx\,d\ell,\\
 -\int_0^T\!\int_\RR \varrho_\Omega D_{h,x}\theta_t\,dx\,d\ell
 &=\left[\int_\RR\frac{\varrho_\Omega vD_h^2}{2\kappa(\theta)}\,dx\right]_s^n
 +\int_0^T\!\int_\RR \left(\varrho_{\Omega,x}D_h\theta_t-\frac{\varrho_{\Omega,t}vD_h^2}{2\kappa(\theta)}\right)\,dx\,d\ell\\
 &\quad+\int_0^T\!\int_\RR \varrho_\Omega\left[
 \left(\frac{v}{\kappa(\theta)}\right)_t
 \left(\frac{D_h^2}{2}+H_*D_h\right)
 +\frac{vD_h}{\kappa(\theta)}H_{*,t}\right]\,dx\,d\ell.
\end{align*}
We justify these integrations by even extension in time and smooth approximation
in \eqref{eq:strong}. For differences $g$ of approximations to $u_x,\theta_x$,
\eqref{eq:projection-interpolation} gives
\begin{align*}
 \|g\|_{L^4_{t,x}}^4
 &\le2\sup_t\|g(t)\|_{L^2_x}^2\|g\|_{L^2_{t,x}}\|g_x\|_{L^2_{t,x}}\to0 .
\end{align*}
We approximate $H_*$ in $H^1\cap C_tL^2_x$ with $|H_*|\le1$.
H\"older's inequality with exponents $2,4,4$ then gives convergence of the products.

Combining \eqref{eq:joint-product} with \eqref{eq:joint-truncated}, we obtain
\begin{align*}
 |m u_x^2|_{\varrho_\Omega}+|m_xu_x|_{\varrho_\Omega}
 &\le\epsilon |D_{u,x}|_{\varrho_\Omega}+C_\epsilon,\\
 \int_0^T\!\int_\RR \varrho_\Omega(|u_x|+|\theta_t|)(D_j^2+|D_j H_*|)\,dx\,d\ell
 &\le C(1+|\theta_t|_{\varrho_\Omega})(\epsilon |D_{j,x}|_{\varrho_\Omega}+C_\epsilon),\qquad j=u,h .
\end{align*}
Substituting $u_t,\theta_t$ and applying Young's inequality, we obtain
for every $\epsilon'>0$
\begin{align*}
 |D_{u,x}|_{\varrho_\Omega}^2&\le C|N_v|_{\varrho_\Omega}^2
 +\epsilon'|(D_{u,x},D_{h,x})|_{\varrho_\Omega}^2+C_{\epsilon'},\\
 |D_{h,x}|_{\varrho_\Omega}^2&\le\epsilon'|(D_{u,x},D_{h,x})|_{\varrho_\Omega}^2+C_{\epsilon'} .
\end{align*}
We add the inequalities for fixed small $\epsilon'$ and then use the second
with arbitrarily small $\epsilon'$. Differentiating $N_v$ and using
$v_t=u_x$, we find
\begin{align*}
 mN_{v,t}-D_{u,x}
 &=-m_xu_x-m\partial_t\left[\frac{v^2}{R\theta}
 \left(qE+\frac{RH_*}{\kappa(\theta)}\right)\right].
\end{align*}
Together with \eqref{eq:joint-electric-time} and \eqref{eq:joint-truncated},
this proves \eqref{eq:joint-flux}.
We extend $(\chem(\cent),U)$ across each endpoint of $\Omega(t)$
by successive reflections of the adjacent interior unit interval.
We denote the extensions by $(I_e,U_e)$ and set $I_d=\chem-I_e$, $w_e=u-U_e$.
The reflected intervals have weights bounded by a geometric sequence.
Since the endpoints have bounded speeds, \eqref{eq:contact-residuals},
\eqref{eq:contact-pointwise} and $I_e=\chem^e(P_c,\Theta)$ in $\Omega$ give
\begin{align*}
 |(I_{e,t},U_{e,t})|_{\varrho_\Omega}
 +|\chi_{\Omega^c}(I_{e,x},U_{e,x})|_{\varrho_\Omega}&\le C .
\end{align*}
At each endpoint the trace of $w$ belongs to $L^2_t$ by \eqref{eq:joint-input}.
Integrating $w_{e,x}$ in the exterior and applying Young's convolution
inequality with kernel $\chi_{\{y\ge0\}}e^{-\xi y/2}$, we obtain
\begin{align}
 \sup_t\|\sqrt{\varrho_\Omega}(w_e,I_{d,x})\|_{L^2_x}
 +|w_{e,x}|_{\varrho_\Omega}+|\chi_{\Omega^c}w_e|_{\varrho_\Omega}
 &\le C .\label{eq:joint-extension}
\end{align}
Differentiating $\chem$ and using \eqref{eq:nsp}, we obtain
\begin{align*}
 \chem_x&=v(p_x+qE)-R(1+\log v)\theta_x,\\
 p_x+qE&=-\frac{R\theta}{v^2}N_v+\frac{R}{\kappa(\theta)}D_h .
\end{align*}
In $\Omega$ we subtract the corresponding expression for $I_{e,x}$
and use \eqref{eq:contact-residuals} and \eqref{eq:joint-small}.
In the exterior we use $|\chi_{\Omega^c}\theta_x|_{\varrho_\Omega}\le C$.
Together with \eqref{eq:joint-electric-time} and \eqref{eq:joint-flux}, this gives
\begin{align}
 \left|I_{d,x}+\frac{R\theta}vN_v\right|_{\varrho_\Omega}&\le C,\nonumber\\
 |I_{d,t}|_{\varrho_\Omega}&\le\epsilon|N_v|_{\varrho_\Omega}+C_\epsilon .
 \label{eq:joint-chemical}
\end{align}
Spatial mollification and integration by parts yield
\begin{align*}
 \int_0^T\!\int_\RR \varrho_\Omega w_{e,t}I_{d,x}\,dx\,d\ell
 &=\left[\int_\RR\varrho_\Omega w_e I_{d,x}\,dx\right]_s^n
 +\int_0^T\!\int_\RR \big((\varrho_\Omega w_e)_xI_{d,t}-\varrho_{\Omega,t}w_e I_{d,x}\big)\,dx\,d\ell.
\end{align*}
The endpoint terms pass to the limit by strong continuity of $w_e$ and
weak continuity of $I_{d,x}$ in the weighted space.
Since $\varrho_{\Omega,t}=0$ in $\Omega$, \eqref{eq:joint-extension} and
\eqref{eq:joint-chemical} bound the absolute value by
$\epsilon|N_v|_{\varrho_\Omega}^2+C_\epsilon$.
Substituting $w_{e,t}=D_{u,x}-p_x-qE-U_{e,t}$ and using \eqref{eq:joint-flux},
we deduce that
\begin{align}
 \int_0^T\!\int_\RR \varrho_\Omega\frac{R^2\theta^2}{v^3}N_v^2\,dx\,d\ell
 &\le-\int_0^T\!\int_\RR \varrho_\Omega\frac{mR\theta}v N_{v,t}N_v\,dx\,d\ell
 +\epsilon|N_v|_{\varrho_\Omega}^2+C_\epsilon .\label{eq:joint-volume}
\end{align}
For $0<\ell_0<1$, the convolution $A_{\ell_0}$ defined before
Lemma~\ref{lem:equal-traces} satisfies
\begin{align*}
 \left\|A_{\ell_0}\left(\frac{mR\theta}v\right)-\frac{mR\theta}v\right\|_{L^\infty}
 &\le\sqrt{\ell_0}\sup_t\left\|\partial_x\left(\frac{mR\theta}v\right)\right\|_{L^2_x}
 \le C\sqrt{\ell_0},\\
 \left\|\sqrt{\varrho_\Omega}\,\partial_t A_{\ell_0}\left(\frac{mR\theta}v\right)\right\|_{L^2_tL^\infty_x}
 &\le C_{\ell_0}|(u_x,\theta_t)|_{\varrho_\Omega}.
\end{align*}
The second inequality uses the bounded ratio of the weights at distance at most one.
We replace the coefficient in \eqref{eq:joint-volume} by its convolution
and integrate in time. Since \eqref{eq:joint-flux} gives
$|N_{v,t}|_{\varrho_\Omega}\le C(1+|N_v|_{\varrho_\Omega})$, we obtain
\begin{align*}
 |N_v|_{\varrho_\Omega}^2
 &\le C(\xi+\sqrt{\ell_0}+\epsilon)|N_v|_{\varrho_\Omega}^2
 +C_{\ell_0}|N_v|_{\varrho_\Omega}|(u_x,\theta_t)|_{\varrho_\Omega}+C_\epsilon .
\end{align*}
We choose $\xi$, $\ell_0$ and then $\epsilon$ small.
Using \eqref{eq:joint-flux} once more, we conclude that $|N_v|_{\varrho_\Omega}\le C$.
In $\Omega$, \eqref{eq:joint-pressure} gives
\begin{align*}
 I_d&=\chem^e(P_c+\pi,\theta)-\chem^e(P_c,\Theta).
\end{align*}
Differentiating and using \eqref{eq:isobar-inverse}, \eqref{eq:joint-small}
and \eqref{eq:joint-chemical}, we obtain
\begin{align}
 \|(u_t,\theta_t,\phi_t,E_t,p_x+qE)\|+\|\nabla_{t,x}(\pi,j)\|&\le C .
 \label{eq:joint-derivatives}
\end{align}

For the stationary fields we write $\partial_x^0$ for differentiation
at fixed parameters. Lemma~\ref{thm:layer} gives
\begin{align}
 \begin{aligned}
 |(V^s-V^e,\Phi^s-\Phi^e,F^s,S^s-S^e,\Pi^s-P)|
 +|\partial_x^0(V^s,\Phi^s,F^s)|&\lesssim |b-\bg|+\HH,\\
 \big\|\,|b-\bg|+\HH\,\big\|_{L^2_x}&\lesssim\|b-\bg\|_{L^2_x},\\
 \big\|\,|b-\bg|+\HH\,\big\|_{L^\infty_x}&\lesssim\amp .
 \end{aligned}\label{eq:joint-layer}
\end{align}
The first inequality also holds after up to two parameter derivatives.
Combining \eqref{eq:joint-pressure} and \eqref{eq:joint-difference}, we find
\begin{align*}
 qz_2&=R\theta\log\frac{v}{V^s(x,P_c+\pi,\theta)}
 -R\Theta\log\frac{V}{V^s(x,P_c,\Theta)} .
\end{align*}
The two divided differences of the logarithm differ by $O(|(d,j,\psi,f)|)$.
Using \eqref{eq:contact-pointwise}, we obtain
\begin{align}
 \left|z_1-\frac{qz_2}{R\theta}
 \left(\int_0^1\frac{dr}{rv+(1-r)V^s(x,P_c+\pi,\theta)}\right)^{-1}\right|
 &\lesssim (|\theta^*-\theta_*|W+l(t))|(d,j,\psi,f)| .
 \label{eq:joint-log}
\end{align}
Differentiating \eqref{eq:joint-difference} and using \eqref{eq:nsp}
for the electric fields of both states, we obtain
\begin{align}
 \begin{aligned}
 z_{2,x}&=vz_3+F^s(x,P_c+\pi,\theta)z_1+\mathcal R_1,\\
 \frac{\varepsilon}{q}z_{3,x}
 &=(e^{q\phi/\tau}+b)z_1+V^s(x,P_c+\pi,\theta)z_2
 \int_0^1\tfrac q\tau e^{q[r\phi+(1-r)\Phi^s(x,P_c+\pi,\theta)]/\tau}\,dr+\mathcal R_2 .
 \end{aligned}\label{eq:joint-poisson}
\end{align}
Taylor's formula and the chain rule give
\begin{align*}
 |(\mathcal R_1,\mathcal R_2)|
 &\lesssim |(\pi,j)_x|+\big(|(P_c,\Theta)_x|
 +|(V,\Phi,F_c)-(V^s,\Phi^s,F^s)(x,P_c,\Theta)|\big)|(d,j,\psi,f)| .
\end{align*}
By \eqref{eq:joint-uniform}, Lemma~\ref{thm:layer} and $b\ge0$, we have
$e^{q\phi/\tau}+b\ge c>0$ uniformly for $\bg v_m\le1/2$.
Using $|F^s|\le C\amp$, we absorb the term $F^sz_1z_3$ by Young's inequality.
Integrating $\rho_0(z_2z_3)_x$ and using \eqref{eq:joint-poisson} and \eqref{eq:joint-log}, we obtain
\begin{align*}
 \int_0^T\!\int_{\Omega(t)} \rho_0|(z_1,z_2,z_3)|^2\,dx\,d\ell
 &\lesssim\int_0^T\!\int_{\Omega(t)} |\rho_{0,x}z_2z_3|\,dx\,d\ell+\|(\pi,j)_x\|^2\\
 &\quad +\|(|\theta^*-\theta_*|W+l(t))(d,j,\psi,f)\|^2\le C
\end{align*}
by \eqref{eq:joint-input}, \eqref{eq:joint-small} and \eqref{eq:joint-derivatives}.
The strips in \eqref{eq:joint-input} cover $\{\rho_0<1\}$.

To differentiate $z_1$ in \eqref{eq:joint-difference}, we use
\begin{align*}
 v_x&=\frac{qv^2E}{R\theta}+\frac{v}{\theta}\theta_x
 -\frac{v^2}{R\theta}(p_x+qE),\qquad \partial_x^0p^s+qF^s=0 .
\end{align*}
Applying \eqref{eq:contact-pointwise}, we obtain
\begin{align*}
 |z_{1,x}|&\lesssim |(z_1,z_3)|+|(\pi,j)_x|+(|\theta^*-\theta_*|W+l(t))|(d,j,\psi,f)|\\
 &\quad+|p_x+qE|+|p(\cent)_x+qF_c| .
\end{align*}
Combining \eqref{eq:joint-poisson}, \eqref{eq:joint-derivatives}
and \eqref{eq:contact-residuals} with the one-dimensional Sobolev inequality, we obtain
\begin{align}
 \|(z_1,z_2,z_3)\|+\|\partial_x(z_1,z_2,z_3)\|
 +\|(z_1,z_2,z_3)\|_{L^2_tL^\infty_x}&\le C .\label{eq:joint-stationary}
\end{align}

We remove the stationary pressure and entropy differences by setting
\begin{align*}
 \mathcal R_P&=\Pi-\Pi(\cent)-\Pi^s(x,P_c+\pi,\theta)+\Pi^s(x,P_c,\Theta),\\
 \mathcal R_S&=S-S(\cent)-S^s(x,P_c+\pi,\theta)+S^s(x,P_c,\Theta),\\
 d_n&=V^e(P_c+\pi,\theta)-V^e(P_c,\Theta)+z_1,\\
 S_n&=S^e(P_c+\pi,\theta)-S^e(P_c,\Theta)+\mathcal R_S .
\end{align*}
Taylor's formula gives
\begin{align*}
 |(\mathcal R_P,\mathcal R_S)|
 &\lesssim |(z_1,z_2,z_3)|+(|\theta^*-\theta_*|W+l(t))|(d,j,\psi,f)| .
\end{align*}
For the derivative we use
\begin{align*}
 \frac{\mathcal R_S}{R}
 &=\log\left(1+\frac{V-V^s(x,P_c,\Theta)+z_1}{V^s(x,P_c+\pi,\theta)}\right)
 -\log\left(1+\frac{V-V^s(x,P_c,\Theta)}{V^s(x,P_c,\Theta)}\right),\\
 |\partial_x(V-V^s(x,P_c,\Theta))|&\lesssim|\theta^*-\theta_*|W+l(t),
\end{align*}
where the second inequality follows by differentiating
$\chem(\cent)=\chem^e(P_c,\Theta)$ and using $\Phi_x=VF_c$.
Applying \eqref{eq:joint-layer}, we obtain
\begin{align*}
 |\mathcal R_{S,x}|&\lesssim |z_{1,x}|+|z_1|+|(\pi,j)_x|
 +(|\theta^*-\theta_*|W+l(t))|(d,j,\psi,f)| .
\end{align*}
Differentiating $d_n,S_n$ and applying \eqref{eq:joint-small},
\eqref{eq:joint-derivatives} and \eqref{eq:joint-stationary}, we conclude that
\begin{align}
 \|(\mathcal R_P,\mathcal R_S,\mathcal R_{S,x},d_{n,x},S_{n,x})\|&\le C .
 \label{eq:joint-neutral}
\end{align}
At fixed $(t,x)$ we define
\begin{align*}
 f_0(z)&=S^s(x,P_c,\Theta+z)-S^s(x,P_c,\Theta).
\end{align*}
By \eqref{eq:isobar-inverse} and \eqref{eq:joint-layer}, we have
\begin{align*}
 f_0'(z)\ge&\;\frac{C_v}{\Theta+z}-C\amp\ge c>0
\end{align*}
for small $|z|$ and $\amp$, uniformly for $\bg v_m\le1/2$. We set
\begin{align*}
 z_0&=f_0^{-1}(S-S(\cent)),\qquad
 \mathcal B_0=\int_0^{S-S(\cent)} f_0^{-1}(z)\,dz\sim z_0^2 .
\end{align*}
We have
\begin{align*}
 f_0(z_0)-f_0(j)&=S^s(x,P_c+\pi,\theta)-S^s(x,P_c,\theta)+\mathcal R_S .
\end{align*}
Differentiation and \eqref{eq:joint-layer} yield
\begin{align*}
 |z_0-j|&\lesssim|\pi|+|\mathcal R_S|,\\
 |z_{0,x}|&\lesssim|(\pi,j)_x|+|\mathcal R_{S,x}|
 +(|b-\bg|+\HH+|(P_c,\Theta)_x|)(|\pi|+|\mathcal R_S|).
\end{align*}
Combining \eqref{eq:joint-derivatives}, \eqref{eq:joint-neutral} and
\eqref{eq:joint-small}, we obtain
\begin{align}
 \|z_{0,x}\|&\le C\left(1+\sup_x\|\pi(\cdot,x)\|_{L^2_t}\right).
 \label{eq:joint-inverse}
\end{align}
Differentiating $\mathcal B_0$ and using \eqref{eq:transfer-entropy}, we obtain
\begin{align}
 \begin{aligned}
 \partial_t\mathcal B_0&=\partial_x\big[z_0(J-H_c/\Theta)\big]+\mathcal R_0,\\
 \mathcal R_0&=-z_{0,x}(J-H_c/\Theta)
 +z_0\left(\frac{m u_x^2}{\theta}+\frac{\kappa(\theta)\theta_x^2}{v\theta^2}
 -\frac{H_c\Theta_x}{\Theta^2}-\frac{\Theta S(\cent)_t-H_{c,x}}{\Theta}\right)\\
 &\quad+O\big((|\theta^*-\theta_*|W^2+l(t))z_0^2\big).
 \end{aligned}\label{eq:joint-entropy}
\end{align}
The last term comes from differentiating $f_0^{-1}$ at fixed argument.
Using $\theta_x=j_x+\Theta_x$, we find
\begin{align*}
 \left|\frac{\kappa(\theta)\theta_x^2}{v\theta^2}-\frac{H_c\Theta_x}{\Theta^2}\right|
 &\lesssim j_x^2+|\Theta_x|\left(|j_x|+
 \left|H_c-\frac{\kappa(\Theta)}V\Theta_x\right|\right)+\Theta_x^2|(d,j)|.
\end{align*}
We pair $\Theta S(\cent)_t-H_{c,x}$ in \eqref{eq:contact-residuals}
with $z_0/\Theta$ using $\sup_t\|z_0(t)\|_{L^2(\Omega(t))}$ and $\|Wz_0\|$.
Since $|z_0|\lesssim|(d,j)|$, \eqref{eq:joint-input}, \eqref{eq:joint-small}
and \eqref{eq:joint-inverse} give
\begin{align}
 \|\mathcal R_0\|_{L^1(\Omega)}
 &\le C\left(1+\sup_x\|\pi(\cdot,x)\|_{L^2_t}+\|Wz_0\|\right).
 \label{eq:joint-entropy-error}
\end{align}

We take a smooth even $B_*$ with $B_*(0)=0$ and, on $(0,\infty)$,
$B_*'\ge0$ supported in $[1/2,3]$ and equal to one on $[1,2]$.
This choice gives
\begin{align*}
 \partial_t B_*(x/\sqrt t)&=-\frac{x}{2t^{3/2}}B_*'(x/\sqrt t)
 \le-\frac1{2t}\chi_{\{\sqrt t\le |x|\le2\sqrt t\}},\\
 |\partial_x B_*(x/\sqrt t)|&\lesssim W .
\end{align*}
We integrate \eqref{eq:joint-entropy} against $\rho_0 B_*(x/\sqrt t)$.
By \eqref{eq:joint-input}, \eqref{eq:joint-small} and \eqref{eq:joint-entropy-error}, we have
\begin{align}
 \int_0^T\!\int_{\sqrt t\le |x|\le2\sqrt t} \frac{z_0^2}{t}\,dx\,d\ell
 &\le C\left(1+\sup_x\|\pi(\cdot,x)\|_{L^2_t}+\|Wz_0\|\right).
 \label{eq:joint-annulus}
\end{align}
For $x\in\Omega(t)$, the Cauchy--Schwarz inequality gives
\begin{align*}
 |z_0(t,x)|^2&\le\frac2{\sqrt t}\int_{\sqrt t}^{2\sqrt t}|z_0(t,y)|^2\,dy
 +2(|x|+2\sqrt t)\int_{\Omega(t)}|z_{0,x}|^2\,dy .
\end{align*}
Since $\int_{\Omega(t)}(|x|+2\sqrt t)W^2\,dx\le C$,
\eqref{eq:joint-inverse} and \eqref{eq:joint-annulus} yield the first inequality below.
For the second we integrate $\sup_{t\ge s}W^2$ in $x$.
\begin{align*}
 \|Wz_0\|^2&\le C\left(1+\sup_x\|\pi(\cdot,x)\|_{L^2_t}^2+\|Wz_0\|\right),\\
 \|W\pi\|^2&\le\sup_x\|\pi(\cdot,x)\|_{L^2_t}^2
 \left(\int_{|x|\le\sqrt s}\frac{dx}{s}+C\int_{|x|>\sqrt s}\frac{dx}{x^2}\right).
\end{align*}
Using \eqref{eq:joint-difference}, \eqref{eq:joint-stationary},
\eqref{eq:joint-neutral} and $|j-z_0|\lesssim|\pi|+|\mathcal R_S|$, we obtain
\begin{align}
 \|Wz_0\|+\|W(d,j,\psi,f)\|
 &\le C\left(1+\sup_x\|\pi(\cdot,x)\|_{L^2_t}\right).
 \label{eq:joint-heat}
\end{align}

We now estimate $(w,\pi)$ at fixed $x$. We set $B_p=mu_x-\mathcal R_P$.
Using \eqref{eq:nsp}, \eqref{eq:momentum-stress}, \eqref{eq:transfer-entropy}
and $\partial_x^0\Pi^s=qb_x\Phi^s$, we obtain
\begin{align}
 \begin{aligned}
 w_t&=(B_p-\pi)_x+\mathcal R_w,\qquad d_{n,t}=w_x+\mathcal R_d,\\
 S_{n,t}&=(J-H_c/\Theta)_x+\mathcal R_n .
 \end{aligned}\label{eq:joint-system}
\end{align}
By \eqref{eq:joint-layer}, differentiation of the stationary corrections gives
\begin{align}
 &\left|\mathcal R_w+U_t+p(\cent)_x+qF_c-qb_x z_2\right|
 +|\mathcal R_d+V_t-U_x|\nonumber\\
 &\quad+\left|\mathcal R_n-\frac{mu_x^2}{\theta}
 -\frac{\kappa(\theta)\theta_x^2}{v\theta^2}
 +\frac{H_c\Theta_x}{\Theta^2}+\frac{\Theta S(\cent)_t-H_{c,x}}{\Theta}\right|\nonumber\\
 &\qquad\lesssim (|b-\bg|+\HH)
 \big(|\nabla_{t,x}(\pi,j)|+|\nabla_{t,x}(P_c,\Theta)|\,|(d,j,\psi,f)|\big).
 \label{eq:joint-source}
\end{align}
We invert \eqref{eq:neutral} at fixed entropy to obtain $V^n(P,S)$ and define
\begin{align*}
 f_p(z)&=V^e(P_c,\Theta)-V^n(P_c+z,S^e(P_c,\Theta)),\\
 B_n(z)&=V^n(P_c,S^e(P_c,\Theta)+z)-V^e(P_c,\Theta).
\end{align*}
Since $S^e(P_c+\pi,\theta)-S^e(P_c,\Theta)=S_n-\mathcal R_S$,
Taylor's formula in both arguments gives
\begin{align}
 |f_p(\pi)-B_n(S_n)+d_n|
 &\lesssim |z_1|+|\mathcal R_S|+|\pi S_n| .\label{eq:joint-taylor}
\end{align}
We use the functions
\begin{align*}
 G_n&=\frac{w^2}2+\int_0^\pi f_p(z)\,dz,\qquad F_n=(B_n(S_n)-d_n)w,\\
 K_n&=f_p(\pi)B_p+wB_n'(S_n)(J-H_c/\Theta).
\end{align*}
Since $f_p'\gtrsim1$, we have $G_n\sim w^2+\pi^2$.
We use $\partial_x^0,\partial_t^0$ on $f_p,B_n$ with their scalar argument fixed.
Substituting \eqref{eq:joint-system} and cancelling $ww_x$, we find
\begin{align}
 \begin{aligned}
 (G_n)_x+(F_n)_t
 &=(K_n)_x-(f_p(\pi)-B_n(S_n)+d_n)w_t\\
 &\quad-\partial_x(f_p(\pi))B_p-\partial_x(wB_n'(S_n))(J-H_c/\Theta)\\
 &\quad+f_p(\pi)\mathcal R_w-w\mathcal R_d+wB_n'(S_n)\mathcal R_n\\
 &\quad+\int_0^\pi\partial_x^0 f_p(z)\,dz+w\partial_t^0 B_n(S_n).
 \end{aligned}\label{eq:joint-acoustic}
\end{align}
On finite intervals \eqref{eq:joint-system} and \eqref{eq:joint-source}
give locally integrable spatial derivatives of $B_p$ and $J-H_c/\Theta$,
so the product rules hold in distributions.

We introduce the weight
\begin{align*}
 W_0(t,x)&=\exp\left(\int_{-a_-t-13}^x\rho_0\mathcal B_0\,dy+\int_0^x W\,dy\right).
\end{align*}
By \eqref{eq:joint-input} and $\int_{\Omega(t)} W\,dx\le C$, we have $W_0\sim1$.
Differentiating and using \eqref{eq:joint-entropy}, \eqref{eq:joint-entropy-error}
and \eqref{eq:joint-heat}, we obtain
\begin{align}
 \begin{aligned}
 \partial_x\log W_0&=\rho_0\mathcal B_0+W,\\
 \partial_t\log W_0&=\rho_0 z_0(J-H_c/\Theta)+\mathcal R_3+\partial_t\int_0^x W\,dy,\\
 \mathcal R_3&=\int_{-a_-t-13}^x
 \big(\rho_0\mathcal R_0+\rho_{0,t}\mathcal B_0-\rho_{0,x}z_0(J-H_c/\Theta)\big)\,dy,\\
 \int_s^n\sup_{x\in\Omega(t)}|\mathcal R_3|\,dt
 &\le C\left(1+\sup_x\|\pi(\cdot,x)\|_{L^2_t}\right).
 \end{aligned}\label{eq:joint-weight}
\end{align}
Since $|x|\lesssim t$ on $\Omega$, we have
\begin{align}
 W^{-1}\left|\partial_t\int_0^x W\,dy\right|^2
 &=\frac{x^2}{4t^{5/2}}(1+|x|/\sqrt t)^{-9/8}\le Ct^{-17/16}.
 \label{eq:joint-weight-time}
\end{align}

We take any translate $\Lambda$ of a fixed smooth increasing step
on $[0,1]$ with positive derivative on $[1/4,3/4]$.
Using \eqref{eq:joint-layer} and $|z_0-j|\lesssim|\pi|+|\mathcal R_S|$, we obtain
\begin{align*}
 |S_n|&\lesssim |z_0|+(|b-\bg|+\HH)(|\pi|+|\mathcal R_S|).
\end{align*}
On $\{\rho_0=1\}$ we use $\mathcal B_0\sim z_0^2$ and on the remaining strips
we use \eqref{eq:joint-input}. Since $\|\pi\|_{L^\infty(\Omega)}\to0$,
\eqref{eq:joint-weight} and \eqref{eq:joint-neutral} imply
\begin{align}
 \int_0^T\!\int_{\Omega(t)} \rho_0\Lambda S_n^2\pi^2\,dx\,d\ell
 &\le C\int_0^T\!\int_{\Omega(t)} \rho_0(\Lambda W_0)_x G_n\,dx\,d\ell
 +C+\epsilon_1\sup_x\|\pi(\cdot,x)\|_{L^2_t}^2 .
 \label{eq:joint-mixed}
\end{align}
We integrate \eqref{eq:joint-acoustic} against $\rho_0\Lambda W_0$.
The endpoints and the derivatives of $\rho_0$ contribute at most $C$
by \eqref{eq:joint-input}, \eqref{eq:joint-small} and \eqref{eq:joint-neutral}.
Since $|F_n|\lesssim |w|(|S_n|+|d_n|)$, \eqref{eq:joint-weight} and
\eqref{eq:joint-weight-time} give
\begin{align*}
 &\int_0^T\!\int_{\Omega(t)} \rho_0\big((\Lambda W_0)_x |K_n|+\Lambda|W_{0,t}F_n|\big)\,dx\,d\ell\\
 &\qquad\le \epsilon\int_0^T\!\int_{\Omega(t)} \rho_0(\Lambda W_0)_xG_n\,dx\,d\ell
 +C_\epsilon\left(1+\sup_x\|\pi(\cdot,x)\|_{L^2_t}\right).
\end{align*}
Indeed, $(\Lambda W_0)_x\gtrsim\Lambda(\rho_0 z_0^2+W)$ and we have
\begin{align*}
 \|B_p\|+\|J-H_c/\Theta\|+\sup_t\|(S_n,d_n)(t)\|_{L^2(\Omega(t))}&\le C .
\end{align*}
By \eqref{eq:joint-taylor}, \eqref{eq:joint-mixed} and \eqref{eq:joint-derivatives}, we have
\begin{align*}
 &\int_0^T\!\int_{\Omega(t)} \rho_0\Lambda W_0|(f_p(\pi)-B_n(S_n)+d_n)w_t|\,dx\,d\ell\\
 &\qquad\le \epsilon\int_0^T\!\int_{\Omega(t)} \rho_0(\Lambda W_0)_xG_n\,dx\,d\ell
 +C_\epsilon+\epsilon_1\sup_x\|\pi(\cdot,x)\|_{L^2_t}^2 .
\end{align*}
For the other derivatives in \eqref{eq:joint-acoustic} we use
\begin{align*}
 |\partial_x(f_p(\pi))|+|\partial_x(wB_n'(S_n))|
 &\lesssim |(\pi,w,S_n)_x|+|(P_c,\Theta)_x|\,|(w,\pi)|,\\
 \left|\int_0^\pi\partial_x^0 f_p(z)\,dz\right|+|w\partial_t^0 B_n(S_n)|
 &\lesssim |(P_c,\Theta)_x|\pi^2+|(P_c,\Theta)_t||w S_n|.
\end{align*}
By \eqref{eq:contact-pointwise}, \eqref{eq:joint-small} and $\|WS_n\|\le CK_*$,
the last line contributes at most
$\epsilon_1(1+\int_0^T\!\int_{\Omega(t)} \rho_0(\Lambda W_0)_xG_n\,dx\,d\ell)$.
For the first line and the terms in \eqref{eq:joint-source}, we use
\begin{align*}
 \int_0^T\!\int_{\Omega(t)} \rho_0\Lambda (|\theta^*-\theta_*|W+l(t))^2|(w,\pi)|^2\,dx\,d\ell
 &\le C+C\int_0^T\!\int_{\Omega(t)} \rho_0(\Lambda W_0)_xG_n\,dx\,d\ell,\\
 \|(|b-\bg|+\HH)(w,\pi)\|&\le C\sup_x\|(w,\pi)(\cdot,x)\|_{L^2_t},\\
 \int_0^T\!\int_{\Omega(t)} |b_x z_2\pi|\,dx\,d\ell
 &\le\|b_x\|_{L^1}\|z_2\|_{L^2_tL^\infty_x}\sup_x\|\pi(\cdot,x)\|_{L^2_t}.
\end{align*}
We pair the terms in \eqref{eq:contact-residuals} with $w,\pi$ using
\eqref{eq:joint-input} and $W^2\lesssim W$.
For the quadratic terms we use $\|w\|_{L^\infty}$ and \eqref{eq:joint-small}.
Young's inequality, \eqref{eq:joint-stationary} and \eqref{eq:joint-neutral}
then give, after absorption,
\begin{align}
 \int_0^T\!\int_{\Omega(t)} \rho_0(\Lambda W_0)_xG_n\,dx\,d\ell
 &\le C\left(1+\sup_x\|(w,\pi)(\cdot,x)\|_{L^2_t}\right)
 +\epsilon_1\sup_x\|(w,\pi)(\cdot,x)\|_{L^2_t}^2 .
 \label{eq:joint-step}
\end{align}

For fixed $x$ we choose the step starting at $x-1/2$.
If $x\in\Omega(t)$ lies at distance at least three from both endpoints,
$\rho_0=1$ and $\Lambda'\gtrsim1$ on $[x-1/4,x+1/4]$.
The Sobolev inequality there and \eqref{eq:joint-step} give the interior
contribution. Near either endpoint we use the same inequality on a unit
interval in $\Omega_{i,1}(t)$. Thus \eqref{eq:joint-input} and
\eqref{eq:joint-derivatives} yield
\begin{align*}
 \sup_x\|(w,\pi)(\cdot,x)\|_{L^2_t}^2
 &\le C\left(1+\sup_x\|(w,\pi)(\cdot,x)\|_{L^2_t}\right)
 +\epsilon_1\sup_x\|(w,\pi)(\cdot,x)\|_{L^2_t}^2 .
\end{align*}
Absorption and \eqref{eq:joint-heat} give $\|W(d,j,\psi,f)\|\le C_*$
independently of $K_*$. We fix $K_*=2C_*+2$.
Since the norm on $[s,t]$ is continuous and vanishes at $t=s$,
it cannot reach $K_*$. This completes the proof.
\end{proof}

We now estimate the energy and dissipation in \eqref{eq:regional-total}.

\begin{lemma}\label{thm:joint}
We assume that a strong solution of \eqref{eq:nsp} on $[s,n]$ satisfies
\eqref{eq:absolute} and \eqref{eq:regional-assumption}.
For $i=\pm$, we assume the exterior hypotheses of Lemma~\ref{lem:joint-columns},
including the second estimate in \eqref{eq:persistence} on $\Omega_i$,
\eqref{eq:regional-slope} and \eqref{eq:strip}. We further assume \eqref{eq:side}.
Then there exist $\delta_*>0$ and $C_1\ge1$ such that for $\amp\le\delta_*$ we have
\begin{align}
 L(n)+\int_s^n\mathcal D_0(t)\,dt&\le C_1(1+L(s))+\epsilon_1 .
 \label{eq:regional-bound}
\end{align}
The constant $\delta_*$ depends only on the physical data, the compact set,
the local transport bounds and an upper bound for $\|b-\bg\|_{L^2}$.
For $\bg v_m\le1/2$, we can choose $\delta_*$ uniformly in $\bg$.
The constant $C_1$ depends only on $c_0,C_0$ in \eqref{eq:side} and the
bounds for energy equivalence and dissipation. In particular, $C_1$ is
independent of $M$, $n-s$ and the wave strengths.
For fixed $b$, \eqref{eq:regional-bound} holds uniformly on all
$[s,r]\subset[s,n]$ satisfying the same hypotheses.
\end{lemma}

\begin{proof}
For $\bg\ge0$, we first consider the stationary solution of
Lemma~\ref{thm:layer} with neutral density $r_e>\bg$ and temperature $T$
in the given compact set. We denote its density by $r=1/V^s$ and
spatial derivatives by primes. We take $\kappa_s>0$ constant and
$\mu_s$ Lipschitz in $r$, with $\kappa_s,\mu_s$ in a fixed compact subset of $(0,\infty)$.

For $\Re\Lambda=0$ and $\Lambda\ne0$, we consider
$(\hat d,\hat u,\hat z,\hat\phi,\hat E)\in H^1(\RR;\mathbb C^5)$ satisfying
\begin{align}
 \Lambda\hat d&=\hat u',\notag\\
 \Lambda\hat u&=(r\mu_s\hat u'+RT r^2\hat d-Rr\hat z)'-\hat E,\notag\\
 \Lambda C_v\hat z&=(\kappa_s r\hat z')'-RT r\hat u',\notag\\
 \hat\phi'&=\hat E/r-RT r'\hat d,\notag\\
 \hat E'&=\frac{q^2}{\varepsilon}\left((e^{q\Phi^s/\tau}+b)\hat d+
 \frac{e^{q\Phi^s/\tau}}{\tau r}\hat\phi\right)
 \label{eq:joint-mode}
\end{align}
where $\hat\phi$ and $\hat E$ denote the perturbations of $q\phi$ and $qE$.
We prove that \eqref{eq:joint-mode} admits only the zero solution.
Lemma~\ref{thm:layer} and \eqref{eq:joint-layer} give
\begin{align}
 |r-r_e|+|r'|+|e^{q\Phi^s/\tau}+b-r_e|&\lesssim |b-\bg|+\HH .
 \label{eq:joint-layer-mode}
\end{align}
For $0\le\bg\le r_e/2$ and $\amp\le1$, Lemma~\ref{thm:layer} gives
\begin{align*}
 r\sim1,\qquad e^{q\Phi^s/\tau}=&\;(r_e-\bg)(r_e/r)^{RT/\tau}\sim1,\qquad
 \frac{r_e}{r_e-\bg}\le2 .
\end{align*}
Thus the bounds in \eqref{eq:joint-layer-mode} are uniform in $\bg$.
Multiplying the third equation in \eqref{eq:joint-mode} by $\overline{\hat z}$
and integrating by parts, we obtain
\begin{align*}
 \Lambda C_v\|\hat z\|_{L^2}^2+\kappa_s\int_\RR r|\hat z'|^2\,dx
 &=-\Lambda RT\int_\RR r\hat d\,\overline{\hat z}\,dx .
\end{align*}
Taking real and imaginary parts and applying the Cauchy--Schwarz inequality, we have
\begin{align*}
 \|\hat z\|_{L^2}+|\Lambda|^{-1/2}\|\hat z'\|_{L^2}&\le C\|\hat d\|_{L^2}.
\end{align*}
Eliminating $\hat E$ from \eqref{eq:joint-mode}, we obtain
\begin{align}
 -(r\hat\phi')'+\frac{q^2e^{q\Phi^s/\tau}}{\varepsilon\tau r}\hat\phi
 &=-\frac{q^2}{\varepsilon}(e^{q\Phi^s/\tau}+b)\hat d+(RT rr'\hat d)' .
 \label{eq:joint-electric}
\end{align}
Testing \eqref{eq:joint-electric} against $\overline{\hat\phi}$ and using
\eqref{eq:joint-layer-mode} and the Cauchy--Schwarz inequality, we have
\begin{align}
 \|\hat\phi\|_{H^1}+\|\hat E\|_{L^2}&\le C\|\hat d\|_{L^2},\notag\\
 \left|\Im\int_\RR (e^{q\Phi^s/\tau}+b)\hat\phi\,\overline{\hat d}\,dx\right|
 &\le C\|r'\hat d\|_{L^2}\|\hat\phi'\|_{L^2},\notag\\
 \|\hat E-(r\hat\phi)'\|_{L^2}
 &\le C\amp\|\hat d\|_{L^2}.
 \label{eq:joint-electric-test}
\end{align}
We assume that the solution is nonzero and normalize it by
$\|\hat d\|_{L^2}+\|\hat u\|_{L^2}=1$.

For $|\Lambda|\ge\omega_0>0$, we test the second equation in
\eqref{eq:joint-mode} against $\overline{\hat u}$. Taking imaginary parts
and using \eqref{eq:joint-electric-test}, we obtain
\begin{align*}
 |\Lambda|\|\hat u\|_{L^2}^2
 &\le C|\Lambda|\|\hat d\|_{L^2}^2+C\|\hat d\|_{L^2}\|\hat u\|_{L^2}.
\end{align*}
Young's inequality gives $\|\hat u\|_{L^2}\le C_{\omega_0}\|\hat d\|_{L^2}$.
Integrating by parts and using \eqref{eq:joint-layer-mode}
and \eqref{eq:joint-electric-test}, we obtain
\begin{align*}
 -\Re\int_\RR\hat E\,\overline{\hat u}\,dx
 &=\Re\int_\RR(e^{q\Phi^s/\tau}+b)\hat\phi\,\overline{\Lambda\hat d}\,dx\\
 &\quad+\Re\int_\RR(r-e^{q\Phi^s/\tau}-b)\hat\phi\,\overline{\Lambda\hat d}\,dx
 -\Re\int_\RR(\hat E-(r\hat\phi)')\overline{\hat u}\,dx\\
 &\le C_{\omega_0}\amp(1+|\Lambda|)\|\hat d\|_{L^2}^2 .
\end{align*}
Testing the second and third equations in \eqref{eq:joint-mode} against
$\overline{\hat u}$ and $\overline{\hat z}/T$, respectively, and adding
the real parts, we have
\begin{align}
 \int_\RR\left(r\mu_s|\hat u'|^2+\frac{\kappa_s r}{T}|\hat z'|^2\right)dx
 &=-\Re\int_\RR\hat E\,\overline{\hat u}\,dx\notag\\
 &\le C_{\omega_0}\amp(1+|\Lambda|)\|\hat d\|_{L^2}^2 .
 \label{eq:joint-high}
\end{align}

For $0<|\Lambda|\le1$, we set
\begin{align*}
 \widehat p&=(RT r+\Lambda\mu_s)\hat d-R(1+\log(r/r_e))\hat z-\hat\phi .
\end{align*}
Substituting $\hat\phi'$ from \eqref{eq:joint-mode}, we obtain
\begin{align}
 \widehat p'&=\frac{\Lambda}{r}(\hat u-\mu_s r'\hat d)-R\log(r/r_e)\hat z' .
 \label{eq:joint-pprime}
\end{align}
We take $(d^0,\phi^0)$ satisfying
\begin{align*}
 RT r_e d^0-\phi^0&=\widehat p+R\hat z,\qquad
 r_e d^0+\frac{r_e-\bg}{\tau r_e}\phi^0=0 .
\end{align*}
We first show that
\begin{align}
 &\|(\hat d-d^0,\hat\phi-\phi^0,\hat E,r'\hat d)\|_{L^2}\notag\\
 &\qquad\le C\left(\|b-\bg\|_{L^2}\|(\widehat p,\hat z)\|_{L^\infty}
 +|\Lambda|+\|\hat z'\|_{L^2}\right).\label{eq:joint-quasistatic}
\end{align}
Subtracting the equations for $(d^0,\phi^0)$ from the equation for
$\widehat p$ and \eqref{eq:joint-electric}, respectively, we obtain
\begin{align}
 RT r_e(\hat d-d^0)-(\hat\phi-\phi^0)
 &=RT(r_e-r)\hat d-\Lambda\mu_s\hat d+R\log(r/r_e)\hat z,\notag\\
 -\frac{\varepsilon}{q^2}\big(r(\hat\phi-\phi^0)'\big)'
 +\frac{r_e-\bg}{\tau r_e}(\hat\phi-\phi^0)+r_e(\hat d-d^0)
 &=\frac{\varepsilon}{q^2}\big(r(\phi^0)'+RT rr'\hat d\big)'\notag\\
 &\quad+\left(\frac{r_e-\bg}{\tau r_e}
 -\frac{e^{q\Phi^s/\tau}}{\tau r}\right)\hat\phi\notag\\
 &\quad+(r_e-e^{q\Phi^s/\tau}-b)\hat d .
 \label{eq:modes-errors}
\end{align}
By \eqref{eq:joint-pprime} and the normalization, we have
\begin{align*}
 \|\widehat p\|_{L^2}&\le C,\qquad
 \|(\phi^0)'\|_{L^2}\le C(|\Lambda|+\|\hat z'\|_{L^2}).
\end{align*}
Eliminating $\hat d-d^0$ in \eqref{eq:modes-errors}, we obtain the
coefficient $(r_e-\bg)/(\tau r_e)+1/(RT)>0$ of $\hat\phi-\phi^0$.
Testing against $\overline{\hat\phi-\phi^0}$ and applying
\eqref{eq:joint-layer-mode} and Young's inequality, we have
\begin{align*}
 \|\hat\phi-\phi^0\|_{H^1}+\|\hat d-d^0\|_{L^2}
 &\le C\left(\|b-\bg\|_{L^2}\|(\widehat p,\hat z)\|_{L^\infty}
 +|\Lambda|+\|\hat z'\|_{L^2}\right)\\
 &\quad+C\amp\|(\hat d-d^0,\hat\phi-\phi^0)\|_{L^2}.
\end{align*}
Absorbing the last term and using \eqref{eq:joint-mode}, we obtain
\eqref{eq:joint-quasistatic}.

To eliminate $\widehat p$ from $C_v\hat z+RT r_e d^0$, we set
\begin{align*}
 \widetilde z&=\hat z+\frac{RT r_e^2}{C_v c^2(1/r_e,T)}\widehat p .
\end{align*}
By \eqref{eq:neutral} and the equations for $(d^0,\phi^0)$, we have
\begin{align*}
 d^0&=\frac{\widehat p+R\hat z}{r_e(RT+\tau r_e/(r_e-\bg))},\\
 C_v\hat z+RT r_e d^0
 &=\left(C_v+\frac{R^2T}{RT+\tau r_e/(r_e-\bg)}\right)\widetilde z .
\end{align*}
Substituting these identities into \eqref{eq:joint-mode} and using
\eqref{eq:joint-pprime}, we obtain
\begin{align}
 -(\kappa_s r\widetilde z')'
 +\Lambda\left(C_v+\frac{R^2T}{RT+\tau r_e/(r_e-\bg)}\right)\widetilde z
 &=-\Lambda RT(r\hat d-r_e d^0)
 -\frac{RT r_e^2}{C_v c^2(1/r_e,T)}(\kappa_s r\widehat p')',\notag\\
 r\widehat p'&=\Lambda\hat u-\Lambda\mu_s r'\hat d
 -Rr\log(r/r_e)\hat z' .
 \label{eq:modes-thermal}
\end{align}
Substituting $(\Lambda\hat u)'=\Lambda^2\hat d$ into \eqref{eq:modes-thermal},
we test the first equation against $\overline{\widetilde z}$.
Taking real and imaginary parts and applying the Cauchy--Schwarz inequality, we obtain
\begin{align}
 \|(\widetilde z,|\Lambda|^{-1/2}\widetilde z')\|_{L^2}
 &\le C\big(\|r\hat d-r_e d^0\|_{L^2}+|\Lambda|
 +|\Lambda|^{1/2}\|r'\hat d\|_{L^2}\big)\notag\\
 &\quad+C|\Lambda|^{-1/2}\|\log(r/r_e)\hat z'\|_{L^2}.
 \label{eq:joint-temperature}
\end{align}
Substituting \eqref{eq:joint-pprime} into $\widetilde z'$, we obtain
\begin{align}
 \left(1-\frac{R^2T r_e^2\log(r/r_e)}{C_v c^2(1/r_e,T)}\right)\hat z'
 &=\widetilde z'-\frac{RT r_e^2\Lambda}{C_v c^2(1/r_e,T)r}(\hat u-\mu_s r'\hat d).
 \label{eq:joint-zprime}
\end{align}
For small $\amp$, \eqref{eq:joint-layer-mode} gives a lower bound
of $1/2$ for the coefficient of $\hat z'$.
By \eqref{eq:joint-zprime} and the Sobolev inequality, we have
\begin{align*}
 \|\hat z'\|_{L^2}
 &\le C(\|\widetilde z'\|_{L^2}+|\Lambda|),\\
 \|\log(r/r_e)\hat z'\|_{L^2}
 &\le C\amp\|\widetilde z'\|_{L^2}
 +C|\Lambda|\big(\|b-\bg\|_{L^2}\|\hat u\|_{L^\infty}+\amp\|r'\hat d\|_{L^2}\big),\\
 \|\hat z\|_{L^\infty}
 &\le C\|\widehat p\|_{L^\infty}
 +C|\Lambda|^{1/4}\|(\widetilde z,|\Lambda|^{-1/2}\widetilde z')\|_{L^2}.
\end{align*}
Combining \eqref{eq:joint-quasistatic} with \eqref{eq:joint-temperature}, we obtain
\begin{align*}
 \|(\widetilde z,|\Lambda|^{-1/2}\widetilde z')\|_{L^2}
 &\le C(\|(\hat u,\widehat p)\|_{L^\infty}+|\Lambda|)\\
 &\quad+C(\amp+|\Lambda|^{1/4})\|(\widetilde z,|\Lambda|^{-1/2}\widetilde z')\|_{L^2}.
\end{align*}
The constant $C$ may depend on the upper bound for $\|b-\bg\|_{L^2}$.
By \eqref{eq:joint-layer-mode} and \eqref{eq:joint-zprime}, we can take the same
$C$ for $0\le\bg\le r_e/2$.
For $C(\amp+|\Lambda|^{1/4})\le1/2$, we absorb the last term and use
\eqref{eq:joint-quasistatic} to obtain
\begin{align}
 &\|(\widetilde z,|\Lambda|^{-1/2}\widetilde z',\hat E,r'\hat d)\|_{L^2}
 +\left\|\hat d-\frac{r_e\widehat p}{c^2(1/r_e,T)}\right\|_{L^2}
 +\left\|\hat\phi+\frac{\tau r_e^3\widehat p}{(r_e-\bg)c^2(1/r_e,T)}\right\|_{L^2}\notag\\
 &\qquad\le C(\|(\hat u,\widehat p)\|_{L^\infty}+|\Lambda|).
 \label{eq:joint-approx}
\end{align}

By \eqref{eq:joint-mode}, \eqref{eq:joint-pprime} and $\Re\Lambda=0$, we have
\begin{align}
 &\frac12\partial_x\left(|\hat u|^2+\frac{r_e^2}{c^2(1/r_e,T)}|\widehat p|^2\right)\notag\\
 &\quad=\Re\left[\Lambda\left(\hat d-\frac{r_e\widehat p}{c^2(1/r_e,T)}\right)\overline{\hat u}
 +\frac{r_e^2}{c^2(1/r_e,T)}
 \left(\widehat p'-\frac{\Lambda\hat u}{r_e}\right)\overline{\widehat p}\right].
 \label{eq:joint-amplitudes}
\end{align}
Integrating \eqref{eq:joint-amplitudes} over $(-\infty,x]$ and applying
the Cauchy--Schwarz inequality with \eqref{eq:joint-layer-mode},
\eqref{eq:joint-zprime} and \eqref{eq:joint-approx}, we obtain
\begin{align*}
 \|(\hat u,\widehat p)\|_{L^\infty}^2
 &\le C|\Lambda|(\|(\hat u,\widehat p)\|_{L^\infty}+|\Lambda|)
 +C\|\log(r/r_e)\widehat p\|_{L^2}\|\hat z'\|_{L^2}\\
 &\le C|\Lambda|(\|(\hat u,\widehat p)\|_{L^\infty}+|\Lambda|)
 +C|\Lambda|^{1/2}\|(\hat u,\widehat p)\|_{L^\infty}^2 .
\end{align*}
Young's inequality gives $\|(\hat u,\widehat p)\|_{L^\infty}\le C|\Lambda|$.
Thus \eqref{eq:joint-approx} and \eqref{eq:joint-zprime} imply
\begin{align}
 \|(\hat z',\widehat p',\hat\phi')\|_{L^2}
 +\|(|b-\bg|+\HH)(\hat d,\hat z,\hat\phi,\widehat p,\hat u)\|_{L^2}
 &\le C|\Lambda|,\notag\\
 \left\|\hat z'+\frac{RT r_e^2\Lambda\hat u}
 {r(C_v c^2(1/r_e,T)-R^2T r_e^2\log(r/r_e))}\right\|_{L^2}
 &\le C|\Lambda|^{3/2}.
 \label{eq:joint-mode-small}
\end{align}

Using $\Re\Lambda=0$ and \eqref{eq:joint-mode-small}, we obtain
\begin{align*}
 \left|\Re\int_\RR\log(r/r_e)\hat z'\overline{\hat u}\,dx\right|
 &\le C|\Lambda|^{3/2}\|\log(r/r_e)\hat u\|_{L^2}\le C|\Lambda|^{5/2}.
\end{align*}
By \eqref{eq:joint-approx}, \eqref{eq:joint-mode-small} and
the Cauchy--Schwarz inequality, we have
\begin{align*}
 \left|\Lambda\int_\RR\frac{\mu_s r'}r
 \left(\hat d-\frac{r_e\widehat p}{c^2(1/r_e,T)}\right)\overline{\hat u}\,dx\right|
 &\le C|\Lambda|^2\|r'\hat u\|_{L^2}\le C|\Lambda|^3 .
\end{align*}
Integrating by parts, we get
\begin{align*}
 \left|\int_\RR \frac{\mu_s r'}r\widehat p\,\overline{\hat u}\,dx\right|
 &=\left|\int_\RR\left(\int_{r_e}^r\frac{\mu_s(y)}y\,dy\right)
 (\widehat p\,\overline{\hat u})'\,dx\right|\\
 &\le C\|b-\bg\|_{L^2}\|(\hat u,\widehat p)\|_{L^\infty}
 \|(\widehat p',\hat u')\|_{L^2}\le C|\Lambda|^2 .
\end{align*}
Multiplying \eqref{eq:joint-pprime} by $\overline{\hat u}$ and
integrating by parts, we obtain
\begin{align}
 \left|\Re\int_\RR \widehat p\,\overline{\hat u'}\,dx\right|
 &\le C|\Lambda|^{5/2}.\label{eq:joint-pairing}
\end{align}
Subtracting the real multiples of $\widehat p$ in \eqref{eq:joint-approx}
and applying \eqref{eq:joint-mode-small} and the Cauchy--Schwarz inequality,
we obtain
\begin{align*}
 \left|\Im\int_\RR (1+\log(r/r_e)-r/r_e)\hat z\,\overline{\hat d}\,dx\right|
 &\le C|\Lambda|^2,\\
 \left|\Im\int_\RR (e^{q\Phi^s/\tau}+b-r_e)\hat\phi\,\overline{\hat d}\,dx\right|
 &\le C|\Lambda|^2 .
\end{align*}
Combining the second estimate with \eqref{eq:joint-electric-test}, we have
\begin{align*}
 \left|\Im\int_\RR\hat\phi\,\overline{\hat d}\,dx\right|
 &\le C\|r'\hat d\|_{L^2}\|\hat\phi'\|_{L^2}+C|\Lambda|^2\le C|\Lambda|^2 .
\end{align*}
Testing the third equation in \eqref{eq:joint-mode} against $\overline{\hat z}/(Tr_e)$
and expanding $\widehat p$, we obtain
\begin{align*}
 \Re\int_\RR \widehat p\,\overline{\hat u'}\,dx
 &=|\Lambda|^2\int_\RR \mu_s|\hat d|^2\,dx
 -\frac R{r_e}\Re\int_\RR r\hat z\,\overline{\hat u'}\,dx+O(|\Lambda|^3)\\
 &=|\Lambda|^2\int_\RR \mu_s|\hat d|^2\,dx
 +\frac{\kappa_s}{Tr_e}\int_\RR r|\hat z'|^2\,dx+O(|\Lambda|^3).
\end{align*}
Hence \eqref{eq:joint-pairing} gives $\|\hat d\|_{L^2}^2\le C|\Lambda|^{1/2}$.
Pairing \eqref{eq:joint-pprime} with $\overline{\hat u}$ and integrating by parts,
we deduce from \eqref{eq:joint-mode-small} that
\begin{align*}
 |\Lambda|\int_\RR \frac{|\hat u|^2}r\,dx
 &\le |\Lambda|\|\widehat p\|_{L^2}\|\hat d\|_{L^2}+C|\Lambda|^2 .
\end{align*}
By $\|\widehat p\|_{L^2}\le C$, we have
\begin{align*}
 1&=\|\hat d\|_{L^2}+\|\hat u\|_{L^2}\le C|\Lambda|^{1/8}
 \qquad(0<|\Lambda|\le\omega_0).
\end{align*}
We choose $\omega_0$ so small that $C\omega_0^{1/8}<1$.
For $|\Lambda|\ge\omega_0$, \eqref{eq:joint-high} gives
\begin{align*}
 |\Lambda|^2\|\hat d\|_{L^2}^2
 &=\|\hat u'\|_{L^2}^2
 \le C_{\omega_0}\amp(1+|\Lambda|)\|\hat d\|_{L^2}^2 .
\end{align*}
Since $|\Lambda|^2/(1+|\Lambda|)\ge\omega_0^2/(1+\omega_0)$, we take
$C_{\omega_0}\amp<\omega_0^2/(1+\omega_0)$. Then $\hat d=\hat u=0$,
contrary to the normalization. Thus \eqref{eq:joint-mode} has only the zero solution.
The choices of $\omega_0$ and the amplitude threshold are independent of $\|b_x\|_{L^1}$
and uniform for $0\le\bg\le r_e/2$.

For fixed $b$ satisfying \eqref{eq:background}, we next estimate the term involving $b_x$.
We evaluate the stationary fields at $(p^m,T)$ with $T=\theta^C(0)$
unless otherwise indicated. We denote the temperature and pressure
derivatives by subscripts $y,P$, respectively, and set
\begin{align*}
 (\tilde d,\tilde\psi,\tilde f)&=(d,\psi,f)-(V^s,\Phi^s,F^s)(x,P_c,\theta)
 +(V^s,\Phi^s,F^s)(x,P_c,\Theta).
\end{align*}
Combining \eqref{eq:joint-difference} with \eqref{eq:joint-layer}, we obtain
\begin{align*}
 |(\tilde d,\tilde\psi)-(z_1,z_2)|&\lesssim|\pi|,\\
 |\tilde f-z_3|+|\partial_x(\tilde f-z_3)|
 &\lesssim (|b-\bg|+\HH)\big(|\pi|+|\pi_x|+|\pi|(|j_x|+|(P_c,\Theta)_x|)\big).
\end{align*}
The chain rule, Lemma~\ref{lem:joint-columns}, \eqref{eq:joint-small}
and \eqref{eq:joint-stationary} yield
\begin{align}
 &\sup_x\|(\tilde d,\tilde\psi,w)(\cdot,x)\|_{L^2_t}
 +\|(\tilde f,\tilde f_x,j_t,j_x,w_t,w_x,\tilde d_t,\tilde\psi_t)\|
 \le C .\label{eq:joint-thermal}
\end{align}
We define the correction
\begin{align*}
 \mathcal B_T
 &=\big(\Pi^s(x,P_c,\theta)-\Pi^s(x,P_c,\Theta)\big)\tilde d\\
 &\quad+\int_0^j\big(\Pi^s(x,P_c,\Theta+z)-\Pi^s(x,P_c,\Theta)\big)
                 V_y^s(x,P_c,\Theta+z)\,dz .
\end{align*}
By $\Pi^e=P$ and \eqref{eq:joint-layer}, we have $|\Pi_y^s|\lesssim|b-\bg|+\HH$.
Using $\partial_x^0\Pi^s=qb_x\Phi^s$ and differentiating $\mathcal B_T$, we obtain
\begin{align}
 &\partial_x\big(\Pi^s(x,P_c,\theta)-\Pi^s(x,P_c,\Theta)\big)\notag\\
 &\quad=qb_x(\psi-\tilde\psi)+\Pi_y^s(x,P_c,\theta)j_x
 +O\big((|b-\bg|+\HH)|(P_c,\Theta)_x|\,|j|\big),\notag\\
 &\partial_t\mathcal B_T
 =\big(\Pi^s(x,P_c,\theta)-\Pi^s(x,P_c,\Theta)\big)(u_x-V_t)\notag\\
 &\qquad+\Pi_y^s(x,P_c,\theta)\tilde d\,j_t
 +O\big((|b-\bg|+\HH)|(P_c,\Theta)_t||j|(|j|+|d|)\big).
 \label{eq:central-correction}
\end{align}
Multiplying the first identity in \eqref{eq:central-correction} by $\zeta w$,
integrating by parts and using the second identity, we obtain
\begin{align}
 \int_0^{n-s}\!\int_{\Omega(t)} \zeta qb_x\psi w\,dx\,d\ell
 &=\int_0^{n-s}\!\int_{\Omega(t)} \zeta\big(qb_x\tilde\psi w+
 \Pi_y^s(x,P_c,\theta)(\tilde d\,j_t-wj_x)\big)\,dx\,d\ell+\epsilon_1 .
 \label{eq:joint-work}
\end{align}
By \eqref{eq:joint-small}, \eqref{eq:joint-layer} and
\eqref{eq:joint-thermal}, we have
\begin{align*}
 \|(|b-\bg|+\HH)w\|&\le C,\\
 \|(|\theta^*-\theta_*|W+l(t))j\|
 +\int_0^{n-s}\!\int_{\Omega(t)} |(P_c,\Theta)_t|\,|(d,j)|^2\,dx\,d\ell&\to0 .
\end{align*}
Combining \eqref{eq:contact-residuals} and \eqref{eq:joint-heat} with
\eqref{eq:joint-input} and \eqref{eq:joint-uniform}, we obtain
\begin{align*}
 &\int_0^{n-s}\!\int_{\Omega(t)}
 \big|\Pi^s(x,P_c,\theta)-\Pi^s(x,P_c,\Theta)\big|
 \big(\zeta|V_t-U_x|+|\zeta_x w|\big)\,dx\,d\ell\\
 &\qquad\le C_M|\theta^*-\theta_*|
 +C\sum_{i=\pm}\sup_{\Omega_{i,1}}(|b-\bg|+\HH)
 \|\state-\cent\|_{L^2(\Omega_{i,1})}^2\to0 .
\end{align*}
By \eqref{eq:joint-layer}, we also have
\begin{align*}
 \sup_t\int_{\Omega(t)}|\mathcal B_T|\,dx
 &\le C\big\|\,|b-\bg|+\HH\,\big\|_{L^2_x}\|j\|_{L^\infty(\Omega)}\to0,\\
 \int_0^{n-s}\!\int_{\Omega(t)}|\zeta_t\mathcal B_T|\,dx\,d\ell
 &\le C\sum_{i=\pm}\sup_{\Omega_{i,1}}(|b-\bg|+\HH)
 \|\state-\cent\|_{L^2(\Omega_{i,1})}^2\to0 .
\end{align*}
For $l_0>0$, the Cauchy--Schwarz inequality and \eqref{eq:joint-thermal} give
\begin{align}
 &\int_0^{n-s}\!\int_{\Omega(t)\cap\{|x|>l_0\}} \big(|qb_x\tilde\psi w|
 +|\Pi_y^s(x,P_c,\theta)|\,|\tilde d\,j_t-wj_x|\big)\,dx\,d\ell\notag\\
 &\qquad\le C\big(\|b_x\|_{L^1(|x|>l_0)}
 +\big\|\,|b-\bg|+\HH\,\big\|_{L^2(|x|>l_0)}\big).
 \label{eq:joint-tail}
\end{align}

For $\mu=\mu(\theta)$ and any sequence $\sizew\to0$, we take a subsequence
such that $\mu(T)\to\mu_s$. For $\mu=\mu(v)$, we take $\mu_s(r)=\mu(1/r)$.
By \eqref{eq:absolute} and either \eqref{eq:mu-volume} or \eqref{eq:mu-temperature}, we have
\begin{align*}
 \mu/v-r\mu_s\to0,\qquad \kappa(\theta)/v-r\kappa(T)\to0
 \quad\text{uniformly on }\Omega .
\end{align*}
We extend the functions by zero outside $\Omega$ and define their
unitary Fourier transforms in time by
\begin{align*}
 (\widehat A,\widehat W,\widehat C,\widehat D,\widehat J,\widehat G,\widehat L)
 &=\mathcal F_t(\tilde d,w,q\tilde\psi,q\tilde f,w_x,j_t,j_x).
\end{align*}
For $\Lambda=\sqrt{-1}\,\omega$, we first derive
\begin{align}
 \Lambda\widehat A&=\widehat J-V_y^s\widehat G+\epsilon_1,\notag\\
 \widehat W'&=\widehat J,\qquad \widehat G'=\Lambda\widehat L+\epsilon_1,\notag\\
 \Lambda\widehat W&=(r\mu_s\widehat J+RT r^2\widehat A+e_1)'
 -\widehat D-p_y^s\widehat L+\epsilon_1,\notag\\
 C_v\widehat G&=(r\kappa(T)\widehat L+e_2)'-RT r\widehat J+\epsilon_1,\notag\\
 \widehat C'&=\widehat D/r-RT r'\widehat A-q\Phi_y^s\widehat L+\epsilon_1,\notag\\
 \widehat D'&=\frac{q^2}{\varepsilon}
 \left((e^{q\Phi^s/\tau}+b)\widehat A+\frac{e^{q\Phi^s/\tau}}{\tau r}\widehat C\right)
 -qF_y^s\widehat L+\epsilon_1 ,
 \label{eq:joint-band}
\end{align}
where $e_1,e_2$ and the terms $\epsilon_1$ tend to zero in $L^2_{\rm loc}(dx\,d\omega)$.

For each bounded interval $\mathcal I$, we have $\mathcal I\subset\Omega(t)$
for $t\ge s$ and sufficiently large $s$.
Applying the chain rule to $\mathcal V=V^s,\Phi^s,F^s,p^s$, we obtain
\begin{align*}
 &\partial_x\big(\mathcal V(x,P_c,\theta)-\mathcal V(x,P_c,\Theta)\big)\\
 &\quad=\partial_x^0\mathcal V(x,P_c,\theta)-\partial_x^0\mathcal V(x,P_c,\Theta)
 +\mathcal V_y(x,P_c,\theta)j_x+O(|(P_c,\Theta)_x|\,|j|),\\
 &\partial_t\big(\mathcal V(x,P_c,\theta)-\mathcal V(x,P_c,\Theta)\big)
 =\mathcal V_y(x,P_c,\theta)j_t+O(|(P_c,\Theta)_t|\,|j|).
\end{align*}
Expanding $p$, $vE$ and $v(e^{q\phi/\tau}+b)$ at the stationary fields
and using \eqref{eq:contact-pointwise} and \eqref{eq:joint-small}, we bound
the errors due to the common displacement by $C(|\theta^*-\theta_*|W+l(t))|j|$.
By \eqref{eq:joint-uniform}, \eqref{eq:joint-thermal} and $qF^s=-RT r'$,
we obtain in $L^2([s,n]\times\mathcal I)$
\begin{align*}
 \tilde d_t&=w_x-V_y^s j_t+\epsilon_1,\\
 \frac{\mu}{v}u_x-p+p(\cent)+p^s(x,P_c,\theta)-p^s(x,P_c,\Theta)
 &=r\mu_s w_x+RT r^2\tilde d+\epsilon_1,\\
 \partial_x\big(p^s(x,P_c,\theta)-p^s(x,P_c,\Theta)\big)+q(f-\tilde f)
 &=p_y^s j_x+\epsilon_1,\\
 q\tilde\psi_x&=q\tilde f/r-RT r'\tilde d-q\Phi_y^s j_x+\epsilon_1,\\
 q\tilde f_x&=\frac{q^2}{\varepsilon}\left((e^{q\Phi^s/\tau}+b)\tilde d+
 \frac{qe^{q\Phi^s/\tau}}{\tau r}\tilde\psi\right)-qF_y^s j_x+\epsilon_1 .
\end{align*}
Combining \eqref{eq:nsp}, \eqref{eq:contact-residuals} and \eqref{eq:joint-small}, we get
\begin{align*}
 C_vj_t&=\left(\frac{\kappa(\theta)}v\theta_x-H_c\right)_x
 +\frac{\mu}{v}u_x^2-pu_x+p(\cent)V_t-\big(\Theta S(\cent)_t-H_{c,x}\big),\\
 \frac{\kappa(\theta)}v\theta_x-H_c&=r\kappa(T)j_x+\epsilon_1,\\
 -pu_x+p(\cent)V_t&=-RT r w_x+\epsilon_1 .
\end{align*}
For $\mathcal I=(a_0,b_0)$, \eqref{eq:absolute} and \eqref{eq:joint-input} give
\begin{align*}
 \left\|\int_{a_0}^x \left(\frac{\mu}{v}u_x^2\right)(t,y)\,dy\right\|_{L^2([s,n]\times\mathcal I)}
 &\le C|\mathcal I|^{1/2}\sup_t\|u_x(t)\|_{L^2_x}\|u_x\|\to0 .
\end{align*}
By \eqref{eq:absolute}, \eqref{eq:joint-uniform} and \eqref{eq:contact-pointwise},
we have
\begin{align*}
 \sum_{t=s,n}\|(\tilde d,w,j_x)(t)\|_{L^2(\mathcal I)}&\to0 .
\end{align*}
Integrating by parts in time and applying Plancherel's theorem, we obtain
\eqref{eq:joint-band}.

For any bounded interval $\mathcal I$ of positive length and $K_1>0$,
we next prove
\begin{align}
 &\int_{-K_1}^{K_1}\bigg(
 \inf_{c_1,c_2\in\mathbb C}
 \|(\widehat A-c_1V_P^s,\widehat W-c_2,\widehat C-c_1q\Phi_P^s)\|_{L^2(\mathcal I)}^2
 +\|(\widehat G,\widehat L)\|_{L^2(\mathcal I)}^2\bigg)\,d\omega\to0 .
 \label{eq:joint-projection}
\end{align}
We assume that the integral in \eqref{eq:joint-projection} exceeds $c>0$
along a subsequence. We denote the integrand by $f_*^2$ with $f_*\ge0$.
We use the probability measure
\begin{align*}
 d\nu&=\frac{f_*^2(\omega)\,d\omega}{\int_{-K_1}^{K_1}f_*^2(\xi)\,d\xi},
 \qquad |\omega|\le K_1 .
\end{align*}
For each transform or error $F$ in \eqref{eq:joint-band}, we have
\begin{align*}
 \int_{-K_1}^{K_1}\|F/f_*\|_{L^2_x}^2\,d\nu
 &\le c^{-1}\int_{-K_1}^{K_1}\|F\|_{L^2_x}^2\,d\omega .
\end{align*}
We extend $\tilde f_x$ by zero outside $\Omega$ before taking its transform.
By Plancherel's theorem and \eqref{eq:joint-thermal}, we obtain
\begin{align*}
 \int_{-K_1}^{K_1}
 \frac{\|(\widehat D,\widehat J,\widehat G,\widehat L,\mathcal F_t(q\tilde f_x))\|_{L^2(\RR)}^2}
 {f_*^2}\,d\nu&\le C,\\
 \int_{-K_1}^{K_1}\sum_{k\in\mathbb Z}
 \frac{\|(\widehat A,\widehat W,\widehat C)\|_{L^2(k,k+1)}^2}
 {f_*^2(1+|k|)^3}\,d\nu&\le C .
\end{align*}
We divide \eqref{eq:joint-band} by $f_*>0$ and keep the same notation.
By a diagonal argument, we choose $R_j\to\infty$ such that the normalized
errors tend to zero in $L^2([-R_j,R_j]\times[-K_1,K_1],dx\,d\nu)$.

Using Chebyshev's inequality, we choose a convergent sequence of frequencies
with both integrands bounded and the $L^2([-R_j,R_j])$ errors tending to zero.
We exclude the common null set for a countable dense set of test functions
in \eqref{eq:joint-band}.

On each bounded interval, \eqref{eq:joint-band} gives
\begin{align*}
 &\|(\widehat W,\widehat G,\widehat C,\widehat D)\|_{H^1}
 +\|(r\mu_s\widehat J+RT r^2\widehat A+e_1,r\kappa(T)\widehat L+e_2)\|_{H^1}\le C .
\end{align*}
By the first equation in \eqref{eq:joint-band}, we have
\begin{align*}
 r\mu_s\widehat J+RT r^2\widehat A
 &=(RT r^2+\Lambda r\mu_s)\widehat A+r\mu_s V_y^s\widehat G+\epsilon_1,\\
 \Re(RT r^2+\Lambda r\mu_s)&=RT r^2\gtrsim1 .
\end{align*}
By the compact Sobolev embedding, we obtain strong local $L^2$ convergence
of all seven components along a subsequence.
Passing to the limit in \eqref{eq:joint-band}, we obtain the same system
with zero errors. By weak lower semicontinuity, we have
\begin{align*}
 (\widehat D,\widehat D',\widehat J,\widehat G,\widehat L)&\in L^2(\RR),\\
 \|(\widehat A,\widehat W,\widehat C)\|_{L^2(k,k+1)}&\le C(1+|k|)^{3/2}.
\end{align*}

We use the local weak limit of the normalized transforms of $q\tilde f_x$
for $\widehat D'$.

For $\Lambda\ne0$ we set $\hat z=\widehat G/\Lambda$ and
\begin{align*}
 (\hat d,\hat u,\hat\phi,\hat E)
 &=(\widehat A+V_y^s\hat z,\widehat W,\widehat C+q\Phi_y^s\hat z,\widehat D+qF_y^s\hat z).
\end{align*}
By \eqref{eq:joint-band}, we have $\hat z'=\widehat L$.
Differentiating the stationary equations with respect to $y$, we obtain
\begin{align*}
 p_y^s&=Rr-RT r^2V_y^s,\qquad (p_y^s)'=-qF_y^s,\\
 q(\Phi_y^s)'&=qF_y^s/r-RT r'V_y^s,\\
 q(F_y^s)'&=\frac{q^2}{\varepsilon}\left(
 (e^{q\Phi^s/\tau}+b)V_y^s+\frac{qe^{q\Phi^s/\tau}}{\tau r}\Phi_y^s\right).
\end{align*}
Substituting these identities into \eqref{eq:joint-band}, we obtain
\eqref{eq:joint-mode} with $\kappa_s=\kappa(T)$.
By \eqref{eq:joint-mode}, we have $\hat d\in L^2$ and
$\hat z,\hat E,\hat\phi\in H^1$.
Applying Plancherel's theorem to $\hat u\in H^{-1}$ and
$\hat u'=\widehat J\in L^2$, we obtain $\hat u\in H^1$. Moreover, we have
\begin{align*}
 \big((RT r^2+\Lambda r\mu_s)\hat d\big)'
 &=\Lambda\hat u+\hat E+(Rr\hat z)'\in L^2 .
\end{align*}
Since $RT r^2+\Lambda r\mu_s$ is Lipschitz with real part bounded below
by a positive constant, we have $\hat d\in H^1$.
By uniqueness in \eqref{eq:joint-mode}, we obtain the zero solution.

For $\Lambda=0$, \eqref{eq:joint-band} gives $\widehat G'=0$.
Using $\widehat G,\widehat L\in L^2(\RR)$, we obtain
\begin{align*}
 \widehat G=\widehat J=\widehat L&=0,\qquad \widehat W'=0 .
\end{align*}
Integrating the equation for $\widehat C$ and eliminating $\widehat D$,
we obtain, for some constant $K_r$,
\begin{align}
 RT(r^2\widehat A)'&=\widehat D,\qquad
 \widehat C-RT r\widehat A=\tau K_r,\notag\\
 \frac{\varepsilon RT}{q^2}(r^2\widehat A)''
 -\big((1+RT/\tau)e^{q\Phi^s/\tau}+b\big)\widehat A
 &=\frac{e^{q\Phi^s/\tau}}r K_r .
 \label{eq:joint-density-mode}
\end{align}
At fixed $T$, \eqref{eq:neutral} gives
\begin{align*}
 \frac{\partial P}{\partial r_e}
 &=RT+\frac{\tau r_e}{r_e-\bg},\qquad
 \partial_P\left(\log(r_e-\bg)+\frac{RT}{\tau}\log r_e\right)
 =\frac{1}{\tau r_e}.
\end{align*}
Differentiating \eqref{eq:steady-r} with respect to $P$, we obtain
\begin{align*}
 -\frac{\varepsilon RT}{q^2}(\partial_P r)''
 +\frac{(1+RT/\tau)e^{q\Phi^s/\tau}+b}{r^2}\partial_P r
 &=\frac{e^{q\Phi^s/\tau}}{\tau r_e r}.
\end{align*}
Applying the Sobolev inequality on $[k,k+1]$ and using
\eqref{eq:joint-density-mode}, we have
\begin{align*}
 \|r^2\widehat A\|_{L^\infty(k,k+1)}&\le C(1+|k|)^{3/2}.
\end{align*}
Since $b\ge0$, Lemma~\ref{thm:layer} allows us to choose $\nu_1>0$,
uniformly for $0\le\bg\le r_e/2$, such that
\begin{align*}
 \frac{(1+RT/\tau)e^{q\Phi^s/\tau}+b}{r^2}&>\frac{\varepsilon RT}{q^2}\nu_1^2.
\end{align*}
Combining the equation for $\partial_P r$ with \eqref{eq:joint-density-mode}
and applying the maximum principle to the real and imaginary parts
on $[-l_0,l_0]$, we obtain
\begin{align*}
 |r^2\widehat A+\tau r_e K_r\partial_P r|(x)
 &\le C(1+l_0)^{3/2}\big(e^{-\nu_1(l_0-x)}+e^{-\nu_1(l_0+x)}\big).
\end{align*}
Letting $l_0\to\infty$ and using $q\Phi_P^s+RT(\partial_P r)/r=1/r_e$, we get
\begin{align*}
 (\widehat A,\widehat C)&=\tau r_e K_r(V_P^s,q\Phi_P^s).
\end{align*}
In both cases, strong local convergence contradicts the normalization
of the integrand in \eqref{eq:joint-projection} to one.

We now use the original Fourier transforms.
For $\mathcal I=[-l_0,l_0]$ with $l_0\ge1$ and $K_1\ge1$, we integrate
by parts in time. Applying Plancherel's theorem and \eqref{eq:joint-thermal}, we obtain
\begin{align}
 &\int_{|\omega|>K_1}\|(\widehat A,\widehat W,\widehat C)\|_{L^2(\mathcal I)}^2\,d\omega\notag\\
 &\quad\le\frac{C}{K_1^2}\|(\tilde d_t,w_t,\tilde\psi_t)\|_{L^2([s,n]\times\mathcal I)}^2
 +\frac{C}{K_1}\sum_{t=s,n}\|(\tilde d,w,\tilde\psi)(t)\|_{L^2(\mathcal I)}^2\notag\\
 &\quad\le C_{\mathcal I}(K_1^{-2}+K_1^{-1}).
 \label{eq:joint-fourier-tail}
\end{align}
We take the orthogonal projection on $[-1,1]$ with coefficients
\begin{align*}
 p_1(t)&=\frac{\int_{-1}^1(\tilde d V_P^s+q^2\tilde\psi\Phi_P^s)\,dx}
 {\int_{-1}^1[(V_P^s)^2+q^2(\Phi_P^s)^2]\,dx},\qquad
 u_1(t)=\frac12\int_{-1}^1 w\,dx .
\end{align*}
By \eqref{eq:joint-thermal} and $\inf|V_P^s|>0$, we have $\|(p_1,u_1)\|_{L^2_t}\le C$.
Combining \eqref{eq:joint-projection}, \eqref{eq:joint-fourier-tail}
and Plancherel's theorem, we obtain
\begin{align}
 \|(\tilde d,w,q\tilde\psi)-(V_P^s p_1,u_1,q\Phi_P^s p_1)\|_{L^2([s,n]\times\mathcal I)}
 &\to0 .\label{eq:joint-physical-projection}
\end{align}
For the projection on $\mathcal I$, we restrict the error to $[-1,1]$
and use $\inf|V_P^s|>0$ to bound the difference of the coefficients in $L^2_t$.

For large $s$, we have $\zeta=1$ on $\mathcal I$ and
$\Pi_y^s(x,P_c,\theta)\to\Pi_y^s(x,p^m,T)$ uniformly.
Applying Plancherel's theorem and the Cauchy--Schwarz inequality with
\eqref{eq:joint-thermal} and \eqref{eq:joint-fourier-tail}, we obtain
\begin{align*}
 &\left|\int_0^{n-s}\!\int_{\mathcal I}\Pi_y^s(x,P_c,\theta)(\tilde d\,j_t-wj_x)\,dx\,d\ell\right|\\
 &\qquad\le C_{\mathcal I}\|(\widehat G,\widehat L)\|_{L^2(\mathcal I\times[-K_1,K_1])}
 +C_{\mathcal I} K_1^{-1/2}+\epsilon_1 .
\end{align*}
We first apply \eqref{eq:joint-projection} and then let $K_1\to\infty$.
For fixed $L>0$, we apply \eqref{eq:joint-physical-projection} on $\{|b_x|\le L\}$.
On $\{|b_x|>L\}$, \eqref{eq:joint-thermal} and the Cauchy--Schwarz inequality give
\begin{align*}
 &\int_0^{n-s}\!\int_{\mathcal I\cap\{|b_x|>L\}}
 |qb_x|\,|\tilde\psi w-\Phi_P^s p_1u_1|\,dx\,d\ell
 \le C\int_{\{|b_x|>L\}}|b_x|\,dx\to0
\end{align*}
as $L\to\infty$. Using $qb_x\Phi_P^s=(\Pi_P^s)'$ from Lemma~\ref{thm:layer},
we obtain
\begin{align*}
 \int_0^{n-s}\!\int_{\mathcal I}qb_x\tilde\psi w\,dx\,d\ell
 &=\int_s^n u_1p_1\,dt\,\big[\Pi_P^s\big]_{-l_0}^{l_0}+\epsilon_1 .
\end{align*}
Using $\Pi_P^s(\pm\infty)=1$ and letting $l_0\to\infty$ in
\eqref{eq:joint-work} and \eqref{eq:joint-tail}, we obtain
\begin{align}
 \int_0^{n-s}\!\int_{\Omega(t)} \zeta qb_x\psi w\,dx\,d\ell&\to0 .\label{eq:joint-work-limit}
\end{align}
By the subsequence criterion, we obtain \eqref{eq:joint-work-limit}
for the full family.

We now estimate the central energy.
By \eqref{eq:nsp} and Lemma~\ref{thm:contact}, we have
\begin{align}
 \psi_x&=vf+dF_c,\notag\\
 \varepsilon f_x&=qv(e^{q\phi/\tau}+b)-qV(e^{q\Phi/\tau}+b),\notag\\
 \varepsilon f_{xt}
 &=q u_x(e^{q\phi/\tau}+b)-qV_t(e^{q\Phi/\tau}+b)
 +\frac{q^2}{\tau}\big(ve^{q\phi/\tau}\phi_t-Ve^{q\Phi/\tau}\Phi_t\big).
 \label{eq:central-field}
\end{align}
Substituting \eqref{eq:central-field} into the time derivative of the
electric energy in \eqref{eq:regional-energy} and applying Taylor's formula, we obtain
\begin{align}
 &\partial_t\left[v\big(qe^{q\phi/\tau}\psi-\tau e^{q\phi/\tau}+\tau e^{q\Phi/\tau}\big)
 +\frac{\varepsilon}2vf^2+\varepsilon dF_c f\right]
 -\varepsilon(\psi f_t)_x\notag\\
 &\quad=-u_x\big(\Pi-p-\Pi(\cent)+p(\cent)\big)
 +V_t\big(q(e^{q\Phi/\tau}+b)\psi-\varepsilon F_c f\big)\notag\\
 &\qquad+q\Phi_t\left(\frac{qV}{\tau}e^{q\Phi/\tau}\psi
 -v(e^{q\phi/\tau}-e^{q\Phi/\tau})\right)+\varepsilon dF_{c,t}f\notag\\
 &\quad=(V_t-u_x)\big(\Pi-p-\Pi(\cent)+p(\cent)\big)
 +O(|\cent_t|\,|(d,\psi,f)|^2).
 \label{eq:joint-field-energy}
\end{align}
Testing \eqref{eq:momentum-stress} against $w$ and using
\eqref{eq:transfer-entropy} and \eqref{eq:joint-field-energy}, we obtain
\begin{align}
 &\partial_t\mathcal E_{\cent}+\partial_x\mathcal G_{\cent}\notag\\
 &\quad=w\big(qb_x\psi-U_t-p(\cent)_x-qF_c\big)-\frac{\mu\Theta}{v\theta}u_x^2+\frac{\mu}{v}U_xu_x\notag\\
 &\qquad+(V_t-U_x)(\Pi-\Pi(\cent))-V_t(p-p(\cent))+p(\cent)_td\notag\\
 &\qquad-\Theta_t(S-S(\cent))+jH_{c,x}/\Theta
 -\frac{\kappa(\theta)}v\theta_x(j/\theta)_x+H_c(j/\Theta)_x\notag\\
 &\qquad+O(|\cent_t|\,|(d,j,\psi,f)|^2).
 \label{eq:joint-local-energy}
\end{align}
Expanding $p,S$ at $(V,\Theta)$ and using
$\Theta S(\cent)_t=C_v\Theta_t+p(\cent)V_t$, we have
\begin{align*}
 &-V_t(p-p(\cent))+p(\cent)_td-\Theta_t(S-S(\cent))+jH_{c,x}/\Theta\\
 &\qquad=-j\big(\Theta S(\cent)_t-H_{c,x}\big)/\Theta+O(|\cent_t|\,|(d,j)|^2).
\end{align*}
Using $\theta_x=j_x+\Theta_x$ and Young's inequality, we obtain
\begin{align}
 &-\frac{\kappa(\theta)}v\theta_x(j/\theta)_x+H_c(j/\Theta)_x\notag\\
 &\quad=-\frac{\kappa(\theta)\Theta}{v\theta^2}j_x^2
 +O\left(|(d,j)|\,|j_x\Theta_x|+|(d,j)|^2\Theta_x^2
 +\left|H_c-\frac{\kappa(\Theta)}V\Theta_x\right|(|j_x|+|j\Theta_x|)\right)\notag\\
 &\quad\le-c_6 j_x^2+C\left(\left|H_c-\frac{\kappa(\Theta)}V\Theta_x\right|^2
 +\Theta_x^2|(d,j)|^2\right)\label{eq:joint-heat-dissipation}
\end{align}
for some $c_6>0$ independent of $M$.
Combining \eqref{eq:contact-residuals}, \eqref{eq:joint-input} and
\eqref{eq:joint-heat}, we obtain
\begin{align*}
 &\int_0^{n-s}\!\int_{\Omega(t)} \big(|w|\,|U_t+p(\cent)_x+qF_c|
 +|(d,j,\psi,f)|\,|(V_t-U_x,\Theta S(\cent)_t-H_{c,x})|\big)\,dx\,d\ell
 \le C_M|\theta^*-\theta_*| .
\end{align*}
Integrating \eqref{eq:joint-local-energy} against $\zeta$ and using
$\zeta_t=\sum_i a_i\chi_i'$, $\zeta_x=-\sum_i i\chi_i'$,
\eqref{eq:joint-small}, \eqref{eq:joint-work-limit} and
\eqref{eq:joint-heat-dissipation}, we obtain, for $0<c_7\le\min\{c_6,\inf(\mu\Theta/(v\theta))\}$,
\begin{align}
 &\left[\int_{\Omega(t)}\zeta\mathcal E_{\cent}\,dx\right]_s^n
       +c_7\int_0^{n-s}\!\int_{\Omega(t)} \zeta D_0\,dx\,d\ell\notag\\
 &\qquad+\sum_i\int_0^{n-s}\!\int_{\Omega_{i,1}(t)} \chi_i'(i\mathcal G_{\cent}-a_i\mathcal E_{\cent})\,dx\,d\ell\le \epsilon_1.
 \label{eq:joint-central}
\end{align}
where we use $D_0=u_x^2+|j_x|^2$ throughout $\Omega$.
By \eqref{eq:regional-energy} and Lemmas~\ref{thm:layer} and~\ref{thm:contact},
we have
\begin{align*}
 C_vj+p(\cent)d-\Theta(S-S(\cent))
 &=C_v\Theta(\theta/\Theta-1-\log(\theta/\Theta))\\
 &\quad+R\Theta(v/V-1-\log(v/V))\sim j^2+d^2,\\
 v\big(qe^{q\phi/\tau}\psi-\tau e^{q\phi/\tau}+\tau e^{q\Phi/\tau}\big)&\sim\psi^2,\qquad
 \sup_\Omega|F_c|\le C\amp+\epsilon_1 .
\end{align*}
Applying Young's inequality to $\varepsilon dF_c f$ for small $\amp$, we obtain
\begin{align}
 \mathcal E_{\cent}&\sim|\state-\cent|^2\label{eq:joint-comparison}
\end{align}
with constants independent of $M$.
Using $F_{Q_i}=0$ on $\Omega_{i,1}$ and applying Taylor's formula
to \eqref{eq:regional-energy}, we obtain
\begin{align*}
 &|\mathcal E_{\cent}-\mathcal E_{Q_i}|+|\mathcal G_{\cent}-\mathcal G_{Q_i}|\\
 &\qquad\le C|Q_i-\cent|\big(|\state-\cent|+|\state-Q_i|+|u_x|+|\theta_x|+|E_t|\big)
 +C|\state-\cent|(|H_c|+|F_{c,t}|).
\end{align*}
By \eqref{eq:strip}, \eqref{eq:contact-residuals}, \eqref{eq:contact-pointwise}
and Lemma~\ref{lem:joint-columns}, we have
\begin{align*}
 \|(Q_i-\cent,H_c,F_{c,t})\|_{L^2(\Omega_{i,1})}&\to0,\\
 \|(\state-\cent,\state-Q_i,u_x,\theta_x,E_t)\|_{L^2(\Omega_{i,1})}&\le C_M .
\end{align*}
By the Cauchy--Schwarz inequality, we can replace $\cent$ by $Q_i$
in the boundary integrals in \eqref{eq:joint-central} up to $\epsilon_1$.
Adding \eqref{eq:side} for $i=\pm$, we obtain
\begin{align}
 &\int_{\Omega(n)}\zeta\mathcal E_{\cent}\,dx
       +c_7\int_0^{n-s}\!\int_{\Omega(t)} \zeta D_0\,dx\,d\ell\notag\\
 &\quad+c_0\sum_i\left(\int_{\Omega_i(n)}\chi_i|\state-Q_i|^2\,dx+
           \int_0^{n-s}\!\int_{\Omega_i(t)} \chi_iD_i\,dx\,d\ell+\int_s^n R_i\,dt\right)\notag\\
 &\qquad\le\int_{\Omega(s)}\zeta\mathcal E_{\cent}\,dx
                 +2C_0(1+L(s))+\epsilon_1.
 \label{eq:joint-combined}
\end{align}
Applying the Cauchy--Schwarz inequality with \eqref{eq:strip} and
\eqref{eq:regional-assumption}, we obtain
\begin{align*}
 \sup_{s\le t\le n}\left|\int_{\Omega_{i,1}(t)}
 \zeta\big(|\state-\cent|^2-|\state-Q_i|^2\big)\,dx\right|&\to0 .
\end{align*}
On $\Omega_{i,1}$, \eqref{eq:strip} and \eqref{eq:contact-pointwise} yield
\begin{align*}
 D_i&\le2D_0+2|U_{i,x}|^2+2|\Theta_{i,x}-\Theta_x|^2,\\
 \sum_i\int_0^{n-s}\!\int_{\Omega_{i,1}(t)} \big(|U_{i,x}|^2+|\Theta_{i,x}-\Theta_x|^2\big)\,dx\,d\ell&\to0 .
\end{align*}
Using $\zeta=1$ on $\Omega_0$ and $\zeta=1-\chi_i$ on $\Omega_i$,
we deduce from \eqref{eq:joint-comparison} and \eqref{eq:joint-combined} that
\begin{align*}
 \min\{c_0,c_8\}L(n)+\min\{c_0,c_7/2\}\int_s^n\mathcal D_0(t)\,dt
 &\le CL(s)+2C_0(1+L(s))+\epsilon_1 ,
\end{align*}
where $c_8>0$ is the lower constant in \eqref{eq:joint-comparison}.
Dividing by $\min\{c_0,c_8,c_7/2\}$, we obtain \eqref{eq:regional-bound}.

For any sequence of admissible endpoints $r\in[s,n]$, we apply the same
argument on $[s,r]$ with the same constants. By \eqref{eq:joint-work-limit}
and the subsequence criterion, we obtain \eqref{eq:regional-bound} uniformly in $r$.
\end{proof}

\section{Higher-order estimates}\label{sec:higher}

We first derive $H^1$ estimates for equal end states. For the three waves,
we establish the derivative and exterior estimates required in
Lemma~\ref{thm:joint} and complete the \textit{a priori} estimates.

\begin{lemma}\label{lem:equal-regularity}
We consider a strong solution of \eqref{eq:nsp} on $[0,t_f]$ satisfying
\eqref{eq:data}, \eqref{eq:kappa-law} and either \eqref{eq:mu-volume} or \eqref{eq:mu-temperature}, with
$\leftstate=\rightstate=Z_e$. We allow the same compact ranges for $Z_e$
and the normalization temperature as in Lemma~\ref{lem:equal-continuation}.
For $M\ge1$, we assume $\mathcal B(t_f)\le M^2$.
We take $\amp$ sufficiently small depending on $M$, and then
$\varepsilon_*$ sufficiently small if $\mu=\mu(\theta)$. Then there exists
$C_M>0$ such that
\begin{align}
 &\sup_{0\le t\le t_f}\left(\|\state(t)-\state_e\|_{H^1}
 +\|\phi(t)-\phi_e\|_{H^2}+\|(1/v,1/\theta)(t)\|_{L^\infty}\right)
 +\|(u_x,\theta_x)\|_{L^2([0,t_f]\times\RR)}\notag\\
 &\qquad+\sup_{\substack{0\le r<t\le t_f\\ t-r\le1}}
 \|(u_{xx},\theta_{xx},u_t,\theta_t)\|_{L^2([r,t]\times\RR)}
 \le C_M ,\label{eq:equal-regularity}\\
 &|\partial_t J_b(0,t)|\le C_M\amp,\qquad 0\le t\le t_f .
 \label{eq:equal-work-rate}
\end{align}
The constant $C_M$ and both thresholds are independent of $t_f$ and $\|b_x\|_{L^1}$.
\end{lemma}

\begin{proof}
The constants $c,C>0$ may depend on $M$.
For $0\le\bg\le r_e/2$, Lemma~\ref{thm:layer} and \eqref{eq:fixed-field}
give uniform bounds for $V_s,1/V_s$ and the initial field.
By \eqref{eq:equal-field-bound}, we also have $\|E\|_{L^\infty}\le C(1+M^2)$
throughout $[0,t_f]$.
We use $\mu_c(v)=\mu(v)$ for $\mu=\mu(v)$ and
$\mu_c(v)=\mu(\theta_-)$ for $\mu=\mu(\theta)$. We define
\begin{align*}
 K_c(v)&=\int_1^v\frac{\mu_c(l)}{l}\,dl,\qquad
 r_\mu=\frac{\mu-\mu_c(v)}{v}u_x .
\end{align*}
We have $r_\mu=0$ for $\mu=\mu(v)$. Otherwise we first assume, for $0<\nu\le1$,
\begin{align}
 \tfrac12\mu_c\le\mu\le2\mu_c,\qquad
 \sup_{\substack{0\le r<t\le t_f\\t-r\le1}}\int_r^t\|r_\mu\|_{H^1}^2\,dl
 &\le\nu^2 .\label{eq:viscosity-trial}
\end{align}
For $0\le s<t\le t_f$ and $k\in\RR$, the Sobolev and Cauchy--Schwarz
inequalities, \eqref{eq:viscosity-trial}, \eqref{eq:equal-field-bound}
and $\mathcal B(t_f)\le M^2$ give
\begin{align}
 \int_s^t\|r_\mu\|_{L^\infty}\,dl&\le C\nu(1+t-s),\notag\\
 \|w(t)\|_{L^2}+\|E(t)\|_{L^\infty}
 +\int_k^{k+1}(v+\theta+|\log v|+|\log\theta|)(t,x)\,dx
 &\le C .\label{eq:unit-diss}
\end{align}
By \eqref{eq:unit-diss}, some $x_k\in[k,k+1]$ satisfies
$c\le\theta(t,x_k)\le C$. For $x\in[k,k+1]$ the Cauchy--Schwarz inequality yields
\begin{align*}
 \left|\int_{\theta(t,x_k)}^{\theta(t,x)}
             \frac{\sqrt{\kappa(l)}}{l}\,dl\right|^2
 &\le\int_k^{k+1}\frac{\kappa\theta_x^2}{v\theta^2}\,dy
       \int_k^{k+1}v\,dy\le C\int_\RR D(t,y)\,dy .
\end{align*}
By \eqref{eq:kappa-law} and Chebyshev's inequality, we choose $d_0>0$ so that
\begin{align}
 \int_\RR D(t,y)\,dy\le d_0
 &\quad\Longrightarrow\quad 0<\theta_1\le\theta(t,x)\le\theta_2
 \quad(x\in\RR),\notag\\
 \left|\left\{t\in[0,t_f]:\int_\RR D(t,y)\,dy>d_0\right\}\right|
 &\le M^2/d_0 .\label{eq:good-times}
\end{align}

Since $\partial_t K_c(v)=\mu_c(v)u_x/v$, integration of \eqref{eq:nsp} gives
\begin{align}
 W_{s,t}&=[K_c(v)]_s^t+\int_s^t(r_\mu-p)\,dl,\notag\\
 \partial_x W_{s,t}&=[w]_s^t+q\int_s^t E\,dl .\label{eq:volume-flux}
\end{align}
By \eqref{eq:unit-diss} and the Cauchy--Schwarz inequality, we have
\begin{align}
 \sup_{|x-y|\le1}|W_{s,t}(x)-W_{s,t}(y)|
 &\le\|[w]_s^t\|_{L^2}+q\int_s^t\|E\|_{L^\infty}\,dl
 \le C(1+t-s).\label{eq:flux-oscillation}
\end{align}
At the first $t\in(s,s+1]\cap[0,t_f]$ with
$\|W_{s,t}\|_{L^\infty([k,k+1])}=A_1$, \eqref{eq:unit-diss} gives
$y\in[k,k+1]$ such that
\begin{align*}
 |\log v(s,y)|+|\log v(t,y)|+\frac1{t-s}\int_s^t\theta(l,y)\,dl&\le C .
\end{align*}
For $s\le r\le t$, \eqref{eq:volume-flux} and $p>0$ give
\begin{align*}
 K_c(v(r,y))&\ge K_c(v(s,y))-A_1-\int_s^r\|r_\mu\|_{L^\infty}\,dl
 \ge-C_0-A_1 .
\end{align*}
Since $\inf\mu_c>0$, $K_c$ maps $(0,\infty)$ onto $\RR$.
Using \eqref{eq:flux-oscillation}, we obtain
\begin{align*}
 A_1&\le C+|W_{s,t}(y)|
 \le C_2\left(1+\frac{t-s}{K_c^{-1}(-C_0-A_1)}\right),
\end{align*}
where $C_0,C_2$ are independent of $A_1$.
We fix $A_1>2C_2$. Then $t-s>K_c^{-1}(-C_0-A_1)>0$.
By additivity of $W_{s,t}$, we obtain
\begin{align}
 \|W_{s,t}\|_{L^\infty}&\le C(1+t-s).\label{eq:equal-flux-size}
\end{align}
If $v(t,x)<a_1<V_0$, \eqref{eq:data} gives a last time $s<t$ with $v(s,x)=a_1$.
Combining \eqref{eq:good-times}, \eqref{eq:volume-flux} and \eqref{eq:equal-flux-size}
with \eqref{eq:unit-diss}, we get
\begin{align*}
 K_c(v(t,x))&\ge K_c(a_1)-C(1+t-s)
 +\frac{R\theta_1}{a_1}(t-s-M^2/d_0)_+ .
\end{align*}
The choice $R\theta_1/a_1>C$ gives $v\ge c>0$.

For $0<\lambda_0<1$, we define
\begin{align*}
 I_0&=\left\{h\in[\lambda_0/2,\lambda_0]:
 \sum_{\pm}\big(|\log v(s,x\pm h)|+|\log v(t,x\pm h)|\big)\le C_{\lambda_0}\right\}.
\end{align*}
For large $C_{\lambda_0}$, Chebyshev's inequality and \eqref{eq:unit-diss}
give $|I_0|\ge\lambda_0/4$. For $h\in I_0$, \eqref{eq:nsp} yields
\begin{align*}
 \varepsilon E_x&\ge-q,\qquad
 q\int_0^h\big(E(l,x+y)-E(l,x-y)\big)\,dy\ge-q^2 h^2/\varepsilon .
\end{align*}
Integrating \eqref{eq:volume-flux} in space and using \eqref{eq:unit-diss}, we obtain
\begin{align}
 2W_{s,t}(x)&\le\sum_{\pm}W_{s,t}(x\pm h)+C+C\lambda_0^2(t-s).
 \label{eq:equal-flux-pair}
\end{align}
If $\int_\RR D(l,y)\,dy\le d_0$, the Cauchy--Schwarz inequality,
\eqref{eq:good-times} and \eqref{eq:unit-diss} yield
\begin{align*}
 \frac1{|I_0|}\int_{I_0}p(l,x\pm h)\,dh
 &\ge\frac{R\theta_1|I_0|}{\int_{I_0}v(l,x\pm h)\,dh}
 \ge c\lambda_0 .
\end{align*}
Averaging \eqref{eq:equal-flux-pair} over $I_0$, we deduce from \eqref{eq:volume-flux} that
\begin{align*}
 [K_c(v(\cdot,x))]_s^t-\int_s^t p(l,x)\,dl
 &\le C_{\lambda_0}+C(\nu+\lambda_0^2)(t-s)
 -c\lambda_0(t-s-M^2/d_0)_+ .
\end{align*}
Choosing $\lambda_0$ and then $\nu$ so that $C(\nu+\lambda_0^2)<c\lambda_0/2$,
we obtain
\begin{align}
 [K_c(v(\cdot,x))]_s^t&\le C_3-c_3(t-s)+\int_s^t p(l,x)\,dl .
 \label{eq:equal-volume}
\end{align}

We fix $a_2>\max\{1,\sup_{k,t}\int_k^{k+1}\theta\,dx\}$.
For $x\in[k,k+1]$, the Cauchy--Schwarz inequality and \eqref{eq:kappa-law} give
\begin{align*}
 (\sqrt{\theta(t,x)}-\sqrt{a_2})_+^2
 &\le\int_\RR D(t,y)\,dy
 \int_{[k,k+1]\cap\{\theta>a_2\}}\frac{v\theta}{4\kappa(\theta)}\,dy .
\end{align*}
Hence \eqref{eq:unit-diss} yields
\begin{align}
 \|\theta(t)\|_{L^\infty}
 &\le C_4\left(1+\|v(t)\|_{L^\infty}\int_\RR D(t,y)\,dy\right).
 \label{eq:temp-diss}
\end{align}
We choose $A_2>1$ with $(\inf\mu_c)\log A_2>C_3+2$ and partition
$[0,t_f]$ at $0=t_0<\cdots<t_N=t_f$ so that
\begin{align*}
 RC_4A_2\int_{t_{i-1}}^{t_i}\!\!\int_\RR D\,dy\,dl&\le1,\qquad
 N\le1+RC_4A_2M^2 .
\end{align*}
If
\begin{align*}
 \sup_{[t_{i-1},t_i]\times\RR}v
 &>A_2\max\{2RC_4/c_3,\|v(t_{i-1})\|_{L^\infty}\},
\end{align*}
then \eqref{eq:strong} gives a maximizer $(t,x)$ since $v\to v_e$ uniformly
at infinity. We take the last $s\in[t_{i-1},t)$ with
$v(s,x)=v(t,x)/A_2$. Then \eqref{eq:temp-diss} and \eqref{eq:equal-volume} give
\begin{align*}
 \int_s^t p(l,x)\,dl&\le\frac{RA_2}{v(t,x)}\int_s^t\|\theta(l)\|_{L^\infty}\,dl
 \le\tfrac12c_3(t-s)+1,\\
 C_3+2&<(\inf\mu_c)\log A_2\le[K_c(v(\cdot,x))]_s^t
 \le C_3+1-\tfrac12c_3(t-s),
\end{align*}
a contradiction. Induction, Lemma~\ref{thm:layer} and \eqref{eq:fixed-field} give
\begin{align}
 c\le v&\le A_2^N\max\{2RC_4/c_3,\|v_0\|_{L^\infty}\}\le C,\notag\\
 \|v-v_e\|_{L^2}^2+\|(\phi-\phi_e,E)\|_{H^1}^2
 &\le C\int_\RR\Phi(v/V_s)\,dx+C\|b-\bg\|_{L^2}^2\le C .
 \label{eq:equal-field-h1}
\end{align}

For each $t$, \eqref{eq:data} and \eqref{eq:good-times} give
$s\in[0,t]$ with $t-s\le1+M^2/d_0$ and $c\le\theta(s,x)\le C$.
We take $c<T<C$. Then \eqref{eq:viscosity-trial} and \eqref{eq:equal-field-h1} give
\begin{align*}
 \frac{mu_x^2-pu_x}{C_v}
 &=\frac m{C_v}\left(u_x-\frac p{2m}\right)^2-\frac{p^2}{4mC_v}
 \ge-C\theta^2 .
\end{align*}
For $s\le l\le t$ we define
\begin{align*}
 a(l)&=\frac{c}{1+Cc(l-s)},&
 A(l)&=C+\frac1{C_v}\int_s^l\|mu_x^2-pu_x\|_{L^\infty}\,dr .
\end{align*}
Testing \eqref{eq:nsp}$_3$ with $-(a-\theta)_+$ and
$(\theta-A)_+$, respectively, we obtain
\begin{align*}
 \tfrac12\frac d{dl}\|(a-\theta)_+\|_{L^2}^2+
 \int_{\theta<a}\frac{\kappa\theta_x^2}{C_vv}\,dx
 &\le C\int_\RR(\theta^2-a^2)(a-\theta)_+\,dx\le0,\\
 \tfrac12\frac d{dl}\|(\theta-A)_+\|_{L^2}^2+
 \int_{\theta>A}\frac{\kappa\theta_x^2}{C_vv}\,dx
 &\le0 .
\end{align*}
Integration gives
\begin{align}
 0<\frac{c}{1+Cc(1+M^2/d_0)}&\le a(t)\le\theta(t,x)\le A(t).
 \label{eq:temperature-comparison}
\end{align}

For $0\le r<t\le t_f$ with $t-r\le2$, we use \eqref{eq:temp-diss},
\eqref{eq:equal-field-h1} and $|\theta-T|^2\le C(1+\theta)\Phi(\theta/T)$ to get
\begin{align}
 \int_r^t\big(\|\theta\|_{L^\infty}+\|\theta-T\|_{L^2}^2
 +\|p-RT/v_e\|_{L^2}^2\big)\,dl
 &\le C\int_r^t\left(1+\int_\RR D\,dx\right)dl\le C .
 \label{eq:equal-pressure-local}
\end{align}
Multiplying \eqref{eq:nsp}$_2$ by $w$ and applying
Young's inequality, we have
\begin{align*}
 \tfrac12\frac d{dl}\|w\|_{L^2}^2+\tfrac12\int_\RR mu_x^2\,dx
 &\le C\big(\|p-RT/v_e\|_{L^2}^2+\|E\|_{L^2}^2+\|w\|_{L^2}^2\big).
\end{align*}
We test \eqref{eq:nsp}$_3$ with $T^{-1/2}-\theta^{-1/2}$.
Since
\begin{align*}
 \int_T^\theta(T^{-1/2}-l^{-1/2})\,dl
 &=T^{-1/2}(\sqrt\theta-\sqrt T)^2\le C\Phi(\theta/T),\\
 p|T^{-1/2}-\theta^{-1/2}|&\le C|\theta-T|,
\end{align*}
Young's inequality, \eqref{eq:equal-field-h1} and \eqref{eq:equal-pressure-local} yield
\begin{align}
 \int_r^t\!\!\int_\RR u_x^2\,dx\,dl&\le C,\notag\\
 \int_r^t\!\!\int_\RR\frac{\kappa\theta_x^2}{2v\theta^{3/2}}\,dx\,dl
 &\le C+C\int_r^t\!\!\int_\RR(u_x^2+|\theta-T|^2)\,dx\,dl\le C .
 \label{eq:equal-heat-local}
\end{align}

We define $z_c=\partial_x K_c(v)-w$. Differentiation of \eqref{eq:volume-flux} gives
\begin{align}
 (z_c)_t+\frac{R\theta}{v\mu_c}z_c
 &=\frac{R\theta_x}{v}-\frac{R\theta}{v\mu_c}w-(r_\mu)_x+qE .
 \label{eq:viscous-variable}
\end{align}
By \eqref{eq:equal-field-h1} and \eqref{eq:temperature-comparison},
$R\theta/(v\mu_c)\ge c>0$. Testing \eqref{eq:viscous-variable}
with $z_c$ and applying Young's inequality, we get
\begin{align*}
 \frac d{dt}\|z_c\|_{L^2}^2+c\|z_c\|_{L^2}^2
 &\le C\int_\RR\left(\frac{\theta_x^2}{\theta}
       +\theta w^2+|(r_\mu)_x|^2+E^2\right)dx .
\end{align*}
By \eqref{eq:kappa-law}, \eqref{eq:temperature-comparison} and \eqref{eq:equal-heat-local},
we have
\begin{align*}
 \int_r^t\!\!\int_\RR\frac{\theta_x^2}{\theta}\,dx\,dl
 &\le C\|\theta\|_{L^\infty_{t,x}}^{1/2}.
\end{align*}
Integrating with weight $e^{cl}$ and summing over unit intervals backwards
from $t$, we deduce from \eqref{eq:viscosity-trial},
\eqref{eq:unit-diss}, \eqref{eq:equal-field-h1} and \eqref{eq:equal-pressure-local} that
\begin{align}
 \|v_x(t)\|_{L^2}^2&\le C(1+\|z_c(t)\|_{L^2}^2)
 \le C+C\|\theta\|_{L^\infty_{t,x}}^{1/2}\sum_{j=0}^\infty e^{-cj}
 \le C\|\theta\|_{L^\infty_{t,x}}^{1/2} .
 \label{eq:equal-vx-local}
\end{align}

For $t-r\le1$, we take $s_0=0$ if $r\le1$.
Otherwise \eqref{eq:equal-heat-local} gives $s_0\in[r-1,r]$
with $\|u_x(s_0)\|_{L^2}^2\le C$.
Using \eqref{eq:equal-pressure-local}, \eqref{eq:equal-heat-local}
and \eqref{eq:equal-vx-local}, we obtain
\begin{align}
 \int_{s_0}^t\|p_x\|_{L^2}^2\,dl
 &\le C\int_{s_0}^t(\|\theta_x\|_{L^2}^2+
       \|\theta\|_{L^\infty}^2\|v_x\|_{L^2}^2)\,dl
 \le C\|\theta\|_{L^\infty_{t,x}}^{3/2}.
 \label{eq:equal-px-local}
\end{align}
Multiplying \eqref{eq:nsp}$_2$ by $-u_{xx}$, we have
\begin{align*}
 \tfrac12\frac d{dl}\|u_x\|_{L^2}^2+\int_\RR K_c'(v)u_{xx}^2\,dx
 &=\int_\RR\big(p_x+qE-(r_\mu)_x-K_c''(v)v_xu_x\big)u_{xx}\,dx .
\end{align*}
The Sobolev inequality \eqref{eq:layers-line}, the Cauchy--Schwarz inequality
and \eqref{eq:equal-vx-local} give
\begin{align*}
 \int_{s_0}^t\|v_xu_x\|_{L^2}^2\,dl
 &\le C\|\theta\|_{L^\infty_{t,x}}^{1/2}
 \int_{s_0}^t\|u_x\|_{L^2}\|u_{xx}\|_{L^2}\,dl\\
 &\le C\|\theta\|_{L^\infty_{t,x}}^{1/2}
 \left(\int_{s_0}^t\|u_{xx}\|_{L^2}^2\,dl\right)^{1/2}.
\end{align*}
Applying Young's inequality with \eqref{eq:viscosity-trial} and
\eqref{eq:equal-px-local}, we conclude that
\begin{align}
 \sup_{r\le l\le t}\|u_x(l)\|_{L^2}^2+\int_r^t\|u_{xx}\|_{L^2}^2\,dl
 &\le C\|\theta\|_{L^\infty_{t,x}}^{3/2} .\label{eq:equal-ux-local}
\end{align}
The Cauchy--Schwarz inequality, \eqref{eq:layers-line},
\eqref{eq:equal-heat-local} and \eqref{eq:equal-ux-local} yield
\begin{align*}
 \int_r^t\|u_x\|_{L^\infty}^2\,dl
 &\le C\left(\int_r^t\|u_{xx}\|_{L^2}^2\,dl\right)^{1/2}
 \le C\|\theta\|_{L^\infty_{t,x}}^{3/4},\\
 \int_r^t\|mu_x^2-pu_x\|_{L^\infty}\,dl
 &\le C\|\theta\|_{L^\infty_{t,x}}^{3/4}
 +C\left(\int_r^t\|\theta\|_{L^\infty}^2\,dl
         \int_r^t\|u_x\|_{L^\infty}^2\,dl\right)^{1/2}\\
 &\le C\|\theta\|_{L^\infty_{t,x}}^{7/8},
\end{align*}
where we used \eqref{eq:equal-pressure-local}.
Since $t-s\le1+M^2/d_0$, \eqref{eq:temperature-comparison} and Young's inequality give
\begin{align}
 \|\theta\|_{L^\infty_{t,x}}
 &\le C+C(2+M^2/d_0)\|\theta\|_{L^\infty_{t,x}}^{7/8}
 \le C+\tfrac12\|\theta\|_{L^\infty_{t,x}} .
 \label{eq:temp-uniform}
\end{align}

We set $k_c=\int_T^\theta\kappa(l)\,dl$.
By \eqref{eq:temperature-comparison}, \eqref{eq:temp-uniform}
and $\mathcal B(t_f)\le M^2$, we have
\begin{align}
 \sup_{0\le t\le t_f}\|\theta(t)-T\|_{L^2}^2+
 \int_0^{t_f}\!\!\int_\RR\big(u_x^2+\theta_x^2+|(k_c)_x|^2\big)\,dx\,dt
 &\le C\mathcal B(t_f)\le C .\label{eq:equal-global-grad}
\end{align}
For $t-r\le1$ we again take $s_0=0$ if $r\le1$.
Otherwise \eqref{eq:equal-global-grad} gives $s_0\in[r-1,r]$ with
$\|(k_c)_x(s_0)\|_{L^2}^2\le C$.
\eqref{eq:layers-line}, \eqref{eq:equal-ux-local} and \eqref{eq:temp-uniform} give
\begin{align*}
 \int_{s_0}^t\|mu_x^2-pu_x\|_{L^2}^2\,dl
 &\le C\int_{s_0}^t(1+\|u_x\|_{L^\infty}^2)\|u_x\|_{L^2}^2\,dl\le C .
\end{align*}
Multiplying \eqref{eq:nsp}$_3$ by $-\kappa(\theta)(k_c)_{xx}$
and integrating by parts, we get
\begin{align}
 \frac{C_v}2\frac d{dl}\|(k_c)_x\|_{L^2}^2+\int_\RR\frac{\kappa}{v}|(k_c)_{xx}|^2\,dx
 &=\int_\RR\kappa\left(\frac{v_x}{v^2}(k_c)_x-mu_x^2+pu_x\right)(k_c)_{xx}\,dx .
 \label{eq:conductivity-energy}
\end{align}
Indeed, \eqref{eq:strong} and \eqref{eq:layers-line} give
$\theta_x\in L^4([0,t_f]\times\RR)$. Thus $k_c\in L^2(0,t_f;H^2)$
and $(k_c)_t\in L^2(0,t_f;L^2)$ justify time regularization in
\eqref{eq:conductivity-energy}.
Using \eqref{eq:layers-line}, \eqref{eq:equal-vx-local},
\eqref{eq:temp-uniform} and \eqref{eq:equal-global-grad}, we obtain
\begin{align*}
 \int_{s_0}^t\|v_x(k_c)_x\|_{L^2}^2\,dl
 &\le C\int_{s_0}^t\|(k_c)_x\|_{L^2}\|(k_c)_{xx}\|_{L^2}\,dl
 \le C\left(\int_{s_0}^t\|(k_c)_{xx}\|_{L^2}^2\,dl\right)^{1/2}.
\end{align*}
Young's inequality in \eqref{eq:conductivity-energy} and
the Sobolev inequality \eqref{eq:layers-line} now yield
\begin{align}
 \sup_{r\le l\le t}\|(k_c)_x(l)\|_{L^2}^2+
 \int_r^t\|(k_c)_{xx}\|_{L^2}^2\,dl&\le C,\notag\\
 \int_r^t\|(k_c)_x\|_{L^4}^4\,dl
 &\le\sup_{r\le l\le t}\|(k_c)_x(l)\|_{L^2}^2
 \int_r^t\|(k_c)_x\|_{L^\infty}^2\,dl\le C .
 \label{eq:equal-kxx-local}
\end{align}
Since
\begin{align*}
 \theta_x&=\frac{(k_c)_x}{\kappa(\theta)},&
 \theta_{xx}&=\frac{(k_c)_{xx}}{\kappa(\theta)}
 -\frac{\kappa'(\theta)}{\kappa(\theta)^3}(k_c)_x^2,&
 \phi_{xx}&=v_x E+vE_x ,
\end{align*}
we deduce from \eqref{eq:nsp}, \eqref{eq:equal-field-h1},
\eqref{eq:equal-ux-local} and \eqref{eq:equal-kxx-local} that
\begin{align*}
 \sup_{r\le l\le t}\big(\|\theta_x(l)\|_{L^2}+\|\phi(l)-\phi_e\|_{H^2}\big)
 +\|(\theta_{xx},u_t,\theta_t)\|_{L^2([r,t]\times\RR)}&\le C .
\end{align*}
Together with \eqref{eq:equal-global-grad}, this proves
\eqref{eq:equal-regularity} under \eqref{eq:viscosity-trial}.

For $\mu=\mu(\theta)$, \eqref{eq:mu-temperature} and \eqref{eq:equal-regularity} give
\begin{align*}
 \left|\log\frac{\mu}{\mu_c}\right|
 &\le\varepsilon_*\left|\log\frac{\theta}{\theta_-}\right|\le C\varepsilon_*,\\
 (r_\mu)_x&=\frac{\mu'(\theta)\theta_xu_x}{v}
 +(\mu-\mu_c)\left(\frac{u_{xx}}v-\frac{v_xu_x}{v^2}\right),\\
 \int_r^t\|r_\mu\|_{H^1}^2\,dl
 &\le C\varepsilon_*^2\int_r^t\!\!\int_\RR
 \big(u_x^2+u_{xx}^2+(v_x^2+\theta_x^2)u_x^2\big)\,dx\,dl
 \le C\varepsilon_*^2 .
\end{align*}
For small $\varepsilon_*$, \eqref{eq:data} gives strict inequalities in
\eqref{eq:viscosity-trial} at $t=0$.
We choose $C\varepsilon_*<\log 2$ and $C\varepsilon_*^2<\nu^2$.
Continuity of $\theta$ in $L^\infty$ and absolute continuity of the integral
then extend \eqref{eq:viscosity-trial} to $[0,t_f]$.

Finally, integration by parts, Lemma~\ref{thm:layer}, \eqref{eq:equal-regularity}
and the Cauchy--Schwarz inequality yield
\begin{align*}
 |\partial_t J_b(0,t)|
 &=q\left|\int_\RR(b-\bg)\big[(\phi_x-\phi_s')w+(\phi-\phi_s)u_x\big]\,dx\right|\\
 &\le q\amp\big(\|\phi_x-\phi_s'\|_{L^2}\|w\|_{L^2}
 +\|\phi-\phi_s\|_{L^2}\|u_x\|_{L^2}\big)\le C_M\amp .
\end{align*} This proves \eqref{eq:equal-work-rate}.
\end{proof}

We next characterize solutions on $(-\infty,0]$ with equal end states.

\begin{lemma}\label{lem:equal-limits}
We consider a strong solution $\state$ of \eqref{eq:nsp} on $(-\infty,0]$
with $\leftstate=\rightstate=Z_e$. As in Lemma~\ref{lem:equal-traces},
we allow translates of $b$ or $b\equiv\bg$ with the corresponding $\state_s$,
and positive locally Lipschitz coefficients, including locally uniform
limits of normalized viscosities with the same local bounds. We assume
\begin{align}
 &\sup_{t\le0}\left(\|\state(t)-\state_s\|_{H^1}
       +\|(1/v,1/\theta)(t)\|_{L^\infty}\right)
 +\|(u_x,\theta_x)\|_{L^2((-\infty,0]\times\RR)}\notag\\
 &\qquad+\sup_{t\le0}
 \|(u_{xx},\theta_{xx},u_t,\theta_t)\|_{L^2([t-1,t]\times\RR)}
 <\infty .\label{eq:negative-bounds}
\end{align}
If $\amp$ is sufficiently small, then
\begin{align*}
 \state(t,x)&=\state_s(x),\qquad t\le0,\quad x\in\RR .
\end{align*}
The smallness threshold is independent of the bounds in \eqref{eq:negative-bounds}
and uniform for $0\le\bg\le r_e/2$ under the bounds of Lemma~\ref{lem:equal-traces}.
\end{lemma}

\begin{proof}
We first prove that
\begin{align}
 \|\state(t)-\state_s\|_{L^\infty}&\to0\qquad(t\to-\infty).
 \label{eq:negative-uniform}
\end{align}
Otherwise, we find $t_j\to-\infty$ and $x_j\in\RR$ with
\begin{align}
 \inf_j|\state(t_j,x_j)-\state_s(x_j)|&>0 .\label{eq:negative-gap}
\end{align}
For $s<t\le0$ with $t-s\le1$, \eqref{eq:nsp}, \eqref{eq:negative-bounds}
and the Cauchy--Schwarz inequality give
\begin{align}
 \|Z(t)-Z(s)\|_{L^2}
 &\le (t-s)^{1/2}\|(u_x,u_t,\theta_t)\|_{L^2([s,t]\times\RR)}
 \le C(t-s)^{1/2} .\label{eq:negative-time}
\end{align}
By Lemma~\ref{thm:poisson}, Young's convolution inequality and
the Sobolev inequality \eqref{eq:layers-line}, we obtain
\begin{align*}
 \|(\phi,E)(t)-(\phi,E)(s)\|_{L^2}&\le C\|v(t)-v(s)\|_{L^2},\\
 |\state(t,x)-\state(s,y)|&\le C\big(|x-y|^{1/2}+(t-s)^{1/4}\big).
\end{align*}
The Arzel\`a--Ascoli theorem gives a subsequence such that
\begin{align*}
 x_j&\to x_\infty\in[-\infty,+\infty],\\
 \state(t+t_j,x+x_j)&\to\widehat{\state}(t,x),\qquad
 b(x+x_j)\to\widehat b(x)
\end{align*}
locally uniformly, where $\widehat b=b(\cdot+x_\infty)$ for finite
$x_\infty$ and $\widehat b=\bg$ otherwise.
By weak compactness, Lemma~\ref{thm:layer} and \eqref{eq:negative-bounds},
we have, for each $L>0$,
\begin{align*}
 \sup_{t\in\RR}\|\widehat{\state}(t)-\state_e\|_{H^1}&\le C,\\
 \int_{t_j-L}^{t_j+L}\|(u_x,\theta_x)\|_{L^2}^2\,dt
 &\le\int_{-\infty}^{t_j+L}\|(u_x,\theta_x)\|_{L^2}^2\,dt\to0 .
\end{align*}
Thus $\widehat u=U$, $\widehat\theta=T$ and the translates of $mu_x$
vanish in $L^2_{\mathrm{loc}}$. In the limit, \eqref{eq:nsp} and \eqref{eq:poisson-pair} give
\begin{align*}
 \widehat v_t&=0,\qquad RT(1/\widehat v)_x=-q\widehat E,\\
 \widehat\phi_x&=\widehat v\widehat E
 =\frac{RT}{q}(\log\widehat v)_x,\qquad
 \frac{\varepsilon}{q}\widehat E_x=\widehat v\big(e^{q\widehat\phi/\tau}+\widehat b\big)-1 .
\end{align*}
The end states then give
\begin{align*}
 e^{q\widehat\phi/\tau}&=(r_e-\bg)(r_e\widehat v)^{RT/\tau},\\
 -\frac{\varepsilon RT}{q^2}(1/\widehat v)_{xx}
 &+1-(r_e-\bg)\widehat v(r_e\widehat v)^{RT/\tau}-\widehat b\widehat v=0 .
\end{align*}
Uniqueness for \eqref{eq:steady-r} in Lemma~\ref{thm:layer} gives
$\widehat{\state}(0,0)=\lim_j\state_s(x_j)$. This contradicts
\eqref{eq:negative-gap} and proves \eqref{eq:negative-uniform}.

We fix $\zeta>0$ small and choose $\eta_0$ in Lemma~\ref{lem:equal-traces}
small enough for \eqref{eq:equal-work-bound} with $A_0=M=1$.
For $0\le\bg\le r_e/2$, Lemma~\ref{thm:layer} and
$B_e=q(1/(RT)+(1-\bg v_e)/\tau)\ge q/(RT)$ in \eqref{eq:equal-field}
give uniform bounds in Lemmas~\ref{lem:equal-traces} and~\ref{lem:equal-work}.
Thus we can choose $\eta_0$ independently of $\bg$ in this range.
For $\amp\le\eta_0/2$, \eqref{eq:negative-bounds} and \eqref{eq:negative-uniform}
give $d<0$ and $M\ge1$ such that, for all $a<d$,
\begin{align}
 \amp+\sup_{[a,d]\times\RR}|\state-\state_s|&\le\eta_0,\notag\\
 \sup_{a\le t\le d}\|Z(t)-Z_s\|_{L^2}
 +\|(u_x,\theta_x)\|_{L^2([a,d]\times\RR)}&\le M .
 \label{eq:negative-small}
\end{align}
In view of \eqref{eq:negative-time},
Lemma~\ref{lem:equal-traces} applied to $\state(t+d,x)$ gives
\begin{align}
 \|Z(t)-Z_s\|_{L^2}&\to0\qquad(t\to-\infty).
 \label{eq:negative-energy}
\end{align}

By \eqref{eq:negative-bounds} and \eqref{eq:negative-energy}, we can now
take $M=1$ in \eqref{eq:negative-small} by decreasing $d$.
Lemma~\ref{thm:layer} and Young's inequality give
\begin{align*}
 |\varepsilon(v-V_s)(E-F_s)F_s|
 &\le\tfrac{\varepsilon}{4}v(E-F_s)^2+C\amp^2(v-V_s)^2 .
\end{align*}
Taylor's formula and Lemma~\ref{thm:poisson} therefore yield
\begin{align}
 c\|Z-Z_s\|_{L^2}^2&\le\mathcal E\le C\|Z-Z_s\|_{L^2}^2,\notag\\
 c(u_x^2+\theta_x^2)&\le D\le C(u_x^2+\theta_x^2).
 \label{eq:negative-coercive}
\end{align}
Applying \eqref{eq:equal-balance}, \eqref{eq:equal-work-bound}
and \eqref{eq:negative-coercive} on $[a,t]\subset[a,d]$, we obtain
by Young's inequality
\begin{align*}
 &\|Z(t)-Z_s\|_{L^2}^2+\int_a^t\|(u_x,\theta_x)\|_{L^2}^2\,dl\\
 &\qquad\le C_\zeta\|Z(a)-Z_s\|_{L^2}^2
 +C\zeta\left(\sup_{a\le l\le d}\|Z(l)-Z_s\|_{L^2}^2
 +\int_a^d\|(u_x,\theta_x)\|_{L^2}^2\,dl\right).
\end{align*}
Taking the supremum in $t$ and evaluating at $t=d$, we obtain for $2C\zeta<1$
\begin{align}
 \sup_{a\le t\le d}\|Z(t)-Z_s\|_{L^2}^2
 +\int_a^d\|(u_x,\theta_x)\|_{L^2}^2\,dt
 &\le C_\zeta\|Z(a)-Z_s\|_{L^2}^2 .\label{eq:negative-propagation}
\end{align}
As $a\to-\infty$, \eqref{eq:negative-energy}, \eqref{eq:negative-propagation}
and Lemma~\ref{thm:poisson} give $\state=\state_s$ for $t\le d$.
At any such $d<0$, continuity in $H^1$ and absolute continuity of the
integral give \eqref{eq:negative-small} with $M=1$ on $[d,d+h]$ for small $h>0$.
Thus \eqref{eq:negative-propagation} extends the equality to $t=0$.
\end{proof}

We now remove the restriction $\mathcal B(t_f)\le M^2$.

\begin{lemma}\label{thm:equal}
We assume \eqref{eq:data}, \eqref{eq:kappa-law} and either \eqref{eq:mu-volume} or \eqref{eq:mu-temperature}
with $\leftstate=\rightstate=Z_e$. As in Lemma~\ref{lem:equal-regularity}, $Z_e$ and the
normalization temperature range over fixed compact sets.
For given $M_0,V_0$ and an upper bound on $\|b-\bg\|_{L^2}$,
we take $\amp$ sufficiently small and then $\varepsilon_*$ sufficiently
small if $\mu=\mu(\theta)$. Then \eqref{eq:nsp} and \eqref{eq:cauchy}
admit a unique global strong solution satisfying
\begin{align}
 &\sup_{t\ge0}\left(\|\state(t)-\state_e\|_{H^1}
 +\|\phi(t)-\phi_e\|_{H^2}+\|(1/v,1/\theta)(t)\|_{L^\infty}\right)
 +\|(u_x,\theta_x)\|_{L^2([0,\infty)\times\RR)}\notag\\
 &\qquad+\sup_{\substack{0\le r<t\\t-r\le1}}
 \|(u_{xx},\theta_{xx},u_t,\theta_t)\|_{L^2([r,t]\times\RR)}
 \le C .\label{eq:equal-global}
\end{align}
The constant $C$ and the smallness thresholds are independent of $\|b_x\|_{L^1}$
and uniform for $0\le\bg\le r_e/2$.
\end{lemma}

\begin{proof}
Lemma~\ref{thm:local} gives a unique local strong solution.
We fix $M\ge1$ and consider sequences with $\mathcal B(t_f)\le M^2$,
$\amp\to0$ and, for $\mu=\mu(\theta)$, $\varepsilon_*\to0$.
We take either $\bg_j=\bg$ fixed or $0\le\bg_j\le r_{e,j}/2$.
In the latter case $r_{e,j}-\bg_j\ge r_{e,j}/2$.
Thus Lemmas~\ref{lem:equal-continuation} and~\ref{lem:equal-regularity}
give \eqref{eq:equal-stop} and \eqref{eq:equal-regularity} with the same
constants for all sufficiently large $j$.
We first show that
\begin{align}
 \|\state(t)-\state_e\|_{L^\infty}&\to0
 \qquad(t\to\infty,\ 0\le t\le t_f).
 \label{eq:equal-uniform-limit}
\end{align}
Otherwise, we can choose $t_j\to\infty$ and $x_j\in\RR$ with
\begin{align}
 t_j\le t_{f,j},\qquad
 \inf_j|\state_j(t_j,x_j)-\state_{e,j}|&>0 .
 \label{eq:equal-global-gap}
\end{align}
Passing to a subsequence, we have $\bg_j\to\bg_\infty\ge0$ and
$\state_{e,j}\to\widehat{\state}_e$ with $1/\widehat v_e>\bg_\infty$.
Since
\begin{align*}
 \|b_j(\cdot+x_j)-\bg_\infty\|_{L^\infty}
 \le&\;\|b_j-\bg_j\|_{L^\infty}+|\bg_j-\bg_\infty|\to0 ,
\end{align*}
the translated doping profiles converge uniformly to $\bg_\infty$.
For $\mu=\mu(\theta)$ and each compact interval $I\subset(0,\infty)$,
\eqref{eq:mu-temperature} gives
\begin{align*}
 \sup_{y\in I}\left|\log\frac{\mu(y)}{\mu(\theta_-)}\right|
 &\le\varepsilon_*\sup_{y\in I}\left|\log\frac{y}{\theta_-}\right|\to0 .
\end{align*}
For $0<t-s\le1$, we use \eqref{eq:equal-regularity} as in
Lemma~\ref{lem:equal-limits} to obtain
\begin{align*}
 |\state(t,x)-\state(s,y)|&\le C_M\big((t-s)^{1/4}+|x-y|^{1/2}\big).
\end{align*}
After translation by $(t_j,x_j)$, the Arzel\`a--Ascoli theorem gives
$\state_j\to\widehat{\state}$ locally uniformly on $(-\infty,0]\times\RR$
along a subsequence. By \eqref{eq:equal-regularity} and weak lower semicontinuity
on bounded cylinders, we obtain \eqref{eq:negative-bounds} with
$\state_s=\widehat{\state}_e$ by exhaustion.

For $\zeta_1\in C_c^\infty(\RR^2)$, integration by parts and the
Cauchy--Schwarz inequality give
\begin{align*}
 \|\partial_x[\zeta_1(u_j-\widehat u)]\|_{L^2_{t,x}}^2
 &\le\|\zeta_1(u_j-\widehat u)\|_{L^2_{t,x}}
 \|\partial_{xx}[\zeta_1(u_j-\widehat u)]\|_{L^2_{t,x}}\to0 .
\end{align*}
Thus $(\partial_x u_j)^2\to\widehat u_x^2$ in $L^1_{\mathrm{loc}}$,
and the limit satisfies \eqref{eq:nsp} with $b\equiv\bg_\infty$, including $\bg_\infty=0$.

On each compact interval $J\subset(-\infty,0]$, we apply
\eqref{eq:local-trace} to $\widehat u-\widehat U$ and $\widehat\theta-\widehat T$.
Combining $\widehat v_t=\widehat u_x\in L^2(J;H^1)$
with Lemma~\ref{thm:poisson}, we obtain
\begin{align*}
 \widehat Z-\widehat Z_e&\in C(J;H^1),\qquad
 \widehat v_t\in C(J;L^2),\qquad
 \widehat\phi-\widehat\phi_e\in C(J;H^2).
\end{align*}
Thus \eqref{eq:strong} holds. Lemma~\ref{lem:equal-limits} gives
$\widehat{\state}=\widehat{\state}_e$, contradicting \eqref{eq:equal-global-gap}.

By \eqref{eq:initial-equal-energy}, we fix $M$ sufficiently large that
$\mathcal B(0)<M^2$ uniformly in the above family.
If no common smallness thresholds suffice, we can choose a sequence as above
for which $\mathcal B$ first reaches $M^2$ at $t_f$. Then \eqref{eq:equal-stop}
and \eqref{eq:equal-work-rate} give
\begin{align*}
 M^2&\le C(1+C_M\amp t_f).
\end{align*}
Thus $\amp>0$ and $t_f\ge c_M\amp^{-1}$.
For small $\amp$, we take $a=\amp^{-1/2}<t_f$ and obtain
\begin{align}
 \sup_{0\le t\le a}|J_b(0,t)|&\le C_M\amp^{1/2}\to0,\notag\\
 \mathcal B(a)&\le C\left(1+\sup_{0\le t\le a}|J_b(0,t)|\right)\le C .
 \label{eq:equal-global-initial}
\end{align}
Since $a\to\infty$, \eqref{eq:equal-uniform-limit} and
Lemma~\ref{thm:layer} yield
\begin{align}
 \amp+\sup_{a\le t\le t_f}\|\state(t)-\state_s\|_{L^\infty}
 &\le C\amp+\sup_{a\le t\le t_f}\|\state(t)-\state_e\|_{L^\infty}\to0 .
 \label{eq:equal-global-small}
\end{align}
By Taylor's formula, \eqref{eq:equal-global-initial} and
\eqref{eq:equal-global-small}, we obtain
\begin{align*}
 \|Z(a)-Z_s\|_{L^2}^2&\le C\mathcal A(a)\le C,\\
 \sup_{a\le t\le t_f}\|Z(t)-Z_s\|_{L^2}^2
 +\int_a^{t_f}\|(u_x,\theta_x)\|_{L^2}^2\,dt
 &\le C\mathcal B(t_f)=CM^2 .
\end{align*}
We apply Lemma~\ref{lem:equal-work} with $A_0$ independent of $M$,
$\mathcal N\le CM$ and $\zeta=1/M$. For this fixed $M$,
\eqref{eq:equal-global-small} gives the required smallness uniformly in $t\in[a,t_f]$.
Thus \eqref{eq:equal-work-bound} yields
\begin{align*}
 \sup_{a\le t\le t_f}|J_b(a,t)|&\le CM+M^{-1}(CM)^2\le CM .
\end{align*}
Combining \eqref{eq:equal-stop} with \eqref{eq:equal-global-initial}, we conclude that
\begin{align*}
 M^2&\le C\left(1+\sup_{0\le t\le a}|J_b(0,t)|
 +\sup_{a\le t\le t_f}|J_b(a,t)|\right)\le C(1+M),
\end{align*}
where $C$ is independent of $M$ and uniform for $0\le\bg\le r_e/2$.
This contradicts the choice of $M$.
Continuity of $\mathcal B$, \eqref{eq:equal-regularity}
and \eqref{eq:local-continuation} now give global existence and \eqref{eq:equal-global}.
\end{proof}

We now estimate the solution for the three waves in \eqref{eq:wave-pattern}.
We use $\entry$ from \eqref{eq:wave-times} and $Z_m$, $\state_\infty$ and
$\omega_{\mathcal I}$ from Section~\ref{sec:apriori}.

\begin{lemma}\label{thm:entry}
We assume \eqref{eq:data}, \eqref{eq:kappa-law} and either \eqref{eq:mu-volume} or \eqref{eq:mu-temperature}.
We take $\amp$ as in Lemmas~\ref{lem:equal-limits} and~\ref{thm:equal},
with $M_0+1,V_0/2$ in Lemma~\ref{thm:equal}, and then $\varepsilon_*$
sufficiently small if $\mu=\mu(\theta)$.
For fixed $b$ and sufficiently small $\sizew>0$, \eqref{eq:nsp} and
\eqref{eq:cauchy} admit a unique strong solution on $[0,2\entry]$ satisfying
\begin{align}
 &\sup_{0\le t\le2\entry}\Big(\|Z-\splice\|_{H^1}
 +\|\phi-\underline\phi\|_{H^2}+\|E\|_{H^1}
 +\|(1/v,1/\theta)\|_{L^\infty}\Big)\notag\\
 &\qquad+\|(u_x,\theta_x)\|_{L^2([0,2\entry]\times\RR)}
 +\sup_{\substack{0\le r<t\le2\entry\\t-r\le1}}
 \|(u_{xx},\theta_{xx},u_t,\theta_t)\|_{L^2([r,t]\times\RR)}
 \le C .\label{eq:entry-uniform}
\end{align}
Moreover, \eqref{eq:absolute} holds on $[\entry,2\entry]$ and on any
interval $[\entry,n]$ of strong existence satisfying \eqref{eq:persistence}
and $\omega_{[\entry,n]}\le\eta$.
We choose $\eta>0$ sufficiently small in terms of $M$ and the number
of intervals in \eqref{eq:persistence}. The constant $C$ is independent of $\sizew$.
For fixed $b$, reference state and bounds in \eqref{eq:data}, the convergence
is uniform in the data under common bounds and errors in \eqref{eq:persistence}.
The constants may depend on $\kappa$ and, in \eqref{eq:mu-volume}, on $\mu$.
In \eqref{eq:mu-temperature} the estimates and convergence are uniform in $\mu$
at fixed $\mu(\theta_-)$ and a common upper bound $\varepsilon_*$ on the logarithmic slope.
\end{lemma}

\begin{proof}
By \eqref{eq:entry-ends}, the end states lie in a fixed compact set.
For $\mu=\mu(\theta)$, \eqref{eq:mu-temperature} and \eqref{eq:entry-ends} give
\begin{align}
 |\theta_--T|&\le C\sizew,\qquad
 \left|\log\frac{\mu(y)}{\mu(\theta_-)}\right|
 \le\varepsilon_*\left|\log\frac y{\theta_-}\right|,\qquad y>0 .
 \label{eq:entry-viscosity}
\end{align}
Thus $\mu,1/\mu,\mu'$ are uniformly bounded on compact subintervals of $(0,\infty)$.
Indeed, $|\mu'(y)|\le\varepsilon_*\mu(y)/y$. For the fixed laws
$\kappa$ and $\mu(v)$, the corresponding bounds on each compact subinterval
follow from positivity and $C^1$ regularity.

For $L_b\ge2$ to be fixed below, we define
\begin{align}
 Z_0^-&=\initialfluid-(\rightstate-\leftstate)\chi(x-2L_b\entry),\notag\\
 Z_0^+&=\initialfluid-(\leftstate-\rightstate)\chi(-x-2L_b\entry).
 \label{eq:entry-initial-pair}
\end{align}
By \eqref{eq:entry-initial-pair}, $Z_0^\pm=\initialfluid$ on $\RR_\pm$.
On $\RR_\mp$, we have
\begin{align*}
 Z_0^\pm-(v_\pm,u_\pm,\theta_\pm)
 &=\initialfluid-(v_\mp,u_\mp,\theta_\mp)\\
 &\quad+\big((v_\mp,u_\mp,\theta_\mp)-(v_\pm,u_\pm,\theta_\pm)\big)
 (1-\chi(\mp x-2L_b\entry)).
\end{align*}
The last term vanishes for $\mp x\ge2L_b\entry+1$.
For fixed $L_b$ and sufficiently small $\sizew$, \eqref{eq:data},
\eqref{eq:wave-times} and \eqref{eq:entry-ends} give
\begin{align*}
 &\sum_{i\in\{-,+\}}\|Z_0^\pm-(v_\pm,u_\pm,\theta_\pm)\|_{L^2(\RR_i)}
     +\|\partial_x Z_0^\pm\|_{L^2(\RR)}\\
 &\qquad\le M_0+C\sizew\big(\sqrt{2L_b\entry+1}+\|\chi'\|_{L^2}\big)
 \le M_0+C\sqrt{L_b\sizew}\le M_0+1,\\
 &\inf_x\min\{v_0^\pm,\theta_0^\pm\}\ge V_0-C\sizew\ge V_0/2 .
\end{align*}
Lemma~\ref{thm:equal} gives solutions $\state^\pm$ satisfying
\eqref{eq:equal-global} uniformly in $L_b$, with the same viscosity as in
\eqref{eq:nsp}. Lemma~\ref{thm:local} gives the local solution $\state$.

We fix a compact interval in $(0,\infty)$ containing the ranges of
$v_0,\theta_0,v^\pm,\theta^\pm$ in its interior with a uniform margin.
On $[0,t]$, $t\le2\entry$, we first assume that $v,\theta$ remain in this
interval and that
\begin{align}
 \sup_{0\le r\le t}\|Z(r)-\splice\|_{L^2}
 +\|(u_x,\theta_x)\|_{L^2([0,t]\times\RR)}&\le K_2,\notag\\
 \sup_{0\le r\le t}\|v_x(r)\|_{L^2}&\le N_v,\notag\\
 \mathcal G(r)=\|u_x(r)\|_{L^2}^2+C_v\|\theta_x(r)\|_{L^2}^2
 &\le N_p\qquad(0\le r\le t).\label{eq:entry-stops}
\end{align}
By \eqref{eq:data}, \eqref{eq:step-control} and \eqref{eq:entry-ends},
$\|\initialfluid-\splice\|_{H^1}\le M_0+C\sizew\le M_0+1$.
We choose $K_2$ larger than three times the sum of $M_0+1$ and the two
bounds in \eqref{eq:equal-global}. We fix $N_v,N_p$ later.
With $w=1/\underline v-\bg$ in Lemma~\ref{thm:poisson}, we obtain
\begin{align}
 \|w_x\|_{L^2}+\|v-(b+w)^{-1}\|_{L^2}
 &\le C\sizew+K_2+C\|b-\bg\|_{L^2},\notag\\
 \|\phi-\tfrac{\tau}{q}\log w\|_{H^1}+\|E\|_{H^1}&\le C ,
 \label{eq:entry-field-bound}
\end{align}
where $C$ is independent of $N_v,N_p$.

For the left end state we set
\begin{align*}
 (d_1,w_1,z_1)&=Z-Z^-,\qquad \omega_1(x)=e^{-a_0\max\{x,0\}} .
\end{align*}
Since $\sqrt{\omega_1(x)/\omega_1(y)}\le e^{a_0|x-y|/2}$, Lemma~\ref{thm:poisson}
and Young's convolution inequality give, for small $a_0>0$,
\begin{align}
 \|\sqrt{\omega_1}(E-E^-)\|_{L^2}
 &\le C\|e^{-(c_0-a_0/2)|\cdot|}*(\sqrt{\omega_1}|d_1|)\|_{L^2}
 \le C\|\sqrt{\omega_1}d_1\|_{L^2}.
 \label{eq:entry-weight-field}
\end{align}
Subtracting \eqref{eq:nsp} for $\state^-$ from that for $\state$, we obtain
\begin{align*}
 (d_1)_t&=(w_1)_x,\\
 (w_1)_t&=\big[m(w_1)_x+(m-m^-)u_x^--(p-p^-)\big]_x-q(E-E^-),\\
 C_v(z_1)_t&=\left[\frac{\kappa(\theta)}v(z_1)_x+
 \left(\frac{\kappa(\theta)}v-\frac{\kappa(\theta^-)}{v^-}\right)\theta_x^-\right]_x
 +m(w_1)_x^2\\
 &\quad+(2mu_x^--p)(w_1)_x+(m-m^-)(u_x^-)^2-(p-p^-)u_x^- .
\end{align*}
We fix $H_1>4+4\sup|z_1|$ using the compact interval and define
\begin{align*}
 2\mathcal E_1&=\int_\RR\omega_1(d_1^2+H_1w_1^2+C_vz_1^2)\,dx .
\end{align*}
Since $|\omega_1'|\le a_0\omega_1$ and
\begin{align*}
 |z_1|m(w_1)_x^2&\le\tfrac14H_1m(w_1)_x^2,\\
 |m-m^-|+\left|\frac{\kappa(\theta)}v-\frac{\kappa(\theta^-)}{v^-}\right|
 +|p-p^-|&\le C(|d_1|+|z_1|),
\end{align*}
we test with $\omega_1d_1,H_1\omega_1w_1,\omega_1z_1$ and apply
\eqref{eq:entry-weight-field} and Young's inequality to obtain
\begin{align}
 \mathcal E_1'+c\int_\RR\omega_1|(w_1,z_1)_x|^2\,dx
 &\le C\big(1+\|(u_x^-,\theta_x^-)\|_{L^\infty}^2\big)\mathcal E_1 .
 \label{eq:entry-comparison}
\end{align}
By \eqref{eq:entry-initial-pair}, \eqref{eq:equal-global} and the Sobolev
inequality \eqref{eq:layers-line}, we have
\begin{align*}
 \mathcal E_1(0)&\le C\sizew^2\int_{2L_b\entry}^\infty e^{-a_0x}\,dx,\\
 \int_0^{2\entry}\big(1+\|(u_x^-,\theta_x^-)\|_{L^\infty}^2\big)\,dr
 &\le C\entry .
\end{align*}
We apply Gronwall's inequality to \eqref{eq:entry-comparison} and repeat
the argument for $\state^+$ with $\omega_1(-x)$. For $L_b$ sufficiently large,
\begin{align}
 &\sup_{0\le r\le t}\int_{\pm x>0}|Z-Z^\pm|^2\,dx
 +\int_0^t\!\!\int_{\pm x>0}|(u-u^\pm,\theta-\theta^\pm)_x|^2\,dx\,dr
 \notag\\
 &\qquad\le C\sizew^2e^{(C-2a_0L_b)\entry}\le C\sizew^2e^{-2\entry}.
 \label{eq:entry-halves}
\end{align}
Since \eqref{eq:step-control} and \eqref{eq:entry-ends} give
$\|\splice-(v_\pm,u_\pm,\theta_\pm)\|_{L^2(\RR_\pm)}\le C\sizew$, \eqref{eq:equal-global}
and \eqref{eq:entry-halves} improve the first inequality in \eqref{eq:entry-stops}.
For fixed $N_v,N_p$, the Sobolev inequality on each half-line yields
\begin{align}
 \sup_{0\le r\le t}\|Z-Z^\pm\|_{L^\infty(\pm x>0)}^2
 &\le C_{N_v,N_p}\sizew e^{-\entry}\to0 .
 \label{eq:entry-half-close}
\end{align}
Thus $v,\theta$ stay in the interior of the chosen interval.

For a bounded function $h$ on $\RR$ or a half-line, we average $h_x$
over a segment of length $a$ towards infinity. The Cauchy--Schwarz
inequality and minimization in $a>0$ give
\begin{align}
 |h_x|&\le 2a^{-1}\|h\|_{L^\infty}+\sqrt a\,\|h_{xx}\|_{L^2},\notag\\
 \|h_x\|_{L^\infty}&\le C\|h\|_{L^\infty}^{1/3}\|h_{xx}\|_{L^2}^{2/3}.
 \label{eq:entry-segment}
\end{align}
For $h=u-u^\pm$ or $\theta-\theta^\pm$ on $\{\pm x>0\}$,
\eqref{eq:entry-half-close}, \eqref{eq:entry-segment} and Young's inequality give
\begin{align*}
 \|Z_x h_x\|_{L^2(\pm x>0)}^2
 &\le C\|Z_x\|_{L^2}^2\|h\|_{L^\infty(\pm x>0)}^{2/3}
       \|h_{xx}\|_{L^2(\pm x>0)}^{4/3}\\
 &\le\zeta\|h_{xx}\|_{L^2(\pm x>0)}^2+1
\end{align*}
for fixed $\zeta>0$ and sufficiently small $\sizew$ depending on $N_v,N_p,\zeta$.
Using \eqref{eq:equal-global} and \eqref{eq:layers-line} for the auxiliary solutions,
we deduce that
\begin{align}
 \int_\RR |Z_x|^2(u_x^2+\theta_x^2)\,dx
 &\le\zeta\|(u_{xx},\theta_{xx})\|_{L^2}^2\notag\\
 &\quad+C\left(1+\sum_\pm\|(u_{xx}^\pm,\theta_{xx}^\pm)\|_{L^2}^2\right)
 (1+\|Z_x\|_{L^2}^2) .\label{eq:entry-products}
\end{align}
Testing \eqref{eq:nsp}$_2$ and \eqref{eq:nsp}$_3$ with $-u_{xx}$ and
$-\theta_{xx}$, respectively, we obtain
\begin{align*}
 \tfrac12\mathcal G'+\int_\RR\left(mu_{xx}^2+\frac{\kappa(\theta)}v\theta_{xx}^2\right)dx
 &=\int_\RR(p_x+qE-m_xu_x)u_{xx}\,dx\\
 &\quad+\int_\RR\left(pu_x-mu_x^2-
 \left(\frac{\kappa(\theta)}v\right)_x\theta_x\right)\theta_{xx}\,dx .
\end{align*}
By Young's inequality, \eqref{eq:entry-field-bound} and
\eqref{eq:entry-products} with small $\zeta$, we have
\begin{align}
 \mathcal G'+c\|(u_{xx},\theta_{xx})\|_{L^2}^2
 &\le C_{N_v}\left(1+\sum_\pm\|(u_{xx}^\pm,\theta_{xx}^\pm)\|_{L^2}^2\right)
 (1+\mathcal G) .\label{eq:entry-gradient}
\end{align}
For $1<r\le t$, \eqref{eq:entry-stops} gives $s\in[r-1,r]$ with
$\mathcal G(s)\le CK_2^2$. For $r\le1$ we take $s=0$.
Gronwall's inequality on $[s,r]$, \eqref{eq:equal-global} and
\eqref{eq:entry-gradient} give $\mathcal G(r)\le C_{N_v}$.
Integrating \eqref{eq:entry-gradient} and using \eqref{eq:nsp} and
\eqref{eq:entry-products}, we obtain for $J\subset[0,t]$, $|J|\le1$,
\begin{align}
 \sup_{0\le r\le t}\mathcal G(r)
 +\|(u_{xx},\theta_{xx},u_t,\theta_t)\|_{L^2(J\times\RR)}^2
 &\le C_{N_v} .\label{eq:entry-velocity-heat}
\end{align}

With $\mu_c,K_c,r_\mu$ from Lemma~\ref{lem:equal-regularity}, we define
$W=\partial_x K_c(v)-(u-\underline u)$. Since $v_t=u_x$, \eqref{eq:nsp} yields
\begin{align}
 W_t+\frac{R\theta}{v\mu_c}W
 &=-\frac{R\theta}{v\mu_c}(u-\underline u)+\frac Rv\theta_x+qE-(r_\mu)_x .
 \label{eq:entry-volume}
\end{align}
On the compact ranges $I_v,I_\theta\subset(0,\infty)$ of the preceding bounds,
the damping coefficient in \eqref{eq:entry-volume} satisfies
\begin{align*}
 \frac{R\theta}{v\mu_c(v)}
 \ge \frac{R\min I_\theta}{(\max I_v)\max_{I_v}\mu_c}>0 .
\end{align*}
For $\mu=\mu(v)$ we have $r_\mu=0$.
For $\mu=\mu(\theta)$, \eqref{eq:mu-temperature}, \eqref{eq:entry-viscosity},
\eqref{eq:entry-products} and \eqref{eq:entry-velocity-heat} give
\begin{align*}
 |(r_\mu)_x|&\le C\varepsilon_*(|u_{xx}|+|v_xu_x|+|\theta_xu_x|),\\
 \sup_{J\subset[0,t],\,|J|\le1}\int_J\|(r_\mu)_x\|_{L^2}^2\,dr
 &\le C_{N_v}\varepsilon_*^2 .
\end{align*}
Testing \eqref{eq:entry-volume} with $W$ and applying Young's inequality,
\eqref{eq:entry-stops} and \eqref{eq:entry-field-bound}, we get
\begin{align*}
 \frac d{dr}\|W\|_{L^2}^2+c\|W\|_{L^2}^2
 &\le C\big(1+\|\theta_x\|_{L^2}^2+\|(r_\mu)_x\|_{L^2}^2\big).
\end{align*}
Integration with weight $e^{cr}$ gives
\begin{align*}
 \sup_{0\le r\le t}\|v_x(r)\|_{L^2}^2
 &\le C+C\int_0^t\|\theta_x\|_{L^2}^2\,dr
 +C_{N_v}\varepsilon_*^2\sum_{j\ge0}e^{-cj}
 \le C+C_{N_v}\varepsilon_*^2 ,
\end{align*}
where the last term vanishes for $\mu=\mu(v)$ and $C$ is independent
of $N_v,N_p$. We choose $N_v^2>2C+2$, then $N_p$ larger than twice
the bound in \eqref{eq:entry-velocity-heat}, both above their initial values.
For $\mu=\mu(\theta)$ we take $C_{N_v}\varepsilon_*^2\le1$.
For small $\sizew$, \eqref{eq:entry-half-close} and the strict improvements
in \eqref{eq:entry-stops} extend the solution to $2\entry$ by \eqref{eq:local-continuation}.
Lemma~\ref{thm:poisson} gives
\begin{align*}
 \sup_{0\le t\le2\entry}\|\phi-\underline\phi\|_{H^2}
 &\le C\sup_{0\le t\le2\entry}\|v-\underline v\|_{H^1}\le C .
\end{align*}
Together with \eqref{eq:entry-velocity-heat} and \eqref{eq:entry-field-bound},
this proves \eqref{eq:entry-uniform}.

We next estimate the derivatives on $\mathcal I=[s,t']$.
For $0<\nu\le1$, we define
\begin{align*}
 K_\nu(x)&=\tfrac\nu2 e^{-\nu|x|},\qquad
 \mathcal L_\nu h=h-K_\nu*h .
\end{align*}
In the following estimates $J$ ranges over subintervals of $\mathcal I$
of length at most one.
We assume that for some $K\ge1$,
\begin{align}
 \|(Z-Z_\infty)_x(s)\|_{L^2}^2+
 \sup_J\int_J\|K_1*(Z-Z_\infty)_x\|_{L^2}^2\,dr
 &\le K .\label{eq:entry-low}
\end{align}
We first impose $\sup_{\mathcal I}\|(Z-Z_\infty)_x\|_{L^2}\le N_1$
and take $\omega_{\mathcal I}$ small. Lemma~\ref{thm:layer} then gives
$c\le v,\theta\le C$ independently of $N_1$.

We write $(d,\psi,f)=(v-V_\infty,\phi-\Phi_\infty,E-F_\infty)$.
Subtracting \eqref{eq:poisson-pair} for the stationary solution, we obtain
\begin{align*}
 \psi_x&=vf+dF_\infty,\\
 \frac{\varepsilon}{q}f_x
 &=d(e^{q\Phi_\infty/\tau}+b)+ve^{q\Phi_\infty/\tau}(e^{q\psi/\tau}-1).
\end{align*}
Lemma~\ref{thm:layer} and Taylor's formula yield
\begin{align}
 &\left\|\frac{\varepsilon}{q}f_x-\frac d{v_m}
 -(v_m+d)(1/v_m-\bg)(e^{q\psi/\tau}-1)\right\|_{L^2}\notag\\
 &\qquad\le C\omega_{\mathcal I}
 \|(V_\infty-v_m,e^{q\Phi_\infty/\tau}-1/v_m+\bg,b-\bg)\|_{L^2}
 \le C\omega_{\mathcal I} .\label{eq:entry-charge}
\end{align}
We define the positive self-adjoint operator $\mathcal B_m$ by
\begin{align*}
 \left(-\frac{\varepsilon}{q}\partial_{xx}
 +\frac q\tau v_m^2(1/v_m-\bg)\right)\mathcal B_m h&=\frac q{v_m}h .
\end{align*}
By Plancherel's theorem, $\mathcal B_m$ maps $H^{-1}$ to $H^1$.
The mean value theorem gives
\begin{align*}
 \|\psi_x-v_m f\|_{L^2}
 &\le C\omega_{\mathcal I}(1+\|f\|_{L^2}),\\
 \left\|\partial_x\left[(v_m+d)(e^{q\psi/\tau}-1)-\frac{qv_m}\tau\psi\right]\right\|_{L^2}
 &\le C\omega_{\mathcal I}\|(d_x,\psi_x)\|_{L^2}.
\end{align*}
Using $\|\partial_x h\|_{H^{-1}}\le\|h\|_{L^2}$ in \eqref{eq:entry-charge}, we obtain
\begin{align*}
 \|qf+\mathcal B_m d_x\|_{H^1}
 &\le C\left\|-\frac{\varepsilon}{q}f_{xx}+\frac{d_x}{v_m}
 +\frac q\tau v_m^2(1/v_m-\bg)f\right\|_{H^{-1}}\\
 &\le C\omega_{\mathcal I}(1+\|d_x\|_{L^2}+\|f\|_{L^2}).
\end{align*}
We absorb the last term for small $\omega_{\mathcal I}$.
Using $\psi_{xx}=vf_x+v_xf+d_xF_\infty+dF_\infty'$, we get
\begin{align}
 \|qf+\mathcal B_m d_x\|_{H^1}&\le C_{N_1}\omega_{\mathcal I},
 \label{eq:entry-force}\\
 \|(f,\psi_x)\|_{H^1}^2
 &\le C_{N_1}\big(\|(Z-Z_\infty)_x\|_{L^2}^2+\omega_{\mathcal I}^2\big).
 \label{eq:entry-electric}
\end{align}

By \eqref{eq:entry-segment} for $u-U,\theta-T$ and Young's inequality,
we have, for every $\zeta>0$,
\begin{align*}
 \left\|\left(m_xu_x,\left(\frac{\kappa(\theta)}v\right)_x\theta_x,mu_x^2\right)\right\|_{L^2}^2
 &\le C_{N_1}\omega_{\mathcal I}^{2/3}\|(u_{xx},\theta_{xx})\|_{L^2}^{4/3}\\
 &\le\zeta\|(u_{xx},\theta_{xx})\|_{L^2}^2+C_{N_1,\zeta}\omega_{\mathcal I}^2 .
\end{align*}
Subtracting $(RT/V_\infty)'=-qF_\infty$ from \eqref{eq:nsp}$_2$, we use
\eqref{eq:entry-force} and \eqref{eq:nsp}$_3$ to obtain
\begin{align}
 &\left\|u_t-mu_{xx}-\left(\frac{RT}{V_\infty^2}+\mathcal B_m\right)d_x
 +\frac R{V_\infty}\theta_x\right\|_{L^2}^2\notag\\
 &\quad+\left\|C_v\theta_t-\frac{\kappa(\theta)}v\theta_{xx}
 +\frac{RT}{V_\infty}u_x\right\|_{L^2}^2
 \le\zeta\|(u_{xx},\theta_{xx})\|_{L^2}^2+C_{N_1,\zeta}\omega_{\mathcal I}^2 .
 \label{eq:entry-linear}
\end{align}
We define
\begin{align*}
 2\mathcal E_0&=\left\langle\left(\frac{RT}{V_\infty^2}+\mathcal B_m\right)d_x,d_x\right\rangle
 +\|u_x\|_{L^2}^2+\frac{C_v}T\|\theta_x\|_{L^2}^2 .
\end{align*}
We test \eqref{eq:nsp}$_2$ and \eqref{eq:nsp}$_3$ with $-u_{xx}$ and
$-\theta_{xx}/T$. Using $d_{xt}=u_{xx}$ and integrating by parts, we have
\begin{align*}
 \frac12\frac d{dt}\left\langle\left(\frac{RT}{V_\infty^2}+\mathcal B_m\right)d_x,d_x\right\rangle
 &=\left\langle\left(\frac{RT}{V_\infty^2}+\mathcal B_m\right)d_x,u_{xx}\right\rangle .
\end{align*}
By \eqref{eq:entry-segment} and Young's inequality, we obtain
\begin{align*}
 \left|\int_\RR\frac R{V_\infty}(u_x\theta_x)_x\,dx\right|
 &=\left|\int_\RR\left(\frac R{V_\infty}-\frac R{v_m}\right)(u_x\theta_x)_x\,dx\right|\\
 &\le C\omega_{\mathcal I}^{1/3}\|(u_{xx},\theta_{xx})\|_{L^2}^{5/3}\\
 &\le\zeta\|(u_{xx},\theta_{xx})\|_{L^2}^2+C_\zeta\omega_{\mathcal I}^2 .
\end{align*}
Using \eqref{eq:entry-linear} with small $\zeta$, we obtain
\begin{align}
 c\|(Z-Z_\infty)_x\|_{L^2}^2\le\mathcal E_0
 &\le C\|(Z-Z_\infty)_x\|_{L^2}^2,\notag\\
 \mathcal E_0'+c\|(u_{xx},\theta_{xx})\|_{L^2}^2
 &\le C_{N_1}\omega_{\mathcal I}^2 .\label{eq:entry-energy}
\end{align}
The regularity in \eqref{eq:strong} justifies spatial smoothing in these tests.
Integrating \eqref{eq:entry-energy} over $J$ and using \eqref{eq:entry-linear}, we get
\begin{align}
 \|(u_{xx},\theta_{xx},u_t,\theta_t)\|_{L^2(J\times\RR)}^2
 &\le C_{N_1}\left(\sup_J\|(Z-Z_\infty)_x\|_{L^2}^2+\omega_{\mathcal I}^2\right).
 \label{eq:entry-parabolic}
\end{align}

For $h_x\in L^2$, Minkowski's integral inequality gives
\begin{align}
 \|\mathcal L_\nu h\|_{L^2}
 &\le\int_\RR K_\nu(y)\|h(\cdot-y)-h\|_{L^2}\,dy
 \le\nu^{-1}\|h_x\|_{L^2} .\label{eq:entry-filter}
\end{align}
We set $\mathcal M=-\langle\mathcal L_\nu^2(u-U),d_x\rangle$.
By \eqref{eq:entry-filter}, \eqref{eq:entry-energy} and $d_{xt}=u_{xx}$, we have
\begin{align*}
 |\mathcal M|&\le C\nu^{-1}\mathcal E_0,\\
 \mathcal M'&=\|\mathcal L_\nu u_x\|_{L^2}^2-\langle u_t,\mathcal L_\nu^2d_x\rangle .
\end{align*}
The operators $\mathcal B_m$ and $\mathcal L_\nu$ commute.
Young's convolution inequality yields
\begin{align*}
 \langle\mathcal B_m d_x,\mathcal L_\nu^2d_x\rangle
 &=\langle\mathcal B_m\mathcal L_\nu d_x,\mathcal L_\nu d_x\rangle\ge0,\\
 \left\langle\frac{RT}{V_\infty^2}d_x,\mathcal L_\nu^2d_x\right\rangle
 &\ge c\|d_x\|_{L^2}^2-C\|K_\nu*d_x\|_{L^2}\|d_x\|_{L^2},\\
 \|(u_x,\theta_x)\|_{L^2}
 &\le\nu^{-1}\|(u_{xx},\theta_{xx})\|_{L^2}+\|K_\nu*(u_x,\theta_x)\|_{L^2}.
\end{align*}
Combining \eqref{eq:entry-linear} with Young's inequality, we obtain
\begin{align*}
 \mathcal M'+c\|d_x\|_{L^2}^2
 &\le C\nu^{-2}\|(u_{xx},\theta_{xx})\|_{L^2}^2
 +C\|K_\nu*(Z-Z_\infty)_x\|_{L^2}^2+C_{N_1}\omega_{\mathcal I}^2 .
\end{align*}
We multiply by $\lambda_1\nu^2$ and add \eqref{eq:entry-energy}.
For small fixed $\lambda_1>0$, we have
\begin{align}
 \tfrac12\mathcal E_0\le\mathcal E_0+\lambda_1\nu^2\mathcal M
 &\le 2\mathcal E_0,\notag\\
 (\mathcal E_0+\lambda_1\nu^2\mathcal M)'
 +c_1\nu^2(\mathcal E_0+\lambda_1\nu^2\mathcal M)
 &\le C\nu^2\|K_\nu*(Z-Z_\infty)_x\|_{L^2}^2
 +C_{N_1}\omega_{\mathcal I}^2 .\label{eq:entry-weighted}
\end{align}
Integrating \eqref{eq:entry-weighted} with weight $e^{c_1\nu^2t}$ and using
$\nu^2\sum_{j\ge0}e^{-c_1\nu^2j}\le C$, we get
\begin{align}
 \|(Z-Z_\infty)_x(t)\|_{L^2}^2
 &\le Ce^{-c_1\nu^2(t-s)}\|(Z-Z_\infty)_x(s)\|_{L^2}^2
 +C_{N_1}\nu^{-2}\omega_{\mathcal I}^2\notag\\
 &\quad+C\sup_J\int_J\|K_\nu*(Z-Z_\infty)_x\|_{L^2}^2\,dr .
 \label{eq:entry-damping}
\end{align}
The constants $C,c_1$ are independent of $N_1,\nu$ and $|\mathcal I|$.
At $\nu=1$, \eqref{eq:entry-low} and \eqref{eq:entry-damping} give
\begin{align*}
 \sup_{\mathcal I}\|(Z-Z_\infty)_x\|_{L^2}^2
 &\le CK+C_{N_1}\omega_{\mathcal I}^2<N_1^2
\end{align*}
if $N_1^2>2(C+1)K$ and $C_{N_1}\omega_{\mathcal I}^2\le1$.
Continuity thus gives \eqref{eq:entry-electric}, \eqref{eq:entry-parabolic}
and \eqref{eq:entry-damping} on $\mathcal I$ for $\omega_{\mathcal I}$
sufficiently small depending on $K$.

To prove \eqref{eq:absolute}, we fix $b,Z_m$ and consider strong solutions
on $[-L_r,0]$ with $L_r\to\infty$. We assume uniformly in $r$ that
\begin{align}
 &\sup_{-L_r\le t\le0}
 \left(\|\state\|_{L^\infty}+\|(1/v,1/\theta)\|_{L^\infty}
 +\|\state_x\|_{L^2}\right)\notag\\
 &\qquad+\sup_{J\subset[-L_r,0],\,|J|\le1}
 \|(u_{xx},\theta_{xx},u_t,\theta_t)\|_{L^2(J\times\RR)}
 \le C .\label{eq:entry-compact}
\end{align}
For $x_r\in\RR$ and all $a,L>0$, we further assume
\begin{align}
 \limsup_{r\to\infty}\left(
 \sup_{-L\le t\le0}\int_{x_r-a}^{x_r+a}|Z-Z_m|^2\,dx
 +\int_{-L}^0\|(u_x,\theta_x)\|_{L^2}^2\,dt\right)
 &\le C_0 ,\label{eq:entry-box}
\end{align}
where $C_0$ is independent of $a,L$.
We claim that
\begin{align}
 |\state(0,x_r)-\state_\infty(x_r)|&\to0 .\label{eq:entry-point}
\end{align}

After translating $x_r$ to the origin, we extract a subsequence with
$x_r\to x_0$ in $[-\infty,+\infty]$. The translates of $b,\state_\infty$
converge locally uniformly to their shifts by $x_0$ if $x_0$ is finite
and to their end values otherwise. We denote the limiting stationary
solution by $\widehat{\state}_\infty$.
We keep $\kappa$ and, in \eqref{eq:mu-volume}, $\mu$ fixed.
In \eqref{eq:mu-temperature}, the uniform bounds for $\mu,1/\mu,\mu'$
following from \eqref{eq:entry-viscosity} give equicontinuity and a common
positive lower bound on each compact subinterval of $(0,\infty)$.
By the Arzel\`a--Ascoli theorem and a diagonal argument, a subsequence
converges locally uniformly to a positive locally Lipschitz viscosity.

For $0<t-s\le1$, Lemma~\ref{thm:poisson}, \eqref{eq:entry-compact}
and the Cauchy--Schwarz inequality yield
\begin{align*}
 \|\state(t)-\state(s)\|_{L^2}
 &\le C\sqrt{t-s}\,\|(u_x,u_t,\theta_t)\|_{L^2([s,t]\times\RR)}
 \le C\sqrt{t-s},\\
 |\state(t,x)-\state(s,y)|
 &\le C\big(|x-y|^{1/2}+(t-s)^{1/4}\big),
\end{align*}
where we used the Sobolev inequality \eqref{eq:layers-line}.
By the Arzel\`a--Ascoli theorem, the translated solutions converge locally
uniformly along a subsequence to $\widehat{\state}$ on $(-\infty,0]\times\RR$.
As in Lemma~\ref{thm:equal}, local interpolation gives strong convergence
of $u_x$ in $L^2_{\mathrm{loc}}$, so the limit satisfies \eqref{eq:nsp}.

Weak lower semicontinuity in \eqref{eq:entry-compact} and
\eqref{eq:entry-box}, followed by $a,L\to\infty$, gives
\begin{align*}
 \sup_{t\le0}\|\widehat Z-Z_m\|_{H^1}
 +\|(\widehat u_x,\widehat\theta_x)\|_{L^2((-\infty,0]\times\RR)}&\le C .
\end{align*}
Lemma~\ref{thm:poisson} and Lemma~\ref{thm:layer} then yield
\begin{align*}
 \sup_{t\le0}\left(\|\widehat\phi-\widehat\Phi_\infty\|_{H^2}
 +\|\widehat E-\widehat F_\infty\|_{H^1}\right)&\le C .
\end{align*}
Thus \eqref{eq:negative-bounds} holds.
On each compact time interval $J$, \eqref{eq:local-trace},
$\widehat v_t=\widehat u_x$ and Lemma~\ref{thm:poisson} give
\begin{align*}
 \widehat Z-Z_m&\in C(J;H^1),\qquad
 \widehat v_t\in C(J;L^2)\cap L^2(J;H^1),\\
 \widehat\phi-\widehat\Phi_\infty&\in C(J;H^2).
\end{align*}
Lemma~\ref{lem:equal-limits} implies $\widehat{\state}=\widehat{\state}_\infty$.
Since every subsequence has such a further subsequence, \eqref{eq:entry-point} follows.

We first translate arbitrary $(t_r,x_r)$ with $t_r\in[\entry/2,2\entry]$
to the origin as $\sizew\to0$. By \eqref{eq:entry-uniform},
\eqref{eq:entry-ends} and Lemma~\ref{thm:poisson}, we have
\eqref{eq:entry-compact} on the translated time intervals and
\begin{align*}
 \sup_{0\le t\le2\entry}\|Z-Z_m\|_{L^2(x_r-a,x_r+a)}
 &\le C+C\sqrt a\,\sizew,\qquad
 \int_0^{2\entry}\|(u_x,\theta_x)\|_{L^2}^2\,dt\le C .
\end{align*}
Thus \eqref{eq:entry-box} and \eqref{eq:entry-point} give
$\omega_{\mathcal I}\to0$ on $\mathcal I=[\entry/2,2\entry]$.
By Young's convolution inequality, \eqref{eq:entry-uniform} and
Lemma~\ref{thm:layer}, we obtain
\begin{align*}
 \|K_\nu*(Z-Z_\infty)_x\|_{L^2}
 &\le\|K_\nu'\|_{L^1}\big(\|Z-\splice\|_{L^2}+\|Z_\infty-Z_m\|_{L^2}\big)
 +\|K_\nu\|_{L^2}\|\partial_x\splice\|_{L^1}\\
 &\le C(\nu+\sqrt\nu\,\sizew).
\end{align*}
Thus \eqref{eq:entry-low} holds uniformly.
Since $\entry\to\infty$, \eqref{eq:entry-damping} gives, for fixed $0<\nu\le1$,
\begin{align*}
 \limsup_{\sizew\to0}\sup_{\entry\le t\le2\entry}
 \|(Z-Z_\infty)_x(t)\|_{L^2}^2&\le C\nu^2 .
\end{align*}
Letting $\nu\to0$ and using \eqref{eq:entry-electric} and
\eqref{eq:entry-parabolic}, we obtain \eqref{eq:absolute} on $[\entry,2\entry]$.

Finally, we take $\mathcal I=[\entry,n]$ as in the lemma.
At almost every time we split $\RR$ at the finite endpoints of the
intervals in \eqref{eq:persistence}. On each open part we choose one
covering $I_j(t)$ and set $Z^p=Z_j$ there.
If $J_0$ bounds the number of covering intervals, $Z^p$ has at most $2J_0$
jumps. The distributional derivative satisfies
\begin{align*}
 (Z-Z_\infty)_x
 &=\partial_x(Z-Z^p)+(Z^p-Z_\infty)_x
 +\sum_{\xi_0}[Z^p]_{\xi_0}\delta_{\xi_0},
\end{align*}
where $(Z^p-Z_\infty)_x$ denotes the derivative on each open part and $[Z^p]_{\xi_0}=Z^p(\xi_0+)-Z^p(\xi_0-)$.
Using $\|K_\nu'\|_{L^1}=\nu$, $\|K_\nu\|_{L^1}=1$ and
$\|K_\nu\|_{L^2}=\sqrt\nu/2$ in Young's convolution inequality, we get
\begin{align}
 \|K_\nu*(Z-Z_\infty)_x\|_{L^2}
 &\le\nu\sqrt M+\left(\sum_j\|(Z_j-Z_\infty)_x\|_{L^2(I_j(t))}^2\right)^{1/2}
 \notag\\
 &\quad+2J_0\sqrt\nu\max_j\|Z_j-Z_\infty\|_{L^\infty(I_j(t))}.
 \label{eq:entry-cover}
\end{align}
Combining \eqref{eq:persistence} and \eqref{eq:entry-cover}, we obtain
\begin{align}
 \limsup_{\sizew\to0}\sup_J\int_J\|K_\nu*(Z-Z_\infty)_x\|_{L^2}^2\,dt
 &\le C\nu^2 M .\label{eq:entry-low-limit}
\end{align}
Since $\|(Z-Z_\infty)_x(\entry)\|_{L^2}\to0$, \eqref{eq:entry-low}
holds with $K$ independent of $\eta$.
For sufficiently small $\eta$, \eqref{eq:entry-damping} at $\nu=1$,
\eqref{eq:entry-electric} and \eqref{eq:entry-parabolic} give
\eqref{eq:entry-compact} after any time shift $t_r\in[\entry,n]$
to the origin. We use \eqref{eq:entry-uniform} before $\entry$ and split
intervals crossing $\entry$ at that time.

For arbitrary $x_r\in\RR$, $a,L>0$ and $t\in[t_r-L,t_r]$, the interval
$[t-1,t]$ lies in $[0,n]$ for small $\sizew$.
Averaging in time and applying the Cauchy--Schwarz inequality, we obtain
\begin{align*}
 \int_{x_r-a}^{x_r+a}|Z(t)-Z_m|^2\,dx
 &\le 2\int_{t-1}^t\!\!\int_{x_r-a}^{x_r+a}|Z-Z_m|^2\,dx\,dl
 +2\int_{t-1}^t\|Z_t\|_{L^2}^2\,dl\\
 &\le C(1+M)+Ca\sizew^2\\
 &\quad+Ca\sup_J\int_J\sum_j\|Z_j-Z_\infty\|_{L^\infty(I_j(l))}^2\,dl ,
\end{align*}
where we used \eqref{eq:entry-uniform}, \eqref{eq:persistence},
\eqref{eq:entry-compact} and $\|Z_\infty-Z_m\|_{L^2}\le C$.
Since $U,T$ are constant, \eqref{eq:entry-uniform} and \eqref{eq:persistence} yield
\begin{align*}
 \int_{t_r-L}^{t_r}\|(u_x,\theta_x)\|_{L^2}^2\,dt
 &\le C+2M+2\lceil L\rceil
 \sup_J\int_J\sum_j\|(Z_j-Z_\infty)_x\|_{L^2(I_j(t))}^2\,dt .
\end{align*}
For fixed $a,L$, \eqref{eq:persistence} gives \eqref{eq:entry-box}
with $C_0$ independent of $a,L$. Hence \eqref{eq:entry-point} implies
$\omega_{\mathcal I}\to0$.
Combining \eqref{eq:entry-damping} with \eqref{eq:entry-low-limit}, we obtain
\begin{align*}
 \limsup_{\sizew\to0}\sup_{t\in\mathcal I}\|(Z-Z_\infty)_x(t)\|_{L^2}^2
 &\le C\nu^2 M\qquad(0<\nu\le1).
\end{align*}
Letting $\nu\to0$ and applying \eqref{eq:entry-electric} and
\eqref{eq:entry-parabolic}, we conclude that \eqref{eq:absolute}
holds uniformly on $\mathcal I$.
\end{proof}

We next estimate the derivatives in the exterior regions. For
$1\le t_0\le n$ and $a>0$, we take $T=n-t_0$, $t=t_0+\ell$ and set
\begin{align*}
 \Omega(a)&=\{(t,x):t_0<t<n,\ x>at\},\qquad \nabla=(\partial_t,\partial_x).
\end{align*}
For $Q=(V,U,\Theta,\Phi,F_Q)$, a subscript $Q$ denotes evaluation at $Q$,
as in $p_Q=p(V,\Theta)$ and $m_Q=\mu(Q)/V$.
We define $v_n$ in the neutral range of \eqref{eq:neutral} by
\begin{align}
 \tau\log(1/v_n-\bg)-R\theta\log v_n
 &=\tau\log(1/V-\bg)-R\Theta\log V+\chem-\chem(Q).
 \label{eq:exterior-neutral}
\end{align}
With $(V_s,\phi_s,F_s)$ from Lemma~\ref{thm:layer} at $(v_n,\theta)$, we set
\begin{align}
 (\pi,H_n)&=(P,S)(v_n,\theta)-(P,S)(V,\Theta),\notag\\
 (r_v,r_S)&=(v-V_s,R\log(v/V_s)),\notag\\
 (r_\phi,r_E)&=(\phi-\phi_s-\Phi+\tfrac{\tau}{q}\log(1/V-\bg),E-F_s-F_Q).
 \label{eq:exterior-errors}
\end{align}

\begin{lemma}\label{lem:derivatives}
We fix $0<a_0<a_1<a_2$. On $\Omega(a_0)$ we consider a strong solution
$\state$ of \eqref{eq:nsp} and a continuous state $Q$.
Both states take values in a fixed compact set with $v,\theta,V,\Theta>0$
and $1/V>\bg$. We consider functions $K,J,L,A,B,w^p$ and a speed $s$
with $0<c\le s\le C$. For each finite $n$ we require
\begin{align}
 \int_0^T\!\int_{a_0t}^\infty |\nabla(\state,Q,K,J,L)|^2\,dx\,d\ell
 &<\infty .\label{eq:exterior-finite}
\end{align}
All norms below are on $\Omega(a_0)$ unless otherwise indicated.
We assume the following bounds uniformly in $n-t_0$.
\begin{align}
 \|(\state_x,Q_x,E,F_Q,\phi_t,E_t,K,J,L,A,B,w^p)\|_{L^\infty_tL^2_x}
 &\le C,\notag\\
 \|(|\nabla s|-C)_+\|_{L^2_{t,x}}&\le C .\label{eq:exterior-slices}
\end{align}
We assume that $(v,\theta)$ stays within $\eta$ of a fixed positive pair and
\begin{align}
 \max\{\|K\|_{L^\infty},\|J\|_{L^\infty},\|L\|_{L^\infty}\}
 &\le\eta,\notag\\
 \||b-\bg|+\HH\|_{L^\infty(x>a_0t_0)}&\le\eta .\label{eq:exterior-small}
\end{align}
We further require
\begin{align}
 &\big\|(|K|+|J|+|L|+|F_Q|+|\Phi-\tfrac{\tau}{q}\log(1/V-\bg)|+|A|+|B|)
 \notag\\
 &\qquad\qquad\times(|\state-Q|+|b-\bg|+\HH)\big\|_{L^2_{t,x}}
 \le C .\label{eq:exterior-products}
\end{align}
The following functions have uniformly bounded $L^2_{t,x}$ norms.
\begin{align}
 &V_x-K,\quad\Theta_x-L,\quad V_t-J,\quad U_t+sJ,\quad\Theta_t+sL,\notag\\
 &u_x-J,\quad\theta_x-L,\quad w^p_x,\quad w^p_t-u_t-sJ,\label{eq:exterior-fluid}\\
 &\Phi_t-A,\quad\Phi_x-VF_Q,\quad A_x-VB-JF_Q,\notag\\
 &\frac{\varepsilon}{q}F_{Q,x}-V(e^{q\Phi/\tau}+\bg)+1,\label{eq:exterior-poisson}\\
 &(\partial_t+s\partial_x)J,\quad(\partial_t+s\partial_x)L,\quad K_t-J_x,\notag\\
 &(|J|+|L|)\big(|(\partial_t+s\partial_x)V|+|(\partial_t+s\partial_x)\Theta|+|s_x|\big),
 \label{eq:exterior-transport}\\
 &sJ+(m_QJ)_x+\frac{R\Theta}{V^2}K-\frac RV L-qF_Q,\notag\\
 &C_vsL+\left(\frac{\kappa(\Theta)}V L\right)_x+m_QJ^2-p_QJ .
 \label{eq:exterior-residuals}
\end{align}
Finally, we assume
\begin{align}
 \left\|\frac{\varepsilon}{q}B_x-\tfrac{qV}{\tau}e^{q\Phi/\tau}A-J(e^{q\Phi/\tau}+\bg)
 \right\|_{L^2_{t,x}+\partial_x L^2_{t,x}}&\le C .\label{eq:exterior-weak}
\end{align}
Then, for sufficiently small $\eta>0$, we have
\begin{align}
 &\|(\phi_t-A,E_t-B,u_t+sJ,\theta_t+sL)\|_{L^2(\Omega(a_1))}\notag\\
 &\qquad+\|\nabla(\chem-\chem(Q),\theta-\Theta,\pi,H_n)\|_{L^2(\Omega(a_1))}
 \le C .\label{eq:exterior-first}
\end{align}
If, in addition,
\begin{align}
 \int_0^T\!\int_{a_1t<x<a_2t}\frac{r_\phi^2+r_E^2}{t^2}\,dx\,d\ell
 &\le C ,\label{eq:exterior-strip}
\end{align}
then
\begin{align}
 \|(r_v,r_S,r_\phi,r_E)\|_{L^2(\Omega(a_2))}
 +\|\partial_x(r_v,r_S,r_\phi,r_E)\|_{L^2(\Omega(a_2))}
 &\le C .\label{eq:exterior-second}
\end{align}
The constants and the threshold for $\eta$ are independent of $n-t_0$,
$\|b_x\|_{L^1}$ and the integral in \eqref{eq:exterior-finite}.
\end{lemma}

\begin{proof}
We fix $a_0<d_0<d_1<d_2<a_1$.
The constants may depend on the uniform bounds, the speed differences,
the physical parameters, the local coefficient bounds, $\|b\|_{L^\infty}$
and $\|b-\bg\|_{L^2}$. We use the $L^2$ norm on $\Omega(a_0)$ unless
otherwise indicated. For any translate and dilation $\zeta$ of $\chi$
in $x/t$, we have
\begin{align}
 \|h\nabla\zeta\|_{L^2}^2
 &\le C\int_{t_0}^n t^{-2}\|h(t)\|_{L^2_x}^2\,dt
 \le Ct_0^{-1}\|h\|_{L^\infty_tL^2_x}^2 .\label{eq:exterior-cutoff}
\end{align}

By \eqref{eq:exterior-weak}, we can write
\begin{align*}
 \tfrac{qV}{\tau}e^{q\Phi/\tau}A+J(e^{q\Phi/\tau}+\bg)-\frac{\varepsilon}{q}B_x
 &=h_2+\partial_x h_3,\qquad \|(h_2,h_3)\|_{L^2}\le C .
\end{align*}
We differentiate \eqref{eq:poisson-pair} in time using $v_t=u_x$ and $b_t=0$.
For $f=\phi_t-A$ and $g_e=E_t-B$, this gives
\begin{align}
 f_x-vg_e
 &=(v-V)B+(u_x-J)E+J(E-F_Q)-(A_x-VB-JF_Q),\notag\\
 \left(\frac{\varepsilon}{q}g_e-h_3\right)_x-\tfrac{qv}{\tau}e^{q\phi/\tau}f
 &=(u_x-J)(e^{q\phi/\tau}+b)+J(e^{q\phi/\tau}-e^{q\Phi/\tau}+b-\bg)\notag\\
 &\quad+(\tfrac{qv}{\tau}e^{q\phi/\tau}-\tfrac{qV}{\tau}e^{q\Phi/\tau})A+h_2 .
 \label{eq:exterior-response}
\end{align}
By \eqref{eq:exterior-products}, \eqref{eq:exterior-fluid} and
\eqref{eq:exterior-poisson}, both right-hand sides are bounded in $L^2$.
We take $\zeta_0$ increasing from zero to one between $a_0$ and $d_0$.
Integrating $\partial_x[\zeta_0^2 f(\varepsilon g_e/q-h_3)]$ and using
\eqref{eq:exterior-response}, \eqref{eq:exterior-slices},
\eqref{eq:exterior-cutoff} and Young's inequality, we obtain
\begin{align}
 \int_0^T\!\int_{a_0t}^\infty \zeta_0^2\left(\frac{\varepsilon}{q}v g_e^2+\tfrac{qv}{\tau}e^{q\phi/\tau}f^2\right)\,dx\,d\ell
 &\le C+C\|\zeta_0(f,g_e)\|_{L^2},\notag\\
 \|(f,g_e)\|_{L^2(\Omega(d_0))}&\le C .\label{eq:derivatives-electric}
\end{align}

For $n-t_0\ge2$, we average $E-F_Q$ separately on the two halves of
$[t_0,n]$. By \eqref{eq:poisson-pair} and \eqref{eq:exterior-poisson},
\begin{align}
 \left\|\frac{\varepsilon}{q}(E-F_Q)_x
 -v(e^{q\phi/\tau}+b)+V(e^{q\Phi/\tau}+\bg)\right\|_{L^2}
 &\le C .\label{eq:exterior-charge}
\end{align}
Using \eqref{eq:derivatives-electric} and
\eqref{eq:exterior-fluid}--\eqref{eq:exterior-poisson}, we replace
$(v_t,V_t,\phi_t,\Phi_t)$ by $(J,J,A,A)$ up to bounded $L^2$ errors on
$\Omega(d_0)$. Hence \eqref{eq:exterior-products} gives
\begin{align*}
 \|\partial_t[v(e^{q\phi/\tau}+b)-V(e^{q\Phi/\tau}+\bg)]\|_{L^2(\Omega(d_0))}
 &\le C+C\|(|J|+|A|)(|\state-Q|+|b-\bg|)\|_{L^2}\le C .
\end{align*}
Testing $\partial_t\Phi_x=\partial_x\Phi_t$ against a smooth test function
divided by $V$ and using local $H^1$ approximation, we obtain
\begin{align}
 (E-F_Q)_t
 &=-\partial_x\left(\frac{\Phi_t-A}{V}\right)
 +\partial_t\left(\frac{\Phi_x-VF_Q}{V}\right)
 +g_e-\frac{A_x-VB-V_tF_Q}{V}\notag\\
 &\quad+\frac{(\Phi_x-VF_Q)V_t-(\Phi_t-A)V_x}{V^2}.
 \label{eq:exterior-field-time}
\end{align}
By \eqref{eq:exterior-small}, \eqref{eq:exterior-fluid},
\eqref{eq:exterior-poisson} and the Cauchy--Schwarz inequality, we have
\begin{align*}
 \|(\Phi_x-VF_Q)J-(\Phi_t-A)K\|_{L^2}
 &+\|(\Phi_x-VF_Q)(V_t-J)-(\Phi_t-A)(V_x-K)\|_{L^1}\le C .
\end{align*}

We write $\delta_r h(t,x)=h(t+r,x)-h(t,x)$.
We take $0<r<d$ on the first half and $-d<r<0$ on the second,
where $0<d<1$ and $d_0d<d_1-d_0$. These shifts carry $\Omega(d_1)$
into $\Omega(d_0)$ on the respective halves.
For integrals on a single half, $T$ denotes its length and $\ell$ runs from its left endpoint.
Taking time differences in \eqref{eq:exterior-charge} and integrating
\eqref{eq:exterior-field-time} over the shifts, we obtain on each half
of $\Omega(d_1)$
\begin{align}
 \|\partial_x\delta_r(E-F_Q)\|_{L^2}&\le C,\notag\\
 \delta_r(E-F_Q)&=\partial_x h_{4,r}+h_{5,r}+h_{6,r},\notag\\
 \|(h_{4,r},h_{5,r})\|_{L^2}+\|h_{6,r}\|_{L^1}&\le C .
 \label{eq:field-increments}
\end{align}
Indeed, the time derivative contributes $\delta_r((\Phi_x-VF_Q)/V)$.
Minkowski's integral inequality bounds the other integrals uniformly in $r$.
We take $\zeta_1$ increasing between $d_1$ and $d_2$.
By \eqref{eq:field-increments}, \eqref{eq:exterior-cutoff} and
the Cauchy--Schwarz inequality, we obtain
\begin{align*}
 \|\zeta_1\delta_r(E-F_Q)\|_{L^2}^2
 &=-\int_0^T\!\int_{d_1t}^\infty h_{4,r}\partial_x[\zeta_1^2\delta_r(E-F_Q)]\,dx\,d\ell
 +\int_0^T\!\int_{d_1t}^\infty (h_{5,r}+h_{6,r})\zeta_1^2\delta_r(E-F_Q)\,dx\,d\ell\\
 &\le C+C\|\zeta_1\delta_r(E-F_Q)\|_{L^2}.
\end{align*}
Bounded smooth approximations converging almost everywhere and in
$L^2_tH^1_x$ justify the test against the $L^1$ term.
For a smooth nonnegative $\omega$ of integral one supported inside the
corresponding shift interval, we set
\begin{align*}
 D_E^*(t,x)&=\int\omega(r)(E-F_Q)(t+r,x)\,dr,\\
 (D_E^*)_t&=-\int\omega'(r)\delta_r(E-F_Q)\,dr .
\end{align*}
Thus on each half of $\Omega(d_2)$, \eqref{eq:exterior-slices} and
Minkowski's integral inequality give
\begin{align}
 \|D_E^*\|_{L^\infty}+\|D_E^*\|_{L^\infty_tL^2_x}
 +\|(D_E^*-E+F_Q,(D_E^*)_t)\|_{L^2}&\le C .
 \label{eq:derivatives-average}
\end{align}

We take $\zeta$ increasing between $d_2$ and $a_1$.
For $i=1,2$ we define the fluxes by
\begin{align*}
 (h,H,\nu_i)&=(u,J,m)\quad\text{if }i=1,\qquad
 (h,H,\nu_i)=(\theta,L,\kappa(\theta)/v)\quad\text{if }i=2,\\
 \mathcal P_i&=(\nu_i-\nu_{i,Q})H,\qquad
 \mathcal B_i=\nu_i(h_x-H)+\mathcal P_i,\\
 W&=v_x-K-\frac{qv^2}{R\theta}(E-F_Q)-\frac{\mathcal P_1}{sm}.
\end{align*}
By \eqref{eq:exterior-slices}, \eqref{eq:exterior-small},
\eqref{eq:exterior-products} and \eqref{eq:exterior-fluid}, we have
\begin{align}
 \|(\mathcal P_i,\mathcal B_i)\|_{L^2}
 +\|(\mathcal P_i,\mathcal B_i,W,(\nu_i)_x)\|_{L^\infty_tL^2_x}
 &\le C,\qquad \|\mathcal P_i\|_{L^\infty}\le C\eta .
 \label{eq:exterior-flux}
\end{align}
For fixed $n$, \eqref{eq:strong}, \eqref{eq:exterior-finite} and
the Sobolev inequality \eqref{eq:layers-line} give
\begin{align*}
 \|(\mathcal B_i)_x\|_{L^2}
 &\le C\big(\|h_{xx}\|_{L^2}+\|h_x\|_{L^2_tL^\infty_x}
 +\|H_x\|_{L^2}+\eta\|Q_x\|_{L^2}\big)<\infty .
\end{align*}
Extending $\zeta\mathcal B_i$ by zero, we deduce from
\eqref{eq:layers-line}, \eqref{eq:exterior-cutoff} and \eqref{eq:exterior-flux} that
\begin{align*}
 \|\zeta\mathcal B_i\|_{L^2_tL^\infty_x}^2
 &\le2\|\zeta\mathcal B_i\|_{L^2}\|\partial_x(\zeta\mathcal B_i)\|_{L^2}
 \le C(1+\|\zeta(\mathcal B_i)_x\|_{L^2}).
\end{align*}
For $\|g\|_{L^\infty_tL^2_x}\le C$ and $\nu>0$, Young's inequality yields
\begin{align}
 \|\zeta g\mathcal B_i\|_{L^2}
 &\le\nu\|\zeta(\mathcal B_i)_x\|_{L^2}+C_\nu .
 \label{eq:derivatives-interpolation}
\end{align}

Subtracting the terms in \eqref{eq:exterior-residuals} from
\eqref{eq:nsp}$_2$ and \eqref{eq:nsp}$_3$, we use
\begin{align*}
 -p_x-\frac{R\Theta}{V^2}K+\frac RV L
 &=\frac{R\theta}{v^2}(v_x-K)-\frac Rv(\theta_x-L)
 +\left(\frac{R\theta}{v^2}-\frac{R\Theta}{V^2}\right)K
 +R\left(\frac1V-\frac1v\right)L,\\
 mu_x^2-pu_x-m_QJ^2+p_QJ
 &=m(u_x-J)^2+(2mJ-p)(u_x-J)+(m-m_Q)J^2-(p-p_Q)J .
\end{align*}
Since $m(u_x-J)=\mathcal B_1-\mathcal P_1$, \eqref{eq:exterior-flux} and
\eqref{eq:derivatives-interpolation} give
\begin{align*}
 \|\zeta(u_x-J)^2\|_{L^2}&\le\nu\|\zeta(\mathcal B_1)_x\|_{L^2}+C_\nu .
\end{align*}
Differentiating $\chem=q\phi-R\theta\log v$ and using
\eqref{eq:exterior-products}, \eqref{eq:exterior-fluid},
\eqref{eq:exterior-poisson} and \eqref{eq:derivatives-electric}, we obtain
\begin{align}
 \left\|u_t+sJ-(\mathcal B_1)_x-\frac{R\theta}{v^2}W\right\|_{L^2}
 &\le C,\notag\\
 \|\zeta[C_v(\theta_t+sL)-(\mathcal B_2)_x]\|_{L^2}
 &\le\nu\|\zeta(\mathcal B_1)_x\|_{L^2}+C_\nu,\notag\\
 \left\|\partial_x(\chem-\chem(Q))+\frac{R\theta}v W\right\|_{L^2}
 &\le C,\notag\\
 \|\zeta\partial_t(\chem-\chem(Q))\|_{L^2}
 &\le C(1+\|\zeta(\theta_t+sL)\|_{L^2}).
 \label{eq:derivatives-balances}
\end{align}
Indeed, $\phi_x-\Phi_x=v(E-F_Q)+(v-V)F_Q-(\Phi_x-VF_Q)$, and the
terms containing $K,J,L$ multiply coefficient differences.

For the derivatives of $\mathcal P_i$, we use
\begin{align*}
 (\partial_t+s\partial_x)(v-V)
 &=u_x-J+s\left(W+\frac{qv^2}{R\theta}(E-F_Q)
 +\frac{\mathcal P_1}{sm}\right)+J-V_t+s(K-V_x),\\
 (\partial_t+s\partial_x)\theta&=\theta_t+sL+s(\theta_x-L).
\end{align*}
The chain rule, \eqref{eq:exterior-small}, \eqref{eq:exterior-products}
and \eqref{eq:exterior-transport} give
\begin{align}
 \|\zeta(\partial_t+s\partial_x)\mathcal P_i\|_{L^2}
 &\le C+C\eta\big(\|\zeta W\|_{L^2}+\|\zeta(\theta_t+sL)\|_{L^2}\big).
 \label{eq:derivatives-material}
\end{align}

Differentiating $\mathcal B_i$ in time, we get
\begin{align}
 (\mathcal B_i)_t
 &=\nu_i\partial_x(h_t+sH)-\nu_i\big((\partial_t+s\partial_x)H+s_xH\big)
 +(\nu_i)_t(h_x-H)\notag\\
 &\quad+(\partial_t+s\partial_x)\mathcal P_i-s(\mathcal P_i)_x .
 \label{eq:exterior-flux-time}
\end{align}
We test \eqref{eq:exterior-flux-time} with $\zeta^2\mathcal B_i/\nu_i$.
Integration by parts gives
\begin{align*}
 \int_0^T\!\int_{a_0t}^\infty \frac{\zeta^2\mathcal B_i}{\nu_i}(\mathcal B_i)_t\,dx\,d\ell
 &=\left[\int\frac{\zeta^2\mathcal B_i^2}{2\nu_i}\,dx\right]_{t_0}^n
 -\int_0^T\!\int_{a_0t}^\infty \frac{\zeta\zeta_t\mathcal B_i^2}{\nu_i}\,dx\,d\ell
 +\int_0^T\!\int_{a_0t}^\infty \frac{\zeta^2(\nu_i)_t\mathcal B_i^2}{2\nu_i^2}\,dx\,d\ell,\\
 -\int_0^T\!\int_{a_0t}^\infty \frac{\zeta^2s\mathcal B_i}{\nu_i}(\mathcal P_i)_x\,dx\,d\ell
 &=\int_0^T\!\int_{a_0t}^\infty \mathcal P_i\partial_x\left(\frac{\zeta^2s\mathcal B_i}{\nu_i}\right)\,dx\,d\ell.
\end{align*}
By \eqref{eq:exterior-slices}, \eqref{eq:exterior-flux} and
\eqref{eq:derivatives-interpolation} with $g=(\nu_i)_x$, we get
\begin{align*}
 \|s_x\mathcal P_i\|_{L^2}&\le C,\\
 \left|\int_0^T\!\int_{a_0t}^\infty \mathcal P_i\partial_x\left(\frac{\zeta^2s\mathcal B_i}{\nu_i}\right)\,dx\,d\ell\right|
 &\le C(1+\|\zeta(\mathcal B_i)_x\|_{L^2}).
\end{align*}
Since $|(\nu_i)_t|\le C(|u_x-J|+|\theta_t+sL|+|J|+|L|)$,
\eqref{eq:derivatives-interpolation} and the Cauchy--Schwarz inequality give
\begin{align*}
 &\int_0^T\!\int_{a_0t}^\infty \zeta^2|(\nu_i)_t|(|\mathcal B_i|^2+|\mathcal P_i\mathcal B_i|)\,dx\,d\ell\\
 &\qquad\le C+C(1+\|\zeta(\theta_t+sL)\|_{L^2})
 \big(\nu\|\zeta(\mathcal B_i)_x\|_{L^2}+C_\nu\big).
\end{align*}
Combining \eqref{eq:exterior-cutoff}, \eqref{eq:exterior-transport}
and \eqref{eq:derivatives-material} with Young's inequality, we obtain
for every $\nu>0$
\begin{align}
 \left|\int_0^T\!\int_{a_0t}^\infty \zeta^2(\mathcal B_i)_x(h_t+sH)\,dx\,d\ell\right|
 &\le C_\nu+\nu\big(\|\zeta(\mathcal B_i)_x\|_{L^2}^2+\|\zeta W\|_{L^2}^2
 \notag\\
 &\qquad+\|\zeta(\theta_t+sL)\|_{L^2}^2+\|\zeta(h_t+sH)\|_{L^2}^2\big).
 \label{eq:derivatives-flux-test}
\end{align}
We justify the test with compact spatial cutoffs and interior time cutoffs
of total variation at most two. The endpoint terms are bounded by
\eqref{eq:exterior-flux}. We replace $h$ in \eqref{eq:exterior-flux-time} by its time mollification
$h^\ell$ at scale $\ell>0$. By \eqref{eq:strong} and \eqref{eq:layers-line},
we have locally
\begin{align*}
 \|\partial_x(h^\ell-h)\|_{L^2_tH^1_x}
 +\|\partial_x(h^\ell-h)\|_{L^2_tL^\infty_x}
 +\|\partial_x(h^\ell-h)\|_{L^4_{t,x}}&\to0\qquad(\ell\to0).
\end{align*}
For fixed $n$, $(\nu_i)_x\in L^\infty_tL^2_x$ and $(\nu_i)_t\in L^2$
ensure convergence of $(\mathcal B_i)_x$ in $L^2$ and of the
quadratic products with $(\nu_i)_t$ in $L^1$.

From \eqref{eq:derivatives-balances} we deduce
\begin{align*}
 \|\zeta(u_t+sJ)\|_{L^2}
 &\le\|\zeta(\mathcal B_1)_x\|_{L^2}+C\|\zeta W\|_{L^2}+C,\\
 C_v\|\zeta(\theta_t+sL)\|_{L^2}
 &\le\|\zeta(\mathcal B_2)_x\|_{L^2}+\nu\|\zeta(\mathcal B_1)_x\|_{L^2}+C_\nu .
\end{align*}
We test the first two differences in \eqref{eq:derivatives-balances} against
$\zeta^2(\mathcal B_1)_x$ and $\zeta^2(\mathcal B_2)_x$, respectively.
For every $\xi>0$, \eqref{eq:derivatives-flux-test} and Young's inequality give
\begin{align*}
 \|\zeta(\mathcal B_1)_x\|_{L^2}^2
 &\le C\|\zeta W\|_{L^2}^2+\xi\|\zeta(\mathcal B_2)_x\|_{L^2}^2+C_\xi,\\
 \|\zeta(\mathcal B_2)_x\|_{L^2}^2
 &\le\xi\big(\|\zeta W\|_{L^2}^2+\|\zeta(\mathcal B_1)_x\|_{L^2}^2\big)+C_\xi .
\end{align*}
We first add these inequalities with fixed small $\xi$ and then use
the second with arbitrarily small $\xi$. For every $\nu>0$ we obtain
\begin{align}
 \|\zeta(\mathcal B_1)_x\|_{L^2}+\|\zeta(u_t+sJ)\|_{L^2}
 &\le C(1+\|\zeta W\|_{L^2}),\notag\\
 \|\zeta(\mathcal B_2)_x\|_{L^2}+\|\zeta(\theta_t+sL)\|_{L^2}
 &\le\nu\|\zeta W\|_{L^2}+C_\nu .\label{eq:derivatives-rates}
\end{align}

For $n-t_0<2$, \eqref{eq:exterior-flux} gives $\|\zeta W\|_{L^2}\le C$.
Otherwise we define on each half of $\Omega(d_2)$
\begin{align*}
 W^*&=v_x-K-\frac{qv^2}{R\theta}D_E^*-\frac{\mathcal P_1}{sm}.
\end{align*}
By \eqref{eq:derivatives-average}, \eqref{eq:exterior-products} and
\eqref{eq:exterior-flux}, we have on these regions
\begin{align}
 \|W^*\|_{L^\infty_tL^2_x}+\|W^*-W\|_{L^2}
 +\|(|J|+|L|)D_E^*\|_{L^2}&\le C .\label{eq:exterior-correction}
\end{align}
Since $v_t=u_x$, we have
\begin{align}
 m(W^*)_t-(\mathcal B_1)_x
 &=-m_x(u_x-J)+m(J_x-K_t)-m\partial_t\left(\frac{qv^2}{R\theta}D_E^*\right)
 \notag\\
 &\quad-\frac{(\partial_t+s\partial_x)\mathcal P_1}{s}
 +\mathcal P_1\left(\frac{m_t}{sm}+\frac{s_t}{s^2}\right).
 \label{eq:exterior-corrected-time}
\end{align}
By \eqref{eq:exterior-slices}, \eqref{eq:exterior-fluid},
\eqref{eq:derivatives-average} and \eqref{eq:exterior-correction}, we get
\begin{align*}
 \left\|\zeta\partial_t\left(\frac{v^2}{\theta}D_E^*\right)\right\|_{L^2}
 +\|\zeta\mathcal P_1(m_t,s_t)\|_{L^2}
 &\le C(1+\|\zeta(\theta_t+sL)\|_{L^2}).
\end{align*}
Using $m(u_x-J)=\mathcal B_1-\mathcal P_1$ and
\begin{align*}
 |m_x\mathcal P_1|
 &\le C|\mathcal P_1|\big(|W|+|K|+|E-F_Q|+|\mathcal P_1|
 +|\theta_x-L|+|L|\big),
\end{align*}
we deduce from \eqref{eq:derivatives-interpolation} and \eqref{eq:exterior-flux} that
\begin{align*}
 \|\zeta m_x(u_x-J)\|_{L^2}
 &\le\nu\|\zeta(\mathcal B_1)_x\|_{L^2}+C\eta\|\zeta W\|_{L^2}+C_\nu .
\end{align*}
Substituting in \eqref{eq:exterior-corrected-time} and using
\eqref{eq:exterior-transport}, \eqref{eq:derivatives-material} and
\eqref{eq:derivatives-rates}, we obtain
\begin{align}
 \|\zeta[m(W^*)_t-(\mathcal B_1)_x]\|_{L^2}
 &\le(C\eta+\nu)\|\zeta W\|_{L^2}+C_\nu,\notag\\
 \|\zeta(W^*)_t\|_{L^2}&\le C(1+\|\zeta W\|_{L^2}).
 \label{eq:derivatives-volume-rate}
\end{align}
We take time derivatives separately on the two halves.

Local $H^1$ approximation gives
\begin{align}
 &\partial_t[w^p\partial_x(\chem-\chem(Q))]
 -\partial_x[w^p\partial_t(\chem-\chem(Q))]\notag\\
 &\qquad=w^p_t\partial_x(\chem-\chem(Q))-w^p_x\partial_t(\chem-\chem(Q)).
 \label{eq:exterior-mixed}
\end{align}
We integrate \eqref{eq:exterior-mixed} against $\zeta^2$ with interior
time cutoffs. By \eqref{eq:exterior-slices}, \eqref{eq:exterior-cutoff},
\eqref{eq:derivatives-balances} and \eqref{eq:derivatives-rates}, we obtain
\begin{align}
 \left|\int_0^T\!\int_{a_0t}^\infty \zeta^2w^p_t\partial_x(\chem-\chem(Q))\,dx\,d\ell\right|
 &\le C+C\|\zeta\nabla(\chem-\chem(Q))\|_{L^2}
 \le C(1+\|\zeta W\|_{L^2}).\label{eq:exterior-pairing}
\end{align}
The endpoint terms use the $L^\infty_tL^2_x$ bounds for $w^p$ and
$\partial_x(\chem-\chem(Q))$. The spatial cutoff errors vanish by
\eqref{eq:exterior-finite}.
By \eqref{eq:exterior-fluid}, \eqref{eq:derivatives-balances},
\eqref{eq:exterior-correction} and \eqref{eq:derivatives-volume-rate}, we have
\begin{align*}
 \left\|\zeta\left(\partial_x(\chem-\chem(Q))+\frac{R\theta}{v}W^*\right)\right\|_{L^2}
 &\le C,\\
 \left\|\zeta\left(w^p_t-m(W^*)_t-\frac{R\theta}{v^2}W^*\right)\right\|_{L^2}
 &\le(C\eta+\nu)\|\zeta W\|_{L^2}+C_\nu .
\end{align*}
Substitution in \eqref{eq:exterior-pairing} and the Cauchy--Schwarz
inequality yield
\begin{align}
 \int_0^T\!\int_{d_2t}^\infty \zeta^2\frac{R^2\theta^2}{v^3}|W^*|^2\,dx\,d\ell
 &\le-\int_0^T\!\int_{d_2t}^\infty \zeta^2\frac{mR\theta}{v}(W^*)_tW^*\,dx\,d\ell
 +(C\eta+\nu)\|\zeta W\|_{L^2}^2\notag\\
 &\quad+C_\nu(1+\|\zeta W\|_{L^2}).\label{eq:exterior-absorb}
\end{align}
By \eqref{eq:derivatives-volume-rate} and \eqref{eq:exterior-correction},
replacing $mR\theta/v$ by its value at the fixed pair costs at most
$C\eta(1+\|\zeta W\|_{L^2}^2)$.
On each time half $I$, \eqref{eq:exterior-cutoff} gives
\begin{align*}
 \left|\int_0^T\!\int_{d_2t}^\infty \zeta^2(W^*)_tW^*\,dx\,d\ell\right|
 &\le\sup_{t\in I}\|\zeta W^*(t)\|_{L^2_x}^2
 +\|\zeta_tW^*\|_{L^2}\|\zeta W^*\|_{L^2}
 \le C(1+\|\zeta W\|_{L^2}).
\end{align*}
Since $\inf R^2\theta^2/v^3>0$, we choose $\nu$ and then $\eta$ small
and apply Young's inequality in \eqref{eq:exterior-absorb}.
Thus $\|\zeta W\|_{L^2}\le C$ in both cases.
As $\zeta=1$ on $\Omega(a_1)$, \eqref{eq:derivatives-electric},
\eqref{eq:derivatives-balances} and \eqref{eq:derivatives-rates} give
\begin{align}
 \|(f,g_e,u_t+sJ,\theta_t+sL,\nabla(\chem-\chem(Q),\theta-\Theta))\|_{L^2(\Omega(a_1))}
 &\le C .\label{eq:exterior-physical}
\end{align}

For $y>0$ with $1/y>\bg$, we have
\begin{align*}
 \frac d{dy}\big(\tau\log(1/y-\bg)-R\theta\log y\big)
 &=-\frac{\tau}{y(1-\bg y)}-\frac{R\theta}{y}<0 .
\end{align*}
The endpoint limits are $+\infty$ and $-\infty$.
Thus \eqref{eq:exterior-neutral} determines $v_n$ in a compact neutral range.
The implicit function theorem and \eqref{eq:exterior-errors} give
\begin{align}
 |(v_n-V,\pi,H_n)|&\le C|\state-Q|,\notag\\
 |\nabla(v_n-V,\pi,H_n)|
 &\le C|\nabla(\chem-\chem(Q),\theta-\Theta)|
 +C|\state-Q|\,|\nabla(V,\Theta)| .
 \label{eq:exterior-inverse}
\end{align}
Indeed, these differences vanish identically in $(V,\Theta)$ when
$\chem-\chem(Q)=\theta-\Theta=0$. Combining \eqref{eq:exterior-inverse}
with \eqref{eq:exterior-fluid}, \eqref{eq:exterior-products}
and \eqref{eq:exterior-physical}, we obtain \eqref{eq:exterior-first}.

We now assume \eqref{eq:exterior-strip}. Lemma~\ref{thm:layer},
\eqref{eq:exterior-neutral} and \eqref{eq:exterior-errors} give
\begin{align}
 q\phi_s-R\theta\log V_s&=\tau\log(1/v_n-\bg)-R\theta\log v_n,\notag\\
 r_v&=V_s(e^{qr_\phi/(R\theta)}-1),\qquad r_S=qr_\phi/\theta .
 \label{eq:derivatives-static}
\end{align}
Primes denote spatial derivatives at fixed $(v_n,\theta)$.
The parameter estimates in Lemma~\ref{thm:layer} and the chain rule give
\begin{align*}
 &|\partial_x\phi_s-\phi_s'-\tfrac{\tau}{q}\partial_x\log(1/V-\bg)|
 +|\partial_x F_s-F_s'|\\
 &\qquad\le C|\partial_x(v_n-V,\theta-\Theta)|
 +C(|b-\bg|+\HH+|\state-Q|)|\partial_x(V,\Theta)|.
\end{align*}
The right-hand side is bounded in $L^2(\Omega(a_1))$ by
\eqref{eq:exterior-inverse}, \eqref{eq:exterior-first},
\eqref{eq:exterior-fluid} and \eqref{eq:exterior-products}.
Subtracting the stationary equations from \eqref{eq:poisson-pair}
and using \eqref{eq:exterior-poisson}, we obtain on $\Omega(a_1)$
\begin{align}
 \|(r_\phi)_x-vr_E-F_s r_v\|_{L^2}&\le C,\notag\\
 \left\|\frac{\varepsilon}{q}(r_E)_x-v(e^{q\phi/\tau}+b)
 +V_s(e^{q\phi_s/\tau}+b)+V(e^{q\Phi/\tau}+\bg)-1\right\|_{L^2}
 &\le C .\label{eq:derivatives-static-rows}
\end{align}
By \eqref{eq:derivatives-static}, the first charge in the second line
equals the value at $y=r_\phi$ of
\begin{align*}
 y&\longmapsto V_s e^{qy/(R\theta)}
 \left(\frac{e^{q(\phi_s+\Phi+y)/\tau}}{1/V-\bg}+b\right).
\end{align*}
Since $b\ge0$, its derivative lies between two positive constants
on the segment joining $0$ and $r_\phi$.
At $y=0$, the charge difference reduces to
\begin{align*}
 &\big(V_se^{q\phi_s/\tau}-V(1/V-\bg)\big)
 \left(\frac{e^{q\Phi/\tau}}{1/V-\bg}-1\right).
\end{align*}
Its absolute value is at most
$C(\HH+|\state-Q|)|\Phi-\tfrac{\tau}{q}\log(1/V-\bg)|$
by Lemma~\ref{thm:layer} and \eqref{eq:exterior-inverse}.
Hence \eqref{eq:exterior-products} and the mean value theorem give a
function $a_3$ with $0<c\le a_3\le C$ such that
\begin{align}
 \left\|\frac{\varepsilon}{q}(r_E)_x-a_3 r_\phi\right\|_{L^2(\Omega(a_1))}
 &\le C .\label{eq:exterior-charge-positive}
\end{align}

We take $\zeta_2$ increasing between $a_1$ and $a_2$.
By \eqref{eq:exterior-strip}, we have
\begin{align*}
 \|\zeta_{2,x}(r_\phi,r_E)\|_{L^2}^2
 &\le C\int_0^T\!\int_{a_1t<x<a_2t}
 \frac{r_\phi^2+r_E^2}{t^2}\,dx\,d\ell\le C .
\end{align*}
For $\lambda'>0$, we integrate $\partial_x(e^{-\lambda'x}\zeta_2^2r_\phi r_E)$.
Using \eqref{eq:derivatives-static-rows}, \eqref{eq:exterior-charge-positive},
$|F_s|\le C\eta$ and $|r_v|\le C|r_\phi|$, we obtain by Young's inequality
\begin{align*}
 &\int_0^T\!\int_{a_1t}^\infty e^{-\lambda'x}\zeta_2^2
 \left(vr_E^2+\frac{qa_3}{\varepsilon}r_\phi^2\right)\,dx\,d\ell\\
 &\qquad\le C+C(\lambda'+\eta+\nu)
 \int_0^T\!\int_{a_1t}^\infty e^{-\lambda'x}\zeta_2^2(r_E^2+r_\phi^2)\,dx\,d\ell
\end{align*}
for fixed small $\nu>0$, with the first constant depending on $\nu$.
We absorb the last term for small $\eta,\lambda'$ and let $\lambda'\downarrow0$.
Monotone convergence, \eqref{eq:derivatives-static-rows} and
\eqref{eq:exterior-charge-positive} give
\begin{align*}
 \|(r_\phi,r_E,\partial_x r_\phi,\partial_x r_E)\|_{L^2(\Omega(a_2))}
 &\le C .
\end{align*}
Differentiating \eqref{eq:derivatives-static} and using
Lemma~\ref{thm:layer}, we have
\begin{align*}
 |\partial_x(r_v,r_S)|
 &\le C|(r_\phi)_x|+C|r_\phi|\big(1+|\partial_x(v_n,\theta)|\big).
\end{align*}
Since $r_\phi$ is bounded, \eqref{eq:exterior-small}, \eqref{eq:exterior-fluid}
and \eqref{eq:exterior-inverse} now yield \eqref{eq:exterior-second}.
The reflection $(x,b(x),u,E)\mapsto(-x,b(-x),-u,-E)$ gives the left exterior estimates.
\end{proof}

We next estimate the derivatives of the perturbation and its $L^2$ norm on $0<y<16$.
We use $r=ix$, $a=a_i$ and $y=r-at$ as in Lemma~\ref{lem:scalar-slope}.
On each interval $[t_b,n]$, we use elapsed time $\ell$ in the integrals, with
\begin{align*}
 T&=n-t_b,\qquad t=t_b+\ell,\qquad r=a(t_b+\ell)+y,\qquad 0\le\ell\le T .
\end{align*}

\begin{lemma}\label{lem:scalar-derivatives}
We consider a strong solution of \eqref{eq:nsp} and the profiles $Q_i$ of
Lemma~\ref{lem:scalar-slope} with $k_0$ sufficiently large.
We assume that \eqref{eq:regional-assumption} and \eqref{eq:absolute} hold
on $[\entry,n]$ for $n\le\switch$.
For $i=-$ and $n>\switch$, we require both bounds on $[\entry,\switch]$
and $[\switch,n]$, possibly with different constants.
Depending only on the bound $M$ on the first interval, we choose $\kappa_0$ and then $d_*$ sufficiently small.
Then, for sufficiently small $\sizew$, the following estimates hold on each
interval with its corresponding bound $M$.
\begin{align}
 &\|\nabla(\chem-\chem(Q_i),u-U_i,\theta-\Theta_i)\|_{L^2_{t,x}}^2
 +\|(E_t,\partial_y(\nu_w W_y))\|_{L^2_{t,x}}^2\notag\\
 &\qquad+\int_0^T\!\int_0^{16} |\state-Q_i|^2\,dy\,d\ell+\frac1\omega\int_0^T\!\int_0^\infty Kf_W^2\,dy\,d\ell
 \le C_M .\label{eq:scalar-derivative-strip}
\end{align}
The constant $C_M$ is independent of the interval length.
For $i=-$, we also have
\begin{align*}
 \int_0^T\!\int_0^\infty K(t_b+\ell,y)^3\,dy\,d\ell&\to0
 \qquad\text{as }\sizew\to0 .
\end{align*}
\end{lemma}

\begin{proof}
We first work at fixed $y$ and use $L_w=\nu_w W_y$ from Lemma~\ref{lem:scalar-slope}.
By \eqref{eq:scalar}, \eqref{eq:regional-total} and \eqref{eq:regional-assumption}, we obtain
\begin{align}
 \int_0^T\!\int_0^\infty Kf_W^2\,dy\,d\ell&\le k_0^2\omega^2\int_0^T\!\int_0^\infty K|iu-U|^2\,dy\,d\ell
 \notag\\
 &\le k_0^2\omega\int_0^T R_i(t_b+\ell)\,d\ell\le k_0^2\omega M .
 \label{eq:scalar-force-bound}
\end{align}
We test \eqref{eq:scalars-dual} with $B=Z_w$ and $\eta_*=L_w$.
Integration by parts gives
\begin{align}
 &\frac12\frac{d}{dt}\int L_w^2+\int\nu_w|\partial_y L_w|^2
 +\frac{c(g_i)-a}{2}L_w(t,0)^2\notag\\
 &\qquad=-\nu_w(g_i)g_i'L_w(t,0)
 -\int\left(\frac12 c_W W_y L_w^2+\nu_w f_W K\partial_y L_w\right).
 \label{eq:scalars-slope-energy}
\end{align}
For any smooth bounded $B_*$ with far-field value $W_\infty$ and
$|g_i-B_*(t,0)|\lesssim b_0$, we obtain
\begin{align}
 \int_0^T\!\int_0^\infty |\partial_y L_w|^2\,dy\,d\ell
 &\le C b_0^2+C_M\omega b_0+C\omega\int_0^T\!\int_0^\infty K^3\,dy\,d\ell,\notag\\
 \int_0^T\!\int_0^\infty K^3\,dy\,d\ell
 &\le C b_0^3+C\|\partial_y L_w\|_{L^2_{t,y}}
       \|K(W-B_*)\|_{L^2_{t,y}}+C\int_0^T\!\int_0^\infty |\partial_y B_*|^3\,dy\,d\ell.
 \label{eq:scalars-slopes}
\end{align}
Indeed, \eqref{eq:scalar-slope-bound} gives
$\sup_t\int L_w^2+\int_0^T L_w(t,0)^2\,d\ell\lesssim b_0^2$.
The first estimate follows from \eqref{eq:scalars-slope-energy},
\eqref{eq:scalars-inlet}, $|c_W|\lesssim\omega$ and
$\int_0^T\!\int_0^\infty K^2 f_W^2\,dy\,d\ell\lesssim_M b_0\omega$ by \eqref{eq:scalar-force-bound}.
For the second estimate, choose a closed interval about zero in the domain
of the neutral isentrope containing the range of $W$ by Lemma~\ref{lem:scalar-slope}.
Only in the following primitive, extend $\nu_w$ by its endpoint values outside
this interval. The extension is continuous and bounded above and below by
positive constants independent of $B_*$. Thus
\begin{align*}
 \left|\int_{B_*}^W\nu_w(z)\,dz\right|&\lesssim |W-B_*|,\qquad
 \partial_y\int_{B_*}^W\nu_w(z)\,dz=L_w-\nu_w(B_*)\partial_y B_* .
\end{align*}
The boundary term at zero is bounded by $C b_0\int_0^T L_w(t,0)^2\,d\ell
\lesssim b_0^3$. At infinity we first use a cut-off on $[0,2A]$ equal to one
on $[0,A]$ with derivative bounded by $C/A$. Its error tends to zero
as $A\to\infty$ since the primitive is bounded and $L_w\in L^2_{t,y}$
for finite $T$. Hence integration by parts and Young's inequality give
\begin{align*}
 \int_0^T\!\int_0^\infty |L_w|^3\,dy\,d\ell
 &=\int_0^T\!\int_0^\infty |L_w|L_w\left(\partial_y\int_{B_*}^{W}\nu_w(z)\,dz
                       +\nu_w(B_*)\partial_y B_*\right)\,dy\,d\ell\\
 &\le C b_0^3+C\int_0^T\!\int_0^\infty K|\partial_y L_w|\,|W-B_*|\,dy\,d\ell
\\
 &\quad+\tfrac12\int_0^T\!\int_0^\infty |L_w|^3\,dy\,d\ell+C\int_0^T\!\int_0^\infty |\partial_y B_*|^3\,dy\,d\ell.
\end{align*}

We first treat $i=+$ up to $\switch$. When $\delta_S/\acurv<\kappa_0$, we claim that
\begin{align}
 (W_y)_+&\le C\min\{b_0,(\acurv(t-\entry))^{-1}\}.
 \label{eq:scalar-positive-slope}
\end{align}
We take $B_+=C_+/(\acurv(t-\entry))$ and test \eqref{eq:scalars-dual}
with $B=Z_w$ and $\eta_*=\eta_+=(L_w-B_+)_+$.
By \eqref{eq:scalar-slope-bound}, $\eta_+$ vanishes near $\entry$.
Since $m_i=0$ on $\{\eta_+>0\}$, we have
\begin{align*}
 &\frac12\frac{d}{dt}\int\eta_+^2+\int\nu_w|\partial_y\eta_+|^2\\
 &\quad=-\left[\nu_w(g_i)g_i'\eta_++(c(g_i)-a)(B_+\eta_++\eta_+^2/2)\right]_{y=0}\\
 &\qquad-\int\left[c_W W_y(B_+\eta_++\eta_+^2/2)+B_+'\eta_+\right]\le0 .
\end{align*}
Indeed, for large $C_+$, \eqref{eq:scalars-inlet} gives
$\nu_w(g_i)|g_i'|\le(c(g_i)-a)B_+$, and $c_W\gtrsim\acurv$ gives
$c_W W_y B_+\ge\acurv B_+^2/C_+=-B_+'$ on $\{\eta_+>0\}$.
This proves \eqref{eq:scalar-positive-slope}.

For both right-hand cases, we use
\begin{align*}
 \lambda_r&=\chi\big(\acurv\delta_S(y-2-(\sigma-a)(t-\entry))\big),
 \qquad \lambda_l=1-\lambda_r,\\
 \eta_l(z)&=(z-J_0)^4,\qquad
 \eta_r(z)=\eta_l(z)+\zeta_0(z/(R_1J_0))(z^4-\eta_l(z)).
\end{align*}
The smooth cut-off $0\le\zeta_0\le1$ equals one on $[-1,1]$ and vanishes outside $[-2,2]$.
For $R_1$ large, the cubic difference $z^4-(z-J_0)^4$ gives
$\eta_r''(z)=12z^2+O(z^2/R_1)$ on the transition region.
Thus $\eta_r(z)\sim z^4$, $|\eta_r'(z)|\lesssim |z|^3$ and
$\eta_r''(z)\gtrsim z^2$. We define the fluxes by
\begin{align*}
 q_l(z)&=\int_{J_0}^z\eta_l'(\xi)(c(\xi)-a)\,d\xi,\qquad
 q_r(z)=\int_0^z\eta_r'(\xi)(c(\xi)-a)\,d\xi,\\
 B_f(z)&=\int_0^z(\eta_r'-\eta_l')(\xi)\nu_w(\xi)\,d\xi .
\end{align*}
On $|z|\le2R_1J_0$, Lemma~\ref{lem:geometry} and $\delta_S\lesssim\acurv$
give $|c(z)-\sigma|\lesssim\acurv\delta_S$.
We evaluate the flux difference at zero and integrate its derivative
$(\eta_r'-\eta_l')(c-\sigma)$, which vanishes outside this interval. Hence
\begin{align*}
 |q_r-q_l-(\sigma-a)(\eta_r-\eta_l)|&\lesssim\acurv\delta_S^5,\qquad
 |B_f|\lesssim\delta_S^4 .
\end{align*}
For $E_4=\int\sum_{j=l,r}\lambda_j\eta_j(W)$, \eqref{eq:scalar} yields
\begin{align*}
 E_4'+\int\sum_j\lambda_j\eta_j''\nu_w K^2
 &=q_l(g_i)-\eta_l'(g_i)L_w(t,0)
   +\int(\lambda_r)_{yy}B_f(W)\\
 &\quad+\int(\lambda_r)_y\big(q_r-q_l-(\sigma-a)(\eta_r-\eta_l)\big)
   +\int\sum_j\lambda_j\eta_j'f_W K .
\end{align*}
By \eqref{eq:scalar-initial}, $E_4(\entry)\lesssim\delta_S^4(1+1/(\acurv\delta_S))\to0$.
The boundary terms are $O(|\theta^*-\theta_*|^4+b_0^4)$ after integration by
\eqref{eq:scalars-inlet} and \eqref{eq:scalar-slope-bound}.
Since $\|(\lambda_r)_{yy}\|_{L^1}\lesssim\acurv\delta_S$, \eqref{eq:wave-times}
bounds the two terms with differentiated weights by $C\acurv\delta_S^5\switch=Cd_*$.

The distance $H_f=(W-J_0)_++(-W)_+$ from $[0,J_0]$ satisfies
$\int H_f^4\lesssim E_4$. Convexity and \eqref{eq:scalar-force-bound} give
\begin{align}
 \sup_t E_4+\int_0^T\!\int_0^\infty K^2(W-J_0\lambda_l)^2\,dy\,d\ell
 &\le Cd_*+\epsilon_1+
 C_M\left(\omega\int_0^T\!\int_0^\infty K(\delta_S^6+H_f^6)\,dy\,d\ell\right)^{1/2}.
 \label{eq:scalar-right-fourth}
\end{align}
By \eqref{eq:wave-times} and \eqref{eq:scalar-slope-bound},
$\omega\delta_S^6\int_0^T\!\int_0^\infty K\,dy\,d\ell\lesssim d_*\omega b_0\delta_S/\acurv\to0$.
If $\delta_S/\acurv\ge\kappa_0$, then $H_f\lesssim b_0\lesssim_{\kappa_0}\delta_S$.

If $\delta_S/\acurv<\kappa_0$, we use $K=2(W_y)_+-W_y$ and integrate a primitive of $H_f^6$.
By \eqref{eq:scalar-positive-slope}, we have
\begin{align*}
 \int K H_f^6
 &\le C\min\{b_0,(\acurv(t-\entry))^{-1}\}\|H_f\|_{L^\infty}^2 E_4+|g_b|^7/7,\\
 \|H_f\|_{L^\infty}^2
 &\lesssim |g_b|^2+
 \left(\min\{b_0,(\acurv(t-\entry))^{-1}\} E_4\right)^{2/5}.
\end{align*}
Indeed, if $H_f=z>2|g_b|$, then $H_f\ge z/2$ on an interval of length
at least $z/(2\|(W_y)_+\|_{L^\infty})$ to the left for $W>J_0$ and to the right for $W<0$.
For $\xi_0>1$, we split the integral at $t-\entry=1/(\acurv b_0)$ to obtain
\begin{align*}
 \int_{\entry}^\infty\min\{b_0,(\acurv(t-\entry))^{-1}\}^{\xi_0}\,dt
 &\lesssim_{\xi_0} b_0^{\xi_0-1}/\acurv .
\end{align*}
Hölder's inequality and \eqref{eq:scalars-inlet} now yield
\begin{align*}
 \acurv\int_0^T\!\int_0^\infty K H_f^6\,dy\,d\ell
 &\lesssim\acurv b_0^3|\theta^*-\theta_*|^4
 +\sqrt{\acurv b_0}\,|\theta^*-\theta_*|^2\sup_t E_4
 +b_0^{2/5}(\sup_t E_4)^{7/5}.
\end{align*}
Since $\omega\le\acurv$ in this case, Young's inequality in
\eqref{eq:scalar-right-fourth} gives in both cases
\begin{align*}
 \sup_t E_4+\int_0^T\!\int_0^\infty K^2(W-J_0\lambda_l)^2\,dy\,d\ell&\le Cd_*+\epsilon_1 .
\end{align*}
We use $B_*=J_0\lambda_l$ in \eqref{eq:scalars-slopes}.
By \eqref{eq:wave-times}, $\int_0^T\!\int_0^\infty |\partial_y B_*|^3\,dy\,d\ell\lesssim\acurv^2\delta_S^5\switch=\acurv d_*$.
After division by $\omega$, the product in the second estimate satisfies
\begin{align*}
 \frac C\omega\|\partial_y L_w\|_{L^2_{t,y}}\|K(W-B_*)\|_{L^2_{t,y}}
 &\le\frac{\epsilon}{\omega^2}\int_0^T\!\int_0^\infty |\partial_y L_w|^2\,dy\,d\ell+C_\epsilon(d_*+\epsilon_1).
\end{align*}
Since $b_0/\omega\lesssim\kappa_0+\entry^{-1/4}$ in the restricted case
and $b_0/\omega=b_0$ otherwise, the first estimate in \eqref{eq:scalars-slopes} yields
\begin{align}
 \frac{b_0+\int_0^T\!\int_0^\infty K^3\,dy\,d\ell}{\omega}+\frac{1}{\omega^2}\int_0^T\!\int_0^\infty |\partial_y L_w|^2\,dy\,d\ell
 &\le C_M(d_*+\kappa_0+\kappa_0^2)+\epsilon_1 .
 \label{eq:scalars-switch}
\end{align}

For $i=-$, we restrict the interval to the first time at which $\int_0^T\!\int_0^\infty K^3\,dy\,d\ell=1$,
if such a time exists. Since $\omega=1$ on the left, \eqref{eq:scalars-slopes}
and \eqref{eq:scalars-switch} give on both sides
\begin{align}
 \frac{b_0+\int_0^T\!\int_0^\infty K^3\,dy\,d\ell}{\omega}+\int_0^T\!\int_0^\infty |\partial_y L_w|^2\,dy\,d\ell&\le C_M .
 \label{eq:scalar-cubic-bound}
\end{align}

From now on, time derivatives are taken at fixed $r$.
We use $u,E$ for the reflected components $iu,iE$ and evaluate $b,\HH,\JJ$ at $ir$.
Thus $(d,w,\theta-\Theta,\psi,E)=\state-Q_i$ in these coordinates.
For $0<a_0<a$, Lemma~\ref{thm:layer} gives, on $r\ge a_0\entry$,
\begin{align*}
 &\|\,|b-\bg|+\HH\|_{L^2}+\|\,|b-\bg|+\HH\|_{L^\infty}
 +\|\partial_r b\|_{L^1}+\|\JJ\|_{L^1}=\epsilon_1 .
\end{align*}
By \eqref{eq:absolute} and Lemma~\ref{lem:scalar-slope}, $w$ tends to zero uniformly
on $r>at$. Hence $f_W=k_0m_i\omega s w$ there.
The slope bounds and \eqref{eq:regional-assumption} give
\begin{align}
 &\int_0^T\!\int_0^\infty K(|b-\bg|+\HH)^2\,dy\,d\ell\lesssim b_0\epsilon_1,\qquad
 \|K(|b-\bg|+\HH)\|_{L^2_{t,r}}\lesssim b_0\epsilon_1,\notag\\
 &\|(K^2,W_{yy},K|\state-Q_i|,W_t+cW_y)\|_{L^2_{t,r}}
 +\int_0^T\!\int_0^\infty K^2|\state-Q_i|\,dy\,d\ell\notag\\
 &\qquad\lesssim_M
 \left(\frac{b_0+\int_0^T\!\int_0^\infty K^3\,dy\,d\ell}{\omega}\right)^{1/2}
 +\|\partial_y L_w\|_{L^2_{t,r}} .
 \label{eq:scalars-small}
\end{align}
Indeed, \eqref{eq:scalar} gives $W_t+cW_y=\partial_y L_w+f_W K$ and
$\nu_w W_{yy}=\partial_y L_w-\nu_w' W_y^2$.
The Cauchy--Schwarz inequality bounds the last integral by $(M\int_0^T\!\int_0^\infty K^3\,dy\,d\ell/\omega)^{1/2}$.

We now verify the hypotheses of Lemma~\ref{lem:derivatives}.
Differentiating \eqref{eq:poisson-pair} in time and integrating
$\partial_r(\phi_t E_t)$ over $\RR$, we obtain
\begin{align*}
 \int_\RR\left(vE_t^2+\frac{q^2v}{\varepsilon\tau} e^{q\phi/\tau}\phi_t^2\right)
 &=-\int_\RR u_r\left(EE_t+\frac q\varepsilon(e^{q\phi/\tau}+b)\phi_t\right),\\
 \|(\phi_t,E_t)\|_{L^2}&\lesssim\|u_r\|_{L^2}.
\end{align*}
Lemma~\ref{thm:poisson} justifies the differentiation.
On $a_0t<r<at$, \eqref{eq:contact-pointwise} gives
$|(\Theta_c)_r|\lesssim|\theta^*-\theta_*|t^{-17/16}+l(t)$ with
$\int_0^T t l(t)^2\,d\ell\lesssim|\theta^*-\theta_*|^2$.
Thus \eqref{eq:regional-assumption} bounds $u_r,\theta_r$ in $L^2_{t,r}$ there.

We extend $W$ by $g_i$ to $y<0$ and take
$w^p=u-iU_c-\chi(y+1)(U(W)-iU_c)$.
The estimates on $-1\le y\le0$ in Lemma~\ref{lem:scalar-slope},
\eqref{eq:contact-residuals} and \eqref{eq:scalars-inlet} give on $r>a_0t$
\begin{align*}
 \sup_t\|w^p(t)\|_{L^2_r}
 +\|(w^p_r,w^p_t-w_t,W_t+cW_y)\|_{L^2_{t,r}}&\le C_M .
\end{align*}
In particular, $\int_0^T t|g_i'|^2\,d\ell$ controls the time derivative of the extension.
We convolve $W$ in $r$ with a smooth nonnegative kernel of mass one supported in
$[-1,1]$ and denote the result by $\widetilde W$.
For $a_0<a_b<a$ and $|h|\le1$, the fundamental theorem of calculus on each side
of $r=at$ gives
\begin{align*}
 \int_0^T\!\int_{a_bt}^{\infty} |W_y(t,r+h-at)-W_y(t,r-at)|^2\,dr\,d\ell
 &\lesssim h^2\int_0^T\!\int_0^\infty |W_{yy}|^2\,dy\,d\ell+|h|\int_0^T K(t,0)^2\,d\ell .
\end{align*}
The same bound for $cW_y$ includes $Ch^2\int_0^T\!\int_0^\infty K^4\,dy\,d\ell$.
Since derivatives of the kernel have integral zero, \eqref{eq:scalars-small}
and \eqref{eq:scalar-slope-bound} imply on $r>a_bt$
\begin{align}
 &\|(\widetilde W_r-W_y,\widetilde W_t-W_t,\widetilde W_{rr},\widetilde W_{rt})\|_{L^2_{t,r}}
 +\|\widetilde W-W\|_{L^4_{t,r}}\le C_M,\notag\\
 &\sup_t\|(\widetilde W-W,\widetilde W_r,\widetilde W_{rr})(t)\|_{L^2_r}
 \lesssim\sup_t\|W_y(t)\|_{L^2_y}\lesssim b_0 .
 \label{eq:scalar-smoothing}
\end{align}
We evaluate the isentrope at $\widetilde W$ and choose in Lemma~\ref{lem:derivatives}
\begin{align*}
 \widetilde Q&=(\widetilde V,\widetilde U,\widetilde\Theta,
 \widetilde\Phi,\widetilde F),\qquad \widetilde F=\widetilde\Phi_r/\widetilde V,\\
 (\widetilde K,\widetilde J,\widetilde L)&=(\widetilde V_r,\widetilde U_r,\widetilde\Theta_r),
 \qquad (A,B)=\left(-\frac{\tau\widetilde J}{q\widetilde V(1-\bg\widetilde V)},0\right)
\end{align*}
with speed $\widetilde c=c(\widetilde W)$.
For finite $n$, \eqref{eq:strong}, \eqref{eq:scalar-smoothing} and
Lemmas~\ref{thm:poisson} and~\ref{lem:scalar-slope} give \eqref{eq:exterior-finite}.
By \eqref{eq:absolute}, \eqref{eq:scalar-slope-bound} and \eqref{eq:scalar-smoothing},
we have \eqref{eq:exterior-slices} and \eqref{eq:exterior-small}. Moreover,
\begin{align*}
 &\|(\widetilde W_r^2,\widetilde W_t+\widetilde c\widetilde W_r,
      \nabla\widetilde K,\nabla\widetilde J,\nabla\widetilde L)\|_{L^2_{t,r}}\le C_M,\\
 &\|\widetilde W_r(|\state-\widetilde Q|+|b-\bg|+\HH)\|_{L^2_{t,r}}\\
 &\qquad\lesssim\|\widetilde W_r-W_y\|_{L^2_{t,r}}+\|\widetilde W_r^2\|_{L^2_{t,r}}
 +\|K(|\state-Q_i|+|b-\bg|+\HH+|\widetilde W-W|)\|_{L^2(r>at)}
 \le C_M .
\end{align*}
These estimates follow from \eqref{eq:scalars-small} and \eqref{eq:scalar-smoothing}
by Hölder's inequality and the chain rule. They give \eqref{eq:exterior-products}
and \eqref{eq:exterior-fluid}--\eqref{eq:exterior-transport}, since
$\widetilde J=-\widetilde c\widetilde K$ and
$\|U_t+\widetilde c\widetilde J\|_{L^2_{t,r}}\le C_M$.
For \eqref{eq:exterior-residuals} and \eqref{eq:exterior-weak}, we use
\begin{align*}
 \partial_r p(\widetilde Q)+q\widetilde F&=-\widetilde c^2\widetilde K,\qquad
 C_v\widetilde c\widetilde L=p(\widetilde Q)\widetilde J,\\
 \tfrac{q\widetilde V}{\tau} e^{q\widetilde\Phi/\tau}A+\widetilde J(e^{q\widetilde\Phi/\tau}+\bg)&=0 .
\end{align*}

We take $a_b<a_d<a_e<a$ and use \eqref{eq:exterior-neutral} and
\eqref{eq:exterior-errors} for $\widetilde Q$.
Neutrality gives $\tau\log(1/v_n-\bg)-R\theta\log v_n=\chem$.
Hence $v_n$ is independent of the smoothing.
For the stationary solution $(v^s,\phi^s,E^s)$ at $(v_n,\theta)$, we have
$v=v^s\exp(q(\phi-\phi^s)/(R\theta))$.
The charge is strictly increasing in $\phi-\phi^s$ with derivative bounded below.
By \eqref{eq:poisson-pair} and Lemma~\ref{thm:layer}, we obtain
\begin{align*}
 |\phi-\phi^s|&\lesssim |E_r|+|v^s(e^{q\phi^s/\tau}+b)-1|
 \lesssim |E_r|+|b-\bg|+\HH .
\end{align*}
Thus \eqref{eq:absolute} and \eqref{eq:scalar-smoothing} give
\begin{align*}
 \int_0^T\!\int_{a_dt}^{a_et}
 \frac{|\phi-\phi^s|^2+|E-E^s-\widetilde F|^2}{t^2}\,dr\,d\ell
 &\le C\int_0^T(t_b+\ell)^{-2}\,d\ell .
\end{align*}
This verifies \eqref{eq:exterior-strip}. On $r>at$, we return to $W$ and use
\begin{align*}
 (\pi,H_n)&=(P,S)(v_n,\theta)-(P_a,S(Q_i)),\\
 (r_v,r_S,r_\phi,r_E)&=(v-v^s,R\log(v/v^s),\phi-\phi^s,E-E^s-\Phi_r/V).
\end{align*}
By \eqref{eq:scalars-small} and \eqref{eq:scalar-smoothing},
$\widetilde F-\Phi_r/V$ and its spatial derivative belong to $L^2_{t,r}$,
as do the first derivatives of the differences of the two neutral profiles.
Consequently, \eqref{eq:exterior-first} and \eqref{eq:exterior-second} yield
\begin{align}
 \|\nabla(\chem-\chem(Q_i),w,\theta-\Theta,\pi,H_n)\|_{L^2_{t,r}}
 +\|E_t\|_{L^2_{t,r}}&\le C_M,\label{eq:scalars-physical}\\
 \|(r_v,r_S,r_\phi,r_E)\|_{L^2_{t,r}}
 +\|\partial_r(r_v,r_S,r_\phi,r_E)\|_{L^2_{t,r}}&\le C_M .
 \label{eq:scalars-static}
\end{align}

We now estimate $w$ and $\pi$ at fixed $r$.
We regard the stationary solution as a function of $(r,W,\pi,H_n)$ with
end pressure and entropy $(P_a+\pi,S(Q_i)+H_n)$ and set
\begin{align*}
 \mathcal D_v&=v^s-v_n,\qquad \mathcal D_s=R\log(v^s/v_n),\\
 \Gamma&=\Pi^s-P_a-\pi-q(b-\bg)\Phi .
\end{align*}
Lemma~\ref{thm:layer} bounds $\mathcal D_v,\mathcal D_s$ and their first two
parameter derivatives by $C\HH$, also after one spatial derivative at fixed parameters.
Its pressure estimate and the identity
$\Gamma=\Pi^s-P_a-\pi-q(b-\bg)\tfrac{\tau}{q}\log(1/v_n-\bg)
+q(b-\bg)(\tfrac{\tau}{q}\log(1/v_n-\bg)-\Phi)$ give
\begin{align}
 |\Gamma|+|\Gamma_W|&\lesssim (|b-\bg|+\HH)(|b-\bg|+\HH+|\pi|+|H_n|),\notag\\
 |\Gamma_\pi|+|\Gamma_{H_n}|&\lesssim |b-\bg|+\HH,\qquad
 \partial_r^0\Gamma=q(\partial_r b)(\phi^s-\Phi).
 \label{eq:scalars-gamma}
\end{align}

We introduce the corrected velocity, entropy and pressure differences
\begin{align*}
 b_u&=-s\nu_w/c,& b_H&=-s k_a\Theta_U/(c\Theta),& b_p&=P_S b_H,\\
 w_1&=w-b_u W_y,& H_1&=H_n-b_H W_y,& p_1&=\pi-b_p W_y .
\end{align*}
We also use $v'=v-\mathcal D_v=v_n+r_v$.
By \eqref{eq:regional-assumption} and \eqref{eq:scalars-small}--\eqref{eq:scalars-static}, we have
\begin{align}
 &\sup_t\|(w_1,H_1,p_1,v'-V)(t)\|_{L^2_r}^2\notag\\
 &\qquad+\int_0^T\!\int_0^\infty \left(|\partial_r(w_1,H_1,p_1,v'-V)|^2
 +\omega K|(w_1,H_1,p_1,v'-V)|^2\right)\,dy\,d\ell\le C_M .
 \label{eq:scalar-corrected-norms}
\end{align}
All four differences tend to zero uniformly.
Since $((b_u,b_H)W_y)_t=\partial_r((b_u,b_H)W_t)$, we have
\begin{align*}
 (w_1)_t&=B_u+\partial_r C_u,\qquad (H_1)_t=B_H+\partial_r C_H,\\
 (B_u,B_H)&=(w,H_n)_t+\partial_r\big((b_u,b_H)cW_y\big),\qquad
 (C_u,C_H)=-(b_u,b_H)(W_t+cW_y).
\end{align*}
All four coefficients belong to $L^2_{t,r}$ uniformly in $n$.
Below, $G_2$ denotes a nonnegative $L^2_{t,r}$ majorant with norm at most $C_M$,
which may increase from line to line.

Since $V_U=-1/c$, we have $V_t=U_r-s(W_t+cW_y)/c$.
In \eqref{eq:momentum-stress}, we subtract the stationary stress and use
$q b_r r_\phi=\partial_r(q(b-\bg)r_\phi)-q(b-\bg)(r_\phi)_r$.
Dividing the heat equation by $\theta$ gives the entropy balance. Thus
\begin{align}
 (v'-V)_t&=(w_1)_r+R_m-(\mathcal D_v)_t,\notag\\
 (w_1)_t&=-(p_1)_r+\partial_r J_u+R_u,\notag\\
 (H_1+r_S)_t&=\partial_r J_H+N_e-(\mathcal D_s)_t,\notag\\
 R_m&=\partial_r(b_uW_y)+s(W_t+cW_y)/c
 =s c_W\nu_w W_y^2/c^2+sf_W K/c,\notag\\
 R_u&=-sf_W K-q(b-\bg)(\Phi_r+(r_\phi)_r)
 -\Gamma_W W_y-\Gamma_\pi\pi_r-\Gamma_{H_n}(H_n)_r,\notag\\
 N_e&=k_v\theta_r^2/\theta^2+M_v u_r^2/\theta\lesssim K^2+G_2^2 .
 \label{eq:scalars-corrected}
\end{align}
The fluxes satisfy
\begin{align*}
 J_u&=M_v u_r-(\Pi-\Pi^s)+q(b-\bg)r_\phi-sL_w-b_u W_t-b_p W_y,\\
 J_H&=k_v\theta_r/\theta-b_H W_t,\qquad |J_u|+|J_H|\le G_2 .
\end{align*}
Indeed, \eqref{eq:scalars-static} and
$|E^2-(E^s)^2|\lesssim |r_E|+\HH K+K^2$ give $\Pi-\Pi^s\in L^2_{t,r}$.
The coefficients of $W_y$ cancel since
\begin{align*}
 sM_a+2c b_u-b_p&=0,\qquad s k_a\Theta_U/\Theta+c b_H=0 .
\end{align*}

For bounded $h$ satisfying $h_t=\partial_r J+T_h$ with $h_r,J\in L^2_{\rm loc}$
and $T_h\in L^1_{\rm loc}$, space-time mollification gives
\begin{align*}
 \partial_t F(h)&=\partial_r(F'(h)J)-F''(h)h_rJ+F'(h)T_h .
\end{align*}
The products converge in $L^1_{\rm loc}$ by the Cauchy--Schwarz inequality
and dominated convergence. For $F=F(r,h)$ the right-hand side includes $-F_{rh}J$.
We apply this rule componentwise, using time cut-offs of variation at most two.
All mixed norms below refer to $r\ge at$.
By \eqref{eq:scalar-slope-bound}, $\sup_r\int_{at\le r}K^2\,dt\lesssim b_0^2$.
Hence
\begin{align}
 \|(|b-\bg|+\HH)(w_1,p_1)\|_{L^2_{t,r}}
 &\lesssim\epsilon_1(1+\|(w,\pi)\|_{L^\infty_r L^2_t}).
 \label{eq:scalar-tail-product}
\end{align}
We separate the stationary entropy at zero pressure difference by setting
\begin{align*}
 r_0&=r_S+\mathcal D_s(r,W,\pi,H_n)-\mathcal D_s(r,W,0,H_1),\\
 A_e&=H_1^2/2+H_1r_0+\int_0^{H_1}z\,\partial_z\mathcal D_s(r,W,0,z)\,dz .
\end{align*}
Since $|r_0|\lesssim |r_S|+\HH(|\pi|+K)$, Lemma~\ref{thm:layer},
\eqref{eq:scalars-physical} and \eqref{eq:scalars-static} yield
\begin{align*}
 \|(r_0,(r_0)_r)\|_{L^2_{t,r}}
 &\lesssim_M1+\epsilon_1\|(w,\pi)\|_{L^\infty_r L^2_t},
 \qquad \sup_t\int|A_e|\lesssim_M1 .
\end{align*}
We multiply the entropy balance in \eqref{eq:scalars-corrected} by $H_1$.
Differentiation of $A_e$ gives
\begin{align*}
 (A_e)_t&=H_1(\partial_r J_H+N_e)+r_0(H_1)_t+C_e W_t,\qquad
 C_e=-\int_0^{H_1}\partial_W\mathcal D_s(r,W,0,z)\,dz .
\end{align*}
Using $W_t=-cW_y+\partial_r L_w+f_W K$, we obtain
\begin{align}
 (A_e)_t&=\partial_r J_e+T_e,\qquad J_e=H_1J_H+r_0C_H+C_eL_w,\notag\\
 T_e&=H_1 N_e-(H_1)_rJ_H+r_0B_H-(r_0)_r C_H
 +C_e(f_W K-cW_y)-(C_e)_r L_w,\notag\\
 |J_e|&\lesssim(|H_1|+|r_0|)G_2,\notag\\
 \|T_e\|_{L^1_{t,r}}&\lesssim_M1+\epsilon_1\|(w,\pi)\|_{L^\infty_r L^2_t}
 +\left(\int_0^T\!\int_0^\infty K H_1^2\,dy\,d\ell\right)^{1/2}.
 \label{eq:scalars-entropy}
\end{align}
Indeed, $|C_e|+|(C_e)_r|\lesssim\HH(|H_1|(1+K)+|(H_1)_r|)$.
We use \eqref{eq:scalars-small} and
$\int_0^T\!\int_0^\infty K^2|H_1|\,dy\,d\ell\le(\int_0^T\!\int_0^\infty K^3\,dy\,d\ell)^{1/2}(\int_0^T\!\int_0^\infty KH_1^2\,dy\,d\ell)^{1/2}$.

Since $b-\bg\in L^2(\RR)$, its convolution in the definition of $\HH$
tends to zero at infinity. On $r>at\ge a\entry$, Lemma~\ref{thm:layer}
therefore gives $|\partial_z\mathcal D_s(r,W,0,z)|\lesssim\HH=o(1)$
for $z$ between $0$ and $H_1$.
Thus
\begin{align}\label{eq:scalar-entropy-lower}
 A_e\ge{}&\left(\frac{1}{2}-C\HH\right)H_1^2-|H_1r_0|
 \ge\frac{1}{4}H_1^2-Cr_0^2 .
\end{align}
Testing \eqref{eq:scalars-entropy} with $\chi(y)$ and using
\eqref{eq:scalar-entropy-lower} gives
\begin{align*}
 \int_0^T\!\int_0^\infty \chi'(y)H_1^2\,dy\,d\ell
 &\lesssim_M1+\epsilon_1\|(w,\pi)\|_{L^\infty_r L^2_t}^2
 +\left(\int_0^T\!\int_0^\infty KH_1^2\,dy\,d\ell\right)^{1/2}.
\end{align*}
We next test with $\chi(y)\mathcal A$ from \eqref{eq:scalars-primitive}.
We mollify $\mathcal A$ with a nonnegative product kernel.
The measure term contributes at most $C\sup_t\int |A_e|\int d\mu_2\lesssim_M b_0$.
After integration by parts in $\partial_r|L_w|$, the remaining interior terms satisfy
\begin{align*}
 (-cK+f_W W_y)A_e&\le-c_*KH_1^2+CKr_0^2,\\
 |(A_e)_r|&\lesssim (|H_1|+|r_0|)|(H_1)_r|
 +|H_1||(r_0)_r|+\HH H_1^2(1+K),\\
 \int_0^T\!\int_0^\infty K(|J_e|+|(A_e)_r|)\,dy\,d\ell
 &\le C(\epsilon+\epsilon_1)\int_0^T\!\int_0^\infty KH_1^2\,dy\,d\ell
 +C_{M,\epsilon}b_0(1+\epsilon_1\|(w,\pi)\|_{L^\infty_r L^2_t}^2).
\end{align*}
The endpoint terms and the terms with $T_e$ or $\chi'$ carry a factor $O(b_0)$.
By \eqref{eq:scalar-slope-bound}, $\int_0^T\!\int_0^{1} KH_1^2\,dy\,d\ell\lesssim b_0$.
Young's inequality and the limit $\delta\to0$ therefore give
\begin{align}
 \int_0^T\!\int_0^\infty KH_1^2\,dy\,d\ell+b_0\int_0^T\!\int_0^\infty \chi'(y)H_1^2\,dy\,d\ell
 &\le C_M b_0(1+\epsilon_1\|(w,\pi)\|_{L^\infty_r L^2_t}^2).
 \label{eq:scalars-entropy-control}
\end{align}

We denote the inverse of $P$ at fixed entropy by $\mathcal V(P,S)$ and define
\begin{align*}
 F_1(z,W)&=V-\mathcal V(P_a+z,S(Q_i)),\qquad
 B_1(z,W)=\mathcal V(P_a,S(Q_i)+z)-V,\\
 A_l&=w_1^2/2+\int_0^{p_1}F_1(z,W)\,dz,\qquad
 F_l=w_1(B_1-v'+V+B_{1,z}r_S).
\end{align*}
We evaluate $B_1$ at $H_1$ and $F_1$ at $p_1$.
Since $v'=\mathcal V(P_a+\pi,S(Q_i)+H_n)+r_v$ and
$\mathcal V_P b_p+\mathcal V_S b_H=0$ at the profile, Taylor's formula gives
\begin{align}\label{eq:scalar-volume-remainder}
\begin{aligned}
 Z_l={}&B_1-v'+V+B_{1,z}r_S-F_1,\\
 |Z_l|\lesssim{}& |p_1H_1|+|r_v|+|r_S|+K|\state-Q_i|+K^2,\qquad
 (Z_l)_r\in L^2_{t,r}.
\end{aligned}
\end{align}
The mixed difference of $\mathcal V$ contributes $O(|p_1H_1|)$.
The $W$ derivatives of $F_1$ and $B_1$ vanish at $z=0$, so
\eqref{eq:scalars-small} controls their products with $W_y$.

For $h=w_1,p_1,H_1$, integration of $(h^2)_r$ from infinity,
\eqref{eq:scalar-corrected-norms} and \eqref{eq:scalar-slope-bound} yield
\begin{align}
 \int_0^T\|h\|_{L^\infty}^4\,d\ell+\int_0^T\!\int_0^\infty |h|^6\,dy\,d\ell&\lesssim_M1,\qquad
 \int_0^T\!\int_0^\infty K|h|^4\,dy\,d\ell\lesssim_M b_0 .
 \label{eq:scalars-fourth}
\end{align}
We use \eqref{eq:scalars-corrected} to compute $(A_l)_r+(F_l)_t$.
The mass equation cancels $w_1(w_1)_r$.
We split the coefficient of $(w_1)_t$ into $F_1+Z_l$ and use
$B_u+\partial_r C_u$ for the second part.
The term $-F_1(p_1)_r$ cancels the upper-limit term in $(A_l)_r$.
For each measurable subset $\mathcal O$ with spatial sections $\mathcal O(t)$, we obtain
\begin{align}
 (A_l)_r+(F_l)_t&=\partial_r J_l+T_l,\notag\\
 J_l&=F_1J_u+Z_l C_u+w_1 B_{1,z}J_H+w_1r_S B_{1,zz}C_H,\notag\\
 \int_0^T\!\int_{\mathcal O(t)} |T_l|\,dr\,d\ell&\lesssim_M1+\epsilon_1\|(w,\pi)\|_{L^\infty_r L^2_t}
 +\left(\int_0^T\!\int_{\mathcal O(t)} (w_1^2+p_1^2)H_1^2\,dr\,d\ell\right)^{1/2}.
 \label{eq:scalars-lateral}
\end{align}
Indeed, the four multipliers in $J_l$ have spatial derivatives in $L^2_{t,r}$.
The bound for $Z_l$ controls $Z_l B_u$ by the Cauchy--Schwarz inequality.
Since $F_{1,z}(0,W)=c^{-2}$ and $|c_W|\lesssim\omega$, the terms from
differentiating $F_1$ and $B_1$ in $W$ satisfy
\begin{align*}
 \left|W_y\int_0^{p_1}F_{1,W}(z,W)\,dz\right|
 &\lesssim K(\omega p_1^2+|p_1|^3),\\
 |w_1 W_t(B_{1,W}+r_SB_{1,zW})|
 &\lesssim |w_1|(|H_1|+|r_S|)(K+G_2).
\end{align*}
By \eqref{eq:scalars-fourth} and \eqref{eq:scalars-entropy-control}, we have
\begin{align*}
 \int_0^T\!\int_0^\infty K|p_1|^3\,dy\,d\ell&\lesssim_M\sqrt{b_0/\omega},\\
 \int_0^T\!\int_0^\infty K|w_1H_1|\,dy\,d\ell&\lesssim_M
 \sqrt{b_0/\omega}(1+\epsilon_1\|(w,\pi)\|_{L^\infty_r L^2_t}).
\end{align*}
For the source terms, \eqref{eq:scalars-gamma} gives
\begin{align*}
 |R_u+sf_W K|+|(\mathcal D_v)_t|+|(\mathcal D_s)_t|
 &\lesssim (|b-\bg|+\HH)(K+G_2).
\end{align*}
We use \eqref{eq:scalar-tail-product} for $G_2$ and
\eqref{eq:scalars-small} for $K$. The remaining products satisfy
\begin{align*}
 \int_0^T\!\int_0^\infty (|w_1|+|p_1|)(K^2+|f_W|K+G_2^2)\,dy\,d\ell
 &\lesssim_M 1+\left(\frac{\int_0^T\!\int_0^\infty K^3\,dy\,d\ell+\int_0^T\!\int_0^\infty Kf_W^2\,dy\,d\ell}{\omega}\right)^{1/2}
 \lesssim_M1
\end{align*}
by \eqref{eq:scalar-force-bound} and \eqref{eq:scalar-cubic-bound}.
This proves \eqref{eq:scalars-lateral}.

We choose $C_e^*$ so that $1\le B_e=C_e^*-\int_r^\infty A_e(t,z)\,dz\le C_M$.
By \eqref{eq:scalars-entropy}, $(B_e)_r=A_e$ and
$(B_e)_t=J_e-\int_r^\infty T_e(t,z)\,dz$.
We test \eqref{eq:scalars-lateral} with $\psi_l B_e$, where
\begin{align*}
 (\psi_l,a_*)&=(\chi(r-at),a)\quad\text{on }[t_b,n],\\
 (\psi_l,a_*)&=(\chi(r-r_*),0)\quad\text{on }[t_b,\min(n,r_*/a)],\quad r_*\ge at_b .
\end{align*}
In each case $T$ denotes the length of the integration interval.
Smooth approximation is valid since $(B_e)_r,F_l$ are bounded and $(B_e)_t$ is locally integrable.
Using $(\psi_l)_t=-a_*\psi_l'$ at fixed $r$ and $\psi_l(t,at)=0$,
we integrate by parts to obtain
\begin{align}\label{eq:lateral-cutoff-identity}
\begin{aligned}
 &\int_0^T\!\int_0^\infty \psi_l' B_e(A_l-a_*F_l)\,dy\,d\ell
 +\int_0^T\!\int_0^\infty \psi_l A_l A_e\,dy\,d\ell\\
 ={}&\left[\int_{at}^\infty \psi_l B_e F_l\,dr\right]_{t=t_b}^{t=t_b+T}
 -\int_0^T\!\int_0^\infty \psi_l F_l(B_e)_t\,dy\,d\ell\\
 &{}+\int_0^T\!\int_0^\infty (\psi_l'B_e+\psi_l A_e)J_l\,dy\,d\ell
 -\int_0^T\!\int_0^\infty \psi_l B_e T_l\,dy\,d\ell .
\end{aligned}
\end{align}
By Lemma~\ref{lem:scalar-slope}, $W$ tends uniformly to zero.
Thus $c(W)=c_-+o(1)$ on the left and $c(W)=\sigma+o(1)$ on the right
by \eqref{eq:rh}. The choice of $a_i$ in Lemma~\ref{thm:contact}
gives a uniform positive lower bound for $1-a_*/c$ for both cut-offs.
Using $F_l=w_1(F_1+Z_l)$,
$F_{1,z}(0,W)=1/c^2$ and \eqref{eq:scalar-volume-remainder}, we obtain
\begin{align*}
 A_l-a_*F_l
 ={}&\frac{1}{2}\left(w_1^2+\frac{p_1^2}{c^2}\right)
 -\frac{a_*w_1p_1}{c^2}-a_*w_1Z_l
 +O\left(|p_1|^3+|w_1|p_1^2\right)\\
 \ge{}&\frac{1}{2}\left(1-\frac{a_*}{c}\right)
 \left(w_1^2+\frac{p_1^2}{c^2}\right)
 -C(|p_1|+|H_1|)(w_1^2+p_1^2)\\
 &{}-C|w_1|\left(|r_v|+|r_S|+K|\state-Q_i|+K^2\right)\\
 \ge{}&2c_*(w_1^2+p_1^2)
 -C|w_1|\left(|r_v|+|r_S|+K|\state-Q_i|+K^2\right)\\
 \ge{}&c_*(w_1^2+p_1^2)-C\left(r_v^2+r_S^2+K^2|\state-Q_i|^2+K^4\right),
\end{align*}
where we used the uniform smallness of $p_1,H_1$ and Young's inequality.
Since $0\le\psi_l'B_e\le C_M$, it follows from \eqref{eq:scalar-cubic-bound},
\eqref{eq:scalars-small} and \eqref{eq:scalars-static} that
\begin{align*}
 \int_0^T\!\int_0^\infty \psi_l'B_e(A_l-a_*F_l)\,dy\,d\ell
 \ge{}&c_*\int_0^T\!\int_0^\infty \psi_l'(w_1^2+p_1^2)\,dy\,d\ell\\
 &{}-C_M\|(r_v,r_S,K|\state-Q_i|,K^2)\|_{L^2_{t,r}}^2\\
 \ge{}&c_*\int_0^T\!\int_0^\infty \psi_l'(w_1^2+p_1^2)\,dy\,d\ell-C_M .
\end{align*}
For the second integral, $A_l\sim w_1^2+p_1^2$ and
\eqref{eq:scalar-entropy-lower} give
\begin{align*}
 A_l A_e\ge{}& A_l\left(\frac{H_1^2}{4}-Cr_0^2\right)
 \ge c_*(w_1^2+p_1^2)H_1^2-Cr_0^2 .
\end{align*}
For $h=w_1,p_1$, integrate $h_r$ between two points of the transition
interval of length one and average the starting point against $\psi_l'$.
Since $\psi_l'$ has integral one, the Cauchy--Schwarz inequality gives
\begin{align*}
 \int_{0<\psi_l<1}h^2\,dr\le{}&
 2\int_{at}^\infty\psi_l'h^2\,dr+2\int_{at}^\infty|h_r|^2\,dr .
\end{align*}
Splitting $\{\psi_l>0\}$ into this interval and $\{\psi_l=1\}$,
we obtain from the boundedness of $H_1$ and \eqref{eq:scalar-corrected-norms}
\begin{align*}
 \int_0^T\!\int_{\psi_l>0}H_1^2(w_1^2+p_1^2)\,dr\,d\ell
 \le{}& C_M+C\int_0^T\!\int_0^\infty
 (\psi_l'+\psi_l H_1^2)(w_1^2+p_1^2)\,dy\,d\ell .
\end{align*}
Applying \eqref{eq:scalars-lateral} on $\{\psi_l>0\}$ and Young's inequality,
we have
\begin{align*}
 \int_0^T\!\int_0^\infty \psi_l B_e|T_l|\,dy\,d\ell
 \le{}& C_M+\epsilon_1\|(w,\pi)\|_{L^\infty_r L^2_t}
 +C_M\left(\int_0^T\!\int_{\psi_l>0}H_1^2(w_1^2+p_1^2)\,dr\,d\ell\right)^{1/2}\\
 \le{}& C_M+\epsilon_1\|(w,\pi)\|_{L^\infty_r L^2_t}^2\\
 &{}+\frac{c_*}{4}\int_0^T\!\int_0^\infty
 (\psi_l'+\psi_l H_1^2)(w_1^2+p_1^2)\,dy\,d\ell .
\end{align*}
By \eqref{eq:scalar-corrected-norms} and the definition of $F_l$,
$\|F_l\|_{L^\infty_t L^1_r}\lesssim_M1$.
Using the formula for $(B_e)_t$ and then \eqref{eq:scalars-entropy} and
\eqref{eq:scalars-entropy-control}, we get
\begin{align*}
 \int_0^T\!\int_0^\infty\psi_l |F_l|\,|(B_e)_t-J_e|\,dy\,d\ell
 \le{}&\|F_l\|_{L^\infty_t L^1_r}\|T_e\|_{L^1_{t,r}}\\
 \le{}&C_M+\epsilon_1\|(w,\pi)\|_{L^\infty_r L^2_t}^2 .
\end{align*}
Combining \eqref{eq:scalars-entropy}, \eqref{eq:scalar-volume-remainder}
and \eqref{eq:scalars-lateral}, we obtain
\begin{align*}
 \psi_l'B_e|J_l|+\psi_l|A_e J_l-F_l J_e|
 \le{}& C_M(\psi_l'+\psi_l|H_1|)(|w_1|+|p_1|)G_2+C_M(G_2^2+r_0^2)\\
 \le{}&\frac{c_*}{4}(\psi_l'+\psi_l H_1^2)(w_1^2+p_1^2)+C_M(G_2^2+r_0^2),
\end{align*}
where we used $(\psi_l')^2\le C\psi_l'$ and $\psi_l^2\le\psi_l$.
Substituting these estimates and the two lower bounds into
\eqref{eq:lateral-cutoff-identity}, using the $L^2_{t,r}$ bounds for
$G_2,r_0$ and retaining half of the positive terms, we obtain
\begin{align}
 \int_0^T\!\int_0^\infty (\psi_l'+\psi_l H_1^2)(w_1^2+p_1^2)\,dy\,d\ell
 \lesssim_M{}&1+\epsilon_1\|(w,\pi)\|_{L^\infty_r L^2_t}^2 .
 \label{eq:scalar-cutoff-columns}
\end{align}
For the fixed cut-off, integration over $[r_*,r_*+1]$ and
\eqref{eq:scalar-slope-bound} give
\begin{align*}
 \int_0^T|(w,\pi)(t_b+\ell,r_*)|^2\,d\ell
 &\lesssim_M1+\int_0^T\!\int_0^\infty \chi'(r-r_*)(w_1^2+p_1^2)\,dy\,d\ell
 \lesssim_M1+\epsilon_1\|(w,\pi)\|_{L^\infty_r L^2_t}^2 .
\end{align*}
Taking the supremum over $r_*$ and absorbing the last term gives the column bound.
For the moving cut-off, $T=n-t_b$ again.
Then \eqref{eq:scalars-entropy-control} and
\eqref{eq:scalar-cutoff-columns} bound $(w_1,p_1,H_1)$ in $L^2$ on $0<y<16$
by the same spatial integration. The inverse change of variables gives
\begin{align*}
 |\state-Q_i|&\lesssim |w_1|+|p_1|+|H_1|+\HH+|r_v|+|r_\phi|+|r_E|+K .
\end{align*}
Since $\int_0^T\!\int_0^{16} \HH^2\,dy\,d\ell\le16\epsilon_1/a$, \eqref{eq:scalars-static}
controls the full perturbation. Replacing the corrected variables in the
product costs at most $C\int_0^T\!\int_0^\infty K^2(|\state-Q_i|^2+K^2)\,dy\,d\ell$ by expansion.
Thus \eqref{eq:scalars-small} yields
\begin{align}
 \|(w,\pi)\|_{L^\infty_r L^2_t}^2+\int_0^T\!\int_0^\infty H_n^2(w^2+\pi^2)\,dy\,d\ell
 +\int_0^T\!\int_0^{16} |\state-Q_i|^2\,dy\,d\ell&\le C_M .
 \label{eq:scalars-columns}
\end{align}
Together with \eqref{eq:scalar-force-bound}, \eqref{eq:scalar-cubic-bound}
and \eqref{eq:scalars-physical}, this proves \eqref{eq:scalar-derivative-strip}
on the intervals considered so far.

We next estimate the incoming acoustic component.
We set $C_n(p_0)=c(\mathcal V(p_0,S(Q_i)),S(Q_i))$ and choose
$\mathcal U'=1/C_n$ with $\mathcal U(P_a)=U$, since $(P_a)_W=sc$.
We define
\begin{align*}
 u'&=u-b_u W_y,\qquad p'=P(v',S(Q_i)+H_1+r_S),\qquad
 \mathcal R=u'-\mathcal U(p').
\end{align*}
Taylor's formula gives
\begin{align*}
 |p'-P_a-p_1|&\lesssim |r_v|+|r_S|+K|\state-Q_i|+K^2,\qquad
 |\mathcal R|\lesssim |w_1|+|p_1|+|p'-P_a-p_1| .
\end{align*}
Combining \eqref{eq:scalars-static}, \eqref{eq:scalars-entropy-control} and
\eqref{eq:scalars-columns}, we obtain
\begin{align*}
 \int_0^T\!\int_0^\infty K\mathcal R^2\,dy\,d\ell&\lesssim_M1/\omega,\qquad
 \int_0^T\!\int_0^\infty K(H_1+r_S)^2\,dy\,d\ell\lesssim_M b_0,\\
 \mathcal R_r,\quad (|b-\bg|+\HH)\mathcal R,\quad
 (H_1+r_S)\mathcal R,\quad\mathcal R^3&\in L^2_{t,r} .
\end{align*}
For the last two terms we use $H_1+r_S-H_n=r_S-b_HW_y$ and the argument of
\eqref{eq:scalars-fourth} with $h=\mathcal R$.
Adding back $V,U$ in \eqref{eq:scalars-corrected}, we obtain
\begin{align}
 v'_t&=(u')_r+\partial_r(b_u W_y)-(\mathcal D_v)_t,\notag\\
 u'_t&=-(p')_r+\partial_r(-cb_u W_y+J_*)+R_*,\notag\\
 (H_1+r_S)_t&=\partial_r J_H+N_e-(\mathcal D_s)_t ,
 \label{eq:scalars-transverse}
\end{align}
where $J_*=J_u+p'-P_a-p_1\in L^2_{t,r}$ and $R_*=R_u+sf_W K$.

We evaluate $C_n$ and $A_n=C_n^{-1/2}$ at $p'$ and set
\begin{align*}
 \eta_R&=A_n\mathcal R^2,\qquad
 q_R=-C_n A_n\mathcal R^2+C_n^2 A_n'\mathcal R^3/3\le-c_*\mathcal R^2 .
\end{align*}
Since $C_n'A_n+2C_n A_n'=0$, differentiation gives
\begin{align*}
 (q_R)_{u'}&=C_n^2(\eta_R)_{p'},\qquad
 (q_R)_{p'}=(\eta_R)_{u'}+(C_n^2 A_n'/3)'\mathcal R^3 .
\end{align*}
We evaluate $P_v$ at $(v',S(Q_i)+H_1+r_S)$.
Since $-P_v=C_n^2$ at pressure $p'$ and entropy $S(Q_i)$, we have
$|P_v+C_n^2|\lesssim |H_1+r_S|$. Thus \eqref{eq:scalars-transverse} gives
\begin{align}
 (\eta_R)_t+(q_R)_r&=\partial_r J_R+T_R,\qquad
 |J_R|\lesssim|\mathcal R|G_2,\qquad \|T_R\|_{L^1_{t,r}}\le C_M .
 \label{eq:scalars-incoming}
\end{align}
Indeed, the hyperbolic terms reduce to
\begin{align*}
 (C_n^2+P_v)(\eta_R)_{p'}(u')_r+(C_n^2 A_n'/3)'\mathcal R^3(p')_r .
\end{align*}
Their absolute integrals are bounded since $|(p')_r|+|(u')_r|\lesssim K+G_2$,
$\int_0^T\!\int_0^\infty K|\mathcal R|^3\,dy\,d\ell\lesssim_M\sqrt{b_0/\omega}$ and
$\int_0^T\!\int_0^\infty K|(H_1+r_S)\mathcal R|\,dy\,d\ell\lesssim_M\sqrt{b_0/\omega}$.
The multipliers of $J_*,J_H$ are $O(|\mathcal R|)$ with spatial derivatives in $L^2_{t,r}$.
For the two fluxes containing $b_uW_y$, the identity
$(\eta_R)_{p'}=A_n'\mathcal R^2-2A_n\mathcal R/C_n$ gives
\begin{align*}
 |-P_v(\eta_R)_{p'}+c(\eta_R)_{u'}|
 &\lesssim |\mathcal R|(|\state-Q_i|+\HH+K),\\
 |b_u W_y|\left|\partial_r(-P_v(\eta_R)_{p'})+c\,\partial_r(\eta_R)_{u'}\right|
 &\lesssim K(|\state-Q_i|+\HH+K)|\mathcal R_r|
 +K|\mathcal R|(K+G_2).
\end{align*}
We use \eqref{eq:scalars-small} and
$\int_0^T\!\int_0^\infty K^2|\mathcal R|\,dy\,d\ell\lesssim_M(\int_0^T\!\int_0^\infty K^3\,dy\,d\ell/\omega)^{1/2}$.
The remaining sources contribute at most
\begin{align*}
 C\int_0^T\!\int_0^\infty |\mathcal R|\big((|b-\bg|+\HH)(K+G_2)+K^2+G_2^2\big)\,dy\,d\ell&\le C_M .
\end{align*}

We test \eqref{eq:scalars-incoming} with $\chi(y)\mathcal A$.
By \eqref{eq:scalars-primitive},
$(-cK+f_W W_y)\eta_R+Kq_R\le-c_*K\mathcal R^2$.
The endpoint, measure, source and cut-off terms are $O_M(b_0)$ by
\eqref{eq:scalars-columns} and \eqref{eq:scalars-static}.
Since $|(\eta_R)_r|\lesssim|\mathcal R|(|\mathcal R_r|+|\mathcal R||(p')_r|)$,
integration by parts in $\partial_r|L_w|$ gives
\begin{align*}
 \int_0^T\!\int_0^\infty \chi(y)K\mathcal R^2\,dy\,d\ell
 &\le C_M b_0+C_M\left(b_0\int_0^T\!\int_0^\infty \chi(y)K\mathcal R^2\,dy\,d\ell\right)^{1/2}.
\end{align*}
Young's inequality and \eqref{eq:scalar-slope-bound} yield $\int_0^T\!\int_0^\infty K\mathcal R^2\,dy\,d\ell\lesssim_M b_0$.
We now return to the physical variables. We have
\begin{align*}
 S-S(Q_i)&=H_1+r_S+b_H W_y+\mathcal D_s,\qquad E=E^s+\Phi_r/V+r_E,\\
 |E_r|&\lesssim |b-\bg|+\HH+|r_v|+|r_\phi|,\\
 \mathcal R&=w-\pi/c+O(|\state-Q_i|^2+K+|r_v|+|r_S|),\\
 \pi&=-c^2 d+P_S(S-S(Q_i))+O(|\state-Q_i|^2+\HH+|r_v|+|r_S|).
\end{align*}
The inverse change of variables used in \eqref{eq:scalars-columns} and
\eqref{eq:scalars-fourth} bound $\int_0^T\!\int_0^\infty K|\state-Q_i|^4\,dy\,d\ell$ by $C_M(b_0+\int_0^T\!\int_0^\infty K^3\,dy\,d\ell)$.
Thus \eqref{eq:scalars-static} and \eqref{eq:scalars-entropy-control} give
\begin{align}
 &\int_0^T\!\int_0^\infty K\left((S-S(Q_i))^2+
 \left(w+cd-\frac{P_S}{c}(S-S(Q_i))\right)^2
 +E^2+E_r^2+|\state-Q_i|^4+(b-\bg)^2\right)\,dy\,d\ell\notag\\
 &\qquad\le C_M\left(b_0+\int_0^T\!\int_0^\infty K^3\,dy\,d\ell\right).
 \label{eq:scalars-release}
\end{align}

It remains to remove the restriction $\int_0^T\!\int_0^\infty K^3\,dy\,d\ell\le1$ on the left.
We compare the outgoing component with a smooth approximation of the rarefaction wave.
For a smooth nondecreasing $\Psi$ equal to zero on $(-\infty,-1]$ and one on
$[1,\infty)$, we set
\begin{align*}
 B_l(t,r)&=\int_0^{\delta_l}\Psi\left(\frac{r-tc(z)}{\sqrt t}\right)\,dz,\qquad
 T_l^f=(B_l)_t+c(B_l)(B_l)_r .
\end{align*}
By the quadratic separation in Lemma~\ref{lem:scalar-slope},
$|c(z)-r/t|\le t^{-1/2}$ holds on a parameter interval of length $O(t^{-1/4})$.
Thus
\begin{align*}
 \left|B_l-\int_0^{\delta_l}\chi_{\{r\ge tc(z)\}}\,dz\right|
 &\lesssim t^{-1/4},\qquad
 0\le(B_l)_r\lesssim t^{-3/4},\qquad \int(B_l)_r=\delta_l .
\end{align*}
On the support of $(B_l)_r$, monotonicity gives $|c(B_l)-r/t|\le t^{-1/2}$.
Differentiating the integral yields $|T_l^f|\lesssim t^{-1/2}(B_l)_r$.
Integration of $t^{-9/8},t^{-17/16},t^{-3/2}$ gives
\begin{align}
 \int_0^T\|(B_l)_r\|_{L^4}^2\,d\ell&\lesssim\sqrt{\delta_l},\qquad
 \int_0^T\|T_l^f\|_{L^4}\,d\ell\lesssim\delta_l^{1/4},\qquad
 \int_0^T\!\int_0^\infty (B_l)_r^3\,dy\,d\ell\lesssim\delta_l .
 \label{eq:scalar-fan-bounds}
\end{align}
For large $\entry$, $B_l$ vanishes on $0\le y\le16$ and equals $\delta_l$ for $r\ge Ct$.
By \eqref{eq:scalar-initial} and \eqref{eq:wave-times},
$\int_0^\infty|W(\entry,y)-B_l(\entry,a\entry+y)|^4\,dy\lesssim b_0^4+\entry\delta_l^4\to0$.

We take $\widehat S=S-\mathcal D_s$, $\widehat p=P(v',\widehat S)$ and
\begin{align*}
 \widetilde Y&=s\big((u+\mathcal U(\widehat p))/2-U(0)\big).
\end{align*}
Since $|\widetilde Y-W|\lesssim|\state-Q_i|+\HH$,
\eqref{eq:regional-assumption} and \eqref{eq:scalars-physical}--\eqref{eq:scalars-static} give
\begin{align*}
 \sup_t\|\widetilde Y-W\|_{L^2_r}+\|(\widetilde Y-W)_r\|_{L^2_{t,r}}&\le C_M,\qquad
 \|\widetilde Y-W\|_{L^\infty}\to0 .
\end{align*}
The outgoing component satisfies
\begin{align}
 (\widetilde Y)_t+c(\widetilde Y)(\widetilde Y)_r
 &=\partial_r J_1+J_2,\qquad |J_1-\nu_w(W)(\widetilde Y)_r|\le G_2,\notag\\
 |J_2|&\lesssim (|\mathcal R|+|H_1+r_S|+|b-\bg|+\HH)(K+G_2)+K^2+G_2^2 .
 \label{eq:scalars-outgoing}
\end{align}
Indeed, undoing the corrections in \eqref{eq:scalars-transverse} gives
\begin{align*}
 v'_t&=u_r-(\mathcal D_v)_t,\qquad
 \widehat S_t=\partial_r(k_v\theta_r/\theta)+N_e-(\mathcal D_s)_t,\\
 u_t+\widehat p_r
 &=\partial_r\big(M_v u_r-(\Pi-\Pi^s)+q(b-\bg)r_\phi+\widehat p-P_a-\pi\big)+R_* .
\end{align*}
Since $|\widehat p-P_a-\pi|\lesssim|r_v|+|r_S|$, the momentum and entropy fluxes
differ from $sM_aW_y$ and $s k_a\Theta_U W_y/\Theta$ by terms in $L^2_{t,r}$.
At speed $C_n(\widehat p)$, the hyperbolic terms reduce to
\begin{align*}
 \frac{s}{2}\left(C_n(\widehat p)+\frac{P_v(v',\widehat S)}{C_n(\widehat p)}\right)u_r
 &=O\big((|H_1+r_S|+K)|u_r|\big).
\end{align*}
The speed difference is $O(|\mathcal R|+K)$ since
$\mathcal U(P_a)=U(0)+sW$. The coefficient of $W_y$ in $J_1$ is
\begin{align*}
 \frac12\left(M_a+\frac{P_S(v',\widehat S)k_a\Theta_U}{\Theta C_n(\widehat p)}\right)
 &=\nu_w+O(|\state-Q_i|+\HH).
\end{align*}
Differentiation of the multipliers costs $O(K^2+G_2^2)$,
which proves \eqref{eq:scalars-outgoing}.

For fixed $\Lambda>0$, we define
\begin{align*}
 \widetilde w=\exp\Bigg\{\Lambda\Bigg[
 &\int_r^\infty \big(\eta_R+A_e+(|b-\bg|+\HH)^2\big)(t,z)\,dz\\
 &-\int_0^{t-t_b}\!\int_{a(t_b+\ell)}^\infty |T_R+T_e|(t_b+\ell,z)\,dz\,d\ell
 \Bigg]\Bigg\}.
\end{align*}
By \eqref{eq:scalars-entropy}, \eqref{eq:scalars-columns} and \eqref{eq:scalars-incoming},
$0<c_{\Lambda,M}\le\widetilde w\le C_{\Lambda,M}$ and
\begin{align*}
 (\widetilde w)_r&=-\Lambda\widetilde w\big(\eta_R+A_e+(|b-\bg|+\HH)^2\big),\\
 (\widetilde w)_t&\le\Lambda\widetilde w(q_R-J_R-J_e).
\end{align*}
Averaging the upper endpoint over $[R_0,2R_0]$ removes the fluxes at infinity
as $R_0\to\infty$ on each finite time interval.

We take $z$ and $b_l$ in a fixed sufficiently small closed interval
about zero on which $0<c_*\le c\le C$, with $b_l\ge0$.
For small fixed $\epsilon_l>0$, we use the entropy pair
\begin{align*}
 \widetilde\eta(z,b_l)&=
 \begin{cases}
 (z-b_l)^4,&z\ge-\epsilon_l b_l,\\
 (1+\epsilon_l)^3 b_l^4+((1+\epsilon_l)/\epsilon_l)^3 z^4,&z<-\epsilon_l b_l,
 \end{cases}\\
 \widetilde G(z,b_l)&=\int_{b_l}^z(\widetilde\eta)_z(\xi,b_l)c(\xi)\,d\xi .
\end{align*}
The first derivatives agree at $z=-\epsilon_l b_l$.
On both branches $(\widetilde\eta)_z(\xi,b_l)$ has the sign of $\xi-b_l$.
Since $\widetilde\eta(b_l,b_l)=0$, integration in either direction gives
\begin{align*}
 c_*\widetilde\eta(z,b_l)\le{}&
 \int_{b_l}^z(\widetilde\eta)_z(\xi,b_l)c(\xi)\,d\xi
 \le C\widetilde\eta(z,b_l).
\end{align*}
For $z<-\epsilon_l b_l$ we have $b_l\le |z|/\epsilon_l$.
Thus $\widetilde G\sim\widetilde\eta\sim |z-b_l|^4$,
$(\widetilde\eta)_{zz}\gtrsim |z-b_l|^2$ and
$|\nabla^j\widetilde\eta|\lesssim|z-b_l|^{4-j}$ for $j=1,2$ on each branch.
Moreover,
\begin{align}
 (\widetilde G)_{b_l}-c(b_l)(\widetilde\eta)_{b_l}
 &=\int_{b_l}^z(\widetilde\eta)_{zb_l}(\xi,b_l)(c(\xi)-c(b_l))\,d\xi\le0 .
 \label{eq:scalar-fan-sign}
\end{align}
For increasing $c$, this follows from $(\widetilde\eta)_{zb_l}\le0$.
If $c_{WW}\ge c_*>0$, it suffices to consider $z<0$.
Since $c_W(\xi)\ge c_W(0)+c_*\xi$ for $\xi\ge0$, the integral down to zero
is at most $-c_*(c_W(0)b_l^4+b_l^5)$ after reducing $c_*$.
The part on $[-\epsilon_l b_l,0]$ has absolute value at most
$C\epsilon_l(c_W(0)b_l^4+b_l^5)$, and the mixed derivative vanishes below this interval.

By Lemma~\ref{lem:scalar-slope}, $W$ tends uniformly to zero.
Since $\|\widetilde Y-W\|_{L^\infty}\to0$ and
$0\le B_l\le\delta_l=W_\infty\to0$, both $\widetilde Y$ and $B_l$
lie in the chosen interval for sufficiently small waves.
We evaluate the entropy pair at $(\widetilde Y,B_l)$.
By \eqref{eq:scalars-outgoing}, \eqref{eq:scalar-fan-sign} and $(B_l)_r\ge0$, we obtain
\begin{align*}
 (\widetilde\eta)_t+(\widetilde G)_r
 \le{}&\partial_r((\widetilde\eta)_z J_1)
 -\big((\widetilde\eta)_{zz}(\widetilde Y)_r+(\widetilde\eta)_{zb_l}(B_l)_r\big)J_1
 +(\widetilde\eta)_z J_2+(\widetilde\eta)_{b_l}T_l^f .
\end{align*}
The chain rule holds on the interface since
$(\widetilde Y+\epsilon_l B_l)_r=0$ almost everywhere on its zero set.
In the bounds for the derivatives of $\widetilde w$, we use
$\widetilde G\sim\widetilde\eta$, $q_R\le0$ and \eqref{eq:scalar-entropy-lower}.
Applying Young's inequality to the terms with $J_R,J_e$, we obtain
\begin{align*}
 (\widetilde w)_t\widetilde\eta+(\widetilde w)_r\widetilde G
 \le{}&-c_*\Lambda\widetilde w\widetilde\eta\big(\mathcal R^2+H_1^2+(|b-\bg|+\HH)^2\big)
 +C\Lambda\widetilde w\widetilde\eta(G_2^2+r_0^2).
\end{align*}
Multiplying the entropy inequality by $\widetilde w$ and adding the last
inequality, we integrate against $\chi(y-2)$ from $t_b$ to any intermediate time.
We assume $\int_0^\infty|W(t_b,y)-B_l(t_b,at_b+y)|^4\,dy\to0$, as proved for $t_b=\entry$.
Since $\sup_t\|\widetilde Y-W\|_{L^4}\to0$ and $\|\widetilde Y-B_l\|_{L^\infty}\to0$,
the initial term tends to zero. On $0<y<3$, $B_l=0$ and
\begin{align*}
 \int_0^T\!\int_0^{3} |\widetilde Y-B_l|^4\,dy\,d\ell
 &\lesssim \int_0^T\!\int_0^{3} |\widetilde Y-W|^4\,dy\,d\ell+\int_0^T|g_-|^4\,d\ell
 +\int_0^T\!\int_0^{3} K^4\,dy\,d\ell\to0
\end{align*}
by \eqref{eq:scalars-columns}, \eqref{eq:scalars-inlet} and \eqref{eq:scalar-slope-bound}.
Since $J_1$ is bounded in $L^2$ there, the cut-off terms also tend to zero.

For the diffusion terms, we use $(\widetilde Y-W)_r\in L^2_{t,r}$ and Hölder's inequality to obtain
\begin{align*}
 \int_0^T\!\int_0^\infty \chi(y-2)\widetilde w|\widetilde Y-B_l|^2 K^2\,dy\,d\ell
 &\le2\int_0^T\!\int_0^\infty \chi(y-2)\widetilde w|\widetilde Y-B_l|^2|(\widetilde Y)_r|^2\,dy\,d\ell+\epsilon_1,\\
 \int_0^T\!\int_0^\infty \chi(y-2)\widetilde w|\widetilde Y-B_l|^2|(B_l)_r|^2\,dy\,d\ell
 &\lesssim_{\Lambda,M}
 \left(\sup_t\int\chi(y-2)\widetilde w\widetilde\eta\right)^{1/2}
 \int_0^T\|(B_l)_r\|_{L^4}^2\,d\ell .
\end{align*}
The term with $T_l^f$ is at most
$C_{\Lambda,M}(\sup_t\int\chi(y-2)\widetilde w\widetilde\eta)^{3/4}
\int_0^T\|T_l^f\|_{L^4}\,d\ell$.
By \eqref{eq:scalar-fan-bounds}, Young's inequality absorbs both fan errors
up to $\epsilon_1$.
The terms containing $G_2^2+r_0^2$ tend to zero.
In $(\widetilde w)_r(\widetilde\eta)_zJ_1$, the part with $K$ tends to zero since
\begin{align*}
 \int_0^T\!\int_0^\infty K\big(\mathcal R^2+H_1^2+(|b-\bg|+\HH)^2+r_0^2\big)\,dy\,d\ell&\lesssim_M b_0 .
\end{align*}
For the part with $G_2$, Young's inequality gives an arbitrarily small multiple
of the weighted entropy dissipation plus $\epsilon_1$ for fixed $\Lambda$.
In $(\widetilde\eta)_z J_2$, we use $r_S\in L^2_{t,r}$ and
$\|\widetilde Y-B_l\|_{L^\infty}\to0$ for the terms with $|r_S|(K+G_2)$ and $K^2$.
For the remaining products, we use
\begin{align*}
 &C|\widetilde Y-B_l|^3(|\mathcal R|+|H_1|+|b-\bg|+\HH)(K+G_2)\\
 &\qquad\le\epsilon|\widetilde Y-B_l|^2(K^2+G_2^2)
 +C_\epsilon\widetilde\eta\big(\mathcal R^2+H_1^2+(|b-\bg|+\HH)^2\big).
\end{align*}
Since $C_\epsilon$ is independent of $\Lambda$, we first choose $\epsilon$ small
and then $\Lambda$ large. The positive lower bounds for $\nu_w$ and $\widetilde w$
now give
\begin{align*}
 \sup_t\int\chi(y-2)|\widetilde Y-B_l|^4
 +\int_0^T\!\int_0^\infty \chi(y-2)|\widetilde Y-B_l|^2 K^2\,dy\,d\ell&\to0 .
\end{align*}
By \eqref{eq:scalars-small} and $\omega=1$, we obtain
\begin{align*}
 \int_0^T\!\int_0^\infty K^2|\widetilde Y-W|^2\,dy\,d\ell
 &\lesssim b_0\int_0^T\!\int_0^\infty K(|\state-Q_i|^2+\HH^2)\,dy\,d\ell\to0 .
\end{align*}
We combine these estimates with the bounds on $0<y<3$ and
$\sup_t\|\widetilde Y-W\|_{L^4}\to0$.
Taking $B_*=B_l$ in \eqref{eq:scalars-slopes} and using
\eqref{eq:scalar-cubic-bound} and \eqref{eq:scalar-fan-bounds}, we obtain
\begin{align}
 \sup_t\int_0^\infty|W-B_l|^4\,dy
 +\int_0^T\!\int_0^\infty\left(K^2|W-B_l|^2+K^3+|\partial_y L_w|^2\right)\,dy\,d\ell&\to0 .
 \label{eq:scalars-left}
\end{align}
The integral of $K^3$ depends continuously on the upper endpoint by
\eqref{eq:scalar-slope-bound}. A first time with $\int_0^T\!\int_0^\infty K^3\,dy\,d\ell=1$ would contradict
\eqref{eq:scalars-left}. This proves the estimates up to $\switch$.
For $n>\switch$, \eqref{eq:scalars-left} at $\switch$ gives the required initial
fourth-power bound, so the same argument applies on $[\switch,n]$.
\end{proof}

We now estimate the relative energy of the scalar waves and study the limit of the left profile.
We use the coordinates of Lemma~\ref{lem:scalar-derivatives} on $[t_b,n]$,
where $t_b$ is the left endpoint, $T=n-t_b$, $t=t_b+\ell$ and $r=a_it+y$.

\begin{lemma}\label{thm:scalar}
Under the hypotheses of Lemma~\ref{lem:scalar-derivatives}, we consider
$[\entry,n]$ for $i=\pm$ and $n\le\switch$, and $[\switch,n]$ for $i=-$ and $n>\switch$.
There exist constants $c_0,C_0>0$, independent of $M$, $T$, the wave strengths,
$\kappa_0$ and $d_*$, such that, for sufficiently small $\sizew$,
the solution satisfies \eqref{eq:strip} and
\begin{align*}
 &c_0\left(\left.\int_0^\infty\chi_i|\state-Q_i|^2\,dy\right|_{t=n}
 +\int_0^T\!\int_0^\infty\chi_i D_i\,dy\,d\ell
 +\int_0^T R_i(t_b+\ell)\,d\ell\right)\\
 &\quad\le C_0(1+L(t_b))+\epsilon_1
 +\int_0^T\!\int_0^\infty\chi_i'(i\mathcal G_{Q_i}-a_i\mathcal E_{Q_i})\,dy\,d\ell .
\end{align*}
For fixed waves, if the hypotheses hold uniformly on the left for all $t\ge\entry$, then
\begin{align*}
 \int_0^\infty\!\int_0^\infty K(\entry+\ell,y)^3\,dy\,d\ell&<\infty,\\
 \|W_y(t)\|_{L^2(0,\infty)}
 +\sup_{r\ge a_-t}\left|W(t,r-a_-t)-\int_0^{W_\infty}\chi_{\{r\ge tc(z)\}}\,dz\right|
 &\to0\qquad(t\to\infty).
\end{align*}
\end{lemma}

\begin{proof}
Lemma~\ref{lem:scalar-slope} and \eqref{eq:scalar-derivative-strip} give \eqref{eq:strip}.
We take time derivatives at fixed $r$ and use $u,E$ for $iu,iE$ in the reflected coordinates.
As in Lemma~\ref{lem:scalar-derivatives}, $G_2$ denotes a nonnegative majorant
with $\|G_2\|_{L^2_{t,r}}\le C_M$.
By \eqref{eq:scalars-switch}, \eqref{eq:scalars-small} and \eqref{eq:scalars-left}, we have
\begin{align}
 &\left(\frac{b_0+\int_0^T\!\int_0^\infty K^3\,dy\,d\ell}{\omega}\right)^{1/2}
 +\|(\partial_y L_w,W_{yy},W_t+cW_y,K^2,K|\state-Q_i|)\|_{L^2_{t,r}}\notag\\
 &\qquad+\int_0^T\!\int_0^\infty K^2|\state-Q_i|\,dy\,d\ell
 \le C_M\chi_{\{i=+\}}\sqrt{d_*+\kappa_0}+\epsilon_1 .
 \label{eq:scalar-energy-errors}
\end{align}

We first estimate the work of the background charge.
Since $\psi=r_\phi+\phi^s-\Phi$, integration by parts in \eqref{eq:scalars-gamma} gives
\begin{align*}
 &\int_0^T\!\int_0^\infty \chi_i qb_r w\psi\,dy\,d\ell\\
 &\quad=\int_0^T\!\int_0^\infty
 \big(\chi_i qb_r w r_\phi-\chi_i'\Gamma w-\chi_i\Gamma w_r\big)\,dy\,d\ell\\
 &\qquad-\int_0^T\!\int_0^\infty
 \chi_i w\big(\Gamma_W W_y+\Gamma_\pi\pi_r+\Gamma_{H_n}(H_n)_r\big)\,dy\,d\ell .
\end{align*}
By \eqref{eq:scalars-static}, \eqref{eq:scalars-columns} and the Sobolev inequality,
\begin{align*}
 \int_0^T\!\int_0^\infty |b_r w r_\phi|\,dy\,d\ell
 &\le\|b_r\|_{L^1(r>a_i\entry)}\|w\|_{L^\infty_rL^2_t}
       \|r_\phi\|_{L^2_tL^\infty_r}=\epsilon_1,\\
 \|(|b-\bg|+\HH)(w,\pi,r_v)\|_{L^2_{t,r}}&=\epsilon_1 .
\end{align*}
The Cauchy--Schwarz inequality, \eqref{eq:regional-assumption} and
\eqref{eq:scalars-small} yield
\begin{align}
 &\int_0^T\!\int_0^\infty K(|b-\bg|+\HH)
 \big(|b-\bg|+\HH+|\state-Q_i|+|\pi|+|H_n|+|r_v|\big)\,dy\,d\ell\notag\\
 &\qquad\le C_M\epsilon_1\left(b_0+\sqrt{b_0/\omega}\right)=\epsilon_1 .
 \label{eq:scalar-charge-tail}
\end{align}
Thus \eqref{eq:scalars-physical} and \eqref{eq:scalars-gamma} leave only the term with $\Gamma w_r$.

We introduce the primitive
\begin{align*}
 I_s&=\int_0^{H_n}\Gamma(r,W,0,z)\partial_z v^s(r,W,0,z)\,dz,\\
 J_s&=\Gamma\big(v-v^s(r,W,0,H_n)\big)+I_s .
\end{align*}
Since $w_r=v_t-U_r$, differentiation gives
\begin{align*}
 -\Gamma w_r
 &=-(J_s)_t+\Gamma_t\big(v-v^s(r,W,0,H_n)\big)+\Gamma U_r\\
 &\quad+\big(\Gamma(r,W,0,H_n)-\Gamma\big)\partial_{H_n}v^s(r,W,0,H_n)(H_n)_t\\
 &\quad+\big((I_s)_W-\Gamma\partial_W v^s(r,W,0,H_n)\big)W_t .
\end{align*}
Lemma~\ref{thm:layer} and \eqref{eq:scalars-gamma} imply
\begin{align*}
 |v-v^s(r,W,0,H_n)|&\lesssim|\pi|+|r_v|,\\
 |I_s|+|(I_s)_W|&\lesssim (|b-\bg|+\HH)\big((|b-\bg|+\HH)|H_n|+H_n^2\big).
\end{align*}
By \eqref{eq:regional-assumption} and \eqref{eq:scalars-columns}, the endpoint
and cut-off terms from $(J_s)_t$ tend to zero.
We use \eqref{eq:scalars-physical} for $\pi_t,(H_n)_t$ and
\eqref{eq:scalar-charge-tail} for $U_r$ and the transport part of $W_t$.
In $\Gamma_t$ we also use $W_t+cW_y\in L^2_{t,r}$.
In the last line, \eqref{eq:scalar} gives $W_t=-cW_y+f_W K+\partial_r L_w$.

For the term with $\partial_r L_w$, the coefficient and its first parameter derivatives
are $O(|b-\bg|+\HH)$. At fixed parameters \eqref{eq:scalars-gamma} gives
\begin{align*}
 |\partial_r^0\big((I_s)_W-\Gamma\partial_W v^s(r,W,0,H_n)\big)|
 &\lesssim |b_r|+(|b-\bg|+\HH)^2 .
\end{align*}
After integration by parts, \eqref{eq:scalar-slope-bound},
\eqref{eq:scalars-small} and \eqref{eq:scalars-physical} give
\begin{align*}
 &\int_0^T\!\int_0^\infty K\big(|b_r|+(|b-\bg|+\HH)^2
 +(|b-\bg|+\HH)(K+|\pi_r|+|(H_n)_r|)\big)\,dy\,d\ell
 =\epsilon_1 .
\end{align*}
The term with $\chi_i'$ tends to zero by \eqref{eq:scalar-slope-bound}. We conclude that
\begin{align}
 \left|\int_0^T\!\int_0^\infty \chi_i qb_r w\psi\,dy\,d\ell\right|
 &\le\epsilon_1 .
 \label{eq:scalar-background-work}
\end{align}

We next derive the relative energy identity. Along the isentrope,
\begin{align*}
 U_r&=sW_y,\qquad V_t=U_r-\frac{s}{c}(W_t+cW_y),\qquad
 \Theta_V=-P_S,\qquad \Phi_V=-\frac{\tau}{qV(1-\bg V)} .
\end{align*}
By \eqref{eq:momentum-stress} and \eqref{eq:nsp},
\begin{align*}
 w_t&=\partial_r\big(M_v u_r-\Pi+P_a+q(b-\bg)\Phi\big)
 +qb_r\psi-q(b-\bg)\Phi_r-s(W_t+cW_y),\\
 C_v\theta_t-\Theta S_t
 &=-pu_r+M_v u_r^2+\partial_r\big((\theta-\Theta)k_v\theta_r/\theta\big)
 +\Theta_r k_v\theta_r/\theta-\Theta N_e .
\end{align*}
Differentiating \eqref{eq:poisson-pair} in time gives
$\varepsilon(E_t)_r=q\big(u_r(e^{q\phi/\tau}+b)+\tfrac{qv}{\tau}e^{q\phi/\tau}\phi_t\big)$.
Using $\psi=\phi-\Phi$, we obtain
\begin{align*}
 &\partial_t\left\{\frac{\varepsilon vE^2}{2}
 +\tau v\left[\tfrac{q}{\tau}(\phi-\Phi)e^{q\phi/\tau}
 -e^{q\phi/\tau}+e^{q\Phi/\tau}\right]\right\}\\
 &\quad=\varepsilon\partial_r(\psi E_t)+\varepsilon\Phi_r E_t
 -\big(\Pi-P_a-q(b-\bg)\Phi-p+p(Q_i)\big)u_r
 -qv\big(e^{q\phi/\tau}-e^{q\Phi/\tau}\big)\Phi_t .
\end{align*}
Using $(p^\phi)'(V)=q\Phi_V/V$ and \eqref{eq:poisson-pair}, we find
\begin{align*}
 -(p^\phi)'(V)d-qv\big(e^{q\phi/\tau}-e^{q\Phi/\tau}\big)\Phi_V
 &=(qv(b-\bg)-\varepsilon E_r)\Phi_V .
\end{align*}
Substitution in \eqref{eq:regional-energy} yields
\begin{align}
 &(\mathcal E_{Q_i})_t+i(\mathcal G_{Q_i})_r\notag\\
 &\quad=U_r\Big[-c^2d+P_S(S-S(Q_i))+(qv(b-\bg)-\varepsilon E_r)\Phi_V
 -\Pi+P_a+q(b-\bg)\Phi\notag\\
 &\hspace{36mm}+q(b-\bg)\Phi_V w/c\Big]\notag\\
 &\qquad-\frac{s}{c}(W_t+cW_y)
 \big[cw-c^2d+P_S(S-S(Q_i))+(qv(b-\bg)-\varepsilon E_r)\Phi_V\big]\notag\\
 &\qquad+qb_r w\psi+\varepsilon\Phi_r E_t
 -\frac{\Theta}{\theta}M_v u_r^2+M_v U_r u_r
 -\frac{\Theta}{\theta^2}k_v\theta_r^2+\frac{\Theta_r}{\theta}k_v\theta_r .
 \label{eq:scalars-energy}
\end{align}
The convexity of $z-1-\log z$ and the Boltzmann relation give
\begin{align}
 c_*|\state-Q_i|^2&\le\mathcal E_{Q_i}\le C|\state-Q_i|^2 .
 \label{eq:scalar-energy-comparison}
\end{align}

We estimate the two brackets in \eqref{eq:scalars-energy}.
By \eqref{eq:poisson-pair},
$|\phi-\tfrac{\tau}{q}\log(1/v-\bg)|\lesssim|b-\bg|+|E_r|$.
Subtracting the neutral pressure in \eqref{eq:neutral}, we obtain
\begin{align*}
 &\Pi-P(v,S)-q(b-\bg)\Phi-(qv(b-\bg)-\varepsilon E_r)\Phi_V\\
 &\quad=(\tau+qv\Phi_V)(e^{q\phi/\tau}-1/v+\bg)
 +q\bg\big(\phi-\tfrac{\tau}{q}\log(1/v-\bg)\big)+q(b-\bg)\psi-\varepsilon E^2/2 .
\end{align*}
The linear term in the potential vanishes at $v=V$ since
$(1+qV\Phi_V/\tau)e^{q\Phi/\tau}+\bg=0$.
Taylor's formula at $(V,S(Q_i))$ therefore gives
\begin{align*}
 &\left|\Pi-P_a-q(b-\bg)\Phi+c^2d-P_S(S-S(Q_i))
 -(qv(b-\bg)-\varepsilon E_r)\Phi_V-\tfrac12 P_{vv}d^2\right|\\
 &\quad\lesssim |d|^3+|d|\big(|S-S(Q_i)|+|b-\bg|+|E_r|\big)
 +(S-S(Q_i))^2+(b-\bg)^2+E_r^2+E^2 .
\end{align*}
For the second bracket, \eqref{eq:scalars-release} gives
\begin{align*}
 &\int_0^T\!\int_0^\infty K
 \left|-w-cd+\frac{P_S}{c}(S-S(Q_i))
 +\frac{\Phi_V}{c}(qv(b-\bg)-\varepsilon E_r)\right|^2\,dy\,d\ell\\
 &\qquad\le C_M\left(b_0+\int_0^T\!\int_0^\infty K^3\,dy\,d\ell\right).
\end{align*}
We split $W_t+cW_y=\partial_y L_w+f_W K$ in \eqref{eq:scalars-energy}.
For the terms with $U_r$ and $f_W K$, we use $f_W=k_0m_i\omega s w$ and
$c_W=sP_{vv}/(2c^2)$. By \eqref{eq:regional-assumption} and \eqref{eq:scalars-release},
\begin{align*}
 &\int_0^T\!\int_0^\infty K\big(|\state-Q_i|^3+|c^2d^2-w^2|
 +|\state-Q_i|(|S-S(Q_i)|+|b-\bg|+|E_r|)\big)\,dy\,d\ell\\
 &\qquad\le C_M\left(\frac{b_0+\int_0^T\!\int_0^\infty K^3\,dy\,d\ell}{\omega}\right)^{1/2}.
\end{align*}
Thus the Cauchy--Schwarz inequality, \eqref{eq:scalar-force-bound} and
\eqref{eq:scalar-energy-errors} bound the integral of these terms against $\chi_i$ by
\begin{align*}
 \int_0^T\!\int_0^\infty \chi_i(-c_W W_y-2k_0m_i\omega K)w^2\,dy\,d\ell
 +C_M\chi_{\{i=+\}}\sqrt{d_*+\kappa_0}+\epsilon_1 .
\end{align*}
If $m_i=\omega=1$, the coefficient of $w^2$ is at most $(C-2k_0)K$ before multiplication by $\chi_i$.
In the restricted right-hand case, Lemma~\ref{lem:scalar-slope} gives
$c_*\omega\le c_W\le C\omega$. Hence, for large $k_0$,
\begin{align*}
 -c_W W_y-2k_0m_i\omega K
 &=-c_W(W_y)_++(c_W-2k_0\omega)(-W_y)_+
 \le-c_*\omega K .
\end{align*}
The charge equation and the inverse change of variables give
\begin{align*}
 |\state-Q_i|^2&\lesssim w^2+
 \left(w+cd-\frac{P_S}{c}(S-S(Q_i))\right)^2
 +(S-S(Q_i))^2+E^2+E_r^2+(b-\bg)^2 .
\end{align*}
Since $1-\chi_i$ vanishes for $y\ge12$, \eqref{eq:scalar-derivative-strip}
and \eqref{eq:scalars-release} yield
\begin{align}
 &\int_0^T\!\int_0^\infty\chi_i(-c_W W_y-2k_0m_i\omega K)w^2\,dy\,d\ell\notag\\
 &\qquad\le-c_*\int_0^T R_i(t_b+\ell)\,d\ell
 +C_M\chi_{\{i=+\}}\sqrt{d_*+\kappa_0}+\epsilon_1 .
 \label{eq:scalar-weighted-damping}
\end{align}

We next estimate the terms containing $W_{yy}$. For any $B_w$ with
$\|B_w\|_{C^1}\le1$, we claim that
\begin{align}
 &\left|\int_0^T\!\int_0^\infty \chi_i B_w(W)W_{yy}(S-S(Q_i))\,dy\,d\ell\right|\notag\\
 &\quad+\left|\int_0^T\!\int_0^\infty \chi_i B_w(W)W_{yy}
 \left(w+cd-\frac{P_S}{c}(S-S(Q_i))\right)\,dy\,d\ell\right|
 \le C_M\chi_{\{i=+\}}\sqrt{d_*+\kappa_0}+\epsilon_1 .
 \label{eq:scalars-pair}
\end{align}
By \eqref{eq:scalar-energy-errors}, the same bound holds for any factor
with $L^2_{t,r}$ norm at most $C_M$.
For $W_y$ we integrate $W_{yy}W_y=\partial_y(W_y^2)/2$ and use
\eqref{eq:scalar-slope-bound} and \eqref{eq:scalar-energy-errors}.

For each of the stationary terms
$\mathcal D_v,\mathcal D_s,E^s,\partial_r^0E^s,(b-\bg)v^s$,
Lemma~\ref{thm:layer} bounds the term and its first parameter derivatives by
$C(|b-\bg|+\HH)$. Its derivative at fixed parameters is bounded by
$C(\JJ+|b_r|+(|b-\bg|+\HH)^2)$, as follows for $\partial_r^0 E^s$
by differentiating the stationary charge equation.
After integration by parts in $y$, the fixed derivatives contribute at most
\begin{align*}
 C\int_0^T\!\int_0^\infty K\big(\JJ+|b_r|+(|b-\bg|+\HH)^2\big)\,dy\,d\ell
 &\le Cb_0\int_{a_i\entry}^\infty\big(\JJ+|b_r|+(|b-\bg|+\HH)^2\big)\,dr .
\end{align*}
The parameter derivatives contribute at most
\begin{align*}
 C\int_0^T\!\int_0^\infty K(|b-\bg|+\HH)(K+|\pi_r|+|(H_n)_r|)\,dy\,d\ell
 &\le\epsilon_1
\end{align*}
by \eqref{eq:scalars-small}, \eqref{eq:scalar-cubic-bound} and \eqref{eq:scalars-physical}.

The Taylor remainders below vanish to second order in
$(v'-V,u'-U,H_1+r_S,W_y)$ for each $W$.
For each such remainder $F$, \eqref{eq:scalars-physical} and
\eqref{eq:scalars-static} give
\begin{align*}
 |F|&\lesssim (|\state-Q_i|+\HH+K)^2,\\
 |\partial_r F|&\lesssim K(|\state-Q_i|+\HH+K)^2+(|\state-Q_i|+\HH+K)G_2 .
\end{align*}
Indeed, the four spatial derivatives belong to $L^2_{t,r}$, and differentiation
in $W$ at fixed values of the four variables preserves the quadratic bound.
Integration by parts and \eqref{eq:scalar-energy-errors} yield
\begin{align*}
 &\left|\int_0^T\!\int_0^\infty\chi_i B_w(W)W_{yy}F\,dy\,d\ell\right|\\
 &\quad\le C_M\big(b_0+\|K(|\state-Q_i|+\HH+K)\|_{L^2_{t,r}}
 +\|K(|\state-Q_i|+\HH+K)\|_{L^2_{t,r}}^2\big)\\
 &\quad\le C_M\chi_{\{i=+\}}\sqrt{d_*+\kappa_0}+\epsilon_1 .
\end{align*}

We now apply \eqref{eq:scalars-transverse} to the entropy and acoustic components.
In the next calculation we evaluate $P_v,P_S$ at $(v',S(Q_i)+H_1+r_S)$
and $C_n$ at $p'$. Since $\mathcal U'=1/C_n$, we obtain
\begin{align}
 \mathcal R_t-c\mathcal R_r
 &=\partial_r\left[J_*-\left(c+\frac{P_v}{C_n}\right)b_u W_y
                     -\frac{P_S}{C_n}J_H\right]\notag\\
 &\quad+(C_n-c)\mathcal R_r-\left(C_n+\frac{P_v}{C_n}\right)(u')_r
 +R_*+\frac{P_v}{C_n}(\mathcal D_v)_t\notag\\
 &\quad-\frac{P_S}{C_n}\big(N_e-(\mathcal D_s)_t\big)
 +\partial_r\left(\frac{P_v}{C_n}\right)b_u W_y
 +\partial_r\left(\frac{P_S}{C_n}\right)J_H .
 \label{eq:scalars-rates}
\end{align}
Since $|P_v+C_n^2|\lesssim|H_1+r_S|$ and $|C_n-c|\lesssim|\state-Q_i|+\HH+K$,
\eqref{eq:scalars-small} bounds the flux in brackets in $L^2_{t,r}$.
By \eqref{eq:scalars-corrected} and \eqref{eq:scalars-static}, the remaining terms
and $N_e-(\mathcal D_s)_t$ satisfy the pointwise bound
\begin{align*}
 C\big((|\state-Q_i|+|b-\bg|+\HH)(K+G_2)+K^2+G_2^2\big).
\end{align*}
Their integrals against $K$ are bounded by
$C_M\chi_{\{i=+\}}\sqrt{d_*+\kappa_0}+\epsilon_1$
by \eqref{eq:scalar-charge-tail} and \eqref{eq:scalar-energy-errors}.

We test the entropy equation in \eqref{eq:scalars-transverse} and
\eqref{eq:scalars-rates} with $\chi_i B_w(W)W_y$. Since
\begin{align*}
 (B_w(W)W_y)_t&=\partial_r\big(-cB_w(W)W_y+B_w(W)(W_t+cW_y)\big),
\end{align*}
integration by parts in time contributes $cB_w W_{yy}$ to both tests.
The term $-c\mathcal R_r$ contributes another $cB_w W_{yy}$ to the second.
The endpoint and cut-off terms are $O_M(b_0)$ by \eqref{eq:scalar-slope-bound}.
The fluxes and $W_t+cW_y$ contribute at most
\begin{align*}
 C_M\big(\|\partial_r(\chi_i B_w(W)W_y)\|_{L^2_{t,r}}
 +\|W_t+cW_y\|_{L^2_{t,r}}\big)
 &\le C_M\chi_{\{i=+\}}\sqrt{d_*+\kappa_0}+\epsilon_1
\end{align*}
by \eqref{eq:scalars-columns} and \eqref{eq:scalar-energy-errors}.
Differentiating $cB_w$ costs at most $CK^2(|\state-Q_i|+\HH+K)$ in the integrand.
Thus
\begin{align*}
 &\left|\int_0^T\!\int_0^\infty\chi_i cB_w(W)W_{yy}(H_1+r_S)\,dy\,d\ell\right|\\
 &\quad+\left|\int_0^T\!\int_0^\infty\chi_i 2cB_w(W)W_{yy}\mathcal R\,dy\,d\ell\right|
 \le C_M\chi_{\{i=+\}}\sqrt{d_*+\kappa_0}+\epsilon_1 .
\end{align*}
Spatial mollification justifies these tests since the fluxes and spatial derivatives
are square integrable and the sources are locally integrable against bounded test functions.
We replace $B_w$ by $B_w/c$ and $B_w/(2c)$, respectively, with a uniform change of constant.
The entropy identity and the Taylor expansion of $\mathcal U(p')$ at $P_a$ give
\begin{align*}
 S-S(Q_i)&=H_1+r_S+\mathcal D_s+b_HW_y,\\
 w+cd-\frac{P_S}{c}(S-S(Q_i))
 &=\mathcal R+c\mathcal D_v-\frac{P_S}{c}\mathcal D_s
 +\left(b_u-\frac{P_S}{c}b_H\right)W_y\\
 &\quad+O\big((|\state-Q_i|+\HH+K)^2\big).
\end{align*}
The preceding estimates for the stationary terms, $W_y$ and the Taylor remainder
prove \eqref{eq:scalars-pair}.

We return to the last four terms of \eqref{eq:scalars-energy}.
Substituting $u_r=w_r+sW_y$ and $\theta_r=(\theta-\Theta)_r+s\Theta_U W_y$, we obtain
\begin{align*}
 &-\frac{\Theta}{\theta}M_v u_r^2+M_v U_r u_r
 -\frac{\Theta}{\theta^2}k_v\theta_r^2+\frac{\Theta_r}{\theta}k_v\theta_r\\
 &\quad\le-c_*D_i-sW_y\left(M_a w_r+\frac{k_a\Theta_U}{\Theta}(\theta-\Theta)_r\right)
 +CK|\state-Q_i|\big(D_i^{1/2}+K\big).
\end{align*}
By \eqref{eq:scalar-energy-errors}, integration by parts against $\chi_i$ leaves
$sW_{yy}(M_a w+k_a\Theta_U(\theta-\Theta)/\Theta)$ in the linear terms,
up to an integrated error of at most $C_M\chi_{\{i=+\}}\sqrt{d_*+\kappa_0}+\epsilon_1$.
Since $v_n=v'-r_v$ and $H_n=H_1+b_HW_y$, Taylor's formula gives
\begin{align*}
 \theta-\Theta
 &=-P_S d+\frac{\Theta}{C_v}(S-S(Q_i))
 +P_S\mathcal D_v-\frac{\Theta}{C_v}\mathcal D_s
 +O\big(|r_v|+|r_S|+(|\state-Q_i|+\HH+K)^2\big).
\end{align*}
The stationary terms and the remainder satisfy the same integral bound as in
\eqref{eq:scalars-pair}.

For the term with $\partial_y L_w=\nu_w W_{yy}+\nu_w'W_y^2$,
the two charge equations give
\begin{align*}
 \varepsilon(E_r-\partial_r^0E^s)
 &=q\big((e^{q\phi/\tau}+b)r_v+v^s(e^{q\phi/\tau}-e^{q\phi^s/\tau})\big).
\end{align*}
Thus $E_r-\partial_r^0E^s$ and $(b-\bg)(v-v^s)$ belong to $L^2_{t,r}$
by \eqref{eq:scalars-static}. The stationary estimates above and
\eqref{eq:scalar-energy-errors} control both charge terms.
The identity $2\nu_w=M_a+k_a\Theta_U^2/\Theta$ and $\Theta_U=P_S/c$
reduce the remaining coefficient of $sW_{yy}$ to
\begin{align*}
 &M_a w+\frac{k_a\Theta_U}{\Theta}
 \left(-P_Sd+\frac{\Theta}{C_v}(S-S(Q_i))\right)
 -\frac{\nu_w}{c}\big(cw-c^2d+P_S(S-S(Q_i))\big)\\
 &\qquad=(M_a-\nu_w)(w+cd)
 +\left(\frac{k_a\Theta_U}{C_v}-\frac{\nu_w P_S}{c}\right)(S-S(Q_i)).
\end{align*}
Estimate \eqref{eq:scalars-pair} therefore controls the integral of this term.

For the electric term, integration by parts gives
\begin{align*}
 \int_0^T\!\int_0^\infty\chi_i\Phi_r E_t\,dy\,d\ell
 &=\left[\int_0^\infty\chi_i\Phi_r E\,dy\right]_{t_b}^n
 +\int_0^T\!\int_0^\infty\chi_i\Phi_t E_r\,dy\,d\ell\\
 &\quad+\int_0^T\!\int_0^\infty\chi_i'(\Phi_t+a_i\Phi_r)E\,dy\,d\ell .
\end{align*}
We use $\Phi_t=s\Phi_V(W_y-(\partial_y L_w+f_W K)/c)$.
Estimates \eqref{eq:scalar-slope-bound}, \eqref{eq:scalars-columns} and
\eqref{eq:scalar-energy-errors} control the endpoints and the cut-off term.
The preceding charge estimate applies to $\partial_y L_w E_r$.
By \eqref{eq:scalar-force-bound} and \eqref{eq:scalars-release},
\begin{align*}
 \int_0^T\!\int_0^\infty K|f_W E_r|\,dy\,d\ell
 &\le C_M\left(\omega\left(b_0+\int_0^T\!\int_0^\infty K^3\,dy\,d\ell\right)\right)^{1/2}.
\end{align*}
We integrate $\chi_i\Phi_V W_y E_r$ by parts in $y$.
The decomposition $E=E^s+\Phi_r/V+r_E$ gives the required bound for
$W_{yy}E$, and \eqref{eq:scalars-release} gives
\begin{align*}
 \int_0^T\!\int_0^\infty K^2|E|\,dy\,d\ell
 &\le C_M\left(b_0+\int_0^T\!\int_0^\infty K^3\,dy\,d\ell\right).
\end{align*}

We integrate \eqref{eq:scalars-energy} against $\chi_i$ and combine
\eqref{eq:scalar-background-work} and \eqref{eq:scalar-weighted-damping}
with the preceding estimates. This yields
\begin{align}
 &\left[\int_0^\infty\chi_i\mathcal E_{Q_i}\,dy\right]_{t_b}^n
 +c_*\left(\int_0^T\!\int_0^\infty\chi_i D_i\,dy\,d\ell
 +\int_0^T R_i(t_b+\ell)\,d\ell\right)\notag\\
 &\quad\le\int_0^T\!\int_0^\infty
 \chi_i'(i\mathcal G_{Q_i}-a_i\mathcal E_{Q_i})\,dy\,d\ell
 +C_M\chi_{\{i=+\}}\sqrt{d_*+\kappa_0}+\epsilon_1 .
 \label{eq:scalar-side-balance}
\end{align}
For $i=+$, we choose $\kappa_0$ and then $d_*$ so that
$C_M\sqrt{d_*+\kappa_0}\le1$, using only the bound on the first interval.
For $i=-$, the error tends to zero for each fixed $M$.
Thus \eqref{eq:scalar-energy-comparison} and \eqref{eq:scalar-side-balance} give \eqref{eq:side}.

For fixed waves on the left, \eqref{eq:scalars-left} gives, with $t=\entry+\ell$,
\begin{align*}
 \sup_{t\ge\entry}\|W-B_l\|_{L^4}^4
 +\int_0^\infty\!\int_0^\infty(K^3+|\partial_y L_w|^2)\,dy\,d\ell&<\infty .
\end{align*}
By \eqref{eq:scalar-slope-bound}, \eqref{eq:scalar-force-bound} and the bounded variation
of $g_i$, all terms in \eqref{eq:scalars-slope-energy} other than the time derivative
are integrable in time. Hence $\int_0^\infty L_w^2\,dy$ has a limit.
Since $\nu_w$ is bounded above and below by positive constants and
\begin{align*}
 \int_0^\infty\left(\int_0^\infty K^2\,dy\right)^2\,d\ell
 &\le\sup_{t\ge\entry}\left(\int_0^\infty K\,dy\right)
 \int_0^\infty\!\int_0^\infty K^3\,dy\,d\ell<\infty ,
\end{align*}
this limit is zero and $\|W_y(t)\|_{L^2}\to0$.
The bounds on $B_l$ in Lemma~\ref{lem:scalar-derivatives} give
$\|(B_l)_r\|_{L^2}^2\lesssim\delta_l t^{-3/4}$.
Integration from infinity yields
\begin{align*}
 \|W-B_l\|_{L^\infty}^3
 &\le 3\|W-B_l\|_{L^4}^2\|W_y-(B_l)_r\|_{L^2}\to0 .
\end{align*}
The uniform approximation error $O(t^{-1/4})$ for $B_l$ proves the asserted limit.
\end{proof}

We next estimate the work of the background charge on $\Omega(a)$.
In the next two lemmas we use $a>0$, $T=n-t_0$, $t=t_0+\ell$ and $f=f(t)$.
All space-time norms refer to $\Omega(a)$, with $x>at$ at each time.
We use \eqref{eq:exterior-neutral} and \eqref{eq:exterior-errors} for
$v_n,\pi,H_n,r_v,r_S,r_\phi,r_E$ and write $w=u-U$.
For the reference state $Q=(V,U,\Theta,\Phi,F_Q)$ and a curve $z=z(t)$, we set
\begin{align*}
 \lambda_Q&=(P(Q),S(Q)),\qquad
 \rho_z(t,x)=\frac{G}{(1+G|x-z(t)|)^2},\qquad
 \delta_1=\|\,|b-\bg|+\HH\|_{L^2\cap L^\infty(x\ge at_0)} .
\end{align*}

\begin{lemma}\label{lem:work}
We consider a strong solution $\state$ of \eqref{eq:nsp} and a continuous
reference state $Q\in H^1_{\rm loc}(\Omega(a))$.
Both states take values in a fixed compact set with $v,\theta,V,\Theta>0$ and $1/V>\bg$.
The reference state satisfies
\begin{align}
 V_t&=U_x-fK+R_v,\qquad
 U_t=(m_QJ-p_Q)_x-q\Phi_x/V-fJ+R_u,\notag\\
 \partial_t S(Q)&=\left(\frac{\kappa(\Theta)L}{V\Theta}\right)_x
 +\frac{\kappa(\Theta)L^2}{V\Theta^2}+\frac{m_QJ^2}{\Theta}-fL_s+R_s,\notag\\
 \Phi_x&=VF_Q+R_\phi,\qquad
 \varepsilon F_{Q,x}=q[V(e^{q\Phi/\tau}+\bg)-1]+R_E .
 \label{eq:work-reference}
\end{align}
We assume $0<\delta_S,G\le1$, $c(Q)-a\gtrsim1$ on $0<x-at<1$, and
$z\in W^{1,1}([t_0,n])$ with $z(t)\ge at+2$ and $z'\gtrsim1$.
The coefficients and residuals satisfy
\begin{align}
 &0\le K\lesssim\delta_S\rho_z,\qquad J=-sK,\qquad |s|\lesssim1,\qquad |L_s|\lesssim GK,\notag\\
 &|L|+|F_Q|+|\Phi-\tfrac{\tau}{q}\log(1/V-\bg)|\lesssim K,\notag\\
 &\delta_S\int_0^T f^2\,d\ell
 +\int_0^T |f|\left|\int_{at}^\infty Kw\,dx\right|\,d\ell
 +\|(R_v,R_u,R_s,R_E)\|_{L^1_tL^2_x}+\|R_\phi\|_{L^2}\lesssim1 .
 \label{eq:work-profile}
\end{align}
For some nonnegative functions $B,A,r$, we assume
\begin{align}
 &\|(B,A,r)\|_{L^2}+\|B\|_{L^1_tL^\infty_x}+\|r\|_{L^1_tL^2_x}\lesssim1,\qquad
 \|A\|_{L^\infty_t L^1_x}+\|A\|_{L^\infty_x L^1_t}\lesssim\delta_S,\notag\\
 &|(\lambda_Q)_x|\lesssim K+B+A,\qquad |(\lambda_Q)_t|\lesssim K+B+A+r,\notag\\
 &|U_x-J|+|\Theta_x-L|\lesssim B+A+r .
 \label{eq:work-derivatives}
\end{align}
The perturbation satisfies
\begin{align}
 &\sup_t\|\state-Q\|_{L^2_x}+\|\nabla(\pi,H_n,w)\|_{L^2}
 +\|(r_v,r_S,r_\phi,r_E,\partial_x r_\phi)\|_{L^2}\lesssim1,\notag\\
 &\int_0^T\!\int_{at}^\infty\Big\{(K+A)\big(\delta_S|\state-Q|^2+|\state-Q|^3\big)
 +\left(K+\frac A{\delta_S}\right)H_n^2+\big|(c(Q)^{-2})_x\big|\pi^2\notag\\
 &\qquad+K\big[|\pi-c(Q)w|^2+\big((s-c(Q))^2+G^2\big)|\state-Q|^2\big]\Big\}\,dx\,d\ell
 \lesssim1 .
 \label{eq:work-assumptions}
\end{align}
For sufficiently small $\delta_1$, the solution satisfies
\begin{align}
 &\|(\pi,w)\|_{L^\infty_x L^2_t}^2
 +\int_0^T\!\int_{at}^\infty(\pi^2+w^2+\rho_z)H_n^2\,dx\,d\ell
 +\int_0^T\!\int_{at}^{at+16}|\state-Q|^2\,dx\,d\ell\le C .
 \label{eq:work-perturbation}
\end{align}
Moreover, every uniformly bounded nonnegative $W\in H^1_{\rm loc}(\Omega(a))$
that vanishes near $x=at$ and satisfies
\begin{align}
 &|\nabla W|\lesssim P_1^w+P_2^w+P_3^w,\qquad P_j^w\ge0,\notag\\
 &\|P_1^w\|_{L^\infty_tL^1_x}+\|P_1^w\|_{L^\infty_x L^1_t}
 +\|P_2^w\|_{L^1_tL^\infty_x}+\|P_3^w\|_{L^1_tL^2_x}\lesssim1
 \label{eq:work-test}
\end{align}
obeys the estimate
\begin{align}
 \left|\int_0^T\!\int_{at}^\infty Wqb_xw(\phi-\Phi)\,dx\,d\ell\right|
 &\le C\delta_1 .
 \label{eq:work-charge}
\end{align}
The constant $C$ and the smallness threshold for $\delta_1$ are independent of
$\|b_x\|_{L^1}$, $T$, $\delta_S$ and $G$.
\end{lemma}

\begin{proof}
We first estimate the neutral and stationary variables. Equation \eqref{eq:neutral} gives
\begin{align*}
 P(v,S)&=Re^{S/C_v}v^{-\gamma}+p^\phi(v),\qquad P_v|_S=-c^2<0,\\
 \partial_v\big(\tau\log(1/v-\bg)-R\theta\log v\big)\big|_\theta
 &=-\frac{\tau}{v(1-\bg v)}-\frac{R\theta}{v}<0 .
\end{align*}
At fixed $S$, the pressure ranges over $\RR$ for $\bg>0$ and $(0,\infty)$
for $\bg=0$. The function in the second line ranges over $\RR$.
Thus \eqref{eq:exterior-neutral} confines $v_n$ to a compact neutral interval.
For $\bg=0$, \eqref{eq:neutral} gives $P(v,\theta)=(R\theta+\tau)/v$.
Thus $P(V,\Theta)$ and $P(v_n,\theta)$ are both positive in this case.
By \eqref{eq:exterior-errors}, the inverse volume $\mathcal V(P,S)$ is smooth
on the rectangle with opposite corners $\lambda_Q$ and $\lambda_Q+(\pi,H_n)$.
Lemma~\ref{thm:layer} and \eqref{eq:exterior-errors} give
\begin{align*}
 |\pi|+|H_n|&\lesssim|\state-Q|,\qquad
 |(r_v,r_S,r_\phi,r_E)|\lesssim|\state-Q|+|b-\bg|+\HH,\\
 R\theta\log(v/V_s)&=qr_\phi,\qquad |r_v|+|r_S|\lesssim|r_\phi|.
\end{align*}
For each $g\in\{\pi,w,H_n,r_\phi\}$, integration from infinity and
\eqref{eq:work-assumptions} yield
\begin{align}
 \int_0^T\|g(t)\|_{L^\infty_x}^4\,d\ell
 &\le4\sup_t\|g(t)\|_{L^2_x}^2\|\partial_xg\|_{L^2}^2\lesssim1 .
 \label{eq:work-slices}
\end{align}
The change of variables $y=x-z(t)$ and $z'\gtrsim1$ give
\begin{align*}
 \|\rho_z\|_{L^\infty_x L^1_t}+\|\rho_z\|_{L^\infty_t L^1_x}
 &\lesssim\int_{\RR}\frac{G}{(1+G|y|)^2}\,dy=2 .
\end{align*}
Using \eqref{eq:work-profile}--\eqref{eq:work-assumptions} and $K^2\lesssim\delta_S K$, we obtain
\begin{align}
 \|(|b-\bg|+\HH)(\pi,w)\|_{L^2}
 &\le\delta_1\|(\pi,w)\|_{L^\infty_x L^2_t},\notag\\
 \int_0^T\!\int_{at}^\infty(K+A)(|b-\bg|+\HH)^2\,dx\,d\ell
 &\lesssim\delta_S\delta_1^2,\notag\\
 \int_0^T\!\int_{at}^\infty Kf^2\,dx\,d\ell
 +\|(K+B+A)|\state-Q|\|_{L^2}^2&\lesssim1,\notag\\
 \int_0^T\!\int_{at}^\infty(K+B+A)(|b-\bg|+\HH)|\state-Q|\,dx\,d\ell
 &\lesssim\delta_1 .
 \label{eq:work-passage}
\end{align}
For the last line we apply the Cauchy--Schwarz inequality with weights
$(K+A)/\delta_S$ and $\delta_S(K+A)$. The term with $B$ is bounded by
$\delta_1\|B\|_{L^1_tL^\infty_x}\sup_t\|\state-Q\|_{L^2_x}$.

We evaluate the stationary fields $(V_s,\phi_s,F_s)$ of Lemma~\ref{thm:layer}
at end pressure and entropy $\lambda_Q+(\xi,y)$ and define
\begin{align*}
 \mathcal D_v&=V_s-\mathcal V(\lambda_Q+(\xi,y)),\qquad
 \mathcal D_s=R\log\frac{V_s}{\mathcal V(\lambda_Q+(\xi,y))},\\
 \Gamma&=\Pi^s-P(Q)-\xi-q(b-\bg)\tfrac{\tau}{q}\log(1/V-\bg).
\end{align*}
Both $\Pi^s$ and $\Pi(Q)$ use the actual background $b$.
We evaluate these functions of $(x,\lambda_Q,\xi,y)$ at $(\xi,y)=(\pi,H_n)$
unless indicated otherwise. The subscript $\lambda$ denotes differentiation
in $\lambda_Q$ at fixed $(\xi,y)$, and $\partial_x^0$ holds all parameters fixed.
Lemma~\ref{thm:layer} bounds $\mathcal D_v,\mathcal D_s$ and their parameter
derivatives through order two by $C\HH$. Since
\begin{align*}
 \Gamma&=A_s+q(b-\bg)\left[\tfrac{\tau}{q}\log\left(\frac1{\mathcal V(\lambda_Q+(\xi,y))}-\bg\right)
 -\tfrac{\tau}{q}\log(1/V-\bg)\right],
\end{align*}
Lemma~\ref{thm:layer}\,\ref{itm:layer-pressure} yields
\begin{align}
 |\Gamma|+|\Gamma_\lambda|&\lesssim (|b-\bg|+\HH)(|b-\bg|+\HH+|\xi|+|y|),\notag\\
 |\Gamma_\xi|+|\Gamma_y|&\lesssim |b-\bg|+\HH,\qquad
 \partial_x^0\Gamma=qb_x\big(\phi_s-\tfrac{\tau}{q}\log(1/V-\bg)\big).
 \label{eq:work-stress}
\end{align}

We define the momentum and entropy fluxes and the difference in entropy production by
\begin{align*}
 J_v&=\frac{\mu u_x}{v}-m_QJ-\big(\Pi-\Pi(Q)-\pi-\Gamma\big)+q(b-\bg)r_\phi,\\
 J_e&=\frac{\kappa(\theta)\theta_x}{v\theta}-\frac{\kappa(\Theta)L}{V\Theta},\\
 N_e&=\frac{\kappa(\theta)\theta_x^2}{v\theta^2}+\frac{\mu u_x^2}{v\theta}
       -\frac{\kappa(\Theta)L^2}{V\Theta^2}-\frac{m_QJ^2}{\Theta}.
\end{align*}
The inverse map from pressure and entropy to temperature gives
\begin{align*}
 |(\theta-\Theta)_x|&\lesssim|\partial_x(\pi,H_n)|+(K+B+A)|\state-Q| .
\end{align*}
In $\Pi-\Pi(Q)-\pi-\Gamma$, the terms linear in $qb$ reduce to $qb r_\phi$.
By \eqref{eq:exterior-errors}, the remaining electric terms, up to
$O(|r_\phi|+|r_E|)$, are
\begin{align*}
 &\tau\big(e^{q\phi_s/\tau}-1/V+\bg\big)
 \left[\frac{e^{q\Phi/\tau}}{1/V-\bg}-1\right]
 -\varepsilon F_sF_Q .
\end{align*}
Thus \eqref{eq:work-profile} and Lemma~\ref{thm:layer} give
\begin{align*}
 |\Pi-\Pi(Q)-\pi-\Gamma|
 &\lesssim |r_v|+|r_\phi|+|r_E|+K(|\state-Q|+\HH).
\end{align*}
Expanding the squares in $N_e$ about $J,L$ and using
\eqref{eq:work-derivatives}, \eqref{eq:work-assumptions} and \eqref{eq:work-passage}, we obtain
\begin{align}
 \|(u_x-J,\theta_x-L,J_e,J_v)\|_{L^2}&\lesssim1,\notag\\
 |N_e|&\lesssim |u_x-J|^2+|\theta_x-L|^2
 +K(|u_x-J|+|\theta_x-L|)+K^2|\state-Q|.
 \label{eq:work-flux}
\end{align}

Differentiating $\Pi(Q)$ and using \eqref{eq:work-reference}, we find
\begin{align*}
 \partial_x\Pi(Q)&=(p_Q)_x+q\Phi_x/V+qb_x\Phi+q(b-\bg)\Phi_x\\
 &\quad+q(e^{q\Phi/\tau}+\bg-1/V)R_\phi-F_QR_E .
\end{align*}
Equation \eqref{eq:work-stress} gives the cancellation
\begin{align*}
 qb_x(\phi-\Phi)-\partial_x^0\Gamma
 &=\partial_x\big(q(b-\bg)r_\phi\big)-q(b-\bg)(r_\phi)_x .
\end{align*}
Since $S-S(Q)=H_n+r_S+\mathcal D_s$, subtraction of
\eqref{eq:work-reference} from the mass, momentum and entropy equations in
\eqref{eq:nsp} and \eqref{eq:momentum-stress} gives
\begin{align}
 w_t&=-\pi_x+(J_v)_x+F_*+fJ-R_u,\notag\\
 (v-V-\mathcal D_v)_t&=w_x+fK-R_v-(\mathcal D_v)_t,\notag\\
 (H_n+r_S)_t&=(J_e)_x+N_e+fL_s-R_s-(\mathcal D_s)_t,\notag\\
 F_*&=-q(b-\bg)\big(\Phi_x+(r_\phi)_x\big)-q(e^{q\Phi/\tau}+\bg-1/V)R_\phi+F_QR_E\notag\\
 &\quad-\Gamma_\xi\pi_x-\Gamma_y(H_n)_x-\Gamma_\lambda(\lambda_Q)_x .
 \label{eq:work-balances}
\end{align}
We use $|e^{q\Phi/\tau}+\bg-1/V|\lesssim K$ and pair $K\pi$ with $R_\phi$ in $L^2$.
The term with $R_E$ uses $\sup_t\|\pi\|_{L^2_x}$.
For the other terms, \eqref{eq:work-passage} and \eqref{eq:work-stress} yield
\begin{align}
 &\int_0^T\!\int_{at}^\infty\big[|\pi F_*|+|w|\big(|(\mathcal D_v)_t|+|(\mathcal D_s)_t|\big)\big]\,dx\,d\ell
 \lesssim1+\delta_1\|(\pi,w)\|_{L^\infty_x L^2_t} .
 \label{eq:work-sources}
\end{align}

To estimate the entropy, we introduce
\begin{align*}
 A_e&=H_n(S-S(Q))-\tfrac12 H_n^2-\int_0^{H_n}\mathcal D_s(x,\lambda_Q,0,y)\,dy .
\end{align*}
The bound $|\mathcal D_s-\mathcal D_s(x,\lambda_Q,0,H_n)|\lesssim\HH|\pi|$ gives
\begin{align}
 |A_e-\tfrac12H_n^2|
 &\lesssim \HH H_n^2+|H_n|(|r_S|+\HH|\pi|),\qquad
 \sup_t\int_{at}^\infty|A_e|\,dx\lesssim1 .
 \label{eq:work-entropy-density}
\end{align}
Multiplying the entropy balance in \eqref{eq:work-balances} by $H_n$, we obtain
\begin{align}
 (A_e)_t&=(H_nJ_e)_x+R_e,\notag\\
 R_e&=H_n(N_e+fL_s-R_s)-(H_n)_xJ_e\notag\\
 &\quad+(H_n)_t\big(r_S+\mathcal D_s-\mathcal D_s(x,\lambda_Q,0,H_n)\big)
 -\int_0^{H_n}\partial_\lambda\mathcal D_s(x,\lambda_Q,0,y)\,dy\,(\lambda_Q)_t .
 \label{eq:work-entropy}
\end{align}
The last integral contributes at most $C\HH|H_n|(K+B+A+r)$ pointwise.
For $H_nN_e$ we use \eqref{eq:work-flux} and $\|K H_n\|_{L^2}\lesssim1$.
The Cauchy--Schwarz inequality gives
\begin{align*}
 \int_0^T\!\int_{at}^\infty |fL_sH_n|\,dx\,d\ell
 &\lesssim G\|\sqrt K f\|_{L^2}\|\sqrt K H_n\|_{L^2}\lesssim1 .
\end{align*}
Consequently, \eqref{eq:work-assumptions} and \eqref{eq:work-passage} imply
\begin{align}
 \|R_e\|_{L^1}+\|r_S\|_{L^2}+\|\HH\pi\|_{L^2}
 &\lesssim1+\delta_1\|(\pi,w)\|_{L^\infty_x L^2_t} .
 \label{eq:work-entropy-remainder}
\end{align}

We extend $z^{-1}$ by constants at both ends and denote its Lipschitz constant by $C_0$.
We choose a smooth bounded nondecreasing function $l\ge0$ with bounded derivative
and $l'\ge1$ on $[-C_0,C_0]$. The weight
\begin{align*}
 B_*(t,x)&=1+\int_{\RR}\frac{G\,l(G(z^{-1}(y)-t))}{(1+G|x-y|)^2}\,dy
\end{align*}
satisfies $1\le B_*\lesssim1$. Integration by parts in $y$ gives
\begin{align*}
 |(B_*)_x|&\le-C_0(B_*)_t,\qquad
 \rho_z\lesssim-(B_*)_t
 =\int_{\RR}\frac{G^2l'(G(z^{-1}(y)-t))}{(1+G|x-y|)^2}\,dy\lesssim G .
\end{align*}
For the lower bound we restrict the integral to $|y-z(t)|\le1/G$.
With $\chi=\chi(x-at)$, we have
\begin{align*}
 \chi'+\chi\rho_z+|(\chi B_*)_x|&\lesssim-(\chi B_*)_t\lesssim1 .
\end{align*}
Testing \eqref{eq:work-entropy} with $\chi B_*$ yields
\begin{align*}
 -\int_0^T\!\int_{at}^\infty(\chi B_*)_t A_e\,dx\,d\ell
 &\lesssim1+\|R_e\|_{L^1}
 +\int_0^T\!\int_{at}^\infty|(\chi B_*)_xH_nJ_e|\,dx\,d\ell .
\end{align*}
For small $\delta_1$, \eqref{eq:work-entropy-density}, \eqref{eq:work-entropy-remainder}
and Young's inequality give
\begin{align*}
 \int_0^T\!\int_{at}^\infty(\chi'+\chi\rho_z)H_n^2\,dx\,d\ell
 &\lesssim1+\delta_1^2\|(\pi,w)\|_{L^\infty_x L^2_t}^2 .
\end{align*}
For $L_*\ge1$ and $g\in H^1(b_*,b_*+L_*)$, integration from each point
of $[b_*,b_*+1]$ against $\chi'(x-b_*)$ gives
\begin{align}
 \sup_{[b_*,b_*+L_*]}|g|^2
 &\le2\int_{b_*}^{b_*+1}\chi'(x-b_*)|g|^2\,dx
 +2L_*\int_{b_*}^{b_*+L_*}|g_x|^2\,dx .
 \label{eq:work-strip}
\end{align}
Applying \eqref{eq:work-strip} to $H_n$ with $b_*=at$ and $L_*=1$,
we use $\rho_z\le1$ and \eqref{eq:work-entropy-density} to obtain
\begin{align}
 \int_0^T\!\int_{at}^\infty
 \big[(\chi'(x-at)+\rho_z)H_n^2+\rho_z|A_e|\big]\,dx\,d\ell
 &\lesssim1+\delta_1^2\|(\pi,w)\|_{L^\infty_x L^2_t}^2 .
 \label{eq:work-crossing}
\end{align}

We now derive a balance law for $\pi$ and $w$. We use the volume differences
\begin{align*}
 F_1(\xi)&=V-\mathcal V(\lambda_Q+(\xi,0)),\qquad
 B_1(y)=\mathcal V(\lambda_Q+(0,y))-V .
\end{align*}
We evaluate $F_1,B_1$ and their derivatives at $\pi,H_n$, respectively, and define
\begin{align*}
 A_l&=\tfrac12w^2+\int_0^\pi F_1(\xi)\,d\xi,\qquad
 J_l=F_1J_v+wB_{1,y}J_e,\\
 F_l&=w\big(B_1-(v-V-\mathcal D_v)+B_{1,y}r_S\big).
\end{align*}
Since $-\mathcal V_P$ has a positive lower bound and $v-\mathcal D_v=v_n+r_v$,
the mixed derivative of $\mathcal V$ gives
\begin{align}
 c_*(\pi^2+w^2)&\le A_l\le C(\pi^2+w^2),\notag\\
 |B_1-(v-V-\mathcal D_v)-F_1|&\lesssim|\pi H_n|+|r_v|,\qquad
 |J_l|\lesssim|\pi J_v|+|wJ_e| .
 \label{eq:work-lateral-density}
\end{align}
Using \eqref{eq:work-balances}, we cancel $ww_x+F_1\pi_x$ and obtain
\begin{align}
 (A_l)_x+(F_l)_t&=(J_l)_x-2fKw+R_l,\notag\\
 R_l&=w_t\big(B_1-(v-V-\mathcal D_v)+B_{1,y}r_S-F_1\big)
 -\partial_x F_1\,J_v-\partial_x(wB_{1,y})J_e\notag\\
 &\quad+\left(\int_0^\pi\partial_\lambda F_1(\xi)\,d\xi\right)(\lambda_Q)_x
 +w B_{1,\lambda}(\lambda_Q)_t+wr_S\partial_t B_{1,y}\notag\\
 &\quad+F_1(F_*-R_u)+w\big(R_v+(\mathcal D_v)_t\big)\notag\\
 &\quad+wB_{1,y}\big(N_e+fL_s-R_s-(\mathcal D_s)_t\big)+f(F_1J+wK).
 \label{eq:work-lateral}
\end{align}
The flux terms follow by local smooth approximation of the bounded $H^1_{\rm loc}$
multipliers in \eqref{eq:work-entropy} and \eqref{eq:work-lateral}.
Equation \eqref{eq:work-balances} gives locally integrable flux derivatives.

For any measurable $0\le\psi\le1$, we claim that
\begin{align}
 \int_0^T\!\int_{at}^\infty\psi|R_l|\,dx\,d\ell
 &\lesssim1+\delta_1\|(\pi,w)\|_{L^\infty_x L^2_t}
 +\|\sqrt\psi\,\pi H_n\|_{L^2}.
 \label{eq:work-lateral-remainder}
\end{align}
The first term in $R_l$ satisfies this bound by \eqref{eq:work-lateral-density}
and $\|w_t\|_{L^2}\lesssim1$. The chain rule and \eqref{eq:work-passage} give
\begin{align*}
 \|\partial_x F_1\|_{L^2}+\|\partial_x(wB_{1,y})\|_{L^2}
 +\|w\partial_t B_{1,y}\|_{L^2}
 &\lesssim\|\nabla(\pi,w,H_n)\|_{L^2}+\|(K+B+A+r)|\state-Q|\|_{L^2}\lesssim1 .
\end{align*}
Taylor expansion in $\xi$, also after differentiation in $\lambda_Q$, yields
\begin{align*}
 F_1(\xi)&=c(Q)^{-2}\xi+O(\xi^2),\\
 \left(\int_0^\pi\partial_\lambda F_1(\xi)\,d\xi\right)(\lambda_Q)_x
 &=\tfrac12(c(Q)^{-2})_x\pi^2+O\big((K+B+A)|\pi|^3\big).
\end{align*}
The last line is integrable by \eqref{eq:work-derivatives} and \eqref{eq:work-assumptions}.
Since $|B_{1,\lambda}|\lesssim |H_n|$, we use $K/\delta_S\lesssim\rho_z$
and \eqref{eq:work-crossing} to obtain
\begin{align*}
 \int_0^T\!\int_{at}^\infty(K+A)|wH_n|\,dx\,d\ell
 &\le\|\sqrt{\delta_S(K+A)}\,w\|_{L^2}
 \left\|\sqrt{(K+A)/\delta_S}\,H_n\right\|_{L^2}\\
 &\lesssim1+\delta_1\|(\pi,w)\|_{L^\infty_x L^2_t}.
\end{align*}
For $B+r$ and $R_u,R_v,R_s$, we use the uniform spatial bounds.
Estimates \eqref{eq:work-flux} and \eqref{eq:work-sources} control
$wN_e$, $F_1F_*$ and the time derivatives of $\mathcal D_v,\mathcal D_s$.
Finally, $J=-sK$ gives
\begin{align*}
 |wfL_s|+|f(F_1J+wK)|
 &\lesssim |f|K\big(G|w|+|\pi-c(Q)w|+|s-c(Q)||w|+\pi^2\big).
\end{align*}
Since $\pi^4\lesssim|\state-Q|^3$, we apply the Cauchy--Schwarz inequality
with weight $K$ and use \eqref{eq:work-assumptions} and \eqref{eq:work-passage}
to obtain \eqref{eq:work-lateral-remainder}.

We choose $C_1$ by \eqref{eq:work-entropy-density} so that
\begin{align*}
 B_e(t,x)&=C_1-\int_x^\infty A_e(t,y)\,dy,\qquad 1\le B_e\lesssim1 .
\end{align*}
Differentiating $B_e$ and using \eqref{eq:work-entropy}, we find
\begin{align*}
 (B_e)_x&=A_e,\qquad (B_e)_t=H_nJ_e-\int_x^\infty R_e(t,y)\,dy .
\end{align*}
We use two cut-offs $\psi$ with $\psi_t=-a_*\psi_x$.
For a fixed $y\ge at_0$, we take $\psi=\chi(x-y)$ and $a_*=0$,
restricting $n$ to $\min(n,y/a)$ and $T$ to the corresponding length.
For the full interval we take $\psi=\chi(x-at)$ and $a_*=a$.
Both choices satisfy
\begin{align}
 \left|\int_0^T\!\int_{at}^\infty\psi B_e fKw\,dx\,d\ell\right|
 &\lesssim1+\delta_1\|(\pi,w)\|_{L^\infty_x L^2_t}
 +\|\sqrt{\psi_x}\,w\|_{L^2}.
 \label{eq:work-moment}
\end{align}

Indeed, for any $y'$ between $x$ and $z(t)$ we have $K(t,x)\lesssim\delta_S\rho_z(t,y')$.
Since $B_e$ is bounded, reversing the order of integration gives
\begin{align*}
 &\int_0^T\!\int_{at}^\infty K w^2|B_e(t,x)-B_e(t,z(t))|^2\,dx\,d\ell\\
 &\quad\lesssim\delta_S\sup_t\|w(t)\|_{L^2_x}^2
 \int_0^T\!\int_{at}^\infty\rho_z|A_e|\,dx\,d\ell
 \lesssim1+\delta_1^2\|(\pi,w)\|_{L^\infty_x L^2_t}^2
\end{align*}
by \eqref{eq:work-crossing}. For the fixed cut-off,
$|x-z(t)|\ge|y-z(t)|-1$ wherever $\psi\ne\chi_{\{z(t)\ge y\}}$. Thus
\begin{align*}
 \int_0^T\!\int_{at}^\infty Kw^2|\psi-\chi_{\{z(t)\ge y\}}|^2\,dx\,d\ell
 &\lesssim\delta_S\sup_t\|w(t)\|_{L^2_x}^2\int_0^T\rho_z(t,y)\,d\ell\lesssim\delta_S .
\end{align*}
For the moving cut-off, \eqref{eq:work-strip} gives
\begin{align*}
 \int_0^T\!\int_{at}^\infty Kw^2(1-\psi)^2\,dx\,d\ell
 &\lesssim \|\sqrt{\psi_x}\,w\|_{L^2}^2+\|w_x\|_{L^2}^2 .
\end{align*}
We pair these errors with $\sqrt K f$ in $L^2$ by \eqref{eq:work-passage}.
The bound on the full spatial integral of $Kw$ in \eqref{eq:work-profile}
then proves \eqref{eq:work-moment}.

Testing \eqref{eq:work-lateral} with $\psi B_e$, we obtain
\begin{align}
 &\int_0^T\!\int_{at}^\infty
 \big[\psi_xB_e(A_l-a_*F_l)+\psi A_lA_e\big]\,dx\,d\ell\notag\\
 &\quad=\left[\int_{at}^\infty\psi B_eF_l\,dx\right]_{t_0}^n
 -\int_0^T\!\int_{at}^\infty\psi F_l(B_e)_t\,dx\,d\ell\notag\\
 &\qquad+\int_0^T\!\int_{at}^\infty
 \big[(\psi_xB_e+\psi A_e)J_l+\psi B_e(2fKw-R_l)\big]\,dx\,d\ell .
 \label{eq:work-interaction}
\end{align}
We first use compact spatial cut-offs and Lebesgue points in time.
On finite intervals $H_nJ_e,F_l,J_l,R_e$ belong to $L^1$.
The boundedness of $F_l,(B_e)_x$ and local integrability of $(B_e)_t$
justify mollification of $B_e$ and passage to the limit.

For the fixed cut-off, \eqref{eq:work-lateral-density} gives the lower bound for $A_l$.
On the support of the moving cut-off derivative, we have
\begin{align*}
 A_l-aF_l
 &=\tfrac12\left(w-\frac{a\pi}{c(Q)^2}\right)^2
 +\frac{\pi^2}{2c(Q)^2}\left(1-\frac{a^2}{c(Q)^2}\right)\\
 &\quad+O\big((|\pi|+|H_n|)(\pi^2+w^2)+|w|(|r_v|+|r_S|)\big).
\end{align*}
Since $c(Q)-a\gtrsim1$ there, Young's inequality and \eqref{eq:work-slices}
give, in both cases,
\begin{align*}
 \int_0^T\!\int_{at}^\infty\psi_xB_e(A_l-a_*F_l)\,dx\,d\ell
 &\ge c_*\|\sqrt{\psi_x}(\pi,w)\|_{L^2}^2-C .
\end{align*}
Indeed, the fourth powers of $\pi,w,H_n$ have bounded integrals on each unit strip.
Similarly, \eqref{eq:work-entropy-density} and \eqref{eq:work-entropy-remainder} yield
\begin{align*}
 \int_0^T\!\int_{at}^\infty\psi A_lA_e\,dx\,d\ell
 &\ge c_*\|\sqrt\psi\,H_n(\pi,w)\|_{L^2}^2
 -C\big(1+\delta_1^2\|(\pi,w)\|_{L^\infty_x L^2_t}^2\big).
\end{align*}
The bound $\sup_t\|F_l(t)\|_{L^1_x}\lesssim1$ controls the endpoint terms and
the integral of $R_e$ in $(B_e)_t$. By \eqref{eq:work-flux} and
\eqref{eq:work-lateral-density}, we have
\begin{align*}
 \int_0^T\!\int_{at}^\infty\psi|F_l H_nJ_e|\,dx\,d\ell
 &\lesssim1+\|\sqrt\psi\,wH_n\|_{L^2},\\
 \int_0^T\!\int_{at}^\infty(\psi_xB_e+\psi|A_e|)|J_l|\,dx\,d\ell
 &\lesssim\|\sqrt{\psi_x}(\pi,w)\|_{L^2}+\|\sqrt\psi\,H_n(\pi,w)\|_{L^2}.
\end{align*}
In the second line we used $|A_e|\lesssim|H_n|$.
Combining \eqref{eq:work-interaction} with \eqref{eq:work-lateral-remainder}
and \eqref{eq:work-moment}, we absorb the linear terms by Young's inequality and obtain
\begin{align}
 \int_0^T\!\int_{at}^\infty(\psi_x+\psi H_n^2)(\pi^2+w^2)\,dx\,d\ell
 &\lesssim1+\delta_1^2\|(\pi,w)\|_{L^\infty_x L^2_t}^2 .
 \label{eq:work-cutoff}
\end{align}

With $n$ and $T$ again denoting the original endpoint and length, we apply
\eqref{eq:work-strip} and \eqref{eq:work-cutoff} to the fixed cut-off and obtain
the following estimate. Here the componentwise norm is equivalent to the
joint norm since for nonnegative $A,B$,
$\sup(A+B)\le\sup A+\sup B\le2\sup(A+B)$.
\begin{align*}
 \|(\pi,w)\|_{L^\infty_x L^2_t}^2
 &\sim \sup_{y\ge at_0}\int_0^{\min(T,y/a-t_0)}(\pi^2+w^2)(t_0+\ell,y)\,d\ell\\
 &\lesssim1+\delta_1^2\|(\pi,w)\|_{L^\infty_x L^2_t}^2 .
\end{align*}
The norm is finite for finite $n$, so small $\delta_1$ gives a uniform bound.
For $\psi=\chi(x-at)$ we apply \eqref{eq:work-strip} with $L_*=16$ to $\pi,w,H_n$.
Estimates \eqref{eq:work-crossing} and \eqref{eq:work-cutoff} then give
\begin{align*}
 \int_0^T\!\int_{at}^\infty(\pi^2+w^2+\rho_z)H_n^2\,dx\,d\ell
 +\int_0^T\!\int_{at}^{at+16}(\pi^2+w^2+H_n^2)\,dx\,d\ell&\lesssim1 .
\end{align*}
The inverse map and Lemma~\ref{thm:layer} yield
\begin{align*}
 |\state-Q|&\lesssim|\pi|+|w|+|H_n|+\HH+|(r_v,r_S,r_\phi,r_E)|,\qquad
 \int_0^T\!\int_{at}^{at+16}\HH^2\,dx\,d\ell\le16\delta_1^2/a .
\end{align*}
This proves \eqref{eq:work-perturbation}.

We finally estimate the work in \eqref{eq:work-charge}.
For $g\in\{\pi,w,H_n,r_\phi\}$, we claim that
\begin{align}
 &\sup_t\big\|(|b-\bg|+\HH)^2+(|b-\bg|+\HH)g^2\big\|_{L^1_x\cap L^2_x}\notag\\
 &\quad+\int_0^T\!\int_{at}^\infty(|\nabla W|+K+B+A+r)
 \big[(|b-\bg|+\HH)^2+(|b-\bg|+\HH)g^2\big]\,dx\,d\ell
 \lesssim\delta_1 .
 \label{eq:work-weight}
\end{align}
The uniform spatial bounds give the first line and control $P_2^w,P_3^w,B,r$
by \eqref{eq:work-derivatives} and \eqref{eq:work-test}.
For $P_1^w,K,A$, the time integrals control $(|b-\bg|+\HH)^2$.
The spatial integrals and \eqref{eq:work-slices} control $g^4$.
The Cauchy--Schwarz inequality gives \eqref{eq:work-weight}.

By \eqref{eq:exterior-errors} and \eqref{eq:work-stress}, integration by parts gives
\begin{align*}
 &\int_0^T\!\int_{at}^\infty Wqb_xw(\phi-\Phi)\,dx\,d\ell\\
 &\quad=-q\int_0^T\!\int_{at}^\infty(b-\bg)
 \big(W_xwr_\phi+Ww_xr_\phi+Ww(r_\phi)_x\big)\,dx\,d\ell\\
 &\qquad-\int_0^T\!\int_{at}^\infty
 \big[W_xw\Gamma+Ww\big(\Gamma_\xi\pi_x+\Gamma_y(H_n)_x
 +\Gamma_\lambda(\lambda_Q)_x\big)+W\Gamma w_x\big]\,dx\,d\ell .
\end{align*}
Estimates \eqref{eq:work-passage} and \eqref{eq:work-perturbation} give
\begin{align*}
 \|(|b-\bg|+\HH)(w,\pi,r_\phi)\|_{L^2}&\lesssim\delta_1 .
\end{align*}
Thus \eqref{eq:work-stress} and \eqref{eq:work-weight} bound all terms
except the last by $C\delta_1$.

For the last term we introduce the primitive
\begin{align*}
 J_\Gamma&=\Gamma\big(v-V_s(x,\lambda_Q,0,H_n)\big)
 +\int_0^{H_n}\Gamma(x,\lambda_Q,0,y)\partial_yV_s(x,\lambda_Q,0,y)\,dy .
\end{align*}
Since $w_x=v_t-U_x$, we have
\begin{align*}
 -\Gamma w_x
 &=-(J_\Gamma)_t+\Gamma_t\big(v-V_s(x,\lambda_Q,0,H_n)\big)\\
 &\quad+\big(\Gamma(x,\lambda_Q,0,H_n)-\Gamma\big)
 \partial_yV_s(x,\lambda_Q,0,H_n)(H_n)_t\\
 &\quad+\left(\int_0^{H_n}\partial_\lambda
 \big[\Gamma(x,\lambda_Q,0,y)\partial_yV_s(x,\lambda_Q,0,y)\big]\,dy\right)(\lambda_Q)_t\\
 &\quad+\Gamma\big(U_x-\partial_\lambda V_s(x,\lambda_Q,0,H_n)(\lambda_Q)_t\big).
\end{align*}
Lemma~\ref{thm:layer} and \eqref{eq:work-stress} imply
\begin{align*}
 |v-V_s(x,\lambda_Q,0,H_n)|&\lesssim|\pi|+|r_\phi|,\\
 |J_\Gamma|&\lesssim(|b-\bg|+\HH)^2+(|b-\bg|+\HH)(\pi^2+H_n^2+r_\phi^2).
\end{align*}
Estimate \eqref{eq:work-weight} controls the endpoints and the term with $W_t$.
We pair $\pi_t,(H_n)_t$ with $(|b-\bg|+\HH)(|\pi|+|r_\phi|)$ in $L^2$.
Estimates \eqref{eq:work-derivatives} and \eqref{eq:work-weight} control
the terms with $(\lambda_Q)_t$ in the first three lines.
For the last line, $V=\mathcal V(\lambda_Q)$ and \eqref{eq:work-reference} give
\begin{align*}
 |U_x-\partial_\lambda V_s(x,\lambda_Q,0,H_n)(\lambda_Q)_t|
 &\lesssim(\HH+|H_n|)(K+B+A+r)+|f|K+|R_v| .
\end{align*}
After multiplication by $|\Gamma|$, \eqref{eq:work-weight} controls the first term.
For the other two, \eqref{eq:work-passage} and \eqref{eq:work-stress} yield
\begin{align*}
 \int_0^T\!\int_{at}^\infty|\Gamma|(|f|K+|R_v|)\,dx\,d\ell
 &\le\|\sqrt K f\|_{L^2}\|\sqrt K\Gamma\|_{L^2}
 +\sup_t\|\Gamma\|_{L^2_x}\|R_v\|_{L^1_tL^2_x}\lesssim\delta_1 .
\end{align*}
The weight $W$ vanishes near $x=at$. Since $b_x\in L^1$, we may remove
the spatial cut-off at infinity on each finite interval.
This proves \eqref{eq:work-charge} with a constant independent of $\|b_x\|_{L^1}$.
\end{proof}

We next estimate the entropy perturbation along the shock in terms of the initial data.
We use the stationary entropy difference $\mathcal D_s$, the flux $J_e$ and
the entropy production difference $N_e$ from Lemma~\ref{lem:work}.

\begin{lemma}\label{lem:observe}
Under the hypotheses of Lemma~\ref{lem:work}, we fix $b$ and $\delta_2>0$.
The intermediate state $\secondmiddle$ ranges over a fixed compact set.
We assume that the perturbations are continuous in time with values in $L^2(0,\infty)$
in the coordinate $x-at$ and attain the given traces.
As $\delta_S,G\to0$ and $Gt_0\to\infty$, we assume
\begin{align}
 &z(t)\ge(a+\delta_2)t,\qquad \delta_2\le z'(t)\le1/\delta_2,\notag\\
 &G\int_0^T\!\int_{at}^\infty\rho_z w^2\,dx\,d\ell\lesssim1,\qquad
 \|R_s\|_{L^1_tL^2_x}\to0 .
 \label{eq:observe-speed}
\end{align}
We further assume that the following identity holds in distributions on $\Omega(a)$
for some $F_2,F_3$ with $\|F_2\|_{L^2}\lesssim1$ and $\|F_3\|_{L^2+L^1}\to0$.
\begin{align}
 &\frac{\theta^*}{C_v}\left(\frac{\kappa(\theta)\theta_x}{v\theta}
 -\frac{\kappa(\Theta)L}{V\Theta}\right)\notag\\
 &\quad=\frac{\kappa^*}{v^*C_v}
 \left[\left(1-\frac{p^*R}{C_vv^*c^2(v^*,\theta^*)}\right)
 \frac{\theta^*}{C_v}(H_n)_x-\frac{p^*}{C_vc^2(v^*,\theta^*)}w_t\right]
 +\partial_xF_2+F_3 .
 \label{eq:observe-flux}
\end{align}
Then there exists a constant $C_*>0$, depending only on the speed gaps,
the compact set and the physical bounds, such that
\begin{align}
 \int_0^T\!\int_{at}^\infty\rho_z|S-S(Q)|^2\,dx\,d\ell
 &\le C_*\int_{at_0}^\infty|(\state-Q)(t_0,x)|^2\,dx+\epsilon_1 .
 \label{eq:observe-conclusion}
\end{align}
\end{lemma}

\begin{proof}
For fixed $b$, it follows from $t_0\to\infty$ and Lemma~\ref{thm:layer} that $\delta_1\to0$.
By \eqref{eq:exterior-errors} and \eqref{eq:work-balances}, we have
\begin{align}
 H_n+r_S&=S-S(Q)-\mathcal D_s,\notag\\
 (H_n+r_S)_t&=(J_e)_x+N_e+fL_s-R_s-(\mathcal D_s)_t .
 \label{eq:entropy-offset}
\end{align}
By Lemma~\ref{thm:layer}, \eqref{eq:work-derivatives} and \eqref{eq:work-passage}, we get
\begin{align*}
 |\mathcal D_s|+|\partial_\lambda\mathcal D_s|+|\partial_\xi\mathcal D_s|
 +|\partial_y\mathcal D_s|&\lesssim\HH,\\
 \|\HH(\lambda_Q)_t\|_{L^2}^2
 &\lesssim\delta_S\int_0^T\!\int_{at}^\infty K\HH^2\,dx\,d\ell
 +\delta_1^2\|(B,A,r)\|_{L^2}^2\lesssim\delta_1^2 .
\end{align*}
Applying the chain rule and H\"older's inequality, we obtain
\begin{align}
 \|\HH\pi\|_{L^2}+\|(\mathcal D_s)_t\|_{L^2}
 +\int_0^T\!\int_{at}^\infty\HH|H_n||(\lambda_Q)_t|\,dx\,d\ell
 &\lesssim\delta_1 .
 \label{eq:work-offset}
\end{align}
Indeed, \eqref{eq:work-assumptions}, \eqref{eq:work-passage} and
\eqref{eq:work-perturbation} give
\begin{align*}
 \|\HH\pi\|_{L^2}&\le\delta_1\|\pi\|_{L^\infty_x L^2_t},\\
 \int_0^T\!\int_{at}^\infty\HH |H_n|r\,dx\,d\ell
 &\le\delta_1\sup_t\|H_n\|_{L^2_x}\|r\|_{L^1_tL^2_x}\lesssim\delta_1 ,
\end{align*}
where $|H_n|\lesssim|\state-Q|$.

By \eqref{eq:work-profile}, \eqref{eq:work-passage} and \eqref{eq:work-flux}, we have
\begin{align*}
 &\int_0^T\!\int_{at}^\infty\frac{K^2}{\rho_z}
 \big(|u_x-J|^2+|\theta_x-L|^2+K^2|\state-Q|^2+G^2 f^2\big)\,dx\,d\ell\\
 &\quad\lesssim \delta_S^2G+\delta_S^2G^2\int_0^T f^2\,d\ell
 \lesssim\delta_S^2G+\delta_S G^2 .
\end{align*}
For any measurable $h$, applying the Cauchy--Schwarz and H\"older inequalities, we obtain
\begin{align}
 &\int_0^T\!\int_{at}^\infty |h|\big(|N_e|+|fL_s|+|R_s|\big)\,dx\,d\ell\notag\\
 &\quad\lesssim\|h\|_{L^\infty}
 +(\delta_S\sqrt G+\sqrt{\delta_S}G)\|\sqrt{\rho_z}\,h\|_{L^2}
 +\|R_s\|_{L^1_tL^2_x}\sup_t\|h(t)\|_{L^2_x}.
 \label{eq:work-scaled}
\end{align}

We choose $a/(a+\delta_2)<\nu_1<\nu_2<1$ depending only on $a,\delta_2$ and set
\begin{align*}
 \zeta(t,x)&=\chi\left(\frac{x/z(t)-\nu_1}{\nu_2-\nu_1}\right),\qquad
 W_*(t,x)=\zeta(t,x)\int_{-\infty}^x\rho_z(t,y)\,dy .
\end{align*}
By \eqref{eq:observe-speed}, on $\nu_1z(t)<x<\nu_2z(t)$ we have
\begin{align*}
 \int_{-\infty}^x\rho_z(t,y)\,dy
 &=\frac1{1+G(z(t)-x)}\lesssim z(t)\rho_z(t,x),\\
 \zeta_t&\le0,\qquad |\nabla\zeta|\lesssim z(t)^{-1}\lesssim G,\qquad
 |\zeta_{tx}|\lesssim z(t)^{-2}.
\end{align*}
Using $\partial_t\rho_z=-z'\partial_x\rho_z$ and $|\partial_x\rho_z|\le2G\rho_z$,
we deduce that
\begin{align}
 0\le W_*&\le2,\qquad
 (W_*)_t=\zeta_t\int_{-\infty}^x\rho_z(t,y)\,dy-z'\zeta\rho_z\le-\delta_2\zeta\rho_z,\notag\\
 |\nabla W_*|&\lesssim\rho_z,\qquad |(W_*)_{tx}|\lesssim G\rho_z .
 \label{eq:work-observation-weight}
\end{align}
By \eqref{eq:work-assumptions} and $z(t)-x\gtrsim t$ on $\{\zeta<1\}$, we get
\begin{align}
 \int_0^T\!\int_{at}^\infty(1-\zeta)\rho_z|S-S(Q)|^2\,dx\,d\ell
 &\lesssim\int_0^T\frac{d\ell}{G(t_0+\ell)^2}
 \le\frac1{Gt_0}\to0 .
 \label{eq:observe-outside}
\end{align}

We choose $\ell_*\to\infty$ with $\ell_*(\delta_1+\sqrt G)\to0$.
We use the convolution $A_{\ell_*}$ defined before Lemma~\ref{lem:equal-traces}
after extending the functions by zero in $x$.
By \eqref{eq:observe-speed} and $Gt_0\to\infty$, we have, for $|y|\le3\ell_*$,
\begin{align*}
 \nu_1z(t)-at&\ge(\nu_1(a+\delta_2)-a)t>3\ell_*,\qquad
 \rho_z(t,x+y)\le(1+3G\ell_*)^2\rho_z(t,x).
\end{align*}
For $g\in\{H_n+r_S,w\}$, applying Young's convolution inequality, we obtain
\begin{align}
 \sup_t\big(\|A_{\ell_*}g\|_{L^2_x}
 +\ell_*\|\partial_x A_{\ell_*}g\|_{L^2_x}\big)
 +\sqrt{\ell_*}\|(A_{\ell_*}g,\partial_x A_{\ell_*}g)\|_{L^\infty}
 &\lesssim1 ,
 \label{eq:observe-kernel}
\end{align}
where the norms on the left of \eqref{eq:observe-kernel} and \eqref{eq:work-smoothing}
are taken on $x>\nu_1z(t)-\ell_*$.
Applying Jensen's inequality, Young's convolution inequality and the translation estimate
to \eqref{eq:work-assumptions}, \eqref{eq:work-perturbation}, \eqref{eq:work-flux}
and \eqref{eq:observe-speed}, we obtain
\begin{align}
 &\|\sqrt{\rho_z}\,A_{\ell_*}(H_n+r_S)\|_{L^2}
 +\|\sqrt{G\rho_z}\,A_{\ell_*}w\|_{L^2}\lesssim1,\notag\\
 &\|A_{\ell_*}(H_n+r_S)-H_n\|_{L^2}
 \le\|r_S\|_{L^2}+\ell_*\|(H_n)_x\|_{L^2}\lesssim1+\ell_*,\notag\\
 &\|\partial_x A_{\ell_*}(H_n+r_S)\|_{L^2}
 +\|\partial_x A_{\ell_*}w\|_{L^2}+\|A_{\ell_*}J_e\|_{L^2}\lesssim1,\notag\\
 &\|\partial_x A_{\ell_*}(r_S,F_2,J_e)\|_{L^2}
 \lesssim\ell_*^{-1}\|(r_S,F_2,J_e)\|_{L^2}\lesssim\ell_*^{-1}.
 \label{eq:work-smoothing}
\end{align}
Using \eqref{eq:entropy-offset}, \eqref{eq:work-smoothing}, $\rho_z\le G$ and
$\|\rho_z\|_{L^\infty_xL^1_t}\lesssim1$, we obtain
\begin{align}
 &\int_0^T\!\int_{at}^\infty\zeta\rho_z
 \big|A_{\ell_*}(H_n+r_S)-(S-S(Q))\big|^2\,dx\,d\ell\notag\\
 &\quad\lesssim G(1+\ell_*)^2+\int_0^T\!\int_{at}^\infty\rho_z\HH^2\,dx\,d\ell
 \lesssim G(1+\ell_*)^2+\delta_1^2\to0 .
 \label{eq:work-replacement}
\end{align}

Applying $A_{\ell_*}$ to \eqref{eq:observe-flux} and using
\eqref{eq:work-smoothing} and $p^*=R\theta^*/v^*$, we get
\begin{align}
 &\left\|A_{\ell_*}J_e
 +\frac{\kappa^* R}{(v^*)^2 C_v c^2(v^*,\theta^*)}\partial_t A_{\ell_*}w\right.\notag\\
 &\qquad\left.-\frac{\kappa^*}{v^*C_v}
 \left(1-\frac{p^*R}{C_vv^*c^2(v^*,\theta^*)}\right)
 \partial_x A_{\ell_*}(H_n+r_S)\right\|_{L^2+L^1}
 \lesssim\ell_*^{-1}+\|F_3\|_{L^2+L^1}\to0 ,
 \label{eq:observe-smoothed-flux}
\end{align}
where the norm on the left is taken on $x>\nu_1z(t)$.
It follows from \eqref{eq:neutral} that
\begin{align*}
 c^2(v^*,\theta^*)-\frac{p^*R}{C_vv^*}
 &=\frac1{(v^*)^2}\left(R\theta^*+\frac{\tau}{1-\bg v^*}\right)>0 .
\end{align*}

Applying the translation estimate to $W_*H_n$ and using
\eqref{eq:work-observation-weight} and \eqref{eq:work-smoothing}, we get
\begin{align*}
 &\|\partial_x(W_*H_n)\|_{L^2}\lesssim\|(H_n)_x\|_{L^2}+\|\rho_z H_n\|_{L^2}\lesssim1 ,\\
 &\left\|A_{\ell_*}\big(W_*A_{\ell_*}(H_n+r_S)\big)-W_*H_n\right\|_{L^2}\\
 &\quad\le 2\|A_{\ell_*}(H_n+r_S)-H_n\|_{L^2(x>\nu_1z(t)-\ell_*)}
 +\ell_*\|\partial_x(W_*H_n)\|_{L^2}\lesssim1+\ell_* .
\end{align*}
Applying the chain rule at fixed $x$, we have
\begin{align*}
 H_n(\mathcal D_s)_t
 &=\partial_t\left[H_n\mathcal D_s-\int_0^{H_n}\mathcal D_s(x,\lambda_Q,0,y)\,dy\right]\\
 &\quad-(H_n)_t\big[\mathcal D_s-\mathcal D_s(x,\lambda_Q,0,H_n)\big]
 +\left(\int_0^{H_n}\partial_\lambda\mathcal D_s(x,\lambda_Q,0,y)\,dy\right)(\lambda_Q)_t .
\end{align*}
By Lemma~\ref{thm:layer}, we have
\begin{align*}
 \left|H_n\mathcal D_s-\int_0^{H_n}\mathcal D_s(x,\lambda_Q,0,y)\,dy\right|
 &\lesssim\HH(H_n^2+|\pi H_n|),\\
 |\mathcal D_s-\mathcal D_s(x,\lambda_Q,0,H_n)|&\lesssim\HH|\pi| .
\end{align*}
Applying the Cauchy--Schwarz inequality and using \eqref{eq:work-observation-weight}, we get
\begin{align*}
 &\int_0^T\!\int_{at}^\infty|(W_*)_t|\HH(H_n^2+|\pi H_n|)\,dx\,d\ell\\
 &\quad\lesssim\delta_1\|\sqrt{\rho_z}H_n\|_{L^2}^2
 +\|\HH\pi\|_{L^2}\|\rho_z H_n\|_{L^2}\lesssim\delta_1 .
\end{align*}
Integrating by parts in time and using \eqref{eq:work-offset}, we get
\begin{align*}
 \left|\int_0^T\!\int_{at}^\infty W_*H_n(\mathcal D_s)_t\,dx\,d\ell\right|
 &\lesssim\delta_1+\|(H_n)_t\|_{L^2}\|\HH\pi\|_{L^2}\lesssim\delta_1 .
\end{align*}
By the evenness of the kernel and the Cauchy--Schwarz inequality, we deduce that
\begin{align}
 \left|\int_0^T\!\int_{at}^\infty W_* A_{\ell_*}(H_n+r_S)
 A_{\ell_*}\big((\mathcal D_s)_t\big)\,dx\,d\ell\right|
 &\lesssim(1+\ell_*)\delta_1\to0 .
 \label{eq:observe-stationary}
\end{align}

Combining \eqref{eq:work-observation-weight} with \eqref{eq:work-smoothing}, we obtain
\begin{align}
 \|\rho_z A_{\ell_*}(H_n+r_S)\|_{L^2(x>\nu_1 z(t))}
 &\lesssim\sqrt G,\notag\\
 \|\rho_z A_{\ell_*}w\|_{L^2(x>\nu_1 z(t))}
 +\|\partial_x(W_* A_{\ell_*}w)\|_{L^2}&\lesssim1 .
 \label{eq:observe-products}
\end{align}
For $g=W_*A_{\ell_*}(H_n+r_S)$ or $g=\partial_x(W_*A_{\ell_*}w)$,
applying Young's convolution inequality and Jensen's inequality, we get
\begin{align*}
 \|A_{\ell_*}g\|_{L^\infty}
 &\le\|g\|_{L^\infty}\lesssim\ell_*^{-1/2},\\
 \sup_t\|A_{\ell_*}g\|_{L^2_x}+\|\sqrt{\rho_z}\,A_{\ell_*}g\|_{L^2}
 &\lesssim\sup_t\|g\|_{L^2_x}+\|\sqrt{\rho_z}\,g\|_{L^2}\lesssim1
\end{align*}
by \eqref{eq:observe-kernel}--\eqref{eq:work-smoothing} and \eqref{eq:observe-products}.
Substituting $h=A_{\ell_*}g$ into \eqref{eq:work-scaled} and using
\eqref{eq:observe-speed}, we obtain
\begin{align}
 \left|\int_0^T\!\int_{at}^\infty g\,A_{\ell_*}(N_e+fL_s-R_s)\,dx\,d\ell\right|
 &\lesssim\ell_*^{-1/2}+\delta_S\sqrt G+\sqrt{\delta_S}G+\|R_s\|_{L^1_tL^2_x}\to0 .
 \label{eq:observe-sources}
\end{align}
Applying the Cauchy--Schwarz inequality to the convolution of \eqref{eq:entropy-offset}
and using \eqref{eq:work-offset}, \eqref{eq:work-smoothing} and \eqref{eq:observe-sources}, we deduce that
\begin{align}
 &\left|\int_0^T\!\int_{at}^\infty
 \partial_x(W_*A_{\ell_*}w)\,\partial_t A_{\ell_*}(H_n+r_S)\,dx\,d\ell\right|\notag\\
 &\quad\le\|\partial_x(W_*A_{\ell_*}w)\|_{L^2}
 \big(\|\partial_x A_{\ell_*}J_e\|_{L^2}+\|(\mathcal D_s)_t\|_{L^2}\big)+\epsilon_1
 \to0 .
 \label{eq:observe-velocity-test}
\end{align}

By spatial convolution in \eqref{eq:entropy-offset} and Young's convolution inequality,
we have $A_{\ell_*}(H_n+r_S)\in W^{1,1}_t H^1_x$ locally away from $x=at$
on the support of $W_*$.
Using spatial cut-offs, the Sobolev product rule and the given traces,
we integrate by parts in $t$ and $x$ to obtain
\begin{align}
 &\int_0^T\!\int_{at}^\infty W_*\,\partial_x A_{\ell_*}(H_n+r_S)
 \,\partial_t A_{\ell_*}w\,dx\,d\ell\notag\\
 &\quad=\left[\int_{at}^\infty W_*\,\partial_x A_{\ell_*}(H_n+r_S)
 \,A_{\ell_*}w\,dx\right]_{t_0}^n\notag\\
 &\qquad+\int_0^T\!\int_{at}^\infty\partial_x(W_*A_{\ell_*}w)
 \,\partial_t A_{\ell_*}(H_n+r_S)\,dx\,d\ell\notag\\
 &\qquad+\int_0^T\!\int_{at}^\infty A_{\ell_*}(H_n+r_S)
 \big[(W_*)_{tx}A_{\ell_*}w+(W_*)_t\partial_x A_{\ell_*}w\big]\,dx\,d\ell\notag\\
 &\quad=O(\ell_*^{-1})+\epsilon_1+O(\sqrt G)\to0 ,
 \label{eq:observe-mixed}
\end{align}
where we used \eqref{eq:observe-kernel}, \eqref{eq:observe-velocity-test}
and the Cauchy--Schwarz inequality with \eqref{eq:work-observation-weight}
and \eqref{eq:observe-products}.

Multiplying the convolution of \eqref{eq:entropy-offset} by
$W_*A_{\ell_*}(H_n+r_S)$ and integrating by parts, we obtain
\begin{align*}
 &\frac12\left[\int_{at}^\infty W_*|A_{\ell_*}(H_n+r_S)|^2\,dx\right]_{t_0}^n
 -\frac12\int_0^T\!\int_{at}^\infty(W_*)_t|A_{\ell_*}(H_n+r_S)|^2\,dx\,d\ell\\
 &\quad=-\int_0^T\!\int_{at}^\infty W_*\,\partial_x A_{\ell_*}(H_n+r_S)
 \,A_{\ell_*}J_e\,dx\,d\ell+\epsilon_1\\
 &\quad=-\frac{\kappa^*}{v^*C_v}
 \left(1-\frac{p^*R}{C_vv^*c^2(v^*,\theta^*)}\right)
 \int_0^T\!\int_{at}^\infty W_*|\partial_x A_{\ell_*}(H_n+r_S)|^2\,dx\,d\ell+\epsilon_1 ,
\end{align*}
where the first equality follows from \eqref{eq:observe-stationary},
\eqref{eq:observe-products} and \eqref{eq:observe-sources}.
For the second equality, we apply H\"older's inequality to \eqref{eq:observe-smoothed-flux}
and use \eqref{eq:observe-mixed} and
\begin{align*}
 \|W_*\,\partial_x A_{\ell_*}(H_n+r_S)\|_{L^2\cap L^\infty}&\lesssim1 .
\end{align*}
By \eqref{eq:work-observation-weight} and Jensen's inequality, we have
\begin{align}
 &\frac{\delta_2}{2}\int_0^T\!\int_{at}^\infty
 \zeta\rho_z|A_{\ell_*}(H_n+r_S)|^2\,dx\,d\ell\notag\\
 &\quad\le\frac12\int_{at_0}^\infty W_*(t_0,x)
 |A_{\ell_*}(H_n+r_S)(t_0,x)|^2\,dx+\epsilon_1\notag\\
 &\quad\le\|(H_n+r_S)(t_0)\|_{L^2_x}^2+\epsilon_1
 \le C\|(\state-Q)(t_0)\|_{L^2_x}^2+\epsilon_1 ,
 \label{eq:entropy-weighted-final}
\end{align}
where we used \eqref{eq:entropy-offset}, $\|\mathcal D_s(t_0)\|_{L^2_x}\lesssim\delta_1$
and $|S-S(Q)|\lesssim|\state-Q|$.
Combining \eqref{eq:entropy-weighted-final} with \eqref{eq:work-replacement}
and \eqref{eq:observe-outside}, we obtain \eqref{eq:observe-conclusion}.
\end{proof}

We set $T=\switch$ and estimate the perturbation on $\Omega_+(T)$.

\begin{lemma}\label{thm:transfer}
We assume that \eqref{eq:regional-assumption} and \eqref{eq:absolute} hold
on $[\entry,T]$ with bound $\mathcal M_1$ for the profiles of
Lemma~\ref{lem:scalar-slope} and $k_0$ as in Lemma~\ref{lem:scalar-derivatives}.
For fixed $b$ and $\mathcal M_1$, we choose $\kappa_0$ and then $d_*$ sufficiently small.
For each fixed sufficiently small $\eta_0>0$ and all sufficiently small $\sizew$,
there exists a center $z_T$ such that the profile $Q_+$ of Lemma~\ref{thm:return} satisfies
\begin{align}
 |z_T-\sigma T|&\le\eta_0\gap T,\qquad
 \int_{\Omega_+(T)}|(\state-Q_+)(T,x)|^2\,dx\le C ,
 \label{eq:transfer-conclusion}
\end{align}
where $C$ is independent of the energy bound for $t\ge T$.
If $\acurv/\delta_S$ remains bounded along a sequence, then a subsequence satisfies
\begin{align*}
 \frac{\acurv}{\delta_S}&\to\Lambda>0,\qquad (1-\lambda)_+\to a\in[0,1].
\end{align*}
On this subsequence, the solution satisfies the hypotheses of Lemma~\ref{thm:projection}
on $[\entry,T]$ with $A=\infty$, $z_f=z_T$ and intermediate state $\secondmiddle$.
\end{lemma}

\begin{proof}
We choose the isentropic curves $\mathcal A^*(w),\mathcal A_+(w)$ of neutral states
with zero electric field and sound speeds $C^*(w),C_+(w)$, respectively, such that
\begin{align*}
 du/dw&=1,\qquad dv/dw=-1/c,\qquad
 \mathcal A^*(0)=(\secondmiddle,\tfrac{\tau}{q}\log(1/v^*-\bg),0),\\
 \mathcal A_+(0)&=(\rightstate,\tfrac{\tau}{q}\log(1/v_+-\bg),0).
\end{align*}
By Lemma~\ref{lem:geometry}, \eqref{eq:scales} and the constant pressure relation, we have
\begin{align*}
 {\delta_S}\lesssim\acurv\lesssim1,\qquad
 \gap\sim\scaleg,\qquad |\theta^*-\theta_*|\lesssim\min\{\acurv,\sizew\}.
\end{align*}
Differentiating $c^2=-P_v$ at fixed entropy and using \eqref{eq:arc-averages}, we obtain
\begin{align*}
 C_i'(w)&=\frac{P_{vv}}{2c^2},\qquad i=*,+,\qquad
 |[S]|\lesssim\acurv\delta_S^3=\delta_S^2\scaleg,\\
 \int_{v^*}^{v_+}c(v,S(v_+,\theta_+))\,dv
 &=\sigma\delta_S+O(\delta_S^2\scaleg).
\end{align*}
Using $du=-c\,dv$ and the mean value theorem, we obtain for $|w|\ll1$
\begin{align}
 |S(v_+,\theta_+)-S(v^*,\theta^*)|+|\mathcal A_+(\sigma\delta_S +w)-\mathcal A^*(w)|
 +|C_+(\sigma\delta_S+w)-C^*(w)|&\lesssim\delta_S^2\scaleg ,
 \label{eq:transfer-arcs}
\end{align}
and
\begin{align*}
 \rightstate&=\secondmiddle+{\delta_S}(1,-c(v^*,\theta^*),-p^*/C_v)+O({\delta_S}^2).
\end{align*}
By \eqref{eq:contact-history}, we have for $s\ge1$
\begin{align}
 |f_+(s)|+s|f_+'(s)|&\lesssim |\theta^*-\theta_*| s^{-1/4},\qquad
 \|f_+,s f_+'\|_{L^4(1,\infty)}\lesssim |\theta^*-\theta_*| .
 \label{eq:transfer-history}
\end{align}
Indeed, applying Lemma~\ref{thm:contact} on the dyadic intervals $[r,2r]$, we get
\begin{align*}
 \int_1^\infty(|f_+|+s|f_+'|)^4\,ds
 &\le\sum_r r\sup_{r\le s\le2r}(|f_+|+s|f_+'|)^4\\
 &\le\left(\sum_r r^{1/2}\sup_{r\le s\le2r}(|f_+|+s|f_+'|)^2\right)^2
 \lesssim|\theta^*-\theta_*|^4,\\
 |f_+(s)|+s|f_+'(s)|&\le\epsilon_1|\theta^*-\theta_*|s^{-1/4}
 \quad(s\gtrsim\scaleg T=d_*\delta_S^{-4}).
\end{align*}

For $|z-\sigma T|\le\gap T/4$, we set
\begin{align}
 \bar Q_z(x)=
 \begin{cases}
 \mathcal A^*(f_+(s)/c(v^*,\theta^*)),&a_+T\le x<z,\\
 \mathcal A_+(0),&x\ge z,
 \end{cases}
 \qquad x=C^*(f_+(s)/c(v^*,\theta^*))(T-s)
 \label{eq:transfer-end}
\end{align}
where $s_0=T-x/c(v^*,\theta^*)$ and $s_0/2\le s\le\min(T,2s_0)$ for $x<z$.
Using \eqref{eq:transfer-history}, $s_0\gtrsim\scaleg T$ and
$|(C^*)'(f_+(s)/c(v^*,\theta^*))|\lesssim\acurv$, we obtain
\begin{align*}
 |C^*(f_+(s)/c(v^*,\theta^*))-c(v^*,\theta^*)|&=\epsilon_1\scaleg,\qquad
 T|\partial_s C^*(f_+(s)/c(v^*,\theta^*))|\lesssim_{d_*}|\theta^*-\theta_*|,\\
 \partial_s\big[(T-s)C^*(f_+(s)/c(v^*,\theta^*))\big]&=-c(v^*,\theta^*)+\epsilon_1,\\
 (T-s)C^*(f_+(s)/c(v^*,\theta^*))-x&=c(v^*,\theta^*)(s_0-s)+\epsilon_1s_0 .
\end{align*}
Applying the intermediate value theorem and monotonicity, we obtain a unique
$s$ in \eqref{eq:transfer-end} with $s/s_0\to1$.

We use $Q_N=\mathcal A_+(W(t,x-a_+t))$ with $f_W$ as in \eqref{eq:scalar}.
Combining \eqref{eq:regional-assumption} with Lemmas~\ref{lem:scalar-slope}
and~\ref{lem:scalar-derivatives}, we obtain for $t=\entry+\ell$
\begin{align}
 &\sup_t\|\state-Q_N\|_{L^2_x}+\|\state-Q_N\|_{L^2(0<y_+<16)}
 +\|\nabla(\chem-\chem(Q_N),u-U_N,\theta-\Theta_N)\|_{L^2}\notag\\
 &\hspace{20mm}+\|E_t,\partial_y(\nu_w W_y)\|_{L^2}\lesssim_{\mathcal M_1}1,
 \qquad \int_0^{T-\entry}\!\int_0^\infty |W_y| f_W^2\,dy\,d\ell\lesssim_{\mathcal M_1}\omega,\notag\\
 &\|W,W_y\|_{L^\infty}+\sup_t\int_0^\infty|W_y|\,dy+\sup_y\int_\entry^T |W_y|\,dt
 \lesssim b_0={\delta_S}+|\theta^*-\theta_*|\entry^{-1/4}.
 \label{eq:transfer-input}
\end{align}
Applying Fatou's lemma and \eqref{eq:absolute}, we have
\begin{align*}
 \int_0^{T-\entry}|W_y(\entry+\ell,0)|\,d\ell
 &\le\liminf_{y\downarrow0}\int_0^{T-\entry}|W_y(\entry+\ell,y)|\,d\ell\lesssim b_0,\\
 \sup_{x>a_+t}|\state-\mathcal A^*(0)|&=\epsilon_1 .
\end{align*}
By \eqref{eq:strong}, Lemma~\ref{thm:poisson} and continuity of translations in $L^2$, we get
\begin{align*}
 \state&\in H^1_{\rm loc},\qquad
 \state(t,a_+t+\cdot)-\mathcal A_+(0)\in C([\entry,T];L^2(0,\infty)).
\end{align*}
We choose $\kappa_0,d_*$ as in Lemma~\ref{thm:scalar} and prove
\begin{align}
 |z_T-\sigma T|&=\epsilon_1\,\scaleg T,\qquad
 \|\state(T)-\bar Q_{z_T}\|_{L^2(\Omega_+(T))}\lesssim 1 .
 \label{eq:transfer-center}
\end{align}
For bounded $\acurv/\delta_S$ and fixed $L,K>0$, we also prove \eqref{eq:windows}
on $[T-L\delta_S^{-4},T]$ with
\begin{align*}
 z(T)&=z_T,\qquad \delta_S^2\inf_t(z(t)-a_+t)\to\infty .
\end{align*}

\noindent (i) We first assume $\delta_S/\acurv<\kappa_0$.
We choose $p_s(0)=0$, $p_s'=C_+-a_+$ and $A_s=p_s''(0)$.
By \eqref{eq:transfer-arcs} and \eqref{eq:arc-averages}, we have
\begin{align*}
 s_b=\frac{p_s(\sigma\delta_S )}{\sigma\delta_S }
 &=\frac1{\sigma\delta_S }\int_0^{\sigma\delta_S } C_+(w)\,dw-a_+\\
 &=\frac1{\sigma\delta_S }\int_{v^*}^{v_+} c^2(v,S(v_+,\theta_+))\,dv-a_+
      +O({\delta_S}\scaleg)\\
 &=\sigma-a_++O({\delta_S}\scaleg).
\end{align*}
For $w$ in the range of the data or in $[-2\sigma\delta_S ,3\sigma\delta_S ]$, we obtain
\begin{align*}
 p_s''(w)&=\frac{P_{vv}(v^*,\theta^*)}{2c^2(v^*,\theta^*)}+O(b_0),\qquad
 A_s\sim\acurv,\qquad
 \left|\frac{p_s''(w)}{A_s}-1\right|
 \lesssim\frac{b_0}{\acurv}\le\epsilon_s ,
\end{align*}
where we choose $\kappa_0$ and then $\sizew$ sufficiently small for fixed $\epsilon_s>0$.
We set
\begin{align*}
 R_b&=A_s\sigma\delta_S (T-\entry)\sim d_*\delta_S^{-4},\qquad
 H_b=\frac{s_b}{A_s\sigma\delta_S }\sim\frac1\scaleg,\\
 r&=\frac{t-\entry}{T-\entry},\qquad
 X=\frac{y_+-s_b(t-\entry)}{R_b},\qquad U=\frac{W}{\sigma\delta_S },\\
 \nu_b&=(A_s\sigma\delta_S R_b)^{-1},\qquad (\sigma^2\delta_S^2 R_b)^{-1}\sim\delta_S^2/d_* .
\end{align*}
Changing variables in \eqref{eq:scalar}, we obtain for $0\le r\le1$, $X>-H_b r$,
\begin{align}
 U_r+\partial_X F_b(U)&=\nu_b(q_s)_X+b_s^*(-U_X)_+,\qquad q_s=m_s(U)U_X,\notag\\
 F_b(v)&=\frac{p_s(\sigma\delta_S v)-s_b\sigma\delta_S v}{A_s\sigma^2\delta_S^2},\qquad
 m_s(v)=\nu_w(\sigma\delta_S v),\qquad b_s^*=\frac{f_W}{A_s\sigma\delta_S }.
 \label{eq:transfer-normal}
\end{align}
By \eqref{eq:transfer-input} and the change of variables, we get
\begin{align*}
 &F_b(0)=F_b(1)=0,\quad |F_b''-1|\le\epsilon_s,\quad m_s\sim1,\quad
 |m_s'|\lesssim\delta_S,\quad H_b+F_b'(U)\sim H_b,\\
 &\delta_S^3\lesssim_{d_*}\nu_b\lesssim\delta_S^2/d_*,\qquad
 \int_0^1\!\int_{-H_b r}^\infty (-U_X)_+\,dX\,dr\lesssim b_0/(\sigma\delta_S) .
\end{align*}
Applying the Cauchy--Schwarz inequality, we deduce that
\begin{align}
 &\nu_b\sup_r\int_{-H_b r}^\infty |U_X|\,dX+\nu_b\int_0^1|q_s(r,-H_b r)|\,dr
 +\int_0^1\!\int_{-H_b r}^\infty(b_s^*)^2(-U_X)_+\,dX\,dr\notag\\
 &\quad\lesssim\frac{\delta_S^2}{d_*}(b_0/\acurv+b_0)
 +\frac{\acurv}{A_s^2\sigma^3\delta_S^3(T-\entry)}\lesssim\delta_S^2/d_*,\notag\\
 &\int_0^1\!\int_{-H_b r}^\infty |b_s^*|(-U_X)_+\,dX\,dr
 \lesssim (\delta_S b_0/d_*)^{1/2}\to0 .
 \label{eq:transfer-small}
\end{align}
By \eqref{eq:scalar-boundary} and \eqref{eq:transfer-history}, we obtain
for the trace $U_b(r)=U(r,-H_b r)$
\begin{align*}
 |U|+|q_s|\lesssim_{d_*} {\delta_S}^{-5},\qquad
 |F_b'(U)|+|b_s^*|+\nu_b|m_s'(U)U_X|&\lesssim H_b ,\\
 |U_b-1|+(\entry/(T-\entry)+r)|U_b'|
 &\lesssim |\theta^*-\theta_*|(\entry+(T-\entry) r)^{-1/4}/(\sigma\delta_S) .
\end{align*}
For fixed small $\varrho>0$, we set $r_0=2\varrho/H_b$.
Using $(T-\entry)/H_b\sim d_*\delta_S^{-4}$, we get
\begin{align*}
 \sup_{r\ge\varrho/H_b}\big(|U_b-1|+|U_b'|/H_b\big)
 &\le e_\varrho\to0,\qquad H_b\int_0^{r_0}|U_b|\,dr\le2\varrho+\epsilon_1 .
\end{align*}

We choose a stationary solution $V$ of \eqref{eq:transfer-normal} with zero source
and a primitive $M_s'=m_s$.
Subtracting the two equations and applying the convex approximation of the absolute value, we have
\begin{align*}
 \partial_r|U-V|+\partial_X[(\chi_{\{U>V\}}-\chi_{\{U<V\}})(F_b(U)-F_b(V))]
 &\le \nu_b\partial_{XX}|M_s(U)-M_s(V)|+|b_s^*|(-U_X)_+ .
\end{align*}
Applying Young's inequality with a regularized sign function, we obtain
\begin{align*}
 &\frac{\chi_{\{|U-V|\le\delta_2\}}}{\delta_2}
 \big|(m_s(U)-m_s(V))V_X\big|^2\lesssim\delta_2 |V_X|^2,\\
 &|\partial_X(M_s(U)-M_s(V))|\le |q_s|+|m_s(V)V_X|.
\end{align*}
For $(U-V)_+$ and $(V-U)_+$, we obtain the corresponding inequalities
with zero boundary contribution for strictly negative arguments.
Applying the Cauchy--Schwarz inequality at infinity, we get
\begin{align*}
 \frac C{N_b}\int_{N_b}^{2N_b}|U|\,dX
 \le C N_b^{-1/2}\|U\|_{L^2}\to0 .
\end{align*}
We choose $e_\varrho$ strictly larger than the trace error, first take $V=0$ on
$[0,r_0]$ and then take $V=1+2e_\varrho,-2e_\varrho$ on $[r_0,1]$.
By \eqref{eq:scalar-initial} and \eqref{eq:transfer-small}, we obtain
\begin{align}
 &\int_{-H_b r_0}^\infty|U(r_0,X)|\,dX
 +\sup_{r_0\le r\le1}\int_{-H_b r}^\infty
 \big[(U-1-2e_\varrho)_++(-2e_\varrho-U)_+\big]\,dX\notag\\
 &\quad\lesssim R_b^{-1}+H_b\int_0^{r_0}|U_b|\,dr+\epsilon_1
 \le C\varrho+\epsilon_1 .
 \label{eq:transfer-mass}
\end{align}

In the fixed coordinate $X+H_b r$, differentiating $M_s(U)$ in $r$
and then weakly in space, we obtain for $\zeta_b\in H^1(0,\infty)$
\begin{align*}
 \langle\partial_r q_s,\zeta_b\rangle
 &=-\int_0^\infty
 [\nu_b m_s(q_s)_X-(H_b+F_b')q_s+m_s b_s^*(-U_X)_+](\zeta_b)_X\,d(X+H_b r)\\
 &\quad-m_s(U_b)U_b'\zeta_b(0).
\end{align*}
Using $(-U_X)_+=0$ on $\{q_s>0\}$, we have in the coordinates $(r,X)$
\begin{align*}
 (q_s)_r+F_b'(U)(q_s)_X+(F_b''/m_s)q_s^2
 &=\nu_b(m_s(q_s)_X)_X .
\end{align*}
We choose a positive supersolution $Q_b$ on $\{q_s>Q_b\}$ dominating the initial data
and satisfying at $X=-H_b r$
\begin{align*}
 Q_b\ge q_s\quad\text{or}\quad
 \nu_b m_s(Q_b)_X\le(H_b+F_b')Q_b+m_s U_b' .
\end{align*}
Using time averages and testing the difference with $(q_s-Q_b)_+$, we obtain
for each fixed wave
\begin{align*}
 \frac d{dr}\|(q_s-Q_b)_+\|_{L^2}^2+c\|\partial_X(q_s-Q_b)_+\|_{L^2}^2
 &\le C\|(q_s-Q_b)_+\|_{L^2}^2+C|(q_s-Q_b)_+(r,-H_b r)|^2 .
\end{align*}
Applying the trace inequality, Young's inequality and Gronwall's inequality, we get $q_s\le Q_b$.
Taking $Q_b=C/(r-r_0)+Ce_\varrho$ and using \eqref{eq:transfer-mass}, we obtain
\begin{align}
 U_X&\le\frac C{r-r_0}+Ce_\varrho,\notag\\
 -2e_\varrho-C\sqrt{\frac{C\varrho+\epsilon_1}{r-r_0}}
 &\le U\le 1+2e_\varrho+C\sqrt{\frac{C\varrho+\epsilon_1}{r-r_0}} .
 \label{eq:transfer-one-sided}
\end{align}
Indeed, integrating to the left and right, respectively, we get
\begin{align*}
 (U-1-2e_\varrho)_+^2+(-2e_\varrho-U)_+^2
 &\lesssim\frac1{r-r_0}\int_{-H_b r}^\infty
 [(U-1-2e_\varrho)_++(-2e_\varrho-U)_+]\,dX .
\end{align*}

We choose $V(0)=1/2$ and $\nu_b m_s(V)V_X=F_b(V)$.
By $-F_b(v)\sim v(1-v)$ on $[0,1]$, we have
\begin{align*}
 |V-\chi_{\{X<0\}}|+\nu_b|V_X|&\lesssim e^{-c|X|/\nu_b}.
\end{align*}
For fixed $N_b\ge1$, we use a cut-off equal to one on
\begin{align*}
 |X|&\le N_b+C\int_r^1(1+\sqrt{\varrho/(s-r_0)})\,ds
\end{align*}
and decreasing to zero over the next unit interval.
At $X=-H_b r$, the mean value theorem gives
\begin{align*}
 &|H_b(U_b-V)+F_b(U_b)-F_b(V)-\nu_b(q_s-m_s(V)V_X)|\\
 &\quad\lesssim H_b|U_b-V|+\nu_b(|q_s|+|m_s(V)V_X|).
\end{align*}
Applying the $L^1$ contraction estimate with this cut-off and using
\eqref{eq:transfer-one-sided}, we obtain for fixed $\epsilon>0$
\begin{align*}
 &\sup_{\epsilon\le r\le1}\int_{-N_b}^{N_b}|U-V|\,dX\\
 &\quad\lesssim_{N_b}\varrho+\nu_b+e_\varrho+e^{-c\varrho/\nu_b}
 +\nu_b\int_0^1|q_s(r,-H_b r)|\,dr+\int_0^1\!\int_{-H_b r}^\infty|b_s^*|(-U_X)_+\,dX\,dr ,
\end{align*}
where we used \eqref{eq:transfer-mass} and $2\varrho\le H_b r\le C_{N_b}$
on the boundary within the cut-off for $r\ge r_0$.
Taking $\sizew\to0$ and then $\varrho\to0$ in \eqref{eq:transfer-small}
and the preceding estimate, we obtain
\begin{align*}
 \sup_{\epsilon\le r\le1}\int_{-N_b}^{N_b}|U-\chi_{\{X<0\}}|\,dX&\to0 .
\end{align*}
For $X<X'$ with $U(r,X')-U(r,X)\ge\delta_2>0$,
\eqref{eq:transfer-one-sided} gives
\begin{align*}
 X'-X&\gtrsim\epsilon\delta_2,\qquad
 U(r,X'-h)-U(r,X+h)\ge\delta_2/2\quad(0<h<c\epsilon\delta_2).
\end{align*}
Integrating in $h$ and using the monotonicity of $\chi_{\{X<0\}}$, we deduce that
\begin{align}
 \sup_{\epsilon\le r\le1}\sup_{-N_b\le X\le X'\le N_b}
 (U(r,X')-U(r,X))_+&\to0 .
 \label{eq:transfer-order}
\end{align}

We set $l(\eta)=1+\chi(H_b\eta/\varrho-1)(U_b(\eta)-1)$ for $\eta>0$
and $l=1$ for $\eta\le0$. We define $L_b$ by
\begin{align}
 X&=-H_b\eta+F_b'(l(\eta))(r-\eta),\qquad L_b(r,X)=l(\eta),\quad \eta\le r .
 \label{eq:transfer-incoming}
\end{align}
Integrating the trace estimate over $[\varrho/H_b,1]$ and differentiating
\eqref{eq:transfer-incoming}, we get
\begin{align*}
 \|l-1\|_{L^\infty}+H_b^{-1}\|l'\|_{L^\infty}+\int_0^1|l'|\,d\eta&\to0,\qquad
 X_\eta=-H_b(1+\epsilon_1),\\
 \|L_b-1\|_{L^\infty}+\|(L_b)_X\|_{L^\infty}
 +\sup_r\int_{-H_b r}^\infty|(L_b)_X|\,dX&\to0,\\
 (L_b)_r+\partial_X F_b(L_b)&=0,\qquad L_b(r,-H_b r)=U_b(r)\quad(r\ge r_0).
\end{align*}
For $0\le r\le r_0$, applying the comparison principle to $\pm U$ and $q_s$,
we obtain
\begin{align*}
 |U|+(q_s)_+&\le C_{d_*}\delta_S^{-5}
 \exp\left(-\frac{X-1/R_b-C_1H_b r}{\sqrt{\nu_b}}\right),
\end{align*}
where we used $U(0,X)=0$ for $X>1/R_b$ and
\begin{align*}
 |F_b'-\nu_bm_s'U_X|+|b_s^*|\lesssim H_b .
\end{align*}
For $r>r_0$, we choose
\begin{align*}
 \widetilde D(r)&=C\min\left\{H_b,1+\sqrt{\frac{\varrho}{r-r_0}}
 +\nu_b\delta_S\min\left(C_{d_*}\delta_S^{-5},\frac C{r-r_0}\right)\right\}.
\end{align*}
By \eqref{eq:transfer-one-sided}, we have
\begin{align*}
 |F_b'|+\nu_b|m_s'|(U_X)_+&\le\widetilde D(r),\qquad
 \int_{r_0}^r\widetilde D(s)\,ds\lesssim r+\sqrt{\varrho r}+\epsilon_1 .
\end{align*}
For $C_2>2C_1+3$ and $C_3$ sufficiently large, we choose
\begin{align*}
 Q_b&=Ce_\varrho+C_{d_*}\delta_S^{-5}
 \exp\left(\frac{\pm X+C_2\varrho+C_3\int_{r_0}^r\widetilde D(s)\,ds}{\sqrt{\nu_b}}\right).
\end{align*}
Using $X\ge-2\varrho$ at $r_0$, $\nu_b|(Q_b)_X|\le\sqrt{\nu_b}Q_b$
and the comparison principle, we obtain
\begin{align}
 U_X&\le C\quad\text{for}\quad
 |X|\ge R_b^*(r)=2C_2\varrho+C_3\int_{r_0}^r\widetilde D(s)\,ds .
 \label{eq:transfer-tail-slope}
\end{align}

For $v_l=L_b$, $v_r=0$, we set
\begin{align*}
 E_i&=(U-v_i)^2/2,\qquad J_i=\int_{v_i}^U(s-v_i)F_b'(s)\,ds
 \qquad(i=l,r).
\end{align*}
Multiplying \eqref{eq:transfer-normal} by $U-v_i$ and integrating
$(-U_X)_+=(U_X)_+-U_X$ against $\psi(U-v_i)^2$, we obtain
\begin{align}
 \partial_r E_i+\partial_X[J_i-\nu_b(U-v_i)q_s]
 &\le C|(v_i)_X|E_i+C\nu_b|(v_i)_X|^2+|b_s^*|(-U_X)_+|U-v_i|,\notag\\
 \int_{-H_b r}^\infty\psi (-U_X)_+(U-v_i)^2\,dX
 &\le\int_{-H_b r}^\infty\psi((U_X)_++|(v_i)_X|)(U-v_i)^2\,dX\notag\\
 &\quad+\tfrac13\int_{-H_b r}^\infty|\psi_X||U-v_i|^3\,dX ,
 \label{eq:transfer-cube}
\end{align}
where $\psi\ge0$ and $\psi(U-v_i)^3$ vanishes at both endpoints.
We choose $\psi$ increasing from zero to one on $R_b^*\le\pm X\le R_b^*+\varrho$.
By \eqref{eq:transfer-small} and \eqref{eq:transfer-tail-slope}, we have
\begin{align*}
 |J_i|+|U-v_i|^3&\lesssim \widetilde D E_i,\qquad
 C\varrho^{-1}\nu_b\int_{r_0}^1\!\int_{-H_b r}^\infty\widetilde D|U_X|\,dX\,dr\lesssim_\varrho\delta_S^2/d_*,
\end{align*}
Applying Young's inequality in \eqref{eq:transfer-cube} and using
$\psi_r=-C_3\widetilde D|\psi_X|$ and the exponential bound at $r_0$, we get
\begin{align*}
 \int_{-H_b r}^\infty\psi E_i\,dX
 &\lesssim_\varrho\delta_S^2/d_*+\int_{r_0}^r\!\int_{-H_b s}^\infty\psi E_i\,dX\,ds .
\end{align*}
Gronwall's inequality gives
\begin{align}
 \sup_{r_0\le r\le1}\left(\int_{\{-H_b r<X<-R_b^*(r)-\varrho\}}E_l\,dX
 +\int_{R_b^*(r)+\varrho}^\infty E_r\,dX\right)&\lesssim_\varrho\delta_S^2/d_* .
 \label{eq:transfer-exterior}
\end{align}

We choose $0<\epsilon<1/10$ and then $\varrho>0$ sufficiently small so that
$R_b^*(\epsilon)+\varrho<1/200$. For fixed $N_b>R_b^*(1)+\varrho+4$, we set
\begin{align*}
 e_l&=\chi(2+X/N_b)E_l,\qquad e_r=\chi(2-X/N_b)E_r,\\
 d_b&=(1/50-(r-\epsilon)/10)_+,\qquad
 \mathcal I_b=\int_{-\infty}^\infty\!\int_{-\infty}^{X'-d_b} e_l(r,X)e_r(r,X')\,dX\,dX' .
\end{align*}
By \eqref{eq:transfer-exterior}, we have $\mathcal I_b(\epsilon)\lesssim\delta_S^2/d_*$.
Using $F_b'(s)=s-1/2+O(\epsilon_s)$ on $[-2,3]$ and \eqref{eq:transfer-order}, we obtain
for $X'=X+d_b$ on the support of $e_l(X)e_r(X')$
\begin{align*}
 \frac{J_l(X)}{E_l(X)}-\frac{J_r(X')}{E_r(X')}+d_b'
 &=\frac{L_b(X)}3-\frac23(U(X')-U(X))+d_b'+O(\epsilon_s)\ge\frac18 .
\end{align*}
Differentiating $\mathcal I_b$ with a smooth approximation of
$\chi_{\{X'-X>d_b\}}$ and using \eqref{eq:transfer-cube}, we obtain
\begin{align*}
 \mathcal I_b'+\tfrac18\int_{-2N_b}^{2N_b} e_l(X)e_r(X+d_b)\,dX
 &\lesssim\mathcal I_b+\delta_S^2/d_*+\nu_b\int_{-H_b r}^\infty|U_X|\,dX\\
 &\quad+\sum_{i=l,r}\int_{-H_b r}^\infty\psi_i|b_s^*|(-U_X)_+|U-v_i|\,dX ,
\end{align*}
where
\begin{align*}
 \psi_l&=\chi(2+X/N_b)\int_{X+d_b}^\infty e_r(r,X')\,dX',\\
 \psi_r&=\chi(2-X/N_b)\int_{-\infty}^{X-d_b}e_l(r,X')\,dX' .
\end{align*}
Applying Young's inequality and \eqref{eq:transfer-cube} with $\psi_i$, we get
\begin{align*}
 &\sum_{i=l,r}\int_{-H_b r}^\infty\psi_i (-U_X)_+|U-v_i|^2\,dX
 \lesssim\mathcal I_b+\delta_S^2/d_*+\int_{-2N_b}^{2N_b}e_l(X)e_r(X+d_b)\,dX,\\
 &\mathcal I_b'+\tfrac1{16}\int_{-2N_b}^{2N_b}e_l(X)e_r(X+d_b)\,dX
 \lesssim\mathcal I_b+\delta_S^2/d_*+\int_{-H_b r}^\infty(b_s^*)^2(-U_X)_+\,dX ,
\end{align*}
where we used \eqref{eq:transfer-exterior} on the cut-off intervals
and spatial $H^2$ regularity for the traces.
Applying Gronwall's inequality and \eqref{eq:transfer-small}, we obtain
\begin{align*}
 \int_{-N_b}^{N_b}E_l(r_1,X)E_r(r_1,X)\,dX&\lesssim\delta_S^2/d_*
 \quad\text{for some }r_1\in[3/4,4/5].
\end{align*}
By local $L^1$ convergence and continuity, we choose $X_1\to0$ with $U(r_1,X_1)=1/2$.
Using \eqref{eq:transfer-order}, we have $U\ge1/3$ on $[-N_b,X_1]$
and $U\le2/3$ on $[X_1,N_b]$. Combining these bounds with
\eqref{eq:transfer-exterior}, we obtain
\begin{align}
 X_1\to0,\qquad
 \int_{-H_b r_1}^\infty|U-L_b\chi_{\{X<X_1\}}|^2(r_1)\,dX&\lesssim\delta_S^2/d_* .
 \label{eq:transfer-sharp}
\end{align}

For $l_0$ near one, we choose $P_b(\xi_b,l_0)$ satisfying
\begin{align*}
 m_s(l_0 P_b)\partial_{\xi_b} P_b&=F_b(l_0 P_b)/l_0-\tfrac{F_b(l_0)}{l_0}P_b,
 \qquad P_b(0,l_0)=1/2 .
\end{align*}
Using $|F_b''-1|\le\epsilon_s$ and separation of variables, we get
\begin{align*}
 \frac{1-\epsilon_s}2 l_0^2r(1-r)&\le rF_b(l_0)-F_b(l_0r)
 \le\frac{1+\epsilon_s}2l_0^2r(1-r),\\
 \xi_b&=\int_{1/2}^{P_b}
 \frac{l_0 m_s(l_0 r)}{F_b(l_0 r)-rF_b(l_0)}\,dr .
\end{align*}
Differentiating in $l_0$ and using
$|\partial_{l_0}(F_b(l_0r)-rF_b(l_0))|\lesssim r(1-r)$, we obtain
\begin{align*}
 P_b(1-P_b)+|\partial_{\xi_b} P_b|&\lesssim e^{-c|\xi_b|},\qquad
 |\partial_{l_0}P_b|\lesssim |\xi_b\partial_{\xi_b} P_b| .
\end{align*}
We set $\xi_b=(X-X_b)/\nu_b$, $l_0=L_b(r,X_b)$ and
\begin{align*}
 V_b&=L_b[1+\chi(2(X-X_b+1))(P_b(\xi_b,l_0)-1)],\qquad w_b=U-V_b,\\
 \mu_s&=-l_0\partial_{\xi_b}P_b/\nu_b,\qquad
 \bar w_b=l_0^{-1}\int_{\RR}\mu_s w_b\,dX,\\
 X_b'&=F_b(l_0)/l_0+2\bar w_b,\qquad X_b(r_1)=X_1 ,
\end{align*}
where we extend $w_b$ by zero for $X<-H_b r$.
By the exponential decay of $\partial_{\xi_b}P_b$ and its first derivatives
and the local existence theorem for ordinary differential equations,
we obtain a unique local solution with $|X_b'|+|l_0'|\lesssim1$ for $|X_b|\le1$.
Substituting $V_b$ into \eqref{eq:transfer-normal}, we get
\begin{align*}
 (V_b)_r+F_b(V_b)_X-\nu_b(m_s(V_b)(V_b)_X)_X
 &=(X_b'-\tfrac{F_b(l_0)}{l_0})\mu_s+G_b+\partial_X J_b,\\
 J_b&=m_s(l_0 P_b)l_0\partial_{\xi_b} P_b-\nu_b m_s(V_b)(V_b)_X,
\end{align*}
where, for $X-X_b\ge-1/2$,
\begin{align*}
 G_b={}&L_b(\partial_{l_0} P_b)l_0'+P_b[F_b'(L_bP_b)-F_b'(L_b)](L_b)_X\\
 &\quad+[(F_b'(L_bP_b)-X_b')L_b-(F_b'(l_0P_b)-X_b')l_0]
 \partial_{\xi_b} P_b/\nu_b .
\end{align*}
By $|L_b-l_0|\lesssim |X-X_b|$ and the exponential decay of $1-P_b$ for $\xi_b<0$,
we obtain
\begin{align*}
 \int_{-H_b r}^\infty|G_b|\,dX&\lesssim\nu_b,\qquad
 \int_{-H_b r}^\infty J_b^2\,dX\lesssim\nu_b^2,\qquad
 |(V_b)_X+\mu_s|\lesssim1 .
\end{align*}
Subtracting the two equations and multiplying by $w_b$, we obtain
\begin{align*}
 &\frac12\frac d{dr}\int_{\RR}w_b^2\,dX
 +\nu_b\int_{-H_b r}^\infty m_s(U)|(w_b)_X|^2\,dX+2l_0\bar w_b^2\\
 &\quad=-\int_{-H_b r}^\infty(V_b)_X[F_b(U)-F_b(V_b)-F_b'(V_b)w_b]\,dX\\
 &\qquad+\int_{-H_b r}^\infty
 \big[(J_b-\nu_b(m_s(U)-m_s(V_b))(V_b)_X)(w_b)_X
 +(b_s^*(-U_X)_+-G_b)w_b\big]\,dX .
\end{align*}
Applying Young's inequality and \eqref{eq:transfer-cube} with unit weight
and using $\nu_b|(V_b)_X|^2\lesssim1+\mu_s$, we have
\begin{align}
 &\frac12\frac d{dr}\int_{\RR}w_b^2\,dX
 +(1-\delta_2)\nu_b\int_{-H_b r}^\infty m_s(U)|(w_b)_X|^2\,dX+2l_0\bar w_b^2\notag\\
 &\quad\le\left(\frac{1+\epsilon_s}2+\delta_2+C_{\delta_2}\delta_S^2\right)
 \int_{\RR}\mu_s w_b^2\,dX+C_{\delta_2}\left(\nu_b+\int_{\RR}w_b^2\,dX
 +\int_{-H_b r}^\infty(b_s^*)^2(-U_X)_+\,dX\right).
 \label{eq:transfer-shift-energy}
\end{align}
Changing variables to $p_b=P_b(\xi_b,l_0)$ and applying the Cauchy--Schwarz inequality, we get
\begin{align*}
 \frac1{l_0}\int_{\RR}\mu_s w_b^2\,dX-\bar w_b^2
 &=\int_{0<x'<y'<1}|w_b(y')-w_b(x')|^2\,dx'\,dy'\\
 &\le\int_0^1|\partial_{p_b}w_b|^2
 \int_0^{p_b}\int_{p_b}^1(y'-x')\,dy'\,dx'\,dp_b\\
 &=\frac12\int_0^1p_b(1-p_b)|\partial_{p_b}w_b|^2\,dp_b\\
 &\le\frac{\nu_b}{(1-\epsilon_s-C\delta_S)l_0}\int_{-H_b r}^\infty m_s(U)|(w_b)_X|^2\,dX ,
\end{align*}
where $\mu_s\,dX=-l_0\,dp_b$ and $m_s(U)/m_s(l_0P_b)=1+O(\delta_S)$.
For small $\epsilon_s,\delta_2$, applying Gronwall's inequality to
\eqref{eq:transfer-shift-energy} and using \eqref{eq:transfer-sharp} and \eqref{eq:transfer-small},
we deduce that
\begin{align*}
 \sup_{r_1\le r\le1}\int_{\RR}w_b^2\,dX+\int_{r_1}^1\bar w_b^2\,dr
 &\lesssim\delta_S^2/d_*,\qquad
 \sup_{r_1\le r\le1}|X_b|\lesssim |X_1|+\|L_b-1\|_{L^\infty}+\delta_S/\sqrt{d_*}\to0 .
\end{align*}
By continuation, we obtain $X_b$ on $[r_1,1]$.

We set $z(t)=a_+t+s_b(t-\entry)+R_bX_b(r)$ and $z_T=z(T)$.
Using $\entry/(\scaleg T)\lesssim_{d_*}\delta_S^3$ and the exponential bounds for $P_b$, we obtain
\begin{align}
 |z'-\sigma|&\lesssim\scaleg,\qquad |z_T-\sigma T|=\epsilon_1\scaleg T,\notag\\
 \sup_{9/10\le r\le1}\int_{\Omega_+(t)}
 |W-\sigma\delta_S L_b\chi_{\{x<z(t)\}}|^2\,dx&\lesssim \sigma^2\delta_S^4 R_b/d_*\lesssim1 .
 \label{eq:transfer-slices}
\end{align}
By \eqref{eq:transfer-incoming} and $F_b'(l)\ge0.45$, we get for $X\le X_b+1/10$ and $r\ge9/10$
\begin{align*}
 H_b\eta&\gtrsim1,\qquad s'=(1-a_+/c(v^*,\theta^*))(\entry+(T-\entry)\eta)\gtrsim\scaleg T,\qquad
 \sigma\delta_S L_b=\sigma\delta_S +f_+(s')/c(v^*,\theta^*) .
\end{align*}
At $t=T$ we set
\begin{align}
 M_+(s')&=a_+s'/(1-a_+/c(v^*,\theta^*))+C_+(\sigma\delta_S +f_+(s')/c(v^*,\theta^*))(T-s'/(1-a_+/c(v^*,\theta^*))),\notag\\
 M^*(s)&=C^*(f_+(s)/c(v^*,\theta^*))(T-s),
 \label{eq:transfer-maps}
\end{align}
where $M_+(s')=M^*(s)=x$ by \eqref{eq:transfer-end} and \eqref{eq:transfer-incoming}.
Combining \eqref{eq:transfer-maps} with \eqref{eq:transfer-arcs} and \eqref{eq:transfer-history},
we have for $s\gtrsim\scaleg T$
\begin{align*}
 M_+'(s)&=-c(v^*,\theta^*)+\epsilon_1,\qquad (M^*)'(s)=-c(v^*,\theta^*)+\epsilon_1,\\
 M_+(s)-M^*(s)
 &=(T-s)\big[C_+(\sigma\delta_S +f_+(s)/c(v^*,\theta^*))-C^*(f_+(s)/c(v^*,\theta^*))\big]\\
 &\quad+\frac{a_+s}{(1-a_+/c(v^*,\theta^*))}\big[1-C_+(\sigma\delta_S +f_+(s)/c(v^*,\theta^*))/c(v^*,\theta^*)\big].
\end{align*}
Applying the mean value theorem, we get
\begin{align*}
 |s'-s|&\lesssim {\delta_S}^2\scaleg T+s(\acurv|f_+(s)|+{\delta_S}^2\scaleg)=\epsilon_1\,s,
 \qquad \frac{ds'}{ds}=\frac{(M^*)'(s)}{M_+'(s')}\to1.
\end{align*}
For $s_\xi=(1-\xi)s+\xi s'$, applying H\"older's inequality and \eqref{eq:transfer-history},
we obtain
\begin{align*}
 |f_+(s')-f_+(s)|&\lesssim\frac{|s'-s|}s\int_0^1|s_\xi f_+'(s_\xi)|\,d\xi,\\
 \|f_+(s')-f_+(s)\|_{L^2_x}
 &\lesssim {\delta_S}^2 |\theta^*-\theta_*|(\scaleg T)^{1/4}+\acurv |\theta^*-\theta_*|^2+{\delta_S}^2\scaleg |\theta^*-\theta_*| T^{1/4}
 \lesssim1 .
\end{align*}
Using \eqref{eq:transfer-input}, \eqref{eq:transfer-slices} and \eqref{eq:transfer-arcs}, we obtain
\begin{align*}
 \|\state(T)-\bar Q_{z_T}\|_{L^2(\Omega_+(T))}
 &\lesssim1+\delta_S^2\scaleg\sqrt T\lesssim1 .
\end{align*}

We now assume $\acurv\sim\delta_S$.
For fixed $L>0$, we take $t=T-L\delta_S^{-4}+\ell$, $0\le\ell\le L\delta_S^{-4}$.
By $T\sim\delta_S^{-6}$ and \eqref{eq:transfer-incoming}, we have $r\ge9/10$,
$z-a_+t\gtrsim T$ and, for $X\le X_b+1/10$,
\begin{align*}
 |\partial_xs'|&\sim1,\qquad s'\gtrsim\delta_S^{-4},\\
 \sigma\delta_S|L_b-1|&\lesssim \delta_S^2,\qquad \sigma\delta_S|\partial_x L_b|\lesssim \delta_S^6,\\
 \sigma^2\delta_S^2\int_{-H_b r<X\le X_b+1/10}|\partial_x L_b|^2\,dx
 &\lesssim \delta_S^2\int_{c\delta_S^{-4}}^\infty s^{-5/2}\,ds\lesssim \delta_S^8 .
\end{align*}
Combining \eqref{eq:transfer-slices} with \eqref{eq:transfer-input} and \eqref{eq:transfer-arcs},
we obtain the first estimate in \eqref{eq:windows} with error $O(K\delta_S^2)$.
We set $V_l=\sigma\delta_S L_b[1-\chi((\delta_S^2(x-z)+1)/2)]$.
By \eqref{eq:transfer-incoming} and $|C_+(V_l)-z'|\lesssim\delta_S^2$, we get
\begin{align}
 \|W-V_l\|_{L^2_x}&\lesssim1,\qquad \|W-V_l\|_{L^\infty}\lesssim\delta_S,\notag\\
 \|(V_l)_x\|_{L^\infty}&\lesssim\delta_S^3,\qquad \|(V_l)_x\|_{L^2_x}\lesssim\delta_S^2,\notag\\
 \|(V_l)_t+C_+(V_l)(V_l)_x\|_{L^2_x}&\lesssim\delta_S^4 .
 \label{eq:transport-error}
\end{align}
Testing the equation for $W-V_l$ from \eqref{eq:scalar} with $W-V_l$
and using \eqref{eq:transport-error}, $|C_+'|\lesssim\delta_S$ and Young's inequality, we obtain
\begin{align*}
 \frac d{dt}\int_{a_+t}^\infty|W-V_l|^2\,dx+c\int_{a_+t}^\infty W_x^2\,dx
 &\lesssim\delta_S^4+\delta_S\int_{a_+t}^\infty|f_W W_x|\,dx ,
\end{align*}
where $W=V_l$ at $x=a_+t$.
Applying the Cauchy--Schwarz inequality and \eqref{eq:transfer-input} with $\omega\lesssim\delta_S$, we get
\begin{align*}
 C\delta_S\int_0^{L\delta_S^{-4}}\!\int_{a_+t}^\infty |f_W W_x|\,dx\,d\ell
 &\le C\delta_S\left(\int_0^{L\delta_S^{-4}}\!\int_{a_+t}^\infty f_W^2|W_x|\,dx\,d\ell\right)^{1/2}
          (C\delta_S L\delta_S^{-4})^{1/2}\lesssim_L1 .
\end{align*}
Integrating in time and using \eqref{eq:transfer-input}, we deduce that
\begin{align}
 \int_0^{L\delta_S^{-4}}\!\int_{a_+t}^\infty (W_x^2+u_x^2+\theta_x^2+\chem_x^2)\,dx\,d\ell\lesssim_L1 .
 \label{eq:transfer-grad}
\end{align}

We use the coordinates $\lambda_e=(\chem,\theta)$ and their value $\lambda_+$ at $\rightstate$.
Applying the Sobolev inequality to $\lambda_e-\lambda_e(Q_N)$
and using \eqref{eq:transfer-input} and $|W|\lesssim\delta_S$, we obtain
\begin{align}
 {\delta_S}^2\int_0^{L\delta_S^{-4}}\!\int_{a_+t}^\infty (|b-\bg|+\HH)^2|\lambda_e-\lambda_+|^2\,dx\,d\ell
 &\lesssim \|\,|b-\bg|+\HH\|_{L^2}^2 {\delta_S}^2({\delta_S}^2 L{\delta_S}^{-4}+\sqrt{L{\delta_S}^{-4}})\lesssim_L1 .
 \label{eq:transfer-static}
\end{align}
For $\mathcal V_e(\lambda_e,\varphi)=\exp((q\varphi-\chem)/(R\theta))$, we choose
$\Phi_n$ and $v_n$ by
\begin{align*}
 v_n&=\mathcal V_e(\lambda_e,\Phi_n),\qquad v_n(e^{q\Phi_n/\tau}+\bg)=1 .
\end{align*}
By the implicit function theorem, we obtain smooth dependence on $\lambda_e$
since $\partial_\varphi[\mathcal V_e(\lambda_e,\varphi)(e^{q\varphi/\tau}+\bg)]>0$.
We choose the stationary layer of Lemma~\ref{thm:layer} at $\rightstate$ and set
\begin{align*}
 P_s&=\phi_s-\tfrac{\tau}{q}\log(1/v_+-\bg),\qquad d_e=\phi-\Phi_n-P_s,\qquad l_e=E-F_s .
\end{align*}
Subtracting the stationary equations from \eqref{eq:poisson-pair}, we obtain
\begin{align*}
 (d_e)_x&=v l_e+a_1d_e+H_1,\qquad (\varepsilon/q)(l_e)_x=a_2 d_e+H_2,
\end{align*}
where $|a_1|\lesssim|F_s|=\epsilon_1$, $a_2\gtrsim1$ and
\begin{align*}
 H_1&=(\mathcal V_e(\lambda_e,\Phi_n+P_s)-V_s)F_s-\partial_x\Phi_n,\\
 H_2&=\mathcal V_e(\lambda_e,\Phi_n+P_s)(e^{q(\Phi_n+P_s)/\tau}+b)
 -V_s(e^{q\phi_s/\tau}+b).
\end{align*}
By the mean value theorem and Young's inequality, we have
\begin{align*}
 |H_1|+|H_2|&\lesssim|(\lambda_e)_x|+(|b-\bg|+\HH)|\lambda_e-\lambda_+|,\\
 (d_e l_e)_x&\ge c(d_e^2+l_e^2)-C(H_1^2+H_2^2).
\end{align*}
Integrating against $\exp[-c_2(2\delta_S^{-2}-y_+)_+]$ for small $c_2>0$
and using \eqref{eq:transfer-grad} and \eqref{eq:transfer-static}, we get
\begin{align*}
 \delta_S^2\int_0^{L\delta_S^{-4}}\!\int_{a_+t+2\delta_S^{-2}}^\infty d_e^2\,dx\,d\ell
 &\lesssim_L1+\delta_S^{-2}e^{-2c_2\delta_S^{-2}}\lesssim_L1 .
\end{align*}
We set $A_e=S-S(v_+,\theta_+)-qP_s/\theta_+$.
Using $S-S(v_n,\theta)=q d_e/\theta+qP_s/\theta$, we obtain
\begin{align*}
 &\delta_S^2\int_0^{L\delta_S^{-4}}\!\int_{a_+t+2\delta_S^{-2}}^\infty
 |A_e-S(v_n,\theta)+S(v_+,\theta_+)|^2\,dx\,d\ell\\
 &\quad+\int_0^{L\delta_S^{-4}}\!\int_{a_+t}^\infty |\partial_x S(v_n,\theta)|^2\,dx\,d\ell\lesssim_L1 .
\end{align*}
Extending $A_e$ by zero and applying Young's convolution inequality and the translation estimate
with $\widehat A_e=A_{\delta_S^{-1}}A_e$, we have
\begin{align*}
 \int_0^{L\delta_S^{-4}}\!\int_{a_+t+3\delta_S^{-2}}^\infty
 \big(|\partial_x\widehat A_e|^2+\delta_S^2|\widehat A_e-A_e|^2\big)\,dx\,d\ell\lesssim_L1 .
\end{align*}
We choose a smooth increasing cut-off $\chi_K$ from zero to one on $[-K-2,K+2]$
with $\chi_K'>0$ on $[-K,K]$.
Applying $A_{\delta_S^{-1}}$ to \eqref{eq:transfer-entropy}, multiplying by
$\chi_K(\delta_S^2(x-z))\widehat A_e$ and integrating by parts, we get
\begin{align*}
 &\delta_S^2\int_0^{L\delta_S^{-4}}\!\int_{|x-z|\le K\delta_S^{-2}}
 |\widehat A_e|^2\,dx\,d\ell\\
 &\quad\lesssim_K\sup_t\|\widehat A_e\|_{L^2_x}^2+
 \|\widehat A_e\|_{L^\infty}\|(u_x,\theta_x)\|_{L^2}^2\\
 &\qquad+\|\theta_x\|_{L^2}
 \left(\|\partial_x\widehat A_e\|_{L^2(y_+\ge3\delta_S^{-2})}
 +\sqrt L\sup_t\|\widehat A_e\|_{L^2_x}\right)\lesssim_{L,K}1 ,
\end{align*}
where we used $z'\gtrsim1$, \eqref{eq:transfer-grad}, and $S(Q_N)=S(v_+,\theta_+)$.
By Fubini's theorem and \eqref{eq:transfer-arcs}, we have
\begin{align*}
 \delta_S^2\int_0^{L\delta_S^{-4}}\!\int_{|x-z|\le K\delta_S^{-2}}
 \big(P_s^2+|S(v_+,\theta_+)-S^*|^2\big)\,dx\,d\ell
 &\lesssim K\|P_s\|_{L^2_x}^2+LK\delta_S^4 .
\end{align*}
Combining these estimates with \eqref{eq:transfer-grad}, we obtain \eqref{eq:windows} in case (i).

\noindent (ii) We now assume $\delta_S/\acurv\ge\kappa_0$ and use $K_1$ for
the radius in \eqref{eq:windows}.
By Lemma~\ref{lem:geometry} and $\delta_S/\acurv\ge\kappa_0$, we obtain
\begin{align*}
 \acurv\sim\delta_S,\qquad \scaleg\sim\delta_S^2,\qquad
 |\theta^*-\theta_*|+b_0\lesssim\delta_S .
\end{align*}
We fix $\kappa_0,\mathcal M_1$ and take the limit for fixed $M,d_*$.
We choose $Q^p$ as in Lemmas~\ref{thm:profile} and~\ref{lem:taper}
with $\Omega=\scaleg$, a strictly decreasing cut-off on the left and
\begin{align*}
 \ell_p&=L_0\log(1/{\delta_S})/\scaleg,\qquad
 t_0=1+C_0\log(1/{\delta_S})/\scaleg .
\end{align*}
Choosing $L_0$ and then $C_0$ sufficiently large, we obtain
$\entry<t_0<T$ and errors of order $O(\delta_S^{20})$ in the profile equations
on $[-2\ell_p,-\ell_p]$.
For $Q^p(x-z)$, we set
\begin{align*}
 K&=(V^p)',\quad J=-\sigma K,\quad L_p=(\Theta^p)',\quad
 L_s=S(Q^p)',\qquad \rho_z=\scaleg/(1+\scaleg|x-z|)^2 .
\end{align*}
Integrating the estimates in Lemma~\ref{lem:taper}, we have
\begin{align*}
 0\le K&\lesssim\delta_S\rho_z,\qquad
 \int_{\RR}K\,dx=\delta_S,\qquad\int_{\RR}K^2\,dx\lesssim\delta_S^2\scaleg,\\
 \int_{-\infty}^0|Q^p-\mathcal A^*(0)|^2\,dx+
 \int_0^\infty|Q^p-\mathcal A_+(0)|^2\,dx&\lesssim\delta_S^2/\scaleg\lesssim1 .
\end{align*}
By \eqref{eq:phase-rule}, we choose
\begin{align*}
 z(t_0)=\sigma t_0,\qquad z'=\sigma+f,\qquad
 f=\max\left\{-\tfrac{\sigma}{2},\min\left\{\tfrac{\sigma}{2},\frac{k_p}{\delta_S}\int_{\Omega_+(t)}
 K(u-U^p(x-z))\,dx\right\}\right\}.
\end{align*}
For $C_0$ sufficiently large and $|h|$ small, we get
\begin{align*}
 z-4\ell_p&\ge(a_++c_1)t,\qquad c_1>0,\\
 \left|\int_{\RR}K(y)[u(t,z+h+y)-u(t,z+y)]\,dy\right|
 &\le |h|\|u_x\|_{L^2_x}\|K\|_{L^2_x}.
\end{align*}
By the contraction mapping theorem and $\sigma/2\le z'\le3\sigma/2$,
we obtain a unique $C^1$ solution on $[t_0,T]$.
Extending $f_+$ by zero for negative arguments, we set
\begin{align*}
 p_i(s)=\chi({\delta_S}^4s-1) f_+(s),\qquad Q=Q^p(x-z)\quad(x-z\ge-3\ell_p).
\end{align*}
For $x-z<-3\ell_p$, we choose the neutral state on $\mathcal A^*$ at pressure
$P^*+p_i(t-x/c(v^*,\theta^*))$.
Applying the Cauchy--Schwarz inequality under $\delta_S\int_{t_0}^n f^2\,dt\le M$, we have
\begin{align}
 |z-\sigma t|&\le\sqrt{Mt/{\delta_S}},\qquad
 t-x/c(v^*,\theta^*)\le C d_*{\delta_S}^{-4}+C_M {\delta_S}^{-7/2}+4\ell_p/c(v^*,\theta^*)
 \quad(x-z\ge-4\ell_p).
 \label{eq:transfer-displacement}
\end{align}
For small $d_*$ and then small $\delta_S$, \eqref{eq:transfer-displacement} gives
\begin{align*}
 t-x/c(v^*,\theta^*)&<\delta_S^{-4}\quad(x-z\ge-4\ell_p),\qquad
 Q=\mathcal A^*(0)\quad(-4\ell_p\le x-z\le-2\ell_p).
\end{align*}
For $Q=(V,U,\Theta,\Phi,F_Q)$ and $(d,w,l,\psi,r)=\state-Q$, we set
\begin{align*}
 d_n&=-V^2(e^{q\phi/\tau}-e^{q\Phi/\tau}),\qquad
 \mathbf{X}=(d+w/c(Q),d_n+w/c(Q),l-p_Qw/(C_v c(Q)),r).
\end{align*}
On $[t_0,n]\subset[t_0,T]$, we take $t=t_0+\ell$ and assume
\begin{align}
 &\sup_t\int_{a_+t}^\infty |\state-Q|^2\,dx+\delta_S\int_0^{n-t_0}f^2\,d\ell\notag\\
 &\quad+\int_0^{n-t_0}\!\int_{a_+t}^\infty
 [w_x^2+l_x^2+K(\delta_S |\state-Q|^2+|\mathbf{X}|^2)]\,dx\,d\ell\le M .
 \label{eq:transfer-stop}
\end{align}
By \eqref{eq:transfer-stop} and \eqref{eq:absolute}, we get
\begin{align*}
 \frac{k_p}{\delta_S}\left|\int_{a_+t}^\infty Kw\,dx\right|&\lesssim_M\sqrt{\scaleg},\qquad
 f=\frac{k_p}{\delta_S}\int_{a_+t}^\infty Kw\,dx,\qquad
 \|\state-Q\|_{L^\infty}\to0 .
\end{align*}
Using \eqref{eq:transfer-history} and $|p_i'(s)|\lesssim\delta_S s^{-5/4}$ for
$s\ge\delta_S^{-4}$, we obtain
\begin{align*}
 \|f_+-p_i\|_{L^2(1,\infty)}\lesssim1,\quad \|p_i\|_{L^4}&\lesssim {\delta_S},\quad
 \|p_i\|_{L^\infty}\lesssim {\delta_S}^2,\quad \|p_i'\|_{L^2}\lesssim {\delta_S}^4,\quad
 \|p_i'\|_{L^\infty}\lesssim {\delta_S}^6 .
\end{align*}
By $T=d_*\delta_S^{-4}/\scaleg$ and $|P_{vv}|\lesssim\delta_S$, we get on $x-z<-3\ell_p$
\begin{align*}
 \|p_i'(t-x/c(v^*,\theta^*))\|_{L^2}&\lesssim\delta_S,\qquad
 \int_0^{n-t_0}\|p_i'(t-x/c(v^*,\theta^*))\|_{L^\infty_x}\,d\ell\lesssim d_*,\\
 |\nabla Q|&\lesssim |p_i'(t-x/c(v^*,\theta^*))|,\qquad S(Q)=S^*,\qquad |c(Q)-c(v^*,\theta^*)|\lesssim\delta_S^3 .
\end{align*}
Substituting $L=L_p$, $s=\sigma$ and $P_x=(p_Q)_x+q\Phi_x/V$ into
\eqref{eq:work-reference}, we obtain on this region
\begin{align*}
 R_v&=(c(Q)-c(v^*,\theta^*))V_x,\quad R_u=-c(Q)(c(Q)-c(v^*,\theta^*))V_x,\quad
 R_s=R_E=0,\quad R_\phi=\Phi_x .
\end{align*}
Combining these identities with the cut-off estimates on $[-2\ell_p,-\ell_p]$, we get
\begin{align*}
 \|(R_v,R_u)\|_{L^1_tL^2_x}\le C\delta_S,\qquad
 \|(R_v,R_u)\|_{L^2}\le C\delta_S^4 .
\end{align*}

We choose a smooth step $\bar W$ decreasing from $\sigma\delta_S $ to zero over an interval of length
$2\sqrt{t_0}$ centered at $(\sigma-a_+)(t-\entry)$ in $y=y_+$.
Subtracting $\bar W_t+(\sigma-a_+)\bar W_y=0$ from \eqref{eq:scalar}
and testing with $W-\bar W$, we obtain by $|C_+(W)-\sigma|\lesssim\delta_S^2$
\begin{align*}
 \frac12\frac d{dt}\int_0^\infty|W-\bar W|^2\,dy+c\int_0^\infty W_y^2\,dy
 &\le C\delta_S^4+C\int_0^\infty|\bar W_y|^2\,dy+C\delta_S|W_y(t,0)|\\
 &\quad+C|W-\bar W|^2(t,0)+C\delta_S\int_0^\infty |f_W W_y|\,dy .
\end{align*}
\eqref{eq:transfer-history} and \eqref{eq:transfer-input} yield
\begin{align*}
 \int_0^\infty|W-\bar W|^2(\entry,y)\,dy&=O({\delta_S}^2(1+\sqrt{t_0})),\\
 \int_\entry^{t_0}\left(\int_0^\infty|\bar W_y|^2\,dy+|W-\bar W|^2(t,0)\right)dt
 &=O({\delta_S}^2\sqrt{t_0}),\\
 \delta_S\int_\entry^{t_0}\!\int_0^\infty |f_W W_y|\,dy\,dt&\lesssim \delta_S(\delta_S t_0)^{1/2} .
\end{align*}
Using $\delta_S^2(\sqrt{t_0}+\entry)\to0$ and \eqref{eq:transfer-arcs}, we get
\begin{align*}
 \int_{\Omega_+(t_0)}|(\state-Q)(t_0,x)|^2\,dx
 &\lesssim 1+\delta_S^2(\sqrt{t_0}+\entry)+\delta_S^8 t_0\lesssim1 .
\end{align*}
On $0<y_+<16$, applying \eqref{eq:transfer-input} and Taylor's formula with $dP/du=c$, we have
\begin{align*}
 \|W_y\|_{L^2}+\|W-W(t,0)\|_{L^2}&\lesssim\delta_S,\\
 \|f_+((1-a_+/c(v^*,\theta^*)) t)-p_i(t-x/c(v^*,\theta^*))\|_{L^2}&\lesssim1,\qquad U=u^*+p_i/c(v^*,\theta^*)+O(p_i^2).
\end{align*}
By \eqref{eq:transfer-arcs} and \eqref{eq:transfer-input}, we deduce that
\begin{align}
 \int_{\Omega_+(t_0)}|(\state-Q)(t_0,x)|^2\,dx
 +\int_0^{n-t_0}\!\int_{a_+t}^{a_+t+16}(|\state-Q|^2+u_x^2+\theta_x^2+E_t^2)\,dx\,d\ell&\le C ,
 \label{eq:transfer-strip}
\end{align}
where $C$ is independent of $M,d_*$.

Combining \eqref{eq:transfer-stop} with \eqref{eq:transfer-input}, we obtain
\begin{align*}
 \|K |\state-Q|\|_{L^2}&\lesssim_M\sqrt{\scaleg},\qquad
 \|K\|_{L^2}\lesssim\delta_S\sqrt{\scaleg T}\lesssim1/\delta_S,\\
 \|W_x-J\|_{L^2}+\delta_S\|W_x\|_{L^2}&\lesssim_M1 .
\end{align*}
\eqref{eq:scalar} yields
\begin{align*}
 \|(\partial_t+\sigma\partial_x)W\|_{L^2}&\lesssim
 {\delta_S}^2\|W_x\|_{L^2}+\|\partial_y(\nu_w W_y)\|_{L^2}+\|f_W|W_y|\|_{L^2}\lesssim_M1 .
\end{align*}
Using Lemma~\ref{lem:taper} and $z'=\sigma+f$, we have
\begin{align*}
 |(\partial_t+\sigma\partial_x)(V,U,\Theta,\Phi)|&\lesssim |f|K+|p_i'(t-x/c(v^*,\theta^*))|,\\
 \int_0^{n-t_0}\!\int_{a_+t}^\infty f^2 K^2\,dx\,d\ell&\lesssim \delta_S^2\scaleg\int_0^{n-t_0} f^2\,d\ell\lesssim_M \delta_S\scaleg .
\end{align*}
For $g=\theta,\chem$, applying Taylor's formula along $\mathcal A_+$, we get
\begin{align*}
 \partial_x g(Q_N)&=(g\circ\mathcal A_+)'(0)W_x+O(\delta_S|W_x|),\\
 \partial_x g(Q)&=(g\circ\mathcal A_+)'(0)J+O(\delta_S K+|p_i'(t-x/c(v^*,\theta^*))|).
\end{align*}
Taking differences and using \eqref{eq:transfer-input}, we obtain
\begin{align}
 \|\nabla(\chem-\chem(Q),w,l),E_t\|_{L^2}\lesssim_M1,
 \qquad \|K |\state-Q|\|_{L^2}\lesssim_M {\delta_S} .
 \label{eq:transfer-deriv}
\end{align}

We use the variables in \eqref{eq:exterior-neutral} and \eqref{eq:exterior-errors}.
Applying the chain rule and the Sobolev inequality with \eqref{eq:transfer-deriv}, we get
\begin{align*}
 |\pi|+|H_n|&\lesssim |\state-Q|,\qquad
 \|\nabla(\pi,H_n)\|_{L^2}^2+\int_0^{n-t_0}\|(\pi,H_n,w)\|_{L^\infty_x}^4\,d\ell\lesssim_M1 .
\end{align*}
On the shock, Taylor's formula gives
\begin{align*}
 \psi&=-\frac{\tau d_n}{qV(1-\bg V)}+O(|\state-Q|^2+K|\state-Q|),\\
 |v_n-V-d|+|H_n|+|\pi+c^2(Q)d|&\lesssim|\mathbf{X}|+|\state-Q|^2+K|\state-Q|,\\
 |H_n|+|\pi-c(Q)w|&\lesssim |\mathbf{X}|+|\state-Q|^2+K |\state-Q|,
 \qquad |\state-Q|\lesssim |\mathbf{X}|+|w| .
\end{align*}
Applying the Cauchy--Schwarz inequality and using $\int_{\RR}K\,dx=\delta_S$, we have
\begin{align*}
 \int_0^{n-t_0}\!\int_{a_+t}^\infty K|w|^3\,dx\,d\ell
 &\le\|\sqrt{\delta_S K}\,w\|_{L^2}
 \left(\int_0^{n-t_0}\|w\|_{L^\infty_x}^4\,d\ell\right)^{1/2}\lesssim_M1 .
\end{align*}
By \eqref{eq:transfer-stop}, $|c(Q)-\sigma|\lesssim\scaleg$ on the shock
and Lemma~\ref{lem:taper}, we obtain
\begin{align*}
 \int_0^{n-t_0}\!\int_{a_+t}^\infty K(|\state-Q|^3+H_n^2+|\pi-c(Q)w|^2)\,dx\,d\ell&\lesssim_M1,\\
 |(c^{-2}(Q))_x|&\lesssim\delta_S K+|p_i'(t-x/c(v^*,\theta^*))|,\\
 \int_0^{n-t_0}|f|\left|\int_{a_+t}^\infty Kw\,dx\right|\,d\ell
 &=\frac{\delta_S}{k_p}\int_0^{n-t_0} f^2\,d\ell .
\end{align*}
By Lemma~\ref{thm:layer} and the definition of $\chem$, we get
\begin{align*}
 v&=V_s\exp(qr_\phi/(R\theta)),\qquad
 |r_v|+|r_S|\lesssim|r_\phi|,\qquad |(r_v,r_S,r_\phi,r_E)|\lesssim |\state-Q|+(|b-\bg|+\HH) .
\end{align*}
Subtracting the stationary and reference equations from \eqref{eq:poisson-pair}, we have
\begin{align*}
 (r_\phi)_x&=v r_E+F_s r_v+F_Q d+e_1,\qquad
 (r_E)_x=b_1r_\phi+e_2,\quad b_1\sim1,\\
 |e_1|+|e_2|&\lesssim |(\pi,H_n)_x|+K(|\state-Q|+(|b-\bg|+\HH))+|p_i'(t-x/c(v^*,\theta^*))|+|R_E|+|R_\phi| .
\end{align*}
Indeed, we obtain $b_1$ from the divided difference in $r_\phi$ of
\begin{align*}
 (q/\varepsilon)V_s e^{q r_\phi/(R\theta)}
 \left[\frac{e^{q(\phi_s+\Phi+r_\phi)/\tau}}{1/V-\bg}+b\right] .
\end{align*}
At $r_\phi=0$, subtracting the two charge terms, we obtain
\begin{align*}
 &(V_se^{q\phi_s/\tau}-V(1/V-\bg))
 \left(\frac{e^{q\Phi/\tau}}{1/V-\bg}-1\right)=O(K(|\state-Q|+(|b-\bg|+\HH))).
\end{align*}
Using $\sup_x\int_{t_0}^n K\,dt\lesssim\delta_S$, \eqref{eq:transfer-deriv}
and Young's inequality, we deduce that
\begin{align*}
 \|K(|b-\bg|+\HH)\|_{L^2}&\lesssim\delta_S\sqrt{\scaleg}\|\,|b-\bg|+\HH\|_{L^2_x},\qquad
 \|(e_1,e_2)\|_{L^2}\lesssim_M1,\\
 (r_\phi r_E)_x&\ge c_2(r_\phi^2+r_E^2)-C(e_1^2+e_2^2+F_Q^2d^2).
\end{align*}
Integrating against $\chi(y_+)$ and using \eqref{eq:transfer-strip} and
\begin{align*}
 \int_0^{n-t_0}\!\int_{a_+t}^{a_+t+16} (|b-\bg|+\HH)^2\,dx\,d\ell
 &\lesssim\|\,|b-\bg|+\HH\|_{L^2_x}^2 ,
\end{align*}
we obtain
\begin{align}
 \|(r_v,r_S,r_\phi,r_E,(r_\phi)_x,(r_E)_x)\|_{L^2}&\lesssim_M1,\notag\\
 |r|+|r_x|&\lesssim |b-\bg|+\HH+|r_E|+|(r_E)_x|\notag\\
 &\quad+\HH(K+|p_i'(t-x/c(v^*,\theta^*))|+|(\pi,H_n)_x|) .
 \label{eq:transfer-field}
\end{align}
Applying the chain rule, we get
\begin{align*}
 |\nabla(P(Q),S(Q))|&\lesssim K+|p_i'(t-x/c(v^*,\theta^*))|,\qquad
 |U_x-J|+|\Theta_x-L_p|\lesssim |p_i'(t-x/c(v^*,\theta^*))| .
\end{align*}
Taking $a=a_+$, $G=\acurv\delta_S$, $A=r=0$ and $B=C|p_i'(t-x/c(v^*,\theta^*))|$ in
Lemma~\ref{lem:work}, we obtain \eqref{eq:work-perturbation} and \eqref{eq:work-charge}.
By the speed bounds and the cut-off estimates, we have
\begin{align*}
 z-4\ell_p&\ge(a_++c_1)t,\qquad \sigma/2\le z'\le3\sigma/2,\qquad
 \scaleg t_0\to\infty,\qquad \|R_s\|_{L^1_tL^2_x}\to0 .
\end{align*}
For $|x_0-z|\le c_3/\scaleg$ with $c_3>0$ sufficiently small, integrating by parts
with $\scaleg/(1+\scaleg|x-x_0|)$ on either side of $x_0$ and applying
Young's inequality, we get
\begin{align*}
 \scaleg\int_{a_+t}^\infty\rho_z w^2\,dx
 &\lesssim\scaleg w(x_0)^2+\int_{a_+t}^\infty w_x^2\,dx .
\end{align*}
Averaging in $x_0$ and using $K\gtrsim\delta_S\scaleg$ there, we obtain
\begin{align*}
 \scaleg\int_0^{n-t_0}\!\int_{a_+t}^\infty\rho_z w^2\,dx\,d\ell
 &\lesssim\int_0^{n-t_0}\!\int_{a_+t}^\infty
 \left(\frac{\scaleg}{\delta_S}Kw^2+w_x^2\right)\,dx\,d\ell\lesssim_M1 .
\end{align*}

We set $J_u=\mu u_x/v-m_QJ$ and $J_\theta=\kappa(\theta)\theta_x/v-\kappa(\Theta)L_p/V$.
Using \eqref{eq:transfer-deriv}, we have
\begin{align*}
 \|(J_u,J_\theta)\|_{L^2}&\lesssim_M1,\qquad
 \left\|\frac{\theta^*}{C_v}\left(\frac{\kappa(\theta)\theta_x}{v\theta}
 -\frac{\kappa(\Theta)L_p}{V\Theta}\right)-\frac{\kappa^*l_x}{v^*C_v}\right\|_{L^2}\to0 .
\end{align*}
By \eqref{eq:neutral} and the definition of $\chem$, we obtain
\begin{align*}
 p_x+q\phi_x/v&=(\chem_x+R(1+\log v)\theta_x)/v,\\
 d(\theta^*S/C_v)&=d\theta+\frac{p^*}{C_v}\,dv,\qquad
 dP=-c^2(v^*,\theta^*)\,dv+\frac{p^*}{C_v}\,dS
\end{align*}
where we evaluate the differentials at $\secondmiddle$.
Subtracting the momentum equations and applying \eqref{eq:transfer-deriv}, we get
\begin{align*}
 &\left\|w_t-\frac{C_v c^2(v^*,\theta^*)}{p^*}
 \left[\left(1-\frac{p^*R}{C_v v^*c^2(v^*,\theta^*)}\right)\frac{\theta^*}{C_v}(H_n)_x-l_x\right]
 -\partial_xJ_u-fJ+R_u\right\|_{L^2}\to0,\\
 &\|(K+|p_i'(t-x/c(v^*,\theta^*))|)|\state-Q|\|_{L^2}+\|fJ\|_{L^2}+\|R_u\|_{L^2}\to0 .
\end{align*}
Solving for $l_x$, we obtain \eqref{eq:observe-flux} with
\begin{align*}
 F_2&=\frac{\kappa^*p^*J_u}{v^* C_v^2 c^2(v^*,\theta^*)},\qquad\|F_3\|_{L^2}\to0 .
\end{align*}
Combining Lemma~\ref{lem:observe} with \eqref{eq:transfer-strip}, we obtain
\begin{align}
 \int_0^{n-t_0}\!\int_{a_+t}^\infty \rho_z |S-S(Q)|^2\,dx\,d\ell&\le C+\epsilon_1 .
 \label{eq:transfer-observation}
\end{align}

For $I\subset[t_0,n]$ with $|I|\le L\delta_S^{-4}$, we take $t=\inf I+\ell$.
Since $\delta_S^2\ell_p,\delta_S^2\inf(z-a_+t)\to\infty$, we have $Q=Q^p(x-z)$
on $|x-z|\le K_1\delta_S^{-2}$ for each fixed $K_1$.
Using \eqref{eq:transfer-arcs} and the bounds on $Q^p$, we obtain
\begin{align*}
 &\int_{|x-z|\le K_1\delta_S^{-2}}
 |Z-\secondmiddle-\delta_S(1,-c(v^*,\theta^*),-p^*/C_v)\chi_{\{x>z\}}|^2\,dx\\
 \le&\;2\int_{\Omega_+(t)}|\state-Q|^2\,dx
 +C\delta_S^2/\scaleg+CK_1\delta_S^2 .
\end{align*}
For each fixed $K_1$, we have $CK_1\delta_S^2\to0$. By \eqref{eq:transfer-stop},
\eqref{eq:transfer-strip} and $\scaleg\sim\delta_S^2$, the first estimate in
\eqref{eq:windows} holds with $C(1+M)$ in place of $M$. At $t_0$ the upper
limit of the integral is bounded by $M_i=C$, independently of $K_1,L,M,d_*$.
Integrating $K^2$ and $L_s$, we get
\begin{align*}
 \int_0^{|I|}\!\int_{a_+t}^\infty K^2\,dx\,d\ell
 &\lesssim L\delta_S^{-4}\delta_S^2\scaleg\lesssim L,\\
 \rho_z&\gtrsim_{K_1}\delta_S^2,\qquad |S(Q)-S^*|\lesssim\delta_S\scaleg,\\
 \delta_S^2\int_0^{|I|}\!\int_{|x-z|\le K_1\delta_S^{-2}}|S(Q)-S^*|^2\,dx\,d\ell
 &\lesssim_{L,K_1}\delta_S^2 .
\end{align*}
Combining \eqref{eq:transfer-deriv} with \eqref{eq:transfer-observation},
we obtain the other two bounds in \eqref{eq:windows}.

By \eqref{eq:regional-energy}, Taylor's formula and $|F_Q|\lesssim K$, we have
\begin{align*}
 C_v l+p_Qd-\Theta(S-S(Q))
 &=C_v\Theta(\theta/\Theta-1-\ln(\theta/\Theta))
 +R\Theta(v/V-1-\ln(v/V)),\\
 c_*|\state-Q|^2&\le\mathcal E_Q\le C |\state-Q|^2 .
\end{align*}
We set
\begin{align*}
 \Pi_b^e&=\tau(e^{q\phi/\tau}-e^{q\Phi/\tau})+qb\psi-\varepsilon(E^2-F_Q^2)/2,\\
 \mathcal D_q&=\frac{\mu\Theta}{v\theta}w_x^2+\frac{\kappa(\theta)\Theta}{v\theta^2}l_x^2,\\
 \widehat F&=w(p-p_Q+\Pi_b^e-J_u)-(1-\Theta/\theta)J_\theta-\varepsilon\psi r_t+z'\psi R_E .
\end{align*}
We define $\mathcal P_0,\mathcal P_1$ by
\begin{align}
 &K(\mathcal P_0+f\mathcal P_1)\notag\\
 &\quad=\big[p_Q(1-\Theta/\theta)-p+p_Q\big]J
 +f\big[-K(\Pi_b^e-q(b-\bg)\psi)+wJ+C_v(1-\Theta/\theta)L_p\big]\notag\\
 &\qquad-(\sigma+f)\bigg[-K\frac{p_Q d}V
 +\big\{C_v(1-\Theta/\theta-\ln(\theta/\Theta))+R(v/V-1-\ln(v/V))\big\}L_p\notag\\
 &\qquad\qquad+K\left(-\tau(e^{q\phi/\tau}-e^{q\Phi/\tau})+qe^{q\Phi/\tau}\psi+\frac{\varepsilon r^2}2\right)
 +\varepsilon drF_{Q,x}\notag\\
 &\qquad\qquad+\tau\left(\tfrac{qV}{\tau}(\phi-\Phi)
 -v\frac{e^{q\phi/\tau}-e^{q\Phi/\tau}}{e^{q\Phi/\tau}}\right)(e^{q\Phi/\tau})_x\bigg] .
 \label{eq:transfer-production}
\end{align}
In \eqref{eq:transfer-production}, we take
$(L_p,(e^{q\Phi/\tau})_x,F_{Q,x})=(-p_QK/C_v,-K/V^2,0)$ on the cut-off interval
and $K\mathcal P_0=K\mathcal P_1=0$ off the shock.
For fixed small $\epsilon_2>0$, we prove
\begin{align}
 (\mathcal E_Q)_t+\widehat F_x
 &\le -(1-\epsilon_2)\mathcal D_q+K(\mathcal P_0+f\mathcal P_1)
 +qb_xw\psi+R_0,\notag\\
 \int_0^{n-t_0}\!\int_{a_+t}^\infty |R_0|\,dx\,d\ell&\le C_M d_*+\epsilon_1.
 \label{eq:transfer-balance}
\end{align}

Differentiating the charge equation in \eqref{eq:work-reference}
and using $\psi_x=vr+dF_Q-R_\phi$, we get
\begin{align*}
 \varepsilon(\psi F_{Q,t})_x
 &=\varepsilon\psi_xF_{Q,t}+q\psi[(e^{q\Phi/\tau}+\bg)V_t+V(e^{q\Phi/\tau})_t]+\psi(R_E)_t .
\end{align*}
By \eqref{eq:poisson-pair} and $\psi=\phi-\Phi$, we obtain
\begin{align*}
 &\partial_t\left\{\frac{\varepsilon v r^2}2+\varepsilon dF_Qr+
 \tau v\left[\tfrac{q}{\tau}(\phi-\Phi)e^{q\phi/\tau}-e^{q\phi/\tau}+e^{q\Phi/\tau}\right]\right\}\\
 &\quad=-\Pi_b^e d_t+\varepsilon(\psi r_t)_x+\varepsilon drF_{Q,t}
 +\psi(R_E)_t+\varepsilon R_\phi r_t\\
 &\qquad+\left[-\tau(e^{q\phi/\tau}-e^{q\Phi/\tau})+q(e^{q\Phi/\tau}+\bg-b)\psi
 +\frac{\varepsilon r^2}2\right]V_t\\
 &\qquad+\tau\left[\tfrac{qV}{\tau}(\phi-\Phi)
 -v\frac{e^{q\phi/\tau}-e^{q\Phi/\tau}}{e^{q\Phi/\tau}}\right](e^{q\Phi/\tau})_t .
\end{align*}
Subtracting \eqref{eq:work-reference} from \eqref{eq:momentum-stress} and using
$(R_E)_t=-z'(R_E)_x$, we obtain
\begin{align*}
 w_t&=(J_u-p+p_Q-\Pi_b^e)_x+fJ-R_u+qb_x\psi-q(b-\bg)\Phi_x\\
 &\quad-q(e^{q\Phi/\tau}+\bg-1/V)R_\phi+F_Q R_E ,\\
 \psi(R_E)_t&=-\partial_x(z'\psi R_E)+z'\psi_xR_E .
\end{align*}
By \eqref{eq:transfer-entropy}, we have
\begin{align*}
 &\partial_t[C_v l+p_Qd-\Theta(S-S(Q))]\\
 &\quad=((1-\Theta/\theta) \kappa(\theta)\theta_x/v)_x-(1-\Theta/\theta)_x \kappa(\theta)\theta_x/v
 +(1-\Theta/\theta) \mu u_x^2/v\\
 &\qquad-(p-p_Q) u_x+(p_Q)_t d-(S-S(Q))\Theta_t .
\end{align*}
On the exact profile we use
\begin{align*}
 d_t&=w_x+fK,\quad (\kappa(\Theta)L_p/V)_x=-\sigma C_vL_p+p_QJ-m_Q J^2,\quad
 (1-\Theta/\theta)_x=(\Theta l_x-l\Theta_x)/\theta^2 .
\end{align*}
Adding the identities and applying Young's inequality, we obtain
\begin{align*}
 &-w_xJ_u-(1-\Theta/\theta)_xJ_\theta+(1-\Theta/\theta)(\mu u_x^2/v-m_Q J^2)\\
 &\qquad\le-(1-\epsilon_2)\mathcal D_q+C_{\epsilon_2}K^2 |\state-Q|^2 .
\end{align*}
By \eqref{eq:transfer-stop}, \eqref{eq:transfer-deriv} and the Cauchy--Schwarz inequality, we get
\begin{align*}
 \int_0^{n-t_0}\!\int_{a_+t}^\infty K|b-\bg||\state-Q|\,dx\,d\ell
 &\le\|\sqrt{\delta_S K}|\state-Q|\|_{L^2}
 \left\|\sqrt{K/\delta_S}(b-\bg)\right\|_{L^2}\\
 &\lesssim_M\|b-\bg\|_{L^2(x>a_+t_0)}\to0 .
\end{align*}
For $x-z<-3\ell_p$, Taylor's formula with $\Theta_t=-(p_Q/C_v) V_t$ and
$(p_Q)_t=-\gamma p_QV_t/V$ gives
\begin{align*}
 |-(p-p_Q)U_x+(p_Q)_td-(S-S(Q))\Theta_t|
 &\lesssim |p_i'(t-x/c(v^*,\theta^*))||\state-Q|^2+|R_v||\state-Q| .
\end{align*}
Using $d_t=w_x-R_v$, $F_Q=0$, $e^{q\Phi/\tau}=1/V-\bg$ and Young's inequality,
we get
\begin{align*}
 |R_0|&\lesssim_{\epsilon_2}|p_i'(t-x/c(v^*,\theta^*))|^2+(|R_v|+|R_u|)|\state-Q|\\
 &\quad+|p_i'(t-x/c(v^*,\theta^*))|\big(|\state-Q|^2+|b-\bg|\,|\state-Q|+|E_t|\big).
\end{align*}
Applying H\"older's inequality and \eqref{eq:transfer-input}, we obtain
\begin{align*}
 &\int_0^{n-t_0}\!\int_{a_+t}^\infty |p_i'(t-x/c(v^*,\theta^*))|
 \big(|\state-Q|^2+|b-\bg|\,|\state-Q|\big)\,dx\,d\ell\le C_M d_*,\\
 &\int_0^{n-t_0}\!\int_{a_+t}^\infty
 \big[(|R_v|+|R_u|)|\state-Q|+|p_i'(t-x/c(v^*,\theta^*))|\,|E_t|\big]\,dx\,d\ell\\
 &\quad\le C_M\|(R_v,R_u)\|_{L^1_t L^2_x}+\|p_i'(t-x/c(v^*,\theta^*))\|_{L^2}\|E_t\|_{L^2}=\epsilon_1 .
\end{align*}
Combining these estimates with the $O(\delta_S^{20})$ cut-off errors
and using local smooth approximation, we obtain \eqref{eq:transfer-balance}.

For fixed large $K_p$, we choose $A_p=1+K_p(V^p(x-z)-v^*)$. Differentiating, we get
\begin{align*}
 (A_p)_x&=K_pK,\qquad (A_p)_t=-z'K_pK,\\
 |\nabla(\chi(y_+-1)A_p)|&\lesssim\chi_{\{1<y_+<2\}}+K .
\end{align*}
Applying \eqref{eq:work-charge} with $W=\chi(y_+-1)A_p$, we obtain
\begin{align*}
 \left|\int_0^{n-t_0}\!\int_{a_+t}^\infty Wqb_x w\psi\,dx\,d\ell\right|&\lesssim_M\delta_1\to0 .
\end{align*}
By Lemmas~\ref{thm:profile} and~\ref{lem:taper}, we have
\begin{align*}
 \|F_{Q,t},F_{Q,x}\|_{L^2}&\lesssim \scaleg\|K\|_{L^2}+{\delta_S}^{20}\sqrt{T\ell_p}
 \lesssim {\delta_S} .
\end{align*}
We set
\begin{align*}
 \omega&=(V^p-v^*)/\delta_S,\qquad d\omega=K\,dx/\delta_S,\qquad
 x=x_{\delta_S}(\omega)\quad(0<\omega<1).
\end{align*}
Changing variables and using $\chi(y_+-1)=1$ on the support of $K$, we set
\begin{align*}
 \mathcal P_s={}&{\delta_S}\int_0^1\{K_p[-\sigma\mathcal E_Q+w(p-p_Q+(\Pi_b^e-q(b-\bg)\psi))]
 +A_p\mathcal P_0\}\,d\omega\\
 &+{\delta_S}f\int_0^1(-K_p\mathcal E_Q+A_p\mathcal P_1)\,d\omega ,
\end{align*}
where we evaluate the integrands at $x=x_{\delta_S}(\omega)$.
Multiplying \eqref{eq:transfer-balance} by $\chi(y_+-1) A_p$ and integrating by parts,
we obtain by \eqref{eq:transfer-strip} and \eqref{eq:transfer-deriv}
\begin{align}
 &\left[\int_{a_+t}^\infty\chi(y_+-1) A_p\mathcal E_Q\,dx\right]_{t_0}^n
 +(1-\epsilon_2)\int_0^{n-t_0}\!\int_{a_+t}^\infty\chi(y_+-1) A_p\mathcal D_q\,dx\,d\ell\notag\\
 &\quad\le C+C_M d_*+\epsilon_1+\int_0^{n-t_0}\mathcal P_s\,d\ell ,
 \label{eq:transfer-weight}
\end{align}
where we used the Cauchy--Schwarz inequality in the form
\begin{align*}
 &\int_0^{n-t_0}\!\int_{a_+t}^\infty K |\state-Q|(|J_u|+|J_\theta|+|r_t|+|R_E|)\,dx\,d\ell\\
 &\qquad\lesssim\|K |\state-Q|\|_{L^2}\|(J_u,J_\theta,E_t,F_{Q,t},R_E)\|_{L^2}=\epsilon_1 .
\end{align*}

We choose $I_{\delta_S}\subset(0,1)$ corresponding to the exact profile
and take in Lemma~\ref{lem:production}
\begin{align*}
 j&=\delta_S,\qquad A=\acurv,\qquad b_s^0=c(v^*,\theta^*),\qquad a=(1-\lambda)_+,\qquad
 |I_{\delta_S}|=1-\epsilon_1,\\
 E_0&=\int_0^1 |\state-Q|^2\,d\omega,\qquad T_0=\int_0^1|\mathbf{X}|^2\,d\omega,\qquad
 D_w=\int_{a_+t}^\infty w_x^2\,dx,\\
 D_0&=\int_{a_+t}^\infty\chi(y_+-1)A_p\mathcal D_q\,dx .
\end{align*}
By \eqref{eq:transfer-stop}, $K\lesssim\delta_S\scaleg$ and the Sobolev inequality, we have
\begin{align*}
 \int_0^1 w^2\,d\omega&\le E_0\lesssim\int_0^1w^2\,d\omega+T_0,\qquad
 E_0\le CM\scaleg,\qquad \|w\|_{L^\infty_x}\lesssim_M D_w^{1/4}.
\end{align*}
For fixed small $\delta_2>0$ and sufficiently large $k_p$ and then $K_p$, we prove
\begin{align}
 \int_0^{n-t_0}\mathcal P_s\,d\ell&\le C+\epsilon_1+\int_0^{n-t_0}\mathcal P\,d\ell,\notag\\
 \mathcal P&=\frac{\delta_S\acurv}{c(v^*,\theta^*)}\left[
 \int_{I_{\delta_S}}(1+(1-\lambda)_+(1-3\omega))w^2\,d\omega
 -c_4\int_{I_{\delta_S}^c}w^2\,d\omega\right]\notag\\
 &\quad+\delta_S\left[\delta_2\acurv E_0+C_{\delta_2,k_p,K_p}\int_0^1|w|^3\,d\omega
 -c_4(K_pT_0+f^2/k_p)\right],
 \label{eq:transfer-reduced}
\end{align}
where $c_4>0$ and $C$ are independent of $M,d_*$.

Applying Taylor's formula to \eqref{eq:regional-energy} and using
$c^2(Q)=\gamma R\Theta/V^2+\tau/(V^2(1-\bg V))$, we get
\begin{align*}
 &-\sigma\mathcal E_Q+w(p-p_Q+(\Pi_b^e-q(b-\bg)\psi))\\
 &\quad=-\frac{c(Q)}2\left[\frac{R\Theta}{V^2}(d+w/c(Q))^2+
 \frac{\tau}{V^2(1-\bg V)}(d_n+w/c(Q))^2\right.\\
 &\qquad\qquad\left.+\frac{C_v}{\Theta}(l-p_Qw/(C_v c(Q)))^2+\varepsilon V r^2\right]
 +O(\scaleg |\state-Q|^2+|\state-Q|^3).
\end{align*}
Substituting $|e^{q\Phi/\tau}-1/V+\bg|+|F_Q|\lesssim K$ into \eqref{eq:transfer-production},
we obtain
\begin{align*}
 \mathcal P_1&=p_Qd/V-\sigma w-p_Q l/\Theta-q(e^{q\Phi/\tau}+\bg)\psi
 +O(\scaleg |\state-Q|+|\state-Q|^2)\\
 &=-2c(v^*,\theta^*)w+O(|\mathbf{X}|+\delta_S |\state-Q|+|\state-Q|^2).
\end{align*}
Applying Young's inequality with $f=k_p\int_0^1 w\,d\omega$, we get
\begin{align*}
 &\delta_S f\int_0^1(-K_p\mathcal E_Q+A_p\mathcal P_1)\,d\omega\\
 &\quad\le\delta_S\left[-c_5f^2/k_p+C k_pT_0+
 Ck_p(1+K_p)^2(\delta_S^2+E_0)E_0\right],
\end{align*}
where $\delta_S^2+E_0=o(\acurv)$ for fixed $M$.
Using $J=-\sigma K$, $p=p_Q(1+l/\Theta)/(1+d/V)$ and Taylor's formula
in \eqref{eq:transfer-production}, we obtain the quadratic gas contribution to
$K\mathcal P_0/\sigma$ as
\begin{align*}
 &Kp_Q\left(\frac{d^2}{V^2}-\frac{dl}{V\Theta}+\frac{l^2}{\Theta^2}\right)
 +\frac{L_p}{2}\left(\frac{C_v l^2}{\Theta^2}-\frac{R d^2}{V^2}\right)\\
 &\quad=K\left[\frac{p_Qd^2-Rdl}{V^2}
 +\frac{p_Q}{2C_v}\left(\frac{R d^2}{V^2}+\frac{C_v l^2}{\Theta^2}\right)\right]\\
 &\qquad+\frac{1}{2}\left(L_p+\frac{p_Q K}{C_v}\right)
 \left(\frac{C_v l^2}{\Theta^2}-\frac{R d^2}{V^2}\right).
\end{align*}
On the exact shock, $C_v L_p+p_QK=\Theta S'$, so Lemma~\ref{lem:taper}
bounds the last term by $C\scaleg K|\state-Q|^2$. On the cut-off interval
this term vanishes by the convention following \eqref{eq:transfer-production}.
Since $|L_p|\lesssim K$, the Taylor remainder is $O(K|\state-Q|^3)$.
In the following expansions we divide by $K$ only where $K>0$.
Where $K=0$, the weighted production vanishes.
For $d_n=d$ and $r=0$, applying Lemmas~\ref{lem:taper} and~\ref{thm:profile},
we obtain the quadratic electric contribution up to $O(\scaleg |\state-Q|^2)$ as
\begin{align*}
 \tau\bigg[\frac{(e^{q\phi/\tau}-e^{q\Phi/\tau})^2}{2(1/V-\bg)}-\frac{d(e^{q\phi/\tau}-e^{q\Phi/\tau})}{V(1-\bg V)}
 -\frac{(e^{q\phi/\tau}-e^{q\Phi/\tau})^2}{2V(1/V-\bg)^2}\bigg]
 =\frac{\tau(2-3\bg V)d^2}{2V^3(1-\bg V)^2} .
\end{align*}
Taking $l=-(p_Q/C_v) d$ and using \eqref{eq:neutral}, we have
\begin{align*}
 P_{vv}(Q)&=\frac{\gamma(\gamma+1)p_Q}{V^2}
 +\frac{\tau(2-3\bg V)}{V^3(1-\bg V)^2},\\
 \mathcal P_0&=\tfrac12 c(Q)P_{vv}(Q)d^2+O(\scaleg |\state-Q|^2+|\state-Q|^3)
 \quad(d_n=d,\ r=0,\ l=-(p_Q/C_v)d).
\end{align*}
For general perturbations, by \eqref{eq:poisson-pair} and Taylor's formula, we obtain
\begin{align*}
 \frac{\varepsilon}q r_x+\frac{R_E}q
 &=(e^{q\phi/\tau}+b)d+V(e^{q\phi/\tau}-e^{q\Phi/\tau})+V(b-\bg),\\
 |l+(p_Q/C_v)d|+|d_n-d|+|r|
 &\lesssim |S-S(Q)|+|r_x|+|r|+|b-\bg|+|R_E|+K|\state-Q|+|\state-Q|^2 .
\end{align*}
Combining \eqref{eq:transfer-field} and \eqref{eq:transfer-observation}
with $K/\acurv\lesssim\rho_z$ and $\sup_x\int_{t_0}^n\rho_z\,dt\lesssim1$, we get
\begin{align*}
 &\int_0^{n-t_0}\!\int_{a_+t}^\infty\frac K\acurv
 \big[|S-S(Q)|^2+r_x^2+r^2+(b-\bg)^2+R_E^2+K^2|\state-Q|^2\big]\,dx\,d\ell\le C+\epsilon_1 .
\end{align*}
By \eqref{eq:scales}, $\scaleg=\acurv\delta_S$. Thus for any $\epsilon>0$
and sufficiently small $\delta_S$, the quadratic errors satisfy
\begin{align*}
 C\scaleg K|\state-Q|^2\le\frac{\epsilon}{2}\acurv K|\state-Q|^2 .
\end{align*}
Applying Young's inequality to the mixed terms with the remaining
$\epsilon\acurv K|\state-Q|^2/2$, we obtain
\begin{align*}
 &\int_0^{n-t_0}\!\int_{a_+t}^\infty K
 \left|\mathcal P_0-\tfrac12 c(Q)P_{vv}(Q)d^2\right|\,dx\,d\ell\\
 &\quad\le C_\epsilon+\epsilon_1+
 \int_0^{n-t_0}\!\int_{a_+t}^\infty K(\epsilon\acurv |\state-Q|^2+C |\state-Q|^3)\,dx\,d\ell .
\end{align*}
By Lemma~\ref{lem:taper}, $A_p=1+O(K_p\delta_S)$ and $|\state-Q|\lesssim|w|+|\mathbf{X}|$, we have
\begin{align*}
 P_{vv}(Q)&=2\acurv(1+(1-\lambda)_+(1-3\omega))+O(\scaleg)\quad(\omega\in I_{\delta_S}),\\
 \acurv\int_0^1|d^2-w^2/c^2(Q)|\,d\omega
 &\le\epsilon K_p T_0+C_\epsilon\acurv^2 E_0/K_p,\\
 |\state-Q|^3&\lesssim |w|^3+\epsilon_1|\mathbf{X}|^2 .
\end{align*}
Using $1/c(Q)=1/c(v^*,\theta^*)+O(\scaleg)$ and the $O(\delta_S^{20})$ bound
on the cut-off interval, we obtain \eqref{eq:transfer-reduced} for
$\epsilon$ sufficiently small and $K_p$ sufficiently large compared with $k_p$.

We choose in \eqref{eq:production-phase}
\begin{align*}
 Y_1(\omega)&=\frac{m^* w+(\kappa^*/(v^*\theta^*))(p^*/(C_v c(v^*,\theta^*)))l}{D_v}\bigg|_{x=x_{\delta_S}(\omega)} .
\end{align*}
By the formula for $D_v$ in Lemma~\ref{thm:profile} and the phase rule, we get
\begin{align*}
 \int_0^1|Y_1-w|^2\,d\omega&\lesssim T_0+\delta_S^2 E_0,\qquad
 \left|\int_0^1Y_1\,d\omega\right|^2\lesssim T_0+\delta_S^2 E_0+f^2/k_p^2 .
\end{align*}
Applying the Cauchy--Schwarz inequality and using $d\omega/dx=K/\delta_S$
and $\chi(y_+-1)=1$ on the profile, we have
\begin{align*}
 D_0&\ge(1-\epsilon_1)D_v\int_{\omega\in I_{\delta_S}}|\partial_x Y_1|^2\,dx
 \ge(1-\epsilon_1)\frac{{\delta_S}\acurv}{c(v^*,\theta^*)}\int_{I_{\delta_S}} B_{(1-\lambda)_+}|Y_1'|^2\,d\omega .
\end{align*}

Under \eqref{eq:production-small}, we consider sequences of times $t$ such that
\begin{align*}
 D_0+D_w&=O(\delta_S^4),\qquad T_0+f^2=O(\delta_S^3),\qquad
 \delta_S^4(t-t_0)\to s_*\in(0,\infty] .
\end{align*}
We choose a subsequence with convergent states and transport coefficients,
$\acurv/\delta_S\to\Lambda>0$ and $(1-\lambda)_+\to a$.
Combining \eqref{eq:shocks-gaps} with $(\lambda-1)_+\lesssim\delta_S$, we obtain
\begin{align}
 \frac{P_{vv}(v^*,S^*)}{2\delta_S}&\to\Lambda(1+a),\qquad
 \frac{P_{vvv}(v^*,S^*)}6\to-\Lambda a .
 \label{eq:transfer-curvature}
\end{align}
By \eqref{eq:windows}, we apply Lemma~\ref{thm:projection} on $[t_0,t]$ with
$A=s_*$ and $z_f=z(t)$. For $s_*<\infty$, we use the bound $M_i=C$ at $t_0$.
Put $y=\delta_S^2(x-z(t))$ and fix $K_1>0$. Since $\scaleg\sim\delta_S^2$,
\begin{align*}
 \delta_S^2\ell_p={}&L_0\frac{\delta_S^2}{\scaleg}\log\frac{1}{\delta_S}
 \to\infty .
\end{align*}
Thus for sufficiently small $\delta_S$ the profile is exact on $|y|\le K_1$.
There the derivative of the cut-off in \eqref{eq:cut-derivative} vanishes
and Lemma~\ref{thm:profile} gives
\begin{align*}
 \omega_y={}&\frac{K}{\delta_S^3}
 =\left(\frac{1}{c(v^*,\theta^*)D_v}+O(\delta_S)\right)
 \frac{\scaleg}{\delta_S^2}B_{(1-\lambda)_+}(\omega),\qquad
 \omega(0)=\frac{1}{2}.
\end{align*}
By \eqref{eq:scales}, $\scaleg/\delta_S^2=\acurv/\delta_S\to\Lambda$.
Take $d=(\lim D_v)/2$ and $\lambda_0=\Lambda/(2\lim c(v^*,\theta^*))$
in \eqref{eq:cubic-profile}. Since $B_{(1-\lambda)_+}\to B_a$ in $C^1([0,1])$,
subtracting the equation for $R_c$ gives, uniformly on $|y|\le K_1$,
\begin{align*}
 |\omega_y-R_c'|\le{}&C|\omega-R_c|+o(1).
\end{align*}
As $\omega(0)=R_c(0)$, Gronwall's inequality on either side of zero
and the same derivative bound give $\omega\to R_c$ in $C^1([-K_1,K_1])$.
For each $0<\omega<1$, choose $K_1$ so that $R_c(-K_1)<\omega<R_c(K_1)$.
By strict monotonicity and uniform convergence on this interval,
\begin{align*}
 \delta_S^2(x_{\delta_S}(\omega)-z(t))\to R_c^{-1}(\omega).
\end{align*}
By $T_0=O(\delta_S^3)$ and the positive lower bound on $\omega_y$ on compact intervals,
we have for fixed $K_1$
\begin{align*}
 \int_{-K_1}^{K_1}|\mathbf{X}/\delta_S|^2\,dy
 &\lesssim_{K_1}T_0/\delta_S^2\to0,\qquad
 \int_{-K_1}^{K_1}\left|\frac{b-\bg}{\delta_S}\right|^2\,dy
 \le\int_{a_+t}^\infty |b-\bg|^2\,dx\to0 .
\end{align*}
Using $(V,U,\Theta)=\secondmiddle+\delta_S(1,-c(v^*,\theta^*),-p^*/C_v)\omega+O(\delta_S^2)$
and Taylor's formula, we obtain
\begin{align*}
 \left\|\frac{S-S^*}{\delta_S}\right\|_{L^1(-K_1,K_1)}
 &\lesssim_{K_1}\left\|\frac{\mathbf{X}}{\delta_S}\right\|_{L^2(-K_1,K_1)}
 +\frac1{\delta_S}\int_{-K_1}^{K_1}|\state-Q|^2\,dy+O_{K_1}(\delta_S)\to0 .
\end{align*}
Substituting into the weak limit of Lemma~\ref{thm:projection}, we get
\begin{align*}
 \frac{u-u^*-c(v^*,\theta^*)(v-v^*)}{\delta_S}
 &=\frac{2w}{\delta_S}-2c(v^*,\theta^*)R_c+\epsilon_1,\\
 \frac{w(t,z(t)+\delta_S^{-2}y)}{\delta_S}
 &\rightharpoonup-(\lim c(v^*,\theta^*))\big(r_*(y-\xi_*)-R_c(y)\big)
\end{align*}
in distributions. For $s_*=\infty$ we have $r_*=R_c$.
For $0<s_*<\infty$, Lemma~\ref{thm:projection} gives $r_*=r(s_*)$ with
$\|r(0)-\chi_{\{y>0\}}\|_{L^2}^2\le CM_i$.
Since $\delta_S\lesssim\acurv\le\delta_S/\kappa_0$, the parameters
$d,\lambda_0$ lie in a fixed compact subinterval of $(0,\infty)$.
Thus \eqref{eq:production-limit} holds in Lemma~\ref{lem:production}\,\textup{(ii)}
with $z=\xi_*$ and an initial bound independent of $M,d_*$ and $\xi_*$.

We choose $\delta_2$ small, then $k_p,K_p$ large in this order and finally $\epsilon_0>0$ small.
Applying Lemma~\ref{lem:production} to \eqref{eq:transfer-reduced}, we get for fixed $\xi>0$
\begin{align*}
 \int_0^{n-t_0}\mathcal P\,d\ell
 &\le(1-\epsilon_0)\int_0^{n-t_0}D_0\,d\ell
 -\epsilon_0\delta_S\int_0^{n-t_0}(\acurv E_0+T_0+f^2)\,d\ell\\
 &\quad+\xi\int_0^{n-t_0}D_w\,d\ell+C+\epsilon_1 .
\end{align*}
Here $C$ is independent of $M,d_*,\xi$.
By \eqref{eq:transfer-strip} and $|(U,\Theta)_x|\lesssim|p_i'|$ on $0<y_+<2$,
we control the integral over this strip. Since $\chi(y_+-1)=1$ for $y_+\ge2$,
we obtain
\begin{align*}
 \int_0^{n-t_0}\!\int_{a_+t}^\infty(w_x^2+l_x^2)\,dx\,d\ell
 \le&\;C+C\int_0^{n-t_0}D_0\,d\ell .
\end{align*}
We take $\epsilon_2<\epsilon_0/2$ and $C\xi<\epsilon_0/4$.
Using $d\omega=K\,dx/\delta_S$ and $\delta_S\lesssim\acurv$, we have
\begin{align*}
 \int_{a_+t}^\infty K(\delta_S|\state-Q|^2+|\mathbf{X}|^2)\,dx
 \le&\;C\delta_S(\acurv E_0+T_0).
\end{align*}
Applying \eqref{eq:transfer-strip}, \eqref{eq:transfer-weight} and
\eqref{eq:transfer-reduced} on each $[t_0,r]\subset[t_0,n]$, we bound
the left-hand side of \eqref{eq:transfer-stop} by
\begin{align*}
 C+C_Md_*+\epsilon_1 ,
\end{align*}
where $C$ is independent of $M,d_*,n$ and $C_M$ is independent of $d_*,n$.
Here we use $\mathcal E_Q\sim|\state-Q|^2$ for $y_+\ge2$ and
$\|\state-Q\|_{L^\infty}\to0$ for $0<y_+<2$.
We first choose $M>4(C+1)$, then $d_*$ with $C_Md_*\le1$ and finally
$\sizew$ sufficiently small. By continuity, \eqref{eq:transfer-stop}
holds up to $T$ with bound $M/2$.
Taking $z_T=z(T)$ in \eqref{eq:transfer-displacement}, we get
\begin{align*}
 \frac{|z_T-\sigma T|}{\scaleg T}
 \le\frac{\sqrt{MT/\delta_S}}{\scaleg T}=O_{M,d_*}(\sqrt {\delta_S}),\qquad {\delta_S}^4(T-t_0)\to\infty .
\end{align*}
By \eqref{eq:transfer-end} and \eqref{eq:transfer-history}, we have
\begin{align*}
 |C^*(f_+(s)/c(v^*,\theta^*))-c(v^*,\theta^*)|\lesssim {\delta_S}^2 s^{-1/4},\qquad |s-s_0|\lesssim T {\delta_S}^2 s_0^{-1/4} .
\end{align*}
Applying the mean value theorem with $s_0\gtrsim\scaleg T$, we obtain
\begin{align*}
 \|f_+(s)-f_+(s_0)\|_{L^2(a_+T,z_T)}
 &\lesssim T\delta_S^3\left(\int_{c\scaleg T}^\infty s_0^{-3}\,ds_0\right)^{1/2}
 \lesssim\delta_S .
\end{align*}
Using the step estimate for $Q^p$, $dP/du=c$ and \eqref{eq:transfer-stop}, we get
\begin{align*}
 \|\state(T)-\bar Q_{z_T}\|_{L^2(\Omega_+(T))}
 &\lesssim_M1+\|f_+-p_i\|_{L^2(1,\infty)}+\|p_i\|_{L^4}^2+
 \|f_+(s)-f_+(s_0)\|_{L^2(a_+T,z_T)}\lesssim_M1 .
\end{align*}
This proves \eqref{eq:transfer-center} in case (ii).

In both cases, Lemma~\ref{lem:geometry} and \eqref{eq:transfer-center} give
\begin{align*}
 \frac{|z_T-\sigma T|}{\gap T}
 &\lesssim\frac{|z_T-\sigma T|}{\scaleg T}\to0,\qquad
 \|\state(T)-\bar Q_{z_T}\|_{L^2(\Omega_+(T))}\le C .
\end{align*}
We choose $z_0(T)=z_T$ in Lemma~\ref{thm:return}.
By $m_*(T)/(\acurv\delta_S)\lesssim_{d_*}N_0/\acurv\to0$, we have
\begin{align*}
 j(T)&\sim\delta_S,\qquad c^2(Z_L(T))-s^2(T)\sim\scaleg .
\end{align*}
Integrating the derivative estimate in Lemma~\ref{lem:taper} and using
\eqref{eq:return-initial} and \eqref{eq:transfer-end}, we get
\begin{align*}
 \|Q_+(T)-\bar Q_{z_T}\|_{L^2(\Omega_+(T))}^2
 &\le C\int_\RR\frac{\delta_S^2}{(1+\scaleg|x-z_T|)^2}\,dx+\epsilon_1\\
 &\le C\delta_S^2/\scaleg+\epsilon_1\le C .
\end{align*}
Applying the triangle inequality, we obtain \eqref{eq:transfer-conclusion}.
For bounded $\acurv/\delta_S$, we choose a subsequence in one of the two cases
with convergent states and coefficients, $\acurv/\delta_S\to\Lambda>0$ and $(1-\lambda)_+\to a$.
By \eqref{eq:shocks-gaps} and $(\lambda-1)_+\lesssim\delta_S$, we obtain \eqref{eq:transfer-curvature} and
\begin{align*}
 \frac{\scaleg}{\delta_S^2}=\frac{\acurv}{\delta_S}\to\Lambda,\qquad
 \delta_S^4(T-\entry)=\frac{d_*}{\scaleg}-O(\delta_S^3)\to\infty .
\end{align*}
Combining these limits with \eqref{eq:windows} on each fixed final interval,
we verify the hypotheses of Lemma~\ref{thm:projection} with $A=\infty$ and $z_f=z_T$.
\end{proof}

We take $T=\switch$, $t=T+\ell$ and $z_T$ from Lemma~\ref{thm:transfer}.
For $Q=Q_+=(V,U,\Theta,\Phi,F_Q)$ of Lemma~\ref{thm:return}, we set
\begin{align*}
 (d,w,l,\psi,r)&=\state-Q,\qquad
 \rho_z(t,x)=\frac{\scaleg}{(1+\scaleg|x-z(t)|)^2}.
\end{align*}
We next estimate the shift and the perturbation on $\Omega_+(t)$.

\begin{lemma}\label{lem:late-path}
Under the assumptions of Lemma~\ref{thm:transfer} on $[\entry,T]$, we fix
$k_p$ sufficiently large and $\sizew$ sufficiently small.
On every finite interval $[T,n]$ of strong existence, \eqref{eq:phase-rule}
with $z(T)=z_T$ has a unique solution $z\in C^1([T,n])$. Moreover,
\begin{align*}
 (\state-Q)(t,a_+t+\cdot)&\in C([T,n];L^2(0,\infty)),\qquad R_+\in L^1(T,n).
\end{align*}
If \eqref{eq:regional-assumption} holds on $[T,n]$, then $Q$ satisfies
the preliminary exterior conditions on the right and
\begin{align}
 f(t)&=\frac{k_p}{j(t)}\int_{a_+t}^\infty Kw\,dx,\qquad
 |f(t)|<\frac{\sigma}{2},\qquad
 \sup_{T\le t\le n}\left|\frac{z(t)}t-\sigma\right|\to0 .
 \label{eq:late-phase}
\end{align}
If \eqref{eq:absolute} also holds, then \eqref{eq:strip} holds on the right and
\begin{align}
 \|\nabla(\chem-\chem(Q),w,l)\|_{L^2_{t,x}}+\|E_t-F_{Q,t}\|_{L^2_{t,x}}
 &\lesssim_M1,\notag\\
 \int_0^{n-T}\!\int_{a_+t}^\infty(\rho_z+K/\acurv)|S-S(Q)|^2\,dx\,d\ell
 &\le C\int_{a_+T}^\infty|(\state-Q)(T,x)|^2\,dx+\epsilon_1 .
 \label{eq:late-observation}
\end{align}
The bounds in \eqref{eq:late-phase} and \eqref{eq:late-observation} are uniform in $n$, and $C$ is independent of $M$.
\end{lemma}

\begin{proof}
By Lemmas~\ref{lem:geometry} and~\ref{thm:return}, \eqref{eq:scales}
and \eqref{eq:wave-times}, we obtain
\begin{align*}
 \delta_S&\lesssim\acurv\lesssim1,\qquad \gap\sim\scaleg,\qquad
 \scaleg^2 T=d_*\scaleg\delta_S^{-4}\to\infty,\\
 \sup_{t\ge T}m_*(t)+\int_T^\infty(|Z_L'|+|Z_R'|+|s'|)\,dt
 &\lesssim_{d_*} N_0\delta_S=\epsilon_1\acurv\delta_S,\qquad j/\delta_S\to1 .
\end{align*}
Using \eqref{eq:taper-lengths}, \eqref{eq:phase-rule} and $\sigma-2a_+\gtrsim1$, we get
\begin{align*}
 \sup_{t\ge T}\frac{L_\pm}{\scaleg t}
 &\lesssim\scaleg\sup_{\beta\ge\scaleg^2T}
 \frac{\log(2+\beta)+(1+\beta)^{p_0}}{\beta}\to0,\\
 z'&\ge\sigma/2-\epsilon_1,\qquad z-a_+t-4L_-/\scaleg\gtrsim t .
\end{align*}
We set $\Omega_z(t)=[z-2L_-/\scaleg,z+2L_+/\scaleg]$.
By translation invariance of $\int_{\RR}KU\,dx$ and Lemmas~\ref{lem:profile-parameters}
and~\ref{lem:taper}, we have
\begin{align*}
 \left|\int_{\RR}[K(t,x-h)-K(t,x)]u(t,x)\,dx\right|
 &\le |h|\|K_x(t)\|_{L^1_x}\|u(t)\|_{L^\infty_x},\\
 \sup_{T\le t\le n}\|K_x(t)\|_{L^1_x}&<\infty .
\end{align*}
Applying the contraction mapping theorem to \eqref{eq:phase-rule} and using
\eqref{eq:strong} and $|z'|\lesssim1$, we obtain a unique $C^1$ solution on $[T,n]$.

We choose $0<a_0<a_1<a_+$ and extend the left neutral profile by its value
at $x=a_0t/4$ for $x<a_0t/4$ before translation.
By continuity at the endpoints of $\Omega_z(t)$ and constancy for large $x$
on $[T,n]$, we have
\begin{align*}
 Q(t,a_+t+\cdot)-(\rightstate,\tfrac{\tau}{q}\log(1/v_+-\bg),0)
 &\in C([T,n];L^2(0,\infty)).
\end{align*}
By \eqref{eq:strong}, Lemma~\ref{thm:poisson} and continuity of translations in $L^2$,
we obtain the asserted continuity.
Using Lemma~\ref{thm:return} for the untranslated profile and \eqref{eq:phase-rate}, we get
\begin{align*}
 \int_T^n R_+\,dt
 &\lesssim \delta_S(n-T)+\sup_{T\le t\le n}\|\state-Q\|_{L^2_x}^2
 \int_T^n(\|K\|_{L^\infty_x}+\delta_S^{-1}\|J\|_{L^\infty_x})\,dt<\infty .
\end{align*}

We now assume \eqref{eq:regional-assumption} on $[T,n]$.
By $K,J\ge0$, \eqref{eq:phase-rate} and the Cauchy--Schwarz inequality, we obtain
\begin{align}
 \delta_S\int_T^n f^2\,dt&\le\int_T^n R_+\,dt\le M,\notag\\
 |z(t)-z_0(t)|&=\left|\int_T^t f(\tau')\,d\tau'\right|
 \le\sqrt{M(t-T)/\delta_S},\notag\\
 \left|\frac{z(t)}t-\sigma\right|
 &\le\frac{|z_T-\sigma T|}T+\sup_{t\ge T}|s(t)-\sigma|+\sqrt{\frac M{\delta_S T}}\to0 .
 \label{eq:phase-displacement}
\end{align}
Taking $f=0$ for $t>n$ and using \eqref{eq:phase-displacement}, we apply
Lemma~\ref{thm:return} on $x>a_0t/2$.
By Lemma~\ref{lem:taper} and the Cauchy--Schwarz inequality, we have
\begin{align}
 0\le K&\lesssim\delta_S\rho_z,\qquad
 \int_{a_+t}^\infty K\,dx=j,\qquad
 \int_{a_+t}^\infty K^2\,dx\sim\delta_S^2\scaleg,\notag\\
 \frac{k_p}j\left|\int_{a_+t}^\infty Kw\,dx\right|
 &\le\frac{k_p}j\|K\|_{L^2_x}\|w\|_{L^2_x}
 \lesssim_M k_p\sqrt{\scaleg}<\sigma/2 .
 \label{eq:late-kernel}
\end{align}
Combining \eqref{eq:phase-rule}, \eqref{eq:phase-displacement} and
\eqref{eq:late-kernel}, we obtain \eqref{eq:late-phase} and
\begin{align*}
 \int_0^{n-T}|f|\left|\int_{a_+t}^\infty Kw\,dx\right|\,d\ell
 &=\frac1{k_p}\int_T^n jf^2\,dt\lesssim_M1 .
\end{align*}

On $\{x>a_0t/2\}\setminus\Omega_z(t)$, Lemma~\ref{thm:return} gives
\begin{align}
 \|(V,U,\Theta)_t\|_{L^2_{t,x}}
 &\lesssim \|(V_t-U_x,U_t+P(Q)_x,S(Q)_t)\|_{L^2_{t,x}}
 +\|(V,U,\Theta)_x\|_{L^2_{t,x}}\to0,\notag\\
 \|((V,U,\Theta)_x,(V,U,\Theta)_{xx})\|_{L^2_{t,x}}&\to0 .
 \label{eq:late-exterior}
\end{align}
We choose a smooth cut-off $\chi_b(x/t)$ equal to zero for $x\le a_0t/2$
and one for $x\ge a_0t$.
On each exterior interval $I(t)=(a_0t/2,z-2L_-/\scaleg)$ or
$I(t)=(z+2L_+/\scaleg,\infty)$, smoothing in time and integrating by parts, we get
\begin{align}
 \frac d{dt}\int_{I(t)}\chi_b|(V,U,\Theta)_x|^2\,dx
 &=\int_{I(t)}(\chi_b)_t|(V,U,\Theta)_x|^2\,dx\notag\\
 &\quad-2\int_{I(t)}(\chi_b(V,U,\Theta)_x)_x\cdot(V,U,\Theta)_t\,dx ,
 \label{eq:late-slices}
\end{align}
where we used $(V,U,\Theta)_x=0$ near $\Omega_z(t)$ on the exterior.
Integrating \eqref{eq:late-slices} to infinity and using \eqref{eq:late-exterior}
and the Cauchy--Schwarz inequality, we obtain
\begin{align*}
 \sup_{t\ge T}\int_{I(t)}\chi_b|(V,U,\Theta)_x|^2\,dx
 &\le\int_T^\infty\left|\frac d{dt}\int_{I(t)}\chi_b|(V,U,\Theta)_x|^2\,dx\right|dt\to0 .
\end{align*}
By \eqref{eq:late-kernel}, \eqref{eq:late-exterior} and $y_+\gtrsim t$ on $\Omega_z(t)$, we get
\begin{align*}
 \int_0^{n-T}\!\int_{a_+t}^\infty e^{-\xi y_+}|(U,\Theta)_x|^2\,dx\,d\ell
 &\lesssim \epsilon_1+\delta_S^2\scaleg\int_T^\infty e^{-c_1\xi t}\,dt .
\end{align*}
Combining these bounds with Lemmas~\ref{thm:layer} and~\ref{thm:return},
we obtain the second estimate in \eqref{eq:persistence}, \eqref{eq:regional-slope}
and $F_Q=0$ on $\Omega_{+,1}$.

We now assume \eqref{eq:absolute}. By \eqref{eq:background} and
Lemmas~\ref{thm:layer} and~\ref{thm:return}, we have on $x>a_0t$
\begin{align*}
 \|\state-Q\|_{L^\infty}+
 \|Q-(\secondmiddle,\tfrac{\tau}{q}\log(1/v^*-\bg),0)\|_{L^\infty}
 +\|\,|b-\bg|+\HH\|_{L^2\cap L^\infty(x>a_0T)}&\to0 .
\end{align*}
We set $(J_c,L_c,L_s)=(-sK,\Theta_x,S(Q)_x)$ on $\Omega_z(t)$ and extend
these functions by zero. On $\Omega_z(t)$ and the adjacent constant intervals, we set
\begin{align*}
 C_e&=\varepsilon F_{Q,x}/q-V(e^{q\Phi/\tau}+\bg)+1,\\
 B_u&=-sJ_c+(p_Q)_x+qF_Q-(m_QJ_c)_x,\\
 B_\theta&=-sC_vL_c+p_QJ_c-(\kappa(\Theta)L_c/V)_x-m_QJ_c^2 .
\end{align*}
By Lemma~\ref{thm:return}, we have
\begin{align*}
 |Z_L-\secondmiddle|+|j-\delta_S|+t(|Z_L'|+|j'|)
 &\lesssim N_0(\scaleg t)^{-1/4},\\
 \frac{s^2-c^2(Z_R)}{c^2(Z_L)-s^2}&=\lambda+\epsilon_1\delta_S\ge1/4
 \qquad(\lambda>1/3).
\end{align*}
Applying Lemma~\ref{lem:taper} with \eqref{eq:taper-parameters}
and \eqref{eq:taper-lengths}, we obtain on $\Omega_z(t)$
\begin{align}
 |L_c|+|F_Q|+|\Phi-\tfrac{\tau}{q}\log(1/V-\bg)|&\lesssim K,\qquad |c(Q)-s|\lesssim\scaleg,\notag\\
 |L_c+p_QK/C_v|+|L_s|+|(e^{q\Phi/\tau})_x+K/V^2|&\lesssim\scaleg K,\notag\\
 |K_x|+|(J_c)_x|+|(L_c)_x|+|F_{Q,x}|&\lesssim\scaleg K+b_1 ,
 \label{eq:late-shape}
\end{align}
where $b_1=0$ outside the transition intervals and, for $L_\pm\le\pm\scaleg(x-z)\le2L_\pm$,
\begin{align*}
 b_1&=\delta_S\scaleg^2
 \begin{cases}
 e^{-c_1 L_-},&x<z\ \text{or}\ \lambda>1/3,\\
 L_+^{-3},&x>z,\ \lambda\le1/3 .
 \end{cases}
\end{align*}
Using \eqref{eq:taper-error} and $\beta=\scaleg^2t$, we get for sufficiently large $L_0$
\begin{align*}
 |B_u|+|B_\theta|+|C_e|&\lesssim b_1,\qquad
 \sup_{t\ge T}\|b_1(t)\|_{L^2_x}\lesssim\delta_S\scaleg^{3/2},\\
 \int_T^\infty\|b_1(t)\|_{L^2_x}\,dt
 &\lesssim\frac{\delta_S}{\sqrt{\scaleg}}\int_{\scaleg^2T}^\infty
 [(2+\beta)^{-2}+(1+\beta)^{-5p_0/2}]\,d\beta\to0 .
\end{align*}
Combining these estimates with \eqref{eq:taper-time} at $\xi=x-z(t)$, we obtain
\begin{align}
 &\|(\partial_t+z'\partial_x)(Q,K,J_c,L_c)\|_{L^1_tL^2_x\cap L^2_{t,x}}
 +\|(B_u,B_\theta,C_e)\|_{L^1_tL^2_x\cap L^2_{t,x}}\notag\\
 &\qquad+\|(\partial_t+z'\partial_x)V\|_{L^1_tL^\infty_x}\to0 .
 \label{eq:late-res}
\end{align}
On the adjacent constant intervals up to $4L_\pm/\scaleg$, we obtain
\eqref{eq:late-res} from Lemma~\ref{thm:return} with
\begin{align*}
 (V_t,U_t,S(Q)_t)&=(V_t-U_x,U_t+P(Q)_x,S(Q)_t),\qquad |V_t|\le |Z_L'|+|Z_R'|.
\end{align*}

We apply Lemma~\ref{lem:derivatives} with $t_0=T$, $a_2=a_+$ and
\begin{align*}
 (K,J,L,A,B)&=(K,J_c,L_c,-sVF_Q,-sF_{Q,x}).
\end{align*}
Changing variables to $y=x-z(t)$ and using \eqref{eq:late-kernel}, we get
\begin{align*}
 \sup_x\int_T^n K(t,x)\,dt
 &\lesssim\delta_S\int_{\RR}\frac{\scaleg}{(1+\scaleg|y|)^2}\,dy\lesssim\delta_S .
\end{align*}
By \eqref{eq:phase-rate}, \eqref{eq:regional-assumption} and $K\lesssim\delta_S\scaleg$, we have
\begin{align}
 \int_0^{n-T}\!\int_{a_+t}^\infty K^2|\state-Q|^2\,dx\,d\ell
 &\lesssim\delta_S^2\int_0^{n-T}\!\int_{a_+t}^\infty\acurv K|\state-Q|^2\,dx\,d\ell
 \lesssim_M\delta_S^2,\notag\\
 \int_0^{n-T}\!\int_{a_+t}^\infty K^2(|b-\bg|+\HH)^2\,dx\,d\ell
 &\lesssim\delta_S^2\scaleg\|\,|b-\bg|+\HH\|_{L^2_x}^2 .
 \label{eq:late-product}
\end{align}
Combining \eqref{eq:late-shape} with \eqref{eq:late-product}, we obtain
\eqref{eq:exterior-small} and \eqref{eq:exterior-products}.

By Lemma~\ref{thm:poisson}\,\ref{itm:poisson-derivative}, $v_t=u_x$
and Young's convolution inequality, we get
\begin{align*}
 \|(\phi_t,E_t)\|_{L^2_x}
 &\lesssim\|e^{-c_1|\cdot|}*|u_x|\|_{L^2(\RR)}\lesssim\|u_x\|_{L^2(\RR)} .
\end{align*}
Using \eqref{eq:strong}, \eqref{eq:absolute}, \eqref{eq:late-exterior},
\eqref{eq:late-slices} and \eqref{eq:late-shape}, we obtain
\begin{align*}
 \sup_{T\le t\le n}
 \|(\state_x,Q_x,E,F_Q,\phi_t,E_t,K,J_c,L_c,F_{Q,x})\|_{L^2(x>a_0t)}
 +\|s'\|_{L^\infty(T,n)}&\lesssim1 .
\end{align*}
For $h=Q,K,J_c,L_c$ on $\Omega_z(t)$, \eqref{eq:late-kernel},
\eqref{eq:late-shape} and \eqref{eq:phase-displacement} give
\begin{align*}
 \int_0^{n-T}\!\int_{\Omega_z(t)}|fh_x|^2\,dx\,d\ell
 &\lesssim\delta_S^2\scaleg\int_T^n f^2\,dt\lesssim M\delta_S\scaleg\to0 .
\end{align*}
By \eqref{eq:late-res} and \eqref{eq:late-exterior}, we have
\begin{align}
 \|(\partial_t+s\partial_x)(Q,K,J_c,L_c)\|_{L^2(\Omega(a_0))}&\to0,\qquad
 K_t-(J_c)_x=(\partial_t+s\partial_x)K .
 \label{eq:late-transport}
\end{align}
Using the zero traces of $K,J_c,L_c$ at the endpoints of $\Omega_z(t)$,
we obtain \eqref{eq:exterior-finite} for finite $n$ and \eqref{eq:exterior-transport}.

On $\Omega_z(t)$, \eqref{eq:truncated-profile} gives
\begin{align*}
 U_x&=J_c,\qquad \Phi_x=VF_Q,\qquad
 (-sVF_Q)_x+sVF_{Q,x}-J_c F_Q=0,\\
 \frac{\varepsilon}{q}(-sF_{Q,x})_x+s\tfrac{qV^2}{\tau}e^{q\Phi/\tau}F_Q-J_c(e^{q\Phi/\tau}+\bg)
 &=-s(C_e)_x .
\end{align*}
On the exterior, we have
\begin{align*}
 F_Q&=0,\qquad V(e^{q\Phi/\tau}+\bg)=1,\qquad
 \Phi_x=-\frac{\tau V_x}{qV(1-\bg V)} .
\end{align*}
By \eqref{eq:late-exterior}, \eqref{eq:late-res} and \eqref{eq:late-transport},
we obtain \eqref{eq:exterior-poisson}, \eqref{eq:exterior-residuals} and
\eqref{eq:exterior-weak} with residuals $-B_u,-B_\theta$ and $-s(C_e)_x$.

On $-2\le y_+\le16$, combining \eqref{eq:contact-ray} with
Lemma~\ref{thm:return} for $Q_+^a$ and using \eqref{eq:late-exterior}, we obtain
\begin{align}
 \|Q-\cent\|_{L^2_{t,x}\cap L^\infty_tL^2_x}+\|(U,\Theta)_x\|_{L^2_{t,x}}&\to0 .
 \label{eq:late-traces}
\end{align}
By \eqref{eq:contact-pointwise} with $l_c(t)$ denoting the error there, we get
\begin{align*}
 \int_0^{n-T}\!\int_{a_0t}^{a_+t}|\Theta_{c,x}|^2\,dx\,d\ell
 &\lesssim|\theta^*-\theta_*|^2\int_T^\infty t^{-9/8}\,dt
 +\sup_{t\ge T}(t l_c(t))\int_T^\infty l_c(t)\,dt\to0 .
\end{align*}
We set $w^p=u-U_c-\chi(y_++1)(U-U_c)$.
Using \eqref{eq:contact-residuals}, \eqref{eq:regional-assumption},
\eqref{eq:late-traces} and \eqref{eq:late-transport}, we have on $\Omega(a_0)$
\begin{align*}
 \|w^p\|_{L^\infty_tL^2_x}
 +\|(u_x-J_c,\theta_x-L_c,w^p_x,w^p_t-u_t-sJ_c)\|_{L^2_{t,x}}&\lesssim_M1 .
\end{align*}
This gives \eqref{eq:exterior-slices} and \eqref{eq:exterior-fluid}.
On $a_1t<x<a_+t$, Lemma~\ref{thm:layer} and \eqref{eq:exterior-errors} give
\begin{align*}
 |r_\phi|+|r_E|&\lesssim|\state-\cent|+|\cent-Q|+|b-\bg|+\HH .
\end{align*}
Changing variables to $x=\beta t$ and using \eqref{eq:contact-ray}
and Lemma~\ref{thm:return}, we get
\begin{align*}
 \int_0^{n-T}\!\int_{a_1t}^{a_+t}\frac{|\cent-Q|^2}{t^2}\,dx\,d\ell
 &=\int_{a_1}^{a_+}\!\int_T^n|(\cent-Q)(t,\beta t)|^2\,\frac{dt}{t}\,d\beta\to0 .
\end{align*}
Combining this estimate with \eqref{eq:regional-assumption}, we obtain \eqref{eq:exterior-strip}.
Applying \eqref{eq:exterior-first}, \eqref{eq:exterior-second} and
\eqref{eq:late-transport}, we deduce that on $\Omega_+$
\begin{align}
 &\|\nabla(\chem-\chem(Q),w,l,\pi,H_n)\|_{L^2_{t,x}}
 +\|(E_t+sF_{Q,x},E_t-F_{Q,t})\|_{L^2_{t,x}}\notag\\
 &\qquad+\|(r_v,r_S,r_\phi,r_E)\|_{L^2_{t,x}}
 +\|\partial_x(r_v,r_S,r_\phi,r_E)\|_{L^2_{t,x}}\lesssim_M1 .
 \label{eq:late-der}
\end{align}

We take $a=a_+$, $G=\acurv\delta_S$ and $(J,L)=(J_c,L_c)$ in Lemma~\ref{lem:work}.
Substituting $U_x=-sK$ and $\Theta L_s=C_vL_c+p_QK$ into
\eqref{eq:work-reference}, we get on $\Omega_z(t)$
\begin{align*}
 (R_v,R_u,R_s)&=(\partial_t+z'\partial_x)(V,U,S(Q))+(0,B_u,B_\theta/\Theta),\\
 R_E&=qC_e,\qquad R_\phi=0 .
\end{align*}
On the exterior, using $q\Phi_x/V=(p^\phi(V))_x$, we have
\begin{align*}
 (R_v,R_u,R_s,R_E,R_\phi)&=(V_t-U_x,U_t+P(Q)_x,S(Q)_t,0,\Phi_x).
\end{align*}
By \eqref{eq:late-res} and Lemma~\ref{thm:return}, we obtain
\begin{align}
 \|(R_v,R_u,R_s,R_E)\|_{L^1_tL^2_x\cap L^2_{t,x}}+\|R_\phi\|_{L^2_{t,x}}&\to0 .
 \label{eq:late-sources}
\end{align}
Combining \eqref{eq:phase-displacement}, \eqref{eq:late-phase},
\eqref{eq:late-shape} and \eqref{eq:late-sources}, we get \eqref{eq:work-profile}.
For the functions $B,A,r$ in \eqref{eq:work-derivatives}, we take
\begin{align*}
 B&=|(V,U,\Theta)_x|\chi_{\{x<z-2L_-/\scaleg\}},\qquad A=J,\\
 r&=\begin{cases}
 |(\partial_t+z'\partial_x)Q|,&x\in\Omega_z(t),\\
 |(R_v,R_u,R_s)|,&x\notin\Omega_z(t).
 \end{cases}
\end{align*}
By Lemma~\ref{thm:return}, we have
\begin{align*}
 \|B\|_{L^1_tL^\infty_x}+\|(B,J)\|_{L^2_{t,x}}&\to0,\qquad
 \|J\|_{L^\infty_tL^1_x}+\|J\|_{L^\infty_xL^1_t}\lesssim\delta_S .
\end{align*}
Using \eqref{eq:late-shape}, \eqref{eq:late-res} and \eqref{eq:late-sources}, we get
\begin{align*}
 \|r\|_{L^1_tL^2_x\cap L^2_{t,x}}&\to0,\qquad
 |(\lambda_Q)_x|+|U_x-J_c|+|\Theta_x-L_c|\lesssim K+B+J,\\
 |(\lambda_Q)_t|&\lesssim |V_t|+|S(Q)_t|\lesssim K+B+J+r .
\end{align*}
By $(U_x,\Theta_x)=(J_c,L_c)$ on $\Omega_z(t)$ and $U_x=-c(Q)J$ on
$x>z+2L_+/\scaleg$, we obtain \eqref{eq:work-derivatives}.
For $J>0$, Lemmas~\ref{thm:return} and~\ref{thm:profile} give
$\lambda\le1/3$ and $\acurv\sim\delta_S$.
Differentiating $c^2=-P_v$ at fixed entropy and using \eqref{eq:late-shape}, we get
\begin{align*}
 |(c(Q)^{-2})_x|&\lesssim |P_{vv}(Q)V_x|+|S(Q)_x|
 \lesssim\acurv K+B+\delta_S J .
\end{align*}

By \eqref{eq:exterior-neutral}, \eqref{eq:exterior-errors} and Taylor's formula, we obtain
\begin{align*}
 |\state-Q|&\sim |w|+|\mathbf{X}|,\qquad |\pi|\lesssim|\state-Q|,\\
 (d,l,\psi)&=\frac{w}{c(Q)}
 \left(-1,\frac{p_Q}{C_v},\frac{\tau}{qV(1-\bg V)}\right)
 +O(|\mathbf{X}|+|\state-Q|^2+K|\state-Q|),\\
 |\pi-c(Q)w|+|H_n|&\lesssim|\mathbf{X}|+|\state-Q|^2+K|\state-Q| .
\end{align*}
Applying the Sobolev inequality and \eqref{eq:regional-assumption}, we have
\begin{align*}
 \int_T^n\|w\|_{L^\infty_x}^4\,dt
 &\le4\sup_{T\le t\le n}\|w\|_{L^2_x}^2\int_T^n\|w_x\|_{L^2_x}^2\,dt\lesssim_M1 .
\end{align*}
By the Cauchy--Schwarz and H\"older inequalities, \eqref{eq:phase-rate},
\eqref{eq:late-kernel} and Lemma~\ref{thm:return}, we get
\begin{align}
 \int_0^{n-T}\!\int_{a_+t}^\infty Kw^4\,dx\,d\ell
 &\le\int_T^n j\|w\|_{L^\infty_x}^4\,dt\lesssim_M\delta_S,\notag\\
 \int_0^{n-T}\!\int_{a_+t}^\infty K|w|^3\,dx\,d\ell
 &\le\|\sqrt K w\|_{L^2}\|\sqrt K w^2\|_{L^2}\lesssim_M\sqrt{\delta_S/\acurv},\notag\\
 \int_0^{n-T}\!\int_{a_+t}^\infty J|w|^3\,dx\,d\ell
 &\le\|J\|_{L^4_tL^1_x}\|w\|_{L^4_tL^\infty_x}^3
 \lesssim_M(\delta_S^4/\gap)^{1/4}\to0,\notag\\
 \int_0^{n-T}\!\int_{a_+t}^\infty\frac{Jw^4}{\delta_S}\,dx\,d\ell
 &\le\frac{\|J\|_{L^2_tL^\infty_x}}{\delta_S}
 \|w\|_{L^\infty_tL^2_x}^2\|w\|_{L^4_tL^\infty_x}^2\lesssim_M\delta_S .
 \label{eq:late-powers}
\end{align}
Since $|\state-Q|\lesssim |w|+|\mathbf{X}|$ and $\delta_S\le1$, we have
\begin{align*}
 \delta_S J|\state-Q|^2
 \le&\;C\delta_S Jw^2+C\delta_S^2\frac J{\delta_S}|\mathbf{X}|^2 .
\end{align*}
Using \eqref{eq:phase-rate} and \eqref{eq:regional-assumption}, we obtain
\begin{align*}
 &\int_0^{n-T}\!\int_{a_+t}^\infty
 \left[(\acurv K+\delta_S J+B)|\state-Q|^2+
 \left(K+\frac J{\delta_S}\right)|\mathbf{X}|^2\right]\,dx\,d\ell\\
 \le&\;C\int_T^n R_+(t)\,dt+\|B\|_{L^1_tL^\infty_x}\sup_{T\le t\le n}L(t)
 \le CM(1+\|B\|_{L^1_tL^\infty_x}),
\end{align*}
where $C$ is independent of $M,n$ and the wave strengths.
Since $\delta_S\lesssim\acurv$ and $K\lesssim\delta_S\scaleg$, we have
\begin{align*}
 (K+J/\delta_S)H_n^2
 \lesssim&\;(K+J/\delta_S)(|\mathbf{X}|^2+w^4+K^2|\state-Q|^2).
\end{align*}
Combining these estimates with \eqref{eq:late-shape}, \eqref{eq:late-product},
\eqref{eq:late-der} and \eqref{eq:late-powers}, we obtain \eqref{eq:work-assumptions}
with bounds depending on $M$ and independent of $n$.
For fixed $b$, $\delta_1\to0$ as $T\to\infty$.
By Lemma~\ref{thm:return}, we have $c(Q)-a_+\gtrsim1$ for $0<y_+<1$.
Applying \eqref{eq:work-perturbation} and \eqref{eq:late-traces}, we obtain \eqref{eq:strip}.

For $|x_0-z|\le c_2/\scaleg$ with $c_2>0$ sufficiently small, Lemma~\ref{lem:taper}
gives $K(t,x_0)\gtrsim\delta_S\scaleg$.
Integrating by parts on either side of $x_0$ and applying Young's inequality, we obtain
\begin{align*}
 \int_{a_+t}^\infty\frac{\scaleg^2w^2}{(1+\scaleg|x-x_0|)^2}\,dx
 &\le 2\scaleg w(t,x_0)^2+
 2\int_{a_+t}^\infty\frac{\scaleg|ww_x|}{1+\scaleg|x-x_0|}\,dx\\
 &\le 2\scaleg w(t,x_0)^2+\frac12\int_{a_+t}^\infty
 \frac{\scaleg^2w^2}{(1+\scaleg|x-x_0|)^2}\,dx+2\int_{a_+t}^\infty w_x^2\,dx .
\end{align*}
Averaging in $x_0$ and using $\scaleg/\delta_S=\acurv$, we get
\begin{align*}
 \scaleg\int_0^{n-T}\!\int_{a_+t}^\infty\rho_z w^2\,dx\,d\ell
 &\lesssim\int_0^{n-T}\!\int_{a_+t}^\infty(\acurv Kw^2+w_x^2)\,dx\,d\ell\lesssim_M1 .
\end{align*}
By \eqref{eq:late-phase}, \eqref{eq:late-sources} and $\scaleg T=d_*\delta_S^{-4}\to\infty$,
we obtain \eqref{eq:observe-speed} for some fixed $\delta_2>0$.

Using \eqref{eq:late-product}, \eqref{eq:late-exterior} and \eqref{eq:late-der}, we have
\begin{align*}
 &\left\|\frac{\theta^*}{C_v}\left(\frac{\kappa(\theta)\theta_x}{v\theta}
 -\frac{\kappa(\Theta)L_c}{V\Theta}\right)-\frac{\kappa^*}{v^*C_v}l_x\right\|_{L^2}\\
 &\qquad\lesssim\epsilon_1\|l_x\|_{L^2}+\|K|\state-Q|\|_{L^2}
 +\|\Theta_x-L_c\|_{L^2}\to0 .
\end{align*}
By \eqref{eq:neutral}, \eqref{eq:exterior-neutral} and the definition of $\chem$, we obtain
\begin{align*}
 p_x+q\phi_x/v&=(\chem_x+R(1+\log v)\theta_x)/v,\\
 v_n P(v_n,\theta)_x&=V P(Q)_x+(\chem-\chem(Q))_x
 +R(1+\log v_n)l_x+R\log(v_n/V)\Theta_x,\\
 d(\theta^* S/C_v)&=d\theta+\frac{p^*}{C_v}\,dv,\qquad
 dP=-c^2(v^*,\theta^*)\,dv+\frac{p^*}{C_v}\,dS ,
\end{align*}
where we evaluate the differentials at $\secondmiddle$.
Applying the chain rule to \eqref{eq:exterior-neutral} and \eqref{eq:exterior-errors}
and using \eqref{eq:late-product} and \eqref{eq:late-der}, we obtain
\begin{align*}
 &\left\|\frac{\theta^*}{C_v}(H_n)_x-l_x-\frac{p^*}{C_v}(v_n-V)_x\right\|_{L^2}\\
 &\quad+\left\|\pi_x+c^2(v^*,\theta^*)(v_n-V)_x-\frac{p^*}{C_v}(H_n)_x\right\|_{L^2}\\
 &\quad+\left\|p_x+\frac{q\phi_x}v-(p_Q)_x-\frac{q\Phi_x}V-\pi_x\right\|_{L^2}\\
 &\lesssim\epsilon_1\|\partial_x(\chem-\chem(Q),l)\|_{L^2}
 +\|(K+B+J)|\state-Q|\|_{L^2}\to0 .
\end{align*}
By \eqref{eq:regional-assumption}, \eqref{eq:phase-displacement} and \eqref{eq:late-kernel}, we have
\begin{align*}
 \|\mu u_x/v-m_QJ_c\|_{L^2}
 &\lesssim\|u_x-J_c\|_{L^2}+\|K|\state-Q|\|_{L^2}\lesssim_M1,\\
 \|fJ_c\|_{L^2}^2&\lesssim\delta_S^2\scaleg\int_T^n f^2\,dt\to0 .
\end{align*}
Subtracting $\eqref{eq:work-reference}_2$ from $\eqref{eq:nsp}_2$
and using \eqref{eq:late-sources}, we obtain
\begin{align*}
 &\left\|w_t-\partial_x(\mu u_x/v-m_QJ_c)
 -\frac{C_vc^2(v^*,\theta^*)}{p^*}
 \left[\left(1-\frac{p^*R}{C_vv^*c^2(v^*,\theta^*)}\right)
 \frac{\theta^*}{C_v}(H_n)_x-l_x\right]\right\|_{L^2}\to0 .
\end{align*}
Solving for $l_x$ and substituting into the heat flux, we get \eqref{eq:observe-flux} with
\begin{align*}
 F_2&=\frac{\kappa^*p^*}{v^*C_v^2c^2(v^*,\theta^*)}
 \left(\frac{\mu u_x}v-m_QJ_c\right),\qquad \|F_3\|_{L^2}\to0 .
\end{align*}
Combining \eqref{eq:late-der} and \eqref{eq:observe-conclusion} with
$K/\acurv\lesssim\rho_z$, we obtain \eqref{eq:late-observation}.
The coefficient of the initial integral in \eqref{eq:observe-conclusion}
is independent of $M$. Only the error may depend on $M$ for fixed $b$.
\end{proof}

We take $t=T+\ell$ and use $Q=Q_+$ from Lemma~\ref{lem:late-path}.
We next prove \eqref{eq:side} on $\Omega_+(t)$ for $t\ge T$.

\begin{lemma}\label{thm:late}
Under the assumptions of Lemma~\ref{lem:late-path}, we take $z(T)=z_T$
and assume that \eqref{eq:regional-assumption} and \eqref{eq:absolute} hold on $[T,n]$.
For sufficiently large $k_p$ and sufficiently small $\sizew$, there exist
constants $c_0,C_0>0$ such that
\begin{align}
 &c_0\left(\int_{a_+n}^\infty\chi_+(n,x)|(\state-Q_+)(n,x)|^2\,dx
 +\int_T^n\left(\int_{a_+t}^\infty\chi_+D_+\,dx+R_+\right)dt\right)\notag\\
 &\qquad\le C_0(1+L(T))+\epsilon_1
 +\int_0^{n-T}\!\int_{a_+t}^\infty\chi_+'(\mathcal G_{Q_+}-a_+\mathcal E_{Q_+})\,dx\,d\ell .
 \label{eq:late-conclusion}
\end{align}
The constants are independent of $n$, the energy bounds on $[\entry,T]$ and $[T,n]$,
the total variation of $b$, both speed gaps $\gap,\sigma-c(v_+,\theta_+)$
and the ratios of the wave strengths.
\end{lemma}

\begin{proof}
We use subscripts $l,r$ for values at $Z_L,Z_R$, respectively.
For fixed $k_s,K_3>0$, we choose the continuous weight
\begin{align}
 W_s&=\begin{cases}
 1,&x<z-2L_-/\scaleg,\\
 1+k_s(V-v_l),&x\in\Omega_z(t),\\
 (1+k_sj)(1+K_3(V-v_r)/\delta_S),&x>z+2L_+/\scaleg .
 \end{cases}
 \label{eq:late-weight}
\end{align}
By Lemma~\ref{thm:return}, we have
\begin{align*}
 \sup_{x>z+2L_+/\scaleg}|V-v_r|&\le\int_{z+2L_+/\scaleg}^\infty J\,dx
 \le\epsilon_1\delta_S^2,\qquad W_s=1+O(\delta_S).
\end{align*}
We choose a smooth cut-off $0\le\zeta_s\le1$ by scaling fixed functions on either side of $z$ with
\begin{align*}
 \zeta_s&=\begin{cases}
 1,&0\le\pm(x-z)\le5L_\pm/(2\scaleg),\\
 0,&\pm(x-z)\ge7L_\pm/(2\scaleg).
 \end{cases}
\end{align*}
Using Lemma~\ref{thm:return} and \eqref{eq:late-phase}, we obtain
$\chi_+=1$ on $\operatorname{supp}\zeta_s$ and $Q_x=0$ on $\operatorname{supp}\nabla\zeta_s$.

By \eqref{eq:regional-energy}, \eqref{eq:late-shape} and Taylor's formula, we have
\begin{align}
 \mathcal E_Q={}&\frac{w^2}2+C_v\Theta\left(\frac\theta\Theta-1-\log\frac\theta\Theta\right)
 +R\Theta\left(\frac vV-1-\log\frac vV\right)\notag\\
 &+\frac{\varepsilon vr^2}2+\varepsilon dF_Qr
 +\tau v\left[\tfrac{q}{\tau}(\phi-\Phi)e^{q\phi/\tau}
 -e^{q\phi/\tau}+e^{q\Phi/\tau}\right]\sim|\state-Q|^2 ,
 \label{eq:late-energy}
\end{align}
where $|\varepsilon dF_Qr|\lesssim\delta_S\scaleg(d^2+r^2)$.
On $\operatorname{supp}\zeta_s$, we set
\begin{align*}
 J_u&=\frac{\mu u_x}v-m_QU_x,\qquad
 J_\theta=\frac{\kappa(\theta)\theta_x}v-\frac{\kappa(\Theta)\Theta_x}V,\\
 \mathcal G_s&=w(\Pi-\Pi(Q)-J_u)-(1-\Theta/\theta)J_\theta
 -\varepsilon\psi(E_t+z'F_{Q,x})+qz'\psi C_e .
\end{align*}
Using $\Pi-\Pi(Q)=\Pi_c-\Pi_c(Q)+q(b-\bg)\psi$, we define the coefficients
of $1$ and $f$ by
\begin{align}
 &K(\mathcal P_0+f\mathcal P_1)\notag\\
 &\quad=[p_Q(1-\Theta/\theta)-p+p_Q]U_x\notag\\
 &\qquad+f[-K(\Pi_c-\Pi_c(Q)-p+p_Q)+wU_x+C_v(1-\Theta/\theta)\Theta_x]\notag\\
 &\qquad-(s+f)\bigg[-K\frac{p_Qd}V
 +\left\{C_v(1-\Theta/\theta-\log(\theta/\Theta))+R(v/V-1-\log(v/V))\right\}\Theta_x\notag\\
 &\qquad\qquad+K\left(-\tau(e^{q\phi/\tau}-e^{q\Phi/\tau})+qe^{q\Phi/\tau}\psi
 +\frac{\varepsilon r^2}2\right)+\varepsilon drF_{Q,x}\notag\\
 &\qquad\qquad+\tau\left(\tfrac{qV}{\tau}(\phi-\Phi)
 -v\frac{e^{q\phi/\tau}-e^{q\Phi/\tau}}{e^{q\Phi/\tau}}\right)(e^{q\Phi/\tau})_x\bigg] .
 \label{eq:late-coefficients}
\end{align}
We first prove
\begin{align}
 (\mathcal E_Q)_t+(\mathcal G_s)_x
 &=-w_xJ_u-(1-\Theta/\theta)_xJ_\theta
 +(1-\Theta/\theta)(\mu u_x^2/v-m_QU_x^2)\notag\\
 &\quad+K(\mathcal P_0+f\mathcal P_1)+qb_xw\psi+\mathcal R_s,\notag\\
 |\mathcal R_s|&\lesssim|\state-Q|\big(|(\partial_t+z'\partial_x)Q|
 +|B_u|+|B_\theta|+|C_e|+K|b-\bg|\big).
 \label{eq:late-balance}
\end{align}
By \eqref{eq:poisson-pair} and \eqref{eq:truncated-profile}, we have
\begin{align*}
 ve^{q\phi/\tau}-Ve^{q\Phi/\tau}&=\varepsilon r_x/q-\bg d-(b-\bg)v+C_e,\qquad
 \psi_x=vr+dF_Q .
\end{align*}
Differentiating in $t$, multiplying by $q\psi$
and integrating by parts in $x$, we obtain
\begin{align*}
 &\partial_t\left\{\frac{\varepsilon vr^2}2+\varepsilon dF_Qr
 +\tau v\left[\tfrac{q}{\tau}(\phi-\Phi)e^{q\phi/\tau}
 -e^{q\phi/\tau}+e^{q\Phi/\tau}\right]\right\}\\
 &\quad=-(\Pi-\Pi(Q)-p+p_Q)d_t+\varepsilon(\psi r_t)_x
 +\varepsilon drF_{Q,t}+q\psi(C_e)_t\\
 &\qquad+\left[-\tau(e^{q\phi/\tau}-e^{q\Phi/\tau})
 +q(e^{q\Phi/\tau}+\bg-b)\psi+\frac{\varepsilon r^2}2\right]V_t\\
 &\qquad+\tau\left[\tfrac{qV}{\tau}(\phi-\Phi)
 -v\frac{e^{q\phi/\tau}-e^{q\Phi/\tau}}{e^{q\Phi/\tau}}\right](e^{q\Phi/\tau})_t .
\end{align*}
Using the definition of $C_e$ and \eqref{eq:momentum-stress}, we get
\begin{align*}
 q\psi(C_e)_t+\varepsilon(\psi r_t)_x
 &=\partial_x[\varepsilon\psi(E_t+z'F_{Q,x})-qz'\psi C_e]\\
 &\quad+\psi_x[qz'C_e-\varepsilon(\partial_t+z'\partial_x)F_Q]\\
 &\quad-q\psi(\partial_t+z'\partial_x)[V(e^{q\Phi/\tau}+\bg)],\\
 w_t&=(J_u-\Pi+\Pi(Q))_x+fU_x-(\partial_t+z'\partial_x)U-B_u\\
 &\quad+qb_x\psi-q(b-\bg)\Phi_x+qF_QC_e .
\end{align*}
Differentiating the gas terms in \eqref{eq:late-energy} and using \eqref{eq:nsp}, we obtain
\begin{align*}
 &\partial_t[C_vl+p_Qd-\Theta(S-S(Q))]\\
 &\quad=(1-\Theta/\theta)\left[(\kappa(\theta)\theta_x/v)_x+\mu u_x^2/v\right]
 -(p-p_Q)u_x+(p_Q)_td-(S-S(Q))\Theta_t .
\end{align*}
Multiplying the equation for $w$ by $w$ and adding the identities, we obtain
\eqref{eq:late-balance} by \eqref{eq:late-coefficients} and
\begin{align*}
 d_t&=w_x+fK-(\partial_t+z'\partial_x)V,\qquad U_x=-sK,\\
 (\kappa(\Theta)\Theta_x/V)_x&=-sC_v\Theta_x+p_QU_x-m_QU_x^2-B_\theta .
\end{align*}
Using \eqref{eq:late-der}, $b_x\in L^1(\RR)$ and local $H^1$ approximation,
we obtain these identities in distributions.

By \eqref{eq:late-shape} and Young's inequality, we obtain for $\epsilon_3>0$
\begin{align*}
 (1-\Theta/\theta)_x&=(\Theta l_x-l\Theta_x)/\theta^2,\qquad
 \mathcal D_q=\frac{\mu\Theta}{v\theta}w_x^2+\frac{\kappa(\theta)\Theta}{v\theta^2}l_x^2,\\
 &-w_xJ_u-(1-\Theta/\theta)_xJ_\theta+(1-\Theta/\theta)(\mu u_x^2/v-m_QU_x^2)\\
 &\quad\le-\mathcal D_q+CK|\state-Q|(|w_x|+|l_x|)+CK^2|\state-Q|^2\\
 &\quad\le-(1-\epsilon_3)\mathcal D_q+C_{\epsilon_3}K^2|\state-Q|^2 .
\end{align*}
Using $z'\gtrsim1$, \eqref{eq:late-kernel} and $\delta_S\lesssim\acurv$, we have
\begin{align}
 \int_0^{n-T}\!\int_{a_+t}^\infty \frac K\acurv (|b-\bg|+\HH)^2\,dx\,d\ell
 &\lesssim\frac{\delta_S}\acurv\int_{a_+T}^\infty(|b-\bg|+\HH)^2\,dx\to0 .
 \label{eq:late-tail}
\end{align}
By \eqref{eq:regional-assumption}, \eqref{eq:late-res}, \eqref{eq:late-product}
and \eqref{eq:late-der}, we get on $\operatorname{supp}\zeta_s$
\begin{align*}
 \|(J_u,J_\theta,E_t+z'F_{Q,x})\|_{L^2}
 &\lesssim_M1+\|f\|_{L^2_t}\sup_t\|F_{Q,x}\|_{L^2_x}
 \lesssim_M1+\sqrt{\delta_S\scaleg}.
\end{align*}
Applying the Cauchy--Schwarz inequality with \eqref{eq:phase-rate},
\eqref{eq:late-tail} and \eqref{eq:late-balance}, we obtain
\begin{align*}
 &\int_0^{n-T}\!\int_{a_+t}^\infty\zeta_s
 \big[|\mathcal R_s|+K|\mathcal G_s-w(\Pi_c-\Pi_c(Q))|\big]\,dx\,d\ell\\
 &\quad\lesssim_M\epsilon_1+\|K|\state-Q|\|_{L^2}
 +\|\sqrt{\acurv K}|\state-Q|\|_{L^2}\|\sqrt{K/\acurv}(b-\bg)\|_{L^2}\to0 .
\end{align*}

On $\operatorname{supp}\zeta_s$, \eqref{eq:late-weight} gives
\begin{align*}
 (W_s)_x&=k_sK,\qquad
 (W_s)_t=-k_sz'K+k_s[(\partial_t+z'\partial_x)V-v_l'],\\
 \int_T^n\|(\partial_t+z'\partial_x)W_s\|_{L^\infty_x}\,dt&\to0 ,
\end{align*}
where we used \eqref{eq:late-res} and Lemma~\ref{thm:return}.
By \eqref{eq:truncated-profile} and Lemma~\ref{thm:profile}, we have $K>0$
in the interior of $\Omega_z(t)$. We set
\begin{align*}
 \omega&=(V-v_l)/j,\qquad d\omega=K\,dx/j,\qquad x=x_{\delta_S}(\omega)\quad(0<\omega<1),\\
 \mathcal P_s&=j\int_0^1\left\{k_s[-s\mathcal E_Q+w(\Pi_c-\Pi_c(Q))]+W_s\mathcal P_0\right\}\,d\omega\\
 &\quad+jf\int_0^1(-k_s\mathcal E_Q+W_s\mathcal P_1)\,d\omega .
\end{align*}
Multiplying \eqref{eq:late-balance} by $\zeta_sW_s$ and integrating by parts
with $\mathcal G_s=\mathcal G_Q$ on $\operatorname{supp}\nabla\zeta_s$, we obtain
\begin{align}
 &\left[\int_{a_+t}^\infty\zeta_sW_s\mathcal E_Q\,dx\right]_T^n
 +(1-\epsilon_3)\int_0^{n-T}\!\int_{a_+t}^\infty\zeta_sW_s\mathcal D_q\,dx\,d\ell\notag\\
 &\quad\le\int_0^{n-T}\!\int_{a_+t}^\infty W_s
 [(\zeta_s)_t\mathcal E_Q+(\zeta_s)_x\mathcal G_Q+\zeta_s qb_xw\psi]\,dx\,d\ell
 +\int_T^n\mathcal P_s\,dt+\epsilon_1 .
 \label{eq:late-local}
\end{align}

We take $I_s$ to be the image of $-L_-<\scaleg(x-z)<L_+$ under
$x\mapsto\omega$ and use $D_v$ of Lemma~\ref{thm:profile} at $Z_L$.
By Lemmas~\ref{thm:profile}, \ref{lem:taper} and~\ref{thm:return}, we have
\begin{align*}
 a_c&=\left(1-\frac{s^2-c^2(Z_R)}{c^2(Z_L)-s^2}\right)_+,\qquad
 D_l=\frac{\mu(Z_L)}{v_l}+\frac{\kappa(\theta_l)}{v_l\theta_l}
 \left(\frac{p_l}{C_vc_l}\right)^2,\\
 \frac{c_l^2-s^2}j&=\acurv(1+\epsilon_1\delta_S),\qquad
 |I_s|=1-\epsilon_1 .
\end{align*}
Applying the chain rule and \eqref{eq:scales}, we obtain
\begin{align}
 \omega_x&=(1+\epsilon_1)\frac{j\acurv}{c_lD_l}B_{a_c}(\omega)
 \qquad(\omega\in I_s),\notag\\
 P_{vv}(Q)&=2\acurv(1+a_c-3a_c\omega)+\epsilon_1\acurv
 \qquad(0<\omega<1).
 \label{eq:late-coordinate}
\end{align}
For $\lambda\le1/3$ and $L_+\le\scaleg(x-z)\le2L_+$, we get
\begin{align*}
 a_c&\ge2/3-\epsilon_1,\qquad
 1+a_c-3a_c\omega=1-2a_c+\epsilon_1\le-1/4 .
\end{align*}
On the transition intervals with $L_\pm=L_-$, differentiating
\eqref{eq:truncated-profile} and using \eqref{eq:taper-lengths}, we obtain
\begin{align}
 K&\lesssim\delta_S\scaleg e^{-c_1L_-},\notag\\
 \int_0^{n-T}\!\int_{\{L_\pm=L_-,\,L_\pm\le\pm\scaleg(x-z)\le2L_\pm\}}
 \acurv K|\state-Q|^2\,dx\,d\ell
 &\lesssim_M\int_{\scaleg^2T}^\infty(2+\beta)^{-c_1L_0}\,d\beta\to0 .
 \label{eq:late-transition}
\end{align}

In Lemma~\ref{lem:production}, we take
\begin{align*}
 E_s&=\int_0^1|\state-Q|^2\,d\omega,\qquad
 T_s=\int_0^1|\mathbf{X}|^2\,d\omega,\\
 D_s&=\int_{a_+t}^\infty\zeta_sW_s\mathcal D_q\,dx,\qquad
 D_w=\int_{a_+t}^\infty D_+\,dx .
\end{align*}
By \eqref{eq:regional-assumption}, \eqref{eq:late-kernel} and the Sobolev inequality, we have
\begin{align}
 E_s&\sim\int_0^1w^2\,d\omega+T_s,\qquad
 E_s\le M\|K\|_{L^\infty_x}/j\lesssim M\scaleg,\qquad
 \|w\|_{L^\infty_x}\lesssim_M D_w^{1/4} .
 \label{eq:late-moments}
\end{align}
For fixed small $\delta_2>0$, $k_p\ge1$ and sufficiently large $k_s$, we prove
\begin{align}
 \mathcal P&=\frac{j\acurv}{c_l}\left[\int_{I_s}(1+a_c-3a_c\omega)w^2\,d\omega
 -c_3\int_{I_s^c}w^2\,d\omega\right]\notag\\
 &\quad+j\left[\delta_2\acurv E_s+C_{\delta_2,k_p,k_s}\int_0^1|w|^3\,d\omega
 -c_3(k_s T_s+f^2/k_p)\right],\notag\\
 \int_T^n\mathcal P_s\,dt
 &\le\int_T^n\mathcal P\,dt
 +C_{\delta_2}\int_0^{n-T}\!\int_{a_+t}^\infty\frac K\acurv|S-S(Q)|^2\,dx\,d\ell+\epsilon_1 ,
 \label{eq:late-production}
\end{align}
where $c_3>0$ depends only on the physical bounds.

Using \eqref{eq:late-shape} and Taylor's formula, we get
\begin{align*}
 \Pi_c-\Pi_c(Q)&=-\frac{p_Q}Vd+\frac RVl
 +\frac{\tau(e^{q\phi/\tau}-e^{q\Phi/\tau})}{1-\bg V}
 +O(K|\state-Q|+|\state-Q|^2),\\
 c^2(Q)&=\frac{R\Theta}{V^2}+\frac{p_Q^2}{C_v\Theta}
 +\frac{\tau}{V^2(1-\bg V)} .
\end{align*}
Completing the squares in \eqref{eq:late-energy}, we obtain
\begin{align}
 &-s\mathcal E_Q+w(\Pi_c-\Pi_c(Q))\notag\\
 &\quad=-\frac{c(Q)}2\bigg[
 \frac{R\Theta}{V^2}\left(d+\frac w{c(Q)}\right)^2
 +\frac{\tau}{V^2(1-\bg V)}
 \left(\frac w{c(Q)}-V^2(e^{q\phi/\tau}-e^{q\Phi/\tau})\right)^2\notag\\
 &\qquad\qquad+\frac{C_v}{\Theta}\left(l-\frac{p_Qw}{C_vc(Q)}\right)^2
 +\varepsilon Vr^2\bigg]+O(\scaleg|\state-Q|^2+|\state-Q|^3).
 \label{eq:late-squares}
\end{align}
By \eqref{eq:late-coefficients}, \eqref{eq:late-shape} and the definition of $\mathbf{X}$, we have
\begin{align*}
 K\mathcal P_1
 &=K\left[\frac{p_Qd}V-sw-\frac{p_Ql}\Theta-q(e^{q\Phi/\tau}+\bg)\psi\right]
 +O\big(K(\scaleg|\state-Q|+|\state-Q|^2)+b_1|\state-Q|\big)\\
 &=-2c_lKw+O\big(K(|\mathbf{X}|+\delta_S|\state-Q|+|\state-Q|^2)+b_1|\state-Q|\big).
\end{align*}
Applying Young's inequality with $f=k_p\int_0^1w\,d\omega$ from \eqref{eq:late-phase}
and using \eqref{eq:late-moments}, we get
\begin{align*}
 &jf\int_0^1(-k_s\mathcal E_Q+W_s\mathcal P_1)\,d\omega\\
 &\quad\le-\frac{2c_lj}{k_p}f^2
 +Cj|f|\big[\sqrt{T_s}+(1+k_s)(\delta_S\sqrt{E_s}+E_s)\big]
 +C\int_{\Omega_z(t)}b_1|\state-Q|\,dx\\
 &\quad\le j\left[-\frac{c_l}{k_p}f^2+Ck_pT_s
 +Ck_p(1+k_s)^2(\delta_S^2+E_s)E_s\right]
 +C\int_{\Omega_z(t)}b_1|\state-Q|\,dx,\\
 &\frac{\delta_S^2+E_s}{\acurv}\lesssim_M\delta_S,\qquad
 \int_0^{n-T}\!\int_{\Omega_z(t)}b_1|\state-Q|\,dx\,d\ell
 \le\sqrt M\|b_1\|_{L^1_tL^2_x}\to0 .
\end{align*}

Expanding \eqref{eq:late-coefficients} with \eqref{eq:late-shape}, we obtain
\begin{align}
 \frac{K\mathcal P_0}s
 &=K\left[\frac{p_Qd^2-Rdl}{V^2}
 +\frac{p_Q}{2C_v}\left(\frac{Rd^2}{V^2}+\frac{C_vl^2}{\Theta^2}\right)
 -\frac{\varepsilon r^2}2\right]\notag\\
 &\quad+\tau K\left[\frac{(e^{q\phi/\tau}-e^{q\Phi/\tau})^2}{2(1/V-\bg)}
 -\frac{d(e^{q\phi/\tau}-e^{q\Phi/\tau})}{V(1-\bg V)}
 -\frac{(e^{q\phi/\tau}-e^{q\Phi/\tau})^2}{2V(1/V-\bg)^2}\right]\notag\\
 &\quad+O\big(K(\scaleg|\state-Q|^2+|\state-Q|^3)+b_1|\state-Q|^2\big).
 \label{eq:late-quadratic}
\end{align}
Substituting $l=-p_Qd/C_v$, $e^{q\phi/\tau}-e^{q\Phi/\tau}=-d/V^2$ and $r=0$
into \eqref{eq:late-quadratic}, we get by \eqref{eq:neutral}
\begin{align*}
 \frac{\gamma(\gamma+1)p_Q}{2V^2}d^2+
 \frac{\tau(2-3\bg V)}{2V^3(1-\bg V)^2}d^2
 &=\frac12 P_{vv}(Q)d^2 .
\end{align*}
For general perturbations, Lemma~\ref{thm:layer} and \eqref{eq:exterior-errors} give
on $\Omega_z(t)$
\begin{align}
 r&=r_E+F_s(x;v_n,\theta),\qquad
 |(v_n,\theta)_x|\lesssim K+|(\pi,H_n)_x|,\notag\\
 |r|+|r_x|&\lesssim |r_E|+|(r_E)_x|+|b-\bg|+\HH(1+|(\pi,H_n)_x|).
 \label{eq:late-electric}
\end{align}
By \eqref{eq:poisson-pair}, the definition of $C_e$ and Taylor's formula, we obtain
\begin{align*}
 \varepsilon r_x/q+C_e&=(e^{q\phi/\tau}+b)d+V(e^{q\phi/\tau}-e^{q\Phi/\tau})+V(b-\bg),\\
 |l+p_Qd/C_v|+|d+V^2(e^{q\phi/\tau}-e^{q\Phi/\tau})|
 &\lesssim |S-S(Q)|+|r_x|+|C_e|+|b-\bg|\\
 &\quad+K|\state-Q|+|\state-Q|^2 .
\end{align*}
Using \eqref{eq:late-electric}, \eqref{eq:late-der}, \eqref{eq:late-tail}
and $K/\acurv\lesssim\scaleg$, we get
\begin{align*}
 &\int_0^{n-T}\!\int_{a_+t}^\infty\frac K\acurv
 [r^2+r_x^2+C_e^2+(b-\bg)^2]\,dx\,d\ell\\
 &\qquad\lesssim_M\scaleg+\int_0^{n-T}\!\int_{a_+t}^\infty
 \frac K\acurv(|b-\bg|+\HH)^2\,dx\,d\ell\to0 .
\end{align*}
Applying Young's inequality to \eqref{eq:late-quadratic}, we obtain for $\epsilon>0$
\begin{align*}
 &\int_0^{n-T}\!\int_{a_+t}^\infty K
 \left|\mathcal P_0-\frac{c(Q)}2P_{vv}(Q)d^2\right|\,dx\,d\ell\\
 &\quad\le\epsilon_1+\int_0^{n-T}\!\int_{a_+t}^\infty K\left[
 \epsilon\acurv|\state-Q|^2+C|\state-Q|^3
 +\frac{C_\epsilon}{\acurv}|S-S(Q)|^2\right]\,dx\,d\ell,\\
 &\acurv\left|d^2-w^2/c^2(Q)\right|
 \le\epsilon k_s|\mathbf{X}|^2+C_\epsilon\acurv^2|\state-Q|^2/k_s .
\end{align*}
By \eqref{eq:absolute} and \eqref{eq:late-weight}, we have
\begin{align*}
 |\state-Q|^3&\lesssim |w|^3+\epsilon_1|\mathbf{X}|^2,\qquad
 W_s/c(Q)=1/c_l+O((1+k_s)\delta_S)\quad(x\in\Omega_z(t)).
\end{align*}
Choosing $\epsilon$ sufficiently small and then $k_s$ sufficiently large compared with $k_p$,
we combine \eqref{eq:late-squares}, \eqref{eq:late-coordinate} and
\eqref{eq:late-transition} to obtain \eqref{eq:late-production}.

We verify \eqref{eq:production-phase} with
\begin{align*}
 Y_s(\omega)&=\frac1{D_l}\left[
 \frac{\mu(Z_L)}{v_l}w+\frac{\kappa(\theta_l)p_l}{v_l\theta_l C_v c_l}l
 \right]_{x=x_{\delta_S}(\omega)} .
\end{align*}
By the Cauchy--Schwarz inequality, \eqref{eq:absolute} and \eqref{eq:late-coordinate}, we get
\begin{align*}
 D_l\omega_x^2|\partial_\omega Y_s|^2&\le\frac{\mu(Z_L)}{v_l}w_x^2
 +\frac{\kappa(\theta_l)}{v_l\theta_l}l_x^2,\\
 D_s&\ge(1-\epsilon_1)D_l\int_{I_s}\omega_x|\partial_\omega Y_s|^2\,d\omega
 \ge(1-\epsilon_1)\frac{j\acurv}{c_l}\int_{I_s}B_{a_c}|\partial_\omega Y_s|^2\,d\omega .
\end{align*}
Using \eqref{eq:late-phase} and $|p_Q/(C_vc(Q))-p_l/(C_vc_l)|\lesssim\delta_S$, we have
\begin{align*}
 \int_0^1|Y_s-w|^2\,d\omega&\lesssim T_s+\delta_S^2E_s,\qquad
 \left|\int_0^1Y_s\,d\omega\right|^2\lesssim T_s+\delta_S^2E_s+f^2/k_p^2 .
\end{align*}

For $\acurv=O(\delta_S)$, we consider a sequence of times $t_f\in[T,n]$
satisfying \eqref{eq:production-small}. Since $j\sim\delta_S$, we have
\begin{align*}
 D_s+D_w+j(T_s+f^2)&=O(\scaleg^2)=O(\delta_S^4),\qquad T_s=O(\delta_S^3).
\end{align*}
By Lemmas~\ref{thm:transfer} and~\ref{thm:return}, we choose a subsequence
with convergent states and transport coefficients such that
\begin{align*}
 \frac{\acurv}{\delta_S}&\to\Lambda>0,\qquad
 a_c\to a_*=\lim(1-\lambda)_+,\qquad c_l\to c_\infty=\lim c(v^*,\theta^*),\\
 D_l&\to\lim D_v,\qquad
 |Z_L-\secondmiddle|+|Z_R-\rightstate|=\epsilon_1\delta_S^2 .
\end{align*}
By \eqref{eq:transfer-curvature} and \eqref{eq:wave-times}, we obtain
\begin{align*}
 \frac{P_{vv}(v^*,S^*)}{2\delta_S}&\to\Lambda(1+a_*),\qquad
 \frac{P_{vvv}(v^*,S^*)}6\to-\Lambda a_*,\qquad
 \delta_S^4(t_f-\entry)\ge\delta_S^4(T-\entry)\to\infty .
\end{align*}
For fixed $L,K_1>0$, we take $I=[\max\{T,t_f-L\delta_S^{-4}\},t_f]$
and $t=\inf I+\ell$ on $I$.
By \eqref{eq:late-phase}, \eqref{eq:taper-lengths} and \eqref{eq:transfer-arcs}, we have
\begin{align*}
 \delta_S^2\inf_{t\in I}z(t)&\to\infty,\qquad K_1\delta_S^{-2}<\min\{L_-,L_+\}/\scaleg,\\
 Z_R&=\secondmiddle+\delta_S(1,-c(v^*,\theta^*),-p^*/C_v)+O(\delta_S^2).
\end{align*}
Integrating the profile bounds of Lemma~\ref{thm:profile} and using
\eqref{eq:regional-assumption}, \eqref{eq:late-kernel} and \eqref{eq:late-der}, we get
\begin{align*}
 &\sup_{t\in I}\int_{|x-z|\le K_1\delta_S^{-2}}
 |Z-\secondmiddle-\delta_S(1,-c(v^*,\theta^*),-p^*/C_v)\chi_{\{x>z\}}|^2\,dx\\
 &\quad\lesssim M+\delta_S^2/\scaleg+K_1\delta_S^2,\\
 &\int_0^{|I|}\!\int_{|x-z|\le K_1\delta_S^{-2}}|(u,\theta,\chem)_x|^2\,dx\,d\ell
 \lesssim_M1+L\delta_S^{-4}\delta_S^2\scaleg\lesssim_{M,L}1 .
\end{align*}
On $|x-z|\le K_1\delta_S^{-2}$, \eqref{eq:late-shape} gives
\begin{align*}
 \rho_z&\gtrsim_{K_1}\delta_S^2,\qquad
 |S(Q)-S^*|\lesssim\delta_S\scaleg+\epsilon_1\delta_S^2 .
\end{align*}
Applying \eqref{eq:late-observation}, we obtain
\begin{align*}
 &\delta_S^2\int_0^{|I|}\!\int_{|x-z|\le K_1\delta_S^{-2}}|S-S^*|^2\,dx\,d\ell\\
 &\quad\lesssim_{K_1}\int_0^{|I|}\!\int_{a_+t}^\infty\rho_z|S-S(Q)|^2\,dx\,d\ell
 +L\delta_S^{-4}(\delta_S\scaleg+\epsilon_1\delta_S^2)^2\lesssim_{M,L,K_1}1 .
\end{align*}
If $t_f-L\delta_S^{-4}<T$, we use Lemma~\ref{thm:transfer} on
$[t_f-L\delta_S^{-4},T]$. The two centers agree at $T$.
Thus \eqref{eq:windows} holds with $z_f=z(t_f)$ and $A=\infty$.

At $t_f$ we take $y=\delta_S^2(x-z(t_f))$.
Integrating \eqref{eq:late-coordinate} from $1/2$ to $\omega$, we get for $0<\omega<1$
\begin{align*}
 \delta_S^2(x_{\delta_S}(\omega)-z(t_f))
 &\to\frac{c_\infty\lim D_l}{\Lambda}\int_{1/2}^\omega\frac{du}{B_{a_*}(u)}
 =R_c^{-1}(\omega).
\end{align*}
By \eqref{eq:cubic-profile}, \eqref{eq:late-coordinate} and \eqref{eq:production-small},
we have for fixed $K_1>0$
\begin{align*}
 \omega&\to R_c\quad\text{in }C^1([-K_1,K_1]),\qquad
 \int_{-K_1}^{K_1}\frac{|\mathbf{X}|^2}{\delta_S^2}\,dy
 \lesssim_{K_1}\frac{T_s}{\delta_S^2}=O_{K_1}(\delta_S),\\
 \frac{(V,U,\Theta)-\secondmiddle}{\delta_S}
 &\to(1,-c_\infty,-\lim(p^*/C_v))R_c
 \quad\text{uniformly on }[-K_1,K_1].
\end{align*}
Using \eqref{eq:regional-assumption}, \eqref{eq:background} and Taylor's formula, we obtain
\begin{align*}
 \int_{-K_1}^{K_1}\frac{|\state-Q|^2}{\delta_S^2}\,dy&\le M,\qquad
 \int_{-K_1}^{K_1}\frac{|b-\bg|^2}{\delta_S^2}\,dy
 \le\int_{a_+t_f}^\infty |b-\bg|^2\,dx\to0,\\
 \int_{-K_1}^{K_1}\frac{|S-S(Q)|}{\delta_S}\,dy
 &\lesssim\int_{-K_1}^{K_1}\frac{|\mathbf{X}|+|\state-Q|^2}{\delta_S}\,dy\to0 .
\end{align*}
Substituting $d=-w/c(Q)+O(|\mathbf{X}|)$ into the weak limit of
Lemma~\ref{thm:projection}, we obtain \eqref{eq:production-limit} with
\begin{align*}
 \frac{w(t_f,z(t_f)+\delta_S^{-2}y)}{\delta_S}
 &\to-c_\infty[R_c(y-\xi_*)-R_c(y)]\quad\text{in distributions}.
\end{align*}

We choose $\delta_2$ small, then $k_p,k_s$ large in this order and finally $\epsilon_0>0$ small.
Applying Lemma~\ref{lem:production}\,\textup{(i)} with $(A,b_s^0,a)=(\acurv,c_l,a_c)$
and $(k,K)=(k_p,k_s)$ to \eqref{eq:late-production}, we obtain for each fixed $\xi>0$
and almost every $t$
\begin{align*}
 \mathcal P&\le(1-\epsilon_0)D_s-\epsilon_0j(\acurv E_s+T_s+f^2)+\xi D_w,\qquad
 \xi\int_T^n D_w\,dt\le\xi M .
\end{align*}
Taking $\epsilon_3<\epsilon_0/2$ and letting $\sizew\to0$ and then $\xi\to0$ in the error,
we combine \eqref{eq:late-local}, \eqref{eq:late-production} and
\eqref{eq:late-observation} to obtain
\begin{align}
 &\left[\int_{a_+t}^\infty\zeta_sW_s\mathcal E_Q\,dx\right]_T^n
 +c_5\delta_S\int_T^n f^2\,dt\notag\\
 &\quad+c_5\int_0^{n-T}\!\int_{a_+t}^\infty
 [\zeta_sD_++K(\acurv|\state-Q|^2+|\mathbf{X}|^2)]\,dx\,d\ell\notag\\
 &\le C\int_{a_+T}^\infty|(\state-Q)(T,x)|^2\,dx+\epsilon_1\notag\\
 &\quad+\int_0^{n-T}\!\int_{a_+t}^\infty W_s
 [(\zeta_s)_t\mathcal E_Q+(\zeta_s)_x\mathcal G_Q+\zeta_s qb_xw\psi]\,dx\,d\ell .
 \label{eq:late-mask}
\end{align}

We next apply Lemma~\ref{lem:work} with $W=\chi_+W_s$.
Differentiating \eqref{eq:late-weight} and using $U_x=-c(Q)J$ on the right, we have
\begin{align*}
 |\nabla(\chi_+W_s)|&\lesssim\chi_+'+K+J/\delta_S
 +|(\partial_t+z'\partial_x)V|\chi_{\Omega_z(t)}+|v_l'|+|j'|\\
 &\quad+\delta_S^{-1}\left(|v_r'|+\|V_t+c(Q)J\|_{L^\infty(x>z+2L_+/\scaleg)}\right).
\end{align*}
By Lemma~\ref{thm:return}, \eqref{eq:late-kernel} and \eqref{eq:late-res}, we obtain
\begin{align*}
 \|\chi_+'+K+J/\delta_S\|_{L^\infty_tL^1_x\cap L^\infty_xL^1_t}&\lesssim1,\\
 \int_T^n\left(|v_l'|+|j'|+
 \frac{|v_r'|+\|V_t+c(Q)J\|_{L^\infty(x>z+2L_+/\scaleg)}}{\delta_S}\right)dt&\to0 .
\end{align*}
Applying \eqref{eq:work-test} and \eqref{eq:work-charge}, we get
\begin{align}
 \int_0^{n-T}\!\int_{a_+t}^\infty\chi_+W_s qb_x w\psi\,dx\,d\ell&\to0 .
 \label{eq:late-work}
\end{align}

On $\Omega_+(t)\setminus\Omega_z(t)$, we have $F_Q=0$ and $e^{q\Phi/\tau}=1/V-\bg$.
By \eqref{eq:nsp}, \eqref{eq:momentum-stress} and \eqref{eq:neutral}, we obtain
\begin{align*}
 \varepsilon(E_t)_x&=q[(e^{q\phi/\tau}+b)u_x+\tfrac{qv}{\tau}e^{q\phi/\tau}\phi_t],\\
 (\Pi-\Pi(Q))_x&=p_x+qE-P(Q)_x+qb_x\psi-q(b-\bg)\Phi_x .
\end{align*}
Multiplying the first identity by $\psi$ and using $\psi_x=vE-\Phi_x$, we get
\begin{align*}
 &\partial_t\left\{\frac{\varepsilon vE^2}2+\tau v\left[
 \tfrac{q}{\tau}(\phi-\Phi)e^{q\phi/\tau}-e^{q\phi/\tau}+e^{q\Phi/\tau}\right]\right\}\\
 &\quad=-(\Pi-\Pi(Q)-p+p_Q)u_x+\varepsilon(\psi E_t)_x+\varepsilon\Phi_xE_t
 +\tau v\left(1-\frac{Ve^{q\phi/\tau}}{1-\bg V}\right)(1/V-\bg)_t .
\end{align*}
Combining this identity with \eqref{eq:transfer-entropy} and \eqref{eq:regional-energy}, we obtain
\begin{align}
 (\mathcal E_Q)_t+(\mathcal G_Q)_x
 &=qb_xw\psi-(\Pi-\Pi(Q))U_x+(p_Q)_td-\Theta_t(S-S(Q))\notag\\
 &\quad+\tau v\left(1-\frac{Ve^{q\phi/\tau}}{1-\bg V}\right)(1/V-\bg)_t
 -w(U_t+P(Q)_x)\notag\\
 &\quad-q(b-\bg)\Phi_xw+\varepsilon\Phi_xE_t-\mathcal D_q
 -\frac{\mu\Theta}{v\theta}U_xw_x+\frac{\mu l}{v\theta}u_xU_x\notag\\
 &\quad-\frac{\kappa(\theta)\Theta}{v\theta^2}\Theta_x l_x
 +\frac{\kappa(\theta)l}{v\theta^2}\theta_x\Theta_x .
 \label{eq:late-outer}
\end{align}
We differentiate $\mathcal E_Q$ along the neutral curve at fixed $U,S(Q)$ and $\state$.
By \eqref{eq:late-energy} and Taylor's formula, we get
\begin{align}
 \partial_{V|S}\mathcal E_Q
 &=-\frac{\gamma p_Q}Vd+\frac{p_Q}{C_v}(S-S(Q))
 -\frac{\tau v}{V^2}\left(1-\frac{Ve^{q\phi/\tau}}{1-\bg V}\right)\notag\\
 &=-\frac{p_Q}Vd+\frac RV l+\frac qV\psi+O(|\state-Q|^2)
 =\Pi_c-\Pi_c(Q)+O(|\state-Q|^2).
 \label{eq:late-neutral}
\end{align}
Using \eqref{eq:late-neutral} and the chain rule, we obtain
\begin{align*}
 &\left|(p_Q)_td-\Theta_t(S-S(Q))+\tau v\left(1-\frac{Ve^{q\phi/\tau}}{1-\bg V}\right)
 (1/V-\bg)_t-U_x\partial_{V|S}\mathcal E_Q\right|\\
 &\quad\lesssim|\state-Q|(|V_t-U_x|+|S(Q)_t|).
\end{align*}
By Lemma~\ref{thm:return}, \eqref{eq:late-exterior}, \eqref{eq:late-der}
and the Cauchy--Schwarz inequality, we have on the exterior
\begin{align*}
 &\|\,|\state-Q|(|V_t-U_x|+|S(Q)_t|+|U_t+P(Q)_x|)\|_{L^1}\\
 &\quad+\|\Phi_x E_t\|_{L^1}
 +\|\,|(U,\Theta)_x|(|w_x|+|l_x|+|u_x|+|\theta_x|)\|_{L^1}\to0 .
\end{align*}
On $a_+t<x<z-2L_-/\scaleg$, \eqref{eq:late-neutral} gives
\begin{align*}
 &\int_0^{n-T}\!\int_{a_+t}^{z-2L_-/\scaleg}
 |U_x(\partial_{V|S}\mathcal E_Q-\Pi+\Pi(Q))-q(b-\bg)\Phi_xw|\,dx\,d\ell\\
 &\quad\lesssim(M+\sqrt M\|b-\bg\|_{L^2_x})
 \int_T^n\|(V,U,\Theta)_x\|_{L^\infty(a_+t<x<z-2L_-/\scaleg)}\,dt\to0 .
\end{align*}

On $x>z+2L_+/\scaleg$, we use $U_x=-c(Q)J$ and $V_x=J$.
Multiplying \eqref{eq:late-outer} by $W_s$ and differentiating \eqref{eq:late-weight}, we obtain
\begin{align}
 &\Big\|\partial_t(W_s\mathcal E_Q)+\partial_x(W_s\mathcal G_Q)+W_s\mathcal D_q-W_s qb_xw\psi\notag\\
 &\quad-(1+k_sj)J\bigg[\left(1+\frac{K_3(V-v_r)}{\delta_S}\right)c(Q)
 (\Pi-\Pi(Q)-\partial_{V|S}\mathcal E_Q)\notag\\
 &\qquad\qquad+\frac{K_3}{\delta_S}(-c(Q)\mathcal E_Q+\mathcal G_Q)\bigg]
 +qW_s(b-\bg)\Phi_xw\Big\|_{L^1}\to0 .
 \label{eq:late-right}
\end{align}
By Lemma~\ref{thm:return}, \eqref{eq:regional-energy} and \eqref{eq:late-der}, we have
\begin{align*}
 &\int_0^{n-T}\!\int_{z+2L_+/\scaleg}^\infty\frac J{\delta_S}
 |\mathcal G_Q-w(\Pi-\Pi(Q))|\,dx\,d\ell\\
 &\quad\lesssim_M\frac1{\delta_S}\left[
 \|J\|_{L^2_tL^\infty_x}\|(w_x,l_x,E_t)\|_{L^2(x>z+2L_+/\scaleg)}
 +\int_0^{n-T}\!\int_{z+2L_+/\scaleg}^\infty J^2\,dx\,d\ell\right]\to0 .
\end{align*}

To compute the coefficients in \eqref{eq:late-right}, we take
\begin{align*}
 d&=-w/c(Q),\qquad \theta=\Theta(V/v)^{R/C_v},\qquad
 e^{q\phi/\tau}=1/v-\bg,\qquad E=0 .
\end{align*}
By \eqref{eq:neutral}, \eqref{eq:late-energy} and \eqref{eq:late-neutral}, we obtain on this curve
\begin{align*}
 \partial_{V|S}\mathcal E_Q&=-c^2(Q)d,\qquad
 \Pi_c-\Pi_c(Q)=P(v,S(Q))-P(Q),\\
 \mathcal E_Q-\frac{w^2}2
 &=C_v(\theta-\Theta)+G_{\bg}(v)-G_{\bg}(V)+P(Q)d\\
 &=\frac{c^2(Q)}2d^2-\frac{P_{vv}(Q)}6d^3+O(d^4).
\end{align*}
Applying Taylor's formula, we get
\begin{align}
 c(Q)(\Pi_c-\Pi_c(Q)-\partial_{V|S}\mathcal E_Q)
 &=\frac{P_{vv}(Q)}{2c(Q)}w^2+O(|w|^3),\notag\\
 -c(Q)\mathcal E_Q+w(\Pi_c-\Pi_c(Q))
 &=\frac{P_{vv}(Q)}{3c^2(Q)}w^3+O(w^4).
 \label{eq:late-cubic}
\end{align}
For general perturbations, completing the squares as in \eqref{eq:late-squares}
with $s$ replaced by $c(Q)$ and $F_Q=0$, we obtain
\begin{align*}
 c(Q)(\Pi_c-\Pi_c(Q)-\partial_{V|S}\mathcal E_Q)
 &\le\frac{P_{vv}(Q)}{2c(Q)}w^2
 +C(|w|\,|\mathbf{X}|+|\mathbf{X}|^2+|w|^3),\\
 -c(Q)\mathcal E_Q+w(\Pi_c-\Pi_c(Q))
 &\le-c_6|\mathbf{X}|^2+\frac{P_{vv}(Q)}{3c^2(Q)}w^3\\
 &\quad+C(|\mathbf{X}|w^2+|\mathbf{X}|^3+w^4),
\end{align*}
where we used \eqref{eq:late-cubic} and $\mathbf{X}=O(w^2)$ on the curve.
For $J>0$, Lemmas~\ref{thm:return} and~\ref{thm:profile} give
$-C\delta_S\le P_{vv}(Q)\le-c_7\delta_S$.
Applying Young's inequality, we have for $\epsilon>0$
\begin{align*}
 C|w|\,|\mathbf{X}|&\le\epsilon\delta_Sw^2+C_\epsilon|\mathbf{X}|^2/\delta_S,\\
 C|\mathbf{X}|w^2/\delta_S&\le\epsilon|\mathbf{X}|^2/\delta_S+C_\epsilon w^4/\delta_S .
\end{align*}
Choosing $\epsilon$ small and then $K_3$ large and using \eqref{eq:absolute}, we deduce that
\begin{align}
 &\left(1+\frac{K_3(V-v_r)}{\delta_S}\right)c(Q)(\Pi_c-\Pi_c(Q)-\partial_{V|S}\mathcal E_Q)
 +\frac{K_3}{\delta_S}[-c(Q)\mathcal E_Q+w(\Pi_c-\Pi_c(Q))]\notag\\
 &\qquad\le-c_8\left(\delta_S w^2+\frac{|\mathbf{X}|^2}{\delta_S}\right)
 +C\left(|w|^3+\frac{w^4}{\delta_S}\right)\qquad(J>0).
 \label{eq:late-downstream}
\end{align}
By Fubini's theorem and Lemma~\ref{thm:return}, we get
\begin{align}
 \int_0^{n-T}\!\int_{a_+t}^\infty\frac{J(b-\bg)^2}{\delta_S}\,dx\,d\ell
 &\lesssim\int_{a_+T}^\infty(b-\bg)^2\,dx\to0 .
 \label{eq:late-doping}
\end{align}
Applying the Cauchy--Schwarz inequality with \eqref{eq:phase-rate},
\eqref{eq:late-powers} and \eqref{eq:late-doping}, we obtain
\begin{align*}
 &\int_0^{n-T}\!\int_{a_+t}^\infty J|b-\bg|
 \left(|\state-Q|+\frac{|w\psi|}{\delta_S}\right)\,dx\,d\ell\\
 &\quad\lesssim\left\|\sqrt{J/\delta_S}(b-\bg)\right\|_{L^2}
 \left(\|\sqrt{\delta_S J}w\|_{L^2}
 +\|\sqrt{J/\delta_S}(|\mathbf{X}|+w^2)\|_{L^2}\right)\to0 .
\end{align*}

By \eqref{eq:regional-assumption} and \eqref{eq:late-der}, we have
$\mathcal G_Q\in L^1(\Omega_+)$ for finite $n$.
Multiplying \eqref{eq:late-outer} by $(\chi_+-\zeta_s)W_s$ and integrating by parts,
we obtain by \eqref{eq:late-right}, \eqref{eq:late-downstream} and \eqref{eq:late-powers}
\begin{align*}
 &\left[\int_{a_+t}^\infty(\chi_+-\zeta_s)W_s\mathcal E_Q\,dx\right]_T^n\\
 &\quad+c_9\int_0^{n-T}\!\int_{a_+t}^\infty
 \left[(\chi_+-\zeta_s)D_++J\left(\delta_Sw^2+\frac{|\mathbf{X}|^2}{\delta_S}\right)\right]\,dx\,d\ell\\
 &\le\int_0^{n-T}\!\int_{a_+t}^\infty\chi_+'(\mathcal G_Q-a_+\mathcal E_Q)\,dx\,d\ell+\epsilon_1\\
 &\quad+\int_0^{n-T}\!\int_{a_+t}^\infty W_s
 [(\chi_+-\zeta_s)qb_xw\psi-(\zeta_s)_t\mathcal E_Q-(\zeta_s)_x\mathcal G_Q]\,dx\,d\ell ,
\end{align*}
where we used $W_s=1$ on $\operatorname{supp}\chi_+'$ and $\chi_+-\zeta_s=1$ on $\{J>0\}$.
Adding \eqref{eq:late-mask} and using \eqref{eq:late-work},
\eqref{eq:late-energy}, \eqref{eq:phase-rate} and \eqref{eq:regional-total},
we obtain \eqref{eq:late-conclusion}.
\end{proof}

We now derive the \textit{a priori} estimates for \eqref{eq:regional-total}.
At $\switch$, we use $Q_+$ from Lemma~\ref{lem:scalar-slope} for the first
interval and from Lemma~\ref{thm:return} for the second.

\begin{lemma}\label{lem:apriori}
Under the assumptions of Theorem~\ref{thm:main}, every strong solution on $[0,N]$, $N\ge\entry$, satisfies
\eqref{eq:absolute} on $[\entry,N]$ as $\sizew\to0$ for fixed $b$.
There exist $\delta_0,\eta,\mathcal M_1,\mathcal M_2>0$, independent of $N$
and the ratios of the wave strengths, such that for $0<\sizew\le\delta_0$ we have
\begin{align}
 \sup_{\entry\le t\le N}\|\state(t)-\state_\infty\|_{L^\infty}
 &<\frac{\eta}{2},\label{eq:continuation-small}\\
 \sup_{\entry\le t\le\min\{N,\switch\}}L(t)
 +\int_\entry^{\min\{N,\switch\}}\mathcal D_0(t)\,dt
 &\le\frac{\mathcal M_1}{2},\notag\\
 \sup_{\switch\le t\le N}L(t)+\int_\switch^N\mathcal D_0(t)\,dt
 &\le\frac{\mathcal M_2}{2}\qquad(N\ge\switch).
 \label{eq:continuation-energy}
\end{align}
For a fixed upper bound on $\|b-\bg\|_{L^2}$, we can choose $\delta_*$
in \eqref{eq:background} uniformly for all sufficiently small $\bg\ge0$.
\end{lemma}

\begin{proof}
For a given $\bg\ge0$, we fix an upper bound for $\|b-\bg\|_{L^2}$.
By \eqref{eq:entry-ends}, we can take all five states in a compact neighborhood
of $Z_m$ in the domain of \eqref{eq:neutral} for sufficiently small $\sizew$.
For all sufficiently small $\bg\ge0$, we use the same neighborhood with
$\bg v\le1/2$ throughout. By \eqref{eq:neutral} and \eqref{eq:selection-curvature},
\begin{align*}
 1/v-\bg\ge&\;1/(2v),\qquad
 v^2c^2=\gamma R\theta+\frac{\tau}{1-\bg v}\ge\gamma R\theta+\tau .
\end{align*}
For $\mu=\mu(\theta)$ and $\varepsilon_*\le1$, \eqref{eq:mu-temperature}
and \eqref{eq:entry-viscosity} give uniform local bounds for $\mu,1/\mu,\mu'$
at fixed $\mu(\theta_-)$.

We take $M_0+1,V_0/2$ at both ends in Lemma~\ref{thm:equal}.
Since $\bg v_e\le1/2$ gives $r_e-\bg\ge r_e/2$, Lemmas~\ref{lem:equal-limits} and~\ref{thm:equal}
give a common amplitude threshold on this neighborhood.
By \eqref{eq:rh}, \eqref{eq:scales} and \eqref{eq:entry-ends},
we can fix the gaps between $\nu$ and the speeds in Lemma~\ref{thm:contact}
uniformly for small $\bg$.
Thus \eqref{eq:contact-linearized}, \eqref{eq:ci-remainder} and \eqref{eq:layer-map}
give a common threshold in Lemmas~\ref{lem:contact-inverse} and~\ref{thm:contact}.
Using \eqref{eq:joint-layer} and \eqref{eq:joint-poisson} in Lemma~\ref{lem:joint-columns},
we obtain the same uniformity as in Lemma~\ref{thm:joint}.

For general fixed $\bg$, the same estimates use the positive minimum of
$1/v-\bg$ on the chosen neighborhood.
We take $0<\delta_*\le1$ below all these thresholds, independently of $\|b_x\|_{L^1}$.
For fixed $b$, we then choose $\varepsilon_*>0$ as in Lemmas~\ref{thm:equal}
and~\ref{thm:entry} if $\mu=\mu(\theta)$.
We pass to the limit in \eqref{eq:joint-tail} with $b$ fixed.

By \eqref{eq:rh}, \eqref{eq:scales}, \eqref{eq:entry-ends} and Lemma~\ref{lem:geometry}, we have
\begin{align*}
 \sigma&\sim1, &
 |\theta^*-\theta_*|&\lesssim\min\{\sizew,\acurv\},\\
 \delta_S&\lesssim\acurv\lesssim1, &
 \gap&=\frac{\scaleg}{c(v^*,\theta^*)+\sigma}\sim\scaleg=\acurv\delta_S .
\end{align*}
We choose $a_\pm,\nu,a_0$ as in Lemmas~\ref{thm:contact} and~\ref{thm:return}
with $0<a_0<a_+$ and $2a_+<\sigma$.
We take the profile of Lemma~\ref{thm:profile} at $\bg$ and $k_0$ as in
Lemma~\ref{lem:scalar-derivatives}.
For each fixed $d_*>0$, \eqref{eq:wave-times} gives
\begin{align*}
 \frac{\switch}{\entry}
 &=\frac{d_*\sizew}{\scaleg\delta_S^4}\gtrsim d_*\sizew^{-4}>2,
 &\gap\switch&\sim d_*\delta_S^{-4}
\end{align*}
for sufficiently small $\sizew$.

We take $Q_0=\cent$ and $Q_-$ as in Lemmas~\ref{thm:contact} and~\ref{lem:scalar-slope}.
For $Z_m=\central$, we have $\state_s=\state_\infty$.
For $b\equiv0$, both stationary solutions are constant by Lemma~\ref{thm:layer}.
Thus \eqref{eq:entry-ends} yields
\begin{align}
 \|\state_s-\state_\infty\|_{L^\infty}
 +\|(Z_s-Z_\infty)_x\|_{L^2}&\le C\sizew .
 \label{eq:fixed-layer}
\end{align}

For the smooth step $\splice$, we have
\begin{align*}
 \underline v^{-1}-\bg&\sim1,\qquad
 \|(\underline v^{-1})_x\|_{L^2}
 +\|\underline v-(b+\underline v^{-1}-\bg)^{-1}\|_{L^2}
 \le C(1+\|b-\bg\|_{L^2}).
\end{align*}
Combining Lemma~\ref{thm:poisson} with \eqref{eq:entry-uniform}, we obtain
\begin{align*}
 \|\underline\phi-\tfrac{\tau}{q}\log(\underline v^{-1}-\bg)\|_{H^1}
 +\|\state(\entry)-(\splice,\tfrac{\tau}{q}\log(\underline v^{-1}-\bg),0)\|_{L^2}
 &\le C .
\end{align*}
By Lemmas~\ref{thm:layer} and~\ref{thm:contact} and \eqref{eq:entry-ends}, we obtain
\begin{align*}
 &\|\cent(\entry)-(\splice,\tfrac{\tau}{q}\log(\underline v^{-1}-\bg),0)\|_{L^2(\Omega_0(\entry))}
 \le C\|b-\bg\|_{L^2}+C\sizew\sqrt{\entry} .
\end{align*}
Using the end values of $\splice$ on $\Omega_\pm(\entry)$ and
Lemma~\ref{lem:scalar-slope}, we obtain $L(\entry)\le C$ independently of
$\kappa_0,d_*$ and the energy bounds.

We use the constants $C_1,C_2\ge1$ in \eqref{eq:regional-bound} on the two
intervals, respectively, with the smaller $c_0$ and the larger $C_0$ in \eqref{eq:side}.
By Lemmas~\ref{thm:scalar} and~\ref{thm:joint}, we can choose
$\mathcal M_1$ independently of $\kappa_0,d_*$ such that
\begin{align}
 4C_1(1+L(\entry))+4&<\mathcal M_1 .
 \label{eq:first-energy-choice}
\end{align}
For this $\mathcal M_1$, we fix $\kappa_0$ as in Lemma~\ref{lem:scalar-derivatives}.
In case \textup{(ii)} of the proof of Lemma~\ref{thm:transfer}, we choose
the bound in \eqref{eq:transfer-stop} before reducing $d_*$.
We take $d_*$ sufficiently small for Lemmas~\ref{lem:scalar-derivatives} and~\ref{thm:transfer} and then fix $\eta_0$
as in Lemmas~\ref{thm:return} and~\ref{thm:transfer}.

If \eqref{eq:absolute} and \eqref{eq:regional-assumption} hold on $[\entry,\switch]$
with $M=\mathcal M_1$, Lemma~\ref{thm:transfer} gives a center $z_T$
satisfying \eqref{eq:transfer-conclusion}.
We take $z(\switch)=z_T$ in \eqref{eq:phase-rule} with $k_p$ as in
Lemmas~\ref{lem:late-path} and~\ref{thm:late}.
Since $Q_0,Q_-$ remain unchanged, \eqref{eq:regional-total} and
\eqref{eq:transfer-conclusion} give, for the second interval,
\begin{align}
 L(\switch)&\le\mathcal M_1+
 \int_{\Omega_+(\switch)}|(\state-Q_+)(\switch,x)|^2\,dx
 \le\mathcal M_1+C .
 \label{eq:transfer-start}
\end{align}
By Lemmas~\ref{thm:transfer}, \ref{thm:scalar}, \ref{thm:late} and~\ref{thm:joint},
$C$ and $C_2$ are independent of $\mathcal M_2$. We choose
\begin{align}
 4C_2(1+\mathcal M_1+C)+4&<\mathcal M_2 .
 \label{eq:second-energy-choice}
\end{align}
We take $M=3(\mathcal M_1+\mathcal M_2)+1$ for the three regions in
Lemma~\ref{thm:entry} and choose $\eta>0$ sufficiently small for this $M$
and the positivity of $v,\theta$.

We assume \eqref{eq:regional-assumption} on $[s,n]$ with $M=\mathcal M_k$, where
\begin{align*}
 s&=\entry,\quad \entry\le n\le\min\{N,\switch\} &&(k=1),\\
 s&=\switch,\quad \switch\le n\le N &&(k=2).
\end{align*}
For $k=2$, we retain \eqref{eq:absolute} and \eqref{eq:regional-assumption}
on $[\entry,\switch]$ with $M=\mathcal M_1$.
By \eqref{eq:regional-total} and \eqref{eq:contact-residuals}, we obtain
\begin{align*}
 &\sup_{\entry\le t\le n}\sum_{j=0,\pm}\|Z-Z_j\|_{L^2(\Omega_j(t))}^2
 +\int_\entry^n\sum_{j=0,\pm}\|(u-U_j,\theta-\Theta_j)_x\|_{L^2(\Omega_j(t))}^2\,dt\\
 &\quad\le 3(\mathcal M_1+\mathcal M_2)
 +2\int_0^{n-\entry}\!\int_{\Omega_0(\entry+\ell)}|U_{c,x}(\entry+\ell,x)|^2\,dx\,d\ell\\
 &\quad\le 3(\mathcal M_1+\mathcal M_2)+C|\theta^*-\theta_*|^2 .
\end{align*}
Combining \eqref{eq:fixed-layer} with Lemma~\ref{thm:contact}, we have
\begin{align*}
 \sup_{t\ge\entry}\big(\|Z_c-Z_\infty\|_{L^\infty(\Omega_0(t))}
 +\|(Z_c-Z_\infty)_x\|_{L^2(\Omega_0(t))}\big)&\to0 .
\end{align*}
Lemma~\ref{lem:scalar-slope} gives the second bound in \eqref{eq:persistence}
and \eqref{eq:regional-slope} on the left for all $t$ and on the right up to $\switch$.
On the right for $k=2$, we use the preliminary estimates of Lemma~\ref{lem:late-path}.
Splitting $J$ at $\switch$ if necessary, we obtain \eqref{eq:persistence} on $[\entry,n]$.
Since \eqref{eq:regional-assumption} gives $\omega_{[\entry,n]}\le\eta$,
Lemma~\ref{thm:entry} yields \eqref{eq:absolute} on $[\entry,n]$ and hence
\begin{align*}
 \sup_{\entry\le t\le n}\|\state(t)-\state_\infty\|_{L^\infty}&<\frac{\eta}{2}
\end{align*}
for sufficiently small $\sizew$.

By Lemma~\ref{thm:scalar}, we obtain \eqref{eq:strip} and \eqref{eq:side}
for $i=\pm$ if $k=1$ and for $i=-$ if $k=2$.
For $k=2$, Lemma~\ref{lem:late-path} and \eqref{eq:late-conclusion}
give the same estimates for $i=+$.
Applying \eqref{eq:regional-bound} on $[s,r]$ and using
\eqref{eq:first-energy-choice}, \eqref{eq:transfer-start} and
\eqref{eq:second-energy-choice}, we obtain
\begin{align*}
 \sup_{s\le r\le n}L(r)+\int_s^n\mathcal D_0(t)\,dt
 &\le 2\sup_{s\le r\le n}\left(L(r)+\int_s^r\mathcal D_0(t)\,dt\right)\\
 &\le 2C_k(1+L(s))+2\epsilon_1<\frac{\mathcal M_k}{2}.
\end{align*}
If no uniform $\delta_0$ existed for this fixed $b$, we could choose a sequence $\sizew\to0$
violating this improvement on one of the two intervals.
Along a subsequence, $\acurv/\delta_S\to\infty$ or $\acurv/\delta_S$ remains bounded.
In the second case Lemma~\ref{thm:transfer} supplies \eqref{eq:windows}
at $\switch$ for Lemma~\ref{thm:late} whenever $k=2$.
In both cases the preceding estimate gives a contradiction.
Thus $\delta_0$ is independent of $n$ and the ratios of the wave strengths.

By Lemmas~\ref{thm:local}, \ref{thm:contact}, \ref{lem:scalar-slope}
and~\ref{lem:late-path}, both left-hand sides of \eqref{eq:regional-assumption}
are continuous in $n$ on each interval. We use \eqref{eq:scalar-slope-bound}
and \eqref{eq:phase-rate} for the local integrability of $R_\pm$.
Lemma~\ref{thm:entry} and \eqref{eq:first-energy-choice} give
\begin{align*}
 \|\state(\entry)-\state_\infty\|_{L^\infty}&<\frac{\eta}{2},
 &L(\entry)&<\frac{\mathcal M_1}{2}.
\end{align*}
By continuity, we obtain the estimates up to $\min\{N,\switch\}$.
If $N\ge\switch$, \eqref{eq:transfer-start} and \eqref{eq:second-energy-choice}
give $L(\switch)<\mathcal M_2/2$ for the second interval.
Applying the same argument on $[\switch,N]$, we obtain
\eqref{eq:absolute}, \eqref{eq:continuation-small} and \eqref{eq:continuation-energy}.
\end{proof}

\section{Proof of the main theorem}\label{sec:proof}

We first prove global existence and then establish \eqref{eq:whole-line}.

\begin{lemma}\label{thm:continuation}
Under the assumptions of Theorem~\ref{thm:main}, there exists $\delta_0>0$
such that, for $0<\sizew\le\delta_0$, the Cauchy problem
\eqref{eq:nsp}, \eqref{eq:cauchy} admits a unique global strong solution
satisfying \eqref{eq:strong} for every $T>0$ and \eqref{eq:positive-bounds}.
For fixed $b$, the solution satisfies \eqref{eq:continuation-small},
\eqref{eq:continuation-energy} and, as $\sizew\to0$, \eqref{eq:absolute}
on $[\entry,N]$, uniformly in $N\ge\entry$.
\end{lemma}

\begin{proof}
By Lemmas~\ref{thm:local} and~\ref{thm:entry}, the maximal existence time
$t_f$ satisfies $t_f\ge2\entry$.
For fixed $b$, we choose $\delta_0$ as in Lemmas~\ref{thm:entry} and~\ref{lem:apriori},
independently of $N$ and the ratios of the wave strengths.
For every $\entry\le N<t_f$, we obtain \eqref{eq:absolute},
\eqref{eq:continuation-small} and \eqref{eq:continuation-energy}
with bounds independent of $N$.
By Lemma~\ref{thm:layer}, \eqref{eq:absolute} and \eqref{eq:continuation-small}, we have
\begin{align*}
 \sup_{\entry\le t\le N}\left(\|(v_x,u_x,\theta_x)(t)\|_{L^2}
 +\|(1/v,1/\theta)(t)\|_{L^\infty}\right)&\le C .
\end{align*}
We divide $[\entry,N]$ into at most $1+N-\entry$ intervals of length at most one.
Using $\eqref{eq:nsp}_1$ and \eqref{eq:absolute} on each interval, we obtain
\begin{align*}
 \int_\entry^N\|(v_t,u_t,\theta_t)(t)\|_{L^2}^2\,dt
 &=\int_\entry^N\|(u_x,u_t,\theta_t)(t)\|_{L^2}^2\,dt
 \le C(1+N-\entry).
\end{align*}
Integrating in time and using the Cauchy--Schwarz inequality
and \eqref{eq:entry-uniform}, we get
\begin{align*}
 &\sup_{\entry\le t\le N}
 \|(v-\underline v,u-\underline u,\theta-\underline\theta)(t)\|_{L^2}\\
 &\quad\le\|(v-\underline v,u-\underline u,\theta-\underline\theta)(\entry)\|_{L^2}
 +\sqrt{N-\entry}\left(\int_\entry^N\|(v_t,u_t,\theta_t)(t)\|_{L^2}^2\,dt\right)^{1/2}\\
 &\quad\le C(1+N-\entry).
\end{align*}
If $t_f<\infty$, then by \eqref{eq:entry-uniform} and
$\partial_x\splice\in L^2$, we have
\begin{align*}
 \sup_{0\le t<t_f}\left(
 \|(v-\underline v,u-\underline u,\theta-\underline\theta)(t)\|_{H^1}
 +\|(1/v,1/\theta)(t)\|_{L^\infty}\right)&<\infty .
\end{align*}
By \eqref{eq:local-continuation}, we conclude that $t_f=\infty$.

Lemma~\ref{thm:local} gives uniqueness, \eqref{eq:strong} and the
far-field conditions in \eqref{eq:cauchy}.
Applying the Sobolev inequality to \eqref{eq:entry-uniform} and using
\eqref{eq:continuation-small} for $t\ge\entry$, we obtain
\eqref{eq:positive-bounds} and a uniform bound for $u$.
\end{proof}

We next estimate the specific volume and the potential in terms of
$\chem=q\phi-R\theta\log v$ and $\theta$.

\begin{lemma}\label{lem:limits-separation}
We take $b$ as in Theorem~\ref{thm:main} and assume that $v,V,\theta,\Theta$
are bounded above and away from zero. We also assume that $(\phi,E)$ and $(\Phi,F_V)$
are bounded pairs satisfying the two differential equations in \eqref{eq:poisson-pair}
for $v$ and $V$, respectively, with $F_V\in L^2(\RR)$. Then we have
\begin{align}\label{eq:volume-potential}
 \|(v-V,\phi-\Phi)\|_{L^\infty}
 \le C\|(q(\phi-\Phi)-R(\theta\log v-\Theta\log V),\theta-\Theta)\|_{L^\infty}.
\end{align}
\end{lemma}

\begin{proof}
We set $\psi=\phi-\Phi$, $f=E-F_V$ and
$\eta=\|(q(\phi-\Phi)-R(\theta\log v-\Theta\log V),\theta-\Theta)\|_{L^\infty}$.
By the mean value theorem, we obtain
\begin{align*}
 v-V&=A\psi+r,\qquad
 A=\frac q{R\theta}\int_0^1
 \exp\left(\frac{q(\Phi+s\psi)-\chem}{R\theta}\right)ds\sim1,\\
 r&=\exp\left(\frac{q\Phi-\chem}{R\theta}\right)
       -V,\qquad
 |r|\le C\eta,\qquad
 a=\int_0^1\tfrac q\tau e^{q(\Phi+s\psi)/\tau}\,ds\sim1 .
\end{align*}
\eqref{eq:poisson-pair} yields
\begin{align}\label{eq:separation-system}
 \begin{aligned}
 \psi_x&=vf+AF_V\psi+rF_V,\\
 (\varepsilon/q)f_x
 &=\big((e^{q\phi/\tau}+b)A+Va\big)\psi+(e^{q\phi/\tau}+b)r .
 \end{aligned}
\end{align}
For $y\in\RR$ and $\alpha_0>0$, we define the weight and estimate the integral in its exponent as follows.
\begin{align*}
 \omega_y(x)&=\exp\left(-\alpha_0|x-y|-\int_y^x (A F_V)(x')\,dx'\right),\\
 \left|\int_y^x (A F_V)(x')\,dx'\right|
 &\le C\|F_V\|_{L^2}|x-y|^{1/2}
 \le \frac{\alpha_0}2|x-y|+C_{\alpha_0}.
\end{align*}
The bound on the integral gives $\|\omega_y\|_{L^1}+\|\omega_y\|_{L^\infty}\le C$ and
$\inf_{|x-y|\le1}\omega_y(x)\ge c>0$ uniformly in $y$.
Since $\omega_y\psi f\to0$ as $x\to\pm\infty$, we integrate $(\omega_y\psi f)_x$ over $\RR$ and use
\eqref{eq:separation-system} to obtain
\begin{align*}
 &\int\omega_y\left[v f^2+
 \frac q\varepsilon\big((e^{q\phi/\tau}+b)A+Va\big)\psi^2\right]dx\\
 &\quad\le\int\omega_y\left(\alpha_0|\psi f|
       +C\eta(|F_V f|+|\psi|)\right)dx .
\end{align*}
For sufficiently small $\alpha_0$, Young's inequality yields
\begin{align*}
 \int\omega_y(\psi^2+f^2)\,dx
 &\le C\eta^2\int\omega_y(1+F_V^2)\,dx\le C\eta^2 .
\end{align*}
Combining \eqref{eq:separation-system} with the Sobolev inequality, we obtain
\begin{align*}
 \|(\psi,f)\|_{H^1(y-1,y+1)}&\le C\eta,\qquad
 \|\psi\|_{L^\infty}+\|v-V\|_{L^\infty}\le C\eta .
\end{align*}
In these estimates, $C$ depends only on the physical constants, the bounds on
$v,V,\theta,\Theta$ and upper bounds on $\|(\phi,\Phi,b)\|_{L^\infty}$
and $\|F_V\|_{L^2}$.
\end{proof}

We now use Lemmas~\ref{thm:continuation} and \ref{lem:limits-separation}
to establish the large-time behavior of the solution.

\begin{lemma}\label{thm:limit}
We write $\state$ for the solution in Lemma~\ref{thm:continuation} and
$\state_s=(Z_s,\phi_s,F_s)$ for the stationary solution at $\central$.
For each fixed wave pattern, there exists $X\in C^1([0,\infty))$
with $X(0)=0$ such that $z=\sigma t+X(t)$ satisfies
\eqref{eq:phase-rule} for $t\ge\switch$ and the following limits hold as $t\to\infty$.
\begin{align}
 \dot X(t)\to0,\qquad X(t)/t\to0 ,\label{eq:limit}
\end{align}
\begin{align}
 \begin{aligned}
 &\|Z-\fan\|_{L^\infty(\Omega_-)}
 +\|Z-\contact(x/\sqrt t)-Z_s+\central\|_{L^\infty(\Omega_0)}\\
 &\qquad+\|Z-\shock(\cdot-z)\|_{L^\infty(\Omega_+)}\to0 .
 \end{aligned}\label{eq:sector-limits}
\end{align}
For all sufficiently large $t$, we have $1/v>\bg$ on $\RR$. Moreover, as time tends to infinity, we obtain
\begin{align}\label{eq:voltage-split}
 \big\|\phi-\tfrac{\tau}{q}\log(1/v-\bg)-(\phi_s-\tfrac{\tau}{q}\log(1/V_s-\bg))-
       (\phi^S-\tfrac{\tau}{q}\log(1/v^S-\bg))(\cdot-z)\big\|_{L^\infty}\to0 .
\end{align}
\end{lemma}

\begin{proof}
Throughout this proof, $C$ may depend on the fixed wave pattern, in particular on $\gap$ and $\acurv$.
Lemma~\ref{thm:continuation}, \eqref{eq:regional-total} and
\eqref{eq:phase-rate} give
\begin{align}\label{eq:total-late}
 \sup_{t\ge\switch} L(t)+\int_\switch^\infty\mathcal D_0\,dt<\infty,\qquad
 \delta_S\int_\switch^\infty f^2\,dt\le\int_\switch^\infty R_+\,dt<\infty .
\end{align}
By \eqref{eq:transfer-start}, \eqref{eq:phase-rule} and
Lemmas~\ref{thm:return} and \ref{lem:late-path}, we obtain
\begin{align*}
 s&\to\sigma,\qquad |f|\le\sigma/2,\qquad z'=s+f\sim1,\\
 \left|\frac{z(t)}t-\sigma\right|
 &\le\frac{|z(\switch)-\sigma \switch|}t+\frac1t\int_\switch^t|s(r)-\sigma|\,dr
 +\frac1{\sqrt t}\|f\|_{L^2(\switch,\infty)}\to0 .
\end{align*}
We set $X(t)=z(t)-\sigma t$ for $t\ge \switch$ and
\begin{align*}
 X(t)=\frac{t(2\switch-t)}{\switch^2}X(\switch)+\frac{t(t-\switch)}{\switch}\dot X(\switch)
 \qquad (0\le t<\switch).
\end{align*}
This construction ensures that $X\in C^1([0,\infty))$ and $X(0)=0$. In \eqref{eq:asymright}, we use the notation
\begin{align*}
 Q_{\delta_S}=(\shock,\phi^S,F^S),\qquad F^S=(\phi^S)'/v^S .
\end{align*}

We first show that for any $l>0$,
\begin{align}\label{eq:limits-core}
 \sup_{|x-z(t)|\le l}|\state-Q_{\delta_S}(x-z(t))|\to0 .
\end{align}
Since $\scaleg=(c(v^*,\theta^*)+\sigma)\gap$ and $2a_+<\sigma$,
Lemmas~\ref{lem:taper}, \ref{thm:return} and \ref{thm:profile} give
\begin{align*}
 \frac{L_\pm}{\scaleg}&\to\infty,\qquad
 \frac{L_\pm}{\scaleg t}\to0,\qquad z-a_+t\to\infty,\\
 (Q_+,K)(t,z(t)+\xi)&\to(Q_{\delta_S},(v^S)')(\xi)
 \quad\text{uniformly for }|\xi|\le l+1 .
\end{align*}
As $(v^S)'>0$, we have $K\ge c_{l}>0$ there for large $t$.
\eqref{eq:phase-rate} and \eqref{eq:total-late} yield
\begin{align}\label{eq:shock-average}
 \int_0^1\!\int_{|\xi|\le l+1}
 |\state(t+\ell,z(t+\ell)+\xi)-Q_{\delta_S}(\xi)|^2\,d\xi\,d\ell
 &\le C\int_t^{t+1}R_+\,dr+\epsilon_1\to0 .
\end{align}
For $w=1/\underline v-\bg$ we have $w_x\in L^2$ and
$|v-(b+w)^{-1}|\le |v-\underline v|+C|b-\bg|$.
By \eqref{eq:strong}, Lemma~\ref{thm:poisson}\,\ref{itm:poisson-derivative}
and \eqref{eq:layers-linear}, we obtain
\begin{align}\label{eq:time-electric}
 \begin{aligned}
 (\phi_t)_x&=vE_t+u_x E,\\
  (\varepsilon/q)(E_t)_x&=\tfrac{qv}{\tau}e^{q\phi/\tau}\phi_t+u_x(e^{q\phi/\tau}+b),\\
 \|(\phi_t,E_t)\|_{H^1}&\le C\|u_x\|_{L^2}\le C .
 \end{aligned}
\end{align}
Using $v_t=u_x$ together with \eqref{eq:absolute}, \eqref{eq:fixed-layer} and
\eqref{eq:layers-line}, we obtain, for $0<d\le1$,
\begin{align*}
 \|\state_x(t)\|_{L^2}+\|\state_t\|_{L^2([t,t+1]\times\RR)}&\le C,\\
 \|\state(t+d,z(t+d)+\cdot)-\state(t,z(t)+\cdot)\|_{L^2}
 &\le C(\sqrt d+d),\\
 |\state(t+d,z(t+d)+\xi)-\state(t,z(t)+\xi')|
 &\le C(d^{1/4}+|\xi-\xi'|^{1/2}).
\end{align*}
Thus \eqref{eq:shock-average} implies \eqref{eq:limits-core} by uniform continuity.
Moreover, $K\ge0$ and $\int K\,dx=j\to\delta_S$ imply
\begin{align*}
 \lim_{t\to\infty}\int_{|x-z|>l}K\,dx
 &=\delta_S-\int_{-l}^{l}(v^S)'\,d\xi\to0\quad(l\to\infty),\\
 \left|\int K(u-U_+)\,dx\right|
 &\le j\sup_{|x-z|\le l}|u-U_+|+C\int_{|x-z|>l}K\,dx .
\end{align*}
Letting $t\to\infty$ and then $l\to\infty$ in \eqref{eq:phase-rule}
gives $f\to0$. Thus we obtain $\dot X=z'-\sigma=s-\sigma+f\to0$. This proves \eqref{eq:limit}.
Similarly, since $b(+\infty)=\bg$, for any continuous function $A$
and $g_0\in L^2(\RR)$, we have
\begin{align}\label{eq:shock-product}
 \|(A(\state,b)-A(Q_{\delta_S}(\cdot-z),\bg))g_0(\cdot-z)\|_{L^2}\to0 .
\end{align}

We use $Z_-=(V_-,U_-,\Theta_-)$ and $Z_{e,+}$ to denote the first three components of $Q_-$
in \eqref{eq:scalar} and $Q_{\delta_S}(x-z)+\chi(z-x)\mathcal R$
in \eqref{eq:asymright}, respectively. For $y_\pm$ as in \eqref{eq:sectors}, we set
\begin{align*}
 (V,U,\Theta)=
 \begin{cases}
 Z_c,&x\in\Omega_0,\\
 (1-\chi(y_-))Z_c(t,-a_-t)+\chi(y_-)Z_-,&x<-a_-t,\\
 (1-\chi(y_+))Z_c(t,a_+t)+\chi(y_+)Z_{e,+},&x>a_+t .
 \end{cases}
\end{align*}
We claim that for some $t_2\ge \switch$,
\begin{align}\label{eq:limits-shape}
 \begin{aligned}
 &\sup_{t\ge t_2}\big(\|Z-(V,U,\Theta)\|_{L^2}+\|(V,U,\Theta)_x\|_{L^2}\big)<\infty,\\
  &\|(V,U,\Theta)_x-Z_s'-\shock'(\cdot-z)\|_{L^2}\to0,\\
 &(V,U,\Theta)(t,\cdot)\to Z_s,\qquad (V,U,\Theta)(t,z(t)+\cdot)\to \shock
       \quad\text{locally uniformly}.
 \end{aligned}
\end{align}
In the variable $r=-x$, we use \eqref{eq:wave-pattern}, \eqref{eq:scalar} and $du=c\,dv$ to obtain
\begin{align*}
 -U_-=-u_*+\frac{v_*-v_-}{\delta_R}W,\qquad
 W_\infty=\frac{v_*-v_-}{\delta_R}(u_*-u_-)>0 .
\end{align*}
Since $c$ is strictly increasing from $c(v_*,\theta_*)$ to $c(v_-,\theta_-)$
on $[0,W_\infty]$, we have
\begin{align*}
 \int_0^{W_\infty}\chi_{\{r\ge tc(\zeta_1)\}}\,d\zeta_1
 =
 \begin{cases}
 0 & r/t\le c(v_*,\theta_*),\\
 c^{-1}(r/t) & c(v_*,\theta_*)<r/t<c(v_-,\theta_-),\\
 W_\infty & r/t\ge c(v_-,\theta_-) .
 \end{cases}
\end{align*}
Combining \eqref{eq:fan} and the identity $V_U=-1/c$ in the variable $r=-x$ with Lemmas~\ref{thm:scalar} and \ref{thm:contact}, we obtain
\begin{align*}
 \|Z_- -\fan\|_{L^\infty(\Omega_-)}
 +\|(Z_-)_x\|_{L^2(\Omega_-)}&\to0,\\
 \|Z_c-\contact(x/\sqrt t)-Z_s+\central\|_{L^\infty(\Omega_0)}
 +\|(Z_c)_x-Z_s'\|_{L^2(\Omega_0)}&\to0 .
\end{align*}
For $a_+t\le x\le z(t)$ and large $t$, we have
\begin{align*}
 t-\frac{x}{c(v^*,\theta^*)}&\ge\frac{\gap t}{2c(v^*,\theta^*)},\qquad
 \frac{\sigma_0(t+x/c(v^*,\theta^*))}{1+\sigma/c(v^*,\theta^*)}
 \sim\frac{\sigma_0 x}{\sigma}\sim t .
\end{align*}
Combining \eqref{eq:signals} with Lemma~\ref{thm:contact}, we obtain
\begin{align*}
 \|\mathcal R\|_{L^\infty(a_+t,z)}+t\|\mathcal R_x\|_{L^\infty(a_+t,z)}
 &\le Ct^{-1/4},\\
 \|Z_{e,+}-\shock(\cdot-z)\|_{L^\infty(\Omega_+)}
 +\|(Z_{e,+})_x-\shock'(\cdot-z)\|_{L^2(\Omega_+)}
 &\le C(t^{-1/4}+t^{-3/4}) .
\end{align*}
We apply \eqref{eq:thermal} and \eqref{eq:shock-intro}, taking into account that
$a_-+1/t<c(v_*,\theta_*)$, $a_+t+1-z\to-\infty$ and
$Z_s(\pm\infty)=\central$. This gives
\begin{align*}
 &|Z_c(t,-a_-t)-\firstmiddle|+\sup_{0\le y_-\le1}|Z_- -\firstmiddle|\to0,\\
 &|Z_c(t,a_+t)-\secondmiddle|+\sup_{0\le y_+\le1}|Z_{e,+}-\secondmiddle|\to0,\\
 &\|(Z_-)_x\|_{L^2(0<y_-<1)}
 +\|(Z_{e,+})_x\|_{L^2(0<y_+<1)}\to0,\\
 &(V,U,\Theta)_x=
 \begin{cases}
 \chi(y_-)(Z_-)_x-\chi'(y_-)(Z_- -Z_c(t,-a_-t)),&0<y_-<1,\\
 \chi(y_+)(Z_{e,+})_x+\chi'(y_+)(Z_{e,+}-Z_c(t,a_+t)),&0<y_+<1.
 \end{cases}
\end{align*}
Thus \eqref{eq:sector-limits} holds with $Z$ replaced by $(V,U,\Theta)$.
We combine \eqref{eq:asymright} and \eqref{eq:total-late} with the decay estimate
\begin{align*}
 \|Z_s'\|_{L^2(\Omega_-\cup\Omega_+)}
 +\|\shock'(\cdot-z)\|_{L^2(\Omega_-\cup\Omega_0)}\to0 ,
\end{align*}
which yields \eqref{eq:limits-shape}.

By \eqref{eq:neutral} and Lemmas~\ref{thm:layer} and \ref{thm:profile},
we obtain the following bounds for sufficiently small $\amp,\sizew$ and sufficiently large $t_2$.
\begin{align*}
 V\sim\Theta\sim1,\quad w=1/V-\bg&\sim1,\qquad
 (V,U,\Theta)(t,\pm\infty)=(v_\pm,u_\pm,\theta_\pm),\\
 \|w_x\|_{L^2}+\|V-(b+w)^{-1}\|_{L^2}+\|v-(b+w)^{-1}\|_{L^2}
 &\le C(1+\|Z-(V,U,\Theta)\|_{L^2}+\|b-\bg\|_{L^2}).
\end{align*}
We choose $(\Phi,F_Q)$ to satisfy \eqref{eq:poisson-pair} for $V$ and set
$Q=(V,U,\Theta,\Phi,F_Q)$ as in \eqref{eq:regional-energy}.
Lemma~\ref{thm:poisson}, \eqref{eq:absolute} and \eqref{eq:limits-shape} give
\begin{align}\label{eq:limits-bounds}
 \sup_{t\ge t_2}\big(\|Z-(V,U,\Theta)\|_{H^1}
 +\|(\phi-\tfrac{\tau}{q}\log(1/V-\bg),\Phi-\tfrac{\tau}{q}\log(1/V-\bg),E,F_Q)\|_{H^1}\big)<\infty .
\end{align}

For the shock in \eqref{eq:shock-intro}, we set
\begin{align*}
 (\tilde v,\tilde u,\zeta)(t,x)=Z(t,x)-\shock(x-z(t)).
\end{align*}
Since $u_s'=\theta_s'=0$, we combine \eqref{eq:regional-total},
\eqref{eq:asymright}, \eqref{eq:limits-shape} and \eqref{eq:total-late} to obtain
\begin{align}\label{eq:unit-gradient}
 \int_t^{t+1}\|(\tilde u_x,\zeta_x)(r)\|_{L^2}^2\,dr
 &\le C\int_t^{t+1}\mathcal D_0\,dr+\epsilon_1\to0 .
\end{align}
\eqref{eq:nsp} yields
\begin{align*}
 \tilde u_t-\frac{\mu}{v}\tilde u_{xx}
 &=\frac{\mu}{v}(u^S)''(x-z)+z'(u^S)'(x-z)
 +\left(\frac{\mu}{v}\right)_xu_x-p_x-qE,\\
 C_v\zeta_t-\frac{\kappa}{v}\zeta_{xx}
 &=\frac{\kappa}{v}(\theta^S)''(x-z)+C_vz'(\theta^S)'(x-z)\\
 &\quad+\left(\frac{\kappa}{v}\right)_x\theta_x+
 \left(\frac{\mu}{v}u_x-p\right)u_x .
\end{align*}
Lemma~\ref{thm:profile}, \eqref{eq:limits-bounds} and \eqref{eq:layers-line} give
\begin{align*}
 &\left\|\tilde u_t-\frac{\mu}{v}\tilde u_{xx}\right\|_{L^2}^2
 +\left\|C_v\zeta_t-\frac{\kappa}{v}\zeta_{xx}\right\|_{L^2}^2\\
 &\quad\le C(1+\|(u_x,\theta_x)\|_{L^\infty}^2)
 \le C(1+\|(u_{xx},\theta_{xx})\|_{L^2}) .
\end{align*}
Multiplying the two equations by $-\tilde u_{xx}$ and $-\zeta_{xx}$, respectively, and integrating over $\RR$, we obtain
\begin{align*}
 &\frac{d}{dt}\left(\|\tilde u_x\|_{L^2}^2+C_v\|\zeta_x\|_{L^2}^2\right)
 +c\|(\tilde u_{xx},\zeta_{xx})\|_{L^2}^2
 \le C(1+\|(u_{xx},\theta_{xx})\|_{L^2}) .
\end{align*}
This follows by smooth approximation in $x$ since
$(\tilde u_t,\zeta_t,\tilde u_{xx},\zeta_{xx})\in L^2([\switch,n]\times\RR)$ and
$(\tilde u_x,\zeta_x)\in C([\switch,n];L^2)$ for each $n>\switch$.
By \eqref{eq:absolute}, for $0<d\le1$ and $t\ge\switch+1$, we obtain
\begin{align*}
 \|(\tilde u_x,\zeta_x)(t)\|_{L^2}^2
 &\le\frac C d\int_{t-d}^t\|(\tilde u_x,\zeta_x)(r)\|_{L^2}^2\,dr+C\sqrt d .
\end{align*}
We first take $t\to\infty$ and then $d\to0$. Combining \eqref{eq:unit-gradient},
\eqref{eq:limits-shape}, \eqref{eq:limits-bounds} and \eqref{eq:layers-line}, we obtain
\begin{align}\label{eq:limits-parabolic}
 \|(\tilde u_x,\zeta_x)\|_{L^2}\to0,\qquad
 \|(u-U,\theta-\Theta)\|_{L^\infty}\to0 .
\end{align}

For fixed $L_1>0$, we next show that
\begin{align}\label{eq:limits-increments}
 \begin{aligned}
 \sup_{0\le s_1\le L_1}\big(&\|\tilde u(t+s_1)-\tilde u(t)\|_{L^2}\\
 &+\|E(t+s_1)-F^S(\cdot-z(t+s_1))-E(t)+F^S(\cdot-z(t))\|_{L^2}\big)\to0 .
 \end{aligned}
\end{align}
By \eqref{eq:time-electric} and $-\sigma(v^S)'=(u^S)'$,
$(\phi_t,E_t)+\sigma((\phi^S)',(F^S)')(x-z)$
satisfies \eqref{eq:poisson-response} with $a=\tfrac q\tau e^{q\phi/\tau}$ and
\begin{align*}
 h_1&=\tilde u_x E+(u^S)'(x-z)(E-F^S(x-z))
 -\sigma\tilde v(F^S)'(x-z),\\
 h_2&=\tilde u_x(e^{q\phi/\tau}+b)
 +(u^S)'(x-z)(e^{q\phi/\tau}+b-e^{q\phi^S(x-z)/\tau}-\bg)\\
 &\quad-\sigma(\tfrac{qv}{\tau}e^{q\phi/\tau}-v^S(x-z)\tfrac q\tau e^{q\phi^S(x-z)/\tau})(\phi^S)'(x-z) .
\end{align*}
By Lemma~\ref{thm:poisson}\,\ref{itm:poisson-inverse}, \eqref{eq:layers-linear}, \eqref{eq:shock-product},
\eqref{eq:limits-parabolic} and \eqref{eq:limit}, we obtain
\begin{align*}
 \|E_t+z'(F^S)'(\cdot-z)\|_{L^2}
 &\le C\|(h_1,h_2)\|_{L^2}+|z'-\sigma|\|(F^S)'\|_{L^2}\to0 .
\end{align*}

\eqref{eq:momentum-stress},
\eqref{eq:neutral} and \eqref{eq:limits-bounds} yield
\begin{align*}
 \tilde u_t&=\partial_x\left(\frac{\mu u_x}{v}-\Pi_c+P(V,\Theta)\right)
 -\partial_xP(V,\Theta)-q(b-\bg)\phi_x+z'(u^S)'(x-z),\\
 &\left\|\frac{\mu u_x}{v}-\Pi_c+P(V,\Theta)\right\|_{L^2}+\|(b-\bg)\phi_x\|_{L^1}\lesssim1 .
\end{align*}
For any $C^1$ function $A$ of $Z$, and in particular for $A=P$,
the chain rule, \eqref{eq:limits-shape}
and the dominated convergence theorem give
\begin{align}\label{eq:split-gradient}
 \|\partial_x A(V,U,\Theta)-(A(Z_s))'-(A(\shock))'(\cdot-z)\|_{L^2}\to0 .
\end{align}
We use $A_k g_0=k^{-1}\varrho(\cdot/k)*g_0$ as in Section~\ref{sec:apriori}.
For fixed $k\ge1$, \eqref{eq:limits-parabolic} implies
\begin{align*}
 &\sup_{0\le s_1\le L_1}\|(\tilde u(t+s_1)-\tilde u(t))-A_k(\tilde u(t+s_1)-\tilde u(t))\|_{L^2}\\
 &\quad\le Ck\sup_{0\le s_1\le L_1}\|\tilde u_x(t+s_1)-\tilde u_x(t)\|_{L^2}\to0 .
\end{align*}
Using \eqref{eq:split-gradient} and Young's inequality, we integrate in time to obtain
\begin{align*}
 &\limsup_{t\to\infty}\sup_{0\le s_1\le L_1}\|A_k(\tilde u(t+s_1)-\tilde u(t))\|_{L^2}\\
 &\quad\le C L_1\left(k^{-1}\|\varrho'\|_{L^1}+k^{-1/2}\|\varrho\|_{L^2}
 +\|A_k((P(V_s,\theta_s))',(P(v^S,\theta^S))',(u^S)')\|_{L^2}\right),\\
 &\|A_k g_0\|_{L^2}
 \le \|g_0\|_{L^2(|x|>l)}+k^{-1/2}\|\varrho\|_{L^2}\|g_0\|_{L^1(|x|\le l)} .
\end{align*}
Letting $k\to\infty$ and then $l\to\infty$ proves \eqref{eq:limits-increments}.
By \eqref{eq:layers-line}, we obtain $\sup_{0\le s_1\le L_1}\|\tilde u(t+s_1)-\tilde u(t)\|_{L^\infty}\to0$.

We set
\begin{align*}
 m&=\begin{cases}1,&\mu=\mu(v),\\ 1/\mu(\theta),&\mu=\mu(\theta),\end{cases}
 & B&=m\mu\,\frac{v_x}{v},&
 \lambda_v&=\frac{R\theta}{\mu v}\ge\lambda_0>0 .
\end{align*}
\eqref{eq:nsp} yields
\begin{align*}
 B_t&=
 \begin{cases}
 \partial_x\partial_t\displaystyle\int_1^v\frac{\mu(y)}{y}\,dy
 =\left(\frac{\mu u_x}{v}\right)_x,&\mu=\mu(v),\\
 \left(\frac{u_x}{v}\right)_x
 =\frac1{\mu(\theta)}\left(\frac{\mu u_x}{v}\right)_x
 -\frac{\mu'(\theta)\theta_xu_x}{\mu(\theta)v},&\mu=\mu(\theta),
 \end{cases}\\
 m p_x&=\frac{mR\theta_x}{v}-\lambda_vB,\\
 B_t+\lambda_v B&=m u_t+qm E+\frac{m R\theta_x}{v}
 +m_x\frac{\mu u_x}{v}.
\end{align*}
For the profile $Q_{\delta_S}$, we define the corresponding quantity
\begin{align*}
 B^S=\begin{cases}
 \mu(v^S)(v^S)'/v^S,&\mu=\mu(v),\\
 (v^S)'/v^S,&\mu=\mu(\theta).
 \end{cases}
\end{align*}
To isolate the contribution of the electric field, we set
\begin{align*}
 D(t,x)&=\frac{qm(t,x)}{\lambda_v(t,x)}\big(E(t,x)-F^S(x-z(t))\big).
\end{align*}
Subtracting the corresponding equations, we obtain
\begin{align}\label{eq:limits-damping}
 \begin{aligned}
 (\partial_t+\lambda_v)(B-B^S(x-z))
 &=m\tilde u_t+\lambda_v D+r_1,\\
 \|r_1\|_{L^2([t,t+L_1]\times\RR)}&\to0 .
 \end{aligned}
\end{align}
Indeed, \eqref{eq:limit}, \eqref{eq:shock-product} and \eqref{eq:limits-parabolic} yield
\begin{align*}
 \|r_1\|_{L^2}
 &\le C|z'-\sigma|\|((B^S)',(u^S)')\|_{L^2}
 +C\|\zeta_x\|_{L^2}\\
 &\quad+C\|\theta_x\|_{L^2}\|\tilde u_x\|_{L^\infty}
 +C\|(u^S)'\|_{L^\infty}\|\zeta_x\|_{L^2}+\epsilon_1 .
\end{align*}
In this calculation, we used the identity
\begin{align*}
 \theta_xu_x-(\theta^S)'(x-z)(u^S)'(x-z)
 &=\theta_x\tilde u_x+\zeta_x(u^S)'(x-z).
\end{align*}
Moreover, combining \eqref{eq:absolute} with \eqref{eq:layers-line}, we obtain
\begin{align*}
 \int_t^{t+L_1}\|\tilde u_x\|_{L^\infty}^2\,dr
 \le 2\sup_{[t,t+L_1]}\|\tilde u_x\|_{L^2}
              \int_t^{t+L_1}\|\tilde u_{xx}\|_{L^2}\,dr\to0 .
\end{align*}

Since $\tilde v_t=\tilde u_x+(z'-\sigma)(v^S)'(x-z)$,
\eqref{eq:absolute} and \eqref{eq:limits-parabolic} yield the following estimate uniformly for $0\le s_1\le L_1$.
\begin{align*}
 \|\tilde v(t+s_1)-\tilde v(t)\|_{L^2}&\to0,\qquad
 \|\zeta(t+s_1)-\zeta(t)\|_{L^2}\le C_{L_1},\\
 \|(\tilde v,\zeta)(t+s_1)-(\tilde v,\zeta)(t)\|_{L^\infty}&\to0 .
\end{align*}
Since $|z(t+s_1)-z(t)|\le CL_1$, \eqref{eq:shock-intro} gives
\begin{align*}
 \lim_{l\to\infty}\sup_{t\ge\switch,\,0\le s_1\le L_1}
 \|\shock(\cdot-z(t+s_1))-\shock(\cdot-z(t))\|_{L^\infty(|x-z(t)|>l)}=0 .
\end{align*}
On $|x-z(t)|\le l$, we have $E(t,x)-F^S(x-z(t))\to0$ uniformly by \eqref{eq:limits-core}.
Thus by \eqref{eq:limits-bounds} and \eqref{eq:limits-increments}, we deduce that
\begin{align*}
 &\|D(t+s_1)-D(t)\|_{L^2}\\
 &\quad\le C\|E(t+s_1)-F^S(\cdot-z(t+s_1))-E(t)+F^S(\cdot-z(t))\|_{L^2}\\
 &\qquad+q\left\|(E(t)-F^S(\cdot-z(t)))\left(\frac{m(t+s_1)}{\lambda_v(t+s_1)}
 -\frac{m(t)}{\lambda_v(t)}\right)\right\|_{L^2}\to0
\end{align*}
uniformly in $s_1$. Evaluating \eqref{eq:limits-damping} at $t+s_1$, we obtain
\begin{align*}
 &(\partial_{s_1}+\lambda_v)
 \big(B(t+s_1)-B^S(x-z(t+s_1))-D(t)-m(t+s_1)(\tilde u(t+s_1)-\tilde u(t))\big)\\
 &\quad=r_1+\lambda_v(D(t+s_1)-D(t))
 -(m_t+\lambda_v m)(\tilde u(t+s_1)-\tilde u(t))\to0
 \quad\text{in }L^2([0,L_1]\times\RR).
\end{align*}
We used the bound $|m_t|\le C|\theta_t|$. Integrating in $s_1$ and using
$\lambda_v\ge\lambda_0$ and \eqref{eq:limits-increments}, we obtain
\begin{align*}
 &\limsup_{t\to\infty}\|(B-D)(t+L_1)-B^S(\cdot-z(t+L_1))\|_{L^2}\\
 &\quad\le e^{-\lambda_0L_1}\sup_{r\ge\switch}\|(B-D)(r)-B^S(\cdot-z(r))\|_{L^2}.
\end{align*}
The right-hand side tends to zero as $L_1\to\infty$ by \eqref{eq:absolute}.
We use the identities
\begin{align*}
 \chem_x=qvE-\frac{R\theta}{m\mu}B-R\log v\,\theta_x,\qquad
 \frac{R\theta}{m\mu}D=qv(E-F^S(x-z)),
\end{align*}
together with \eqref{eq:shock-product} and \eqref{eq:limits-parabolic}, to obtain
\begin{align}\label{eq:limit-I}
 \|\chem_x-(q\phi^S-R\theta^S\log v^S)'(\cdot-z)\|_{L^2}\to0 .
\end{align}

We set
\begin{align*}
 \widehat\Phi&=\tfrac{\tau}{q}\log(1/V-\bg)+\phi_s-\tfrac{\tau}{q}\log(1/V_s-\bg)
 +(\phi^S-\tfrac{\tau}{q}\log(1/v^S-\bg))(x-z),\\
 \widehat F&=F_s+F^S(x-z),\\
 r_\phi&=\widehat\Phi_x-V\widehat F,\qquad
 r_E=(\varepsilon/q)\widehat F_x-V(e^{q\widehat\Phi/\tau}+b)+1 .
\end{align*}
\eqref{eq:split-gradient}, \eqref{eq:limits-shape} and \eqref{eq:poisson-pair} yield
\begin{align*}
 \|r_\phi\|_{L^2}
 &\le\|(V_s-V)F_s\|_{L^2}
 +\|(v^S(\cdot-z)-V)F^S(\cdot-z)\|_{L^2}+\epsilon_1\to0 .
\end{align*}
Lemmas~\ref{thm:layer} and \ref{thm:profile} give
\begin{align*}
 &(\phi_s-\tfrac{\tau}{q}\log(1/V_s-\bg),F_s),\
 (\phi^S-\tfrac{\tau}{q}\log(1/v^S-\bg),F^S)\in H^1(\RR),\\
 &|r_E|\le C\big(|b-\bg|+|F_s'|+|\phi_s-\tfrac{\tau}{q}\log(1/V_s-\bg)|\\
 &\hspace{24mm}+|(F^S)'(x-z)|+|(\phi^S-\tfrac{\tau}{q}\log(1/v^S-\bg))(x-z)|\big).
\end{align*}
Since $b(+\infty)=\bg$, \eqref{eq:limits-shape} yields the following locally uniform limits.
\begin{align*}
 (V,\widehat\Phi)(t,\cdot)&\to(V_s,\phi_s),&
 (V,\widehat\Phi)(t,z(t)+\cdot)&\to(v^S,\phi^S).
\end{align*}
Applying \eqref{eq:poisson-pair}, we obtain, for each $l>0$,
\begin{align*}
 &\|r_E\|_{L^2(|x|\le l)}+\|r_E\|_{L^2(|x-z|\le l)}\to0,\\
 &\limsup_{t\to\infty}\|r_E\|_{L^2}
 \le C\|(b-\bg,F_s',\phi_s-\tfrac{\tau}{q}\log(1/V_s-\bg))\|_{L^2(|x|>l)}\\
 &\hspace{32mm}+C\|((F^S)',\phi^S-\tfrac{\tau}{q}\log(1/v^S-\bg))\|_{L^2(|x|>l)}
 \to0\quad(l\to\infty).
\end{align*}
We set $a=\int_0^1\tfrac q\tau e^{q(\widehat\Phi+r(\Phi-\widehat\Phi))/\tau}\,dr\sim1$.
With this choice, \eqref{eq:poisson-pair} yields
\begin{align*}
 \begin{aligned}
 (\Phi-\widehat\Phi)_x &= V(F_Q-\widehat F)-r_\phi,\\
 (\varepsilon/q)(F_Q-\widehat F)_x &= Va(\Phi-\widehat\Phi)-r_E .
 \end{aligned}
\end{align*}
By \eqref{eq:layers-linear} and $\|(r_\phi,r_E)\|_{L^2}\to0$, we obtain
\begin{align*}
 \|(\Phi-\widehat\Phi,F_Q-\widehat F)\|_{H^1}\to0 .
\end{align*}
We set $\chem(Q)=q\Phi-R\Theta\log V$.
By Lemma~\ref{thm:layer}\,\ref{itm:stationary}, we have $q\phi_s'-R\theta^C(0)(\log V_s)'=0$. Combining \eqref{eq:split-gradient}
with \eqref{eq:limit-I}, we obtain
\begin{align*}
 \|(\chem(Q))_x-(q\phi^S-R\theta^S\log v^S)'(\cdot-z)\|_{L^2}
 +\|(\chem-\chem(Q))_x\|_{L^2}\to0 .
\end{align*}
\eqref{eq:limits-bounds} and \eqref{eq:layers-line} yield
\begin{align*}
 \|\chem-\chem(Q)\|_{L^\infty}^2
 \le 2\|\chem-\chem(Q)\|_{L^2}\|(\chem-\chem(Q))_x\|_{L^2}\to0 .
\end{align*}
Applying \eqref{eq:limits-parabolic} and \eqref{eq:volume-potential}, we conclude that
\begin{align*}
 \|Z-(V,U,\Theta)\|_{L^\infty}+\|\phi-\Phi\|_{L^\infty}\to0 .
\end{align*}
This proves \eqref{eq:sector-limits}. For large $t$, we have $1/v-\bg\sim1$ and hence
\begin{align*}
 \|\tfrac{\tau}{q}\log(1/v-\bg)-\tfrac{\tau}{q}\log(1/V-\bg)\|_{L^\infty}\le C\|v-V\|_{L^\infty}\to0 .
\end{align*}
Together with $\|\Phi-\widehat\Phi\|_{H^1}\to0$, this gives \eqref{eq:voltage-split}.
\end{proof}

We now consider arbitrary $q,\tau,\varepsilon>0$ and set
\begin{align*}
 L_0&=\frac{\sqrt{\tau\varepsilon}}{q},\qquad
 \widehat t=\frac{qt}{\sqrt\varepsilon},\qquad y=\frac{x}{L_0},\qquad
 \widehat b(y)=b(L_0y),\\
 (\widehat v,\widehat u,\widehat\theta)&=(v,u/\sqrt\tau,\theta/\tau),\qquad
 \widehat\phi=q\phi/\tau,\qquad \widehat E=qL_0E/\tau .
\end{align*}

\begin{lemma}\label{lem:macro-units}
We assume that $b$ satisfies \eqref{eq:background}, that
$\kappa$ satisfies \eqref{eq:kappa-law} and that $\mu$ satisfies
\eqref{eq:mu-volume} or \eqref{eq:mu-temperature} with $\varepsilon_*\le1$
in the latter case.
For each $L>0$, the transformation maps strong solutions of
\eqref{eq:nsp}, \eqref{eq:cauchy} on $[0,L]$ bijectively onto those of the
normalized problem on $[0,qL/\sqrt\varepsilon]$ with the transformed data,
unchanged $R,C_v,\bg$ and
\begin{align*}
 \widehat q=\widehat\tau=\widehat\varepsilon=1,\qquad
 \widehat\kappa(w)=\frac{q\kappa(\tau w)}{\tau\sqrt\varepsilon},\qquad
 \widehat\mu(w)=\frac{q}{\tau\sqrt\varepsilon}
 \begin{cases}
 \mu(w),&\mu=\mu(v),\\
 \mu(\tau w),&\mu=\mu(\theta).
 \end{cases}
\end{align*}
The amplitude $\amp$ and the bound in \eqref{eq:mu-temperature} are unchanged.
For sufficiently small positive wave strengths in \eqref{eq:wave-pattern},
the transformation preserves \eqref{eq:strengths} and gives
$\widehat\sigma=\sigma/\sqrt\tau$. The stationary and shock profiles satisfy
\begin{align*}
 \widehat V_s(y)&=V_s(L_0y),&
 \widehat\phi_s(y)&=(q/\tau)\phi_s(L_0y),\\
 (\widehat v^S,\sqrt\tau\,\widehat u^S,\tau\widehat\theta^S)(\xi)&=\shock(L_0\xi),&
 \widehat\phi^S(\xi)&=(q/\tau)\phi^S(L_0\xi).
\end{align*}
\end{lemma}

\begin{proof}
Using $e=C_v\theta$ and $qL_0=\sqrt{\tau\varepsilon}$, we obtain
\begin{align*}
 v_t-u_x&=\frac{q}{\sqrt\varepsilon}(\widehat v_{\widehat t}-\widehat u_y),\\
 u_t+p_x-(\mu u_x/v)_x+qE
 &=\frac{q\sqrt\tau}{\sqrt\varepsilon}\big(\widehat u_{\widehat t}+\widehat p_y
 -(\widehat\mu\widehat u_y/\widehat v)_y+\widehat E\big),\\
 C_v\theta_t+pu_x-(\kappa\theta_x/v)_x-\mu u_x^2/v
 &=\frac{q\tau}{\sqrt\varepsilon}\big(C_v\widehat\theta_{\widehat t}+\widehat p\widehat u_y
 -(\widehat\kappa\widehat\theta_y/\widehat v)_y-\widehat\mu\widehat u_y^2/\widehat v\big).
\end{align*}
Using $\widehat\phi=q\phi/\tau$ and $\varepsilon\tau=q^2L_0^2$, we obtain
\begin{align*}
 \widehat E=\frac{\widehat\phi_y}{\widehat v},\qquad
 \widehat E_y=\widehat v(e^{\widehat\phi}+\widehat b)-1,\qquad
 \widehat\phi_\pm=\log(1/v_\pm-\bg) .
\end{align*}
The inverse transformation gives $Z=(\widehat v,\sqrt\tau\,\widehat u,\tau\widehat\theta)$ and
\begin{align*}
 \phi=\frac{\tau}{q}\widehat\phi,\qquad
 E=\frac{\tau}{qL_0}\widehat E .
\end{align*}
By \eqref{eq:kappa-law}, $\widehat\kappa(0)=0$ and
$\liminf_{w\to\infty}\widehat\kappa(w)>0$.
For $\mu=\mu(v)$, we have
$\inf_{v>0}\widehat\mu(v)=q(\tau\sqrt\varepsilon)^{-1}\inf_{v>0}\mu(v)>0$,
and for $\mu=\mu(\theta)$, $w=\theta/\tau$, we have $\widehat\mu(0)=0$ and
\begin{align*}
 \widehat\mu(\widehat\theta_-)=q\mu(\theta_-)/(\tau\sqrt\varepsilon),\qquad
 \frac{w\widehat\mu'(w)}{\widehat\mu(w)}
 =\frac{\theta\mu'(\theta)}{\mu(\theta)} .
\end{align*}

For $1\le p\le\infty$ and each integer $j\ge0$, a change of variables gives
\begin{align}\label{eq:macro-norm}
 \|\partial_y^j[f(L_0\,\cdot)]\|_{L^p}
 =L_0^{j-1/p}\|\partial_x^j f\|_{L^p} .
\end{align}
The same identity holds on each half-line. In particular,
\begin{align*}
 \|\widehat b-\bg\|_{L^\infty}&=\|b-\bg\|_{L^\infty},\qquad
 \|\widehat b-\bg\|_{L^2}=L_0^{-1/2}\|b-\bg\|_{L^2},\qquad
 \|\widehat b_y\|_{L^1}=\|b_x\|_{L^1}.
\end{align*}
Thus \eqref{eq:background} is invariant under this change of variables.
Moreover, $\widehat\phi-\widehat\phi_\pm=(q/\tau)(\phi-\phi_\pm)$ and
$\partial_t=(q/\sqrt\varepsilon)\partial_{\widehat t}$.
Thus the transformation and its inverse preserve \eqref{eq:strong}.

By \eqref{eq:neutral}, we have
\begin{align*}
 \widehat p&=p/\tau,\qquad
 \widehat P=P/\tau,\qquad
 \widehat G_{\bg}(v)=G_{\bg}(v)/\tau,\\
 \widehat S&=S-C_v\log\tau,\qquad \widehat c=c/\sqrt\tau .
\end{align*}
For $\widehat\sigma=\sigma/\sqrt\tau$, the three jump relations and
the Lax inequalities in \eqref{eq:rh} are invariant under this scaling.
Since $\widehat v=v$, the three wave strengths are the same by \eqref{eq:strengths}.
\eqref{eq:fan} yields
\begin{align*}
 d\widehat u=\widehat c\,dv,\quad
 \frac{y}{\widehat t}=\frac{x}{\sqrt\tau\,t},\quad
 (\widehat v^r,\sqrt\tau\,\widehat u^r,\tau\widehat\theta^r)(\widehat t,y)=\fan(t,x).
\end{align*}
On the contact wave, \eqref{eq:contact-intro} gives
\begin{align*}
 \widehat p^m&=p^m/\tau,\qquad
 \widehat V(\widehat p^m,w)=V(p^m,\tau w),\\
 \widehat H'(w)&=H'(\tau w),\qquad
 \widehat k(w)=\frac{k(\tau w)}{L_0\sqrt\tau}.
\end{align*}
In the variables $\xi=x/\sqrt t=\sqrt{L_0\sqrt\tau}\,\widehat\xi$ and
$\widehat\xi=y/\sqrt{\widehat t}$, the chain rule gives
\begin{align*}
 \widehat k(\theta^C(\xi)/\tau)\frac{d}{d\widehat\xi}\frac{\theta^C(\xi)}{\tau}
 &=\frac{1}{\tau\sqrt{L_0\sqrt\tau}}(k(\theta^C)(\theta^C)')(\xi).
\end{align*}
Thus both terms of \eqref{eq:thermal} have the same factor $1/\tau$
and the flux is continuous at zero.
Lemma~\ref{lem:fan-contact}\,\ref{lem:thermal-profile} then yields
$\widehat\theta^C(\widehat\xi)=\theta^C(\xi)/\tau$. Consequently, we obtain
\begin{align}\label{eq:macro-age}
 (\widehat v^C,\sqrt\tau\,\widehat u^C,\tau\widehat\theta^C)\left(\frac{y}{\sqrt{\widehat t}}\right)
 = \contact\left(\frac{x}{\sqrt{t}}\right)\qquad(t>0).
\end{align}
In particular, the contact center transforms as
$(v^C(0),u_*/\sqrt\tau,\theta^C(0)/\tau)$.
For $\widehat T=T/\tau$ and $\widehat\rho_s(y)=\rho_s(L_0y)$, we have
\begin{align*}
 R\widehat T\,\partial_y^2\widehat\rho_s(y)
 &=\frac{\varepsilon RT}{q^2}\rho_s''(L_0y).
\end{align*}
Hence \eqref{eq:steady-r} and Lemma~\ref{thm:layer}\,\ref{itm:stationary}
give the asserted formulas for $\widehat V_s$ and $\widehat\phi_s$.
Finally, $x-\sigma t=L_0(y-\widehat\sigma\widehat t)$ and
$\widehat v^S(0)=(v^*+v_+)/2$. For $b\equiv\bg$, the transformation and its
inverse therefore preserve \eqref{eq:shock-intro}. Uniqueness in
Lemma~\ref{thm:profile} gives the shock formulas.
\end{proof}

\begin{proof}[Proof of Theorem~\ref{thm:main}]
For $\mu=\mu(\theta)$, we take $\varepsilon_*\le1$.
Lemma~\ref{lem:macro-units}, \eqref{eq:data} and \eqref{eq:macro-norm} give
\begin{align*}
 &\sum_\pm\|(\widehat v_0-\widehat v_\pm,\widehat u_0-\widehat u_\pm,
       \widehat\theta_0-\widehat\theta_\pm)\|_{L^2(\RR_\pm)}
       +\|\partial_y(\widehat v_0,\widehat u_0,\widehat\theta_0)\|_{L^2(\RR)}\\
 &\qquad\le\max\{\sqrt{L_0},1/\sqrt{L_0}\}\max\{1,1/\tau\}M_0,\\
 &\inf_{y\in\RR}\min\{\widehat v_0(y),\widehat\theta_0(y)\}
 \ge V_0\min\{1,1/\tau\}.
\end{align*}
The fixed state becomes $(v^C(0),u_*/\sqrt\tau,\theta^C(0)/\tau)$ or,
if we fix the left state for $b\equiv0$, $(v_-,u_-/\sqrt\tau,\theta_-/\tau)$.
By \eqref{eq:entry-ends}, for sufficiently small $\delta$ the four states in
\eqref{eq:wave-pattern} lie in a fixed compact neighborhood of the prescribed
state contained in $\{(v,u,\theta):v>0,\ \theta>0,\ 1/v>\bg\}$.

We apply Lemma~\ref{lem:apriori} with the prescribed upper bound for
$\|b-\bg\|_{L^2}$ multiplied by $L_0^{-1/2}$.
Lemma~\ref{lem:macro-units} preserves $\bg$ and $\amp$.
By Lemma~\ref{thm:layer}, we reduce $\delta_*$ independently of $\|b_x\|_{L^1}$ so that
\begin{align*}
 \|V_s-v^C(0)\|_{L^\infty}
 \le&\; C\amp\le C\delta_*<\tfrac14 v(1-\bg v)
\end{align*}
for every $v$ in the neighborhood.
For all sufficiently small $\bg\ge0$, we use the same neighborhood with $\bg v\le1/2$.
Then $v(1-\bg v)\ge v/2$, and Lemma~\ref{thm:layer} gives the same $C$ for all such $\bg$.
Hence we can choose a common $\delta_*>0$, including at $\bg=0$.

For fixed $\widehat b$, Lemma~\ref{lem:apriori} gives $\delta_0$ after
we choose $\varepsilon_*$ in the case $\mu=\mu(\theta)$.
We reduce $\delta_0$ so that
\begin{align*}
 0<\delta_S\le\sizew\le\delta_0<\frac{2\inf v_+}{\gamma+1}
\end{align*}
on the fixed compact set, independently of the ratio of any two wave strengths.
Lemma~\ref{thm:continuation} now applies to the normalized problem.
The inverse transformation in Lemma~\ref{lem:macro-units} gives a unique
global strong solution satisfying \eqref{eq:strong} and \eqref{eq:positive-bounds}.

By Lemmas~\ref{thm:selection} and \ref{lem:macro-units}, the end states
determine $\firstmiddle$ and $\secondmiddle$ uniquely. \eqref{eq:rh} and
\eqref{eq:shock-intro} yield
\begin{align*}
 \sigma=\frac{u^*-u_+}{v_+-v^*},\qquad v^S(0)=\frac{v^*+v_+}{2}.
\end{align*}
By Lemmas~\ref{thm:layer}, \ref{lem:fan-contact} and \ref{thm:profile},
\eqref{eq:fan}--\eqref{eq:shock-intro} and \eqref{eq:steady-r} uniquely determine the profiles
in \eqref{eq:macro}.

For the shift $\widehat X$ given by Lemma~\ref{thm:limit} in the normalized
variables, we set $X(t)=L_0\widehat X(\widehat t)$ and $z=\sigma t+X(t)$.
Then $X\in C^1([0,\infty))$, $X(0)=0$ and
\begin{align*}
 \dot X(t)&=\sqrt\tau\,\dot{\widehat X}(\widehat t),\qquad
 x-z=L_0(y-\widehat\sigma\widehat t-\widehat X(\widehat t)).
\end{align*}
Hence \eqref{eq:limit} gives \eqref{eq:shift-speed} and $X(t)/t\to0$.
With $a_i=\sqrt\tau\,\widehat a_i$ in \eqref{eq:sectors}, we have
$ix-a_it=L_0(iy-\widehat a_i\widehat t)$.
For large $t$, Lemma~\ref{thm:limit} gives $1/v-\bg\sim1$.
By Lemma~\ref{lem:macro-units}, we have
\begin{align*}
 \widehat\phi-\log(1/\widehat v-\bg)
 &=\frac q\tau\big(\phi-\tfrac{\tau}{q}\log(1/v-\bg)\big).
\end{align*}
The same identity holds for the stationary and shock profiles.
Thus \eqref{eq:voltage-split} and \eqref{eq:macro-norm} give
\begin{align}\label{eq:macro-split}
 \left\|\phi-\tfrac{\tau}{q}\log(1/v-\bg)-\phi_s+\tfrac{\tau}{q}\log(1/V_s-\bg)
 -(\phi^S-\tfrac{\tau}{q}\log(1/v^S-\bg))(\cdot-z)\right\|_{L^\infty}\to0 .
\end{align}

\eqref{eq:selection-isobar} and \eqref{eq:contact-gaussian} yield
\begin{align*}
 &\sup_x\left|\contact\left(\frac{x}{\sqrt{1+t}}\right)
 -\contact\left(\frac{x}{\sqrt t}\right)\right|\\
 &\quad\le\int_t^{t+1}\frac{ds}{2s}\sup_\xi|\xi\contact'(\xi)|
 \le C\log(1+1/t)\to0 .
\end{align*}
As in \eqref{eq:macro}, the arguments of $\fan$, $\contact$ and $\shock$
are $(t,x)$, $x/\sqrt{1+t}$ and $x-z$, respectively, with $s=X(t)$.
Combining \eqref{eq:sectors}, \eqref{eq:sector-limits}, \eqref{eq:macro-norm}
and \eqref{eq:macro-age}, we obtain
\begin{align}\label{eq:main-sectors}
 &\|Z-\fan\|_{L^\infty(\Omega_-)}
 +\|Z-\contact-\statdiff\|_{L^\infty(\Omega_0)}
 \nonumber\\
 &\qquad+\|Z-\shock\|_{L^\infty(\Omega_+)}\to0 .
\end{align}
Since $a_-<c(v_*,\theta_*)$ and $2a_+<\sigma$, we can use \eqref{eq:fan},
\eqref{eq:thermal}, \eqref{eq:limit} and Lemma~\ref{thm:layer}\,\ref{itm:stationary} to obtain
\begin{align*}
 \fan&=\firstmiddle\quad\text{on }\Omega_0\cup\Omega_+,\\
 \sup_{\Omega_-\cup\Omega_0}(x-z)&=-(\sigma-a_+)t-X(t)\to-\infty,\\
 \|\contact-\firstmiddle\|_{L^\infty(\Omega_-)}
 +\|\contact-\secondmiddle\|_{L^\infty(\Omega_+)}&\to0,\\
 \|(V_s-v^C(0),\phi_s-\phi^C(0))\|_{L^\infty(\Omega_-\cup\Omega_+)}&\to0 .
\end{align*}
\eqref{eq:shock-intro}, \eqref{eq:macro-split} and \eqref{eq:main-sectors} yield
\begin{align*}
 \|\phi-\phi^r\|_{L^\infty(\Omega_-)}
 &\le\|\phi-\tfrac{\tau}{q}\log(1/v-\bg)\|_{L^\infty(\Omega_-)}
 +C\|v-v^r\|_{L^\infty(\Omega_-)}\to0,\\
 \|\phi-\phi^S\|_{L^\infty(\Omega_+)}
 &\le\|\phi-\tfrac{\tau}{q}\log(1/v-\bg)-\phi^S+\tfrac{\tau}{q}\log(1/v^S-\bg)\|_{L^\infty(\Omega_+)}\\
 &\quad+C\|v-v^S\|_{L^\infty(\Omega_+)}\to0 .
\end{align*}
Thus \eqref{eq:macro} and \eqref{eq:main-sectors} give
\begin{align}\label{eq:main-exterior}
 \|Z-(\bar v,\bar u,\bar\theta)\|_{L^\infty(\RR)}
 +\|\phi-\bar\phi\|_{L^\infty(\Omega_-\cup\Omega_+)}\to0 .
\end{align}

Combining \eqref{eq:macro}, \eqref{eq:macro-split} and \eqref{eq:main-sectors},
we obtain the following limits uniformly on $\Omega_0$.
\begin{align*}
 \bar\phi-\phi^C-\phi_s+\phi^C(0)&\to0,\\
 \phi-\tfrac{\tau}{q}\log\left(\frac1{v^C+V_s-v^C(0)}-\bg\right)
 -\phi_s+\tfrac{\tau}{q}\log(1/V_s-\bg)&\to0 .
\end{align*}
For $0\le r,r'\le1$, we set $v=v^C(0)+r(v^C-v^C(0))+r'(V_s-v^C(0))$.
By \eqref{eq:entry-ends} and our choice of $\delta_*$, for sufficiently small $\delta_0$ we have
\begin{align*}
 v\ge&\;\tfrac12 v^C(0),\qquad 1-\bg v\ge\tfrac12(1-\bg v^C(0)),\\
 \left|\frac{\tau}{q}\frac{d^2}{dv^2}\log(1/v-\bg)\right|
 =&\;\frac{\tau}{q}\frac{|1-2\bg v|}{v^2(1-\bg v)^2}\le C .
\end{align*}
For $l>0$, we apply the mean value theorem twice to obtain
\begin{align*}
 &\left|\tfrac{\tau}{q}\log\left(\frac1{v^C+V_s-v^C(0)}-\bg\right)
 -\tfrac{\tau}{q}\log(1/V_s-\bg)-\phi^C+\phi^C(0)\right|\\
 &\quad\le C|v^C-v^C(0)|\,|V_s-v^C(0)|\\
 &\quad\le C\sup_{|x|\le l}|v^C(x/\sqrt{1+t})-v^C(0)|
 +C\sup_{|x|>l}|V_s(x)-v^C(0)|.
\end{align*}
Letting $t\to\infty$ and then $l\to\infty$
gives $\|\phi-\bar\phi\|_{L^\infty(\Omega_0)}\to0$.
Together with \eqref{eq:main-exterior}, this proves \eqref{eq:whole-line}.

Finally, the physical translation $x'=x-d_0$ maps $d_0+\RR_\pm$ onto $\RR_\pm$
and preserves all norms in \eqref{eq:data} and \eqref{eq:strong}.
Translating the initial data, $b$ and the profiles together therefore leaves the
smallness conditions unchanged. In the scaled coordinate $y=x/L_0$,
the same translation reads $y'=x'/L_0=y-d_0/L_0$.
\end{proof}

\appendix
\section{Counterexamples for large doping amplitudes}\label{app:amplitude}

We use the physical parameters in \eqref{eq:nsp} and take
$\kappa(\theta)=\widetilde\kappa\theta^\beta$ for $\theta>0$, where
$\widetilde\kappa>0$ and $\beta\ge0$. We consider
\begin{align}
 \mu(v)&=\mu_1+\mu_2v^{-\alpha},\qquad
       \mu_1,\mu_2>0,\quad \alpha\ge0,\label{eq:ap-volume}\\
 \mu(\theta)&=\mu_0\theta^\alpha,\qquad
       \mu_0>0,\quad 0\le\alpha\le1/32.\label{eq:ap-temp}
\end{align}
The values at zero are as in \eqref{eq:kappa-law} and \eqref{eq:mu-temperature}.
For \eqref{eq:ap-temp}, the supremum in \eqref{eq:mu-temperature} equals $\alpha$.
Throughout this appendix, $C_v=R/(\gamma-1)$.

For a global solution, we express failure of uniform convergence by
the following inequality for some $c_*>0$.
\begin{align}
 \limsup_{t\to\infty}\inf_{s\in\RR}
 \left\|Z(t,\cdot)-(\bar v,\bar u,\bar\theta)(t,\cdot;s)\right\|_{L^\infty(\RR)}
 &\ge c_* .\label{eq:ap-gap}
\end{align}
In particular, \eqref{eq:ap-gap} rules out \eqref{eq:whole-line} even if
the shift is chosen independently at each time.

\subsection{Initial data and comparison with the stationary solution}

We fix $b$ and the center $\central$ before choosing the waves.
At each center used below, \eqref{eq:selection-curvature} gives
$P_{vv}>0$ at fixed entropy. We first construct the nearby wave patterns.
We fix the central pressure $p^m$, temperature $T=\theta^C(0)$ and
velocity $u_*=u^*=0$. For small nonzero $w_0=k(T)(\theta^C)'(0)$,
\eqref{eq:thermal} gives
\begin{align}
 k(\theta^C)(\theta^C)'(\xi)
 &=w_0\exp\left(-\int_0^\xi
 \frac{sH'(\theta^C(s))}{2k(\theta^C(s))}\,ds\right).
 \label{eq:ap-contact}
\end{align}
On a compact neighborhood of $T$ the exponential is bounded by
$e^{-c\xi^2}$. Integration keeps the solution in that neighborhood
and gives distinct limits on opposite sides of $T$.
By \eqref{eq:selection-isobar}, $|v^*-v_*|\sim |w_0|$.
We take $v_-=v_*-\delta_R$, prescribe the same entropy and use
\eqref{eq:selection-fan} for $u_-$.
For $v_+=v^*+h$ the energy jump after elimination of velocity is
\begin{align*}
 C_v(\theta_+-\theta^*)+G_{\bg}(v_+)-G_{\bg}(v^*)
 +\frac h2(P(v_+,\theta_+)+p^m)&=0 .
\end{align*}
The derivative in $\theta_+$ is $C_v+hR/(2v_+)>0$.
Since $G_{\bg}'=-p^\phi$, the isentropic temperature satisfies this
equation up to $O(h^3)$ by the trapezoidal rule. Hence
\begin{align*}
 \sigma^2&=\frac{p^m-P(v_+,\theta_+)}h
 =c^2(v^*,S^*)-\tfrac12 hP_{vv}(v^*,S^*)+O(h^2),\\
 c^2(v_+,S_+)&=c^2(v^*,S^*)-hP_{vv}(v^*,S^*)+O(h^2),
\end{align*}
where $S^*=S(v^*,\theta^*)$ and $S_+=S(v_+,\theta_+)$.
Thus $u_+=u^*-\sigma h$ with the positive root satisfies \eqref{eq:rh}.
We apply Lemma~\ref{thm:profile} at the constant background $\bg$.
The three small parameters $\delta_R,|w_0|,h$ are independent.

For any $M_0>0$ and $0<V_0<\min\{v^C(0),\theta^C(0)\}$, we take
$\delta_R,\delta_C,\delta_S>0$ sufficiently small. Using the functions
in \eqref{eq:step-control}, we set
\begin{align*}
 \initialfluid=\splice+f,\qquad f\in H^1(\RR;\RR^3).
\end{align*}
By \eqref{eq:step-control}, \eqref{eq:entry-ends} and the triangle inequality,
we obtain
\begin{align*}
 &\sum_{\pm}\|\initialfluid-(v_\pm,u_\pm,\theta_\pm)\|_{L^2(\RR_\pm)}
  +\|(v_{0x},u_{0x},\theta_{0x})\|_{L^2(\RR)}
 \le C\big(\|f\|_{H^1}+\delta\big).
\end{align*}
Applying the Sobolev inequality, we obtain
\begin{align*}
 \inf_{x\in\RR}\min\{v_0(x),\theta_0(x)\}
 &\ge\min\{v^C(0),\theta^C(0)\}-C\big(\|f\|_{H^1}+\delta\big).
\end{align*}
Thus \eqref{eq:data} holds on a sufficiently small open ball about zero.
We determine $\phi(0,\cdot)$ by $\eqref{eq:nsp}_4$ and \eqref{eq:cauchy}.

For the stationary solution at $\central$, we have
$Z_s=(V_s,u_*,\theta^C(0))$. Subtracting $Z_s$ in \eqref{eq:macro}, we obtain
\begin{align*}
 (\bar v,\bar u,\bar\theta)-Z_s
 &=\fan-\firstmiddle+\contact-\central+\shock-\secondmiddle .
\end{align*}
By \eqref{eq:entry-ends} and Lemmas~\ref{lem:fan-contact} and
\ref{thm:profile}, we have
\begin{align}
 \sup_{t>0,\,s\in\RR}
 \|(\bar v,\bar u,\bar\theta)(t,\cdot;s)-Z_s\|_{L^\infty}
 &\le C\delta .\label{eq:ap-compare}
\end{align}
If a global solution satisfies
\begin{align}
 \|Z(t_j,\cdot)-Z_s\|_{L^\infty}>2c_*,\qquad t_j\to\infty ,
 \label{eq:ap-escape}
\end{align}
then \eqref{eq:ap-compare} and the triangle inequality give
\begin{align*}
 \inf_{s\in\RR}\|Z(t_j,\cdot)-(\bar v,\bar u,\bar\theta)(t_j,\cdot;s)\|_{L^\infty}
 &>2c_*-C\delta\ge c_*
\end{align*}
for $C\delta\le c_*$. This proves \eqref{eq:ap-gap}.

\subsection{Estimates on finite time intervals}

We give the continuation estimates for the backgrounds used below.
They are smooth and nonnegative, and $b-\bg$ has compact support.
The constants may depend on the background and the prescribed finite time $H$.
We use Lemmas~\ref{thm:poisson} and~\ref{thm:local} on each closed interval
of existence. Their proofs use the positive neutral margins at the ends
and boundedness of the background, without a smallness condition on $\amp$.
The same observation applies to the constant barriers and the positive
linearized coefficient in \eqref{eq:steady-r}.

\begin{lemma}\label{lem:ap-continue}
For \eqref{eq:ap-volume}, the positive strong solution exists globally.
For \eqref{eq:ap-temp}, a compact positive range for either $v$ or $\theta$
on $[0,T_{\max})$ excludes $T_{\max}<\infty$. In each case, on $[0,H]$
the norms in \eqref{eq:strong} and $\|(1/v,1/\theta)\|_\infty$ are bounded
in terms of the data bounds, the coefficients, $H$ and, in the second case,
the prescribed compact range.
\end{lemma}

\begin{proof}
We work on $[0,t_f]$ with $t_f\le H$ in the interval of existence.
We take smooth steps $V,U,T$ between the end states, constant off a bounded
interval, with $T_l\le T\le T_r$ and $T_l>0$. We write
\begin{align*}
 w&=u-U,\quad j=u_x,\quad m=\mu/v,\quad \sigma=mj-p,\quad p_0=RT/V,\\
 a&=v_0+tU',\quad h=\int_0^t w(s)\,ds,\qquad v=a+h_x,\qquad
 L(y)=y-1-\log y .
\end{align*}
We choose the width of $U$ so that $a$ lies in a fixed positive compact
interval and $\|a-V\|_2\le C$. We first prove
\begin{align}
 \|E\|_2^2&\le C\left(1+\int_{\RR} L(v/V)\,dx+\|h\|_2^2\right).
 \label{eq:ap-force}
\end{align}
We use a smooth step $\Phi$ between the neutral potentials,
$F=\Phi'/V$, $n(y)=e^{qy/\tau}$ and $z=\max(-1,\min(1,\phi-\Phi))$.
Testing the difference of the field equations by $z$ gives
\begin{align*}
 &\int_{\RR}v(n(\phi)-n(\Phi))z\,dx+
 \frac{\varepsilon}{q}\int_{|\phi-\Phi|<1}(E-F)(vE-VF)\,dx\\
 &\qquad=-\int_{\RR}\big[(v-V)(n(\Phi)+b)+V(n(\Phi)+b)-1-\varepsilon F'/q\big]z\,dx .
\end{align*}
The first integrand dominates $cvz^2$. On $V/2\le v\le2V$ we use
$|v-V|^2\le CL(v/V)$ and elsewhere $1+v\le CL(v/V)$.
The residual of the step has compact support. Young's inequality for
$VEF$ and $vEF$ bounds the integral of $vz^2$ and that of $vE^2$
on $|\phi-\Phi|<1$ by
$\xi\|E\|_2^2+C_\xi(1+\int_{\RR}L(v/V)\,dx)$ for any $\xi>0$.
Splitting at $v=V/2$ and $|z|=1$ gives the same bound, with a factor
depending on $A$, for $\int_{|E|\le A}E^2\,dx$.

For the remaining set we denote the centered maximal function of $|h|$
by $\mathcal M h$. If $E(x)=D>A$ and $\mathcal M h(x)\le\eta D$,
each interval $I$ of length $l$ with endpoint $x$ satisfies
\begin{align*}
 \left|\int_I(v-V)\,dy\right|
 &\le C\big[\delta(l+D)+\sqrt{l+D}+\eta D/\delta\big]\le \rho(l+D).
\end{align*}
Indeed, the average bound supplies endpoints within $\delta(l+D)$
of each original endpoint, both inside and outside, with $|h|\le4\eta D/\delta$.
Integration of $a-V+h_x$ and positivity of $v$ give the two bounds
(the lower bound is immediate for $l\le2\delta(l+D)$).
We choose $\delta,\eta$ small and then $A$ large for fixed small $\rho$.
If $n(\phi(x))$ is small, on the interval to the left up to the first
point with $E=D/2$ we have $n(\phi)\le n(\phi(x))$.
The neutral margins on both tails give
$\varepsilon D/(2q)\le-cl+C+C\rho(l+D)$ by splitting off the fixed
transition interval. The same discrepancy estimate holds on that fixed
interval by moving its endpoints within $\delta(l+D)$ and using the
average about $x$ whenever it meets $I$.
Otherwise the corresponding interval to the right has $l\ge\varepsilon D/(2q)$.
On each half its volume integral is at least $cl$ by the discrepancy
bound. Thus $n(\phi)\ge c\exp(cDl)$ on the second half, whereas
$\int_I v n(\phi)\,dy\le l$. Both cases give a contradiction.
Reflection treats negative values. The $L^2$ maximal inequality and
absorption of the moderate-field term prove \eqref{eq:ap-force}.
In particular $E_x\ge-q/\varepsilon$ gives $\|E\|_\infty^3\le8q\|E\|_2^2/\varepsilon$.

For the volume law we choose a smooth cut-off $\chi$ equal to one
on $[\log(T_l/2),\log(2T_r)]$, with compact support, $0\le\chi\le1$
and $T_r|\chi'|\le T_l/2$. We set
\begin{align*}
 A(T,y)&=T_l+(T-T_l)\chi(\log y),\quad f(T,y)=1-A(T,y)/y,\\
 I&=\int_{\RR}\left(\frac{w^2}2+RT L(v/V)+C_v\int_T^\theta f(T,y)\,dy\right)dx,\\
 D&=\int_{\RR}\left(\frac{mj^2}{\theta}+\frac{\kappa\theta_x^2}{v\theta^2}\right)dx,
 \qquad P=\int_{v<r}\frac{\theta}{v}\,dx ,
\end{align*}
where $2r<\min(\inf a,\inf V)$. Since $f_y\sim y^{-2}$, the thermal
primitive is comparable to $L(\theta/T)$. The three fluid equations give
\begin{align}
 I'+\int_{\RR}\left(\frac{A mj^2}{\theta}+\frac{\kappa f_y\theta_x^2}{v}\right)dx
 &=\int_{\RR}\left[-(p_0'+qE)w+U'(\sigma+p_0)
 +\frac{R(A-T)j}v-\frac{\kappa f_T T'\theta_x}v\right]dx .
 \label{eq:ap-entropy}
\end{align}
We define $K'(v)=\mu(v)/v$ and
$J=\int_{\RR}\int_a^v K'(s)(s-a)\,ds\,dx$.
The term $U'mj$ integrates in time to $U'[K(v)-K(v_0)]$.
Outside the compact range of $a$, integration away from $a$ gives
$|K(v)-K(a)|\le C(1+\int_a^v K'(s)(s-a)\,ds)$.
The term with $A-T$ costs $C\theta/v$ only outside the moderate
temperature interval, and $f_T$ vanishes off a compact temperature range.
Using \eqref{eq:ap-force} and testing the momentum equation by $h$, we obtain
\begin{align*}
 I(t)+c\int_0^t D\,ds&\le C_0\left(1+J(t)+\int_0^t(I+P)\,ds\right),\\
 \frac{d}{dt}\left(J+\int_{\RR}wh\,dx\right)+\int_{\RR}(p-p_0)(a-v)\,dx
 &=\int_{\RR}\big[w^2-(qE+p_0')h-U'(K(v)-K(a))\big]\,dx .
\end{align*}
The pressure integral dominates $cP-C(1+I)$ by splitting at $v=r,2\sup V$
and using $\|a-V\|_2\le C$ on the moderate range.
Since $|\int_{\RR}wh\,dx|\le\xi I+C_\xi\int_0^t I\,ds$, we obtain
\begin{align*}
 J(t)+c\int_0^t P\,ds&\le\xi I(t)+C_\xi\left(1+\int_0^t(I+J)\,ds\right).
\end{align*}
We multiply this estimate by a fixed constant larger than $2C_0(1+1/c)$,
choose $\xi$ small and apply Gronwall's inequality. Thus
$\sup_t(I+J+\|E\|_2^2)+\int_0^{t_f}(D+P)\,dt\le C$.

The spatial derivative of $K(v)-K(v_0)-\int_0^t p\,ds$ equals
$u-u_0+q\int_0^t E\,ds$. On each unit interval the bound on
$\int|\log v|\,dx$ gives a set of measure at least $1/2$ with $v$
in a fixed compact range. The bound on $\int_0^t P\,ds$ and the
local integral of $\theta$ give a point of this set with bounded
pressure integral. Hence
\begin{align*}
 \left|K(v)-K(v_0)-\int_0^t p\,ds\right|&\le C,\qquad v\ge c .
\end{align*}
Integration of $(\sqrt\theta)_x$ from a point of bounded temperature
in each cell gives $\|\theta\|_\infty\le C(1+D\|v\|_\infty)$.
On a time interval with $\int D\,dt\le\xi$, consider a new maximum
$M$ of $v$ greater than $L_0$ times its initial maximum. From its last
crossing of $M/L_0$ at that point we obtain
\begin{align*}
 (\inf\mu)\log L_0&\le 2C+CL_0(H/M+\xi).
\end{align*}
We first take $L_0$ large and then $\xi$ small. A finite partition
gives $v\le C$ and $\int_0^{t_f}\|\theta\|_\infty\,dt\le C$.
The inequality $mj^2-pj\ge-p^2/(4m)$ gives a positive lower bound
by comparison with $y'=-Cy^2$.

For $N=2+\sup\theta$, the inequality
$|\theta-T|^2\le C(1+\theta)L(\theta/T)$ and the momentum test by $w$
give $\int_0^{t_f}(\|p-p_0\|_2^2+\|j\|_2^2)\,dt\le C$.
Adding to $f$ a bounded increasing function vanishing below $2T_r$
with derivative $y^{-3/2}$ above $3T_r$ in the heat test gives
\begin{align*}
 \int_0^{t_f}\!\int_{\RR}\theta_x^2/\theta^{3/2}\,dx\,dt&\le C,\qquad
 (K(v)_x-w)_t+\frac{R\theta}{v\mu}(K(v)_x-w)
 =\frac{R\theta_x}v-\frac{R\theta}{v\mu}w+qE .
\end{align*}
Testing the last identity by $K(v)_x-w$ and momentum by $-u_{xx}$,
we obtain, with $X=\int_0^{t_f}\|u_{xx}\|_2^2\,dt$,
\begin{align*}
 \sup_t\|v_x\|_2^2&\le C\sqrt N,\qquad
 \int_0^{t_f}\|p_x\|_2^2\,dt\le CN^{3/2},\\
 X&\le CN^{3/2}+C\sqrt{NX},\qquad
 \int_0^{t_f}\|j\|_\infty^2\,dt\le C\sqrt X .
\end{align*}
The inequality $\|j\|_\infty^2\le2\|j\|_2\|j_x\|_2$ controls the coefficient term.
The upper comparison in the heat equation yields
$N\le C(1+N^{3/4}+N^{7/8})$ by Cauchy--Schwarz for $\theta j$.
This proves both compact bounds for the volume law.

We next consider \eqref{eq:ap-temp} with $0<c\le\theta\le C$.
We use $A=T$ in \eqref{eq:ap-entropy} and steps $U,T$ of width $W$.
For $P=\int_{v<r}v^{-1}\,dx$ and $D_1=\int_{\RR}(j^2+\theta_x^2)/v\,dx$
the step terms cost $C+CP/W$ after absorption. The momentum test by $h$ gives
\begin{align*}
 I(t)+c\int_0^tD_1\,ds
 &\le C_W\left(1+\int_0^t I\,ds\right)+\frac C W\int_0^tP\,ds,\\
 \frac{d}{dt}\int_{\RR}wh\,dx+\int_{\RR}(p-p_0)(a-v)\,dx
 &=\int_{\RR}[w^2-(qE+p_0')h-mj(v-a)]\,dx .
\end{align*}
Since $\int_{\RR}(v-a)^2/v\,dx\le C(1+I+P)$, Young's inequality
first absorbs a small multiple of $P$. Thus
$\int_0^tP\,ds\le C(1+I(t)+\int_0^t(I+D_1)\,ds)$ with $C$ independent
of large $W$. We fix $W$ large and obtain
$\sup_t(I+\|E\|_\infty)+\int_0^{t_f}(D_1+P)\,dt\le C$.

For $d=y-x\in[0,1]$ we bound $\pm\int_x^y u\,ds$ by
$(B_1+B_2t)d-B_3d^2$, where $2B_3>\sup R\theta/\mu$,
$B_2>q\sup|E|$ and $B_1$ controls the initial values, the tails and $d=1$.
At a positive interior maximum of the difference, the second derivatives
in $x,y$ give $\pm j(y)\le-2B_3$ and $\pm j(x)\ge2B_3$.
Thus $\pm(\sigma(y)-\sigma(x))\le0$ and the time derivative is negative.
The maximum is absolutely continuous since the interval integrals of $u_t$
are bounded by $\|u_t\|_2$. Letting $d\downarrow0$ yields $|u|\le C$.

For a fixed $x_0$ we now use $y=\int_{x_0}^x v(t,s)\,ds$,
$\rho=1/v$ and $J=\rho(u-u(t,x_0))$. In these coordinates
\begin{align*}
 \rho_t&=-J_y,\qquad (\rho f)_t=A_y+G,\\
 (f,A,G)&=(u,\sigma-Ju,-q\rho E)
 \quad\text{or}\quad
 (C_v\theta+u^2/2,\kappa\theta_y+u\sigma-Jf,-q\rho uE),
\end{align*}
where $\sigma=\mu u_y-R\rho\theta$. Since $dy=v\,dx$, on $|y|\le10$
we have
\begin{align*}
 \sup_t\int_{-10}^{10}\rho(1+\log_+\rho)\,dy+
 \int_0^{t_f}\!\int_{-10}^{10}(\rho^2+J^2+f_y^2+A^2+G^2)\,dy\,dt&\le C .
\end{align*}
Writing $R_0=2+\sup\rho$ and splitting at $\rho=a^{-1/2}$, we obtain
for intervals of radius $a\le1/4$ in this region
\begin{align*}
 \int_{y-a}^{y+a}\rho\,dz&\le M(a)=C\min\{R_0a,1/\log(e/a)\},\\
 \int_0^{1/4}M(a)\,\frac{da}{a}&\le C(1+\log\log(e+R_0)).
\end{align*}

We give the time trace estimate since the weight $1/\mu(\theta)$
varies along the particle. Local existence covers $t_f$ below a fixed
positive time. For larger $t_f$ we extend $\rho,f$ evenly and $J,A,G$
oddly at the endpoints with period $2t_f$. With a smooth spatial
cut-off equal to one on $[-6,6]$ and supported in $(-9,9)$, we integrate
$2\rho f|\partial_t|f-\rho|\partial_t|(f^2)$ over one period.
Since $|\partial_t|$ is the periodic Hilbert transform followed by
$\partial_t$, integration by parts uses only $(\rho f)_t,\rho_t$
paired with the transforms of $f,f^2$. The preceding bounds and
$L^2$ boundedness give
\begin{align*}
 \int_{-6}^6\int_0^{2t_f}\rho(t,y)
 \int_{-t_f}^{t_f}\frac{|f(t+s,y)-f(t,y)|^2}{s^2}\,ds\,dt\,dy&\le C .
\end{align*}
Indeed the difference kernel is
$\pi\csc^2(\pi s/(2t_f))/(4t_f^2)\ge c/s^2$.
The same bound holds for $g=1/\mu(\theta)$ by Lipschitz composition
in the two variables $u,C_v\theta+u^2/2$.

We write $f^a,g^a$ for product mollifications in $t,y$ of radius $a$,
now with $f=u$. On $Q=(0,t_f)\times(0,1)$, for fixed small $a_0<t_f/4$
and $k=f,g$, we have
\begin{align}
 \int_0^{a_0}\int_Q \rho|\nabla_{a,t,y}k^a|^2\,dy\,dt\,da
 &\le C(1+\log\log(e+R_0)).\label{eq:ap-moll}
\end{align}
Each derivative kernel has mean zero and size $Ca^{-3}$.
For the squared time increments we use $\int_{|s|}^{a_0}a^{-3}\,da\le C/s^2$.
The squared spatial increments cost $a\int_{y-a}^{y+a}|k_y|^2\,dz$,
which gives the integral of $M(a)/a$.

For a cut-off $\xi$ equal to one near $0$ and vanishing near $1$,
we differentiate $\int_Q\xi\rho f_t^a g^a\,dy\,dt$ in $a$.
Integration by parts in $t$ gives products controlled by \eqref{eq:ap-moll}.
The term with $\rho_t=-J_y$ has no boundary contribution since $J(t,0)=0$.
We integrate the term $J\xi f_{ay}^a g^a$ once in $a$.
The two scale endpoints cost $C\|J\|_2\|f_y\|_2$ and the remaining
products satisfy \eqref{eq:ap-moll} since $|J|\le C\rho$.

At either time endpoint $b_1$ let $Q_1(a)$ be the integral over the
adjacent time interval of length $a$ of the local spatial $L^2$ norms of
$A,G,J,f_y,g_y$ on $|y|\le4$. Hardy's inequality gives
$\int_0^{a_0}(Q_1(a)/a)^2\,da\le C$.
In $\partial_a f^a(b_1)$ we subtract $f(b_1,y)$.
The spatial increments cost $C\sqrt{aM(a)}\|f_y(b_1+s)\|_2$ before
averaging. For the time increments we cut off $\xi g^a$ within
$\sqrt a$ of zero. The derivative of this test has norm at most
$C(a^{-1/4}+Q_1(a)/a)$. Using
$\rho(b_1)\Delta f=\Delta(\rho f)-f(b_1+s)\Delta\rho$ and the two
conservation equations, we bound each endpoint integral by
\begin{align*}
 C\int_0^{a_0}\left[\frac{M(\sqrt a)}a+
 \frac{Q_1(a)}a\left(\sqrt{\frac{M(a)}a}+1+a^{-1/4}
 +\frac{Q_1(a)}a\right)\right]da&\le C(1+\log\log(e+R_0)).
\end{align*}
We pass to $a=0$ on the individual strong interval.
Integrating $(\xi g\sigma)_y$ over $(0,1)$ and using
$\sigma_y=\rho u_t+Ju_y+q\rho E$ yields, in the original coordinates,
\begin{align*}
 \left|\int_0^{t_f}\frac{\sigma(t,x_0)}{\mu(\theta(t,x_0))}\,dt\right|
 &\le C(1+\log\log(e+R_0)).
\end{align*}
This holds for every shorter interval starting at zero. Since
$(\log v)_t=\sigma/\mu+R\theta/(\mu v)$, we first obtain
$\log R_0\le C(1+\log\log(e+R_0))$ and then $v\le C$.

Conversely, suppose $0<c\le v\le C$ in \eqref{eq:ap-temp}.
Since $\mu(\theta)\ge c\theta$ for $\theta\le1$, comparison gives
$\theta\ge ce^{-Ct}$. With $d=1/32$ and $N=2+\sup\theta$ we use
$\lambda=cN^{-d}\le m\le CN^d=\Lambda$, where $\lambda\le1\le\Lambda$.
We dilate the velocity step to width $W=C_H N^d$ and replace $RT$
in the volume part of $I$ by $RT_l$. The coefficient of $j$ in the
third term of \eqref{eq:ap-entropy} becomes
\begin{align*}
 R(T-T_l)\chi(\log\theta)(1/v-1/V)+B,\qquad
 B=R(T-T_l)(\chi(\log\theta)-1)/V .
\end{align*}
We write $\int_{\RR}Bj\,dx=\int_{\RR}(BU'-B_xw)\,dx$.
All terms with $\chi$ or its derivative use a compact temperature range,
and $N^d\int_{\RR}|U'|^2\theta\,dx\le C(1+I)$. Thus \eqref{eq:ap-force}
and Gronwall's inequality give
\begin{align}
 \sup_t(I+\|E\|_2^2)+\int_0^{t_f} D\,dt&\le CN^d,\qquad
 \sup_t\|E\|_\infty\le CN^{d/3}.\label{eq:ap-low}
\end{align}

We record the scalar estimates used to close the upper bound.
In backward elapsed time $s$, the adjoint kernel for a divergence
coefficient $\lambda_0\le a\le\Lambda_0$ solves $K_s=(aK_x)_x$.
We start with a smooth unimodal probability density supported within
$\delta$ of $z$ on $[-B,B]$ with Neumann conditions. We have
\begin{align}
 K&\ge0,\quad \int_{-B}^B K\,dx=1,\quad
 \|K\|_\infty\le C((\lambda_0s)^{-1/2}+B^{-1}),\notag\\
 K(s,x)&\le (|x-z|-\delta)^{-1}\quad (|x-z|>\delta),\qquad
 \|K_x\|_1\le2\|K\|_\infty .\label{eq:ap-kernel}
\end{align}
Indeed, the mass and the negative-part test give the first two assertions.
Averaging on intervals of length $l$ gives
$\|K\|_\infty\le l^{-1}+\sqrt l\|K_x\|_2$.
Optimization implies $(\|K\|_2^2)'\le-c\lambda_0\|K\|_2^6$
above $C/B$ for $\|K\|_2^2$. Duality at $s/2$ gives the stated supremum.
For $y=x-z-\delta>0$, the function
$P=\int_{-B}^x K\,dx'-yK$ satisfies
$P_s=aP_{xx}+(a_x-2a/y)P_x$ with $P_x(B)=0$ and $P\ge0$ at $y=0$.
The minimum principle and reflection give the distance bound.
For smooth coefficients $Y=aK_x$ solves
$Y_s=aY_{xx}+(a_s/a)Y$ with zero boundary values. The evolutions
$Y_1,Y_2$ of its positive and negative initial parts satisfy
$Y_1(x)Y_2(y)-Y_2(x)Y_1(y)\ge0$ for $x<y$ by the maximum principle
on the triangle, since the determinant vanishes on the diagonal.
Thus $K$ increases and then decreases, proving the variation bound.

For two initial bumps separated by $h>2\delta$, the same determinant
argument gives one sign change for their difference. Its spatial
primitive solves $P_s=aP_{xx}$ with zero boundary data.
With $z_0$ the midpoint and $b_1=h^2+\Lambda_0s$, comparison gives
\begin{align*}
 0\le P&\le e^{1/4}(h^2/b_1)^{\lambda_0/(2\Lambda_0)}
 \exp(-(x-z_0)^2/(4b_1)),\qquad
 \|K_1-K_2\|_1=2\sup P .
\end{align*}
The supersolution residual divided by its value is
$(a-\lambda_0)/(2b_1)+(\Lambda_0-a)(x-z_0)^2/(4b_1^2)$.
For fixed bumps we first approximate the coefficient uniformly on the
finite cylinder. The pairing error is bounded by the uniform error
times $\|K(0)\|_2\|u_x\|_{L^2_{t,x}}/\sqrt{2\lambda_0}$ for momentum,
and similarly for heat. The distance bound removes the boundary fluxes
as $B\to\infty$ on each strong interval. We then let $\delta\downarrow0$.

We take $r=N^{-2/3}$ and apply \eqref{eq:ap-kernel} to momentum over
$\min(t,r^2)$. The initial contribution uses $u_0$ or the $L^2$ bound
on $w$ in \eqref{eq:ap-low}. The pressure term uses $\|K_x\|_1$.
Consequently
\begin{align*}
 \|u\|_\infty&\le C(1+N^{d/2}\lambda^{-1/4}r^{-1/2}
 +N\lambda^{-1/2}r+N^{d/3}r^2)\le CN^{1/3+d},\\
 |u(t,x)-u(t,y)|&\le CN^{1/3+d}(|x-y|/r)^\nu,\qquad
 \nu=\min\{\lambda/(2\Lambda),1/4\}.
\end{align*}
For the second estimate we use the difference of kernels over
$\min(t,r|x-y|)$ for $|x-y|\le r$. At time zero the primitive bound
costs $C\|u_0'\|_2(|x-y|^2+\Lambda r|x-y|)^{1/4}$.
On $Q_l=(\max(0,t-l^2),t)\times(z-l,z+l)$, testing by the cut-off
squared times $u$ minus its corresponding weighted mean gives, for
$l\le r$ and $D_l=CN^{1/3+d}(l/r)^\nu$,
\begin{align*}
 \int_{Q_l} mj^2\,dx\,dt
 &\le C\big(\Lambda lD_l^2+\lambda^{-1}N^2l^3+N^{d/3}D_l l^3\big)
 \le CN^{2/3+3d}l(l/r)^{2\nu}.
\end{align*}
On the whole line the test by $w$ on the same time interval costs
$C(N^d+r^2N^{1+2d})\le CN^d$, since
$\|p-p_0\|_2^2\le CN^{1+d}$.
For the heat equation $\kappa/(C_vv)$ has a fixed positive lower bound.
The source is bounded by $C(mj^2+N^{2+d})$.
The initial pairing costs $C(1+N^d/r)$ by \eqref{eq:ap-low}.
Outside radius $r$ the kernel is bounded by $C/r$, and on
$Q_l\setminus Q_{l/2}$ by $C/l$ for $l\ge4\delta$. On the remaining
cylinder we use the initial height $C/\delta$. Thus
\begin{align*}
 N&\le C\left(1+N^d/r+N^{2+d}r^2+
 N^{2/3+3d}\sum_{i=0}^\infty 2^{-2i\nu}\right)
 \le C(1+N^{2/3+5d}).
\end{align*}
Since $2/3+5d<1$, we obtain the required upper bound.

Finally, on compact positive ranges \eqref{eq:ap-entropy} with $A=T$
and \eqref{eq:ap-force} bound the $L^2$ deviations, $E$ and
$\int_0^{t_f}(\|j\|_2^2+\|\theta_x\|_2^2)\,dt$.
The preceding kernel argument with fixed ellipticity gives a uniform
spatial modulus for $u$. We put $S=mj-p+p_0$ and $k=\kappa\theta_x/v$.
For a spatial smoothing $u_r$ we have
\begin{align*}
 \int_{\RR}jS^3\,dx
 &=\int_{\RR}(u_{r,x}S^3-3(u-u_r)S^2S_x)\,dx,\qquad S_x=u_t+qE+p_0'.
\end{align*}
Since $mj=S+p-p_0$, choosing $r$ small gives for each $\xi>0$
\begin{align*}
 \int_0^{t_f}\!\int_{\RR} j^4\,dx\,dt
 &\le C_\xi+\xi\int_0^{t_f}\|u_t\|_2^2\,dt .
\end{align*}
The heat and momentum tests by $\kappa\theta_t$ and $u_t$ yield
\begin{align*}
 \frac12\frac d{dt}\int_{\RR}vk^2\,dx+C_v\int_{\RR}\kappa\theta_t^2\,dx
 &=\int_{\RR}\big(\kappa\theta_t\sigma j-jk^2/2\big)\,dx,\\
 \frac d{dt}\int_{\RR}\big(mj^2/2-(p-p_0)j\big)\,dx+\|u_t\|_2^2
 &=\int_{\RR}\big(m_tj^2/2-p_tj-(p_0'+qE)u_t\big)\,dx .
\end{align*}
Since $k_x=C_v\theta_t-\sigma j$,
$\int_{\RR}|j|k^2\,dx\le\xi\|k_x\|_2^2+C_\xi\|j\|_2^{4/3}\|k\|_2^2$.
Gronwall's inequality in the first identity bounds
$\sup_t\|k\|_2^2+\int_0^{t_f}\|\theta_t\|_2^2\,dt$
by $C(1+\int_0^{t_f}\int_{\RR}j^4\,dx\,dt)$.
Using $|m_t|+|p_t|\le C(|j|+|\theta_t|)$ in the second identity,
we absorb the quartic term by the preceding estimate with small $\xi$.
These identities follow by time smoothing on each strong interval,
since $j,\theta_x\in L^4$ there.
Now $\int_0^{t_f}(\|S_x\|_2^2+\|k_x\|_2^2+\|j\|_\infty^2)\,dt\le C$.
Differentiating $v_t=(S+p-p_0)/m$ in space and applying Gronwall's
inequality bounds $\sup_t\|v_x\|_2$ and then $\int_0^{t_f}\|j_x\|_2^2\,dt$.
The identity $\theta_x=vk/\kappa$ gives the corresponding thermal estimate.
Lemmas~\ref{thm:poisson} and~\ref{thm:local} now give the field bounds
and a common continuation time.
\end{proof}

\subsection{The linearized evolution and differences of solutions}

We write $(V,0,T,\Phi,F)$ for the stationary model with doping profile
$b^0$ and set $Z_s^0=(V,0,T)$ and $n(y)=e^{qy/\tau}$.
In the models below, $T$ is constant, $V$ is bounded above and away
from zero, and the profiles and their derivatives converge exponentially
to their far-field values.
For a volume increment $d$ the potential and field increments satisfy
\begin{align}
 \psi_x&=Vf+Fd,\qquad
 \frac{\varepsilon}{q}f_x=Vn'(\Phi)\psi+(n(\Phi)+b^0)d .
 \label{eq:ap-response}
\end{align}
The proof of Lemma~\ref{thm:poisson} gives a bounded map from $L^2$ to
$H^1\times H^1$ and an exponentially decreasing kernel bound for the
inhomogeneous system. The same estimate applies on a strong trajectory
with the coefficients evaluated there. In the difference equations the
quadratic sources are $d\,\Delta E$, $d\,\Delta n$ and
$v(\Delta n-n'(\phi)\Delta\phi)$. Their $L^2$ norms are $O(\|d\|_2^2)$
by the $H^1$ estimate and Sobolev embedding. Thus the field map is
differentiable.

With $m_s=\mu_s/V$, where $\mu_s$ is the viscosity at the model,
the linearized system is
\begin{align}
 d_t&=w_x,\qquad
 w_t=(m_s w_x+RTd/V^2-Rz/V)_x-qf,\notag\\
 C_vz_t&=(\kappa(T)z_x/V)_x-RTw_x/V .\label{eq:ap-linear}
\end{align}
For initial values in $X=L^2(\RR;\RR^3)$, the tests by $d,w,z$
and Young's inequality give
\begin{align}
 \sup_{0\le t\le1}\|(d,w,z)(t)\|_2^2+
 \int_0^1\|(w_x,z_x)\|_2^2\,dt
 &\le C\left(\|(d,w,z)(0)\|_2^2+
 \int_0^1(\|g_1\|_2^2+\|(g_2,g_3)\|_{H^{-1}}^2)\,dt\right),
 \label{eq:ap-linear-bound}
\end{align}
where $g_i$ are additional right-hand sides. In particular the pressure
and mass products cost a small multiple of the gradient integral and
$C\int_0^1\|(d,w,z)\|_2^2\,dt$. Fourier truncation, weak compactness
and the same estimate for differences give the unique evolution.
We denote its time-one map for $g_i=0$ by $\mathcal S$.

\begin{lemma}\label{lem:ap-split}
If \eqref{eq:ap-response} and \eqref{eq:ap-linear} admit an $L^2$ mode
with growth rate of positive real part, then $\mathcal S$ has a nonzero
finite-dimensional expanding subspace separated from the remaining spectrum.
\end{lemma}

\begin{proof}
We solve $h_x=VZ$, $(\varepsilon/q)Z_x=Vn'(\Phi)h-d/V$
and put $\mathcal C d=h/V$. Integration by parts gives
\begin{align*}
 \langle d_1,\mathcal C d_2\rangle
 &=\int_{\RR}\big((\varepsilon/q)VZ_1\overline Z_2+
 Vn'(\Phi)h_1\overline h_2\big)\,dx .
\end{align*}
The operator $\mathcal Kd=q(f+(\mathcal C d)_x)$ is compact on $L^2$.
Indeed, the equations for $(\psi+h,f+Z)$ have sources $Fd$ and
$(n(\Phi)+b^0-1/V)d$. Both multipliers and $V'$ tend to zero at both
ends. For sources restricted to a compact interval the local $H^1$
bound and the exponential tails give compactness, and the remaining
operator norm tends to zero. This argument also treats $V'h/V^2$.
The equations give
\begin{align*}
 &\frac12\frac d{dt}
 \left(RT\|d/V\|_2^2+\|w\|_2^2+C_v\|z\|_2^2/T+
 q\langle d,\mathcal C d\rangle\right)\\
 &\qquad+\int_{\RR}\left(m_s|w_x|^2+\frac{\kappa(T)}{TV}|z_x|^2\right)dx
 =-\operatorname{Re}\langle\mathcal Kd,w\rangle .
\end{align*}
For weakly null bounded initial data, $\mathcal Kd(t)\to0$ uniformly
on $[0,1]$ by compactness and the $1/2$-H\"older time bound from $d_t=w_x$.
Hence in the equivalent energy norm, for any $a>1$ there is a
finite-rank orthogonal projection $Q$ with
$\|\mathcal S(\mathrm{Id}-Q)\|<a$. Otherwise unit vectors orthogonal
to successively larger spans of an orthonormal basis contradict the
energy identity.

We take $a<|e^\lambda|$ for a growing mode and write
$\mathcal S=D+UV$, with $D=\mathcal S(\mathrm{Id}-Q)$ and $UV$ of
finite rank (here $U,V$ factor through a finite-dimensional space).
For $|\zeta|>a$ and $H=(\zeta-D)^{-1}$ we have
\begin{align*}
 (\zeta-\mathcal S)^{-1}&=H+HU(\mathrm{Id}-VHU)^{-1}VH .
\end{align*}
The finite determinant tends to one at infinity. A circle between
$a$ and $|e^\lambda|$ avoiding its zeros therefore separates finitely
many exterior poles. Their Riesz projection $\mathcal P$ is nonzero,
has finite rank and preserves the real space by conjugation.
Taking circles in the spectral gap gives
$\|\mathcal S^j(\mathrm{Id}-\mathcal P)\|\le Cb_1^j$ and
$\|(\mathcal S|_{\mathcal PX})^{-j}\|\le Ca_1^{-j}$ with
$1<b_1<B<A<a_1$. The equivalent norm
\begin{align*}
 |h|_*&=\max\left\{\sup_{j\ge0} A^j
 \left\|(\mathcal S|_{\mathcal PX})^{-j}\mathcal Ph\right\|_2,\,
 \sup_{j\ge0} B^{-j}\|\mathcal S^j(\mathrm{Id}-\mathcal P)h\|_2\right\}
\end{align*}
gives expansion by at least $A$ on the first subspace and an upper
bound $B$ on the second.
\end{proof}

\begin{lemma}\label{lem:ap-differences}
Suppose two solutions for the same $b$ and transport laws satisfy
$\|Z_i-Z_s^0\|_\infty\le\eta$ on $[-1,1]$.
Choose an auxiliary scale $\ell>0$ and set
$\omega=(1+\ell^2x^2)^{-1/2}$ and $Y=\omega(Z_1-Z_2)$. Then
\begin{align}
 \|Y(1)-\mathcal S Y(0)\|_2
 &\le C(\eta+\|b-b^0\|_\infty+\ell)\|Y(0)\|_2
 \label{eq:ap-weighted}
\end{align}
when the coefficient on the right is sufficiently small.
\end{lemma}

\begin{proof}
Since $\|\omega\|_2^2=\pi/\ell$, the assumed uniform bounds give
$Y(t)\in L^2$ even for different far-field states. In particular,
$\mathcal S Y(0)$ is defined. Only the logarithmic derivative
$\|\omega'/\omega\|_\infty=\ell/2$ enters the commutator estimates below.
We put $\delta_1=\eta+\|b-b^0\|_\infty$.
The bounded inverse in \eqref{eq:ap-response} gives
$\|(\phi_i-\Phi,E_i-F)\|_\infty\le C\delta_1$.
Indeed the sources at zero are $O(\delta_1)$, and the remaining terms
have Lipschitz constant $C(\delta_1+r)$ on a ball of radius $r$.
Taking $r=C_1\delta_1$ gives a contraction, and the bounded solution
is unique by the positive divided difference of $n$.
For $(d,w,z)=Y$, the equations for $\omega(\Delta\phi,\Delta E)$
differ from \eqref{eq:ap-response} by terms bounded in $L^2$ by
$C(\delta_1+\ell)(\|d\|_2+\|\omega(\Delta\phi,\Delta E)\|_2)$,
since $|\omega'/\omega|\le\ell$. Absorption yields
$\|\omega\Delta E-f\|_2\le C(\delta_1+\ell)\|d\|_2$.

For either solution we set $m=\mu/v$, $k=\kappa/v$, $p_s=RT/V$,
$B=m u_x-p+p_s$, $H=k\theta_x$ and $\rho=e^{-\sqrt{1+(x-i)^2}}$
with $i\in\mathbb Z$. Testing by $\rho u,\rho(\theta-T)$ gives
\begin{align*}
 \int_{-1}^1\!\int_{\RR}\rho(B^2+H^2+u_x^2+\theta_x^2)\,dx\,dt&\le C\delta_1^2 .
\end{align*}
We use $|\rho'|\le\rho$ and bound the heating term by $C\eta\int_{\RR}\rho u_x^2\,dx$.
For $J=\frac12\int_{\RR}\rho(B^2/m+H^2/k)\,dx$ we obtain
\begin{align*}
 J'&=-\int_{\RR}\big((\rho B)_xu_t+(\rho H)_x\theta_t\big)\,dx\\
 &\quad+\int_{\RR}\rho\left((m_tu_x-p_t)B/m-\frac{m_tB^2}{2m^2}
 +k_t\theta_xH/k-\frac{k_tH^2}{2k^2}\right)dx .
\end{align*}
Time mollification of the weighted fluxes justifies this identity,
since their derivatives belong to $L^2_tH^{-1}_x$ and their squares
converge in $L^2$. Substitution of
$u_t=B_x-q(E-F)$ and $C_v\theta_t=H_x+(B-p_s)u_x$ gives
\begin{align*}
 J'+c\int_{\RR}\rho(B_x^2+H_x^2)\,dx
 &\le C\int_{\RR}\rho(\delta_1^2+B^2+H^2+B^4+H^4)\,dx .
\end{align*}
Integrating $\rho u_xB^3$ and $\rho\theta_xH^3$ by parts against
$u,\theta-T$ bounds the quartic integral by
$C\delta_1^4+C\delta_1^2\int_{\RR}\rho(B_x^2+H_x^2)\,dx$.
For each $i$ we start at a point of $[-1,0]$ with $J\le C\delta_1^2$.
On $I_i=[i,i+1]$, the Sobolev inequality then gives, for
$D=\sum_{j=1}^2(|u_{j,x}|+|\theta_{j,x}|)$,
\begin{align*}
 \sup_{i,\,0\le t\le1}\|D(t)\|_{L^2(I_i)}^2+
 \sup_i\int_0^1\|D(t)\|_{L^\infty(I_i)}^2\,dt&\le C\delta_1^2 .
\end{align*}
The first bound gives $\|Dg\|_{L^2_{t,x}}\le C\delta_1\|g\|_{L^2_tH^1_x}$
by summation. The second and $d_t=w_x-(\omega'/\omega)w$ give
$\|Dd\|_{L^2_{t,x}}\le C\delta_1(\|d(0)\|_2+\|w\|_{L^2_tH^1_x})$
by taking the time supremum of $|d|$ at each point before integration.

Writing $\ell_1=\omega'/\omega$, the momentum flux error equals
\begin{align*}
 &(m_1-m_s)w_x-m_1\ell_1 w+\omega(m_1-m_2)u_{2,x}
 -\omega\Delta p-RTd/V^2+Rz/V .
\end{align*}
The heat flux has the same first three terms with $k,\theta,z$
in place of $m,u,w$. Each weighted divergence also contributes
$-\ell_1$ times the weighted flux difference. The heat source error is
\begin{align*}
 &\big(m_1(u_{1,x}+u_{2,x})-p_1+p_s\big)(w_x-\ell_1w)
 +p_s\ell_1w+\omega(\Delta m\,u_{2,x}-\Delta p)u_{2,x}.
\end{align*}
Testing against $g\in L^2_tH^1_x$ and applying the two product bounds
to $Dg,Dd,Dz$ controls the squared forcing norms in
\eqref{eq:ap-linear-bound} by $C(\delta_1+\ell)^2$ times its left side
plus $C\delta_1^2\|Y(0)\|_2^2$. We absorb this term and apply
\eqref{eq:ap-linear-bound} again to the difference from the linear
solution with the same initial value. This proves \eqref{eq:ap-weighted}.
\end{proof}

\begin{lemma}\label{lem:ap-dense}
For fixed end states and an $H^3$ perturbation of the step, the derivative
of the solution map at each time $n>0$ of strong existence has dense
range in $L^2(\RR;\RR^3)$, even on $H^3$ directions.
\end{lemma}

\begin{proof}
Along the solution we put $m=\mu/v$, $k=\kappa/(C_vv)$, $j=u_x$ and
\begin{align*}
 A&=m_vj-p_v,\quad B=m_\theta j-p_\theta,\quad
 C_0=k_v\theta_x,\quad C_1=k_\theta\theta_x,\qquad
 H=(2mj-p)/C_v .
\end{align*}
With $Ld$ the derivative of $-qE$ from \eqref{eq:ap-response} along
the trajectory, the variation satisfies
\begin{align}
 d_t&=w_x,\qquad w_t=(mw_x+Ad+Bz)_x+Ld,\notag\\
 z_t&=(kz_x+C_0d+C_1z)_x+Hw_x+j(Ad+Bz)/C_v .
 \label{eq:ap-var}
\end{align}
We justify the derivative on a short time interval of length $s$.
For the two parabolic components we solve $y_t-My_{xx}=F$,
where $M$ exceeds both upper ellipticity bounds. For zero initial data
\begin{align*}
 \|y_t\|_{L^2_{t,x}}^2+M^2\|y_{xx}\|_{L^2_{t,x}}^2+
 M\|y_x(s)\|_2^2&=\|F\|_{L^2_{t,x}}^2 .
\end{align*}
The right sides after subtraction of $My_{xx}$ define a $C^1$ map
of the initial increment in $H^1$ and the pair of forcings in $L^2$.
Indeed, the power laws are smooth on the compact ranges, $H^1$ is
an algebra and the slopes belong to $C_tL^2_x\cap L^2_tH^1_x$.
The principal part of the derivative in the forcing has norm at most
$1-c/M$. The terms with $m_x,k_x$ cost $O(s^{1/4})$ by
$\|y_x\|_{L^2_tL^\infty_x}^2\le2\sqrt s\sup_t\|y_x\|_2\|y_{xx}\|_{L^2_{t,x}}$.
The volume increment with zero initial value costs $O(\sqrt s)$ in
$C_tH^1_x$ by mass. The remaining terms tend to zero in operator norm
by absolute continuity of the $L^2_tL^\infty_x$ coefficient norms and
their $L^2_{t,x}$ spatial derivatives in the fluxes.
The contraction theorem and a finite partition give differentiability
and \eqref{eq:ap-var}.

For $H^3$ initial offsets the two parabolic right sides frozen at the
initial state belong to $H^1$. The heat response to such a constant
source $F_0$ has $C_tH^1_x$ and $L^2_tH^2_x$ norms bounded by
$Cs\|F_0\|_{H^1}$ by the heat energy inequality applied to its spatial
derivative. The initial mass increment $tu_{0x}$ has the same order.
The preceding contraction about the constant initial path therefore gives
$\|Z(s)-Z(0)\|_{H^1}\le Cs$. Comparing the solution with its time
translate on a common interval by local Lipschitz dependence, we obtain
$u_t,\theta_t\in L^2(0,n;H^1)$ and $m_t,k_t\in L^2(0,n;L^\infty)$.
Local continuation permits a short extension beyond $n$ in this argument.

In reverse time $s=n-t$ the adjoint system is
\begin{align*}
 P_s&=-AU_x-C_0V_x+L^*U+jAV/C_v,\\
 U_s&=(mU_x)_x-P_x-(HV)_x,\\
 V_s&=(kV_x)_x-BU_x-C_1V_x+jBV/C_v ,
\end{align*}
where $P,U,V$ denote adjoint variables only. We put
$B_m=1-\partial_x(m\partial_x)$, $B_k=1-\partial_x(k\partial_x)$,
$S=B_m^{-1}\partial_x$ and $Y=(P,U+SP,V)$.
Since $B_mSP=P_x$, the equation takes the form
\begin{align*}
 Y_s+\mathcal A Y&=\mathcal B Y,\qquad
 \mathcal A=\operatorname{diag}(\mathrm{Id},B_m,B_k),\\
 \mathcal B Y&=(P+P_s,\ U-(HV)_x+S_sP+SP_s,\
 V-BU_x-C_1V_x+jBV/C_v),
\end{align*}
where the first adjoint equation supplies $P_s$.
Writing $\mathcal H=L^2\times H^1\times H^1$, we have
$\langle\mathcal A Y,Y\rangle\sim\|Y\|_{\mathcal H}^2$,
$\|\mathcal B Y\|_X\le b_1(s)\|Y\|_{\mathcal H}$ and
$|\langle\mathcal A_sY,Y\rangle|\le l(s)\langle\mathcal A Y,Y\rangle$
with $b_1\in L^2$, $l\in L^1$. Indeed,
$S_s=-B_m^{-1}(B_m)_sS$, $H_x\in L^2_{t,x}$ and
$j,\theta_x\in L^4_tL^\infty_x$.

For data in $X$, Galerkin approximation in the form domain and testing
by $Y$ and the projected $\mathcal A Y$ give, for
$E_1=\langle\mathcal A Y,Y\rangle$,
\begin{align*}
 (\|Y\|_X^2)'+c E_1&\le Cb_1^2\|Y\|_X^2,\qquad
 E_1'+\|\mathcal A Y\|_X^2\le(l+Cb_1^2)E_1 .
\end{align*}
The second bound starts at a point of bounded energy in any initial
interval supplied by the first. Weak compactness and the first inequality
for differences give the unique solution, continuous in $X$ and with
$Y_s,\mathcal A Y\in L^2_{\rm loc}((0,n];X)$.
On positive time intervals time differences in the quadratic form give
$E_1'=2\langle\mathcal A Y,Y_s\rangle+\langle\mathcal A_sY,Y\rangle$.
Until the first zero, $D=E_1/\|Y\|_X^2$ satisfies
\begin{align*}
 D'&\le lD+
 \frac{-2\|\mathcal A Y-DY\|_X^2+
 2\langle\mathcal A Y-DY,\mathcal B Y\rangle}{\|Y\|_X^2}
 \le(l+Cb_1^2)D,\\
 (\log\|Y\|_X^2)'&\ge-2D-2b_1\sqrt D .
\end{align*}
Both inequalities exclude a first zero at any positive time, including
$n$. Pairing with \eqref{eq:ap-var} cancels all interior terms.
An element orthogonal to the range on $H^3$ would therefore give
an adjoint solution vanishing at $s=n$, since $H^3$ is dense in $X$.
It must vanish at $s=0$ as well.
\end{proof}

\subsection{Choice of the initial perturbation}

We first fix the model $b^0$ and the spectral projection and norm
in Lemma~\ref{lem:ap-split}. We then choose $\eta,\ell>0$ sufficiently
small and take $b$ sufficiently close to $b^0$ in $L^\infty$ so that
\begin{align}
 \|Z_s-Z_s^0\|_{L^\infty}<\eta/4 .
 \label{eq:ap-layer-distance}
\end{align}
For $b=b^0$ this holds identically. We take $\eta$ smaller than half
the lower bounds of the stationary volume and temperature.

By Lemma~\ref{lem:ap-split}, a growing mode gives a nonzero
finite-rank projection $\mathcal P$ commuting with
$\mathcal S$ and an equivalent norm $|\cdot|_*$ such that
\begin{align*}
 |h|_*&=\max\{|\mathcal Ph|_*,|(\mathrm{Id}-\mathcal P)h|_*\},\\
 |\mathcal S\mathcal Ph|_*&\ge A|\mathcal Ph|_*,
 \qquad |\mathcal S(\mathrm{Id}-\mathcal P)h|_*\le B|(\mathrm{Id}-\mathcal P)h|_*,
\end{align*}
where $A>B>1$.
For two solutions satisfying $\|Z_i(t)-Z_s^0\|_{L^\infty}\le\eta$
for $t\ge n-1$, $i=1,2$, we set
\begin{align*}
 \omega(x)&=(1+\ell^2x^2)^{-1/2},\qquad
 h_j=\omega\big(Z_1(n+j)-Z_2(n+j)\big),\qquad j=0,1,\ldots ,
\end{align*}
where $n\ge1$ is an integer.
Applying Lemma~\ref{lem:ap-differences} with time origin $n+j$ and
using equivalence of the norms, we obtain, for sufficiently small
$\eta$, $\ell$ and $\|b-b^0\|_\infty$,
\begin{align}
 |h_{j+1}-\mathcal S h_j|_*&\le \tfrac14(A-B)|h_j|_* .
 \label{eq:ap-one-step}
\end{align}
If $|\mathcal Ph_0|_*>|(\mathrm{Id}-\mathcal P)h_0|_*$, then
\eqref{eq:ap-one-step} gives by induction
\begin{align*}
 |h_j|_*&=|\mathcal Ph_j|_*\ge
 \big((3A+B)/4\big)^j|h_0|_* .
\end{align*}
This contradicts $\|h_j\|_{L^2}\le C\eta\|\omega\|_{L^2}$. Thus we have
\begin{align}
 |\mathcal Ph_0|_*\le |(\mathrm{Id}-\mathcal P)h_0|_* .
 \label{eq:ap-cone}
\end{align}

We fix the three waves. For integers $n,m\ge1$, we consider the offsets
$f$ in the above ball belonging to $H^3(\RR;\RR^3)$ whose solutions are global and satisfy
\begin{align}
 1/m\le\theta(t,x)\le m\quad(0\le t\le n),\qquad
 \|Z(t)-Z_s^0\|_{L^\infty}\le\eta\quad(t\ge n-1).
 \label{eq:ap-closed}
\end{align}
Suppose that $f_j\to f$ in $H^3$ within the ball and that the corresponding
solutions $Z_j$ satisfy \eqref{eq:ap-closed}. By the choice of $\eta$,
the temperatures lie in a common compact subinterval of $(0,\infty)$.
For each $H>0$, Lemma~\ref{lem:ap-continue} gives
\begin{align*}
 \sup_j\sup_{0\le t\le H}\left(\|Z_j(t)-\splice\|_{H^1}
 +\|(1/v_j,1/\theta_j)(t)\|_{L^\infty}\right)
 +\sup_j\|(u_{j,xx},\theta_{j,xx})\|_{L^2(0,H;L^2)}\le&\;C_{H,m}.
\end{align*}
On each closed interval $[0,H]$ of existence of the solution $Z$ with offset $f$,
we apply the difference estimate in the proof of Lemma~\ref{thm:local}.
On a subinterval $[a,a+s]\subset[0,H]$ the same tests with nonzero
initial differences give
\begin{align*}
 &\sup_{a\le t\le a+s}\|Z_j(t)-Z(t)\|_2+
 \|(\Delta u_x,\Delta\theta_x)\|_{L^2(a,a+s;L^2)}\\
 &\quad\le C\|Z_j(a)-Z(a)\|_2+
 Cs^{1/4}\left(\sup_{a\le t\le a+s}\|Z_j(t)-Z(t)\|_2+
 \|(\Delta u_x,\Delta\theta_x)\|_{L^2(a,a+s;L^2)}\right),
\end{align*}
where $\Delta$ denotes the difference of the two solutions.
We choose $Cs^{1/4}<1/2$ uniformly in $j$.
Iteration on a finite partition and the Sobolev inequality give
\begin{align*}
 \sup_{0\le t\le H}\|Z_j(t)-Z(t)\|_{L^2}\le&\;C\|f_j-f\|_{L^2},\\
 \sup_{0\le t\le H}\|Z_j(t)-Z(t)\|_{L^\infty}^2\le&\;C\|f_j-f\|_{L^2}\to0 ,
\end{align*}
where $C$ may also depend on $Z$ on $[0,H]$ and is independent of $j$.
Thus \eqref{eq:ap-closed} holds throughout the maximal interval of existence.
Lemma~\ref{lem:ap-continue} then excludes a finite maximal time.
Hence these sets are relatively closed in $H^3$.

Each of these closed sets has empty interior. Otherwise, applying
\eqref{eq:ap-cone} to the solutions with offsets $f$ and $f+\epsilon g$
at an interior point and letting $\epsilon\to0$, we obtain
\begin{align*}
 |\mathcal P D_f(\omega Z(n))g|_*
 &\le |(\mathrm{Id}-\mathcal P)D_f(\omega Z(n))g|_*
 \qquad\text{for all }g\in H^3(\RR;\RR^3).
\end{align*}
By Lemma~\ref{lem:ap-dense}, $D_f(Z(n)-\splice)$ has dense range in
$L^2(\RR;\RR^3)$. The same holds for $D_f(\omega Z(n))$ since
$\omega>0$ and $\omega\in L^\infty$. Taking a limit gives the same inequality for every
nonzero element of the range of $\mathcal P$, a contradiction.
The intersection of the $H^1$ ball with $H^3$ is open in $H^3$.
By the Baire category theorem, we can choose $f$ outside the countable
union of these sets. If the solution is global, \eqref{eq:ap-layer-distance}
gives \eqref{eq:ap-escape} with $c_*=\eta/4$.

\subsection{Positive far-field doping}

\begin{proposition}\label{prop:ap-positive}
For every sufficiently large finite $\gamma$, we take
\begin{align*}
 R=q=\tau=\varepsilon=1,\qquad
 \central=(1,0,1),\qquad \mu=\kappa=1
\end{align*}
on positive arguments. There exists a nonconstant $b$ such that
\begin{align}
 \bg=\tfrac12,\qquad b(x)\ge\tfrac18,\qquad b-\bg\in C_c^\infty(\RR).
 \label{eq:ap-positive}
\end{align}
For every $M_0>0$ and $0<V_0<1$, there are data satisfying
\eqref{eq:wave-pattern} and \eqref{eq:data} with all three wave strengths
positive and arbitrarily small for which the unique global positive
strong solution satisfies \eqref{eq:ap-gap}.
\end{proposition}

\begin{proof}
We choose a smooth density $r\ge1$ equal to $1$ outside a bounded interval
and set
\begin{align}
 b&=r-\frac1{2r}-rr'',\qquad
 Z_s=(1/r,0,1),\qquad \phi_s=\log\frac1{2r},\qquad F_s=-r'.
 \label{eq:ap-r}
\end{align}
By \eqref{eq:ap-r}, we have $p_s=r$ and
\begin{align*}
 \phi_s'&=F_s/r,\qquad
 F_s'=(e^{\phi_s}+b)/r-1,\qquad p_s'=r'=-F_s .
\end{align*}
We seek perturbations of $(v,u,\theta,\phi,E)$ of the form
$e^{\lambda t}(d,w,z,\psi,F)$. Linearizing \eqref{eq:nsp} at
\eqref{eq:ap-r}, we obtain
\begin{align}
 \lambda d&=w',\qquad
 \lambda w=(rw'+r^2d-rz)'-F,\qquad
 \lambda C_v z=(rz')'-rw',\notag\\
 \psi'&=F/r-r'd,\qquad
 F'=\big(1/(2r)+b\big)d+\psi/(2r^2).
 \label{eq:ap-mode}
\end{align}

We join the successive values
\begin{align*}
 1,\quad e^4,\quad e^3,\quad e^2,\quad e,\quad 1
\end{align*}
by smooth monotone transitions that are constant near the endpoints.
Stretching each transition by a factor $L$ multiplies $rr''$ by
$L^{-2}$, so we can ensure $|rr''|\le1/4$.
Then \eqref{eq:ap-r} gives $b\ge1/4$.
For $\lambda=\zeta^2$ with $\zeta>0$, we set
\begin{align*}
 H&=(r+\zeta^2)d-\psi-(1+\log r)z,\qquad J=rz'/\zeta .
\end{align*}
By \eqref{eq:ap-mode}, we obtain
\begin{align*}
 w'&=\zeta^2d,\qquad H'=\zeta^2(w-r'd)/r-(\log r)z',\\
 z'&=\zeta J/r,\qquad J'=\zeta(C_vz+rd).
\end{align*}
Since $d=(H+\psi+(1+\log r)z)/(r+\zeta^2)$, this system extends
continuously to $\zeta=0$, where $w,H,z,J$ are constant across each transition.
For a constant density $r$ we substitute $e^{lx}$ in \eqref{eq:ap-mode}
and write $W=H+(\log r)z$. For the small spatial rates we obtain
\begin{align*}
 F&=rl\psi,\qquad \psi=-\frac{rd}{1/(2r^2)-rl^2},\qquad
 W=\left(r+\zeta^2+\frac r{1/(2r^2)-rl^2}\right)d-z,\\
 lw&=\zeta^2d,\qquad lW=\zeta^2w/r,\qquad
 lz=\zeta J/r,\qquad lJ=\zeta(C_vz+rd).
\end{align*}
For $l=\zeta^2 y$ and $w=1$ we have
$d=y$, $W=1/(ry)$ and $z=ry/(\zeta^2ry^2-C_v)$.
At zero this gives $1/(ry)=r(\gamma+2r^2)y$.
For $l=\zeta y$ and $z=1$ the limiting equation is
$ry^2=C_v+1/(1+2r^2)$.
The remaining two rates tend to $\pm\sqrt{(1+1/(2r^2))/r}$
with $(\psi,F)=(1,rl)$ at zero. The scaled roots are simple,
so the corresponding bases extend smoothly to $\zeta=0$ uniformly
for $1/\sqrt2\le r\le e^4$. In the coordinates $(w,W,z,J)$ the
two slow columns of each sign tend to
$(1,\pm L(r),\mp1/(C_vL(r)),0)$ and $(0,0,1,\pm D(r))$.
Thus the limiting slow planes satisfy
\begin{align*}
 \binom{H}{J}&=M_r^\pm\binom{w}{z},\qquad
 M_r^\pm=\begin{pmatrix}
 \pm L(r)&-\log r\\
 D(r)/(C_vL(r))&\pm D(r)
 \end{pmatrix},\\
 L(r)&=\sqrt{\gamma+2r^2},\qquad
 D(r)=\sqrt{r\left(C_v+\frac1{1+2r^2}\right)} .
\end{align*}
The signs correspond to positive and negative spatial rates.
We denote the positive and negative frames by $U_r$ and $V_r$
in the order sound, heat, fast. For transfer $\mathcal T$ from
$a$ to $d_1$ the normalized determinant is
\begin{align}
 \Delta(\mathcal T)&=\frac{\det[\mathcal T U_a,V_{d_1}]}{\det[U_{d_1},V_{d_1}]} .
 \label{eq:ap-transfer}
\end{align}
Its zeros for $\zeta>0$ give solutions decaying at both ends.
At zero the incoming slow coordinates are unchanged, so their
positive outgoing coefficients in $(w,z)$ coordinates form the matrix
$(M_{d_1}^+-M_{d_1}^-)^{-1}(M_a^+-M_{d_1}^-)$.
At $\zeta=0$ the four slow coordinates of the incoming fast mode vanish.
Then $(r\psi)'=F$ and $F'=((e^{\phi_s}+b)/r+1/(2r^2))\psi$,
so positive initial values of $r\psi$ and $F$ remain positive.
Since $\det(M_{d_1}^+-M_{d_1}^-)=4L(d_1)D(d_1)>0$, the normalized
matching determinant for a transition from $a$ to $d_1$ has at zero
the sign of
\begin{align}
 \frac{\det(M_a^+-M_{d_1}^-)}{D(a)+D(d_1)}
 &=L(a)+L(d_1)
 -\log(d_1/a)\frac{D(a)/(C_vL(a))-D(d_1)/(C_vL(d_1))}
                       {D(a)+D(d_1)} .
 \label{eq:ap-sign}
\end{align}
For $|\log(d_1/a)|=1$, the last term in \eqref{eq:ap-sign} has
absolute value less than $\sqrt\gamma$. For the first transition,
dividing \eqref{eq:ap-sign} by $\sqrt\gamma$ and letting $\gamma\to\infty$,
we obtain
\begin{align*}
 2-4\,\frac{1/\sqrt3-\sqrt{e^4/(1+2e^8)}}
              {1/\sqrt3+\sqrt{e^4/(1+2e^8)}}<0 .
\end{align*}
Hence the product of the five determinants is negative for sufficiently
small $\zeta>0$.

Fix such a $\zeta>0$ and write $\mathcal T_i$ for the five transfers
in order. Let $h_j$ be the length of the constant interval between
$\mathcal T_j$ and $\mathcal T_{j+1}$, and $\lambda_{j,k}$, $1\le k\le3$,
its positive spatial rates. For the joined transfer $\mathcal T_{\rm joined}$,
\begin{align*}
 \exp\left(-\sum_{j=1}^4 h_j\sum_{k=1}^3\lambda_{j,k}\right)
 \Delta(\mathcal T_{\rm joined})
 &\longrightarrow \prod_{i=1}^5\Delta(\mathcal T_i)
 \qquad\text{as }\min_j h_j\to\infty .
\end{align*}
Indeed, in the third exterior power of the spatial eigenbasis, the
exponential factor for interval $j$ leaves the wedge of the three growing
modes unchanged and sends every other basis wedge to zero in the limit.
At the exit of transition $i$, the coefficient of the growing wedge is
obtained by adjoining the three columns of $V_{d_1}$ and dividing by
$\det[U_{d_1},V_{d_1}]$, exactly as in \eqref{eq:ap-transfer}.
The intervening projections therefore multiply these five coefficients.
The exponential factor is positive, so this limit determines the sign of
$\Delta(\mathcal T_{\rm joined})$ for sufficiently large lengths.
At $\zeta=0$ the joined determinant is positive by
\eqref{eq:ap-sign} with $a=d_1=1$. Starting with a constant segment of density $1$, we append the five
transitions seven times. At each step we choose the lengths of the new
constant intervals large enough to reverse the signs at all previous
positive test points. Continuity at zero gives a smaller positive test
point with positive determinant. Starting with one positive test point,
we thus obtain eight alternating signs. The intermediate value theorem
gives seven distinct positive growth rates.

On the plateau $r=e^4$, \eqref{eq:ap-r} gives
$\amp\ge e^4-1/(2e^4)-1/2$. We take $b^0=b$.
At the center, \eqref{eq:selection-curvature} gives
$P_{vv}=\gamma(\gamma+1)+2>0$ at fixed entropy.
The construction in \eqref{eq:ap-contact} and \eqref{eq:rh} gives
the three waves without a restriction on their strength ratios.
Lemma~\ref{lem:ap-continue} gives a unique global positive strong solution.
By \eqref{eq:ap-escape} and \eqref{eq:ap-compare}, we obtain \eqref{eq:ap-gap}.
\end{proof}

For $\alpha=\beta=0$ and $\widetilde\kappa=1$, we take $\mu_1+\mu_2=1$
in \eqref{eq:ap-volume} or $\mu_0=1$ in \eqref{eq:ap-temp}.
Thus Proposition~\ref{prop:ap-positive} applies to both laws.
The profile in \eqref{eq:ap-positive} satisfies all the requirements
in \eqref{eq:background} except the smallness of $\amp$.

\subsection{Compactly supported doping with zero far-field value}

We now consider
\begin{align}
 \bg=0,\qquad b\in C_c^\infty(\RR),\qquad b\ge0,\qquad b\not\equiv0 .
 \label{eq:ap-compact}
\end{align}
We omit the smallness condition on $\|b\|_{L^\infty}$ in \eqref{eq:background}.
In Propositions~\ref{prop:ap-volume} and~\ref{prop:ap-temp}, we allow any
$M_0>0$ and $0<V_0<\min\{v^C(0),\theta^C(0)\}$ in \eqref{eq:data}.
All three waves in \eqref{eq:wave-pattern} are nonzero and can be
arbitrarily weak.
We next modify the ends of the preceding finite construction.
For the compact interval of positive test parameters between the
smallest and largest test points, all six frozen rates have absolute
value at least $m_0>0$. We insert a constant interval of density one
and length $H_0$ on each side. At outward distance $y\ge0$ from
each such interval we use an auxiliary parameter $\delta_{\rm tail}>0$,
independent of the wave strengths, and take
\begin{align*}
 a&=1/\sqrt2,\qquad
 r(y)=a+(1-a)\exp\left(-\int_0^{\delta_{\rm tail} y}\chi(s)\,ds\right),
\end{align*}
where $0\le\chi\le1$ is smooth, zero before $1$ and one after $2$.
Since $r-1/(2r)=(r-a)(1+a/r)$ and $|r''|\le C\delta_{\rm tail}^2(r-a)$,
\eqref{eq:ap-r} gives $b^0\ge(r-a)/2>0$ with exponential decay.

In the frozen basis the outward system is $X_y=D(y)X+C(y)X$,
where $D$ is diagonal and $\|C\|_\infty\le C_0\delta_{\rm tail}$ by the
bounds on $r',r''$ and the derivatives of the basis. We denote the
decaying and growing blocks by $-$ and $+$ and put
$E_\pm(y,s)=\exp(\int_s^y D_\pm(t)\,dt)$. For a decaying solution
with $X_-(0)=\xi$ we have
\begin{align}
 X_-(y)&=E_-(y,0)\xi+\int_0^y E_-(y,s)(CX)_-(s)\,ds,\notag\\
 X_+(y)&=-\int_y^\infty E_+(y,s)(CX)_+(s)\,ds .
 \label{eq:ap-tail}
\end{align}
In the norm $\sup_{y\ge0}e^{m_0y/2}|X(y)|$ the integral operator
has norm at most $2C_0\delta_{\rm tail}/m_0$ in the block maximum norm.
With the test interval fixed, choose $\delta_{\rm tail}$ small enough for the
positivity bound above and $2C_0\delta_{\rm tail}/m_0<1/2$.
Thus the decaying traces form continuous graphs of size $O(\delta_{\rm tail})$.
Transport across the constant intervals reduces their slopes to
$O(\delta_{\rm tail} e^{-2m_0H_0})$. Substitution of these bases in
\eqref{eq:ap-transfer} preserves all the strict test signs for large
$H_0$. Consequently the decaying model still has seven distinct
positive growth rates. Repeating the finite construction once more
before adding the tails gives eight when needed.
We first explain the truncation used in both constructions.
For a smooth model profile $b^0>0$ tending to zero at both ends,
we take $b(x)=\zeta(x/l)b^0(x)$, where $0\le\zeta\le1$ is smooth,
equals $1$ on $[-1,1]$ and vanishes outside $[-2,2]$.
Then $b$ satisfies \eqref{eq:ap-compact} and
$\|b-b^0\|_{L^\infty}\to0$ as $l\to\infty$.
We denote the stationary densities at the same center by $\rho_s$ and $\rho_s^0$.
By \eqref{eq:steady-r}, both densities lie in a fixed compact subinterval
of $(0,\infty)$, independently of $l$. Subtracting the two equations
and applying the mean value theorem, we obtain
\begin{align*}
 -\frac{\varepsilon RT}{q^2}(\rho_s-\rho_s^0)''
 +a(x)(\rho_s-\rho_s^0)&=\frac{b-b^0}{\rho_s^0},\\
 a(x)&=\left(1+\frac{RT}{\tau}\right)
 \frac{r_e^{1+RT/\tau}}{\widetilde r(x)^{2+RT/\tau}}
 +\frac{b(x)}{\rho_s(x)\rho_s^0(x)}\ge C^{-1},
\end{align*}
where $\widetilde r(x)$ lies between the two densities,
$T=\theta^C(0)$ and $r_e=1/v^C(0)$.
The maximum principle gives
\begin{align*}
 \|Z_s-Z_s^0\|_{L^\infty}
 &\le C\|\rho_s-\rho_s^0\|_{L^\infty}
 \le C\|b-b^0\|_{L^\infty}.
\end{align*}
Thus we can fix $l$ so that \eqref{eq:ap-layer-distance} and
\eqref{eq:ap-one-step} hold before choosing the wave strengths.

\begin{proposition}\label{prop:ap-volume}
For every sufficiently large finite $\gamma$ and every fixed
$\alpha,\beta\ge0$, there are positive coefficients in \eqref{eq:ap-volume},
a profile satisfying \eqref{eq:ap-compact} and initial data satisfying
\eqref{eq:data} for which the unique global positive strong solution
satisfies \eqref{eq:ap-gap}. For $\alpha=3/2$, the conclusion holds for
each fixed $\gamma>1$.
\end{proposition}

\begin{proof}
For $\alpha>0$ and sufficiently large $\gamma$, we take
\begin{align*}
 R=q=\tau=\varepsilon=\mu_1=\widetilde\kappa=1,\qquad
 \central=(\sqrt2,0,1).
\end{align*}
The construction in \eqref{eq:ap-tail} gives a model of the form
\eqref{eq:ap-r} with $r(\pm\infty)=1/\sqrt2$, exponentially decaying
$b^0>0$ and seven distinct positive growth rates for $\mu_2=0$.
Since the stationary temperature is constant, only $\kappa(1)=1$
enters the linearization.
We denote the linear evolution over one unit of time for
$\mu_2=\nu$ by $\mathcal S_\nu$. For $0\le\nu\le1$ and initial perturbation
$h=(d,w,z)(0)$, \eqref{eq:ap-linear-bound} gives uniformly in $\nu$
\begin{align*}
 \sup_{0\le t\le1}\|(d,w,z)(t)\|_{L^2}^2
 +\int_0^1\|(w_x,z_x)(t)\|_{L^2}^2\,dt
 &\le C\|(d,w,z)(0)\|_{L^2}^2 .
\end{align*}
The additional viscous flux is $\nu r^{1+\alpha}w_x$.
Applying Young's inequality to the difference with the same initial data,
we obtain
\begin{align*}
 \|(\mathcal S_\nu-\mathcal S_0)h\|_{L^2}
 &\le C\nu\|h\|_{L^2}.
\end{align*}
By the triangle inequality, \eqref{eq:ap-one-step} holds with
$\mathcal S=\mathcal S_0$ for
$0<\mu_2<\nu_0(\gamma,\alpha)$ after reducing the error in the comparison
with $\mathcal S_{\mu_2}$. Lemmas~\ref{lem:ap-continue} and~\ref{lem:ap-dense}
give global existence and the dense range used above. Hence \eqref{eq:ap-escape} gives
\eqref{eq:ap-gap}.

For given $\mu_1,\mu_2,\widetilde\kappa>0$, we choose $d_0>0$ large
enough and take
\begin{align*}
 T&=(\mu_1/\widetilde\kappa)^{1/(\beta+1)},\qquad R=1/T,\qquad
 q=\tau=1,\\
 \varepsilon&=d_0\mu_1^2,\qquad \central=(d_0\sqrt2,0,T),\qquad
 0<\frac{\mu_2}{\mu_1d_0^\alpha}<\nu_0(\gamma,\alpha).
\end{align*}
Writing hats for the preceding solution with
$\nu=\mu_2/(\mu_1d_0^\alpha)$, we obtain by substitution in \eqref{eq:nsp}
\begin{align*}
 x&=\mu_1 y,\qquad t=\mu_1d_0\widehat t,\qquad
 b(x)=\widehat b(y)/d_0,\\
 (v,u,\theta,\phi)&=(d_0\widehat v,\widehat u,T\widehat\theta,
                         \widehat\phi-\log d_0).
\end{align*}
This change of variables preserves \eqref{eq:ap-compact} and transfers
\eqref{eq:ap-escape} with a possibly smaller $c_*$.

For $\alpha=3/2$ and any fixed $\gamma>1$, we take
\begin{align*}
 R=q=\varepsilon=\mu_1=\widetilde\kappa=1,\qquad
 \tau=10,\qquad \central=(1,0,1).
\end{align*}
For $a=1/10$, a large length $L$
and a constant $p_0>0$, we take
\begin{align*}
 \mu_2&=Lp_0/a,\qquad
 b^0(x)=\left(r-r^{-a}-L^{-2}rr''\right)(x/L).
\end{align*}
We derive the reduced equations in the coordinate $X=x/L$.
The stationary potential is $-\log r$ and the electron density is
$r^{-a}$. The physical growth rate is $\lambda/L$.
With $m(s)=L^{-1}+(p_0/a)s^{3/2}$, $\delta=L^{-1/2}$ and $e=L^{-1}$,
we scale the field increment by $L$ and denote it by $F$.
Primes now denote $X$ derivatives. Equations
\eqref{eq:ap-response} and \eqref{eq:ap-linear} give
\begin{align}
 \lambda d&=w',\qquad
 \lambda w=(rmw'+r^2d-rz)'-F,\qquad
 C_v\lambda z=\delta^2(rz')'-rw',\notag\\
 \psi'&=F/r-r'd,\qquad
 e^2 F'=(r-e^2rr'')d+ar^{-1-a}\psi .
 \label{eq:ap-long}
\end{align}
For $H=(r+\lambda m)d-z-\psi$ we obtain
\begin{align*}
 w'&=\lambda d,\qquad H'=\lambda w/r-\lambda m r'd/r+r'z/r .
\end{align*}
At $e=\delta=0$, $z=-rd/C_v$ and $\psi=-r^{2+a}d/a$.
We set
\begin{align*}
 A(s)&=\gamma s+s^{2+a}/a,\qquad
 B_M(s)=\exp\int_M^s\frac{-1/C_v-\lambda m(y)/y}{A(y)+\lambda m(y)}\,dy,
 \qquad Y=H/B_M(r).
\end{align*}
The terms with $r'$ cancel, and the reduced equations are
\begin{align}
 w'&=\frac{\lambda B_M(r)Y}{A(r)+\lambda m(r)},\qquad
 Y'=\frac{\lambda w}{rB_M(r)} .\label{eq:ap-reduction}
\end{align}
We first omit $L^{-1}$ in $m$. At constant $s$ the rates are
$\pm\lambda/\sqrt{s(A(s)+\lambda m(s))}$ and the slopes are
$\pm Z_s/B_M(s)$, where $Z_s=\sqrt{(A(s)+\lambda m(s))/s}$
uses the principal root. For $r=M$ on the interval of half-length
$\pi\sqrt{MA(M)}$ and $r=1$ outside, the exterior slopes are
$\pm D_M=\pm Z_1/B_M(1)$.
Writing $\mathfrak m=m/A$, we have
\begin{align*}
 \log B_M(1)&=\int_1^M
 \frac{1/(C_v A(s))+\lambda\mathfrak m(s)/s}{1+\lambda\mathfrak m(s)}\,ds .
\end{align*}
The integrand is $O(s^{-1-3/5})$ locally uniformly near
$\lambda=ik$, $k=1,2,3,4$, where $i^2=-1$.
Thus $D_M$ converges to a nonzero holomorphic limit with
\begin{align*}
 \arg D_\infty(ik)
 &=\frac12\arctan\big(k\mathfrak m(1)\big)
 -\int_1^\infty\frac{k\mathfrak m(s)}{1+k^2\mathfrak m(s)^2}
 \left(1-\frac{\gamma-1}{\gamma+s^{1+a}/a}\right)\frac{ds}{s},
\end{align*}
where $\mathfrak m(s)=p_0s^{-3/5}/(1+a\gamma s^{-1-a})$.
Substituting $s=(kp_0)^{5/3}y$ and applying the dominated convergence
theorem, we obtain
\begin{align*}
 \lim_{p_0\to\infty}\arg D_\infty(ik)
 &=\frac{\pi}{4}-\frac53\int_0^\infty\frac{ds}{1+s^2}
 =-\frac{7\pi}{12}.
\end{align*}
We fix $p_0$ so that $\operatorname{Re}D_\infty(ik)<0$ for all four values
of $k$. The transfer from the midpoint to the right end of the plateau is
\begin{align*}
 \begin{pmatrix}\cosh t&\sinh t/Z_M\\ Z_M\sinh t&\cosh t\end{pmatrix},
 \qquad t=\frac{\pi\lambda}{\sqrt{1+\lambda\mathfrak m(M)}} .
\end{align*}
The two exterior conditions pulled back to the midpoint have rows
$(\pm Z_M F_M,G_M)$ with
\begin{align*}
 F_M&=\sinh t+(D_M/Z_M)\cosh t,\qquad
 G_M=\cosh t+(D_M/Z_M)\sinh t .
\end{align*}
For $\lambda=ik+M^{-11/20}z$ and bounded $z$, we have
$Z_M/M^{11/20}\to1/\sqrt a$ and $\mathfrak m(M)=O(M^{-3/5})$.
Consequently
\begin{align*}
 (-1)^k M^{11/20}F_M&\to\pi z+\sqrt a D_\infty(ik),\qquad
 G_M\to(-1)^k .
\end{align*}
The limiting zero has positive real part.
Rouch\'e's theorem on disjoint small circles gives four simple roots
\begin{align*}
 \lambda_k=ik-\frac{\sqrt a}{\pi}D_\infty(ik)M^{-11/20}
              +o(M^{-11/20})\qquad(M\to\infty).
\end{align*}
The viscous correction has order $M^{-3/5}=o(M^{-11/20})$.
We fix $M$ and disjoint disks about the roots in the open first
quadrant. Replacing the jumps by smooth transitions of width $h_0$
changes the transfer by $O(h_0)$ since \eqref{eq:ap-reduction}
contains no derivatives of $r$. We fix $h_0$ small, denote the smooth
density by $r_0$, and take $r=r_0+\xi\exp(-\sqrt{1+X^2})$.
On the fixed transition region $r-r^{-a}\ge c\xi$, and outside
the core $|r''|\le2(r-1)$. Thus $b^0>0$ for fixed $\xi>0$ and large $L$.

We justify the passage to \eqref{eq:ap-long}. For
$y=(w,H)$, $W=(z,J,\psi,G)$, $J=\delta rz'$, $G=eF$ and
$\Delta=\operatorname{diag}(\delta,\delta,e,e)$, the system reads
\begin{align*}
 y'&=Py+QW,\qquad \Delta W'=N_e y+L_e W,\\
 N_e y+L_e W
 &=\left(J/r,\lambda(C_vz+rd),G/r-er'd,
 (r-e^2rr'')d+ar^{-1-a}\psi\right)^{\mathsf T},\\
 d&=(H+z+\psi)/(r+\lambda m).
\end{align*}
We write $L_0=\left(\begin{smallmatrix}A_1&B_1\\ C_1&D_1\end{smallmatrix}\right)$
at $e=0$ and $A_2=A_1-B_1D_1^{-1}C_1$.
The two trace-free blocks $D_1,A_2$ have squared eigenvalues
\begin{align*}
 \frac1{r+\lambda m}+ar^{-2-a},\qquad
 \frac{\lambda}r\left(C_v+\frac r{r+\lambda m+r^{2+a}/a}\right)
\end{align*}
with uniformly positive real parts on the disks.
For either block $B$ and scale $\sigma=e$ or $\delta$, the frozen
Green kernel is $\sigma^{-1}K_s((X-s)/\sigma)$, where
$K_s(t)=\exp(tB(s))P_-(s)$ for $t>0$ and
$K_s(t)=-\exp(tB(s))P_+(s)$ for $t<0$.
$P_\pm$ are the projections onto the rates with positive and
negative real parts, respectively. The jump is the identity.
Applying $\sigma\partial_X-B(X)$ leaves a kernel with additional
factor $B(s)-B(X)$. Its integral norm is $O(\sigma)$ by exponential
decay. The Neumann series gives uniformly bounded right inverses.

For the two pairs $v_1,w_1$ with forcing $f,g$ we put
$D_0=D_1^{-1}C_1$ and $p_1=w_1+D_0v_1$. Then
\begin{align*}
 \delta v_1'&=A_2v_1+B_1p_1+f,\\
 ep_1'&=D_1p_1+g+eD_0'v_1+
 (e/\delta)D_0(A_2v_1+B_1p_1+f).
\end{align*}
Solving the second equation first and then the first, with the last
two terms of the second evaluated at the previous iterate, gives a
contraction of order $e+e/\delta$. We denote the resulting right
inverse of $\Delta\partial_X-L_0$ by $\mathcal R$.
For $G_0=-L_0^{-1}N_0$ the graph $W=(G_0+Z)y$ is invariant if
\begin{align*}
 Z&=\mathcal R\big[N_e-N_0+(L_e-L_0)(G_0+Z)-\Delta G_0'\\
 &\hspace{38mm}{}-\Delta(G_0+Z)(P+Q(G_0+Z))\big].
\end{align*}
The right side has size and Lipschitz constant $O(e+\delta)$ on
the unit ball of bounded continuous matrices. All kernels and
iterations depend holomorphically on $\lambda$ inside the disks
by locally uniform convergence. Hence $Z=O(e+\delta)$ there.

In the coordinates $(w,Y)$ the graph system differs from the smoothed
reduced system by $O(\xi+L^{-1}+\delta+e)$ uniformly on the line.
On each exterior the reference rates have real parts separated from
zero, since $\operatorname{Re}(\lambda/\sqrt{A(1)+\lambda m(1)})>0$.
The integral equations \eqref{eq:ap-tail} in the exterior eigenbasis
give the same order of error in the decaying lines, uniformly on the
circles. The finite interval transfers have this bound by variation
of constants. We choose $\xi$ small and then $L$ large.
Rouch\'e's theorem preserves one zero in each disk. The corresponding
solutions lift by the graph to exponentially decaying modes of
\eqref{eq:ap-long}. We take $L$ large enough that the physical imaginary
parts are in $(0,\pi)$. The four modes and their conjugates give eight
real expanding directions. Lemmas~\ref{lem:ap-continue} and~\ref{lem:ap-dense}
and \eqref{eq:ap-one-step} now give \eqref{eq:ap-gap} for the truncated
background.

For $\alpha=0$, we take $\mu_1+\mu_2=\mu_0$ and apply the constant
viscosity case of Proposition~\ref{prop:ap-temp} below.
\end{proof}

\begin{proposition}\label{prop:ap-temp}
For every sufficiently large finite $\gamma$, every $\mu_0,\widetilde\kappa>0$
and every fixed $\beta\ge0$, we take
\begin{align*}
 R=\tau=\widetilde\kappa/\mu_0,\qquad
 q=1,\qquad \varepsilon=\mu_0^2/R^2,\qquad
 \central=(\sqrt2,0,1).
\end{align*}
There exists a single $b$ satisfying \eqref{eq:ap-compact} such that
for each $\alpha$ in \eqref{eq:ap-temp} there are data satisfying
\eqref{eq:data} with the following properties.
For $\alpha=0$, the unique global positive strong solution satisfies
\eqref{eq:ap-gap}. For $0<\alpha\le1/32$, the maximal positive strong
solution either satisfies \eqref{eq:ap-gap} with $T_{\max}=\infty$
or has $T_{\max}<\infty$ with
\begin{align*}
 \sup_{0\le t<T_{\max}}\big(\|v(t)\|_{L^\infty}+\|1/v(t)\|_{L^\infty}\big)
 &=\infty,\\
 \sup_{0\le t<T_{\max}}\big(\|\theta(t)\|_{L^\infty}+\|1/\theta(t)\|_{L^\infty}\big)
 &=\infty .
\end{align*}
\end{proposition}

\begin{proof}
We use the eight growing modes obtained by \eqref{eq:ap-tail}.
With hats denoting the model at unit coefficients, we set
\begin{align*}
 x&=\frac{\mu_0}{\sqrt R}y,\qquad t=\frac{\mu_0}{R}\widehat t,\qquad
 b^0(x)=\widehat b^0(y),\\
 (v,u,\theta,\phi)&=(\widehat v,\sqrt R\,\widehat u,\widehat\theta,R\widehat\phi).
\end{align*}
The growth rates are multiplied by $R/\mu_0$.
Since $u_s'=0$, $\theta_s'=0$ and $\theta_s=1$, the linearized
viscous and heat fluxes are $\mu_0 w_x/V_s$ and
$\widetilde\kappa z_x/V_s$ for all $\alpha$ in \eqref{eq:ap-temp}.
On each compact positive temperature interval the functions
$\theta^\alpha$, their reciprocals and their first two derivatives
are bounded uniformly for $0\le\alpha\le1/32$.
The model and the projection in Lemma~\ref{lem:ap-split} are independent
of $\alpha$. Hence the constants in \eqref{eq:ap-weighted} are uniform,
and the same truncation works for all these exponents.

For $\alpha=0$, Lemma~\ref{lem:ap-continue} gives global existence for the constant
viscosity $\mu_0$. For $\alpha>0$, we have
\begin{align*}
 \sup_{\theta>0}\left|\frac{\theta\mu'(\theta)}{\mu(\theta)}\right|
 &=\alpha\le1/32 .
\end{align*}
By Lemma~\ref{lem:ap-continue}, a compact positive range for either $v$ or
$\theta$ permits continuation past any finite $T_{\max}$.
This proves both assertions for $T_{\max}<\infty$.
For $T_{\max}=\infty$, \eqref{eq:ap-escape} and \eqref{eq:ap-compare}
give \eqref{eq:ap-gap}.

To keep $\mu(\theta_-)=\mu_0$ for $\alpha>0$, we choose a small
positive flux $k(1)(\theta^C)'(0)$. By \eqref{eq:thermal},
$\theta_*<1<\theta^*$. We take
\begin{align*}
 v_-&=v_*\theta_*^{1/(\gamma-1)},\qquad
 \theta_-=\theta_*(v_*/v_-)^{\gamma-1}=1 .
\end{align*}
Then $v_*-v_->0$. By \eqref{eq:ap-contact},
$|\theta_*-1|+|\theta^*-1|\le C|k(1)(\theta^C)'(0)|$.
The formula for $v_-$ and \eqref{eq:selection-isobar} give the same
bound for $\delta_R+\delta_C$. We then choose any sufficiently small
$\delta_S>0$.
\end{proof}

For any given $\varepsilon_*>0$, we may take
$0<\alpha\le\min\{1/32,\varepsilon_*\}$ in Proposition~\ref{prop:ap-temp}.
The alternative leaves open whether finite-time breakdown occurs
or whether a global solution satisfying \eqref{eq:ap-gap} exists
for each fixed positive $\alpha$.

\bigskip
\noindent\textbf{Data availability.} No data was used for the research described in the article.

\medskip
\noindent\textbf{Conflict of interest.} The authors declare that they have no conflict of interest.

\subsection*{Statements of AI assistance}
The mathematical ideas and arguments presented in this paper were developed
through discussions between the authors and ChatGPT (OpenAI), with the authors
directing the research and critically evaluating the arguments. ChatGPT also
assisted with mathematical calculations, language editing, and literature
searches. The authors worked through the mathematical arguments in detail and
prepared the final manuscript. The authors take full responsibility for all
mathematical arguments and the final content of this paper.

\end{document}